%% file: main.tex
\documentclass[11pt,a4paper]{article}
\usepackage[left=24mm,right=24mm,top=23mm,bottom=24.5mm,headheight=16pt,headsep=7mm,footskip=12mm]{geometry}
\usepackage{amsmath,fontspec,unicode-math}
\usepackage{booktabs,longtable,array,ragged2e,enumitem,graphicx,adjustbox,needspace}
\usepackage[table]{xcolor}
\usepackage{titlesec,fancyhdr}
\usepackage[unicode]{hyperref}
\usepackage{bookmark}
\definecolor{Deep}{HTML}{14334C}
\definecolor{Teal}{HTML}{00695F}
\definecolor{Pale}{HTML}{E3F1F0}
\definecolor{Rule}{HTML}{9CB7C2}
\definecolor{Grey}{HTML}{415C6B}
\hypersetup{colorlinks=true,linkcolor=Teal,urlcolor=Teal,citecolor=Teal,pdftitle={Recovering divisor intervals from output-preserving changes},pdfauthor={Woo Chang Beom},pdfsubject={Ordered formulas, interval recovery and optimal experimental design},pdfkeywords={combinatorics, divisors, binary trees, adaptive experiments, ascent sequences},bookmarksopen=false,pdfdisplaydoctitle=true}
\setlist{parsep=0pt,topsep=3pt,itemsep=3pt,leftmargin=1.8em}

\titleformat{\section}{\sffamily\bfseries\color{Deep}\raggedright\fontsize{16}{19}\selectfont}{}{0pt}{}
\titleformat{\subsection}{\sffamily\bfseries\color{Teal}\raggedright\fontsize{12.1}{14.5}\selectfont}{}{0pt}{}
\titlespacing*{\section}{0pt}{13pt}{5pt}
\titlespacing*{\subsection}{0pt}{9pt}{2.7pt}
\newcommand{\diheading}[4]{\Needspace{9\baselineskip}\phantomsection\label{#1}\pdfbookmark[1]{#2}{bk#1}\markboth{#3}{}\section*{#4}}
\newcommand{\disub}[3]{\Needspace{5\baselineskip}\phantomsection\label{#1}\pdfbookmark[2]{#2}{bk#1}\subsection*{#3}}
\newcommand{\contentsentry}[3]{\noindent\hyperref[#1]{\makebox[2.1em][l]{\color{Teal}\bfseries #2}\textcolor{Deep}{#3}\hfill\makebox[2.4em][r]{\bfseries\pageref*{#1}}}\par}
\newcommand{\groupentry}[1]{\vspace{5pt}{\bfseries\color{Teal}\small #1}\par\nobreak}
\newcommand{\deqn}[1]{\[\adjustbox{max width=.98\linewidth}{$\displaystyle #1$}\]}
\newcommand{\entry}[2]{\par\begingroup\small\hangindent=2.6em\hangafter=1\phantomsection\label{ref#1}\makebox[2.6em][l]{\sffamily\bfseries\color{Deep}[#1]}#2\par\endgroup}
\newcommand{\capline}[1]{\par\nobreak{\small\color{Grey}#1\par}}
\newcommand{\inpaper}[2]{\hyperref[#1]{#2}}

\newenvironment{datatable}{\par\begingroup\fontsize{9.5}{11.55}\selectfont\setlength{\tabcolsep}{3.6pt}\setlength{\extrarowheight}{1.2pt}\renewcommand{\arraystretch}{1.15}\arrayrulecolor{Rule}\hbadness=10000\setlength{\LTpre}{5pt}\setlength{\LTpost}{4pt}}{\endgroup}
\providecommand{\square}{\mdlgwhtsquare}
\providecommand{\triangle}{\bigtriangleup}
\newfontfamily\ksr{IntervalsSerifKR-Regular.otf}[NFSSFamily=korSer,Ligatures=TeX,BoldFont={IntervalsSerifKR-Bold.otf},ItalicFont={IntervalsSerifKR-Regular.otf},BoldItalicFont={IntervalsSerifKR-Bold.otf}]
\newfontfamily\kss{IntervalsSansKR-Regular.otf}[NFSSFamily=korSan,Ligatures=TeX,BoldFont={IntervalsSansKR-Bold.otf}]
\newfontfamily\kmt{lmmono10-regular.otf}[NFSSFamily=korMon,Scale=1.04,BoldFont=lmmonolt10-bold.otf]
\begin{document}
\phantomsection\label{en:cover}
\markboth{Ordered formulas and experimental design}{}
\pdfbookmark[0]{English | Recovering divisor intervals from output-preserving changes}{title}
\vspace*{8mm}
{\sffamily\bfseries\fontsize{23}{26}\selectfont\color{Deep}Recovering divisor intervals from\\output-preserving changes\par}
\vspace{7pt}
{\sffamily\large Woo Chang Beom\hfill{\small\hyperref[ko:cover]{Korean version, p.~\pageref*{ko:cover}}}\par}
\vspace{12pt}
{\color{Teal}\hrule height 1.2pt}
\vspace{8pt}
{\sffamily\bfseries\color{Teal}Abstract\par}
Two parenthesizations of an expression involving multiplication and division can agree on all positive inputs and still use different divisors. For these inputs, the output $Q$ and the input product $\Pi$ determine the product $D$ of the direct divisors by $\Pi=QD^2$. Each variable occurs once in a fixed order. Given the operators and output exponents, we vary the inputs while preserving the output and observe one change bit per divisor. With at most $q$ adaptive rounds we can always recover all divisor intervals on up to $2+3^q$ inputs, and this bound is sharp. We form prefix products of the input multipliers raised to their output exponents. If at most $k$ rounds per response path may use more than two distinct prefix products, the sharp bound is $2+2^{q-k}3^k$ for $0\le k\le q$. A shared endpoint gives the upper bound. Solving subproblems in parallel attains it. For 21–29 inputs the worst case is three adaptive rounds. For pure division with alternating colors on the retained starts, we characterize when one round identifies the intervals crossing a cut. We recover the cut from the ascent sequence encoding the class, cut and coloring. Crossings among feasible intervals determine independence. Testing a proposed endpoint list takes at most two rounds. The smallest example requiring two has ten inputs. With only the parity of the change count, the worst case is within one round of the information bound for sufficiently long formulas. We also study quotient observations, consistency across expressions and exact outputs after adding one at each internal node.

\bigskip
{\sffamily\bfseries\color{Deep}From the output to the intervals\par}
Two computations can produce the same output for every admissible input. Even a complete table of input and output values may then fail to identify the divisor at a particular division sign. We ask what can be learned by holding the output fixed and observing which intermediate quantities change.

The central problem admits an exact answer for every round budget. Sections 1--4 reduce it to finding endpoints of noncrossing intervals. Sections 5--7 derive the sharp capacity and construct probes that attain it. Sections 8--9 examine the costs of testing a target and of recovering a whole list within a given class.

The remaining sections vary the observation. What survives if a single bit reports only the parity of all changes? What if one observes quotients, or has only a set of expressions to compare? When each internal operation adds one to its result, how much of the tree can a single rational number reveal? Section 21 returns to the same examples under these different observations.
\clearpage
\markboth{Contents}{}
\phantomsection\label{en:toc}\pdfbookmark[1]{Contents}{contents}
{\sffamily\bfseries\fontsize{19}{22}\selectfont\color{Deep}Contents\hfill{\normalfont\sffamily\small\hyperref[ko:toc]{Korean contents}}\par}
\begingroup
\sffamily\fontsize{10.3}{13.2}\selectfont
\setlength{\parskip}{2.2pt}
\groupentry{Recovery and experiment design}
\contentsentry{sec1}{1}{Do formulas with the same output divide by the same number?}
\contentsentry{sec2}{2}{Probing one position at a time while preserving the output}
\contentsentry{sec3}{3}{Only two boundary levels matter when several inputs change}
\contentsentry{sec4}{4}{Trees compatible with an endpoint list and the subformulas they share}
\contentsentry{sec5}{5}{How precise must the measurements be?}
\contentsentry{sec6}{6}{The limit imposed by a shared endpoint}
\contentsentry{sec7}{7}{Induction on the number of possible endpoint positions}
\contentsentry{sec8}{8}{Independent endpoints and probes for testing a hypothesis}
\contentsentry{sec9}{9}{Why can the same number of choices for a shared endpoint require an extra round?}
\groupentry{Other observations}
\contentsentry{sec10}{10}{Did an odd number of divisors change?}
\contentsentry{sec11}{11}{Candidate counts and the choice of queries}
\contentsentry{sec12}{12}{The one-bit information bound and the worst-case round count}
\contentsentry{sec13}{13}{Reading both dividend and divisor boundaries from the quotient}
\contentsentry{sec14}{14}{When the signs of the output exponents are unknown}
\groupentry{Grouping and exact output}
\contentsentry{sec15}{15}{What to record for a subformula test}
\contentsentry{sec16}{16}{Which divisors survive the comparison of six expressions?}
\contentsentry{sec17}{17}{When different endpoints yield the same value}
\contentsentry{sec18}{18}{Ordered formulas with 1 added after every operation}
\contentsentry{sec19}{19}{Input order and observations at two positions}
\contentsentry{sec20}{20}{Recovering the observation table from one integer input tuple}
\contentsentry{sec21}{21}{Returning to the three formulas}
\groupentry{Appendices}
\contentsentry{secA}{A}{Which classes determine the endpoints before probing?}
\contentsentry{secB}{B}{Conflicting requirements for separating endpoints at four starts}
\contentsentry{secC}{C}{Nearly equal splits and the last seven rounds}
\contentsentry{secD}{D}{Recovering both boundaries from quotient change bits}
\contentsentry{secE}{E}{How far does a grouping in a longer expression carry over?}
\contentsentry{secF}{F}{Two procedures for recovering the grouping from exact outputs}
\contentsentry{secG}{G}{Limits of fixed colorings and designs for 100 inputs}
\contentsentry{secH}{H}{When can we identify the crossing starts?}
\groupentry{Supporting material}
\contentsentry{secZ}{}{Research methods and verification}
\contentsentry{secZZ}{}{References}
\endgroup
\clearpage

\diheading{sec1}{§1 Do formulas with the same output divide by the same number?}{Section 1}{\textcolor{Teal}{1}\quad Do formulas with the same output divide by the same number?}

Eight pumps, divided equally between two sites, remove six tonnes of water at each site in six hours. Sixteen pumps, divided equally among four sites, remove the same six tonnes at each site in the same time.

We calculate the six tonnes per site in two ways. When we double both the number of pumps and the number of sites, the number by which we divide the six hours falls by half in one calculation and stays the same in the other. What do we divide the six hours by in each case?

\disub{sec1.1}{1.1 Time per tonne for the whole fleet and for one site}{1.1 Time per tonne for the whole fleet and for one site}

Suppose that one pump takes four hours to remove a tonne of water and that the amount removed in a given time is proportional to the number of pumps running simultaneously. Write $a$ for the running time, $b$ for the time per tonne for one pump, $c$ for the total number of pumps and $d$ for the number of sites. The whole fleet takes $b/c$ hours to remove one tonne. Dividing $a$ by this time gives the tonnage for all sites combined. Dividing again by $d$ gives the share for one site. Alternatively, we can first find the number $c/d$ of pumps at one site. The time per tonne at that site is then $b/(c/d)$, so a single division of $a$ by this time completes the calculation.

\deqn{\begin{aligned}
 L&=(a\div\underline{(b\div c)})\div d
   =\frac{a}{b/c}\cdot\frac1d=\frac{ac}{bd},\\
 R&=a\div\underline{(b\div(c\div d))}
   =\frac{a}{b/(c/d)}=\frac{ac}{bd}.
\end{aligned}}

The underlined expression is the divisor at the first $\div$ we encounter when reading from left to right. We perform this division second in $L$ and last in $R$.

\begin{datatable}
\begin{longtable}{@{}>{\RaggedRight\arraybackslash}p{161.08pt}>{\RaggedLeft\arraybackslash}p{141.98pt}>{\RaggedLeft\arraybackslash}p{141.98pt}@{}}
\toprule
\rowcolor{Pale} {\sffamily\bfseries\color{Deep}Quantity} & {\sffamily\bfseries\color{Deep}8 pumps, 2 sites} & {\sffamily\bfseries\color{Deep}16 pumps, 4 sites} \\
\midrule\endhead
Tonnes per site from $L$ & $(6\div\tfrac12)\div2=6$ tonnes & $(6\div\tfrac14)\div4=6$ tonnes \\
\addlinespace[1.5pt]
Tonnes per site from $R$ & $6\div1=6$ tonnes & $6\div1=6$ tonnes \\
\addlinespace[1.5pt]
First divisor in $L$, $b/c$ & 30 min/tonne & 15 min/tonne \\
\addlinespace[1.5pt]
First divisor in $R$, $b/(c/d)$ & 60 min/tonne & 60 min/tonne \\
\bottomrule
\end{longtable}
\end{datatable}

The time the whole fleet takes to remove a tonne falls from 30 to 15 minutes. Each site still has four pumps, so its time per tonne remains 60 minutes. We can thus distinguish the two calculations simply by observing {\bfseries\color{Deep}whether the first divisor changes}.

Would observing the output at more inputs help? Even if we take the four quantities to be independent real variables, $L,R$ are both defined precisely when $bcd\ne0$, and their values agree throughout this domain. For example, at $b=d=1$ and $c=0$ the simplified expression $ac/(bd)$ gives zero. Yet in $L$ we cannot evaluate $b/c$, and in $R$ the divisor $c/d=0$ makes division of $b$ impossible. Thus the two original formulas represent the same real partial function. Neither the output nor the domain reveals the difference between their first divisors.

\disub{sec1.2}{1.2 How many nested divisors contain a given input?}{1.2 How many nested divisors contain a given input?}

How many divisors contain $d$ in each calculation? To count them, consider an ordered formula that uses independent real inputs $x_1,\ldots,x_n$ once each, in this order, and combines adjacent subformulas by multiplication or division. The number $n$ of inputs is the {\bfseries\color{Deep}length} of the formula. We call a formula of length $n$ an {\bfseries\color{Deep}$n$-input formula}. A full parenthesization gives an ordered binary tree whose leaves are the inputs and whose internal vertices are the operations. Call the space between $x_i$ and $x_{i+1}$ gap $i$, and let $\Delta$ be the set of gaps occupied by divisions. For $i\in\Delta$, call the right child of the operation at that gap its {\bfseries\color{Deep}direct divisor} and write $D_i$ for its value. This divisor occupies consecutive positions, so for some $e_i$ its interval is

\deqn{I_i=[i+1,e_i],\qquad i<e_i\le n.}

The number of direct divisors containing $x_j$, namely $k_j=\#\{i\in\Delta:j\in I_i\}$, is the {\bfseries\color{Deep}depth} of that position. It counts the right branches taken at division nodes on the path from the root to the leaf.

{\bfseries\color{Deep}Proposition 1.1.} Partition the inputs by depth. Write $A_0$ for the product of the inputs at depth zero, $N_0$ for the product at odd depths and $P_0$ for the product at positive even depths. An empty product is one. The domain and output $Q$ of the original formula are given by

\deqn{\operatorname{dom}Q=\{x:N_0P_0\ne0\},\qquad
 Q(x)=\frac{A_0P_0}{N_0}=\prod_{j=1}^n x_j^{s_j},
 \qquad s_j=(-1)^{k_j}.}

{\bfseries\color{Deep}Proof.} Follow the path up from a leaf with value zero. As long as we pass through multiplications or enter divisions from the left, the value remains zero whenever defined. The first division we enter from the right requires division by zero. Thus a zero at any leaf of positive depth makes the original formula undefined. If all such leaves are nonzero, every direct divisor has only nonzero leaves, so we can evaluate the formula from the inside out. The exponent of each leaf starts at $+1$ and changes sign every time the path to the root enters a division from the right. $\square$

We can distinguish the three depth classes by varying a single input. Set all other inputs to one and try zero and two at that position.

\begin{datatable}
\begin{longtable}{@{}>{\RaggedRight\arraybackslash}p{155.68pt}>{\Centering\arraybackslash}p{144.68pt}>{\Centering\arraybackslash}p{144.68pt}@{}}
\toprule
\rowcolor{Pale} {\sffamily\bfseries\color{Deep}Depth} & {\sffamily\bfseries\color{Deep}Output at 0} & {\sffamily\bfseries\color{Deep}Output at 2} \\
\midrule\endhead
0 & $0$ & $2$ \\
\addlinespace[1.5pt]
Odd & Undefined & $1/2$ \\
\addlinespace[1.5pt]
Positive even & Undefined & $2$ \\
\bottomrule
\end{longtable}
\end{datatable}

The two tests identify the depth class at each position. Conversely, Proposition 1.1 recovers both the domain and the output from these classes. Two formulas on the same variables therefore represent the same real partial function if and only if the depth class of each variable agrees. On positive inputs it suffices for the depths to agree in parity. For example, $(a/b)c$ and $a/(b/c)$ both give $ac/b$ on positive inputs, but at $b=1,c=0$ only the former is defined. In the pump example, the only divisor containing $d$ in $L$ is $d$ itself. In $R$ there are three such divisors, $d$, $c/d$ and $b/(c/d)$. Depths 1 and 3 give the same results in both tests. Appendix A examines how this distinction survives in the fraction before cancellation.

\disub{sec1.3}{1.3 Products of outer divisors and of all divisors}{1.3 Products of outer divisors and of all divisors}

Call a direct divisor {\bfseries\color{Deep}outer} if no other direct divisor contains it. The product of the outer divisors is the {\bfseries\color{Deep}whole divisor} $D_{\mathrm{out}}$. In $L$ this product is $(b/c)d$, and in $R$ it is $b/(c/d)$. Either way, dividing $a$ by $bd/c$ gives the tonnage per site. This agreement holds on the original domain $bcd\ne0$. If we evaluate the two products separately at $b=c=1$ and $d=0$, then $(b/c)d$ is zero and $b/(c/d)$ is undefined. Both original formulas are undefined at this input.

For a general formula, start at the root. At a multiplication descend to both children. At a division record the entire right child and descend only to the left. The recorded subformulas are precisely the outer divisors, and the leaves we reach have depth zero. Thus the outer divisors are disjoint and cover every leaf of positive depth. Within each outer divisor the depths of its leaves decrease by one, giving

\deqn{D_{\mathrm{out}}=\frac{N_0}{P_0},\qquad Q=\frac{A_0}{D_{\mathrm{out}}}.}

Among functions independent of the inputs at depth zero, the whole divisor is uniquely determined by $Q=A_0/D_{\mathrm{out}}$ on the original domain. Indeed, hold the other inputs fixed and set all inputs at depth zero to one. This gives $Q=1/D_{\mathrm{out}}$, which determines the whole divisor even if initially $A_0=Q=0$.

With no divisions we have $D_{\mathrm{out}}=1$. With a single outer divisor, that divisor is $D_{\mathrm{out}}$. If there are two or more, then for any direct divisor we choose there is an outer divisor disjoint from it. Doubling one input in the latter leaves the chosen divisor unchanged and doubles or halves $D_{\mathrm{out}}$. Thus no single operation divides by $D_{\mathrm{out}}$ for every positive input.

Can we distinguish the calculations by including the inner divisors in the product, each exactly once? For the pump formulas the products of all direct divisors are

\deqn{\frac bc\cdot c\cdot d=bd,\qquad
 \frac{b}{c/d}\cdot\frac cd\cdot d=bd.}

The two direct divisors containing $c$ give it exponents $-1$ and $+1$, so it cancels in their product. Adding the exponents of $d$ in the three divisors gives a sum of $0+0+1$ in $L$ and $1-1+1$ in $R$, leaving one factor of $d$ in either product.

{\bfseries\color{Deep}Theorem 1.2.} Let $\Pi=\prod_{j=1}^n x_j$ be the product of all inputs and $D=\prod_{i\in\Delta}D_i$ the product of all direct divisors. For every real input at which the original formula is defined,

\deqn{D=N_0,\qquad \Pi=QD^2.}

{\bfseries\color{Deep}Proof.} The divisors containing a given leaf are nested. In the innermost such divisor the exponent of the leaf is $+1$. Otherwise the leaf would already lie on the right of a division within that divisor and hence belong to a still smaller divisor. The exponent changes sign at each step out to the next divisor. Thus the exponent contributed by the leaf to $D$ is the sum of the first $k_j$ terms of $1-1+1-\cdots$. This is one at odd depth and zero at even depth. A leaf of depth zero never enters the product. Hence $D=N_0$. Combining $\Pi=A_0P_0N_0$ with Proposition 1.1 gives $QD^2=A_0P_0N_0$. The argument requires no division by $Q$, so the identity also holds when $A_0=0$. $\square$

On positive inputs, $D=\sqrt{\Pi/Q}$. In particular, consider two calculations on the same positive inputs, each with a single division. If their respective direct divisors and outputs are $D^{(1)},Q^{(1)}$ and $D^{(2)},Q^{(2)}$, then

\deqn{\frac{D^{(1)}}{D^{(2)}}=\sqrt{\frac{Q^{(2)}}{Q^{(1)}}}.}

In \inpaper{sec17}{§17} we use this ratio to compare two groupings. With several divisions, the individual divisors can vary even when their product is known. In the pump example we could tell which divisors changed while keeping the final tonnage per site fixed. Can we use the same idea to find all the divisors containing a given input?

\diheading{sec2}{§2 Probing one position at a time while preserving the output}{Section 2}{\textcolor{Teal}{2}\quad Probing one position at a time while preserving the output}

\disub{sec2.1}{2.1 What we know before the first probe}{2.1 What we know before the first probe}

We use only positive inputs for output-preserving probes. The parenthesization stays fixed across evaluations, and the observer knows the input order and the operator at each gap. We seek the interval $I_i$ occupied by the right child of each division. Since its first position is $i+1$, it suffices to recover the {\bfseries\color{Deep}endpoint list $(e_i)_{i\in\Delta}$}.

Even the full endpoint list leaves $(ab)/c$ and $a(b/c)$ indistinguishable. Both divide by $c$ at gap 2, but the dividends are $ab$ and $b$, respectively.

Before probing, we observe the output to determine the sign $s_j$ of each exponent. The output may vary at this stage. Doubling an input reveals the sign, $+1$ if the output doubles and $-1$ if it halves. If we can read an exact rational output, we can instead substitute distinct primes all at once. Each prime has exponent $+1$ or $-1$, so the primes in the numerator of the reduced fraction have positive exponents and those in the denominator have negative exponents. Evaluating the two formulas $L,R$ at $(2,3,5,7)$ gives $10/21$ and hence $(+,-,+,-)$. We call the signs of the exponents in input order the {\bfseries\color{Deep}output sign sequence}.

Formulas with the same multiplication and division positions and the same output sign sequence form a {\bfseries\color{Deep}class}. Once the operator sequence is fixed, the output sign sequence determines the class, which we then also call a {\bfseries\color{Deep}sign class}. Formulas in a class agree in output on every positive input.

On positive inputs, taking the logarithm to base $e$, denoted by $\log_e$, turns division into subtraction. Under this transformation the equality of $L,R$ becomes an identity between parenthesizations of subtraction studied by Lehtonen and Waldhauser [\inpaper{ref9}{9}]. In the problem of learning from outputs the function computed by a read-once formula [\inpaper{ref1}{1}], $L,R$ give a single answer. Other experiments assign values inside a circuit and observe the output [\inpaper{ref2}{2}]. Here we assign values to leaves and observe the right operand of each division while keeping the output fixed.

If the preliminary measurement on distinct prime inputs also revealed the exact divisors, we could read off each interval by collecting the primes in the numerator and denominator of the corresponding divisor. In our model the device takes a positive baseline input $x$ and stores each $D_i(x)$ internally without revealing its value. In one {\bfseries\color{Deep}output-preserving probe} we choose positive multipliers satisfying the following condition, supply $x'$ and receive the responses of all divisions simultaneously.

\deqn{x'_j=\lambda_jx_j,\qquad
 \frac{Q(x')}{Q(x)}=\prod_{j=1}^n\lambda_j^{s_j}=1.}

The response at each gap $i\in\Delta$ is the change bit $[D_i(x')\ne D_i(x)]$ relative to the baseline. Brackets denote one if the enclosed statement is true and zero otherwise. We list the bits in increasing order of gap number. Every round uses the same reference values stored at the outset.

In \inpaper{sec5.1}{§5.1} we also consider observations of the ratios themselves. Even with complete freedom to choose the multipliers, a device that detects only changes returns one bit per divisor. An adaptive strategy chooses each new input in light of previous responses. A fixed design specifies all inputs in advance. In both settings comparisons are exact and strategies make identical choices on identical records. We count only the output-preserving probes made after the signs have been determined and the baseline values stored. In \inpaper{sec14}{§14} we treat the case in which the signs are unknown in advance.

\disub{sec2.2}{2.2 The first input lies in no divisor}{2.2 The first input lies in no divisor}

Doubling one input changes every divisor containing it. If we adjust a second input to restore the output, the two changes may cancel inside a divisor. The first input lies in no divisor, so we can safely use it to restore the output.

{\bfseries\color{Deep}Theorem 2.1.} For $j>1$, double $x_j$ and multiply $x_1$ by $2^{-s_j}$. Leave all other inputs unchanged. This preserves the output, and the response at gap $i$ is $[i<j\le e_i]$.

{\bfseries\color{Deep}Proof.} Since $k_1=0$, we have $s_1=1$. The two factors multiplying the output are $2^{s_j}$ and $2^{-s_j}$. No direct divisor contains $x_1$. If it contains $x_j$, the exponent of this input is $+1$ or $-1$, so the divisor doubles or halves. Otherwise all inputs to the divisor remain unchanged. $\square$

Run this probe for $j=2,\ldots,n$. For each division the rightmost position at which it reports one is the endpoint of its divisor. Two different endpoint lists therefore give different responses at some position. In \inpaper{sec3}{§3} we show that within a class, identical endpoint lists give identical responses to every output-preserving probe.

In the pump example, doubling $c$ and halving $a$ makes the two formulas $L,R$ report $110$. Return to the baseline and double both $d$ and $a$. Now $L$ reports $001$ and $R$ reports $111$. The first probe tells us that the first two divisors both extend as far as $c$. The second distinguishes the two formulas by whether both divisors extend to $d$.

\disub{sec2.3}{2.3 Three formulas on the same five inputs}{2.3 Three formulas on the same five inputs}

Replace $(a,b,c,d)$ with $(ab,c,d,e)$ in the pump formulas, in the indicated order. This turns $L$ into $A$ and $R$ into $C$. In $A$, applying the first written division to $b$ alone and multiplying the quotient by $a$ gives $B$.

\deqn{A=\frac{(ab)/(c/d)}{e},\qquad
 B=\frac{a\bigl(b/(c/d)\bigr)}{e},\qquad
 C=\frac{ab}{c/(d/e)}.}

All three formulas are parenthesizations of $a\times b\div c\div d\div e$. The output is $abd/(ce)$ and the signs are $(+,+,-,+,-)$. The divisions occupy gaps $2,3,4$, so we read the three response bits in that order. Each time we return to the baseline, double one of the last four inputs and choose the multiplier of $a$ accordingly.

\begin{datatable}
\begin{longtable}{@{}>{\Centering\arraybackslash}p{125.60pt}>{\Centering\arraybackslash}p{129.09pt}>{\Centering\arraybackslash}p{58.65pt}>{\Centering\arraybackslash}p{58.65pt}>{\Centering\arraybackslash}p{58.65pt}@{}}
\toprule
\rowcolor{Pale} {\sffamily\bfseries\color{Deep}Input doubled} & {\sffamily\bfseries\color{Deep}Multiplier of $a$} & {\sffamily\bfseries\color{Deep}$A$} & {\sffamily\bfseries\color{Deep}$B$} & {\sffamily\bfseries\color{Deep}$C$} \\
\midrule\endhead
$b$ & $1/2$ & $000$ & $000$ & $000$ \\
\addlinespace[1.5pt]
$c$ & $2$ & $100$ & $100$ & $100$ \\
\addlinespace[1.5pt]
$d$ & $1/2$ & $110$ & $110$ & $110$ \\
\addlinespace[1.5pt]
$e$ & $2$ & $001$ & $001$ & $111$ \\
\bottomrule
\end{longtable}
\end{datatable}

When we change $d$, the first two divisors change in all three formulas. When we change $e$, only in $C$ do both divisors change again. Thus the first two divisors in $A,B$ end at $d$, while in $C$ they extend to $e$. Now double $d,e$ together. If a divisor contains both inputs, will the two changes reinforce each other or cancel?

\diheading{sec3}{§3 Only two boundary levels matter when several inputs change}{Section 3}{\textcolor{Teal}{3}\quad Only two boundary levels matter when several inputs change}

\disub{sec3.1}{3.1 When two changes cancel within a divisor}{3.1 When two changes cancel within a divisor}

Move from the baseline $(2,4,2,2,2)$ to $(4,2,2,4,4)$. The product of $a,b$ stays at 8 and $d/e$ stays at 1. Thus all three formulas have output 4 before and after the change. The table gives the factor by which each divisor changes, alongside the change bits.

\begin{datatable}
\begin{longtable}{@{}>{\Centering\arraybackslash}p{69.76pt}>{\RaggedRight\arraybackslash}p{110.98pt}>{\Centering\arraybackslash}p{94.79pt}>{\Centering\arraybackslash}p{78.47pt}>{\Centering\arraybackslash}p{76.65pt}@{}}
\toprule
\rowcolor{Pale} {\sffamily\bfseries\color{Deep}Formula} & {\sffamily\bfseries\color{Deep}$D_2,D_3,D_4$} & {\sffamily\bfseries\color{Deep}Endpoint list} & {\sffamily\bfseries\color{Deep}Ratios} & {\sffamily\bfseries\color{Deep}Response} \\
\midrule\endhead
$A$ & $c/d,\ d,\ e$ & $(4,4,5)$ & $(1/2,2,2)$ & $111$ \\
\addlinespace[1.5pt]
$B$ & $c/d,\ d,\ e$ & $(4,4,5)$ & $(1/2,2,2)$ & $111$ \\
\addlinespace[1.5pt]
$C$ & $c/(d/e),\ d/e,\ e$ & $(5,5,5)$ & $(1,1,2)$ & $001$ \\
\bottomrule
\end{longtable}
\end{datatable}

In $C$ the first divisor stays fixed because it contains both changed inputs $d,e$ and the changes cancel in $d/e$. Can we calculate this cancellation without knowing which inputs lie on the right of which divisions?

\disub{sec3.2}{3.2 Reading changes within an interval from prefix levels}{3.2 Reading changes within an interval from prefix levels}

{\bfseries\color{Deep}Lemma 3.1.} In the divisor at gap $i\in\Delta$, the exponent of $x_j$ is $s_{i+1}s_j$ for $i<j\le e_i$ and zero otherwise. Thus

\deqn{D_i(x)=\prod_{j=i+1}^{e_i}x_j^{s_{i+1}s_j}.}

{\bfseries\color{Deep}Proof.} Within this subformula the leftmost leaf $x_{i+1}$ lies on the right of no division, so its exponent is $+1$. Going from the root of the subformula to the root of the full formula changes the signs of all its leaves in the same way. Since the first leaf has output exponent $s_{i+1}$, the common factor is $s_{i+1}$. Multiplying $s_j$ by this factor again recovers the exponent within the divisor. $\square$

Define the {\bfseries\color{Deep}prefix level} $B_j$ to be the factor by which the changes in the first $j$ inputs multiply the output.

\deqn{B_0=1,\qquad B_j=\prod_{t=1}^j\lambda_t^{s_t},\qquad B_n=1.}

The last equality expresses preservation of the output. We always give a prefix level a position subscript to distinguish it from the formula $B$.

{\bfseries\color{Deep}Theorem 3.2.} In one output-preserving probe, the ratio $\rho_i$ and change bit $b_i$ for each divisor are given by

\deqn{\rho_i=\frac{D_i(x')}{D_i(x)}
       =\left(\frac{B_{e_i}}{B_i}\right)^{s_{i+1}},
 \qquad b_i=[B_i\ne B_{e_i}].}

Conversely, every positive sequence with $B_0=B_n=1$ can be realized as a sequence of prefix levels.

{\bfseries\color{Deep}Proof.} By Lemma 3.1 the ratio of the new divisor to the old is the product of $\lambda_j^{s_j}$ over the interval, raised to the power $s_{i+1}$. Canceling the factors preceding the interval gives $B_{e_i}/B_i$ for the product. Taking a reciprocal preserves equality to one. Conversely, set

\deqn{\lambda_j=(B_j/B_{j-1})^{s_j}.}

Then $\lambda_j^{s_j}=B_j/B_{j-1}$, so multiplying from the left recovers the prescribed prefix levels. $\square$

In the preceding probe the input multipliers are $(2,1/2,1,2,2)$ and the prefix levels are $(2,1,1,2,1)$. The level $B_2$ immediately before the first divisor is 1. In $A,B$ we compare it with $B_4=2$, but in $C$ we compare it with $B_5=1$, so the first bit differs. We can now answer the question in \inpaper{sec2}{§2}. {\bfseries\color{Deep}Two formulas in the same class give identical responses to every output-preserving probe if and only if their endpoint lists agree.} Sufficiency follows from Theorem 3.2 and necessity from Theorem 2.1.

\disub{sec3.3}{3.3 Coloring the endpoints}{3.3 Coloring the endpoints}

Assign positions the same color exactly when they have the same prefix level. The bit at gap $i$ tells us whether positions $i$ and $e_i$ have different colors. Conversely, for arbitrary integer color labels $u_1,\ldots,u_n$, setting $B_j=2^{u_j-u_n}$ makes the final level one and gives comparison bits $[u_i\ne u_{e_i}]$. The number of colors is the number of distinct prefix levels. The multipliers $\lambda_j$ applied directly to the inputs depend on two neighboring levels, so the number of distinct multipliers can differ.

For example, choose a single position $h<n$, set $B_h=t\ne1$ and leave every other level at one. For $t>0$ we need only multiply $x_h$ by $t^{s_h}$ and $x_{h+1}$ by $t^{-s_{h+1}}$. The response at gap $i\in\Delta$ is one if and only if $i=h$ or $e_i=h$. If there is a division at $h$, discard its response. The remaining ones identify every divisor ending there. Doubling $c,d$ together in the pump example is the case $h=3$, $t=2$. The prefix levels are $(1,1,2,1)$, and $L$ reports $111$ while $R$ reports $001$. The third bit is one in both formulas. From the first two bits we see that two divisors end at $c$ in the first formula and none in the second.

{\bfseries\color{Deep}The same response in other observation models.} Labeling the two colors 0 and 1 gives the response $u_i\oplus u_{e_i}$. In the network model of Rosenkrantz et al. [\inpaper{ref16}{16}], let a signal travel from $e_i$ to $i$ and let $i$ output the exclusive OR of that signal and its own color. A single observation then gives the same response.

With any number of colors we can also read the indices of violated constraints as in Arad et al. [\inpaper{ref17}{17}, §3]. Set $y_{i,c}=1$ if position $i$ receives color $c$ and zero otherwise. For each division and color include the clause $(\neg y_{i,c}\lor\neg y_{e_i,c})$. This clause is false precisely when both positions have color $c$. Thus the list of violations contains one entry $(i,u_i)$ for each $i$ with response zero. Each position can receive only one color. Recoloring a position may simultaneously affect the response of the divisor starting there and those of the divisors ending there. In \inpaper{sec6}{§§6}–7 we determine how many rounds are needed to recover every $e_i$ under this restriction.

\disub{sec3.4}{3.4 A known product even when individual responses differ}{3.4 A known product even when individual responses differ}

Evaluate a fixed parenthesization at two positive inputs $x,x'$. Even if the outputs differ, the identities $D=N_0$ and $\Pi=QD^2$ of Theorem 1.2 give

\deqn{\prod_{i\in\Delta}\rho_i
 =\frac{N_0(x')}{N_0(x)}
 =\prod_{j:s_j=-1}\lambda_j
 =\sqrt{\frac{\Pi(x')}{\Pi(x)}\,\frac{Q(x)}{Q(x')}}.}

For example, doubling only $b$ in the pump formulas doubles the input product and halves the output, so the product of the ratios is $\sqrt{2\cdot 2}=2$.

In an output-preserving probe only the ratio of the input products remains under the square root. For the three formulas in \inpaper{sec3.1}{§3.1} this ratio is 4, so the divisor ratios have product 2 in all three cases. If we also preserve the input product, the divisor ratios have product 1. In that case a single divisor cannot change alone, and if exactly two change, their ratios are reciprocals. In every case the sign sequence and input multipliers determine the product of the ratios in advance. This product cannot distinguish candidates in a class. Could the parity of the number of changed divisors distinguish some of them? We return to this question in \inpaper{sec10}{§§10}–12.

The probe in \inpaper{sec3.1}{§3.1} singled out $C$. In the remaining pair $A,B$ the three divisors agree term by term, yet the left operand of the first written division in $A$ is $ab$ and in $B$ it is only $b$. Once we know the entire endpoint list, which intervals must form subformulas?

\diheading{sec4}{§4 Trees compatible with an endpoint list and the subformulas they share}{Section 4}{\textcolor{Teal}{4}\quad Trees compatible with an endpoint list and the subformulas they share}

\disub{sec4.1}{4.1 The last divisor opened closes first}{4.1 The last divisor opened closes first}

Arrange positions $1,\ldots,n$ from left to right and draw an edge from each $i\in\Delta$ to $e_i$. The divisor represented by $i\to e_i$ starts immediately after $i$. Two edges $i\to j$ and $j\to h$ meet at $j$, but the intervals they represent are disjoint. On the other hand, if $j\in\Delta$ and $i<j<e_i$, the division at gap $j$ lies inside the first divisor, so $e_j\le e_i$. Thus a crossing $i<j<e_i<e_j$ is impossible.

Record the endpoint of the right child at each multiplication as well, giving the {\bfseries\color{Deep}full list} $(f_1,\ldots,f_{n-1})$. For $i\in\Delta$ we have $f_i=e_i$.

{\bfseries\color{Deep}Lemma 4.1.} A full list represents a binary tree if and only if

\deqn{i<f_i\le n,\qquad i<j<f_i\ \Longrightarrow\ f_j\le f_i.}

Each list satisfying these conditions represents exactly one tree.

{\bfseries\color{Deep}Proof.} Necessity follows because every gap between two leaves of a right child belongs to that child. Conversely, if there are at least two leaves, then $f_{n-1}=n$, so among the indices with $f_h=n$ take the least one, $h$. For $i<h$, the inequalities $h<f_i<n$ would imply $f_h\le f_i$, a contradiction, and $f_i=n$ would contradict the minimality of $h$. Hence for $i<h$ we have $f_i\le h$. Recursively construct the trees on $[1,h]$ and $[h+1,n]$ and combine them using the operation at gap $h$. Stop at a single leaf. In any such tree the right child of the root ends at $n$, and no endpoint in its left subtree can extend beyond the root gap. Thus the choice of $h$ uniquely determines the root gap at every step. $\square$

The edges of the full list form another tree rooted at $n$. From any $i<n$, following the edges to successively larger labels necessarily leads to $n$. To see why the labels of each subtree are consecutive, in the preceding construction attach the root $h$ of the left tree as the first child of the root $n$ of the right tree. The postorder traversal, visiting the children from left to right and then their parent, reads $1,\ldots,n$. The vertices of this tree correspond to input positions in the original formula.

\disub{sec4.2}{4.2 Output signs determine arrival parity}{4.2 Output signs determine arrival parity}

Return to the edges of the actual divisors. Let $c_j$ count the edges arriving at position $j$, and let $d_j=[j\in\Delta]$ count those leaving it. After reading $j$, close the divisors that end there, then open a new divisor if the next gap is a division. Closing an earlier divisor strictly before a later one that is still open would create a crossing. Thus the number of closures suffices to assign endpoints by popping the open starts from the top of a stack. Use the same order when several divisors close at once.

\deqn{k_1=0,\qquad k_{j+1}=k_j-c_j+d_j\quad(j<n),\qquad c_n=k_n.}

Hence $k_j=\sum_{i<j}(d_i-c_i)$. For pure division, the number of children in the ordered tree is exactly $c_j$ at each position. Reflect the binary tree from left to right and read the postorder of the ordered tree in reverse. For the new labels $0\le i<n$, write $\delta_i=k_{n-i}$ for the left depth and $b_i=c_{n-i}$ for the number of children. In this paragraph $b_i$ denotes a child count. Since the total number of children is $n-1$,

\deqn{\delta_i=n-i-1-\sum_{j<n-i} c_j
        =\sum_{h=0}^i b_h-i.}

With this indexing we obtain the left-depth and child-count sequences of Hein and Huang [\inpaper{ref13}{13}, Propositions 2.6, 2.10–2.11]. Thus in pure division, grouping the trees by their sign sequence before any probes gives precisely the equivalence classes for $k=2$ in that paper. For each $i$, probes further restrict the possible parents $e_i$. We find the surviving endpoints in \inpaper{sec8.8}{§8.8}. First we examine what the signs reveal when multiplication is also present.

Conversely, for $j<n$ choose integers satisfying $0\le c_j\le k_j$ according to the depth recurrence and set $c_n=k_n$ at the end. The stack never runs out of starts. The resulting edges do not cross, and adding $i\to i+1$ at each missing multiplication gap creates no crossing. Lemma 4.1 now gives a parenthesization.

Write $p_j=c_j\bmod 2$. Then

\deqn{s_{j+1}=s_j(-1)^{d_j-p_j}\quad(j<n),\qquad p_n=[s_n=-1].}

Thus the operators and signs determine every $p_j$. In pure division, for $j<n$ we have $p_j=[s_j=s_{j+1}]$. The arrival counts for the pump formula $L$ are $(0,0,2,1)$, and for $R$ they are $(0,0,0,3)$. The parities read from the signs are $(0,0,0,1)$ in both cases. When $n\ge2$, only the first edge can arrive at position two, so $c_2=p_2$. Position three is the first at which the even counts zero and two can both occur.

\disub{sec4.3}{4.3 Adding virtual edges at multiplications}{4.3 Adding virtual edges at multiplications}

Call the edge $i\to i+1$ added at multiplication gap $i$ a {\bfseries\color{Deep}virtual edge}. Reading every operator in the completed list as a division leaves all actual divisor intervals intact and gives each new divisor just one leaf. The new signs therefore satisfy $\widetilde s_1=s_1$ and, for $j>1$,

\deqn{\widetilde s_j=s_j(-1)^{1-d_{j-1}}.}

The tree from Lemma 4.1 need not retain the original grouping of the multiplications.

{\bfseries\color{Deep}Corollary 4.2.} A change-bit strategy for recovering endpoints in pure division works for mixed formulas with the same number of probes and the same number of colors.

{\bfseries\color{Deep}Proof.} Take the coloring prescribed by the pure-division strategy for $\widetilde s$. Use the original signs $s$ to convert this coloring into actual input multipliers. By Theorem 3.2 the bits on the actual edges coincide in the two settings. We can supply the bits on the virtual edges in advance by comparing neighboring colors. This gives the pure-division strategy all the responses needed to choose its next input. Deleting the virtual edges at the end leaves exactly the actual endpoints. $\square$

For example, in $a/(bc)$ the prefix levels $(1,2,1)$ require the input multipliers $(1,1/2,2)$. In $a/(b/c)$, obtained by adding a virtual edge, the same levels require $(1,1/2,1/2)$. The first divisor stays fixed in both cases. Virtual edges serve only to design probes and are excluded from the divisor product of \inpaper{sec1}{§1}.

\disub{sec4.4}{4.4 The interval between two representative trees}{4.4 The interval between two representative trees}

Suppose we have recovered an endpoint list in a given class. How far can a right child at a multiplication extend? In the lower representative, each such child ends after one leaf. In the upper representative, it extends to the endpoint of the innermost divisor containing that multiplication, or to the last leaf if there is no enclosing divisor. Write $f^-,f^+$ for the two full lists. At divisions $f_i^-=f_i^+=e_i$, and at multiplications

\deqn{f_i^-=i+1,\qquad
 f_i^+=\min\bigl(\{e_j:j\in\Delta,\ j<i<e_j\}\cup\{n\}\bigr).}

{\bfseries\color{Deep}Theorem 4.3.} Fix the input order and operators, and suppose at least one tree realizes the given divisor list. The compatible trees form the interval between $f^-$ and $f^+$ in the Tamari order. A leaf interval $[u,v]$ forms a subformula in every compatible tree if and only if it does so in both representatives.

{\bfseries\color{Deep}Proof.} The single-leaf right children in the lower list cannot cross any other interval. In the upper list suppose $i<j<f_i^+$. If $f_i^+<n$, the actual divisor determining that endpoint also contains gap $j$. Thus whether $j$ is a multiplication or a division, $f_j^+\le f_i^+$. If $f_i^+=n$, the inequality is automatic. Both lists satisfy Lemma 4.1. Every compatible list satisfies $f_i^-\le f_i\le f_i^+$, and conversely every valid list between these bounds preserves all division endpoints. In the Tamari order [\inpaper{ref5}{5}, \inpaper{ref7}{7}], which compares right bracketing functions coordinatewise, this set is precisely an interval. The function $E$ of [\inpaper{ref5}{5}], where leaf indices start at zero, is related to our indexing by $f_i=E(i)+1$. For example, at the first gap of the pump formulas $L,R$, the respective values of $E(1)$ are 2 and 3, so our endpoints $e_1$ are 3 and 4.

In a given tree, $[u,v]$ forms a subformula exactly when both of the following conditions hold.

\deqn{\bigl(u=1\ \text{or}\ f_{u-1}\ge v\bigr),
 \qquad f_i\le v\quad(u\le i<v).}

Indeed, if $u>1$, any subformula beginning at $u$ lies within the right child at gap $u-1$, and all operations inside the subformula must end by $v$. Conversely, by the first condition we may start with the whole tree if $u=1$ and otherwise with the right child at gap $u-1$. If the current tree extends beyond $v$, the second condition puts its root gap at or beyond $v$. Descending to the left child retains the first position $u$ and strictly decreases the endpoint while keeping it at least $v$. Repeating this step gives exactly $[u,v]$. If the lower representative satisfies the first condition and the upper representative the second, then every tree in between satisfies both. $\square$

\disub{sec4.5}{4.5 Can an interval occur in at least one compatible tree?}{4.5 Can an interval occur in at least one compatible tree?}

An interval that forms a subformula in just one representative already exhibits both possibilities in those two trees. What about an interval missing from both? For example, on four leaves with only multiplications the two representatives are $((ab)c)d$ and $a(b(cd))$. Neither contains $bc$ as a subformula, yet it occurs in $(a(bc))d$.

{\bfseries\color{Deep}Proposition 4.4.} At least one compatible tree has $[u,v]$ as a subformula if and only if no actual division $i$ satisfies either of the following conditions.

\begin{datatable}
\begin{longtable}{@{}>{\RaggedRight\arraybackslash}p{141.81pt}>{\RaggedRight\arraybackslash}p{310.43pt}@{}}
\toprule
\rowcolor{Pale} {\sffamily\bfseries\color{Deep}Forbidden configuration} & {\sffamily\bfseries\color{Deep}Obstruction} \\
\midrule\endhead
$i<u\le e_i<v$ & The divisor containing $u$ ends before $v$. \\
\addlinespace[1.5pt]
$u\le i<v<e_i$ & The right child of an internal operation extends beyond $v$. \\
\bottomrule
\end{longtable}
\end{datatable}

{\bfseries\color{Deep}Proof.} In the first case a subformula beginning at $u$ excludes gap $i$ and must therefore stay within its right child. In the second case an operation cannot be completed within the subformula. Conversely, suppose neither case occurs and start from the lower representative. If $u=1$ or gap $u-1$ is a division, both conditions of Theorem 4.3 already hold. If gap $u-1$ is a multiplication, extend only its endpoint to $v$. The first forbidden configuration rules out a crossing of the new edge with an outer division edge, and the second rules out a crossing with an inner division edge. All remaining multiplications have single-leaf right children and cannot cross the new edge. The modified list is therefore valid and satisfies both conditions. $\square$

\Needspace{195pt}\par\noindent\makebox[\linewidth][c]{\includegraphics[width=.93\linewidth]{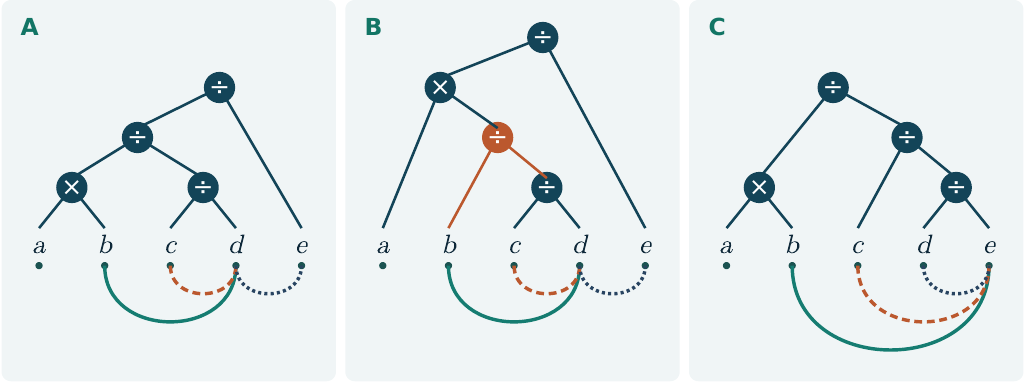}}\par

\capline{Figure 4.1. The arcs below the leaves join starts 2 (solid), 3 (long dashes) and 4 (short dashes) to their divisor endpoints. Only in the middle tree does the orange node group the three leaves $b,c,d$.}

Read the three trees in the same order. The first column shows the parenthesization of each tree, the second the full endpoint list including multiplications. The last column tracks the same three leaves $b,c,d$.

\begin{datatable}
\begin{longtable}{@{}>{\RaggedRight\arraybackslash}p{124.54pt}>{\Centering\arraybackslash}p{75.13pt}>{\RaggedRight\arraybackslash}p{134.30pt}>{\RaggedRight\arraybackslash}p{103.86pt}@{}}
\toprule
\rowcolor{Pale} {\sffamily\bfseries\color{Deep}Tree} & {\sffamily\bfseries\color{Deep}$f$} & {\sffamily\bfseries\color{Deep}Actual divisor edges} & {\sffamily\bfseries\color{Deep}$[2,4]$} \\
\midrule\endhead
$A=((ab)/(c/d))/e$ & $(2,4,4,5)$ & $2\to4,\ 3\to4,\ 4\to5$ & No subformula \\
\addlinespace[1.5pt]
$B=(a(b/(c/d)))/e$ & $(4,4,4,5)$ & $2\to4,\ 3\to4,\ 4\to5$ & $b/(c/d)$ \\
\addlinespace[1.5pt]
$C=(ab)/(c/(d/e))$ & $(2,5,5,5)$ & $2\to5,\ 3\to5,\ 4\to5$ & No subformula \\
\bottomrule
\end{longtable}
\end{datatable}

For the divisor list shared by $A,B$, the lower representative is $A$ and the upper representative is $a((b/(c/d))/e)$. The tree $B$ lies between them. For this list $[3,4]$ is mandatory because it is a direct divisor, while $[2,4]$ is optional. Grouping $[4,5]$ would give $2<4\le4<5$, the first forbidden configuration. For the list of $C$, grouping $[2,4]$ would give $2\le2<4<5$, the second forbidden configuration. In \inpaper{sec15}{§15} we examine the role of this distinction when we isolate an interval and evaluate it again using the same operators.

\disub{sec4.6}{4.6 Cost of constructing the two trees from a list}{4.6 Cost of constructing the two trees from a list}

Given the endpoint list, we need not enumerate the possible parenthesizations. First check that for every $i\in\Delta$ we have $i<e_i\le n$. Count the actual divisors ending at each position in one pass. Then scan from left to right, popping that many entries from the stack at each position and pushing a new edge if the gap there is a division. Checking each popped endpoint against the current position also detects crossings. At a multiplication gap the endpoint of the divisor left on top after the pops gives $f_i^+$, or we take $n$ if the stack is empty. The endpoint in the lower representative is immediate.

To build a tree from a full list, keep the subformula read so far. At gap $i$ push the root of the left subformula, the operator and $f_i$ onto a stack, then start a new subformula at the next leaf. Before proceeding to the next gap, pop all entries ending at the current leaf, starting from the top, and combine each with the current right subformula. Each gap requires one push and one pop, so constructing both representatives takes $O(n)$ time and space. To decide whether an interval must form a subformula, apply Theorem 4.3 to the two lists. Scan the gaps inside the interval and check the endpoint at the preceding gap if there is one. To test whether the interval is possible as well, scan the actual edges once more using Proposition 4.4. The total decision time is $O(n)$.

These costs apply once the endpoint list is known. How many probes does it take to obtain the list? We consider first the case in which we can read the divisor ratios of Theorem 3.2 and then the case in which we can only tell whether each divisor changed.

\diheading{sec5}{§5 How precise must the measurements be?}{Section 5}{\textcolor{Teal}{5}\quad How precise must the measurements be?}

Change the inputs while preserving the output. An exact reading of the factor by which each divisor changes reveals every endpoint in one round. Can we still recover the endpoints if we record only whether each divisor changed?

\disub{sec5.1}{5.1 Equality of prefix levels}{5.1 Equality of prefix levels}

In \inpaper{sec4.1}{§4.1} we represented each divisor endpoint by an edge $i\to e_i$. Lemma 4.1 rules out crossings $i<j<e_i<e_j$. In \inpaper{sec5}{§§5}–8 we use $c_j$ for the color of the prefix level $B_j$. We use separate notation here for the arrival count that carried the same symbol in \inpaper{sec4}{§4}. The divisor ratio and the response are given respectively by

\deqn{\rho_i=(B_{e_i}/B_i)^{s_{i+1}},\qquad b_i=[c_i\ne c_{e_i}].}

To realize any integer coloring by actual multipliers, first set $B_0=1$ and then use

\deqn{B_j=2^{c_j-c_n},\qquad \lambda_j=(B_j/B_{j-1})^{s_j}\quad(1\le j\le n).}

{\bfseries\color{Deep}Reading exact divisor ratios.} Set $B_j=2^{j-n}$ for $1\le j\le n$ and take $B_0=1$. If the ratio observed at $i$ is $\rho_i$, then \deqn{e_i=i+s_{i+1}\log_2\rho_i.} This single round recovers all endpoints but requires scaling the first input by $2^{1-n}$. To keep the input changes small, we can instead set $B_j=(2n-j)/n$. For $1\le j\le n$ these values are distinct and satisfy $1\le B_j<2$, so the input multipliers are rational numbers between $1/2$ and 2. The position whose level equals $B_i\rho_i^{s_{i+1}}$ is exactly $e_i$. Adjacent values are $1/n$ apart, so rounding to the nearest level recovers the position if the absolute error in the estimated {\bfseries\color{Deep}prefix level} is less than $1/(2n)$.

{\bfseries\color{Deep}Reading only the change bits.} In both designs above every divisor reports one, since the start color never recurs to its right. To identify endpoints by observing which divisors stay fixed, we must reuse colors. With the three colors $0,1,2$ used below, we have $B_0=B_n$, so all input multipliers $\lambda_j$, including $\lambda_1$, and all divisor ratios $\rho_i$ belong to the set of values $1/4,1/2,1,2,4$. Whenever a divisor changes, its ratio differs from one by at least $1/2$. Thus if we apply the prescribed input multipliers exactly and the absolute error in each {\bfseries\color{Deep}divisor ratio} is less than $1/4$, we report zero precisely when the measurement differs from one by less than $1/4$. At an error tolerance of $1/4$, a reading of $3/4$ could come from either $1/2$ or 1.

Even if the permitted range of input multipliers is a narrower interval $[1/\alpha,\alpha]$ with $\alpha>1$, we can replace the base 2 above by any $1<\beta\le\sqrt\alpha$. This preserves the responses under exact comparisons, but the closer $\beta$ is to one, the smaller the minimum separation $1-\beta^{-1}$ between a changed ratio and one.

\disub{sec5.2}{5.2 Binary addresses for endpoints}{5.2 Binary addresses for endpoints}

With two colors, a zero response gives the start color as the endpoint color, while a one gives the other color. No edge closes at position 1. Only the edge from position 1 can reach position 2, so arrival parity already tells us whether an edge closes there. Give positions $3,\ldots,n$ distinct binary addresses and color them one column at a time. Positions 1 and 2 may receive arbitrary addresses. For $n\ge3$, this takes at most $\lceil\log_2(n-2)\rceil$ rounds.

In each address column take the set of positions carrying a one. For any two distinct positions in $\{3,\ldots,n\}$, at least one of these sets contains exactly one of them. This is a separating system in the sense of Katona [\inpaper{ref3}{3}]. Since we know the start color, a single response bit tells us whether the endpoint belongs to that set.

For example, with six inputs assign 00, 01, 10 and 11 to positions 3, 4, 5 and 6. If the start has address 01 and its divisor reports 1 and then 0, the endpoint address is 11. The change in the first round flips the first digit, and the absence of a change in the second preserves the second digit. This divisor ends at position 6.

\disub{sec5.3}{5.3 Counting probes}{5.3 Counting probes}

As in \inpaper{sec2}{§2}, we begin counting once we know the input order, the operator sequence and the output sign sequence. In each round we choose positive input multipliers that preserve the output and read the change bits from all divisions simultaneously. We assume exact observations. Each choice of multipliers can depend on all previous responses. We consider deterministic strategies, which make the same choice given the same information.

A strategy must recover the right-operand interval of every division, whichever candidate consistent with the given data is the actual formula. For a budget of $q$ rounds, let $N(q)$ be the largest input length for which each class admits a strategy that recovers the endpoints of every member of that class. At length $n$ write $W(n)$ for the minimum worst-case number of rounds.

The number of colors in a round is the number of distinct prefix levels in that round. A round is unrestricted if it may use more than two colors. If at most $k$ rounds on any response path are unrestricted, write $N(q,k)$ for the guaranteed length. Thus $N(q)=N(q,q)$. We use $N_{\mathrm{fixed}}(q)$ for the guaranteed length under a fixed design, in which we choose all colorings from the operator and sign sequences before seeing the first response.

Reading one bit from each of two divisors in a round gives at most four possible records. Can all four occur if the two endpoints move together?

\diheading{sec6}{§6 The limit imposed by a shared endpoint}{Section 6}{\textcolor{Teal}{6}\quad The limit imposed by a shared endpoint}

\disub{sec6.1}{6.1 Two responses and three branches}{6.1 Two responses and three branches}

Consider the family of pure-division formulas with $e_1=e_2=t$ and all remaining endpoints $e_i=i+1$. Every $t=3,\ldots,n$ is possible. Group the first two divisions as $x_1\div(x_2\div U)$, let $U$ be the left-associated quotient from position 3 through position $t$, and divide by each remaining input in order. Moving the shared endpoint $t$ changes every arrival count by an even number, so the output signs stay fixed. Indeed, the output is always \deqn{Q=\frac{x_1x_3}{x_2\prod_{j=4}^n x_j}} and the real domain is always the set where all of $x_2,\ldots,x_n$ are nonzero.

Every list in this sign class has the stated form. For $n\ge4$, the arrival counts at positions 2 and 3 are even, and those from position 4 through the penultimate position are odd. Each of the latter positions must therefore close the edge just opened at the preceding position. The final edge also has a known endpoint. Removing these edges leaves only the edges from 1 and 2, which must close in pairs and hence share an endpoint. For $n=3$ the only possible endpoint is 3.

Moving the shared endpoint can affect only the first two bits. If the start colors differ, the endpoint color can match the first, match the second or differ from both. If the start colors agree, the two bits change together, giving only two branches. Even if we choose the next probe separately on every path, each round has at most three branches. Thus $q$ rounds distinguish at most $3^q$ possibilities.

For example, start with five inputs all equal to one and apply the respective multipliers $(1,1/2,2,2,2)$. This gives prefix levels $(1,2,4,2,1)$. For shared endpoints 3, 4 and 5 the first two divisors become $(1/4,2)$, $(1/2,1)$ and $(1,1/2)$, respectively, giving the three different responses $11,10,01$. Labeling the two start colors 0 and 1 explains the three possibilities.

\begin{datatable}
\begin{longtable}{@{}>{\Centering\arraybackslash}p{183.69pt}>{\RaggedLeft\arraybackslash}p{122.80pt}>{\RaggedLeft\arraybackslash}p{138.55pt}@{}}
\toprule
\rowcolor{Pale} {\sffamily\bfseries\color{Deep}Shared endpoint color} & {\sffamily\bfseries\color{Deep}First divisor} & {\sffamily\bfseries\color{Deep}Second divisor} \\
\midrule\endhead
0 & 0 & 1 \\
\addlinespace[1.5pt]
1 & 1 & 0 \\
\addlinespace[1.5pt]
Any other color & 1 & 1 \\
\bottomrule
\end{longtable}
\end{datatable}

Reading the table in reverse lets us split the candidates into any three groups we choose. Give the positions in the three groups colors 0, 1 and 2, respectively. Finding a shared endpoint in this class is the ternary case of the error-free multiway search described by Cicalese and Vaccaro [\inpaper{ref18}{18}]. Assign distinct ternary addresses to the candidates and color by one digit per round. The table recovers that digit. Thus the exact minimum for this class is $\lceil\log_3(n-2)\rceil$ rounds. We can attain this bound even if each input may only be halved, left unchanged or doubled. Start with a list $G_0$ containing one empty address and use the reflected Gray code [\inpaper{ref4}{4}, §3.19] to form \deqn{G_{r+1}=\big(2G_r,\ 1\,\mathrm{rev}(G_r),\ 0G_r\big).} Each digit prefixes every address in the indicated list, and $\mathrm{rev}$ reverses the list order. Even at the two joins between the three parts, neighboring addresses differ by one in just one digit. The final address consists entirely of zeros. From a list of the required address length take the last $n-2$ addresses and assign them starting at position 3. Give position 1 all zeros and position 2 all ones. Then consecutive exponents in the construction of \inpaper{sec5.1}{§5.1} differ by at most one.

The cost changes if we choose only single-position tests of \inpaper{sec2.2}{§2.2} before seeing any responses. The only test separating $t$ from $t+1$ asks whether the divisor contains position $t+1$. Thus we need to test positions 4 through $n$, for a total of $n-3$ rounds. These tests also suffice for every class. The largest position that produces a change gives the endpoint. Once we have accounted for any divisor ending at position 2, a divisor that never changes must end at position 3.

With just two colors this family gives at most two branches per round. Together with \inpaper{sec5.2}{§5.2} this gives the exact worst-case minimum $\lceil\log_2(n-2)\rceil$. Allowing some unrestricted rounds gives the necessary bound \deqn{n-2\le 2^{q-k}3^k.} The order in which we use the unrestricted rounds may itself depend on the responses.

To see this, use two addresses. On the path to candidate $t$, record each branch as a binary digit in a two-color round and as a ternary digit in an unrestricted round. Leave unused digits vacant if fewer branches occur. Let $a_t,b_t$ be the lengths of the two addresses. Up through the first round separating two candidates, their probes occur in the same order. Hence the candidates differ at the same digit of the address corresponding to that round. The Kraft inequality for binary and ternary addresses [\inpaper{ref19}{19}, Theorem 1] therefore gives \deqn{1\ \ge\ \sum_{t=3}^n 2^{-a_t}3^{-b_t}\ \ge\ (n-2)2^{-(q-k)}3^{-k}.} The second inequality uses $a_t+b_t\le q$ and $b_t\le k$. Here the addresses specify the shared endpoint of a single pair. When several pairs use the same position, a single color at that position must make all the distinctions those pairs require.

\disub{sec6.2}{6.2 Distinguishing nine possible endpoints in two rounds}{6.2 Distinguishing nine possible endpoints in two rounds}

If we know that two starts form a pair, two applications of the table above distinguish nine possible shared endpoints. In a general class we may not even know which divisors form pairs. Can we still handle nine positions when edges starting inside the piece mix with edges arriving from outside? We first give a finite construction with two colorings fixed in advance. As in \inpaper{sec4.3}{§4.3}, add virtual edges at the multiplication gaps. In the resulting noncrossing list, write $d_j$ for the arrival count at a position in the piece.

{\bfseries\color{Deep}Nine-position lemma.} Consider a consecutive piece of length 1 to 9. Suppose that every edge starting in the piece except at its last position ends in the piece. Given the starts of the incoming external edges and the parity of $d_j$ at each position, including these arrivals, two three-color probes recover the endpoints of all edges arriving in the piece. Both colorings can be chosen before the first of these two probes returns a response.

{\bfseries\color{Deep}Proof.} Relabel the nine positions of the piece from left to right. Viewing each internal edge $i\to e_i$ as a link from child to parent gives an ordered tree rooted at the last position.

{\bfseries\color{Deep}Where external edges can end.} Follow the parents from position 1 to the root. An external edge ending strictly between two consecutive vertices on this path would cross their connecting edge. Conversely, if an internal edge straddled a vertex of the path, its start would have to lie strictly between two consecutive path vertices, so it would cross the edge joining them. Thus exactly the path vertices survive the test for crossings with internal edges.

Subtract the parity of the internal child count at each position from its total parity to obtain the parity required of external arrivals. Discard a tree if any position off the path still requires an odd number of arrivals. Read the external edges in order of increasing distance of their starts from the piece. To avoid a crossing, each endpoint must equal the preceding one or lie to its right. Each choice flips the remaining parity at that position. We may never skip a position that still needs an odd number of arrivals.

{\bfseries\color{Deep}The two colorings.} There are $2^9=512$ parity patterns on nine positions. The file \texttt{evidence/original/data/local9.txt} in the replication materials assigns a pair of colorings to each pattern. Reuse across patterns leaves 73 distinct pairs. In both probes give the external starts alternating colors 0 and 1, beginning with the nearest.

Consider two external edges entering the chain that links positions 1 through 9 in order. Whether both end at 5 or both end at 6, only the first position has even parity. The two colorings for this pattern are $000111222$ and $012012012$.

\begin{datatable}
\begin{longtable}{@{}>{\Centering\arraybackslash}p{79.85pt}>{\Centering\arraybackslash}p{115.17pt}>{\Centering\arraybackslash}p{120.29pt}>{\Centering\arraybackslash}p{122.54pt}@{}}
\toprule
\rowcolor{Pale} {\sffamily\bfseries\color{Deep}Shared endpoint} & {\sffamily\bfseries\color{Deep}Colors in the two rounds} & {\sffamily\bfseries\color{Deep}Nearer edge, start color 0} & {\sffamily\bfseries\color{Deep}Farther edge, start color 1} \\
\midrule\endhead
5 & $(1,1)$ & $11$ & $00$ \\
\addlinespace[1.5pt]
6 & $(1,2)$ & $11$ & $01$ \\
\bottomrule
\end{longtable}
\end{datatable}

The nearer edge gives the same two responses in both cases. The second response of the farther edge is zero for endpoint 5 and one for endpoint 6.

{\bfseries\color{Deep}Testing for two lists with identical responses.} For each parity pattern, pair the trees that agree in their internal responses to both probes. Include pairs of a tree with itself, since distinct external endpoints can be attached to the same tree. Read the external edges one at a time, following every pair of allowed endpoints that gives identical responses on the two sides in both probes.

Record on each side the last endpoint chosen and the positions still requiring an odd number of arrivals. Also record the next external start color and whether the two trees or any endpoints chosen so far have differed. At any stage, even before reading the first external edge, if all parity requirements on both sides hold and the endpoint lists differ, we have a counterexample of that length. Conversely, following the endpoint pairs of any counterexample reaches this condition.

{\bfseries\color{Deep}The same state always gives the same possible next endpoint pairs and the same verdict on whether a counterexample has been reached.} There are only finitely many states. Exploring the successors of each state once therefore completes the test without imposing any upper bound on the number of external edges.

There are 1,430 internal trees and 25,740 pairs of a tree and a parity pattern for which external edges can meet the parity requirements. For the 52,790 tree pairs with matching internal responses, we examined a total of 506,386 reachable states across the pairs and found no collision. Testing the same 25,740 cases with an alternative set of 34 coloring pairs gives 51,448 tree pairs with matching internal responses, again with no collision. Either table suffices for two rounds.

For a shorter piece, retain only edges ending in it and extend it to nine positions by repeatedly adding a virtual parent to the last position. Each new position has one child, and we can compute every virtual response from the colors at the two ends of the edge. $\square$

{\bfseries\color{Deep}Why nine positions?} Suppose two external edges enter a chain of ten positions at a shared endpoint. Any choice adds two children at one position and gives the same parity pattern. Only the shared endpoint varies, so by \inpaper{sec6.1}{§6.1} two probes can distinguish at most nine candidates. Thus nine is the largest piece we can always resolve from parity information and two probes. In longer formulas we can use earlier probes to narrow the range of candidate endpoints.

\disub{sec6.3}{6.3 When one side still has ten positions}{6.3 When one side still has ten positions}

With 20 inputs, give positions 3–11 one color and positions 12–20 the other. Assign either color at positions 1 and 2. After accounting for any edge closing at 2 as in \inpaper{sec5.2}{§5.2}, one round tells us which block contains each remaining endpoint. Why can we use the same two further rounds for both blocks?

{\bfseries\color{Deep}Matching colors across blocks.} Cut immediately after each start $o$ in the first block whose edge goes to the next block. If an earlier edge passed $o$ and closed in the first block, it would create a crossing $i<o<e_i<e_o$. Thus every edge opened in a piece before its last position closes in that piece, and all edges entering a block from outside end in its first piece. We have retained the list of external starts and the arrival parities for each piece, so the nine-position lemma applies.

Assign the subsequent colors starting with the rightmost block. At most one position in a piece to the left can already have a prescribed color, namely its last position $o$. In each round permute the color names together throughout the piece and on all the external starts entering it so as to match the color at $o$. All comparisons remain unchanged. Thus the final two rounds resolve simultaneously up to $2^h$ blocks identified by binary addresses in the first $h$ rounds. Combined with the bound of \inpaper{sec6.1}{§6.1} this gives a maximum length of $2+9\cdot2^h$ for this order of probes.

{\bfseries\color{Deep}One round on three positions without a table.} Give the external starts alternating colors 0 and 1, nearest first. Color the three positions in the piece 102 if their arrival parities satisfy $p_1=p_2=0$, and 012 otherwise. The external endpoints can occur only in the order 1, 2, 3. Compare the response sequence with the one expected if all edges ended at 1. Take the largest number of parity $p_1$ no greater than the length of the matching initial segment. An overcount would include at least two extra edges. Of two consecutive starts, one has the color of position 1. If that edge ended at 2 or 3 it would give an unexpected one. This determines the number ending at 1.

Internally, $2\to3$ is forced. If $1\to3$, no external edge can reach position 2. Hence if $p_2=1$ we must have $1\to2$, with an even number of external edges ending at 2. If $p_2=0$, the first remaining external start has color $p_1$, the color of position 2. If its response is zero, we have $1\to2$ and an odd number of external edges ending at 2. If the response is one or no edge remains, no external edge ends at 2 and $1\to3$. Use the known parity to count arrivals at 2 as before. All remaining endpoints are 3. For example, with parity pattern 000 and external responses 1011, the first three bits match the predicted 1010 for position 1, but we take only two to obtain even parity. The third edge starts with the color of position 2 and reports one, so the four endpoints are $1,1,3,3$.

With 20 inputs we needed five rounds using only two colors and three rounds using three colors in the last two. With 21 inputs, splitting 19 positions into two groups leaves at least ten on one side. Even if only a single shared endpoint varies, two branches in the first round limit us to $2\cdot3^2=18$ positions. What must we learn to obtain three branches from the first round onward while still matching the colors of later comparisons that use the same position?

\diheading{sec7}{§7 Induction on the number of possible endpoint positions}{Section 7}{\textcolor{Teal}{7}\quad Induction on the number of possible endpoint positions}

{\bfseries\color{Deep}Theorem 7.1.} When each divisor reports whether it changed, for every integer $q\ge0$ we have \deqn{\boxed{N(q)=2+3^q}.} At most three colors per round suffice to attain this length.

\begin{datatable}
\begin{longtable}{@{}>{\RaggedLeft\arraybackslash}p{58.82pt}>{\RaggedLeft\arraybackslash}p{194.65pt}>{\RaggedLeft\arraybackslash}p{191.57pt}@{}}
\toprule
\rowcolor{Pale} {\sffamily\bfseries\color{Deep}Rounds} & {\sffamily\bfseries\color{Deep}Largest length solvable in every class} & {\sffamily\bfseries\color{Deep}First length with an unsolvable class} \\
\midrule\endhead
0 & 3 & 4 \\
\addlinespace[1.5pt]
1 & 5 & 6 \\
\addlinespace[1.5pt]
2 & 11 & 12 \\
\addlinespace[1.5pt]
3 & 29 & 30 \\
\addlinespace[1.5pt]
4 & 83 & 84 \\
\addlinespace[1.5pt]
5 & 245 & 246 \\
\addlinespace[1.5pt]
6 & 731 & 732 \\
\bottomrule
\end{longtable}
\end{datatable}

Thus for $n\ge3$ we have $W(n)=\lceil\log_3(n-2)\rceil$. One or two inputs require no probes. Here $W(n)$ is the largest of the classwise minima. The first submission left open whether three rounds also suffice for 21–29 inputs. In this range $18<n-2\le27$. As \inpaper{sec6.3}{§6.3} showed, two colors in the first round limit us to eighteen positions. Allowing three colors in all three rounds lets us reach $3^3=27$ positions. Here the next coloring may depend on previous responses. We treat colorings fixed in advance in \inpaper{sec7.14}{§7.14}.

At one position beyond the guaranteed length in the table, every strategy with the stated budget leaves two lists in the shared-endpoint family of \inpaper{sec6.1}{§6.1} with identical records. There we first colored the two starts and wrote the address of the shared endpoint on the remaining positions. In a general class the endpoint of one pair may be a start of another. If the two pairs require different colors there, we cannot realize their separately chosen addresses in a single probe. We now count starts and possible endpoint positions separately and show how to match colors across pieces that share a position.

\disub{sec7.1}{7.1 Reducing the set of possible endpoints}{7.1 Reducing the set of possible endpoints}

At every multiplication gap $i$ add a virtual edge $i\to i+1$ with a known endpoint and reverse the sign of $s_{i+1}$. An edge of length one cannot cross another edge. Write $s'_j$ for the resulting exponents. The parity of the number of edges covering input $j$ determines the sign of $s'_j$. Since at $j$ we close edges and then open one new edge, for $2\le j<n$ the parity of the number closing is

\deqn{p_j=[s'_j=s'_{j+1}].}

At each position process endpoints first, then open the new edge. Noncrossing forces the most recently opened edge to close first. Wherever $p_j=1$, the edge $j-1\to j$ is forced. Remove one such edge at each of these positions. Remove $n-1\to n$ as well. Since only the edge from 1 can close at 2, the remaining possible endpoints run from 3 through $n$.

Every position before $n$ now has an even number of remaining arrivals. If the total number of remaining edges is odd, add one virtual start before all the others and close its edge at $n$. Now the final position also has even arrival count. For both kinds of virtual edge the endpoints are known, so we can calculate their responses from the colors. Use the original exponents as in \inpaper{sec5.1}{§5.1} to determine the actual input multipliers. Retain in the list the starts of any virtual edges that were not removed above.

\disub{sec7.2}{7.2 The induction statement}{7.2 The induction statement}

On a line we have two ordered lists, the possible endpoint positions $V$ and the starts $S$. Neither list has repetitions. A position on both lists receives a single color, and we process its arrivals first. A position may be a start even if no arrivals are allowed there. If several starts lie between consecutive possible endpoint positions, we keep them in their original order.

{\bfseries\color{Deep}Lemma 7.1.} Suppose every start closes at a strictly later position, the edges do not cross and each possible endpoint position receives an even number of edges. If $|V|\le3^q$, we can find every endpoint in at most $q$ rounds with at most three colors per round, regardless of the number of starts.

For $q=0$ there is at most one possible endpoint, so the list is determined. We may stop at any stage if there are no starts. Now take $q\ge1$ and $M=3^{q-1}$, and assume we can solve every problem with at most $M$ possible endpoint positions in $q-1$ rounds.

The key observation is that we may remove a position from the list of allowed destinations while retaining the start at that same position. Thus we need neither renumber the next problem nor move any starts.

\disub{sec7.3}{7.3 Balancing the two colors on the left}{7.3 Balancing the two colors on the left}

Put the first $2M$ possible endpoint positions on the left and the rest on the right. If there are fewer, put them all on the left. Let $c$ be the first possible endpoint on the right. If the right side is empty, place $c$ beyond the end of the line. Count all positions preceding $c$ as lying on the left, including starts between the last possible endpoint on the left and $c$.

At each position $x$ on the left, take as its base color $g(x)$ the number of starts strictly before it modulo 2. If more possible endpoints on the left have color 1 than color 0, interchange the names 0 and 1 throughout the left side. Among the possible endpoints on the left with base color 0, denote the one of rank $M+1$ by $z$. If there is no such position, set $z=c$.

\begin{datatable}
\begin{longtable}{@{}>{\Centering\arraybackslash}p{98.58pt}>{\Centering\arraybackslash}p{233.61pt}>{\Centering\arraybackslash}p{112.85pt}@{}}
\toprule
\rowcolor{Pale} {\sffamily\bfseries\color{Deep}Position} & {\sffamily\bfseries\color{Deep}First color for starts and endpoints} & {\sffamily\bfseries\color{Deep}Set of starts} \\
\midrule\endhead
$x<z$ & Base color $g(x)$ & $A$ \\
\addlinespace[1.5pt]
$z\le x<c$ & 1 & $B$ \\
\addlinespace[1.5pt]
$c\le x$ & 2 & Right side \\
\bottomrule
\end{longtable}
\end{datatable}

If $z=c$, each color already has at most $M$ possible endpoints. If $z<c$, exactly $M$ possible endpoints retain color 0. Since there are at most $2M$ in all on the left, at most $M$ have color 1. The start colors in $A$ alternate. If $z<c$ and $A$ is nonempty, the last start has color 1 because $g(z)=0$.

\disub{sec7.4}{7.4 Counting and identifying the crossing starts}{7.4 Counting and identifying the crossing starts}

An edge from $B$ ends at color 1 if it stays on the left and at color 2 if it crosses to the right. Thus a response of one identifies a crossing start. In this subsection only, denote the number of zeros received from $B$ by $k$. The number of edges from $A$ that cross to the right is

\deqn{r=\sum_{i\in A}(2b_i-1)+(k\bmod 2).}

To verify the formula, split the contributions from edges ending on the left according to where they close.

{\bfseries\color{Deep}Pairs closing before $z$.} At a position $x<z$, pair off the arriving edges, starting with the most recently opened. The start colors alternate, and removing previously closed edges two at a time preserves the alternation. Thus just before we close a pair at $x$, the last two open edges have start colors $g(x),1-g(x)$ in opening order. The earlier color agrees with the endpoint color and the later one differs, so {\bfseries\color{Deep}the responses in opening order are 01}. If several pairs close at the same position, the same argument applies after each removal. Each pair contributes zero to the sum.

{\bfseries\color{Deep}Edges closing in $[z,c)$.} After we remove the preceding pairs, the edges from $A$ ending in this interval form a suffix of the remaining list. An edge from a later start in $A$ running to the right would cross one of these edges. Together with the $k$ edges from $B$, the suffix gives an even number of arrivals, so its length has the same parity as $k$. The start colors still alternate, and if the suffix is nonempty its last start color is 1. All its endpoints have color 1, so the suffix contributes $-(k\bmod 2)$ to the sum. Correcting for this contribution leaves just $+1$ for each edge crossing to the right.

\disub{sec7.5}{7.5 Why cut at the crossing starts?}{7.5 Why cut at the crossing starts?}

To cut the left side we need to know which starts in $A$ cross to the right. Starting at zero, add $2b_i-1$ for $i$ in $A$ in opening order. The {\bfseries\color{Deep}first hits of heights $1,2,\ldots,r$} identify the crossing starts in order.

Indeed, if $o\in A$ is a crossing start, every earlier edge staying on the left must close by $o$. Since $o<z$, these are pairs closing in the first interval of \inpaper{sec7.4}{§7.4}. In any prefix before the first crossing start or between consecutive crossing starts, the zero of each pair precedes its one. Thus the running sum never exceeds the height at the start of that segment. Just before the next crossing start all pairs have canceled, restoring the initial height. The crossing start raises it by one for the first time. Stop after finding the $r$ starts counted in \inpaper{sec7.4}{§7.4}. If $r=0$, we select no starts in $A$.

Put all possible endpoints on the right and all starts closing there into one problem. Cut the left side immediately after each crossing start. Assign the crossing start to the right-hand problem. If its position belongs to $V$, retain that position as a possible endpoint in the piece on the left. Any earlier edge extending past this position and closing on the left would cross the edge going to the right. Thus every start remaining on the left closes in its own piece. Arrival counts stay even, since we cut at a position only after processing all arrivals there. A piece with no possible endpoint contains no starts that close in it.

\disub{sec7.6}{7.6 Recording pairs ending at first color 0 and the pairs nested inside them}{7.6 Recording pairs ending at first color 0 and the pairs nested inside them}

In a piece, read the starts belonging to $A$ in opening order. A start $u$ with first color 0 and response 0 ends at a position of first color 0, hence closes before $z$. In the pairing of \inpaper{sec7.4}{§7.4}, $u$ is precisely the earlier start of its pair, the one reporting zero.

Starting at $u$, assign $+1$ to each zero response and $-1$ to each one. Let $v$ be the first start at which the sum returns to zero. Then $u,v$ share an endpoint. Indeed, the two members of the actual pair are popped consecutively at one position, so all intervening starts must have closed by the time $v$ opens. The 01 rule holds inside the pair as well. Thus matching each one to the most recent unmatched zero identifies every pair in this interval.

Remove the outer pair together with all pairs nested inside it. Different pairs may close at different positions. For example, suppose the first six start colors are 010101 and the endpoints in order are $(5,4,4,5,13,13)$. Removing only starts 1 and 4 leaves colors 1001 at starts 2, 3, 5 and 6, breaking the alternation. Removing the inner pair 2 and 3 as well leaves 01 at starts 5 and 6. The two starts closing inside the outer pair follow the same rule of popping the two most recent starts first. Record the entire interval and repeat from the next position. Let $T$ be the sequence of starts in the piece left after omitting the recorded starts. Every endpoint of $T$ has first color 1. For each recorded pair the first color of the endpoint is the first color of the earlier start.

Each start remaining in $T$ must still use the color of its own position. In \inpaper{sec7.7}{§7.7}–8 we handle positions that can also serve as endpoints for divisors whose starts we have already paired.

\disub{sec7.7}{7.7 Choosing gaps between the remaining starts}{7.7 Choosing gaps between the remaining starts}

In each piece, for consecutive starts $x,w$ in $T$ take the gap $(x,w]$. If there is no start on one side, extend the gap to that boundary of the piece. Use only the part of each gap strictly before $z$, and select only gaps containing starts recorded in \inpaper{sec7.6}{§7.6}. A single gap may contain several recorded intervals.

A recorded interval here is an outermost interval removed as a unit in \inpaper{sec7.6}{§7.6}, up to the first return of the sum to zero. Each such interval begins with first color 0, ends with first color 1 and contains an even number of starts. Thus the remaining start $x$ immediately preceding the gap, if present, has first color 1. The next remaining start $w$ has first color 0 if it precedes $z$. At a boundary these assertions apply only to the side on which a start exists.

\disub{sec7.8}{7.8 A lemma on the selected gaps}{7.8 A lemma on the selected gaps}

{\bfseries\color{Deep}(a) No edge starting in $T$ ends at any position in a selected gap.}

We have already recorded all pairs ending at first color 0. A pair closing before $z$ at first color 1 has start colors 1, 0 in opening order. Since each recording removes both starts of a pair together, the remaining pairs retain this order.

Consider the first closure in the gap of an edge from $T$. If $x$ is absent, no edge from $T$ is open yet. If $x$ is present, the most recent remaining start is $x$, of color 1. This is impossible, since the most recent start in a pair ending at first color 1 must have color 0. The same conclusion holds at $w$ itself because arrivals are processed first.

{\bfseries\color{Deep}(b) Every pair recorded in the gap ends in that same gap.}

For an outer pair $u,v$ the shared endpoint $p$ has first color 0 and satisfies $p<z$. Suppose it extends past the next remaining start $w$. Then $v<w<p$, so noncrossing requires $e_w\le p$. Since the endpoints of $T$ have first color 1, we have $e_w<p$.

The first color of $w$ is 0. Hence $w$ closes together with an earlier start $\ell$ of first color 1. Both starts of a pair survive together, so $\ell$ also belongs to $T$. In the gap containing $u,v$ there is no start before $w$ that belongs to $T$. Hence $\ell<u<v<w<e_{\ell}=e_w<p$, forcing $\ell\to e_{\ell}$ and $v\to p$ to cross. Thus $p\le w$, with equality $p=w$ allowed. In that case we process the arrivals at $w$ before opening the next edge there. If $w$ is absent or $w\ge z$, the conclusion follows directly from $p<z$. The inner pairs close by the time $v$ opens, so their endpoints lie in the same gap as well. $\square$

\Needspace{127pt}\par\noindent\makebox[\linewidth][c]{\includegraphics[width=.93\linewidth]{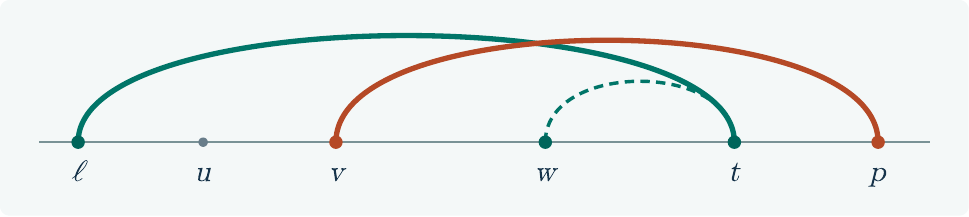}}\par

\capline{Figure 7.1. Here $t=e_{\ell}=e_w$. Extending past $w$ to $p$ would make the two solid edges cross.}

\disub{sec7.9}{7.9 Resolving the remaining starts and the recorded pairs simultaneously}{7.9 Resolving the remaining starts and the recorded pairs simultaneously}

By \inpaper{sec7.8}{§7.8}(a), remove all possible endpoint positions inside the selected gaps from the problem for $T$. Outside the gaps keep only those of first color 1. There are at most $M$ of them, and by \inpaper{sec7.8}{§7.8}(b) all recorded pairs end at positions we have removed. Every remaining position therefore still has an even number of arrivals. Keep the starts in $T$ in their original positions and order. By induction we can solve this problem in the remaining $q-1$ rounds.

In each gap, give possible endpoint positions of the same first color distinct ternary addresses of length $q-1$. At most $M=3^{q-1}$ possible endpoint positions have any given first color. For a pair whose two starts are both possible endpoint positions, assign the two starts different colors in every digit. First assign addresses to the positions of first color 0. At each partner of first color 1 use the address obtained by adding one modulo 3 to every digit. This transformation is injective, so the remaining positions of first color 1 can receive unused addresses. A start that cannot be an endpoint may use any digit different from its partner’s at each step.

For responses 01, 10 and 11 from the two members of a pair, the shared endpoint has the earlier start color, the later start color and the remaining color, respectively. Combining the address read in this way with the first color found in \inpaper{sec7.6}{§7.6} uniquely identifies the endpoint in the gap.

\disub{sec7.10}{7.10 Giving each position a single color}{7.10 Giving each position a single color}

A selected gap can share just one position with the problem for $T$, namely the last position $w$ of the gap. If $w$ is absent or outside the selected part, there is no overlap. If in a given round the gap assigns color $a$ to $w$ and the problem for $T$ assigns color $b$, replace every color $d$ in the gap in that round by $(d+b-a)\bmod 3$. This leaves every comparison unchanged. Undo the shift when decoding the address. Similarly, a piece on the left shares at most its final crossing start with the right side. Apply the same shift to the entire piece as needed.

For the current round choose the colors first on the right, then for $T$ in each piece and finally in the recorded gaps. Read all responses simultaneously. Renaming colors together throughout a gap preserves equality and inequality of colors within it. We can thus complete the coloring before receiving any response in the current round. Color unused positions arbitrarily. For $q=1$ the subsequent address length is zero. The first color alone determines the endpoint in each gap, so there are no address digits to read. Thus $q-1$ further rounds after the first probe suffice, proving Lemma 7.1. Since \inpaper{sec7.1}{§7.1} leaves $n-2$ possible endpoint positions, combining the lemma with \inpaper{sec6.1}{§6.1} proves Theorem 7.1. $\square$

\disub{sec7.11}{7.11 Starting with binary splits}{7.11 Starting with binary splits}

Let $q$ be the total number of rounds available. If at most $k$ rounds on any response path are allowed more than two distinct prefix levels, write $N(q,k)$ for the guaranteed length, where $0\le k\le q$.

{\bfseries\color{Deep}Theorem 7.2.} For all integers $q,k$ in this range,

\deqn{\boxed{N(q,k)=2+2^{q-k}3^k.}}

{\bfseries\color{Deep}Upper bound.} The shared-endpoint family of \inpaper{sec6.1}{§6.1} has at most two branches in a two-color round and at most three in an unrestricted round. Starting with two colors leaves a budget of $(q-1,k)$, while an unrestricted first round leaves $(q-1,k-1)$. Cap the number of unrestricted rounds at the number of remaining rounds. For $q=0$ there is only one record. For $q>0$ put $k'=\min(k,q-1)$. If we use two colors, induction bounds the number of records by $2\cdot2^{q-1-k'}3^{k'}\le 2^{q-k}3^k$. If we use an unrestricted round, then $k\ge1$ and there are at most $3\cdot2^{q-k}3^{k-1}=2^{q-k}3^k$ records. This includes strategies that choose the type of round adaptively.

{\bfseries\color{Deep}Construction.} The reduction in \inpaper{sec7.1}{§7.1} leaves $n-2$ possible endpoint positions. Thus in the even-arrival problem of \inpaper{sec7.2}{§7.2} with $|V|\le 2^{q-k}3^k$, it suffices to recover all endpoints using at most two colors in the first $q-k$ rounds and at most three colors in the last $k$. We proceed by induction on $q-k$.

If $k=q$, apply Lemma 7.1. For $q>k$, divide the ordered list of possible endpoint positions into two consecutive parts of size at most $2^{q-k-1}3^k$ each. Use color 1 from the first possible endpoint on the right onward and color 0 before it. If the right side is empty, use color 0 throughout. With two colors, the start color and response immediately tell us which side contains the endpoint.

As in \inpaper{sec7.5}{§7.5}, cut immediately after every start on the left whose edge crosses to the right. In the right-hand problem and in every piece on the left, the arrival counts are even and the number of possible endpoint positions is within the prescribed bound. By induction, of the remaining $q-1$ rounds the first $q-k-1$ require only two colors and the last $k$ require at most three. All pieces use two colors in the same rounds, so probing them simultaneously costs no extra unrestricted rounds. In a two-color round interchange 0 and 1 throughout a piece as necessary to match the right side. In a three-color round shift as in \inpaper{sec7.10}{§7.10}. $\square$

\begin{datatable}
\begin{longtable}{@{}>{\RaggedLeft\arraybackslash}p{43.90pt}>{\RaggedLeft\arraybackslash}p{80.58pt}>{\RaggedLeft\arraybackslash}p{73.04pt}>{\RaggedLeft\arraybackslash}p{73.04pt}>{\RaggedLeft\arraybackslash}p{73.04pt}>{\RaggedLeft\arraybackslash}p{79.83pt}@{}}
\toprule
\rowcolor{Pale} {\sffamily\bfseries\color{Deep}Rounds} & {\sffamily\bfseries\color{Deep}Two colors only} & {\sffamily\bfseries\color{Deep}1 unrestricted} & {\sffamily\bfseries\color{Deep}2 unrestricted} & {\sffamily\bfseries\color{Deep}3 unrestricted} & {\sffamily\bfseries\color{Deep}All unrestricted} \\
\midrule\endhead
3 & 10 & 14 & 20 & 29 & 29 \\
\addlinespace[1.5pt]
4 & 18 & 26 & 38 & 56 & 83 \\
\addlinespace[1.5pt]
5 & 34 & 50 & 74 & 110 & 245 \\
\bottomrule
\end{longtable}
\end{datatable}

{\bfseries\color{Deep}Fixed positive powers and roots.} When a divisor doubles, its square quadruples, but both have change bit one. This observation extends the results above to formulas with powers applied to multiple subformulas.

{\bfseries\color{Deep}Corollary.} In a multiplication–division formula using each positive input once, allow any subformula $U$ to be replaced by $U^r$. Each such operation has a fixed positive real exponent $r$, with $r=1/2$ giving the square root. Suppose we know the input order, the sequence of binary operators and the exponents $\alpha_j$ in the output $\prod_j x_j^{\alpha_j}$, and can use arbitrary positive real multipliers. Count colors in each round by the number of distinct levels $B_t=\prod_{j\le t}\lambda_j^{\alpha_j}$ and read one change bit per divisor. Then the guaranteed length of Theorem 7.2 still holds. In particular, with two colors in the first $h$ rounds and the last two rounds unrestricted, it is $2+9\cdot2^h$.

{\bfseries\color{Deep}Proof.} The product of all power exponents on the path from $x_j$ to the root is $w_j=|\alpha_j|>0$. Substitute $y_j=x_j^{w_j}$ and erase the power operations. The output stays the same and the exponent of $y_j$ is $\operatorname{sign}(\alpha_j)$. At gap $i$ write $g_i$ for the product of the power exponents above that division. These powers act on every input in the divisor $D_i$, so the corresponding divisor in the new formula is $D_i^{g_i}$. Since $g_i>0$, the two divisors give identical change bits.

The bijection $\lambda_j\leftrightarrow\lambda_j^{w_j}$ between positive multipliers preserves every $B_t$. Thus even without knowing where the powers occur we can implement all the probes of Theorem 7.2 by taking $\lambda_j=(B_j/B_{j-1})^{1/\alpha_j}$. The shared-endpoint family of \inpaper{sec6.1}{§6.1} still belongs to this model and gives the same upper bound. $\square$

For example, in $(a/(b/c))^2$, doubling $a,b$ together preserves the output and doubles the first divisor, while the first divisor in the transformed formula quadruples. Both responses are 10. For $a/\sqrt{b/c}$ we use $(w_a,w_b,w_c)=(1,1/2,1/2)$. We can learn the exponents by doubling each input separately and reading the exact output ratio $2^{\alpha_j}$. The prime substitution of \inpaper{sec2}{§2} and the rational multiplier bounds of \inpaper{sec5.1}{§5.1} were established for the original model with exponents $\pm1$.

\disub{sec7.12}{7.12 Endpoints determined in the first round}{7.12 Endpoints determined in the first round}

With signs \texttt{+-+-+-+----} and first coloring \texttt{01010101222}, suppose the full response is \texttt{1001111100}. For this pure-division sign sequence, \inpaper{sec7.1}{§7.1} gives $p_8=p_9=p_{10}=1$. Hence starts 7–9 close at the next position. The final edge $10\to11$ is forced as well, leaving starts 1–6. The possible endpoints are 3–8 on the left and 9–11 on the right, with $z=8$. The first six bits 100111 give running sums $1,0,-1,0,1,2$. Starts 1 and 6 cross to the right. Assigning 8 as the shared endpoint of 2 and 5 would create a crossing with $6\to e_6$. Starts 3 and 4 form a pair found in \inpaper{sec7.6}{§7.6}. They end at 5, the position in $(2,5]$ after 4 with first color 0. Starts 2 and 5 cannot pass 6, so they meet at 6. The two remaining edges on the right must close with even arrival counts. Thus only the following three lists out of 130 survive.

\deqn{(a,6,5,5,6,a,8,9,10,11),\qquad a\in\{9,10,11\}.}

The first round therefore fixes the endpoint of 2 and 5 at 6 and that of 3 and 4 at 5. In this branch the second round need only distinguish the values of $a$. For example, with coloring 01122100012 and response 0010110011, the bits 01 from 1 and 6 identify position 9, of color 0. Using this same coloring for every other first response yields only 120 distinct records for the 130 lists.

\disub{sec7.13}{7.13 One bit to choose the second probe}{7.13 One bit to choose the second probe}

\begin{datatable}
\begin{longtable}{@{}>{\Centering\arraybackslash}p{106.25pt}>{\Centering\arraybackslash}p{40.88pt}>{\Centering\arraybackslash}p{95.07pt}>{\Centering\arraybackslash}p{95.07pt}>{\RaggedLeft\arraybackslash}p{93.37pt}@{}}
\toprule
\rowcolor{Pale} {\sffamily\bfseries\color{Deep}First coloring and count} & {\sffamily\bfseries\color{Deep}Bit used} & {\sffamily\bfseries\color{Deep}Second coloring for 0} & {\sffamily\bfseries\color{Deep}Second coloring for 1} & {\sffamily\bfseries\color{Deep}Max. records if fixed} \\
\midrule\endhead
\texttt{01010101222} · 130 & 3 & \texttt{01210210021} & \texttt{01010210021} & 128 \\
\addlinespace[1.5pt]
\texttt{01010011222} · 100 & 4 & \texttt{01002112012} & \texttt{01012112012} & 97 \\
\bottomrule
\end{longtable}
\end{datatable}

The first row uses the sign class of \inpaper{sec7.12}{§7.12} and the second the signs \texttt{+-+-+--++--}. The first row splits into groups of 42 and 88, the second into 33 and 67. Every list is recovered. A single bit suffices to choose the second coloring. Decoding uses both full responses. For each first coloring we checked all 678,570 partitions for the second coloring. Appendix G.1 gives a proof by hand of the bound of 128 in the first row using seven families.

In row two, response \texttt{1001010100} restricts the lists to the form $(r,t,g,g,6,t,8,r,10,11)$. We choose $r$ from 9, 10, 11, $t$ from 7, 8 and $g$ from 5, 6 independently. Multiplying the numbers of choices gives $3\cdot2\cdot2=12$.

In this branch alone we could also use \texttt{00200101012} as the second coloring and distinguish all 12 lists. The response \texttt{0111101111} identifies $r=9,t=8,g=6$. Thus the first response leaves all three pairs free to vary, and the second response determines all three choices.

\disub{sec7.14}{7.14 How many probes can we fix in advance?}{7.14 How many probes can we fix in advance?}

Even when we fix the colorings after reading the signs, we may still need those signs to decode the responses. Applying 000001 and 012100 to all 42 pure-division trees on six inputs gives 22 distinct two-round records. Appending the sign sequence separates all 42.

In the first sign class of \inpaper{sec7.13}{§7.13}, fixing \texttt{10101210022} and \texttt{10102002121} in advance distinguishes all 130 lists. For 11 inputs a table fixing two probes for each known sign class recovered all 16,796 lists in all 512 sign classes. With 12 inputs two rounds cannot distinguish ten possible shared endpoints. Thus $N_{\mathrm{fixed}}(2)=11$.

For 16 inputs we can also fix three probes at the outset. A table selects one of 791 triples of colorings according to the sign sequence and uses at most four colors per round. Comparing the 45-bit records of 9,694,845 trees within their 16,384 sign classes reveals no collisions. The result extends to mixed formulas by \inpaper{sec4.3}{§4.3}. Since two rounds cannot distinguish 14 possible shared endpoints, the minimum worst-case number of rounds for a fixed design on 16 inputs is three. For 17–20 inputs the construction of \inpaper{sec6.3}{§6.3} chooses the last two colorings together after receiving the first response.

Even for 29 inputs we can choose the last two colorings together after seeing the first response. We verified this by applying the table of Appendix H.3 to 194,467 assignments of 511 types. There is no need to wait for the second response, though a different first response may change both later colorings. For three probes fixed from the outset the bounds established so far are $16\le N_{\mathrm{fixed}}(3)\le29$. Whether fixed and adaptive designs have the same capacity for every $q$ remains open.

\disub{sec7.15}{7.15 Deferring the identification of crossing starts on 21–29 inputs}{7.15 Deferring the identification of crossing starts on 21–29 inputs}

Once we know the list of crossing starts, we know which starts should receive the colors prescribed on the right. If a common next probe works while the list is still undetermined, we can continue the recovery. We compared these two approaches on the same candidates. Appendix H gives the construction for 21 inputs, the colorings for 23 and 29 inputs and the treatment of arbitrary numbers of external starts on 27 positions.

\begin{datatable}
\begin{longtable}{@{}>{\Centering\arraybackslash}p{30.32pt}>{\Centering\arraybackslash}p{169.29pt}>{\Centering\arraybackslash}p{245.43pt}@{}}
\toprule
\rowcolor{Pale} {\sffamily\bfseries\color{Deep}Length} & {\sffamily\bfseries\color{Deep}Scope of independent check} & {\sffamily\bfseries\color{Deep}Finding} \\
\midrule\endhead
21 & 208,012 trees with the right side collapsed & Running sums identify the crossing starts. The follow-up table also separates the 58,786 cases with the left side intact. \\
\addlinespace[1.5pt]
22 & 36 exceptional types, 653 assignments & Each of the 167 groups by first record determines the crossing starts. \\
\addlinespace[1.5pt]
23 & 237 types, 14,682 assignments & Subsequent records distinguish 194,209 pairs, including seven with different crossing starts. \\
\addlinespace[1.5pt]
24 & 1,134 types, 207,900 assignments & We recovered the crossing starts and the pairs in 818,271 cases obtained by filling in all possible second bits for divisors crossing the cut. \\
\addlinespace[1.5pt]
29 & 256 sign classes of a special form, 1,051,212 lists & With identification deferred, the crossing starts remained undetermined for 50,388, 32,394 and 0 lists after successive rounds. \\
\bottomrule
\end{longtable}
\end{datatable}

{\bfseries\color{Deep}Counting exceptional types.} Set aside the first two positions and take as the left side the $L$ positions preceding the nine on the right. For 22, 23 and 24 inputs, $L$ is 11, 12 and 13, respectively. On the left remove the edges forced by odd arrival counts, then switch the base color immediately after every remaining internal start. Call the less frequent color 1 and denote its count by $m$. If each color occurs at most nine times, use the 01 rule of \inpaper{sec7.4}{§7.4} to read off the crossing starts and the pairs, then assign two-digit ternary addresses within each color as in \inpaper{sec7.9}{§7.9}. Counting separately only the cases where one color occurs at least ten times gives $0\le m\le L-10$. Summing over 0, 1 and 2 external starts gives $3\sum_{j=0}^{L-10}\binom Lj$ types. For 23 inputs, five of the 2,785 groups by first record had different lists of crossing starts. Even two candidates with different lists can be distinguished if their later responses differ at a common start whose edge ends on the left in both candidates.

We compared full responses for two configurations giving 1011 at positions 1, 2, 12 and 13. In the 23-input example the first differences occur at positions 2 and 12 in round 2. In the 29-input example the responses agree through round 2 and differ at positions 1 and 2 in round 3. Applying the general design to the latter two configurations distinguishes them at the same four positions in the first round, with responses 0111 and 1001.

{\bfseries\color{Deep}Counting conventions for 24 inputs.} On the 13 positions on the left, if $m=0$, give color 1 only to the last four. If $1\le m\le3$, choose $4-m$ positions of base color 0 that are not unresolved internal starts and recolor them 1. Include position 13 whenever eligible. Choosing the additional positions from right to left leaves 1,062 of the 29,890 groups by first record with undetermined crossing starts. In this range alone, giving priority to 13 and choosing the rest from left to right changes the count to 810 out of 30,110 groups. For the second choice we compared only the first records. Even at the same input length, the first coloring affects how often identification must be deferred.

The design of Theorem 7.1 identifies the crossing starts from the first response, but we can defer this step when the same follow-up coloring works for two lists of crossing starts. There is a further constraint. If choosing one possible endpoint in an earlier part and another in a later part would make the two edges cross, no single formula realizes those choices. In the next section we ask when the remaining choices can be combined independently.

\diheading{sec8}{§8 Independent endpoints and probes for testing a hypothesis}{Section 8}{\textcolor{Teal}{8}\quad Independent endpoints and probes for testing a hypothesis}

In \inpaper{sec7.13}{§7.13} the shared endpoints of three pairs were still undetermined after the first response. Why could we multiply the numbers of choices for the three pairs to obtain twelve lists? We examine what can prevent us from combining parts of different candidates in a single formula.

\disub{sec8.1}{8.1 Independent choices with a common possible endpoint}{8.1 Independent choices with a common possible endpoint}

Take the index of the input immediately before a division as the start of its divisor. If the divisor spans positions $i+1$ through $t$, write $i\to t$. In a pure-division problem with only two pairs left to resolve, write $a$ for the shared endpoint of divisors 1 and 2, and $b$ for that of divisors 3 and 4. In both examples below every divisor from 5 onward closes at the next position.

With six inputs, $a$ can be 3 or 6 and $b$ can be 5 or 6. If $a=3$, the first two divisors close before divisor 3 opens. If $a=6$, they enclose both later divisors in full.

\Needspace{106pt}\par\noindent\makebox[\linewidth][c]{\includegraphics[width=.93\linewidth]{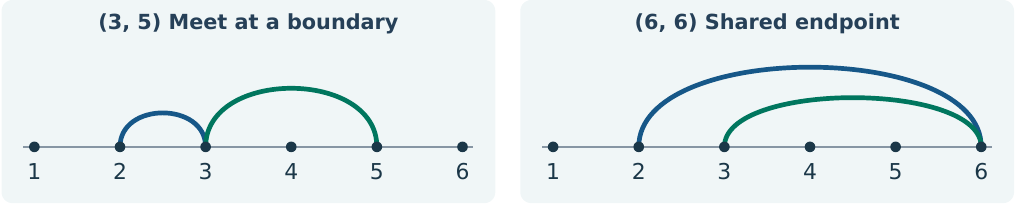}}\par

In either case the later pair can end at 5 or 6. Thus all four choices $(3,5),(3,6),(6,5),(6,6)$ are feasible. Although both groups can use position 6, their choices are independent.

\disub{sec8.2}{8.2 Conflicting choices with disjoint sets of possible endpoints}{8.2 Conflicting choices with disjoint sets of possible endpoints}

With eight inputs, one response gives $a\in\{6,8\}$ and $b\in\{5,7\}$. Here $(6,5),(8,5),(8,7)$ are feasible. Drawing the missing combination $(6,7)$ shows what goes wrong.

\Needspace{106pt}\par\noindent\makebox[\linewidth][c]{\includegraphics[width=.93\linewidth]{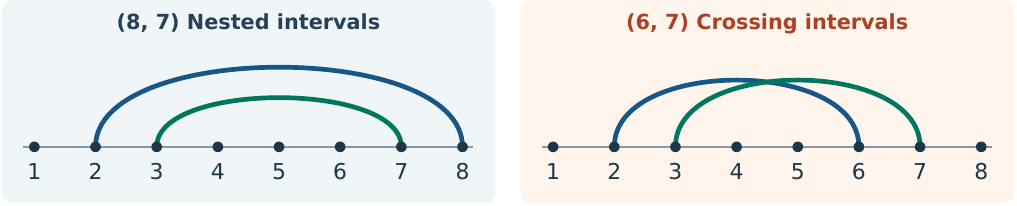}}\par

Since $2<3<6<7$, divisor 2 contains only part of divisor 3. No parenthesization can contain both subformulas.

In both figures the blue edge represents divisor 2 and the green edge divisor 3. With six inputs the two pairs could use the same position independently. With eight inputs the two pairs had disjoint sets of candidate endpoints but restricted one another’s choices. Here are the signs and probes for both examples and the second example of \inpaper{sec7.13}{§7.13}.

\begin{datatable}
\begin{longtable}{@{}>{\RaggedLeft\arraybackslash}p{65.11pt}>{\Centering\arraybackslash}p{102.33pt}>{\Centering\arraybackslash}p{103.84pt}>{\Centering\arraybackslash}p{103.54pt}>{\RaggedLeft\arraybackslash}p{55.82pt}@{}}
\toprule
\rowcolor{Pale} {\sffamily\bfseries\color{Deep}Inputs} & {\sffamily\bfseries\color{Deep}Output signs} & {\sffamily\bfseries\color{Deep}First coloring} & {\sffamily\bfseries\color{Deep}Full response} & {\sffamily\bfseries\color{Deep}Lists} \\
\midrule\endhead
6 & \texttt{+-+-+-} & \texttt{001102} & \texttt{11111} & 4 \\
\addlinespace[1.5pt]
8 & \texttt{+-+-+---} & \texttt{00111010} & \texttt{0000111} & 3 \\
\addlinespace[1.5pt]
11 & \texttt{+-+-+--++--} & \texttt{01010011222} & \texttt{1001010100} & 12 \\
\bottomrule
\end{longtable}
\end{datatable}

\disub{sec8.3}{8.3 When is every combination feasible?}{8.3 When is every combination feasible?}

Consider multiplication–division formulas using distinct positive variables once each in order. Fix the operator sequence and the signs of the output exponents. Specify a set $A_i$ of allowed endpoints for each divisor and let $\Omega\ne\varnothing$ consist of {\bfseries\color{Deep}all} endpoint lists meeting these conditions. To obtain $A_i$ from a probe history, collect the positions consistent with every response observed so far at $i$. Unread bits impose no restrictions.

Write $D_i=\{e_i:e\in\Omega\}$ for the subset of endpoints that occur in actual lists. Constraints involving other divisors may make $D_i$ smaller than $A_i$. Partition the starts into $C_1,\ldots,C_m$. For each group $C_a$, collect in $\Omega_{C_a}$ the lists obtained by retaining only that group’s endpoints in each candidate.

\begin{quote}\small {\bfseries\color{Deep}Theorem 8.1 Independent decomposition.} The following conditions are equivalent.

\begin{enumerate}
\item Any choice of one list from each group gives a feasible combination, that is, $\Omega=\prod_a\Omega_{C_a}$.
\item For starts $i<j$ in different groups, there is no crossing $i<j<u<v$ with $u\in D_i$ and $v\in D_j$.\end{enumerate}\end{quote}

{\bfseries\color{Deep}Necessity.} Two endpoints violating condition 2 appear in the lists for their respective groups even if they come from different candidates. Combining those two partial lists would create a crossing, contrary to condition 1.

{\bfseries\color{Deep}Sufficiency.} For each group take its entire list from one candidate. This preserves noncrossing within each group and the allowed endpoints for each divisor. Condition 2 rules out crossings between groups. It remains to show that endpoints drawn from different candidates jointly preserve the required arrival parity at each position.

\disub{sec8.4}{8.4 Why arrival parity is preserved}{8.4 Why arrival parity is preserved}

Consider positions $t$ from left to right. If any divisor can end at $t$, let $i$ be the earliest such start. Choose any group $B$ not containing $i$ and let $d_B(s)$ count the divisors starting in that group and ending at $s$. Every candidate satisfies

\deqn{\sum_{i<s\le t}d_B(s)=\#\{j\in B:i<j<t\}.}

A divisor from $B$ opened before $i$ and ending in $(i,t)$ would cross $i\to t$. If it ended at $t$, it would contradict the minimality of $i$. Conversely, a divisor opened in $(i,t)$ by a start in $B$ would cross $i\to t$ if it extended past $t$. Condition 2 enforces this restriction even in candidates that do not use $i\to t$, so the two sides count the same divisors in every candidate.

Suppose the arrival parity of every group is fixed at all earlier positions. The right side of the identity is known because it counts only starts. Subtracting the contributions of earlier positions on the left determines the parity of $d_B(t)$. Compute this parity for every such group $B$ and subtract the results from the total arrival parity to obtain the parity of the group containing $i$ as well. At a position that no divisor can reach, all arrival counts are zero, so the induction starts at the first position. Any choice of one list per group therefore preserves total parity. By the feasibility criterion of \inpaper{sec8.7}{§8.7} the combined list belongs to $\Omega$. $\square$

\disub{sec8.5}{8.5 Counting independent problems from a given response}{8.5 Counting independent problems from a given response}

Make each start a vertex. If some choice of $u\in D_i$ and $v\in D_j$ satisfies $i<j<u<v$, join $i,j$ by an edge. By the necessity part of Theorem 8.1, any two vertices connected by a path must belong to the same group. By sufficiency, distinct connected components are independent.

If a divisor has a unique endpoint, that endpoint occurs in every candidate, so it cannot cross any feasible choice for another divisor. Conversely, if an isolated vertex admitted two endpoints, changing that endpoint alone while holding all others fixed would have to give another candidate. This would reverse arrival parity at two positions. Hence every isolated vertex has a unique endpoint.

\begin{quote}\small {\bfseries\color{Deep}Corollary 8.2.} The finest independent decomposition is unique. Its parts are the connected components of this graph. After we discard divisors with a unique endpoint, the number of remaining components is the number of independent recovery problems left to solve.\end{quote}

Restricting the full first response \texttt{1001010100} in the second row of \inpaper{sec7.13}{§7.13} to the unresolved starts 1, 2, 3, 4, 6 and 8 gives \texttt{100111}. The table shows their feasible endpoint sets. In the first row, choosing 5 for start 3 and 6 for start 4 gives a crossing $3<4<5<6$. In this way the two starts within each row are adjacent in the graph, and no edge joins different rows. The two endpoints in each row must agree because arrival parity is fixed at each candidate position in that row.

\begin{datatable}
\begin{longtable}{@{}>{\Centering\arraybackslash}p{101.01pt}>{\Centering\arraybackslash}p{231.64pt}>{\RaggedLeft\arraybackslash}p{112.39pt}@{}}
\toprule
\rowcolor{Pale} {\sffamily\bfseries\color{Deep}Starts} & {\sffamily\bfseries\color{Deep}Possible shared endpoints} & {\sffamily\bfseries\color{Deep}Choices} \\
\midrule\endhead
3, 4 & 5, 6 & 2 \\
\addlinespace[1.5pt]
2, 6 & 7, 8 & 2 \\
\addlinespace[1.5pt]
1, 8 & 9, 10, 11 & 3 \\
\bottomrule
\end{longtable}
\end{datatable}

\disub{sec8.6}{8.6 Splitting into arbitrarily many pairs with one probe}{8.6 Splitting into arbitrarily many pairs with one probe}

In the eleven-input example a single probe split the problem into three pairs. How many pairs can we obtain in one round if we may use any number of colors? For any $k\ge1$ take a pure-division formula on $n=3k+1$ inputs. For $j=0,\ldots,k-1$ set $a=3j+1$. Prescribe the output exponents of the formula in which start $a+2$ closes at $a+3$ and starts $a,a+1$ both close at $a+2$. Each position $a+3$ then has an odd arrival count. The most recent start $a+2$ must close there. Removing these forced edges leaves even arrival counts everywhere.

Use the first coloring $0,1,1,1,2,2,2,\ldots,k,k,k$. If the response is 100 repeated $k$ times, start $a+1$ closes at $a+2$ or $a+3$, both of which have its color. After processing the preceding blocks in order, the only start that can pair with it there is $a$, since the next block opens no earlier than $a+3$. Both choices are possible, and adjacent blocks meet only at their boundary.

Before the probe all remaining divisors can close together at the last position. All remaining starts precede $n-1$, so they can also close together at $n-1$. Hence every two distinct remaining starts are adjacent in the graph. After one observation we have $k$ independent pairs and $2^k$ lists. The construction uses $k+1$ colors.

For example, when $k=2$, color the seven inputs \texttt{0111222}. After the response \texttt{100100} the first pair chooses between 3 and 4 and the next pair between 6 and 7.

\disub{sec8.7}{8.7 The feasibility criterion used in the theorem}{8.7 The feasibility criterion used in the theorem}

In \inpaper{sec8.4}{§8.4} we saw that combining the group lists preserves noncrossing and arrival parity. We now construct a parenthesization realizing the resulting list. Write $S$ for the set of starts and $s_1,\ldots,s_n$ for the output signs, and put $s_{n+1}=+1$. Let $t$ be a position and $d(t)$ the number of arrivals there. On passing $t$, the number of closures and the number of new openings determine the change in the parity of the number of covering edges. Thus

\deqn{d(t)\equiv [s_t\ne s_{t+1}]+[t\in S]\pmod 2.}

Conversely, the congruence together with $s_{n+1}=+1$ recovers all signs from right to left. If every endpoint follows its start and no two edges cross, a tree realizing the list exists. To see this, assign the temporary endpoint $i+1$ to each multiplication gap $i$. Edges of length one create no new crossings.

Suppose every operation in an interval $[l,r]$ has its assigned endpoint in that interval. If $l<r$, the operation at $r-1$ must end at $r$, so among the operations ending at $r$ we may take the first, $h$, as the root. An earlier operation extending beyond $h$ would either cross $h\to r$ or precede $h$ and already reach $r$. Thus the same procedure applies to the child intervals $[l,h]$ and $[h+1,r]$. Recursing down to single inputs gives the desired binary tree.

Exclude the temporary multiplication endpoints when counting arrivals. By \inpaper{sec5.1}{§5.1} the response of $i\to t$ is $[c_i\ne c_t]$ in terms of the prefix colors. Hence choosing each divisor endpoint within $A_i$ also preserves the observation record.

\disub{sec8.8}{8.8 Computing the feasible endpoints}{8.8 Computing the feasible endpoints}

To apply Theorem 8.1, we must decide which of the endpoints allowed for each divisor can also occur in a complete formula. First tabulate the feasibility of each interval $[l,r]$, starting with the shortest. A single input is always feasible. For two or more inputs look for a split $h$ with two feasible child intervals. Since the first input of each subformula has local exponent $+1$, the first signs of its children must satisfy $s_{h+1}=s_l$ for multiplication and $s_{h+1}=-s_l$ for division. At a division also check $r\in A_h$.

Starting from the full interval, process the reached intervals in decreasing order of length and examine all their feasible splits. Mark both children of each split, and if $h$ is a division, add $r$ to $D_h$. Replacing the internal split of an interval preserves its extent and its first sign, so it preserves the choices outside it. Thus the procedure retains exactly the endpoints that occur in complete formulas.

Quimper and Walsh [\inpaper{ref20}{20}] likewise collect feasible rules for short intervals and then descend from the full interval to mark choices participating in a complete solution. Here, at each division $h$, we record the last position $r$ of its right child. Appendix H.7 uses these records to identify crossing starts.

Building the table of allowed endpoints from $q$ rounds takes $O(qn^2)$ time, and the two passes over intervals take $O(n^3)$ time. Recomputing splits as needed keeps the space requirement, excluding the input, to $O(n^2)$. To construct the graph, for each $i$ scan $j$ in decreasing order, maintaining the least element of $D_i$ greater than $j$. Join the two vertices exactly when this element exists and is smaller than $\max D_j$. This takes an additional $O(n^2)$ time.

For pure division the same table counts the candidates. The first start reaching the endpoint $r$ of the interval uniquely determines the root, so

\deqn{C(l,l)=1,\qquad C(l,r)=\sum_{\substack{l\le h<r,\ r\in A_h\\s_l=-s_{h+1}}}C(l,h)C(h+1,r).}

To test uniqueness alone, cap every count at two. When multiplications are present, several trees may realize one endpoint list, so the tree count need not equal the list count.

Return to the six-input example in \inpaper{sec8.1}{§8.1}. The two pairs have possible shared endpoints $\{3,6\}$ and $\{5,6\}$. Including $2\to4$, which matches the colors but cannot occur in the full formula, would introduce a crossing with $3\to5$ and incorrectly merge the two independent pairs. Conversely, if we retained only $(3,5),(6,6)$ among the four feasible combinations, the endpoint sets would remain the same but we could no longer combine the two pairs freely.

Over all operator sequences on 2–7 inputs we checked 8,814 candidate sets obtained by restricting the allowed endpoints of each divisor and 479,604 partitions for these sets. These include 314,510 partitions for 6,978 sets obtained in one round with at most three colors. For pure division on 3–7 inputs the numbers of sets with at least two candidates after one round were 0, 1, 10, 81 and 645 in order of length. In 21,283 further checks we partitioned the starts into two groups for these 737 sets and explicitly recombined the choices. The crossing test agreed with the results throughout.

The criterion tells us that candidates from different components can be combined freely. To run the probes chosen for individual components in a single round, we must also check that the colors at shared positions agree, as in \inpaper{sec7.10}{§7.10}.

\disub{sec8.9}{8.9 The cost of verifying one endpoint list}{8.9 The cost of verifying one endpoint list}

To recover the entire list we must distinguish all candidates from one another. To verify a target list we need only determine whether any other candidate gives the same record as the target. To check whether the shared endpoint $j$ of \inpaper{sec6.1}{§6.1} equals a specified $j_*$, give $j_*$ alone a different color and read the first bit. If $j$ is unknown at the outset, recovering it requires splitting $n-2$ candidates at a rate of at most three branches per round.

{\bfseries\color{Deep}Verifying either of two targets.} Revisit the two 29-input lists of Appendix H.2. At starts $1,2,12,13,20,25$ the endpoints in order are $(11,11,26,26,26,26)$ in A and $(26,13,13,26,26,26)$ in B. Every other endpoint is the next position. Applying the three colorings of Appendix H.2 to the 1,090 lists in this sign class gives only 15 variable bits out of 84. For each of these 15 bits there are two candidates differing at that bit alone, so any choice of observation positions fixed in advance for full recovery must include all 15.

Six bits from the same probes suffice to verify either A or B. Read the pairs of rounds and starts in the order $(1,2),(1,13),(2,13),(3,13),(3,20),(3,1)$. For both targets the candidate counts fall to 228, 60, 18, 10, 2 and 1. For each target separately, every one of the 3,003 choices of five of the 15 variable bits left at least one other candidate matching that target. The same lower bound holds if we vary the reading order along the path of responses matching the target.

If we can redesign the probe, give positions 2 and 11 color 1, position 26 color 2 and all other positions color 0. Reading starts 13, 2 and 12 in order leaves only A for \texttt{101} and only B for \texttt{110}. Indeed, if the first bit is one, then $e_{13}=26$, so the enclosed starts 20 and 25 also end at 26. Closing start 12 strictly between 13 and 26 would create a crossing. Extending it past 26 would keep starts 1 and 2 from reaching 26 as well, leaving too few edges there to complete the pairs. Hence $e_{12}$ is either 13 or 26. If divisor 2 stays fixed, then $e_2=11$ and start 1 closes with it, giving A. If divisor 12 stays fixed, then $e_{12}=13$ and start 2 closes with it, giving B.

Could two bits suffice to recognize either target in a single procedure? Allow each question to ask whether the endpoint of a chosen divisor belongs to any specified set, and let the second question depend on the first answer. For each of A and B consider the alternative obtained by moving only the endpoints of 13 and 20 together to 21. Distinguishing a target from its alternative requires reading at least one of these two positions. Yet A, B and a third candidate obtained from A by changing only its first two endpoints to 3 all agree at 13 and 20. If we had only these three candidates, we could read starts 1 and 2 under the coloring just given and obtain 10, 11 and 01, respectively. At these two starts the alternatives with modified endpoints at 13 and 20 give the same answers as their respective targets.

Reading 13 or 20 first would leave just one bit to distinguish three candidates. If we read some other position first and both targets give the same answer, we must devote the second bit to excluding the alternatives, leaving both targets together. If their first answers differ, the third candidate stays with one of the targets. Even on that branch, excluding the alternative requires reading 13 or 20, so we cannot distinguish the third candidate from the target.

Now consider other responses to the coloring that recognizes both targets from the three bits at 13, 2 and 12. How many candidates can remain? Set the six endpoints to $(j,j,14,14,26,26)$ and choose $j$ from 3–10, 12, 14–20 or 27–29. All 19 choices give the same full response. Counting by \inpaper{sec8.8}{§8.8} gives 155 lists consistent with this response. Among the 19 just described, only the shared endpoint of the first two divisors varies. The two remaining rounds can distinguish at most nine possible shared endpoints. Thus using this coloring first rules out full recovery in three rounds.

{\bfseries\color{Deep}Two probes to verify any target.} Suppose we are given an endpoint list $E$ consistent with the operators and signs. In each round we read all divisor bits and allow any number of colors. Fill the multiplication gaps with known edges $i\to i+1$ and take the parent of $i$ to be $e_i$. The labels strictly increase along each path to the root $n$, giving a tree.

Give the root depth zero. At each depth $d>0$, group the vertices by parent, then add to each group the immediate children of its members. At depth zero the root and its immediate children form one group.

\begin{itemize}
\item In the first probe give distinct colors to the groups beginning at even depths.
\item In the second probe give distinct colors to the groups beginning at odd depths and give the root a color of its own.\end{itemize}

Write $E=(e_i)$ for the target and $F=(f_i)$ for the actual list. Let $D$ be the set of indices with $e_i\ne f_i$ and $M$ the set of indices where the actual bit differs from the target prediction in at least one probe. For these two probes,

\deqn{M\subseteq D\subseteq M\cup\{i:e_i\in M\}.}

Equal endpoints give equal bits, proving the first inclusion. For the second, take $i\in D$ and put $j=e_i$. In the round that groups $j$ with its siblings and their children, $i,j$ have the same color. For the discrepancy to go undetected, $f_i$ must also belong to that group.

{\bfseries\color{Deep}If the actual endpoint is earlier,} then $i<f_i<j$. In the target tree the parent path from $f_i$ must reach $j$ because it cannot cross $i\to j$. If the round grouping $j$ with its children misses the discrepancy, $f_i$ lies in that group. Since the group spans only two depths, $f_i$ must then be an immediate child of $j$. In the other round $i$ and $f_i$ are grouped as siblings and $j$ lies outside the group, revealing the discrepancy.

{\bfseries\color{Deep}If the actual endpoint is later,} then $j$ is not the root. The vertex $j$, its siblings and all their children precede the parent of $j$, namely $e_j$. Thus an undetected discrepancy requires $j<f_i<e_j$. Noncrossing in the actual list forces $f_j\le f_i<e_j$. The endpoint of $j$ is therefore earlier, and the previous argument gives $j\in M$. Hence if $D$ is nonempty, $\max D=\max M$.

Thus any departure from the target changes at least one response. Two rounds suffice to verify the target regardless of the number of inputs, and both probes can be chosen from the target in advance.

\disub{sec8.10}{8.10 The first target that one probe cannot verify}{8.10 The first target that one probe cannot verify}

Some targets cannot be verified in one round even if we choose the coloring after seeing the target and may use any number of colors. Among the 143 pure-division candidates on ten inputs with alternating positive and negative exponents, take

\deqn{E=(3,3,7,6,6,7,9,9,10).}

For example, divisors 3 and 6 both end at 7. In the table below change just one pair at a time, leaving the rest of the list intact. None of the changes creates a crossing $i<j<e_i<e_j$, and each arrival count changes by an even number. All seven lists are therefore feasible in the same sign class.

\begin{datatable}
\begin{longtable}{@{}>{\Centering\arraybackslash}p{74.09pt}>{\Centering\arraybackslash}p{122.33pt}>{\Centering\arraybackslash}p{248.62pt}@{}}
\toprule
\rowcolor{Pale} {\sffamily\bfseries\color{Deep}Starts changed} & {\sffamily\bfseries\color{Deep}Move the shared endpoint} & {\sffamily\bfseries\color{Deep}Necessary condition for distinguishing the target} \\
\midrule\endhead
1, 2 & From 3 to 7, 9 or 10 & $c_3$ must differ from each of $c_7,c_9,c_{10}$. \\
\addlinespace[1.5pt]
4, 5 & From 6 to 7 & $c_6\ne c_7$ \\
\addlinespace[1.5pt]
7, 8 & From 9 to 10 & $c_9\ne c_{10}$ \\
\addlinespace[1.5pt]
3, 6 & From 7 to 9 or 10 & Either move must change at least one of the two bits. \\
\bottomrule
\end{longtable}
\end{datatable}

If the old and new endpoints have the same color, the two affected divisors give unchanged responses. Any probe excluding the five alternatives in the first three rows must satisfy all three conditions there. Thus in the target, positions 3 and 6 both differ in color from 7 and both report one.

Positions 9 and 10 have different colors, so at least one of them differs in color from 6. Call it $t$. By the first row, $t$ also differs in color from 3. Moving the shared endpoint of 3 and 6 from 7 to $t$ therefore leaves their response at 11. No other endpoint has changed.

\begin{quote}\small For every coloring at least one of the seven alternatives gives the same full response as the target. Increasing the number of colors in a single round cannot eliminate this collision.\end{quote}

Ignoring the color names, we checked all 115,975 partitions of the ten positions. For each of the seven alternatives there was also a coloring under which that alternative alone agreed with the target. Thus removing any one alternative leaves a coloring distinguishing the target from all six others.

\disub{sec8.11}{8.11 Two binary colorings that verify the same target}{8.11 Two binary colorings that verify the same target}

Take \texttt{0000000011} as the first coloring and \texttt{0000001001} as the second. The changed divisors in the target are 7 and 8 in the first probe and 3, 6, 7 and 9 in the second. With two colors, the start color and change bit determine the endpoint color. Concatenating the endpoint colors of the two rounds gives addresses 01, 10 and 11 only at positions 7, 9 and 10, respectively. Thus any list matching the target responses satisfies

\deqn{e_3=e_6=7,\qquad e_7=e_8=9,\qquad e_9=10.}

The four remaining endpoints have address 00. An edge ending at 8 would cross $7\to9$, and an edge from 1 or 2 ending at 4–6 would cross $3\to7$. Each endpoint follows its start, and every position before 10 has even arrival count. Thus starts 1 and 2 close at 3 and starts 4 and 5 at 6, verifying the target.

\begin{datatable}
\begin{longtable}{@{}>{\Centering\arraybackslash}p{50.98pt}>{\RaggedLeft\arraybackslash}p{113.43pt}>{\RaggedLeft\arraybackslash}p{155.02pt}>{\RaggedLeft\arraybackslash}p{118.42pt}@{}}
\toprule
\rowcolor{Pale} {\sffamily\bfseries\color{Deep}Length} & {\sffamily\bfseries\color{Deep}Pure-division targets} & {\sffamily\bfseries\color{Deep}Verified in at most one round} & {\sffamily\bfseries\color{Deep}One round impossible} \\
\midrule\endhead
2–7 & 196 & 196 & 0 \\
\addlinespace[1.5pt]
8 & 429 & 429 & 0 \\
\addlinespace[1.5pt]
9 & 1,430 & 1,430 & 0 \\
\addlinespace[1.5pt]
10 & 4,862 & 4,861 & 1 \\
\bottomrule
\end{longtable}
\end{datatable}

We checked one-round feasibility in two ways. We verified all 2,055 targets on 2–9 inputs by selecting one of 25 colorings of length 9 for each target and using only its first $n$ positions. We also independently generated 6,916 successful witnesses for 2–10 inputs and rechecked them by choosing parents from right to left. For multiplication, insert $i\to i+1$ and reverse the sign of $s_{i+1}$. Since we already know the inserted edge’s response, the upper bound for short lengths extends to mixed formulas.

Up to three inputs the operator sequence and output signs uniquely determine the endpoint list. The target and seven alternatives of \inpaper{sec8.10}{§8.10} retain their collisions on the original positions if we append the same number of unit edges to each list. Starting at four inputs, distinguishing shared endpoints 3 and 4 requires at least one probe. Combining the two lower bounds with the constructions above gives the following result.

\begin{quote}\small {\bfseries\color{Deep}Theorem 8.3.} With no restriction on the number of distinct prefix levels, the maximum over all targets of a given length of the minimum number of rounds needed for verification is zero for 1–3 inputs, one for 4–9 inputs and two for 10 or more inputs.\end{quote}

\disub{sec8.12}{8.12 Which discrepancies are visible when the hypothesis is false?}{8.12 Which discrepancies are visible when the hypothesis is false?}

In \inpaper{sec8.9}{§8.9} we determined whether $D$ is empty and, if it is nonempty, located the rightmost discrepancy. Can the same two responses also reveal every earlier discrepancy? Consider the following example.

\begin{datatable}
\begin{longtable}{@{}>{\Centering\arraybackslash}p{127.89pt}>{\Centering\arraybackslash}p{82.53pt}>{\Centering\arraybackslash}p{82.53pt}>{\Centering\arraybackslash}p{144.89pt}@{}}
\toprule
\rowcolor{Pale} {\sffamily\bfseries\color{Deep}Endpoint list on six inputs} & {\sffamily\bfseries\color{Deep}Coloring \texttt{011000}} & {\sffamily\bfseries\color{Deep}Coloring \texttt{000001}} & {\sffamily\bfseries\color{Deep}Positions differing from target} \\
\midrule\endhead
Target $(6,4,4,6,6)$ & 01100 & 10011 & None \\
\addlinespace[1.5pt]
$(5,4,4,5,6)$ & 01100 & 00001 & 1, 4 \\
\addlinespace[1.5pt]
$(5,5,5,5,6)$ & 01100 & 00001 & 1, 2, 3, 4 \\
\bottomrule
\end{longtable}
\end{datatable}

Both alternatives disagree with the predicted responses at exactly positions 1 and 4. In the last row, the endpoints of divisors 2 and 3 move from 4 to 5. Positions 4 and 5 have the same color in both probes, so neither change affects the recorded bits. To distinguish the alternatives, we can modify the grouping that kept all siblings together as follows.

\begin{enumerate}
\item Group each parent at even depth with its own immediate children. Give each group a different color.
\item Repeat for parents at odd depth. Give the root a separate color.
\item Use two colors according to depth parity.\end{enumerate}

For divisor $i$ with hypothesized endpoint $j=e_i$, read the round corresponding to the depth parity of $j$ and then the third round. {\bfseries\color{Deep}The actual endpoint is $j$ if and only if the two responses are 01.} A zero in the first of these responses puts $f_i$ at $j$ or at an immediate child of $j$. Among these possibilities only $j$ has depth parity opposite to that of $i$. This test works simultaneously for all $i$, so three rounds recover the entire set of discrepancies. The two alternatives in the table agreed under the colorings of \inpaper{sec8.9}{§8.9}. Could we recover every discrepancy set in two rounds by choosing different colorings or adapting the second coloring to the first response? This question remains open.

\disub{sec8.13}{8.13 Candidates left by an unchanged divisor in the first probe on 100 inputs}{8.13 Candidates left by an unchanged divisor in the first probe on 100 inputs}

If we choose a probe that quickly verifies one hypothesis, how many candidates can remain under other responses? We compare several lengths with the same initial sign sequence. For pure division with $n\ge7$, set the first six signs to \texttt{+-+-+-} and all subsequent signs to positive. Doubling only inputs 5 and 6 preserves the output because their exponents are opposite. Only the prefix level at 5 changes. Thus divisor 2 changes precisely when $e_2=5$.

Arrival counts are even at positions 2–6 and $n$, and odd from 7 through $n-1$. At each position with an odd arrival count, close the edge just opened at the preceding position. The remaining starts are $1,2,3,4,5,n-1$. Write $z_1,z_2,n$ in order for the positions at which we close two edges at a time. We must have $3\le z_1\le z_2$ and $5\le z_2\le n$. Conversely, under these conditions we can always pop the two most recently opened edges, uniquely determining the list. Hence the number of candidates is $\sum_{j=5}^n(j-2)=(n^2-3n-4)/2$.

For $n=100$ the first five endpoints of the 4,848 lists fall into the following seven forms. For $6\le i<n$ we always have $e_i=i+1$. At other lengths we can use the same forms by replacing endpoint 100 with $n$.

\begin{datatable}
\begin{longtable}{@{}>{\Centering\arraybackslash}p{76.87pt}>{\Centering\arraybackslash}p{149.75pt}>{\RaggedLeft\arraybackslash}p{82.99pt}>{\Centering\arraybackslash}p{128.24pt}@{}}
\toprule
\rowcolor{Pale} {\sffamily\bfseries\color{Deep}Form} & {\sffamily\bfseries\color{Deep}$(e_1,e_2,e_3,e_4,e_5)$} & {\sffamily\bfseries\color{Deep}Count} & {\sffamily\bfseries\color{Deep}First five bits} \\
\midrule\endhead
A & $(3,3,5,5,100)$ & 1 & 00111 \\
\addlinespace[1.5pt]
B & $(5,4,4,5,100)$ & 1 & 10011 \\
\addlinespace[1.5pt]
C & $(5,5,5,5,100)$ & 1 & 11111 \\
\addlinespace[1.5pt]
D & $(3,3,100,t,t)$ & 95 & 00001 \\
\addlinespace[1.5pt]
E & $(100,4,4,t,t)$ & 95 & 00001 \\
\addlinespace[1.5pt]
F & $(100,t,5,5,t)$ & 95 & 00111 \\
\addlinespace[1.5pt]
G & $(100,u,u,t,t)$ & 4,560 & 00001 \\
\bottomrule
\end{longtable}
\end{datatable}

Here $6\le t\le100$, and in G we have $t\le u\le100$. If bit 2 is one, C is determined. If it is zero, only C is eliminated, leaving 4,847 candidates. Among these, a one at 1 gives B, a one at 3 gives A or F, and two zeros give D, E or G. The three branches have sizes 1, 96 and 4,750, respectively.

When bit 2 is zero, how many more bits of the first response should we retain to help with the next two probes? Count the candidates remaining for each final record and minimize the largest such count. The table gives the results. Appendices G.2 and G.6–G.14 give colorings attaining these values and the matching lower bounds.

\begin{datatable}
\begin{longtable}{@{}>{\Centering\arraybackslash}p{114.74pt}>{\Centering\arraybackslash}p{200.67pt}>{\RaggedLeft\arraybackslash}p{129.63pt}@{}}
\toprule
\rowcolor{Pale} {\sffamily\bfseries\color{Deep}First-round bits retained} & {\sffamily\bfseries\color{Deep}Observations in each of the next two rounds} & {\sffamily\bfseries\color{Deep}Minimum largest group size} \\
\midrule\endhead
2 & One bit only & 1,212 \\
\addlinespace[1.5pt]
2 & All divisor bits & 62 \\
\addlinespace[1.5pt]
2, 3 & All divisor bits & 60 \\
\addlinespace[1.5pt]
All & All divisor bits & 60 \\
\addlinespace[1.5pt]
All & All divisor bits, at most three colors & 66 \\
\bottomrule
\end{longtable}
\end{datatable}

Retaining bit 3 as well reduces the largest group from 62 to 60. Which divisor endpoints do we learn in the process? In the design retaining bits 2 and 3, one branch has 37 candidates after round 2. If we stop there, no endpoints are determined beyond the 94 already known from the exponents. One more split of this branch determines at least 95 endpoints in every branch. The full candidate set then falls into 89 groups, each with exactly the same members as in the design retaining the entire first response. The design retaining only bit 2 likewise splits a branch of 42 candidates further to determine 95 endpoints while keeping the worst case at 62. Appendix G.7 lists the additional bits read in these two branches and the lists they distinguish.

\disub{sec8.14}{8.14 Isolating candidates and reducing the largest group}{8.14 Isolating candidates and reducing the largest group}

{\bfseries\color{Deep}The cost of a single bit on 29 inputs.} Truncating the same sign sequence at 29 inputs leaves 375 candidates. Doubling inputs 5 and 6 verifies C from bit 2 alone, but all 24 candidates of form D give the same first response. The next two rounds can distinguish only nine positions, so full recovery requires four rounds including the first. Even if we ignore the first response, three additional rounds suffice by Theorem 7.1.

Can we recover the entire list in three rounds and still recognize a target in the first? Fix the following three colorings in advance. Begin by reading bits 1 and 2 of the first response. The outcome \texttt{00} leaves only B and \texttt{01} only C, while \texttt{10} and \texttt{11} leave 115 and 258 candidates, respectively. In the latter two cases use the rest of the first response together with the records of the next two rounds.

\begin{datatable}
\begin{longtable}{@{}>{\RaggedLeft\arraybackslash}p{137.04pt}>{\Centering\arraybackslash}p{315.20pt}@{}}
\toprule
\rowcolor{Pale} {\sffamily\bfseries\color{Deep}Round} & {\sffamily\bfseries\color{Deep}Prefix colors at the 29 positions} \\
\midrule\endhead
1 & \texttt{01210000000001111111222222222} \\
\addlinespace[1.5pt]
2 & \texttt{22010001112220001222000111222} \\
\addlinespace[1.5pt]
3 & \texttt{01210120120120122012012012012} \\
\bottomrule
\end{longtable}
\end{datatable}

Two bits are the minimum needed to isolate one candidate in the first round while retaining the three-round guarantee. If one bit isolates a candidate, no other candidate can use that same endpoint for the divisor in question. In the table of \inpaper{sec8.13}{§8.13} the only such endpoints are $e_2=5$ and $e_3=6$. Yet on the 23 candidates of form G with $t=6$ and $u=7,\ldots,29$ that bit is constant. Only $e_2$ and $e_3$ vary, and one of their bits is constant. This gives at most two branches in the first round. Since $e_2=e_3$ in this family, each subsequent round splits a branch at most three ways, giving at most $2\cdot3^2=18$ records in all. Appendix G.8 gives the general construction of these three colorings.

{\bfseries\color{Deep}Deferring a decision on 100 inputs.} Choose a target list among the 4,750 candidates on this branch. Suppose that by the end of the second probe we must identify all divisors whose actual endpoints differ from the target. Then even after the third probe at least 125 candidates remain in some branch. Whether we can reduce the largest group to exactly 125 remains open. In Appendices G.4–G.6 we use differences between the observations and the hypothesis to design subsequent probes while deferring identification of the full set of discrepancies. This gives a worst case of 60.

Consider the 4,847 candidates for which divisor 2 stays fixed in the first probe. Even if we retain the full first response, there are at most 101 distinct final records. If $s$ candidates are isolated and no record leaves more than 60, then \deqn{4847\le s+60(101-s),\qquad s\le20.} Conversely, if 85 candidates are isolated, the other 4,762 must be distributed among at most 16 groups. At least 298 remain in the largest group. The two objectives thus constrain each other.

With a free choice of the first probe, five rounds suffice by Theorem 7.1 and are necessary because $3^4<95$ for the 95 possibilities of form D. If the first probe doubles only inputs 5 and 6, all candidates of form D give the same first response and six rounds in all are necessary. The five additional rounds in Appendix G.8 assume that we retain the full first response. If we retain only bit 2 and assign address \texttt{11111} to position 7, the next five rounds give identical records for the following two lists despite the difference in their first five endpoints.

\deqn{F(7)=(100,7,5,5,7),\qquad G(7,7)=(100,7,7,7,7).}

The full first responses already distinguish the lists, beginning with \texttt{00111} and \texttt{00001}, respectively. Even when retaining only bit 2 we can recover the lists by giving positions 6–100 distinct addresses, excluding both \texttt{00000} and \texttt{11111} and assigning \texttt{22222} to position 100. This modification preserves the six-round guarantee.

Even within a single class, verifying one target, identifying the divisors that actually differ and recovering the entire list can have different costs. We now fix the objective of full recovery and examine how the cost varies with the structure of the class.

\diheading{sec9}{§9 Why can the same number of choices for a shared endpoint require an extra round?}{Section 9}{\textcolor{Teal}{9}\quad Why can the same number of choices for a shared endpoint require an extra round?}

In \inpaper{sec6}{§§6}–7, varying only the shared endpoint of two divisors gave the lower bounds needed to determine the worst case at each length. We now ask how the number of rounds varies with the sign sequence at a fixed length. In each of the two sign classes below, fix all endpoints except the one shared by a single pair. Whichever pair we choose, there are at most seven possible positions for its shared endpoint. Two rounds suffice to distinguish seven positions, yet full recovery costs an extra round in the second class alone.

\begin{datatable}
\begin{longtable}{@{}>{\RaggedRight\arraybackslash}p{256.15pt}>{\Centering\arraybackslash}p{88.45pt}>{\Centering\arraybackslash}p{100.45pt}@{}}
\toprule
\rowcolor{Pale} {\sffamily\bfseries\color{Deep}Pure division on 15 inputs} & {\sffamily\bfseries\color{Deep}First sign class} & {\sffamily\bfseries\color{Deep}Second sign class} \\
\midrule\endhead
Starts after removing the forced edges of length 1 & $1,3,4,9$ & $1,2,3,9$ \\
\addlinespace[1.5pt]
Positions after the last start & 6 & 6 \\
\addlinespace[1.5pt]
Maximum number of possible shared endpoints & 7 & 7 \\
\addlinespace[1.5pt]
Distinct endpoint lists & 57 & 63 \\
\addlinespace[1.5pt]
Rounds required for full recovery & 2 & 3 \\
\bottomrule
\end{longtable}
\end{datatable}

Moving the second and third starts one position to the left widens the gap between the third and fourth by one position. To see how this extra position affects probes for the other endpoints, we first determine the range of a single shared endpoint directly from the sign sequence.

\disub{sec9.1}{9.1 Counting possible shared endpoints from the sign sequence}{9.1 Counting possible shared endpoints from the sign sequence}

Let $s$ be the sign sequence of a pure division formula. In each round we may use any number of colors and read the change bit of every divisor. The next coloring may depend on previous responses. Write $\tau(s)$ for the minimum number of rounds sufficient for full recovery of any candidate in the class. Hold all endpoints fixed except the one shared by two starts. Let $\kappa$ be the maximum number of possible positions for this shared endpoint, with $\kappa=1$ if no such pair can move.

By \inpaper{sec4}{§4} the arrival parities are $p_j=[s_j=s_{j+1}]$ for $2\le j<n$ and $p_n=[s_n=-1]$. If $p_{i+1}=1$, at least one division closes at $i+1$. The most recently opened division, at $i$, must be among them, so temporarily remove $i\to i+1$ from the list. Remove the last edge $n-1\to n$ as well. Write the remaining starts in increasing order as $a_1,\ldots,a_t$. An even number of divisions now close at every position before $n$. Conversely, restoring the removed edges to any noncrossing list satisfying this condition gives a candidate for the original sign sequence.

If $t\le1$, every remaining edge ends at $n$, so $\kappa=1$ and $\tau(s)=0$. For $t\ge2$, partition the positions after $a_2$, excluding the last position, according to the parity of the number of preceding starts.

\deqn{H_b=\left\{x:a_2<x<n,\quad
\#\{i:a_i<x\}\equiv b\pmod2\right\},\qquad b=0,1.}

{\bfseries\color{Deep}Theorem 9.1.} For $t\ge2$ we have

\deqn{\kappa=1+\max(|H_0|,|H_1|),\qquad
d=\lceil\log_3\kappa\rceil,\qquad d\le\tau(s)\le d+1.}

{\bfseries\color{Deep}Proof.} Pair $a_1,a_2$ and group the remaining starts into consecutive pairs beginning with $a_3,a_4$. Close each of these later pairs immediately after its second start. Send any unpaired start to $n$. For $x\in H_0$, the starts strictly between $a_2$ and $x$ form complete pairs, all of which close by $x$. Thus the first pair may close anywhere in $H_0$ or at $n$. For $H_1$, use the same construction with $a_1$ sent to $n$ and $a_2,a_3$ as the movable pair. When $t=2$, the set $H_1$ is empty.

Conversely, suppose the pair is $a_r,a_j$ with $r<j$. Compare its largest possible endpoint $X$ with any smaller choice $x$. When we choose $X$, any other edge opened before $a_j$ would cross $a_j\to X$ if it ended in $(a_j,x]$. The endpoints of these other edges are fixed. When we choose $x$, all edges starting in $(a_j,x)$ must close by $x$. Hence the number of arrivals in $(a_j,x]$ minus the two movable edges is exactly the number of starts in $(a_j,x)$. The arrival count is even since $x<X\le n$. The number of starts preceding $x$ is therefore $j$ plus an even number, so $x\in H_{j\bmod2}$. All choices except the largest belong to the same set.

Comparing the color of a shared endpoint with the two start colors gives at most three outcomes per round. Hence at least $d$ rounds are necessary. For the upper bound, retain only $a_1$ and the positions from $a_2$ through $n$. Only the division at $a_1$ could close by $a_2$, and the number closing at each position must be even. Thus we discard no undetermined endpoint. The compressed length is

\deqn{n'=n-a_2+2=|H_0|+|H_1|+3\le2\kappa+1.}

In the new numbering, add an edge of length 1 at each gap other than the retained starts. Among the retained edges, the number closing at each position before the last remains even after compression. Restoring the prescribed unit edges therefore gives a bijection between the original candidates and the compressed ones. The added edges introduce no crossings, and the coloring alone determines their responses. Conversely, restoring the original numbering and coloring the deleted positions arbitrarily preserves all comparisons on the retained edges. In either direction we can transfer even the rule for choosing probes from earlier responses. By Theorem 7.2 and the bound

\deqn{n'\le2\cdot3^d+1\le2+3^{d+1}=N(d+1,d+1),}

we need at most $d+1$ rounds. $\square$

\disub{sec9.2}{9.2 When a position serves as both endpoint and start}{9.2 When a position serves as both endpoint and start}

If one round suffices for each shared endpoint in isolation, can a single coloring distinguish them all? On six inputs with signs $(+,-,+,-,+,-)$, the remaining starts are $1,2,3,4$. We list only the first four endpoints, since the last edge is always $5\to6$. Six of the seven candidates form the following four pairs. Write $u_j$ for the color of position $j$.

\begin{datatable}
\begin{longtable}{@{}>{\RaggedRight\arraybackslash}p{100.46pt}>{\RaggedRight\arraybackslash}p{107.91pt}>{\Centering\arraybackslash}p{236.67pt}@{}}
\toprule
\rowcolor{Pale} {\sffamily\bfseries\color{Deep}First list} & {\sffamily\bfseries\color{Deep}Second list} & {\sffamily\bfseries\color{Deep}Necessary condition for separation} \\
\midrule\endhead
$(3,3,5,5)$ & $(5,5,5,5)$ & $u_3\ne u_5$ \\
\addlinespace[1.5pt]
$(3,3,6,6)$ & $(6,6,6,6)$ & $u_3\ne u_6$ \\
\addlinespace[1.5pt]
$(5,4,4,5)$ & $(5,5,5,5)$ & $u_4\ne u_5$ \\
\addlinespace[1.5pt]
$(6,4,4,6)$ & $(6,6,6,6)$ & $u_4\ne u_6$ \\
\bottomrule
\end{longtable}
\end{datatable}

In the first row, for example, only the endpoints of divisors 1 and 2 change. If positions 3 and 5 have the same color, neither start detects the difference. But if all four conditions hold, each of the starts 3 and 4 sees a color different from its own at both 5 and 6. Thus the last two responses for $(3,3,5,5)$ and $(3,3,6,6)$ are both $11$, and the first two endpoints already agree. Every coloring leaves some pair indistinguishable.

Here $\kappa=3$. The first coloring $010112$ splits the seven candidates into six branches. The coloring $000100$ separates the remaining pair $(5,4,4,5)$ and $(5,5,5,5)$. Under the four conditions above, the colors of endpoints 3 and 4 must each differ from both colors at 5 and 6. Since 3 and 4 must retain those same colors as starts, a single round cannot tell whether the two divisors end at 5 or at 6.

\disub{sec9.3}{9.3 A criterion based on assigning a separation round to each pair}{9.3 A criterion based on assigning a separation round to each pair}

In the preceding example, the color differences needed to separate one pair prevented the separation of another. To track such conflicts across rounds, we specify when and where each pair of candidates separates. Endpoint lists $E,F$ give different responses at gap $i$ precisely when

\deqn{u_i=u_{e_i}\ne u_{f_i}
\qquad\text{or}\qquad
u_i=u_{f_i}\ne u_{e_i}.}

Either orientation at a single gap suffices to distinguish two lists. Applying this observation to all pairs at once also tells us which candidates must share a probe until their responses diverge.

{\bfseries\color{Deep}Theorem 9.2.} Consider a finite set of candidates in one class. For each pair of distinct candidates, choose a separation round $t\in\{1,\ldots,q\}$, a gap $i$, and one of the two orientations above. Adaptive probes with unrestricted colors permit full recovery in at most $q$ rounds if and only if some such assignment passes the following two steps in every round $r$.

\begin{enumerate}
\item Form a graph on the candidates by joining each pair with $t\ge r$. Find its connected components.
\item For each component, form a graph on the input positions. For each pair with $t=r$ in that component, join the positions whose colors must agree under the chosen orientation. Reject the assignment if any inequality required by these same pairs has both positions in one connected component of this graph.\end{enumerate}

{\bfseries\color{Deep}Proof.} Given a successful design, choose for each pair the first round in which it actually separates and one response bit that differs in that round. For each pair with $t\ge r$, the two candidates have identical responses in rounds $1,\ldots,r-1$. Thus every component of the first graph receives a single probe, whose coloring satisfies all the equalities and inequalities in the second graph.

Conversely, suppose an assignment passes the test. Just before round $r$, assume that all pairs scheduled for earlier rounds have separated. Any two candidates with the same history so far have $t\ge r$, so all candidates with that history lie in a single component of the first graph. In its corresponding second graph, give each connected component a distinct color and use that color throughout the component. This realizes every equality and inequality, separating all pairs due in this round. Pairs that separated ahead of schedule remain distinguishable by their earlier responses. Induction leaves a single candidate at the end. $\square$

For a fixed design, put all candidates in a single component in step 1 of every round. This is necessary because the same coloring must work on every branch, and the coloring from step 2 proves sufficiency. If only the first coloring is prescribed, apply the criterion for the remaining rounds to each branch actually produced by that coloring.

\disub{sec9.4}{9.4 At what length does the extra round first become necessary?}{9.4 At what length does the extra round first become necessary?}

With four remaining starts $a<b<c<h$, we have

\deqn{P=c-b,\qquad Q=h-c,\qquad R=n-h,\qquad
\kappa=\max(P+R,Q+1).}

Here $Q$ is the length of the middle gap. Appendix B derives all possible forms of the four endpoints and classifies the 224 gap triples with $\kappa\le9$. The 180 triples solvable in two rounds are characterized by

\deqn{R\le7,\qquad Q+[P+R=9]\le\min(8,11-R)}

and the other 44 require three rounds. Both classes in the opening table have $P=1$ and $R=6$. The middle gap has length 5 in the first class and 6 in the second. The upper limit on this gap for two-round recovery is 5 in both cases, so only the first class admits a two-round solution. With both outer endpoints fixed at the same position, the number of possible shared positions for the two middle endpoints rises from six to seven. The test in Appendix B.5–B.6 shows that two rounds can then no longer meet the requirements of all candidate pairs simultaneously, including those involving the two middle endpoints and those involving the first two.

Does this difference of one round occur only between two and three rounds? For any number of rounds, we can answer the question by constructing two classes at the first length beyond the guarantee of Theorem 7.1.

{\bfseries\color{Deep}Theorem 9.3.} For every integer $d\ge1$, at length $n=3^d+3$ there are two classes with the same $\kappa=3^d$ and with $\tau(s)$ equal to $d$ and $d+1$, respectively. This $n$ is also the shortest length at which any class requires $d+1$ rounds.

{\bfseries\color{Deep}Proof.} If only starts 1 and 3 remain, both divisions close together at some position in $4,\ldots,n$. Give the two starts colors 0 and 1 and each possible endpoint a distinct ternary address of length $d$. If instead starts 1, 2, 3, and 4 remain, then $P=Q=1$ and $R=3^d-1$, again giving $\kappa=3^d$. By Theorem B.1, every $d$-round strategy leaves at least two lists with the same record. By Theorem 9.1, $d+1$ rounds suffice. Up to length $3^d+2$, Theorem 7.1 gives a solution in at most $d$ rounds for every class. $\square$

\begin{datatable}
\begin{longtable}{@{}>{\RaggedLeft\arraybackslash}p{36.32pt}>{\RaggedLeft\arraybackslash}p{212.24pt}>{\RaggedLeft\arraybackslash}p{92.48pt}>{\RaggedLeft\arraybackslash}p{96.81pt}@{}}
\toprule
\rowcolor{Pale} {\sffamily\bfseries\color{Deep}Inputs} & {\sffamily\bfseries\color{Deep}Maximum number of possible shared endpoints} & {\sffamily\bfseries\color{Deep}Only starts 1 and 3} & {\sffamily\bfseries\color{Deep}Starts 1, 2, 3, and 4} \\
\midrule\endhead
6 & 3 & 1 round & 2 rounds \\
\addlinespace[1.5pt]
12 & 9 & 2 rounds & 3 rounds \\
\addlinespace[1.5pt]
30 & 27 & 3 rounds & 4 rounds \\
\addlinespace[1.5pt]
84 & 81 & 4 rounds & 5 rounds \\
\bottomrule
\end{longtable}
\end{datatable}

So far we have admitted every parenthesization compatible with the operators and signs. If several formulas must follow the same grouping rule, can we tell in advance which starts share an endpoint?

\disub{sec9.5}{9.5 A single decision table that preserves an allocation}{9.5 A single decision table that preserves an allocation}

Write $D$ for division, $J$ for juxtaposition, and $X$ for explicit multiplication. Compare the top pending operator with the incoming one. On decision $L$, complete the pending operation and repeat the comparison. On $R$, push the incoming operator onto the stack. Also push it if no operator is pending. At the end of the input, complete the operations from the top down. Each of the nine ordered pairs of operators receives one of the decisions $L,R$. We use one of the resulting $2^9=512$ tables for all formulas.

Which entries of the table are needed to preserve a particular allocation? For $8\div2=4$, we have $4\cdot(1/2)=4\cdot(2/4)$. To see whether the same multiplication mark $\sigma$ can express both sides of this equality, compare the following formulas. Evaluate each parenthesized sum first and treat it as a single input.

\deqn{A_\sigma=8\div2\,\sigma\,(1+1),\qquad
B_\sigma=8\div2\,\sigma\,(2+2)\times2.}

Let {\bfseries\color{Deep}H} be the condition that $A_\sigma=B_\sigma$ for at least one $\sigma\in\{J,X\}$.

{\bfseries\color{Deep}Proposition 9.4.} Under a common decision table, the following three conditions are equivalent.

\begin{enumerate}
\item H holds.
\item $DJ=R$, $JX=L$, and $DX=L$.
\item For all positive $a,b,c$, we have $a\div bc\times bc=a$.\end{enumerate}

{\bfseries\color{Deep}Proof.} The products of the inputs are 32 and 128. By \inpaper{sec1}{§1}, equal outputs require the divisor to double. The possible divisors are 2 and 4 in the first formula and 2, 8, and 16 in the second. Thus the only possibility is $4\to8$. The second formula must group $2\cdot4$ and leave the final 2 outside. With $\sigma=X$, the table would have to defer division at the first $DX$, then complete the product on reaching the next $X$ and complete the division at the same comparison $DX$. A single table cannot do this. With $\sigma=J$, it must defer division at $DJ$, complete the multiplication at $JX$, and then complete the division at $DX$. These three decisions give the value 2 in both formulas.

Now let $V$ be the actual divisor in $a\div bc\times bc$. The output is $a(bc/V)^2$. For this to equal $a$ on all positive inputs, we must have $V=bc$. Since the table is independent of the input values, the division must close immediately after the first $bc$, which requires exactly the three entries above. $\square$

Three of the nine entries are fixed and the other six are free, so 64 tables satisfy H. In \inpaper{sec16}{§16} we drop the common-table assumption and ask what this comparison still determines when each formula is grouped independently.

\disub{sec9.6}{9.6 What the signs reveal about the length of a run of juxtapositions}{9.6 What the signs reveal about the length of a run of juxtapositions}

Which endpoints can we infer from the sign sequence without knowing which of the 64 tables was used? Consider a sign sequence realized by some table satisfying H and some assignment of marks. The observer knows only the set $\Delta$ of division positions, the multiplication positions, and the sequence of signs of the output exponents. Both the table and the choice of $J$ or $X$ for each multiplication are unknown. Suppose that division gap $i$ is followed by $r_i$ multiplications before the next division or the end of the formula. Write $\ell_i$ for the length of the initial run of $J$ marks among them.

An incoming $X$ closes all open divisions by $JX=DX=L$. No open division lies below an earlier $X$ on the stack. An incoming $J$ closes no division because $DJ=R$. For an incoming $D$ there are three cases.

\begin{datatable}
\begin{longtable}{@{}>{\RaggedRight\arraybackslash}p{108.80pt}>{\RaggedRight\arraybackslash}p{343.44pt}@{}}
\toprule
\rowcolor{Pale} {\sffamily\bfseries\color{Deep}Decisions} & {\sffamily\bfseries\color{Deep}Divisions closed before the new one opens} \\
\midrule\endhead
$DD=R$ & None. \\
\addlinespace[1.5pt]
$DD=JD=L$ & The sole open division, if any. \\
\addlinespace[1.5pt]
$DD=L,\ JD=R$ & The preceding division, and only if the two divisions are consecutive. \\
\bottomrule
\end{longtable}
\end{datatable}

In the second case the previous division closes before the new one opens, so two divisions never remain open together. In the third case two divisions can remain open together only if a $J$ separates them, and that $J$ stays on the stack when a new $D$ arrives. Thus at most one division closes before a new one opens. Exactly one closes if the signs on the two sides agree, and none if they differ.

If $s_{i+1}=-1$, the sign turns positive at the first $X$, determining $\ell_i$. If it never turns positive, then $\ell_i=r_i$. Now consider a segment with $r_i>0$ and $s_{i+1}=+1$. A division has just opened, so the number of open divisions is positive and even. Even if an $X$ reduces this number to zero, the sign remains unchanged. If another division follows, the sign immediately after it is negative in either case. Indeed, an intervening $X$ leaves no division open. If all the marks are $J$, then $DD=R$ or $JD=R$, so another division opens while all previous ones remain open. Under $DD=JD=L$ the depth could never have been positive and even in the first place.

Thus the only choices left are

\deqn{I=\{i\in\Delta:r_i>0,\ s_{i+1}=+1\},\qquad
0\le\ell_i\le r_i\quad(i\in I).}

Keep a table that realizes the given sign sequence. After $i$, put $\ell_i$ copies of $J$ and change all remaining multiplication marks in the segment to $X$. Once the next division opens, the new division is on top and the number of divisions below it has the same parity as before. From then on, the table above gives the same number of closures before each new division, and an $X$ closes all open divisions. Hence the choices can be varied independently.

{\bfseries\color{Deep}Theorem 9.5.} In the baseline list obtained by setting every free $\ell_i$ to zero, let $S_i$ be the set of starts whose edges end together at $i+1$, and let $g_i$ be its size. In the decision table model satisfying H, the number of possible endpoint lists and the minimum number of rounds with unrestricted colors are, respectively,

\deqn{\prod_{i\in I}(r_i+1),\qquad
\max_{i\in I}\left\lceil\log_{g_i+1}(r_i+1)\right\rceil.}

If $I$ is empty, there is one list and no probe is needed.

{\bfseries\color{Deep}Proof.} The sets $S_i$ are disjoint, and each $g_i$ is positive and even. Delaying the closure of an earlier group leaves it below the later divisions on the stack. Whenever an incoming division closes one division, it immediately opens another, so the process never reaches farther down the stack. Thus all divisions opened at the starts in $S_i$ are still open. If $\ell_i<r_i$, they close together at $i+1+\ell_i$, just before the first $X$. If all the marks are $J$, the next division is pushed first, and the group closes together just before the first subsequent $X$ or at the end of the formula. If there is no next division, the group runs to the end.

The values of $\ell_i$ and the sign sequence determine when an $X$ closes all divisions and when an incoming division closes one. Any other table with this same record gives the same endpoint list. Conversely, changing $\ell_i$ changes where $S_i$ closes, proving the first formula.

Fix all other choices at zero and vary only $\ell_i$. All endpoints outside $S_i$ remain fixed. In one round the color of the shared endpoint can match one of the $g_i$ start colors or differ from them all, giving at most $g_i+1$ branches. Hence the second formula is a lower bound.

To attain it, assign the starts in each $S_i$ distinct colors numbered $1,\ldots,g_i$, reserving these colors exclusively for that group. Assign the short endpoints $i+1,\ldots,i+r_i$ distinct nonzero numbers in base $(g_i+1)$, using as many digits as there are rounds. In each round use the reserved color indicated by the corresponding digit. Use a common color for digit 0 and for all unassigned positions. Short endpoints precede multiplications, so none is a start. If all marks are $J$ and the group closes farther on, the endpoint never carries a color reserved for that group and is read as the all-zero number. This recovers all $\ell_i$ simultaneously. $\square$

\disub{sec9.7}{9.7 Probes that can be fixed before any response}{9.7 Probes that can be fixed before any response}

In the decision table model satisfying H, let $N_H(q,k)$ be the greatest length for which recovery is guaranteed in every sign class within $q$ rounds, with at most $k$ unrestricted rounds on each response path.

{\bfseries\color{Deep}Corollary 9.6.} In this model, even with all probes fixed in advance, for $0\le k\le q$ we have

\deqn{N_H(q,k)=2+2^{q-k}3^k.}

Adapting the probes to earlier responses cannot extend this length.

{\bfseries\color{Deep}Proof.} Choose two starts in each $S_i$ and give them colors 0 and 1 in every round. These two edges always close together. Each possible endpoint is either the last position or a position from 3 onward immediately preceding a multiplication. Thus their colors never conflict with the start colors of any other group. Give these positions distinct addresses with $q-k$ binary digits and $k$ ternary digits. In each round read one digit by determining which start color the endpoint matches or whether it differs from both. Only the first two outcomes are possible in a two-color round. If the shared endpoint of the group is $e_i$, then $\ell_i=\min(r_i,e_i-i-1)$, giving full recovery.

Conversely, take a formula with divisions only at the first two gaps and a table satisfying H with $DD=R$. For the signs $(+,-,+,\ldots,+)$, both divisors may end together anywhere in $3,\ldots,n$. There are at most two branches with two colors and at most three even with unrestricted colors, so the lower bound of \inpaper{sec6}{§6} applies unchanged. $\square$

With three unrestricted rounds, both the general model and the H model guarantee recovery on up to 29 inputs. In the H model, before any probe we can identify two starts in each $S_i$ that must close together and fix all three colorings at once. The construction in \inpaper{sec7}{§7} that guarantees the same length in the general model uses earlier responses. Whether three colorings fixed in advance can also guarantee recovery on 29 inputs in the general model remains open.

We now allow all parenthesizations again and erase the start labels from the probe record. For the three formulas of \inpaper{sec3}{§3}, can we still distinguish the two calculations separated earlier if we retain only the parity of the number of changed divisors?

\diheading{sec10}{§10 Did an odd number of divisors change?}{Section 10}{\textcolor{Teal}{10}\quad Did an odd number of divisors change?}

\disub{sec10.1}{10.1 Distinctions lost with two colors}{10.1 Distinctions lost with two colors}

In \inpaper{sec3}{§3} all three divisors changed in $A$ and $B$, and only the last changed in $C$. Suppose we keep just one indicator light that comes on when an odd number of divisors change. It lights up for all three formulas. Can a different choice of inputs make the light distinguish $C$?

In \inpaper{sec10}{§§10}–12 we know the operator sequence and the exponent signs in advance and compare every probe with the same positive baseline input. Each probe preserves the output $Q$ and places no restriction on the product $\Pi$ of the inputs. We exclude from the round count the preliminary reading of the signs and the computation of the colorings. Within a class, identical divisor endpoint lists give identical responses to every probe, so we count one candidate per list.

For candidate $G$, assigning color $u_j$ to position $j$ gives the single bit

\deqn{R_G(u)=\bigoplus_{i\in\Delta}[u_i\ne u_{e_i(G)}].}

Here $\oplus$ denotes addition modulo 2. Setting $B_0=1$ and $B_j=2^{u_j-u_n}$ gives $B_n=1$ whatever the last color. The formula in \inpaper{sec3}{§3} converts this coloring into actual input multipliers.

{\bfseries\color{Deep}Proposition 10.1.} With only two colors, every candidate in a class returns the same parity. With three colors, a single probe tells whether an odd number of edges join two disjoint sets $X,Y$.

{\bfseries\color{Deep}Proof.} Count only edges corresponding to actual divisions. Let $c_j$ be the number ending at $j$ and $d_j=[j\in\Delta]$ the number starting there. Setting $k_{n+1}=0$, $s_{n+1}=1$, and $d_n=0$ extends the recurrence $k_{j+1}=k_j-c_j+d_j$ of \inpaper{sec4.2}{§4.2} to the last position. Thus $s_j=(-1)^{k_j}$ gives

\deqn{c_j+d_j\equiv [s_j\ne s_{j+1}]\pmod 2.}

Let $X$ be the set of positions of one color. The degree sum over this set counts each internal edge twice and each edge with exactly one endpoint in the set once. With two colors only the latter edges contribute to the response, so $R_G=\bigoplus_{j\in X}[s_j\ne s_{j+1}]$. The known sign sequence and the chosen coloring determine the right-hand side. Even if we adapt the two-color assignment to previous responses, all candidates in a class give identical answers throughout.

Now use three different colors for the two sets $X,Y$ and their complement. Using the preceding formula to cancel the contribution of edges between $X\cup Y$ and its complement gives

\deqn{R_G\oplus\bigoplus_{j\in X\cup Y}[s_j\ne s_{j+1}]
=\mathbf 1_X^\top A_G\mathbf 1_Y
\pmod2,}

where $A_G$ is the adjacency matrix obtained by ignoring edge directions. The right-hand side counts one for each edge joining the two sets. $\square$

With two colors, keeping track of the direction of each sign change also gives the product of the divisor multipliers. For $t>0$, $t\ne1$, set $B_j=t^{u_j}$ with $u_j\in\{0,1\}$ and $u_0=u_n=0$. By \inpaper{sec1}{§1} the product of the direct divisors equals the product of the inputs with negative exponents, so

\deqn{\prod_{i\in\Delta}\rho_i=t^m,\qquad
 m=\sum_{j:s_j=-1}(u_{j-1}-u_j)
   =\tfrac12\sum_{j=1}^n u_j(s_j-s_{j+1}).}

The last equality follows by collecting coefficients of $u_j$. Taking the parity of $m$ gives the two-color formula of Proposition 10.1. For example, in the pump formula $L$ of \inpaper{sec1}{§1}, giving color 1 only to position 3 yields $m=1$ even though the divisors corresponding to both incoming edges and the one outgoing edge all change.

When the individual divisor bits are available, this parity provides a check for transmission errors. An odd number of flipped bits causes a mismatch, while an even number goes undetected. If the location of one missing bit is known and the others are correct, we can also recover its value. If the error location is unknown, however, flipping the second bit of $111$ for $L$ in the probe of \inpaper{sec1}{§1} and flipping the first bit of $001$ for $R$ both give $101$. As in \inpaper{sec2}{§2}, the minimum round counts below assume accurate responses.

\disub{sec10.2}{10.2 Testing the three formulas again on common inputs}{10.2 Testing the three formulas again on common inputs}

Let us add a third color for the three formulas of \inpaper{sec2}{§2}, all of which lit the indicator in the first probe.

\deqn{A=\frac{(ab)/(c/d)}{e},\qquad
 B=\frac{a\bigl(b/(c/d)\bigr)}{e},\qquad
 C=\frac{ab}{c/(d/e)} .}

The baseline input is $(2,4,2,2,2)$. The first probe uses $(4,2,2,4,4)$ as in \inpaper{sec3}{§3}, and the second uses $(4,8,4,2,4)$. The corresponding prefix levels are $(2,1,1,2,1)$ and $(2,4,2,2,1)$. Both probes keep the output of all three formulas at 4. In the table, the bits to the left of each arrow are calculated separately for the divisors. The indicator shows only the single bit to the right.

\begin{datatable}
\begin{longtable}{@{}>{\RaggedRight\arraybackslash}p{84.33pt}>{\RaggedRight\arraybackslash}p{137.03pt}>{\RaggedRight\arraybackslash}p{100.64pt}>{\RaggedRight\arraybackslash}p{115.84pt}@{}}
\toprule
\rowcolor{Pale} {\sffamily\bfseries\color{Deep}Formula} & {\sffamily\bfseries\color{Deep}Divisor endpoints} & {\sffamily\bfseries\color{Deep}First probe} & {\sffamily\bfseries\color{Deep}Second probe} \\
\midrule\endhead
$A$ & $(4,4,5)$ & $111\to1$ & $101\to0$ \\
\addlinespace[1.5pt]
$B$ & $(4,4,5)$ & $111\to1$ & $101\to0$ \\
\addlinespace[1.5pt]
$C$ & $(5,5,5)$ & $001\to1$ & $111\to1$ \\
\bottomrule
\end{longtable}
\end{datatable}

The first two divisions are at gaps 2 and 3. If the two start colors agree, their responses cancel in the sum whatever the color of the shared endpoint. If they differ, the sum of the two responses is odd precisely when the shared endpoint has one of those two colors. Thus $C$ separates if and only if $B_2\ne B_3$ and exactly one of $B_4,B_5$ belongs to $\{B_2,B_3\}$. The last edge $4\to5$ is common to all three formulas. In the second probe $B_2=4$ and $B_3=2$, and only $B_4=2$ matches one of these levels, so the light comes on only for $C$.

In the pump formulas of \inpaper{sec1}{§1}, the first two divisors share endpoint 3 in $L$ and endpoint 4 in $R$. Shifting the indices in the preceding condition back by one gives $B_1\ne B_2$, with exactly one of $B_3,B_4$ in $\{B_1,B_2\}$. The four positions use three colors. Since $B_1\ne B_2$ and $B_3\ne B_4$, both the time per tonne for one pump $b$ and the number of sites $d$ change. For example, the prefix levels $(2,1,1/2,1)$ give input multipliers $(2,2,1/2,1/2)$. Changing the baseline input $(6,4,8,2)$ to $(12,8,4,1)$ still yields six tonnes per site. The responses are $111$ for $L$ and $101$ for $R$, so only $L$ lights the indicator. Here $X=\{1\}$ and $Y=\{3\}$, so the coloring asks directly whether the first divisor ends at position 3. Comparing the actual divisor multipliers in the two probes shows why the parities differ only with three colors.

\begin{datatable}
\begin{longtable}{@{}>{\RaggedRight\arraybackslash}p{94.60pt}>{\RaggedRight\arraybackslash}p{124.44pt}>{\RaggedRight\arraybackslash}p{125.52pt}>{\RaggedRight\arraybackslash}p{93.28pt}@{}}
\toprule
\rowcolor{Pale} {\sffamily\bfseries\color{Deep}Input multipliers} & {\sffamily\bfseries\color{Deep}Divisor multipliers in $L$} & {\sffamily\bfseries\color{Deep}Divisor multipliers in $R$} & {\sffamily\bfseries\color{Deep}Parities for $L,R$} \\
\midrule\endhead
$(1,1,2,2)$ & $(1/2,2,2)$ & $(1,1,2)$ & $1,1$ \\
\addlinespace[1.5pt]
$(2,2,1/2,1/2)$ & $(4,1/2,1/2)$ & $(2,1,1/2)$ & $1,0$ \\
\bottomrule
\end{longtable}
\end{datatable}

The second probe even preserves the product of the four inputs. Since the two valid responses $111$ and $101$ differ in just one bit, the error check for two colors no longer applies directly.

In the test for the first divisor of the pump formulas, replace position 3 by a set of positions. We can then ask whether one divisor ends in a specified set. How many rounds do we save, if any, by combining several such queries instead of asking them one at a time?

\diheading{sec11}{§11 Candidate counts and the choice of queries}{Section 11}{\textcolor{Teal}{11}\quad Candidate counts and the choice of queries}

\disub{sec11.1}{11.1 Reading five endpoints from three bits}{11.1 Reading five endpoints from three bits}

In Proposition 10.1 take $X=\{i\}$ with $i\in\Delta$ and choose $Y\subseteq\{i+1,\ldots,n\}$. Every edge points to the right and only one starts at $i$, so the corrected response is $[e_i\in Y]$. If a shared endpoint has $m$ possible positions, give them distinct binary addresses and let $Y$ for each bit consist of the positions where that bit is 1. Then $\lceil\log_2 m\rceil$ rounds suffice, and one bit per round makes any smaller number impossible.

Can we still attain the lower bound from the candidate count when we must find several endpoints at once? With six inputs joined entirely by divisions and signs $(+,-,+,-,+,-)$, the number of divisions closing at each position before the last is even. There are seven possible lists. Fix the three colorings $000120$, $010220$, and $012010$ in advance. The last color is always 0, so $B_j=2^{u_j}$, and the ratio of successive prefix levels raised to the power $s_j$ gives the multiplier for input $j$.

\begin{datatable}
\begin{longtable}{@{}>{\RaggedRight\arraybackslash}p{79.40pt}>{\RaggedRight\arraybackslash}p{84.73pt}>{\RaggedRight\arraybackslash}p{117.09pt}>{\RaggedRight\arraybackslash}p{156.62pt}@{}}
\toprule
\rowcolor{Pale} {\sffamily\bfseries\color{Deep}Probe} & {\sffamily\bfseries\color{Deep}Coloring} & {\sffamily\bfseries\color{Deep}Prefix levels} & {\sffamily\bfseries\color{Deep}Input multipliers} \\
\midrule\endhead
First & $000120$ & $(1,1,1,2,4,1)$ & $(1,1,1,1/2,2,4)$ \\
\addlinespace[1.5pt]
Second & $010220$ & $(1,2,1,4,4,1)$ & $(1,1/2,1/2,1/4,1,4)$ \\
\addlinespace[1.5pt]
Third & $012010$ & $(1,2,4,1,2,1)$ & $(1,1/2,2,4,2,2)$ \\
\bottomrule
\end{longtable}
\end{datatable}

Each probe entry gives the predicted change bits in gap order and the number of ones. We observe only the three bits in the last column.

\begin{datatable}
\begin{longtable}{@{}>{\RaggedRight\arraybackslash}p{142.65pt}>{\RaggedRight\arraybackslash}p{69.19pt}>{\RaggedRight\arraybackslash}p{69.19pt}>{\RaggedRight\arraybackslash}p{69.19pt}>{\RaggedRight\arraybackslash}p{80.43pt}@{}}
\toprule
\rowcolor{Pale} {\sffamily\bfseries\color{Deep}Five endpoints $(e_1,\ldots,e_5)$} & {\sffamily\bfseries\color{Deep}First} & {\sffamily\bfseries\color{Deep}Second} & {\sffamily\bfseries\color{Deep}Third} & {\sffamily\bfseries\color{Deep}Parity record} \\
\midrule\endhead
$(6,6,6,6,6)$ & $00011$ · 2 & $01011$ · 3 & $01101$ · 3 & $011$ \\
\addlinespace[1.5pt]
$(6,6,5,5,6)$ & $00111$ · 3 & $01101$ · 3 & $01111$ · 4 & $110$ \\
\addlinespace[1.5pt]
$(6,4,4,6,6)$ & $01111$ · 4 & $01111$ · 4 & $01101$ · 3 & $001$ \\
\addlinespace[1.5pt]
$(3,3,6,6,6)$ & $00011$ · 2 & $01011$ · 3 & $11101$ · 4 & $010$ \\
\addlinespace[1.5pt]
$(5,5,5,5,6)$ & $11111$ · 5 & $11101$ · 4 & $10111$ · 4 & $100$ \\
\addlinespace[1.5pt]
{\bfseries\color{Deep}$(5,4,4,5,6)$} & $11111$ · 5 & $11101$ · 4 & $11111$ · 5 & {\bfseries\color{Deep}$101$} \\
\addlinespace[1.5pt]
$(3,3,5,5,6)$ & $00111$ · 3 & $01101$ · 3 & $11111$ · 5 & $111$ \\
\bottomrule
\end{longtable}
\end{datatable}

If the first bit is 1, four candidates remain. A second bit of 0 leaves the rows $100$ and $101$. If the third bit is 1, the endpoints are $(5,4,4,5,6)$. In the second probe for this candidate, $4\to5$ is the only edge with matching colors at its two ends. The other four divisors change, so the light stays off. All seven rows have distinct three-bit records, and two probes give only four possible records, so three probes are optimal. In the model of \inpaper{sec7}{§7}, which reports every divisor bit, even the worst case on six inputs takes only two rounds.

We checked the two-color formula of Proposition 10.1 in 7,616,356 cases on 64,978 operator-labeled binary trees with two to eight inputs, excluding duplicates under color exchange. On the same trees we chose every actual division gap $i$ and every nonempty set $Y$ to its right. In all 7,329,965 cases the corrected parity agreed with $[e_i\in Y]$. The latter count covers only queries about a single endpoint.

The seven candidates above all came from one class. How many classes require any probing? For $a=n-1\ge1$ gaps, the total number of classes and the number with a single endpoint list, hence requiring no probes, are respectively

\deqn{\binom{2a}{a},\qquad
\frac{6a}{(a+1)(a+2)}\binom{2a}{a}.}

Appendix A derives both counts. We now compare two classes of the same size to see whether their optimal round counts also agree.

\disub{sec11.2}{11.2 Four ways to distinguish thirty candidates}{11.2 Four ways to distinguish thirty candidates}

A {\bfseries\color{Deep}single-endpoint query} asks whether the endpoint $e_i$ of one divisor belongs to a set $Y$. A {\bfseries\color{Deep}general query} reads the parity from any three-color assignment. Proposition 10.1 makes every single-endpoint query a general query as well. A {\bfseries\color{Deep}fixed design} specifies all probes in advance once the signs are known. An {\bfseries\color{Deep}adaptive design} may use earlier responses to choose the next probe.

Each class has 30 candidates, so at least five rounds are needed. The table gives the minimum number of rounds for each class under the four designs.

\begin{datatable}
\begin{longtable}{@{}>{\RaggedRight\arraybackslash}p{171.07pt}>{\RaggedLeft\arraybackslash}p{54.01pt}>{\RaggedLeft\arraybackslash}p{69.24pt}>{\RaggedLeft\arraybackslash}p{60.55pt}>{\RaggedLeft\arraybackslash}p{75.78pt}@{}}
\toprule
\rowcolor{Pale} {\sffamily\bfseries\color{Deep}Pure division sign class} & {\sffamily\bfseries\color{Deep}Single, fixed} & {\sffamily\bfseries\color{Deep}Single, adaptive} & {\sffamily\bfseries\color{Deep}General, fixed} & {\sffamily\bfseries\color{Deep}General, adaptive} \\
\midrule\endhead
8 inputs, alternating signs throughout & 6 & {\bfseries\color{Deep}5} & {\bfseries\color{Deep}5} & {\bfseries\color{Deep}5} \\
\addlinespace[1.5pt]
13 inputs, positive only at 1, 3, and 11 & 6 & 6 & 6 & {\bfseries\color{Deep}5} \\
\bottomrule
\end{longtable}
\end{datatable}

{\bfseries\color{Deep}Proposition 11.1.} The minima for the four designs in these two classes are as displayed in the table.

{\bfseries\color{Deep}Proof. Eight inputs.} In pure division with signs \texttt{+-+-+-+-}, there are 30 possible endpoint lists. Suppose that five fixed single-endpoint queries distinguish them. For {\bfseries\color{Deep}every query}, at most 16 candidates can give the same answer, since fixing that bit leaves only 16 possible records for the other four. Thus each query must split the candidates 14 to 16, 15 to 15, or 16 to 14.

The candidates $(8,8,8,8,8,8,8)$ and $(8,8,8,8,7,7,8)$ differ only in $e_5,e_6$. The following counts give the distribution of each of these endpoints.

\begin{datatable}
\begin{longtable}{@{}>{\Centering\arraybackslash}p{106.50pt}>{\RaggedLeft\arraybackslash}p{110.45pt}>{\RaggedLeft\arraybackslash}p{110.45pt}>{\RaggedLeft\arraybackslash}p{110.45pt}@{}}
\toprule
\rowcolor{Pale} {\sffamily\bfseries\color{Deep}Endpoint} & {\sffamily\bfseries\color{Deep}Ends at 6} & {\sffamily\bfseries\color{Deep}Ends at 7} & {\sffamily\bfseries\color{Deep}Ends at 8} \\
\midrule\endhead
$e_5$ & 11 & 12 & 7 \\
\addlinespace[1.5pt]
$e_6$ & 0 & 18 & 12 \\
\bottomrule
\end{longtable}
\end{datatable}

All candidates with the same value of an endpoint give the same answer to a query about it. Thus the smaller branch has size 0, 7, 11, or 12 for a query about $e_5$, and 0 or 12 for a query about $e_6$. If five fixed queries omit both $e_5$ and $e_6$, the two candidates above remain indistinguishable. Querying either one leaves at least $30-12=18$ candidates on one branch, too many for the other four queries to separate. Either way, five fixed single-endpoint queries are insufficient.

Write $(i,Y)$ for the single-endpoint query asking whether $e_i\in Y$. The following six fixed queries give 30 distinct records.

\deqn{\begin{aligned}
 &(6,\{7\}),\quad (4,\{6,7\}),\quad (4,\{5,7\}),\\
 &(2,\{4,5,6,7\}),\quad (2,\{3,6,7\}),\quad (2,\{3,5,7\}).
\end{aligned}}

For a fixed design with general queries, use the five colorings \texttt{12221020}, \texttt{12020120}, \texttt{12012000}, \texttt{11210120}, \texttt{00102020}. Both designs give 30 distinct records.

Five single-endpoint queries also suffice if we adapt them to the responses. The following recursion verifies the claim for this finite class. Generate the 30 lists on seven gaps in the order of closure described in \inpaper{sec4}{§4}. Let $S$ denote the set of remaining rows and $t$ the number of rounds left. Return success for at most one row and failure for $|S|>2^t$. In each column, try every nonempty proper subset of the endpoint values present. Skip subsets containing the minimum value to avoid duplicating a split with the answers exchanged. Split the rows according to membership of the column value in the chosen subset. Return success if any choice permits full separation within $t-1$ rounds on each branch. The initial state $(|S|,t)=(30,5)$ succeeds. To verify the two fixed designs above, apply the respective column queries or parity formulas to the same 30 rows and count distinct records.

{\bfseries\color{Deep}How many distinct records can five fixed single-endpoint queries produce?} Applying the six fixed single-endpoint queries above in order increases the number of distinct records through $1,2,4,7,14,26,30$. Can five queries yield more than 26 records?

Use the 30 lists as rows. For each $i$, choose a subset $Y$ of the endpoint values that actually occur and form the column $[e_i\in Y]$. Discard constant columns and complement any column whose first entry is 1, keeping each split only once. Choose five distinct columns and count the distinct five-bit records across the 30 rows. This gives the following table. Including a constant column or repeating a split yields at most 16 records.

\begin{datatable}
\begin{longtable}{@{}>{\RaggedRight\arraybackslash}p{127.25pt}>{\RaggedLeft\arraybackslash}p{57.25pt}>{\RaggedLeft\arraybackslash}p{133.47pt}>{\RaggedLeft\arraybackslash}p{119.86pt}@{}}
\toprule
\rowcolor{Pale} {\sffamily\bfseries\color{Deep}Smaller branch size} & {\sffamily\bfseries\color{Deep}Splits} & {\sffamily\bfseries\color{Deep}Choices of five splits} & {\sffamily\bfseries\color{Deep}Maximum records} \\
\midrule\endhead
At least 14 & 11 & 462 & 18 \\
\addlinespace[1.5pt]
At least 12 & 24 & 42,504 & 27 \\
\addlinespace[1.5pt]
At least 1 & 62 & 6,471,002 & 27 \\
\bottomrule
\end{longtable}
\end{datatable}

For any bit whose smaller branch has size $s$, the other branch gives at most 16 records on the remaining four bits, so the total is at most $s+16$. Thus to decide whether 28 records are possible, it suffices to search through the second row of the table. Up to reordering the splits and exchanging the answers, exactly two designs attain the overall maximum of 27.

\begin{datatable}
\begin{longtable}{@{}>{\RaggedLeft\arraybackslash}p{48.17pt}>{\RaggedRight\arraybackslash}p{132.57pt}>{\RaggedLeft\arraybackslash}p{74.19pt}>{\RaggedLeft\arraybackslash}p{83.02pt}>{\RaggedLeft\arraybackslash}p{92.69pt}@{}}
\toprule
\rowcolor{Pale} {\sffamily\bfseries\color{Deep}Round} & {\sffamily\bfseries\color{Deep}Query in the first design} & {\sffamily\bfseries\color{Deep}Yes answers} & {\sffamily\bfseries\color{Deep}Correction bit} & {\sffamily\bfseries\color{Deep}Records to date} \\
\midrule\endhead
1 & $e_1=8$ & 12 & 0 & 2 \\
\addlinespace[1.5pt]
2 & $e_2\in\{4,6,7\}$ & 14 & 0 & 4 \\
\addlinespace[1.5pt]
3 & $e_3\in\{4,8\}$ & 13 & 1 & 8 \\
\addlinespace[1.5pt]
4 & $e_4\in\{6,7\}$ & 13 & 1 & 16 \\
\addlinespace[1.5pt]
5 & $e_5\in\{6,8\}$ & 18 & 1 & 27 \\
\addlinespace[1.5pt]
6 & $e_2\in\{3,6\}$ & 11 & 1 & 30 \\
\bottomrule
\end{longtable}
\end{datatable}

The sign changes at every step here, including the step from $s_8$ to $s_9=+1$, so the correction bit is the parity of $1+|Y|$. Add it modulo 2 to the indicator bit to read a yes as 1. After five probes, each of $00000$ and $00001$ leaves two candidates with $e_2=3,5$, and $01011$ leaves two with $e_2=6,7$. Each of the other 24 records identifies a single candidate, so the sixth query resolves all remaining pairs. This ordering maximizes the record count at every step.

The second design adds only the element 5 to the set in the second query, asking whether $e_2\in\{4,5,6,7\}$. The correction bits change from $001111$ to $011111$. After five rounds, the following three pairs share records.

\begin{datatable}
\begin{longtable}{@{}>{\RaggedRight\arraybackslash}p{70.02pt}>{\RaggedRight\arraybackslash}p{127.81pt}>{\RaggedRight\arraybackslash}p{141.95pt}>{\RaggedRight\arraybackslash}p{98.07pt}@{}}
\toprule
\rowcolor{Pale} {\sffamily\bfseries\color{Deep}Record} & {\sffamily\bfseries\color{Deep}First endpoint list} & {\sffamily\bfseries\color{Deep}Second endpoint list} & {\sffamily\bfseries\color{Deep}Values of $e_2$} \\
\midrule\endhead
$01000$ & $(5,5,5,5,7,7,8)$ & $(7,7,5,5,7,7,8)$ & $5,7$ \\
\addlinespace[1.5pt]
$01001$ & $(5,5,5,5,8,8,8)$ & $(7,6,5,5,6,7,8)$ & $5,6$ \\
\addlinespace[1.5pt]
$01011$ & $(7,6,6,6,6,7,8)$ & $(7,7,7,6,6,7,8)$ & $6,7$ \\
\bottomrule
\end{longtable}
\end{datatable}

The first pair differs only in $e_1,e_2$, and the last only in $e_2,e_3$. A single query that separates both must therefore ask about $e_2$. But any binary split of $5,6,7$ gives the same answer to at least two values. Reusing the sixth query of the first design separates only the two pairs containing 6. Adding a sixth fixed single-endpoint query to this design therefore yields at most 29 records. Both designs yield 27 records after five rounds, yet only the first permits one more fixed single-endpoint query to separate all the remaining pairs. In all 180 multiplier calculations for the six queries of the first design on the 30 candidates, the corrected indicator bit agreed with the answer to the query.

\disub{sec11.3}{11.3 Why only the first query needs to combine endpoints on thirteen inputs}{11.3 Why only the first query needs to combine endpoints on thirteen inputs}

{\bfseries\color{Deep}Proof continued. Thirteen inputs.} Consider pure division with {\bfseries\color{Deep}positive signs only at positions 1, 3, and 11}. The four variable endpoints are $(e_1,e_2,e_9,e_{10})$. At every other gap the divisor ends at the next position.

\begin{datatable}
\begin{longtable}{@{}>{\RaggedRight\arraybackslash}p{183.32pt}>{\Centering\arraybackslash}p{162.31pt}>{\RaggedLeft\arraybackslash}p{99.41pt}@{}}
\toprule
\rowcolor{Pale} {\sffamily\bfseries\color{Deep}Form of the four endpoints} & {\sffamily\bfseries\color{Deep}Possible values} & {\sffamily\bfseries\color{Deep}Candidates} \\
\midrule\endhead
$(a,a,b,b)$ & $3\le a\le9$, $11\le b\le13$ & 21 \\
\addlinespace[1.5pt]
$(a,a,b,b)$ & $11\le b\le a\le13$ & 6 \\
\addlinespace[1.5pt]
$(a,10,10,a)$ & $11\le a\le13$ & 3 \\
\bottomrule
\end{longtable}
\end{datatable}

{\bfseries\color{Deep}Why are these three forms exhaustive?} Write $c_j$ for the number of divisors ending at position $j$. In pure division, for $j<n$ the count $c_j$ is odd if the adjacent signs agree and even if they differ. The most recently opened divisor closes first.

No divisor ends at position 2. At position 3, the first two divisors either end together or both remain open. At each position from 4 to 9, the divisor starting at the immediately preceding gap must end. If the first two divisors are still open, they too may end together there. The first row covers the case where the two end at any position from 3 to 9.

The arrival count at position 10 is even. If the first two divisors are still open, those at gaps 9 and 2 may end together at 10, giving the third row. If the first two extend past 10, the pair at gaps 9 and 10 must close before them or at the same time, giving the second row. The divisor at gap 11 must close at 12. The remaining pairs end at 11, 12, or 13 as the closure order permits.

{\bfseries\color{Deep}Five single-endpoint queries.} Of the 27 candidates in the first two rows of the table, remove the one with $a=11$ and consider just the remaining {\bfseries\color{Deep}26}. Eight rows are full, and the last has two cells.

\begin{datatable}
\begin{longtable}{@{}>{\Centering\arraybackslash}p{189.91pt}>{\Centering\arraybackslash}p{82.64pt}>{\Centering\arraybackslash}p{82.64pt}>{\Centering\arraybackslash}p{82.64pt}@{}}
\toprule
\rowcolor{Pale} {\sffamily\bfseries\color{Deep}$a$} & {\sffamily\bfseries\color{Deep}$b=11$} & {\sffamily\bfseries\color{Deep}$b=12$} & {\sffamily\bfseries\color{Deep}$b=13$} \\
\midrule\endhead
Each value from 3 to 9 & $\bullet$ & $\bullet$ & $\bullet$ \\
\addlinespace[1.5pt]
13 & $\bullet$ & $\bullet$ & $\bullet$ \\
\addlinespace[1.5pt]
12 & $\bullet$ & $\bullet$ &  \\
\bottomrule
\end{longtable}
\end{datatable}

A single-endpoint query selects either rows or columns. If we query columns first, the branch retaining at least two columns contains 16 or more candidates from the eight full rows and at least one from the last row. Four more queries cannot distinguish even 17 candidates. What if we query rows first?

{\bfseries\color{Deep}Querying rows first.} Distinguishing the candidates in $r$ full rows alone requires at least $\lceil\log_2 r\rceil+2$ single-endpoint queries. Answer each row query by keeping the side with more rows, and each column query by keeping the side with more columns, breaking ties arbitrarily. The candidates continue to form a rectangle, and both dimensions must shrink to one.

Suppose there are now $2^j$ full rows and one two-cell row, with $j+2$ queries left. A column query leaves at least $2^{j+1}+1$ candidates on the side containing two or more columns. A row query must split the full rows exactly in half, since otherwise the rectangle bound exceeds the remaining budget. The side containing the two-cell row presents the same problem one step smaller. In the end we would have to distinguish one full row and one two-cell row, five candidates in all, with two queries. This is impossible. Any five-round strategy using only single-endpoint queries for all 30 candidates would also separate these 26. Thus five such queries cannot suffice, even adaptively.

{\bfseries\color{Deep}Five fixed general queries.} Consider the same 26 candidates. The record for each candidate under five fixed probes has the form

\deqn{C(a,b)=F(a)\oplus G(b)}

because the two edges determined by $a$ and the two determined by $b$ contribute additively modulo 2. The remaining edges are common to every candidate, and we have absorbed their contribution into $F$. This representation holds even with unrestricted colors.

The three column records $G(11),G(12),G(13)$ must be distinct. Add $G(11)$ to every column and also to every row, making the column contributions $0,p,q$, where $p,q$ are distinct nonzero five-bit vectors. Each record $z$ belongs to the block

\deqn{\{z,\ z\oplus p,\ z\oplus q,\ z\oplus p\oplus q\}.}

Starting from any member gives the same four records, so the 32 possible records partition into eight blocks of four.

The three records of each full row lie in a single block. Two full rows cannot fit in one block, so the eight rows use all eight blocks, leaving just one place in each. {\bfseries\color{Deep}The two records of the last row must also lie in the same block.} No block can accommodate both.

Six fixed single-endpoint queries suffice. Read the 11 possible values of $e_2$ with four bits and the three values of $e_{10}$ with two. If $e_2=10$, then $e_1=e_{10}$ and $e_9=10$. Otherwise $e_1=e_2$ and $e_9=e_{10}$. The minima for adaptive single-endpoint queries and fixed general queries are therefore also six rounds each.

{\bfseries\color{Deep}Adapting the queries to the first response.} Take {\bfseries\color{Deep}\texttt{0111111110022}} as the first coloring. The observed parity is

\deqn{\boxed{R=[e_1\le11]\oplus[e_{10}\ge12].}}

The divisors at gaps 9 and 11 always change, so their contributions cancel. The sum for gaps 1 and 2 is odd exactly when $e_1\le11$, and gap 10 contributes 1 when $e_{10}\ge12$. All other contributions vanish. We need not read the two answers separately.

{\bfseries\color{Deep}Even parity leaves 16 candidates.} Fourteen arise by pairing each value $e_1=3,\ldots,9$ with the two choices $e_{10}=12,13$. The other two have $e_1=12,13$ and $e_{10}=11$. In three queries on $e_1$, distinguish the eight branches consisting of the seven singleton values and the set $\{12,13\}$. One final query on $e_{10}$ in the first seven branches or on $e_1$ in the last branch finishes the search.

{\bfseries\color{Deep}Odd parity leaves 14 candidates.} First ask whether $e_1\le9$, splitting the candidates into two groups of seven.

\begin{itemize}
\item If so, $e_{10}=11$. Distinguish the seven values of $e_1$ in three queries.
\item Otherwise, ask whether $e_2=10$. If so, distinguish the three values of $e_1=e_{10}$ in two queries.
\item If $e_2\ne10$, then $(e_1,e_{10})$ is one of $(13,13),(13,12),(12,12),(11,11)$. Ask whether $e_1=13$. If so, ask whether $e_{10}=13$. Otherwise, ask whether $e_1=12$.\end{itemize}

Only the first probe combines two conditions. Given its response, four more queries, each about a single divisor, distinguish all 30 candidates. This attains the information lower bound of five rounds. $\square$

The first response in this design is the uncorrected parity. We correct the subsequent single-endpoint responses using Proposition 10.1. We also performed 150 exact rational calculations, applying the actual input multipliers five times to each of 30 formulas. The first split was 16 to 14, identical response histories always led to the same next coloring, and all 30 final records were distinct.

\disub{sec11.4}{11.4 Lengths at which the first-round saving recurs}{11.4 Lengths at which the first-round saving recurs}

On thirteen inputs we saved one round by splitting rows and columns together in the first query and using its response to choose the next query. The same difference recurs if we keep the three columns at the end and increase the number of full rows at the beginning.

{\bfseries\color{Deep}Theorem 11.2.} For $k\ge3$ and $n=2^k+5$, there is a class requiring $k+2$ rounds with adaptive general queries and $k+3$ rounds with each of the other three designs.

{\bfseries\color{Deep}Proof.} Let $k\ge3$, $h=2^k$, and $n=h+5$. Take pure division with positive signs only at positions $1,3,n-2$ and negative signs elsewhere. Set $T=n-3$, $U=n-2$, $V=n-1$, and $Z=n$. Here $U$ denotes an endpoint position. Positions 9, 10, 11, 12, and 13 in the thirteen-input example become $T-1,T,U,V,Z$, respectively.

As on thirteen inputs, the first two divisors either end together at 3 or both remain open. At each position from 4 to $T-1$, the newly opened divisor ends, and the first two may also end together if still open. The signs and the closure order beyond this segment are unchanged. Thus $(e_1,e_2,e_{T-1},e_T)$ has the following three forms and counts.

\begin{datatable}
\begin{longtable}{@{}>{\Centering\arraybackslash}p{146.50pt}>{\Centering\arraybackslash}p{192.41pt}>{\RaggedLeft\arraybackslash}p{106.14pt}@{}}
\toprule
\rowcolor{Pale} {\sffamily\bfseries\color{Deep}Four endpoints} & {\sffamily\bfseries\color{Deep}Conditions} & {\sffamily\bfseries\color{Deep}Count} \\
\midrule\endhead
$(a,a,b,b)$ & $3\le a<T$, $U\le b\le Z$ & $3(h-1)$ \\
\addlinespace[1.5pt]
$(a,a,b,b)$ & $U\le b\le a\le Z$ & 6 \\
\addlinespace[1.5pt]
$(a,T,T,a)$ & $U\le a\le Z$ & 3 \\
\bottomrule
\end{longtable}
\end{datatable}

There are $3h+6$ candidates. Since $2h<3h+6\le4h$, the information lower bound is $k+2$ rounds.

\begin{itemize}
\item {\bfseries\color{Deep}Lower bound for adaptive single-endpoint queries.} Retain the $h$ full rows with $a=3,\ldots,T-1,Z$ and the two-cell row with $a=V$. The induction on rows and columns in \inpaper{sec11.3}{§11.3} applies unchanged.
\item {\bfseries\color{Deep}Lower bound for fixed general queries.} As in \inpaper{sec11.3}{§11.3}, the $4h$ records of length $k+2$ bits fall into $h$ blocks of four. Once the $h$ full rows occupy one block each, no block can fit both cells of the last row.
\item {\bfseries\color{Deep}Upper bound for fixed single-endpoint queries.} Reading the $h+3$ values of $e_2$ with $k+1$ bits and the three values of $e_T$ with two bits takes $k+3$ rounds.
\item {\bfseries\color{Deep}Upper bound for adaptive general queries.} The first coloring consists of one 0, then $h$ copies of 1, then \texttt{0022}. This gives $R=[e_1\le U]\oplus[e_T\ge V]$. For the $2h$ candidates of even parity, use $k$ rounds to distinguish $h$ branches and one final query to finish. For the $h+6$ candidates of odd parity, first ask whether $e_1<T$. If so, $h-1$ candidates remain and $k$ rounds suffice. Otherwise seven remain, and three queries suffice as on the odd branch of \inpaper{sec11.3}{§11.3}. Since $k\ge3$, the total including the first probe is at most $k+2$ rounds.\end{itemize}

Only the {\bfseries\color{Deep}adaptive general design} saves a round. The construction combines two queries only in the first probe. Allowing additional colors leaves the lower bounds unchanged. $\square$

Here are the counts for this family for $k=3,\ldots,8$. At each length we generated the candidates in closure order and checked the first split. For 13, 21, and 37 inputs we also reconstructed a parenthesized formula for each list and verified the result by exact rational arithmetic.

\begin{datatable}
\begin{longtable}{@{}>{\RaggedLeft\arraybackslash}p{28.72pt}>{\RaggedLeft\arraybackslash}p{98.16pt}>{\RaggedLeft\arraybackslash}p{70.20pt}>{\RaggedLeft\arraybackslash}p{66.77pt}>{\RaggedLeft\arraybackslash}p{75.14pt}>{\RaggedLeft\arraybackslash}p{84.46pt}@{}}
\toprule
\rowcolor{Pale} {\sffamily\bfseries\color{Deep}Inputs} & {\sffamily\bfseries\color{Deep}Candidates in the class} & {\sffamily\bfseries\color{Deep}First parity even} & {\sffamily\bfseries\color{Deep}First parity odd} & {\sffamily\bfseries\color{Deep}General, adaptive} & {\sffamily\bfseries\color{Deep}Other three designs} \\
\midrule\endhead
13 & 30 & 16 & 14 & 5 & 6 \\
\addlinespace[1.5pt]
21 & 54 & 32 & 22 & 6 & 7 \\
\addlinespace[1.5pt]
37 & 102 & 64 & 38 & 7 & 8 \\
\addlinespace[1.5pt]
69 & 198 & 128 & 70 & 8 & 9 \\
\addlinespace[1.5pt]
133 & 390 & 256 & 134 & 9 & 10 \\
\addlinespace[1.5pt]
261 & 774 & 512 & 262 & 10 & 11 \\
\bottomrule
\end{longtable}
\end{datatable}

In these classes, saving a round requires both the ability to combine queries and the freedom to choose the next query in light of the first response. If we fix only the length and consider the class requiring the most queries, how efficiently can we use the single bit of information?

\diheading{sec12}{§12 The one-bit information bound and the worst-case round count}{Section 12}{\textcolor{Teal}{12}\quad The one-bit information bound and the worst-case round count}

\disub{sec12.1}{12.1 The largest class}{12.1 The largest class}

Suppose the signs and operators are known and three colors are available. Let $W_\oplus(n)$ be the maximum over classes of the minimum number of adaptive general queries needed to recover all endpoints. Write $M(n)$ for the maximum number of candidates in a class. Throughout this section $\log$ denotes the base-2 logarithm.

Within a class, let $\mathcal S$ be the set of candidates consistent with previous responses and $\mathcal S_{u,b}$ the subset returning $b$ for coloring $u$. The minimum number of further rounds $t(\mathcal S)$ that guarantees recovery for every possible sequence of responses is zero if $|\mathcal S|\le1$. Otherwise

\deqn{t(\mathcal S)=1+\min_u\max_{b\in\{0,1\}}t(\mathcal S_{u,b}).}

We consider only colorings leaving candidates on both branches. Since we must succeed for either response, we choose the first query to minimize the time on the slower branch. On each branch we may choose the next query afresh to suit the remaining candidates. Any two distinct lists differ in the endpoint at some gap, so a single-endpoint query from \inpaper{sec11.1}{§11.1} separates at least that pair. Thus the recursion terminates. With three colors we enumerate $\{0,1,2\}^n$. With unrestricted colors we enumerate all set partitions of the positions into color classes. This computation gives the minimum for one class, and $W_\oplus(n)$ is its maximum over all classes with three colors.

{\bfseries\color{Deep}Theorem 12.1.} Let $b=\lfloor(n-1)/2\rfloor$. The alternating sign class in pure division attains the maximum number of candidates, and

\deqn{M(n)=\frac{n-2b}{n}\binom{n+b-1}{b},\qquad
L(n)=\lceil\log M(n)\rceil\le W_\oplus(n).}

{\bfseries\color{Deep}Proof.} Let $p_j$ be the parity of $c_j$. Writing $c_j=p_j+2q_j$, we have $2\sum_{i\le j}q_i\le j-1$ for $j<n$. This gives an injection into the alternating sign class with division at every gap. Set $c_j^*=2q_j$ only for $j<n$ and close all remaining divisions at the last position. Since the original class determines $p_j$, we can recover the original arrival counts up to the penultimate position. At the last position all remaining edges close. Thus distinct lists have distinct images. We use this injection only for counting candidates.

In the alternating sign class, an even number close at each position before the last, and $n-1$ close in total, so $p_n=(n-1)\bmod 2$. Hence $\sum_{j=1}^n q_j=b$, and the closure sequence is feasible exactly when every partial sum of $1-2q_j$ is positive. Indeed, before the last position the condition is precisely $2\sum_{i\le j}q_i\le j-1$, and the final sum is $n-2b$.

For an integer sequence with entries at most 1 and sum $t>0$, exactly $t$ of its $n$ cyclic shifts, counted by their starting indices, have all partial sums positive. List the partial sums from the initial 0 to the sum just before the last term, and let $a$ be the minimum. Start immediately after the last visit to any of the levels $a,\ldots,a+t-1$. Since each step rises by at most 1, all later sums lie above that level, and after wrapping around we add $t$ to the original sums. Conversely, the level just before a valid start cannot recur later. If the minimum occurs earlier, the starting level must be less than $a+t$. A later minimum would violate positivity.

Thus counting starting indices for all $\binom{n+b-1}{b}$ sequences of nonnegative integers $q_j$ summing to $b$ gives the stated $M(n)$. Indeed, each sequence has $t$ valid starts, and each valid output sequence arises from $n$ pairs of a sequence and a starting index. We distinguish starting indices even for a periodic sequence.

Even with adaptive queries, a binary decision tree of depth $q$ has at most $2^q$ leaves, so $2^q\ge M(n)$ is necessary. $\square$

By Stirling's formula with $b=n/2+O(1)$, the binomial coefficient is $\Theta((3\sqrt3/2)^n/\sqrt n)$ and the prefactor is $\Theta(1/n)$. Thus

\deqn{\log M(n)=n\log(3\sqrt3/2)-\tfrac32\log n+O(1).}

Here $\log(3\sqrt3/2)=1.37744375\ldots$.

\disub{sec12.2}{12.2 Growth rates under restrictions on the queries}{12.2 Growth rates under restrictions on the queries}

The lower bound just obtained applies to all four designs. Requiring both that the probes be fixed in advance and that each query concern a single divisor changes even the growth rate of the required number of rounds.

{\bfseries\color{Deep}Theorem 12.2.} The worst-case round count for fixed single-endpoint queries is $\tfrac12 n\log n+O(n)$. For each of the other three designs it is $\Theta(n)$.

{\bfseries\color{Deep}Proof.} We compare the maxima of the classwise minimum round counts. Let $n\ge3$, $r=\lfloor n/2\rfloor$, and write $W_{\mathrm{sf}}(n)$ for this maximum under fixed single-endpoint queries. We prove

\deqn{\sum_{q=1}^{r}\lceil\log_2 q\rceil
\le W_{\mathrm{sf}}(n)\le
\left\lfloor\frac{n-1}{2}\right\rfloor\lceil\log_2(n-1)\rceil.}

{\bfseries\color{Deep}Lower bound.} Take the alternating sign class in pure division. For each $p$, construct a separate family of candidates in which only the shared endpoint of the two divisors at gaps $2p-1,2p$ varies. Suppose $2p<n$. End all earlier edges at $n$. Pair the later gaps as $(2p+1,2p+2),(2p+3,2p+4),\ldots$, closing each pair immediately after its second gap and any unpaired edge at $n$.

The two middle divisors can end together at any position in $2p+1,2p+3,\ldots$ below $n$ or at the last position $n$. No edges cross and every arrival count before the last position is even. This gives $r-p+1$ choices within the same sign class. Only queries about these two divisors can distinguish those candidates. A fixed list of queries must include enough queries for each of the disjoint gap pairs. Summing these requirements gives the lower bound. The term for $2p=n$ is zero.

{\bfseries\color{Deep}Upper bound.} Partition the actual division starts according to the sign of $s_{i+1}$ and read all divisor endpoints on the smaller side. Why does this suffice? Consider the first position at which two candidates close different numbers of divisors. The counts have the same parity and hence differ by at least two. The extra starts closed by the candidate with more closures are consecutive in the list of open starts. When a start opens, its rank from the bottom is the depth $k_{i+1}$ at that position, and its rank stays fixed while it is open. Thus this consecutive segment contains starts of both possible signs of $s_{i+1}$. Reading the endpoints for either sign separates the candidates.

The two bounds give $W_{\mathrm{sf}}(n)=\tfrac12n\log_2 n+O(n)$.

{\bfseries\color{Deep}Fixed general queries.} To show that the worst-case round count is $\Theta(n)$, fix a class of $m$ candidates. Choose an edge in the symmetric difference of the edge sets of two candidates and leave only the colors at its two ends unspecified. For any fixed assignment of the other colors, the product of response signs $(-1)^{R_G+R_{G'}}$ for the two candidates $G,G'$ is given by a $3\times3$ table obtained by changing row and column signs in the table with 1 on the diagonal and $-1$ elsewhere. If the column signs agree, every row sum has absolute value 1. If one column sign differs, these absolute values are 3, 1, 1 in some order. Even after changing row signs, the table sum is at most 5. Thus the candidates agree in at most seven of the nine cells. Draw $t$ independent probes in advance, assigning one of three colors independently and uniformly at each position. The probability that some pair remains indistinguishable is at most $\binom m2(7/9)^t$. We can make this less than 1 with $t=O(\log m)$. Since $M(n)$ grows exponentially by Theorem 12.1, both the worst-case upper and lower bounds are linear.

{\bfseries\color{Deep}Adaptive single-endpoint queries.} Write $c_j=p_j+2q_j$. At $j=1,2$ parity determines the number closing, and at the last position all remaining divisors close. Only for $3\le j<n$ do we ask successively whether $q_j\ge1$, $q_j\ge2$, and so on. Asking whether the start of rank $p_j+2a$ from the top ends at $j$ is equivalent to asking whether $q_j\ge a$. Skip the query if too few starts remain.

Each position gives at most one “no,” for at most $n-3$ in all. Any divisor closing before the last position must start no later than gap $n-2$. Each “yes” accounts for two divisors, so the number of affirmative answers is $\sum_{j<n}q_j\le\lfloor(n-2)/2\rfloor$. If we reach this maximum, we need no further query at the position of the last “yes.” Otherwise we have at least one fewer affirmative answer. Thus for $n\ge4$,

\deqn{W_{\oplus}(n)\le n-4+\lfloor(n-2)/2\rfloor.}

Adaptive single-endpoint queries suffice within this budget, so the same upper bound applies to adaptive general queries. The lower bound of Theorem 12.1 holds for all four designs. $\square$

\disub{sec12.3}{12.3 Why reserve the last seven rounds?}{12.3 Why reserve the last seven rounds?}

We have shown that the worst-case round count for adaptive general queries grows linearly with length. How many queries beyond the information lower bound are necessary? Halving the candidate set at every step would attain the bound, but a split into equal parts may be impossible even when the number of remaining candidates is even.

{\bfseries\color{Deep}Six candidates with no equal split.} Form three blocks, each consisting of five inputs joined by divisions with signs $(+,-,+,-,-)$, and connect the blocks by multiplication. At each start use the query in \inpaper{sec11.1}{§11.1} to test whether the edge extends beyond its block and follow the path on which all edges end within their blocks. In each block $(c_2,c_3,c_4,c_5)$ is one of $(0,2,1,1)$, $(0,0,3,1)$, $(0,0,1,3)$. Thus the third and fourth divisors end at the immediately following positions, and the first two share endpoint 3, 4, or 5. The choices in the blocks are independent, leaving $3^3=27$ candidates.

Label the three endpoints $01,10,11$ in order, and let $u,v,w$ be the two-bit records chosen in the three blocks. In each block give the first two positions colors 0 and 1. At the remaining three positions use color 2 if the bit to be read is 0 and color 0 if it is 1. The contributions of the two starts sum modulo 2 to that bit. After canceling the contributions of edges with fixed endpoints, two probes read the two coordinates of $u\oplus v\oplus w$.

If both coordinates are zero, the three records must be distinct, leaving six permutations. For any coloring, each choice in any one block occurs twice among the six candidates, so the sum of the six responses is even. No coloring gives a three-to-three split. Yet once we read the two bits of the first block, only the order of the other two blocks remains unknown, and one more query suffices. Thus we attain the lower bound of three rounds even with a first split of two to four. We now ask how far we can relax equal splitting in a general upper bound.

{\bfseries\color{Deep}Theorem 12.3.} For all sufficiently large $n$,

\deqn{L(n)\le W_\oplus(n)\le L(n)+1.}

Consequently $W_\oplus(n)=n\log(3\sqrt3/2)-\tfrac32\log n+O(1)$. Moreover, $W_\oplus(n)=L(n)$ for infinitely many lengths.

{\bfseries\color{Deep}Proof.} For two candidates let $k$ be the maximum number of pairwise vertex-disjoint edges in the symmetric difference of their edge sets. Set $K=\lceil96\log n\rceil$ and $T=\lceil1.15n\rceil$. If at most 86 candidates remain at the end and each distinct pair satisfies $k>K$, seven rounds suffice. Appendix C.5 proves this by mapping the candidates to distinct binary vectors and reading a linear functional of those vectors using three colors.

The earlier probes therefore have two tasks. Let $D$ be the difference in size between the two branches divided by the total candidate count. While the candidate set is large, keep this ratio small in absolute value. Also separate pairs with small $k$ early so that Lemma C.5 applies in the last seven rounds. By Lemma C.4, any path on which the count falls below $2^{0.01n}$ before round $T$ can be completed in $1.31n+O(1)$ rounds in all. For sufficiently large $n$, this is less than $L(n)$. On every other path, we can maintain $|D|\le n^{-2}$ for the first $T$ rounds while ensuring that every distinct pair remaining after $T$ rounds has $k>K$.

Set $J=L(n)+1$. For sufficiently large $n$, we have $J-7>T$. Let $m$ be the current number of candidates and $m'$ the number after the next response.

In the first $T$ rounds we chose $|D|\le n^{-2}$. Thereafter, by Lemmas C.1–2, the correlation between the response signs of any two distinct candidates is at most $n^{-9}$ in absolute value, so $\mathbb E[D^2]\le1/m+n^{-9}$. Hence some coloring satisfies $|D|\le m^{-1/2}+n^{-2}$. In both phases,

\deqn{m'\le \frac{(1+n^{-2})m+\sqrt m}{2}.}

Putting $z=\sqrt m$ and $\gamma=\sqrt{(1+n^{-2})/2}$ gives $\sqrt{m'}\le\gamma z+1/\sqrt8$, since the cross term on squaring the right-hand side is at least $z/2$. The initial count is at most $M(n)$, so the count $m_{J-7}$ after $J-7$ rounds satisfies

\deqn{\begin{aligned}
\sqrt{m_{J-7}}
&\le \gamma^{J-7}\sqrt{M(n)}+
\frac{1}{\sqrt8(1-\gamma)}\\
&\le 8(1+n^{-2})^{(J-7)/2}+\frac{1}{\sqrt8(1-\gamma)}\\
&=8+\frac{1}{\sqrt8(1-1/\sqrt2)}+o(1)
=9.20710\ldots+o(1)<\sqrt{86}.
\end{aligned}}

The second line uses $J-7=\lceil\log M(n)\rceil-6$, and the last follows from $J=O(n)$. If the count drops to one earlier, we may stop immediately. Applying Lemma C.5 in the remaining seven rounds gives a total of at most $J$ rounds. We used no special assumption on the class, so the argument applies to every operator sequence and sign sequence.

{\bfseries\color{Deep}Lengths attaining the lower bound.} If $M(n)/2^{L(n)}<0.505$, we can reduce the budget to $J=L(n)$. Replacing the constant 8 in the first term above by $\sqrt{128\cdot0.505}$ gives a sum of $9.247007\ldots+o(1)<\sqrt{86}$.

Write $u_r=\log M(2r+1)$. By Theorem 12.1, $u_{r+1}-u_r\to\alpha=\log(27/4)$. No positive integer power of $27/4$ is an integer power of 2, so $\alpha$ is irrational. Let $w=\log(1.01)$. We can choose a finite $t$ such that the fractional parts of $0,\alpha,\ldots,t\alpha$ come within $w/4$ of every point on the circle. Indeed, the pigeonhole principle gives a positive integer multiple of $\alpha$ whose distance from an integer is greater than $0$ and less than $w/4$. Repeat that step until it traverses the circle.

For fixed $t$ and all sufficiently large $r$, the difference between $u_{r+j}$ and $u_r+j\alpha$ is less than $w/4$ for $0\le j\le t$. Applying this approximation at the midpoint of $(0,w)$ shows that every such block contains a term with fractional part $f$ in that interval. At the corresponding length, $M(n)/2^{L(n)}=2^{f-1}<0.505$, proving the claim. $\square$

Appendix C.6 reserves the last twelve rounds and evaluates the constants to give a sufficient bound for $n\ge2^{52}$. If $M(n)\le0.52\cdot2^{L(n)}$, then $L(n)$ rounds suffice. Otherwise, $L(n)+1$ rounds suffice.

\disub{sec12.4}{12.4 Bounds verified at finite lengths}{12.4 Bounds verified at finite lengths}

{\bfseries\color{Deep}Rounds required in each class.} In pure division we verified that every class of size $m$ attains its own lower bound $\lceil\log m\rceil$ on 1–9 inputs with fixed general queries and on 1–13 inputs with adaptive general queries. Adaptive single-endpoint queries attain the bound in every class through 12 inputs. Of the 2,048 classes on 13 inputs, only the class in \inpaper{sec11.3}{§11.3} requires one extra round. Thus 13 is the first length in pure division at which adaptive single-endpoint queries miss the bound.

\begin{datatable}
\begin{longtable}{@{}>{\RaggedRight\arraybackslash}p{69.83pt}>{\RaggedRight\arraybackslash}p{161.46pt}>{\RaggedRight\arraybackslash}p{213.75pt}@{}}
\toprule
\rowcolor{Pale} {\sffamily\bfseries\color{Deep}Query design} & {\sffamily\bfseries\color{Deep}Classes and lists checked} & {\sffamily\bfseries\color{Deep}Result or verification} \\
\midrule\endhead
Single, fixed & All classes on 1–7 inputs, including mixed formulas & Each class attains its information bound. \\
\addlinespace[1.5pt]
Single, fixed & 3,432 classes on 8 inputs & Five pure and 21 mixed classes require an extra round. The 24 classes of size 15 take 5 rounds and the two of size 30 take 6. \\
\addlinespace[1.5pt]
General, fixed & 256 pure division classes on 1–9 inputs, 2,056 lists & We compared the parity records of the fixed colorings within each class. \\
\addlinespace[1.5pt]
Single, adaptive & 2,048 pure division classes on 1–12 inputs, 82,500 lists & We checked that both branch sizes fit the remaining round budget and applied the strategy to every candidate. \\
\bottomrule
\end{longtable}
\end{datatable}

By the checks in the table and \inpaper{sec11.3}{§11.3}, the first length at which fixed general queries miss the classwise bound in pure division lies between 10 and 13 inputs. Its exact value remains open.

{\bfseries\color{Deep}Rounds required at each length.} A smaller class can exceed its own lower bound while staying within the bound for the largest class of the same length. Allowing this margin gives the following result.

{\bfseries\color{Deep}Computational Result 12.4.} For $1\le n\le23$, we have $W_\oplus(n)=L(n)$.

Adding a virtual edge $i\to i+1$ at each multiplication gap $i$ creates no crossings and puts the list in a pure division class. The new sign sequence is obtained by reversing just the sign immediately after each multiplication. In the actual probe we use the original signs to convert the coloring to input multipliers. Adding the known parity of the virtual edges to the observed parity lets us apply the pure division strategy unchanged. Since pure division is itself included in the original problem, the worst-case counts agree.

\begin{datatable}
\begin{longtable}{@{}>{\RaggedLeft\arraybackslash}p{31.65pt}>{\RaggedLeft\arraybackslash}p{110.19pt}>{\RaggedLeft\arraybackslash}p{85.91pt}>{\RaggedLeft\arraybackslash}p{210.09pt}@{}}
\toprule
\rowcolor{Pale} {\sffamily\bfseries\color{Deep}Inputs} & {\sffamily\bfseries\color{Deep}Pure division sign classes} & {\sffamily\bfseries\color{Deep}Largest class $M(n)$} & {\sffamily\bfseries\color{Deep}Minimum rounds for guaranteed recovery $W_{\oplus}(n)$} \\
\midrule\endhead
1 & 1 & 1 & 0 \\
\addlinespace[1.5pt]
2 & 1 & 1 & 0 \\
\addlinespace[1.5pt]
3 & 2 & 1 & 0 \\
\addlinespace[1.5pt]
4 & 4 & 2 & 1 \\
\addlinespace[1.5pt]
5 & 8 & 3 & 2 \\
\addlinespace[1.5pt]
6 & 16 & 7 & 3 \\
\addlinespace[1.5pt]
7 & 32 & 12 & 4 \\
\addlinespace[1.5pt]
8 & 64 & 30 & 5 \\
\addlinespace[1.5pt]
9 & 128 & 55 & 6 \\
\addlinespace[1.5pt]
10 & 256 & 143 & 8 \\
\addlinespace[1.5pt]
11 & 512 & 273 & 9 \\
\addlinespace[1.5pt]
12 & 1,024 & 728 & 10 \\
\addlinespace[1.5pt]
13 & 2,048 & 1,428 & 11 \\
\addlinespace[1.5pt]
14 & 4,096 & 3,876 & 12 \\
\addlinespace[1.5pt]
15 & 8,192 & 7,752 & 13 \\
\addlinespace[1.5pt]
16 & 16,384 & 21,318 & 15 \\
\addlinespace[1.5pt]
17 & 32,768 & 43,263 & 16 \\
\addlinespace[1.5pt]
18 & 65,536 & 120,175 & 17 \\
\addlinespace[1.5pt]
19 & 131,072 & 246,675 & 18 \\
\addlinespace[1.5pt]
20 & 262,144 & 690,690 & 20 \\
\addlinespace[1.5pt]
21 & 524,288 & 1,430,715 & 21 \\
\addlinespace[1.5pt]
22 & 1,048,576 & 4,032,015 & 22 \\
\addlinespace[1.5pt]
23 & 2,097,152 & 8,414,640 & 24 \\
\bottomrule
\end{longtable}
\end{datatable}

The maxima in the table count candidates once the signs are known. For example, on 23 inputs there are 91,482,563,640 parenthesizations in pure division and 2,097,152 sign classes. The largest class has 8,414,640 candidates. Since $2^{23}=8,388,608$, 23 rounds cannot distinguish all members of this class. The verification below shows that 24 rounds suffice for every class.

{\bfseries\color{Deep}Verifying the upper bound.} Once we know the closure counts at all previous positions, one probe can ask any binary question about the number $c_j$ closing at the next position $j$.

Set $X=\{j\}$. Include the start of rank $a$ from the top of the current stack in $Y$ exactly when $f(a)\oplus f(a-1)=1$, where $f$ is any function from the integers to the set of bits. The starts ending at $j$ form a consecutive segment from the top, so Proposition 10.1 gives

\deqn{\bigoplus_{a=1}^{c_j}\big(f(a)\oplus f(a-1)\big)=f(c_j)\oplus f(0).}

We also know $f(0)$. {\bfseries\color{Deep}One probe can therefore split the possible closure counts into any two groups.} Candidates closing the same number of divisors all give the same response, leaving their separation to later probes.

\begin{enumerate}
\item Enumerate all sequences $p_2,\ldots,p_{n-1}$ in pure division. With $h$ starts on the stack, each choice $c=p_j,p_j+2,\ldots\le h$ leaves $h-c+1$ starts in the next state. The last position closes all remaining starts, giving a single candidate. This recursion counts the candidates in each class. At each length we checked the total against the Catalan number $\binom{2n-2}{n-1}/n$ and the maximum against $M(n)$ from Theorem 12.1.
\item Once we choose a coloring, we can calculate the contributions of the edges already determined. For the remaining problem, keep just the open starts in order and append the subsequent positions. The actual starts can be colored independently even if they are far apart. Thus several classes can share a strategy for the same state.
\item Suppose $b_c$ rounds suffice for the successor state corresponding to each $c$. If $\sum_c2^{b_c}\le2^t$, we can identify $c$ first and still solve the remaining problem within $t$ rounds in all. In a binary tree of depth $t$, allocate subtrees with $2^{b_c}$ leaves in decreasing order of size. The starting index is always a multiple of the size, so $t-b_c$ bits suffice to reach the root of each subtree. The formula above implements each bit as a query about $c$.
\item At states where this method fails to certify the target depth, choose an actual three-color assignment. Compute every candidate's parity, split the candidates into two branches, and check recursively that {\bfseries\color{Deep}both branches} meet the target depth. If $m$ candidates remain and at least $m-1$ rounds are available, a query separating any two distinct candidates reduces the count by at least one on either branch. In this case the check ends immediately.
\item A fixed pseudorandom sequence makes the order of coloring choices reproducible. During the search the verification program evaluates 64 colorings at once. It uses only one of them for the actual split. If any state remains unresolved by the search, the program exits with a verification failure. It succeeded at every required state through 23 inputs. Since both branches of each selected coloring were verified, the upper bound covers every response path.\end{enumerate}

At the 23-input stage, 6,455 new states were verified directly by colorings. Their candidate counts sum to 1,660,660,555. A list occurring in several states contributes once per occurrence to this sum. The earlier count of 91,482,563,640 covers all parenthesizations on 23 inputs.

This computation counts only rounds in which a response is received. The time spent comparing candidates and colorings to select queries is separate. For example, the 13-input class in \inpaper{sec11}{§11} takes five rounds, while the worst case at that length takes 11. On 21 inputs the largest class has 1,430,715 candidates. With parity alone the worst case takes 21 rounds, and with one bit per divisor it takes three by Theorem 7.1.

The computation establishes equality through 23 inputs, and Appendix C.6 bounds the difference by one for $n\ge 2^{52}$. It remains open whether the gap is at most one throughout the intervening range from 24 to $2^{52}-1$ inputs and, more generally, whether $W_\oplus(n)=L(n)$ at every length.

The eight-input example in \inpaper{sec11.2}{§11.2} and the thirteen-input example in \inpaper{sec11.3}{§11.3} each distinguished 30 members of a single class. Placing the 21-input class from \inpaper{sec11.4}{§11.4} alongside the worst case at that length makes the basis of comparison clear.

\begin{datatable}
\begin{longtable}{@{}>{\RaggedRight\arraybackslash}p{145.14pt}>{\RaggedLeft\arraybackslash}p{46.96pt}>{\RaggedLeft\arraybackslash}p{105.92pt}>{\RaggedLeft\arraybackslash}p{139.82pt}@{}}
\toprule
\rowcolor{Pale} {\sffamily\bfseries\color{Deep}Inputs and class} & {\sffamily\bfseries\color{Deep}Candidates} & {\sffamily\bfseries\color{Deep}Adaptive general parity queries} & {\sffamily\bfseries\color{Deep}Adaptive single-endpoint parity queries} \\
\midrule\endhead
8, alternating signs & 30 & 5 rounds & 5 rounds \\
\addlinespace[1.5pt]
13, positive only at 1, 3, and 11 & 30 & 5 rounds & 6 rounds \\
\addlinespace[1.5pt]
21, positive only at 1, 3, and 19 & 54 & 6 rounds & 7 rounds \\
\addlinespace[1.5pt]
21, largest class, alternating signs & 1,430,715 & 21 rounds & At least 21 rounds \\
\bottomrule
\end{longtable}
\end{datatable}

Even when parity narrows the possibilities to one endpoint list, $A,B$ of \inpaper{sec10}{§10} remain together. At the first division they divide different quantities by the same number. What if we observe the resulting quotient?

\diheading{sec13}{§13 Reading both dividend and divisor boundaries from the quotient}{Section 13}{\textcolor{Teal}{13}\quad Reading both dividend and divisor boundaries from the quotient}

\disub{sec13.1}{13.1 Where the quotient changes}{13.1 Where the quotient changes}

Return to the baseline input $(2,4,2,2,2)$ and the first probe $(4,2,2,4,4)$ of \inpaper{sec3}{§3}. Formula $A$ divides $ab$ by $c/d$, while $B$ divides $b$ by $c/d$. The first quotient in $A$ changes from 8 to 16, and the first in $B$ stays at 4. We order the divisions by their written gaps in the formula.

\begin{datatable}
\begin{longtable}{@{}>{\RaggedRight\arraybackslash}p{65.41pt}>{\RaggedRight\arraybackslash}p{103.65pt}>{\RaggedRight\arraybackslash}p{54.10pt}>{\RaggedRight\arraybackslash}p{113.95pt}>{\RaggedRight\arraybackslash}p{93.54pt}@{}}
\toprule
\rowcolor{Pale} {\sffamily\bfseries\color{Deep}Formula} & {\sffamily\bfseries\color{Deep}Divisor changes} & {\sffamily\bfseries\color{Deep}Parity} & {\sffamily\bfseries\color{Deep}Quotient changes} & {\sffamily\bfseries\color{Deep}First dividend} \\
\midrule\endhead
$A$ & $111$ & $1$ & $110$ & $ab$ \\
\addlinespace[1.5pt]
$B$ & $111$ & $1$ & $010$ & $b$ \\
\addlinespace[1.5pt]
$C$ & $001$ & $1$ & $000$ & $ab$ \\
\bottomrule
\end{longtable}
\end{datatable}

In each round we now receive either the multiplier of each quotient or a bit indicating whether that quotient changed. We still know the operator and sign sequences and preserve the output. At gap $i$, denote the dividend and divisor intervals by $[\ell_i,i]$ and $[i+1,e_i]$, respectively. The target is the pair $(\ell_i,e_i)$ for every $i\in\Delta$.

{\bfseries\color{Deep}Proposition 13.1.} The quotient multiplier at gap $i$ is

\deqn{\gamma_i=\left(\frac{B_{e_i}}{B_{\ell_i-1}}\right)^{-s_{i+1}}.}

Thus the change bit is $[B_{\ell_i-1}\ne B_{e_i}]$.

{\bfseries\color{Deep}Proof.} The first input of a subformula has exponent $+1$ within it. The first inputs on the left and right of a division have exponents $+1,-1$, respectively, in its quotient. Hence $s_{\ell_i}=-s_{i+1}$ in the full formula. Multiplying all exponents in the quotient by $s_{\ell_i}$ gives their exponents in the full formula. Thus

\deqn{\gamma_i^{s_{\ell_i}}
 =\prod_{j=\ell_i}^{e_i}\lambda_j^{s_j}
 =B_{e_i}/B_{\ell_i-1}.}

Now use $s_{\ell_i}^2=1$. $\square$

\disub{sec13.2}{13.2 One exact multiplier measurement or several change bits}{13.2 One exact multiplier measurement or several change bits}

{\bfseries\color{Deep}Theorem 13.2.} With known signs, one reading of the exact quotient multipliers recovers all left and right intervals. With change bits alone, for $n\ge2$ the worst-case minimum number of rounds $W_{\mathrm{quo}}(n)$ satisfies

\deqn{\lceil\log_2(n-1)\rceil\le W_{\mathrm{quo}}(n)
 \le 2\lceil\log_2 n\rceil.}

The upper bound holds even for two-color probes fixed in advance. Thus $W_{\mathrm{quo}}(n)=\Theta(\log n)$. The coefficients of the logarithm in the lower and upper bounds are 1 and 2, respectively, leaving the optimal constant open.

{\bfseries\color{Deep}Proof.} Choose distinct odd primes $p_1,\ldots,p_{n-1}$. Set $B_0=B_n=1$ and assign the interior boundaries the levels

\deqn{B_j=\frac{p_j}{2^{\lfloor\log_2p_j\rfloor}}\qquad(1\le j<n).}

Since $1<B_j<2$, every input multiplier also lies between $1/2$ and 2. Write $\gamma_i^{-s_{i+1}}$ in lowest terms and remove all factors of 2 from the numerator and denominator. No odd prime cancels because distinct interior boundaries have distinct odd primes. The remaining numerator prime identifies $e_i$, and the denominator prime identifies $\ell_i-1$. If no odd prime remains in the numerator, then $e_i=n$. If none remains in the denominator, then $\ell_i-1=0$.

For example, the divisor in $(ab)/c$ and $a(b/c)$ is always $c$. The quotients in these formulas are the output and $b/c$, respectively, so their multipliers in this probe are 1 and $1/B_1$. For the quotient change bit, $B_{\ell_i-1}$ replaces $B_i$ as the level compared with $B_{e_i}$. This comparison reveals whether multiplication by $a$ preceded the division.

For the change-bit lower bound, place a division only at the last gap. Only the last input has a negative exponent. The product to be divided may start at any of the preceding $n-1$ inputs. Each round returns just the one bit for that division, giving the lower bound for the $n-1$ possible starts. Appendix D.1 proves the upper bound by constructing binary records of the two boundaries. $\square$

{\bfseries\color{Deep}Corollary 13.3.} After merging adjacent multiplication nodes into a single product, the list of left and right intervals uniquely determines the tree. If each resulting multiplication node $v$ has $t_v$ children, the number of original binary trees is $\prod_v C_{t_v-1}$, where $C_r=\binom{2r}{r}/(r+1)$.

{\bfseries\color{Deep}Proof.} If a division spans the entire interval, its gap is the root and we know both child intervals. Otherwise, multiply the division intervals maximal under inclusion and the individual leaves outside them in their original order. A division between these factors would mean that we had missed a maximal interval. Repeat on both sides of each division. The only remaining choice is how to parenthesize the ordered children of each product into a binary tree, independently for each product. $\square$

\diheading{sec14}{§14 When the signs of the output exponents are unknown}{Section 14}{\textcolor{Teal}{14}\quad When the signs of the output exponents are unknown}

In \inpaper{sec13}{§13} the known signs allowed us to change one input and cancel its effect at another position. With unknown signs, the same change may act as a multiplier in one candidate and as a divisor in another. We must still find changes that preserve the output for every candidate.

\disub{sec14.1}{14.1 Probes valid for every candidate}{14.1 Probes valid for every candidate}

We are now given only the input order and the operator sequence. The initial values of the output and the individual quotients are unknown. Each round may use only positive multipliers that preserve the output {\bfseries\color{Deep}simultaneously for every formula} consistent with the preceding record. As in \inpaper{sec13}{§13}, the responses are the quotient multipliers or their change bits.

Suppose a division in the operator sequence is immediately followed by a multiplication. Group the preceding inputs into the same subformula $U$ to form $(U/b)c$ and $U/(bc)$, then append the rest identically from left to right. To keep both output multipliers at 1, we need $\lambda_c^2=1$. Positivity gives $\lambda_c=1$, and the division in question returns the same quotient multiplier in both formulas. The quotients of divisions within $U$ and in the appended suffix also return matching multipliers. The identical first responses leave both formulas in contention, imposing the same constraint in the next round. No number of repetitions can separate them.

{\bfseries\color{Deep}Theorem 14.1.} With unknown signs, observations of the quotients at all division gaps permit guaranteed recovery of the left and right interval lists if and only if every multiplication precedes every division. With no division the list is empty and no probe is needed. For a recoverable operator sequence containing a division, let $h$ be the first division gap. Only divisions follow, so there are $d=n-h$ divisions. The worst-case minimum numbers of rounds with adaptive probes are as follows.

\begin{datatable}
\begin{longtable}{@{}>{\RaggedRight\arraybackslash}p{129.64pt}>{\RaggedRight\arraybackslash}p{56.77pt}>{\RaggedRight\arraybackslash}p{258.63pt}@{}}
\toprule
\rowcolor{Pale} {\sffamily\bfseries\color{Deep}Observation} & {\sffamily\bfseries\color{Deep}Condition} & {\sffamily\bfseries\color{Deep}Worst-case minimum rounds} \\
\midrule\endhead
Exact quotient multiplier & $d=1$ & 0 if $h=1$, 1 if $h>1$ \\
\addlinespace[1.5pt]
Exact quotient multiplier & $d\ge2$ & $d-1$ \\
\addlinespace[1.5pt]
Quotient change bit & $d\ge1$ & At least $\max\{\lceil\log_2 h\rceil,d-1\}$, at most $\lceil\log_2 h\rceil+d-1$ \\
\bottomrule
\end{longtable}
\end{datatable}

In particular, pure division with $n\ge2$ requires exactly $n-2$ rounds under either observation.

\disub{sec14.2}{14.2 From the start of the dividend to the next sign}{14.2 From the start of the dividend to the next sign}

{\bfseries\color{Deep}Proof.} If a multiplication follows any division, some division must be immediately followed by a multiplication. The two formulas above prove necessity. Now suppose the operator sequence satisfies the condition. None of the first $h$ inputs belongs to a divisor, and input $h+1$ belongs only to the first divisor. Hence the first $h$ signs are $+1$, and $s_{h+1}=-1$. If we know $s_1,\ldots,s_r$, setting $B_r=\cdots=B_n=1$ leaves all inputs after $r$ unchanged. We calculate the multipliers in the prefix using only known signs, making the probe valid for every remaining candidate.

For exact multipliers, in the first round assign distinct values strictly between 1 and 2 to $B_1,\ldots,B_h$ and set all subsequent levels to 1. The quotients at gap $h$ and, if present, gap $h+1$ have prefix level 1 at their right boundaries. Thus the identity

\deqn{\max\{\gamma_j,\gamma_j^{-1}\}=B_{\ell_j-1}
 \qquad(j=h,\ h+1\text{ when the gap is a division})}

gives the start of the corresponding dividend. If the right-hand side is 1, the dividend starts at the first position. Since $s_{j+1}=-s_{\ell_j}$, we also know the sign of the next input. At each subsequent gap $j=h+2,\ldots,n-1$ we already know all signs through $s_j$. Assign distinct values between 1 and 2 only to $B_1,\ldots,B_{j-1}$ and read $\ell_j$ in the same way. Thus for $d\ge2$, $d-1$ rounds suffice. When $d=1$ there are $h$ possible starts, so we can omit the probe only for $h=1$.

Since the divisions continue to the end, the right boundary is

\deqn{e_i=\min\bigl(\{j\in\Delta:j>i,\ \ell_j\le i\}\cup\{n\}\bigr).}

Indeed, for $i<j<e_i$ the division at $j$ lies within the divisor at gap $i$, so $\ell_j>i$. If $e_i<n$, the left child of the division at gap $e_i$ contains the quotient at gap $i$ completed just before it. Hence $\ell_{e_i}\le i$.

Appendix D.2 gives the order for reading the starts with change bits. Appendix D.3 proves the common lower bound of $d-1$ for both observations and the additional lower bound for change bits. $\square$

{\bfseries\color{Deep}Reading only divisor multipliers.} For the same operator sequence, suppose instead that we observe the divisors and seek only their right endpoints. Preserving both $(a/b)/c$ and $a/(b/c)$ requires $\lambda_a=\lambda_b$ and $\lambda_c=1$. In both formulas the two divisor multipliers are $\lambda_b,1$, respectively. The quotient at the second division is the output in the first formula and $b/c$ in the second. Choosing $\lambda_b\ne1$ lets the quotient change bit separate the formulas.

How much this constraint conceals about the divisor endpoints depends on the position of the first division. {\bfseries\color{Deep}If the first division is at gap $r\le n-2$, even exact readings of all divisor multipliers cannot guarantee recovery of the endpoint list.}

Indeed, for each $r+1\le e\le n$, divide the product of the first $r$ inputs by the subformula from $x_{r+1}$ through $x_e$. Within the divisor, evaluate the given operators from left to right, and append the remaining inputs to the quotient from left to right as well. For $r+2\le e\le n$, extending the first divisor from endpoint $e-1$ to $e$ moves only $x_e$ into the first divisor, so only its output exponent changes sign. Dividing the two candidates' preservation equations gives $\lambda_e^2=1$. Since every candidate must be preserved simultaneously,

\deqn{\lambda_{r+2}=\cdots=\lambda_n=1.}

In each candidate constructed above, the first divisor has multiplier $\lambda_{r+1}$. Every later divisor in this family consists of a single input and remains unchanged. All these candidates survive the first round, so the same constraint applies in the next. If there is no division or if the first division is at the last gap, the endpoint list is known from the outset.

In the expression $a\div b(t)$ written on one line, suppose we double the parenthesized quantity $t$ and leave $b$ unchanged. Preserving $a/(bt)$ requires doubling $a$, while preserving $(a/b)t$ requires halving $a$. As long as both calculations remain possible, we cannot perform this change to $t$ at all.

The quotient also distinguished the pair $A,B$ in the three-formula experiment. Suppose now that the measurements give us only the divisor endpoint list. If a comparison uses a subformula that occurs in just one tree, such as $b/(c/d)$ in $B$, to what extent can two formulas sharing an endpoint list still be treated as a single candidate?

\diheading{sec15}{§15 What to record for a subformula test}{Section 15}{\textcolor{Teal}{15}\quad What to record for a subformula test}

\disub{sec15.1}{15.1 Which information must we retain?}{15.1 Which information must we retain?}

In \inpaper{sec14}{§14} we changed the inputs by admissible multipliers and observed the changes in the quotients. Suppose we now have only a few lines of formulas on paper. In $8\div2(2+2)$ replace $2+2$ by $4+4$ without changing the grouping. If the divisor includes the sum, the output falls from $1$ to $1/2$. If the sum multiplies the quotient, the output rises from $16$ to $32$. Here we have no measurement of the changed output. Working backward also gives two valid calculations, $1\times8=8$ and $(16\div4)\times2=8$. The second calculation divides by 4 first because it assumes that the last operation multiplied by 4. Reversing the steps of either calculation takes us back to the original 8.

What if we compare the same subformula across several lines? Specify the relations to be tested and enumerate every possible grouping on each line. If at least one assignment survives and all surviving assignments agree on an answer, we need no further probes to determine it.

{\bfseries\color{Deep}Proposition 15.1.} Let $S$ be a finite set of distinct expressions. Write $\mathcal T(w)$ for the set of binary trees using each input and operator of expression $w$ exactly once, respecting the written order and the existing parentheses. Consider rules that assign one tree to each expression or decline to parse it. Writing $\bot$ for rejection, we can test all assignments in the set

\deqn{\Omega=\prod_{w\in S}\bigl(\mathcal T(w)\cup\{\bot\}\bigr).}

Suppose this record determines the truth of the test conditions and the conclusion. If the conclusion holds for every assignment passing the tests, it holds for every rule satisfying the conditions.

{\bfseries\color{Deep}Proof.} Recording the tree or $\bot$ chosen by an arbitrary rule in the corresponding entry for each expression gives an element of $\Omega$. A rule passing the tests but violating the conclusion would give a record passing the same tests and violating the same conclusion. $\square$

Repeated occurrences of the same expression share an entry. If the parse depends on context, use a separate entry for each context. If every expression must be parsed, omit $\bot$ from each factor. When a rule allows several answers and we wish to apply the conclusion to all of them, we must check separately that each answer extends to a full assignment passing the tests.

Using a common decision table for all expressions can restrict the assignments realizable in $\Omega$. Thus a counterexample in $\Omega$ also requires a check that one table can realize the assignment. The implication in the proposition remains true even if no assignment passes. In \inpaper{sec16}{§16} we exhibit a parse satisfying the conditions jointly to show that a passing assignment exists.

\disub{sec15.2}{15.2 When the same endpoint list gives different test results}{15.2 When the same endpoint list gives different test results}

Given a fixed sequence of multiplication and division operators, the divisor endpoint list tells us how many divisors contain each leaf. By Proposition 1.1, trees sharing the same list have the same real domain and the same values throughout that domain, so we may group them together for these two comparisons. Can we do the same when comparing subformulas?

To the three formulas tested in \inpaper{sec3}{§§3}, 10, and 13, add the shorter expression $b\div c\div d$, parsed as $(b/c)/d$. Only when $[2,4]$ forms an actual subformula of the longer expression do we check that its grouping agrees with the shorter one.

\begin{datatable}
\begin{longtable}{@{}>{\RaggedRight\arraybackslash}p{128.46pt}>{\RaggedRight\arraybackslash}p{117.18pt}>{\RaggedRight\arraybackslash}p{130.95pt}>{\RaggedRight\arraybackslash}p{61.25pt}@{}}
\toprule
\rowcolor{Pale} {\sffamily\bfseries\color{Deep}Longer formula} & {\sffamily\bfseries\color{Deep}Divisor endpoints} & {\sffamily\bfseries\color{Deep}Subformula on $[2,4]$} & {\sffamily\bfseries\color{Deep}Result} \\
\midrule\endhead
$A=((ab)/(c/d))/e$ & $(4,4,5)$ & None & Pass \\
\addlinespace[1.5pt]
$B=(a(b/(c/d)))/e$ & $(4,4,5)$ & $b/(c/d)$ & Fail \\
\addlinespace[1.5pt]
$C=(ab)/(c/(d/e))$ & $(5,5,5)$ & None & Pass \\
\bottomrule
\end{longtable}
\end{datatable}

The three divisors in $A$ and $B$ agree term by term. In $A$, however, $b$ is already multiplied by $a$ before the division, so $[2,4]$ does not form a subformula. In $B$ this very interval forms a subformula, and its grouping differs from the shorter parse, so the test fails. In $C$ the grouping of $d$ with $e$ leaves no subformula to compare.

{\bfseries\color{Deep}Proposition 15.2.} Let the shorter expression be a copy of a proper subinterval $[u,v]$ of the longer one, including its internal operators and parentheses. Suppose both expressions can be parsed. Fix their divisor endpoint lists and independently choose trees consistent with those lists. Of the $N$ longer trees, let $p$ contain $[u,v]$ as a subformula, and let there be $M$ shorter trees. For $p>0$, take the endpoints of the divisions internal to the interval and subtract $u-1$ from each. Set $\delta=1$ if the resulting list agrees with the shorter list and $\delta=0$ otherwise. For $p=0$, set $\delta=0$. The number of tree pairs passing the test above is

\deqn{(N-p)M+\delta p.}

{\bfseries\color{Deep}Proof.} Each of the $N-p$ longer trees without the subformula can be paired with any shorter tree. Each of the remaining $p$ trees can be paired only with a shorter tree identical to its subformula. The fixed longer list gives the division endpoints of each subformula, so there is exactly one such shorter tree for each if $\delta=1$ and none if $\delta=0$. $\square$

If this count is $0$ or $NM$, the two lists alone determine the result. An intermediate count means the same pair of lists can yield either a pass or a failure. This can happen even when the two representative trees of \inpaper{sec4}{§4} tell us that $p=N$. For example, with five inputs, division only at the first gap, and the divisor endpoint fixed at 4, we obtain the two trees

\deqn{\bigl(a/[(bc)d]\bigr)\times e,\qquad
\bigl(a/[b(cd)]\bigr)\times e.}

In both, the first four inputs necessarily form a subformula. Fixing the shorter divisor endpoint at 4 as well gives $N=p=M=2$ and $\delta=1$, so only two of the four pairs pass. For instance, if the shorter parse is $a/[(bc)d]$, only the first tree agrees. Thus we must also record the grouping of products within the interval.

For all multiplication and division sequences on two to seven inputs, we chose a proper subinterval containing at least two leaves and one endpoint list for each of the longer and shorter expressions, counting each such choice as one case. Direct comparisons of tree pairs gave 193,526 cases, with all pairs passing in 133,478, all failing in 32,216, and mixed results in 27,832. All three counts agreed with Proposition 15.2. In the next six expressions a numerical comparison first determines the row in which to test a subformula.

\diheading{sec16}{§16 Which divisors survive the comparison of six expressions?}{Section 16}{\textcolor{Teal}{16}\quad Which divisors survive the comparison of six expressions?}

\disub{sec16.1}{16.1 Conditions for writing the same half in two ways}{16.1 Conditions for writing the same half in two ways}

In \inpaper{sec9}{§9} we applied a single decision table at every occurrence of juxtaposition $J$ and explicit multiplication $X$. We now choose the groupings of six expressions independently. This reveals which relations we need to transfer a grouping established on one line to another.

The quotient $8\div2$ is 4. Doubling 4 gives the original 8, and halving it gives 2. Write this half in two ways, $4\cdot(1/2)$ and $4\cdot(2/4)$. For which mark, juxtaposition $J$ or explicit multiplication $X$, can the first two expressions in a row have the same value?

Denote the two expressions to be compared by $A_\sigma,B_\sigma$, and write $T_\sigma$ for what remains of the second when we cover the final $\times2$. Count each parenthesized sum as one input. We first compare all possible values of the two expressions, then use the result to locate the end of the divisor in $T_\sigma$.

\begin{datatable}
\begin{longtable}{@{}>{\RaggedRight\arraybackslash}p{63.90pt}>{\RaggedRight\arraybackslash}p{117.36pt}>{\RaggedRight\arraybackslash}p{139.23pt}>{\RaggedRight\arraybackslash}p{117.36pt}@{}}
\toprule
\rowcolor{Pale} {\sffamily\bfseries\color{Deep}Mark} & {\sffamily\bfseries\color{Deep}$A_\sigma$} & {\sffamily\bfseries\color{Deep}$B_\sigma$} & {\sffamily\bfseries\color{Deep}$T_\sigma$} \\
\midrule\endhead
$J$ & $8\div2(1+1)$ & $8\div2(2+2)\times2$ & $8\div2(2+2)$ \\
\addlinespace[1.5pt]
$X$ & $8\div2\times(1+1)$ & $8\div2\times(2+2)\times2$ & $8\div2\times(2+2)$ \\
\bottomrule
\end{longtable}
\end{datatable}

Although the comparison uses $2/4$, we make no prior assumption that the last 2 in $B_\sigma$ lies outside the divisor. We include all trees that place it inside. In the three conditions below, the name of an expression denotes either the written expression or the value of its parse, as the context requires.

\begin{itemize}
\item {\bfseries\color{Deep}I} requires explicit multiplication to recover the original 8, that is, $A_X=8$.
\item {\bfseries\color{Deep}H} requires at least one row in which $A_\sigma$ and $B_\sigma$ with the same mark $\sigma$ are both parsed and give equal values. A row in which either expression is rejected cannot witness this equality. Whether $T_\sigma$ can be parsed separately is addressed in the next step.
\item {\bfseries\color{Deep}E} requires the following in at least one row satisfying H. If the first three inputs of $B_\sigma$ form a subformula, the separately written $T_\sigma$ must also admit a parse, with the same grouping as that subformula.\end{itemize}

For positive $a,b,t,u,k$, put $K=a/b$. Then $K\cdot\frac{u}{t}=K\cdot\frac{ku}{kt}$. Equal subdivision gives one interpretation. For positive integers $b,t,u,k$ with $u\le t$, divide one group's share $K$ into $t$ equal parts and take $u$ of them. Subdivide each part into $k$ equal pieces. The number taken and the total number of pieces both increase by a factor of $k$, leaving the amount taken unchanged. One instance is $1/2=2/4$. Condition H asks whether the same mark can express this relation on both lines.

\disub{sec16.2}{16.2 Parsing separately the subformula determined by the common value}{16.2 Parsing separately the subformula determined by the common value}

{\bfseries\color{Deep}Proposition 16.1.} In every assignment satisfying I, H, and E, only row $J$ satisfies H. The divisor in $T_J$ is $2(2+2)$ and the value of the expression is 1. This holds even when rejection is allowed.

{\bfseries\color{Deep}Proof.} The only division is at the first gap, so the divisor is a product of consecutive inputs beginning at the second. The identity $\Pi=QD^2$ of \inpaper{sec1}{§1} gives the output for each divisor.

\begin{datatable}
\begin{longtable}{@{}>{\RaggedRight\arraybackslash}p{70.84pt}>{\RaggedLeft\arraybackslash}p{98.34pt}>{\RaggedRight\arraybackslash}p{109.92pt}>{\RaggedRight\arraybackslash}p{158.74pt}@{}}
\toprule
\rowcolor{Pale} {\sffamily\bfseries\color{Deep}Expression} & {\sffamily\bfseries\color{Deep}Input product $\Pi$} & {\sffamily\bfseries\color{Deep}Possible divisors $D$} & {\sffamily\bfseries\color{Deep}Outputs $Q$ in the same order} \\
\midrule\endhead
$A_\sigma$ & 32 & $2,4$ & $8,2$ \\
\addlinespace[1.5pt]
$B_\sigma$ & 128 & $2,8,16$ & $32,2,1/2$ \\
\bottomrule
\end{longtable}
\end{datatable}

The input product quadruples, so equal outputs require the divisor to double. The only possible pair is $4\to8$, and the common value is 2. By I, $A_X=8$, so the row satisfying H is $J$. In $B_J$ the divisor 8 is possible only by grouping the second and third inputs and leaving the final 2 outside. This gives a unique tree.

\deqn{B_J=\bigl(8\div[2(2+2)]\bigr)\times2=2.}

The right child at the second gap starts at the third input and ends within this divisor, so $f_1=f_2=3$ in both representative trees of \inpaper{sec4}{§4}. Thus the first three inputs already form a subformula before multiplication by the final 2. Applying E to this subformula gives $T_J=8/[2(2+2)]=1$ for the separately written expression as well. $\square$

Indeed, grouping juxtapositions first and then evaluating division and explicit multiplication from left to right recovers 8 with $X$ and gives the same half of 4, namely 2, in both expressions with $J$. Removing the last multiplication preserves the grouping of the prefix, so all three conditions hold. Now evaluate both marks and division uniformly from left to right. This also recovers 8 and satisfies I, but both rows give $A_\sigma=8$ and $B_\sigma=32$. Neither row satisfies H.

Compare the quantities preserved by the two parsing rules in $8\div2\,\sigma\,(t)\times u$. The first rule gives $4u/t$ with $J$ and $4tu$ with $X$. The second gives $4tu$ with either mark.

\begin{datatable}
\begin{longtable}{@{}>{\RaggedRight\arraybackslash}p{103.45pt}>{\RaggedRight\arraybackslash}p{88.64pt}>{\RaggedRight\arraybackslash}p{105.52pt}>{\RaggedRight\arraybackslash}p{140.24pt}@{}}
\toprule
\rowcolor{Pale} {\sffamily\bfseries\color{Deep}Quantity held fixed} & {\sffamily\bfseries\color{Deep}Change in $(t,u)$} & {\sffamily\bfseries\color{Deep}Amount taken $4u/t$} & {\sffamily\bfseries\color{Deep}Four times the product $4tu$} \\
\midrule\endhead
$u/t$ & $(2,1)\to(4,2)$ & $2\to2$ & $8\to32$ \\
\addlinespace[1.5pt]
$tu$ & $(2,2)\to(4,1)$ & $4\to1$ & $16\to16$ \\
\bottomrule
\end{longtable}
\end{datatable}

Holding the product $tu$ fixed as in the second row preserves 16 with $X$ under both rules. In terms of equal shares, the change from taking two out of two to taking one out of four reduces the amount to a quarter of its former value. The two rules diverge when the ratio $u/t$ stays fixed in the first row. Giving juxtaposition priority preserves 2 with $J$, whereas uniform left-to-right parsing preserves that value with neither mark. On this template the two rules express the function sets $\{4u/t,4tu\}$ and $\{4tu\}$, respectively. Adding parentheses to write $8\div(2\times4)\times2$ allows the second rule to express two out of four as well. The parentheses then specify the divisor endpoint.

If we use a single decision table throughout as in \inpaper{sec9}{§9}, Proposition 9.4 shows that H alone forces $DJ=R$, $JX=L$, and $DX=L$, implying I and the present instance of E as well. If we also replace the last multiplication by juxtaposition, closing the division in the middle would require deferring it at the first $DJ$ and completing it at the next $DJ$. One table cannot express this grouping.

\disub{sec16.3}{16.3 Which condition determines the conclusion?}{16.3 Which condition determines the conclusion?}

The tree counts for $A_\sigma,B_\sigma,T_\sigma$ are $2,5,2$, respectively, and the endpoint list counts are $2,3,2$. Grouping the five trees of $B_\sigma$ by endpoints $2,3,4$ gives groups of sizes $2,1,2$. Values suffice to test I and H. The remaining $B_J$ to which E applies has only one tree, so the mixed outcome of \inpaper{sec15}{§15} cannot occur. For this sequence of tests we may therefore replace 400 tree assignments by 144 assignments of endpoint lists. We count each list assignment once.

\begin{datatable}
\begin{longtable}{@{}>{\RaggedRight\arraybackslash}p{143.19pt}>{\RaggedLeft\arraybackslash}p{34.75pt}>{\RaggedLeft\arraybackslash}p{26.49pt}>{\RaggedLeft\arraybackslash}p{44.62pt}>{\RaggedLeft\arraybackslash}p{40.81pt}>{\RaggedLeft\arraybackslash}p{133.58pt}@{}}
\toprule
\rowcolor{Pale} {\sffamily\bfseries\color{Deep}Assignment unit} & {\sffamily\bfseries\color{Deep}Total} & {\sffamily\bfseries\color{Deep}I} & {\sffamily\bfseries\color{Deep}I and H} & {\sffamily\bfseries\color{Deep}I, H, E} & {\sffamily\bfseries\color{Deep}Both endpoints represented} \\
\midrule\endhead
Trees & 400 & 200 & 20 & 10 & 5 \\
\addlinespace[1.5pt]
Endpoint lists & 144 & 72 & 12 & 6 & 3 \\
\addlinespace[1.5pt]
Trees with rejection & 2,916 & 972 & 54 & 18 & 6 \\
\addlinespace[1.5pt]
Endpoint lists with rejection & 1,296 & 432 & 36 & 12 & 4 \\
\bottomrule
\end{longtable}
\end{datatable}

In each row, let $r,s,r$ be the initial numbers of choices for $A_\sigma,B_\sigma,T_\sigma$, respectively, for each mark. The total is $(r^2s)^2$. Condition I fixes $A_X$, and H fixes $A_J,B_J$. The counts after these two steps are therefore $r^3s^2$ and $r^2s$, respectively. Once E fixes $T_J$, only the $sr$ choices for $B_X,T_X$ remain. Allowing rejection adds one choice per expression, giving $(r,s)=(3,6)$ for trees and $(3,4)$ for endpoint lists.

Of the 20 tree assignments without rejection that pass I and H, ten give $T_J=1$ and ten give $T_J=16$. Multiplying each of these values again by 2 gives 2 and 32, respectively. Thus checking $(T_J)\times2=B_J$ is equivalent here to applying E. Adding E leaves the ten assignments with $T_J=1$.

Among these ten, {\bfseries\color{Deep}five still give $T_X=1$ and five give $T_X=16$.} Evaluating the sum in place gives $8\div2(4)$. Inserting $\times$ to write $8\div2\times(4)$ also changes the mark from $J$ to $X$. The last column of the table requires $T_X,T_J$ together to represent both divisor endpoints with the original parentheses retained. Now $T_X$ must close its divisor at the second input, so

\deqn{(T_X,T_J)=(16,1)}

and the $s$ choices for $B_X$ remain. Requiring both endpoints to be represented, by itself, also allows the reversed pair.

Now allow rejection. Condition E requires that a subformula parsed within $B_J$ admit a separate parse and that the two groupings agree. Drop the first requirement. If we compare groupings only when $T_\sigma$ is parsed, an assignment rejecting $T_J$ can also pass. For example, take $A_X=8$, $A_J=B_J=2$, and $T_J=\bot$. This weaker E leaves 18 assignments each for $T_J=1$ and $T_J=\bot$. Appendix E examines this difference and the result of comparing a second allocation involving $T_J$ directly without using E.

Here a unique pair of divisors gave equal values. Extending the expressions by just one position can produce equal values at different endpoints.

\diheading{sec17}{§17 When different endpoints yield the same value}{Section 17}{\textcolor{Teal}{17}\quad When different endpoints yield the same value}

\disub{sec17.1}{17.1 Two divisions that give 24}{17.1 Two divisions that give 24}

Double the last input 3 in the expression on the left and append $\times2$. Choosing the grouping afresh gives 24 on both sides.

\deqn{(8/2)\times2\times3=24,\qquad
[8/(2\times2)]\times6\times2=24.}

The divisor is 2 on the left and 4 on the right. The shorter expression has endpoint 2 and the longer one endpoint 3. If instead both divisors extend through position 4, we obtain $8/(2\times2\times3)$ and $[8/(2\times2\times6)]\times2$, both equal to $2/3$. Let us first use the shorter expressions to see why equal values in \inpaper{sec16}{§16} left only one possible endpoint for each divisor.

{\bfseries\color{Deep}Proposition 17.1.} Take real numbers $a,b>0$ and $t,k>1$, counting each parenthesized quantity as one input. For integers $t,k$, the two cases correspond to taking one of $t$ equal parts of a group's share and taking $k$ of $kt$ equal parts. Choose the groupings in the following two expressions independently.

\deqn{S=a\div b\,\sigma\,(t),\qquad
U=a\div b\,\sigma\,(kt)\times k.}

The values agree if and only if the respective divisors are $bt,bkt$. The common value is then $a/(bt)$.

{\bfseries\color{Deep}Proof.} The input product increases by a factor of $k^2$, so Theorem 1.2 gives $Q_U/Q_S=k^2(D_S/D_U)^2$. For positive inputs, $Q_U=Q_S$ is equivalent to $D_U=kD_S$. The possibilities for $kD_S$ are $kb,bkt$, and those for $D_U$ are $b,bkt,bk^2t$. Since $b<kb<bkt<bk^2t$, the only common value is $bkt$. This pair indeed gives $a/(bt)=ak/(bkt)$. $\square$

Set $t=b>1$ and use the inputs $(a,b,b)$, $(a,b,bk,k)$, and $(a,b,bk)$ in $A_\sigma,B_\sigma,T_\sigma$ of \inpaper{sec16}{§16}, respectively. Replacing I by $A_X=a$ forces a value different from the common value $a/b^2$, so again only $J$ can satisfy H. The unique grouping in $B_J$ yielding that value is $(a/(b\cdot bk))k$. Transferring the prefix by E gives $T_J=a/(b^2k)$.

\disub{sec17.2}{17.2 Choosing a multiplier and testing a prescribed multiplier}{17.2 Choosing a multiplier and testing a prescribed multiplier}

For $m\ge3$ and positive $x_1,\ldots,x_m$, compare the two lines below. The term $kx_m$ in the longer line counts as one input, and the groupings on the two lines are independent.

\deqn{\begin{aligned}
S&=x_1\div x_2\times\cdots\times x_m,\\
U_k&=x_1\div x_2\times\cdots\times (kx_m)\times k.
\end{aligned}}

Since this section concerns a single division, let subscript $i$ denote the divisor endpoint and put $D_i=x_2\cdots x_i$. The possible divisors in $S$ are $D_2,\ldots,D_m$, and those in $U_k$ are $D_2,\ldots,D_{m-1},kD_m,k^2D_m$. Extending both divisors through $m$ always gives equal values. Every endpoint is realized by grouping the inputs through that position into the divisor and multiplying by the remaining inputs in order.

{\bfseries\color{Deep}Theorem 17.2.} A multiplier $k>1$ that forces both divisor endpoints to be $m$ whenever the two groupings have equal values exists if and only if

\deqn{D_m\notin\{D_2,\ldots,D_{m-1}\}.}

{\bfseries\color{Deep}Proof.} If $D_i=D_m$ for some $i<m$, then for every $k$ the endpoint pair $(i,m)$ also satisfies $kD_i=kD_m$. Conversely, suppose there is no such repetition. Let $L,R$ be the minimum and maximum of $D_2,\ldots,D_m$ and choose $k>R/L$. The earlier candidates in $U_k$ are all smaller than $kL$, and the last candidate $k^2D_m$ is greater than $kR$. Hence the only divisor in the longer expression that can equal $kD_i$ is $kD_m$, and by hypothesis $i=m$. $\square$

This condition says that none of the suffix products $x_{i+1}\cdots x_m$ for $2\le i<m$ equals 1. For instance, if $m\ge4$ and the last two inputs are $2,1/2$, neither equals 1 but their product does. Numerical values alone then cannot reveal whether the divisor includes both inputs.

Even in the absence of repetition we must check separately whether a prescribed multiplier $k$ works. If the longer expression has endpoint $j<m$, we need $D_j=kD_i$. If its endpoint is $m+1$, we need $k^2D_m=kD_i$. Thus the multipliers to avoid are precisely the elements greater than 1 in the following union.

\deqn{\left\{\frac{D_j}{D_i}\,\middle|\,2\le i\le m,\ 2\le j<m\right\}
\cup
\left\{\frac{D_i}{D_m}\,\middle|\,2\le i<m\right\}.}

{\bfseries\color{Deep}Corollary 17.3.} Suppose $x_3,\ldots,x_m>1$ and $k>1$ is given. Apart from $(m,m)$, the endpoint pairs giving equal values are exactly those satisfying

\deqn{2\le i<j\le m-1,\qquad x_{i+1}\cdots x_j=k,}

where $(i,j)$ denotes the ordered pair of endpoints.

{\bfseries\color{Deep}Proof.} Since $D_i$ is strictly increasing, $k^2D_m$ exceeds every $kD_i$, and $kD_m$ matches only for $i=m$. An earlier candidate $D_j$ can equal $kD_i$ only if $j>i$. Dividing both sides by $D_i$ gives the stated condition. Conversely, choosing endpoints satisfying that condition gives equal values. $\square$

No such pair exists for $m=3$. In the opening example with $m=4$, the choice $k=x_3=2$ left the pair $(2,3)$ and gave 24. On the same inputs, changing the multiplier to $k=3$ leaves only $(4,4)$.

\disub{sec17.3}{17.3 Applying the same multiplier at different positions}{17.3 Applying the same multiplier at different positions}

Now compare $S$ of Proposition 17.1 with $V=a\div(kb)\,\sigma\,(kt)$. Scaling two inputs together preserves $t/b$. As before, the input product increases by a factor of $k^2$. Among the candidate divisors $kb,k^2bt$ of $V$, however, only $kb$ can equal $kD_S$. Thus the divisor pair giving equal values is $(b,kb)$, and the common value is $at/b$.

For $T_\sigma$ of \inpaper{sec16}{§16}, set $V_\sigma=8\div4\,\sigma\,(4+4)$. Requiring $T_\sigma=V_\sigma$ for at least one mark gives the divisor change $2\to4$ and a value of 16 in both expressions. Both the rule giving juxtaposition priority and the rule evaluating both marks from left to right pass this comparison. If we also impose the conditions of Proposition 16.1, then $T_J=1$, so the mark realizing this comparison must be $X$. Appendix E examines how the same calculation applies when we fix the input values and move the endpoint of a juxtaposed segment.

Even after identifying the divisor endpoints, we are left with a question about the subformula test of \inpaper{sec15}{§15}. Comparing $((ab)c)/d$ and $(a(bc))/d$ with a separately written $ab$, we find that subformula only in the first. Yet for every positive input the two formulas agree in their divisor, quotient, and output. What part of the calculation must we change to make this difference visible in the results?

\diheading{sec18}{§18 Ordered formulas with 1 added after every operation}{Section 18}{\textcolor{Teal}{18}\quad Ordered formulas with 1 added after every operation}

\disub{sec18.1}{18.1 A calculation that retains the grouping of products}{18.1 A calculation that retains the grouping of products}

In the two formulas $((ab)c)/d$ and $(a(bc))/d$ at the end of \inpaper{sec17}{§17}, the dividend of the last division is $abc$ in both cases. The quotients agree on every positive input, so observing them cannot reveal whether the first product was $ab$ or $bc$. Adding 1 to that first product and then multiplying by the remaining factor gives $abc+c$ in one case and $abc+a$ in the other.

To exploit this effect we must be able to change the evaluation rule while keeping the grouping fixed. In \inpaper{sec18}{§§18}–20 we fix a binary tree using each of $n$ distinct variables exactly once. We replace {\bfseries\color{Deep}every multiplication and division, including the final operation}, by the respective operation

\deqn{M(u,v)=1+uv,\qquad D(u,v)=1+u/v.}

We assign positive integers to the variables independently and read a single output as an exact rational number for each input tuple. When we use a baseline value, its measurement also counts as one observation. We impose no condition on the output and observe no internal changes separately. In connection with learning functions computed by read-once arithmetic formulas [\inpaper{ref1}{1}], we ask which input evaluations determine the tree when both the operations and the grouping are unknown.

Under the new rules the two formulas above give, respectively,

\deqn{1+\frac{1+c+abc}{d},\qquad
1+\frac{1+a+abc}{d}.}

Their difference is $(c-a)/d$. On input $(1,1,2,2)$, both ordinary evaluations give 1, while the new values are $7/2$ and 3. They still agree when $a=c$. Can we choose inputs in advance that work for every tree?

\disub{sec18.2}{18.2 From the first leaf to the end of the right child}{18.2 From the first leaf to the end of the right child}

Suppose we know the left-to-right leaf order $x_1,\ldots,x_n$. The all-ones input is the baseline row. Row $i$ changes only $x_i$ to 2.

{\bfseries\color{Deep}Theorem 18.1.} The $n+1$ outputs on the baseline row and rows $1$ through $n$ determine the ordered tree and all its operations.

{\bfseries\color{Deep}Proof.} For a subformula $S$ write $t_S$ for its baseline value and $t_{S,i}$ for its value on row $i$. Let $z(S)$ be the vector of relative changes at the positions of $S$, in order. Its components are

\deqn{z_i(S)=\frac{t_{S,i}}{t_S}-1.}

At a leaf, $z=(1)$. At an internal node write $S=1+LR^\sigma$, taking $\sigma=1$ for $M$ and $\sigma=-1$ for $D$. Changing a left input leaves $R$ fixed, and changing a right input leaves $L$ fixed, so

\deqn{\begin{aligned}
z(S)&=b_S\bigl(z(L),h_\sigma(z(R))\bigr),&
b_S&=\frac{t_S-1}{t_S},\\
h_+(u)&=u,&h_-(u)&=-\frac{u}{1+u}.
\end{aligned}}

The two vectors in parentheses are concatenated in order, and $h_\sigma$ acts componentwise. When the right operand $R$ of a division is multiplied by $1+u$, the quotient is multiplied by $1/(1+u)$, giving relative change $h_-(u)$. Every component is greater than $-1$, and applying this transformation twice returns the original value. At every internal node $0<b_S<1$. Since the first leaf always lies in the left child, the first component of $z(S)$ is always positive.

Knowing the first leaf of a right child still leaves its last leaf unknown. We therefore give a procedure that knows only where to start reading $z(S)$ and reads its components in order to recover both $S$ and its last position. Starting at the first leaf $x_i$, let $A$ denote the subformula built so far. Initially $A=x_i$. As long as $A$ lies on the path from $S$ to its first leaf, the ratio

\deqn{\rho=\frac{z_i(S)}{z_i(A)}}

is the product of all remaining factors $b$ from the parent of $A$ up to $S$. We obtain the denominator by evaluating the known $A$ on two inputs. If any factor remains, the product is less than 1. Thus $\rho=1$ holds exactly when $A=S$, at which point we stop reading.

If $\rho<1$, then $A$ is the left child of its parent. Let $B$ be the right child and $j$ its first position. Then $j$ immediately follows the end of $A$. For each position $k$ in $B$ we have

\deqn{\frac{z_k(S)}{\rho}=h_\sigma\bigl(z_k(B)\bigr).}

Take $k=j$, the position of the first leaf of $B$. Since $z_j(B)>0$, a positive left-hand side identifies the parent as $M$ and a negative one as $D$. Whenever the reconstruction procedure for the right child requests component $k$, supply $h_\sigma(z_k(S)/\rho)$.

Since $B$ has fewer leaves than $S$, induction on the number of leaves ensures that this procedure stops exactly at the end of $B$. No later position needs the transformation. Combine the recovered $A,B$ using the operation just identified and take the result as the new $A$. Each combination moves one level up the original path, so we eventually stop at $S$. The $n+1$ observed values give $z$ for the whole tree, completing the reconstruction. $\square$

{\bfseries\color{Deep}Example with four leaves.} If the baseline row and four single-position rows give $(5,7,4,7,7)$, then $z=(2/5,-1/5,2/5,2/5)$. At the first leaf $a$, we have $\rho=2/5$, so dividing the next component by this number gives $-1/2$. The negative sign identifies $D$, and $h_-(-1/2)=1$ shows that the right child ends with the single leaf $b$. Combining them into $A=D(a,b)$ gives $z_a(A)=1/2$, hence $\rho=4/5$. Dividing the two remaining components by this number gives $(1/2,1/2)$. The positive first sign identifies $M$ as the operation adjoining the next child to $A$. The two components reconstruct that right child as $M(c,d)$, so the full formula is $M(D(a,b),M(c,d))$. In the original notation it is $(a/b)(cd)$.

Given only the outputs for the baseline and single-position rows, this procedure recovered all $64{,}979$ trees on $1$–$8$ inputs. We used the baseline row to compute relative changes, and the row for the first position determined where to stop. Can the remaining outputs distinguish the trees even without these two rows?

\disub{sec18.3}{18.3 Omitting the baseline row and the row for the first position}{18.3 Omitting the baseline row and the row for the first position}

{\bfseries\color{Deep}Proposition 18.2.} Suppose the leaf order is known and the operations are unknown. If every input is either the baseline row or a row with one 2 and all other entries 1, then at least $n-1$ observations are necessary in the worst case, even if each next row may depend on previous responses.

{\bfseries\color{Deep}Proof.} Let $A_1=x_1$ and $A_j=M(A_{j-1},x_j)$. For each $j\ge2$, consider the candidate obtained from $A_n$ by changing only the operation adjoining $x_j$ to $D$. As long as $x_j=1$, the identity $M(u,1)=D(u,1)$ gives the same output for this candidate and $A_n$. If the path followed when the actual formula is $A_n$ omits row $j$, the other candidate gives identical responses to the end. Thus every row from $2$ through $n$ is necessary. $\square$

{\bfseries\color{Deep}Finite verification.} For $2\le n\le12$, these mandatory rows alone sufficed. At each length we took all $C_{n-1}$ binary tree shapes and all $2^{n-1}$ assignments of internal operations. With the Catalan numbers $C_k=\binom{2k}{k}/(k+1)$, the total number of trees is

\deqn{\sum_{n=2}^{12}2^{n-1}C_{n-1}=140{,}513{,}234.}

The exhaustive computation converted the vector of reduced fractions for rows $2$ through $n$ into a 64-bit code and verified that no code occurred twice at the same length. Identical vectors necessarily give identical codes, so distinct codes imply distinct vectors. A separate check compared the reduced fraction vectors directly through $n=9$. Under this input restriction the worst-case minimum is therefore $n-1$ observations for $2\le n\le12$. For $n=1$ the tree is known without any observation. {\bfseries\color{Deep}Whether $n-1$ rows suffice at arbitrary lengths remains open.}

\diheading{sec19}{§19 Input order and observations at two positions}{Section 19}{\textcolor{Teal}{19}\quad Input order and observations at two positions}

\disub{sec19.1}{19.1 Pairs missed by changing one position at a time}{19.1 Pairs missed by changing one position at a time}

In Theorem 18.1 the position immediately following the subformula built so far was the first leaf of the right child. Now suppose we know each variable by name and can change its value by name, but we do not know the order of the variables in the tree. The following formulas first pair $a$ with $b$ and $c$, respectively.

\deqn{M(M(a,b),M(c,d)),\qquad M(M(a,c),M(b,d)).}

Exchanging the children at any $M$ preserves the partner of $a$, yet both formulas give $(5,7,7,7,7)$ on the baseline row and the four single-position rows. Setting $a,b$ to 2 together changes the value of only one child from 2 to 5 on the left. On the right it changes both child values from 2 to 3. The outputs are therefore $1+5\cdot2=11$ and $1+3\cdot3=10$.

{\bfseries\color{Deep}Theorem 19.1.} Take the baseline row and every row obtained from it by changing one or two positions to 2. The resulting number of outputs, including the baseline value, is

\deqn{1+n+\binom n2.}

These outputs recover the arrangement of variables, the grouping, and the operations up to exchanging the two children at each $M$. Such exchanges preserve the value on every input.

\disub{sec19.2}{19.2 When two positions lie on opposite sides of the root}{19.2 When two positions lie on opposite sides of the root}

Let $T$ be the observation table. Write $T_0,T_i,T_j,T_{ij}$ for the baseline value and the values obtained by changing $i,j$ separately or together. Subtract the same number $z$ from the entire table and form the determinant of these four entries.

\deqn{\Delta_{ij}(T-z)=(T_0-z)(T_{ij}-z)-(T_i-z)(T_j-z).}

If the positions lie on opposite sides of the root, each changes a different factor in the table obtained by subtracting 1. For division, take the reciprocal of the right operand as one factor. Thus $\Delta_{ij}(T-1)=0$. For $a,b$ in the example above, the determinant on the left is $4\cdot10-6^2=4$ and that on the right is $4\cdot9-6^2=0$.

Since $\Delta_{ij}(T-1)=0$ can also occur for two positions in the same child, as in the example in Appendix F.1, join all pairs with nonzero determinant. If a child has at least two leaves, every pair with one leaf from each of its two branches has nonzero determinant (Appendix F.1). Two leaves in the same branch are also connected through any leaf of the opposite branch. A child consisting of a single leaf forms a component by itself. No edge joins leaves on opposite sides of the root, so the two resulting connected components are precisely the leaf sets of the two children of the root.

When we change inputs in only one child, the baseline value of the other contributes a constant factor, and division may introduce a reciprocal. Appendix F.1 proves the theorem by determining from the observation table which side is inverted and how much to subtract to obtain two components again.

In $37{,}685$ direct tests of the reconstruction procedure, we used every variable permutation on $1$–$5$ inputs and one permutation per tree with assigned operations on $6$–$7$ inputs. Separately, for $2\le n\le6$ we enumerated all trees including every variable permutation and compared trees giving the same table. For $n=6$, the $6!\,2^5 C_5=967{,}680$ trees gave $229{,}635$ observation tables. All trees giving a common table could be obtained from one another by exchanging children at $M$ nodes.

\diheading{sec20}{§20 Recovering the observation table from one integer input tuple}{Section 20}{\textcolor{Teal}{20}\quad Recovering the observation table from one integer input tuple}

\disub{sec20.1}{20.1 Reading three rows from two leaves}{20.1 Reading three rows from two leaves}

With known leaf order, the small observation table of \inpaper{sec18}{§18} already determines the tree. Can we read several of its rows at once by allowing larger integers at each input? Suppose that assigning $(339587326,172013766)$ to two leaves gives the output

\deqn{\frac{p}{q}=\frac{255800546}{86006883}.}

Reducing both components of the large input modulo the same number $m$ gives the small input in the first column. Vary $m$ to obtain three rows and use the recovered value $A/B$ in each row to compute the last column.

\begin{datatable}
\begin{longtable}{@{}>{\RaggedRight\arraybackslash}p{92.83pt}>{\RaggedLeft\arraybackslash}p{92.77pt}>{\RaggedLeft\arraybackslash}p{147.27pt}>{\RaggedLeft\arraybackslash}p{104.98pt}@{}}
\toprule
\rowcolor{Pale} {\sffamily\bfseries\color{Deep}Small input} & {\sffamily\bfseries\color{Deep}Modulus $m$} & {\sffamily\bfseries\color{Deep}Recovered value $A/B$} & {\sffamily\bfseries\color{Deep}$(pB-qA)/m$} \\
\midrule\endhead
$(1,1)$ & 385 & $2$ & $217628$ \\
\addlinespace[1.5pt]
$(2,1)$ & 769 & $3$ & $-2887$ \\
\addlinespace[1.5pt]
$(1,2)$ & 1153 & $3/2$ & $219931$ \\
\bottomrule
\end{longtable}
\end{datatable}

For example, the two components of the large input have remainders 1 and 2, respectively, upon division by 1153. For this row, $2p-3q$ is a multiple of 1153. The three recovered values show that raising the second leaf to 2 decreases the output, identifying the operation as $D$. Why can we recover each small row uniquely even after the output fraction has been reduced?

\disub{sec20.2}{20.2 Preserving both numerator and denominator for the small inputs}{20.2 Preserving both numerator and denominator for the small inputs}

{\bfseries\color{Deep}Theorem 20.1.} With known leaf order we can fix in advance one tuple of positive integers with $O(n^2)$ bits per component and recover from its single output the $n+1$ observations of \inpaper{sec18}{§18} and the original tree. The numerator and denominator of the output each have $O(n^3)$ bits. Both input generation and reconstruction take polynomial time.

{\bfseries\color{Deep}Proof.} Represent a leaf $x_i$ by $(x_i,1)$. If the numerator and denominator pairs for the children are $(a,b),(c,d)$, combine them without reduction as follows.

\deqn{M\ \longmapsto\ (ac+bd,bd),\qquad D\ \longmapsto\ (ad+bc,bc).}

Both components at every step are therefore polynomials in the inputs with integer coefficients. For a subformula with $k$ leaves in a small row, of which $e$ have value 2, each component is at most $2^{k-1+e}$. This holds at a leaf, and twice the product of the two child bounds gives the parent bound. Since $e\le1$ in each row, both components of the final pair $(A_r,B_r)$ are at most $H=2^n$.

Index the baseline row by 0 and define the integers

\deqn{C=2^{2n+2}\operatorname{lcm}(1,\ldots,n+1),\qquad
m_r=1+(r+1)C\quad(0\le r\le n).}

Each $m_r$ exceeds $4H^2$. For $r<s$, a common divisor of $m_r,m_s$ is coprime to $C$ and divides $(s-r)C$. Since $s-r$ also divides $C$, this common divisor must be 1. Set $P=\prod_{r=0}^n m_r$ and $P_i=P/m_i$. Choose $1\le u_i<m_i$ such that $P_i u_i\equiv1\pmod{m_i}$. Take the large input

\deqn{X_i=1+P_i u_i\qquad(1\le i\le n).}

The remainder of $X_i$ modulo $m_r$ is 2 when $r=i$ and 1 otherwise. Thus the unreduced output pair $(U,V)$ for the large input is componentwise congruent to $(A_r,B_r)$ modulo each $m_r$.

If the observed reduced fraction is $p/q$, then $pV-qU=0$. The congruences above give

\deqn{pB_r-qA_r\equiv0\pmod{m_r}.}

For two integer pairs $(A,B),(A',B')$ satisfying this congruence, set $K=AB'-A'B$. Eliminating $p$ from the two congruences shows that $qK$ is a multiple of $m_r$, and eliminating $q$ shows the same for $pK$. Since $\gcd(p,q)=1$, the modulus $m_r$ also divides $K$ itself. If the absolute value of each component is at most $H$, then $|K|\le2H^2<m_r$, so $K=0$. Thus there is only one possible ratio of positive numerator to positive denominator. This argument requires no coprimality assumption on $q$ and $m_r$.

It remains to find this ratio without trying each fraction within the size bound. Appendix F.2 proves the running time and bit length bounds for this computation. Once we have all row values, Theorem 18.1 recovers the tree. $\square$

We applied this construction to the $64{,}979$ trees on $1$–$8$ inputs used in \inpaper{sec18}{§18} and to a sample of $127$ trees consisting of $80,40,5,2$ trees on $10,16,24,32$ inputs, respectively. Every row recovered from the single reading agreed with the direct evaluation on the small input, and each reconstructed tree agreed with the original.

In \inpaper{sec18.3}{§18.3}, when the allowed inputs were the baseline row and rows with a single 2, we needed $n-1$ of these rows. Here larger inputs let us recover several row values from a single fraction. In this construction we read the numerator and denominator exactly, using at most $O(n^3)$ bits for each. In \inpaper{sec10}{§§10}–12 the record per round was a single bit, the parity of the number of divisors that changed.

\diheading{sec21}{§21 Returning to the three formulas}{Section 21}{\textcolor{Teal}{21}\quad Returning to the three formulas}

\disub{sec21.1}{21.1 Where do the differences appear?}{21.1 Where do the differences appear?}

The three formulas of \inpaper{sec2}{§2} have the same value $abd/(ce)$ on all positive inputs.

\deqn{A=\frac{(ab)/(c/d)}{e},\qquad
B=\frac{a\bigl(b/(c/d)\bigr)}{e},\qquad
C=\frac{ab}{c/(d/e)}.} Multiply the inputs, in order, by $2,1/2,1,2,2$ as in \inpaper{sec3}{§3}. In linear notation the division signs follow $b,c,d$, respectively. In this order, record the change in each divisor and each quotient, writing 1 for a change and 0 for no change.

\begin{datatable}
\begin{longtable}{@{}>{\RaggedRight\arraybackslash}p{215.34pt}>{\Centering\arraybackslash}p{74.17pt}>{\Centering\arraybackslash}p{74.17pt}>{\Centering\arraybackslash}p{74.17pt}@{}}
\toprule
\rowcolor{Pale} {\sffamily\bfseries\color{Deep}Observation} & {\sffamily\bfseries\color{Deep}$A$} & {\sffamily\bfseries\color{Deep}$B$} & {\sffamily\bfseries\color{Deep}$C$} \\
\midrule\endhead
Divisor endpoints & $(4,4,5)$ & $(4,4,5)$ & $(5,5,5)$ \\
\addlinespace[1.5pt]
Divisor changes & 111 & 111 & 001 \\
\addlinespace[1.5pt]
Parity of the number of changes & 1 & 1 & 1 \\
\addlinespace[1.5pt]
Quotient changes & 110 & 010 & 000 \\
\addlinespace[1.5pt]
Is $[2,4]$ a subformula? & No & Yes & No \\
\bottomrule
\end{longtable}
\end{datatable}

At the first division the dividends in $A$ and $B$ are $ab$ and $b$, respectively. The product $ab$ stays fixed, whereas $b$ and $c/d$ both halve. The first quotient thus distinguishes the two computations. Their divisors are the same throughout, namely $c/d,d,e$. No further observations of divisor changes can reveal the difference.

In $C$ the simultaneous changes to $d$ and $e$ leave the innermost ratio $d/e$ fixed. Both of the first two divisors change in $A$ and both remain fixed in $C$. The counts differ by two, so the parity records coincide. How can we choose the multipliers to distinguish these endpoint lists? Giving positions 2, 3, 4 and 5 the colors 0, 1, 1 and 0 produces initial pairs 10 and 01, again of equal parity. If the two starts have the same color, the two bits agree and their sum is even. For different start colors, the sum is odd precisely when the shared endpoint has one of these colors. Give positions 2 and 3 different colors and assign one of these colors to exactly one of positions 4 and 5. For instance, the colors 0, 1, 0 and 2 give initial pairs 01 and 11. The last divisor is common to the formulas, so their total parities now differ.

In \inpaper{sec15}{§§15}–17, with no new probes available, we asked which comparisons preserve the grouping of a common subformula. In \inpaper{sec18}{§§18}–20 adding one to the result of each internal operation left a trace of the grouping in the output. In this setting the number of digits in a single rational observation becomes part of the experimental design.

\disub{sec21.2}{21.2 Why another round may be needed}{21.2 Why another round may be needed}

Suppose the shared endpoint of two divisors can occupy $m$ positions while all other endpoints stay fixed. Only two bits can vary, so even a three-way split in every round requires at least $\lceil\log_3 m\rceil$ rounds. Do equal values of $m$ lead to the same cost? In Theorem 9.3 two classes of length $3^d+3$ both have a maximum of $3^d$ candidate positions for a shared endpoint. One takes $d$ rounds. In the other, a position needed to distinguish the endpoints of one pair serves as a start for another pair. Conflicting color requirements at that position cost one additional round.

The independence criterion of \inpaper{sec8}{§8} also explains why pieces sharing a position in the induction of \inpaper{sec7}{§7} avoid this conflict. A position between the minimum and maximum endpoints may be unattainable from one side. If no feasible intervals from the two pieces cross, their lists combine freely. Section 7.10 shows how to match the colors at a shared position.

The role of a three-way split also depends on what we count when identifying the crossing starts. In Appendix H.9, for each coloring that needs a correction to the first-hit rule, moving a shared endpoint among three positions realizes all three responses. In the family of \inpaper{sec6.1}{§6.1} all three responses occur and the first hits still suffice. Among cases in which the crossing list is determined, the limiting proportion $1/3$ requiring a correction has a counting explanation in H.10–12. Each case needing a correction can be paired with two cases solved by first hits, with no repetitions. The fraction left unpaired tends to zero with length.

When testing a single target, two records may coincide if both reject it. In the 100-input class of \inpaper{sec8.13}{§8.13}, bit 2 of the first response identifies target C if it is 1 and leaves 4,847 candidates if it is 0. Full recovery in that class takes exactly five rounds. The 95 possible shared endpoints in row D cannot be separated in four rounds, and the five-round construction of Theorem 7.1 covers this class. If the first probe doubles only inputs 5 and 6, however, all 95 possibilities give the same response. The optimal cost including this prescribed first round is six.

\begin{datatable}
\begin{longtable}{@{}>{\RaggedRight\arraybackslash}p{137.28pt}>{\Centering\arraybackslash}p{141.07pt}>{\Centering\arraybackslash}p{166.69pt}@{}}
\toprule
\rowcolor{Pale} {\sffamily\bfseries\color{Deep}Information at the outset} & {\sffamily\bfseries\color{Deep}Observation per round} & {\sffamily\bfseries\color{Deep}Recovery and cost} \\
\midrule\endhead
Operators and signs & One change bit per divisor & All divisor endpoints in three rounds in the worst case on 21 inputs \\
\addlinespace[1.5pt]
Operators and signs & One bit for the parity of the change count & The same task in 21 rounds in the worst case on 21 inputs \\
\addlinespace[1.5pt]
Operators and signs & Exact multiplier of each quotient & Both boundaries at every division in one round \\
\addlinespace[1.5pt]
Pure division with unknown signs & One change bit per quotient & Both boundaries in $n-2$ rounds in the worst case for $n\ge2$ \\
\addlinespace[1.5pt]
One added after each operation, leaf order known & A single reduced fraction & Operators and tree from one tuple of integer inputs \\
\bottomrule
\end{longtable}
\end{datatable}

\disub{sec21.3}{21.3 Open questions}{21.3 Open questions}

\begin{enumerate}
\item {\bfseries\color{Deep}Fixing all probes in advance.} Once the class is known, can we reach $2+3^q$ inputs if all $q$ probes must be chosen before any response? The capacities agree through $q=2$. For $q=3$, the guaranteed length for fixed designs lies between 16 and 29 (\inpaper{sec7.14}{§7.14}). On 29 inputs the first response lets us choose the last two probes together. In the restricted candidate space of Corollary 9.6 a fixed design attains the bound.
\item {\bfseries\color{Deep}The extra round in a sign class.} For $d=\lceil\log_3\kappa\rceil$, can the gaps between retained starts tell us whether the cost is $d$ or $d+1$? Theorem 9.2 tests for an adaptive design by assigning a separating round to each candidate pair. Appendix B gives a two-round test in terms of gaps for four starts. With more retained starts we need to recognize simultaneous conflicts arising in different parts of the formula.
\item {\bfseries\color{Deep}Independent components created in one round.} In \inpaper{sec8.6}{§8.6} a coloring with $k+1$ colors splits one component into $k$ nonsingleton components. With three colors, what is the largest possible increase at each length?
\item {\bfseries\color{Deep}An extra parity question.} For sufficiently long formulas the worst-case cost is the information bound $L(n)$ or $L(n)+1$. Which lengths require the extra question? What structure persists along a path of candidate sets that resist bisection by a single question?
\item {\bfseries\color{Deep}One change bit per quotient.} When all signs are known, where between the bounds of Theorem 13.2 does the exact cost of finding both boundaries of each division lie?
\item {\bfseries\color{Deep}Locating discrepancies with a target.} Can we always obtain the list of discrepancies from \inpaper{sec8.12}{§8.12} in two rounds instead of three? Section 8.14 raises two optimization questions. Among the 4,847 candidates for which divisor 2 stays fixed in the first round, can the next two isolate more than 85 candidates individually? If we keep the full first response, 4,750 candidates give the prefix 00001. Choose one of them as a target. Suppose that by the end of round two we must identify every divisor whose endpoint differs from its target endpoint. Can the largest group after round three attain the lower bound of 125 in Appendix G.4?
\item {\bfseries\color{Deep}Adding one at each operation.} Suppose the leaf order is known and the operators are unknown. Allow only the all-ones baseline and rows that change a single 1 to 2. All $n-1$ rows changing positions 2 through $n$ are necessary. These rows suffice for $2\le n\le12$. Do they suffice for all larger $n$? With a wider choice of rows we can encode several observations in one integer tuple as in \inpaper{sec20}{§20}.\end{enumerate}

\disub{sec21.4}{21.4 Time per tonne revisited}{21.4 Time per tonne revisited}

In \inpaper{sec1}{§1} we divided eight pumps equally between two sites and then sixteen pumps among four sites. Both runs lasted six hours. Thus $a,b$ stay fixed and $c,d$ double.

\begin{datatable}
\begin{longtable}{@{}>{\RaggedRight\arraybackslash}p{284.92pt}>{\Centering\arraybackslash}p{79.56pt}>{\Centering\arraybackslash}p{80.56pt}@{}}
\toprule
\rowcolor{Pale} {\sffamily\bfseries\color{Deep}Quantity observed} & {\sffamily\bfseries\color{Deep}$L=(a/(b/c))/d$} & {\sffamily\bfseries\color{Deep}$R=a/(b/(c/d))$} \\
\midrule\endhead
Water pumped per site & 6 to 6 tonnes & 6 to 6 tonnes \\
\addlinespace[1.5pt]
Multipliers of the three direct divisors & $(1/2,2,2)$ & $(1,1,2)$ \\
\addlinespace[1.5pt]
Multiplier of their product $D=bd$ & 2 & 2 \\
\addlinespace[1.5pt]
Parity of the change count & Odd & Odd \\
\addlinespace[1.5pt]
Divisor change bits & 111 & 001 \\
\addlinespace[1.5pt]
Occurrences of $d$ in the denominator before cancellation (A.5) & 1 & 3 \\
\bottomrule
\end{longtable}
\end{datatable}

Both computations gave the same tonnage. To learn which computation was carried out, it suffices to ask whether the first divisor changed. The fleet's time per tonne fell from 30 to 15 minutes. At one site it stayed at 60 minutes. A change in the number dividing the six hours therefore identifies the fleet time $b/c$, and no change identifies the site time $b/(c/d)$. That single bit tells us whether the first divisor ended at $c$ or extended to $d$.

\clearpage

\diheading{secA}{Appendix A Which classes determine the endpoints before probing?}{Appendix A}{\textcolor{Teal}{Appendix A}\quad Which classes determine the endpoints before probing?}

In the pump formulas $L,R$ of \inpaper{sec1}{§1}, we can close two divisors together just after $c$ or extend both through $d$. Either way the output exponent of $d$ is negative. In a longer formula an early closure of two divisors may leave too few to close later. We can decide at the last gap whether a class admits more than one endpoint list.

\disub{secA.1}{A.1 Divisors still open at the last gap}{A.1 Divisors still open at the last gap}

Fix $s_1=1$. Let $\mathcal A$ be the class specified by an operator sequence and an output sign sequence. There are $m=n-1$ gaps. As in \inpaper{sec4}{§4}, in gap $i$ put $d_i=1$ for division and $d_i=0$ for multiplication. Even before we know how many divisors close at $x_i$, the count $c_i$ has known parity $p_i$ determined by

\deqn{s_{i+1}=s_i(-1)^{d_i-p_i},\qquad p_i\in\{0,1\}.}

Close just $p_i$ divisors at each gap and close all remaining ones at the last input. On reaching $x_i$, let $H_i$ count all open divisors, including those closing there. Then

\deqn{H_1=0,\qquad H_{i+1}=H_i-p_i+d_i.}

Under the same parity constraints one may close more but never fewer. Thus this procedure leaves the greatest possible number open. Feasibility requires $H_i\ge p_i$ at every gap. Conversely, under these inequalities, closing the most recently opened divisors first gives a formula as in \inpaper{sec4}{§4}.

{\bfseries\color{Deep}Theorem A.1.} For $m\ge1$ a feasible class has a unique endpoint list if and only if $H_m-p_m\le1$. Write $N_m$ for the number of feasible classes and $U_m$ for the number with a unique list. Then

\deqn{N_m=\binom{2m}{m},\qquad
U_m=\frac{6m}{(m+1)(m+2)}\binom{2m}{m}.}

{\bfseries\color{Deep}Proof.} In a different list, write $c_i=p_i+2q_i$. The integers $q_i$ are nonnegative and at least one is positive. After the closures at the last gap and before opening any new divisor there, we must have

\deqn{H_m-p_m-2\sum_{i=1}^{m}q_i\ge0.}

Hence $H_m-p_m\ge2$ is necessary. Conversely, with that many left, close two more at the last gap alone. Two endpoints move from $n$ to $m$ without changing the final sign.

To count the classes, start at height zero and take two steps per gap, with increments $1-2p_i$ and $2d_i-1$. The two successive heights are

\deqn{2(H_i-p_i)+1,\qquad 2H_{i+1}.}

The first step rules out closing a divisor when none is open, even if a new one opens immediately afterwards. Feasible classes thus correspond bijectively to nonnegative walks of length $2m$. Each pair of steps determines $p_i,d_i$ and we recover the signs starting from $s_1=1$.

The number of nonnegative walks of length $b$ with $h$ downsteps and $2h\le b$ is $\binom{b}{h}-\binom{b}{h-1}$. For a walk that goes negative, reverse the direction of each step through the first visit to $-1$. This gives a walk with $h-1$ downsteps. Reflect through the first visit to $1$ to invert the operation. Taking out-of-range binomial coefficients as zero and setting $b=2m$, the sum over $h=0,\ldots,m$ gives $N_m$.

The height with one step left determines $H_m-p_m$. If this difference is 0 or 1, the height is 1 or 3, respectively. At either height both final steps are allowed. Thus

\deqn{U_m=2\left[\binom{2m-1}{m-1}-\binom{2m-1}{m-3}\right]
=\frac{6m}{(m+1)(m+2)}\binom{2m}{m}.
\qquad\square}

For one input there is a single feasible class with an empty endpoint list. The ratio $U_m/N_m$ counts each class once and tends to zero as $m$ grows. In terms of the Catalan numbers $C_m=\binom{2m}{m}/(m+1)$ we have $U_m=2(C_{m+1}-C_m)$.

For example, take the following operator sequence and output on seven inputs.

\deqn{a\div b\times x\times c\times y\div d\times z,\qquad Q=\frac{acy}{bxdz}.}

Only the first divisor can affect the signs of $b,x,c,y$. Of these, only $b,x$ lie in it. The negative signs of $d,z$ must then come from the second divisor. Thus $D_1=bx$ and $D_5=dz$ give the unique list $(3,7)$. The dividend of the first division must be $a$, so $a/(bx)$ is a subformula. Contract this subformula to $U$ and the second divisor to $V$, leaving $U\times c\times y\div V$. All five parenthesizations of these four inputs give the same endpoint list upon expansion. This class has probability $1/924$ under uniform sampling of classes, and uniform sampling of the $2^6C_6$ labeled parenthesizations assigns it probability $5/8{,}448$.

\disub{secA.2}{A.2 Forty formulas and thirteen partial functions on four inputs}{A.2 Forty formulas and thirteen partial functions on four inputs}

For $a,b,c,d$ in that order there are eight operator sequences with five parenthesizations each. The number of distinguishable records for these forty formulas depends on the information retained.

\begin{datatable}
\begin{longtable}{@{}>{\RaggedRight\arraybackslash}p{339.33pt}>{\RaggedLeft\arraybackslash}p{112.91pt}@{}}
\toprule
\rowcolor{Pale} {\sffamily\bfseries\color{Deep}Information retained} & {\sffamily\bfseries\color{Deep}Distinct records} \\
\midrule\endhead
Operator sequence and function on positive inputs & 20 \\
\addlinespace[1.5pt]
Operator word and real partial function, including its domain & 21 \\
\addlinespace[1.5pt]
Operator sequence and divisor endpoint list & 22 \\
\addlinespace[1.5pt]
Real partial function with the operator sequence omitted & 13 \\
\bottomrule
\end{longtable}
\end{datatable}

Theorem A.1 gives $N_3=20$ and $U_3=18$. For $H_3-p_3\ge2$ the first two operators must both be divisions, with $p_i$ zero in all three gaps. The first two divisors then close together at $c$ or at $d$. Both lists are possible for either last operator, giving $18+2\cdot2=22$ records with endpoints.

If the last operator is multiplication, $(a/(b/c))d$ and $a/(b/(cd))$ agree on positive inputs with value $acd/b$. But with $b=c=1$ and $d=0$, the first gives zero and the second is undefined. With a final division we have precisely $L,R$, whose domains also agree. An endpoint list determines all depths, so recording the domain splits just the former class.

Dropping the operator sequence identifies partial functions across different words, for instance $(ab)/(cd)$ and $a((b/c)/d)$. With arbitrary operators a depth $k_i$ may be followed by any depth from zero to $k_i+1$. To rise by one, open a division. Otherwise close as many divisors as needed and multiply. The first three depths are among $000,001,010,011,012$. Appending the last depth gives $2+3+2+3+4=14$ sequences.

As in \inpaper{sec1}{§1}, encode depth zero, odd depth and positive even depth by states $0,1,2$, respectively. Equal state sequences give equal domains and values. Conversely, setting all other inputs to 1 and trying 0 and 2 at one position distinguishes the three states. The only sequence containing depth 3, namely $0123$, has the same states as $0121$. The two pump formulas thus coalesce, leaving thirteen partial functions.

\disub{secA.3}{A.3 Counting by the number of disjoint divisors}{A.3 Counting by the number of disjoint divisors}

This count of thirteen partial functions extends to any length. Every state sequence starts at 0 and has no 2 immediately after a 0. Conversely, every such sequence is realizable. Take the state numbers themselves as depths. They rise by at most one at each step, so A.2 applies.

{\bfseries\color{Deep}Theorem A.2.} Real partial functions of length $n$ with $d$ occurrences of state 1 correspond bijectively to pairs consisting of an operator sequence and an endpoint list with exactly $d$ divisor intervals, all pairwise disjoint. Their number and the sum over $d$ are

\deqn{\binom{n+d-1}{2d},\qquad
\sum_{d=0}^{n-1}\binom{n+d-1}{2d}=F_{2n-1},}

respectively, where $F_1=F_2=1$.

{\bfseries\color{Deep}Proof.} Start an interval at each 1 and include all immediately following 2s. The next 1 starts a new interval. Since 2 cannot follow 0, every 2 belongs to exactly one interval. Put a division just before each interval and multiplications in all other gaps. Call a list with disjoint divisor intervals \emph{flat}. This includes the case of \inpaper{sec9}{§9} in which a divisor takes only a consecutive product following a division. To invert the construction, write 1 at the first position of each interval, 2 elsewhere inside it and 0 outside.

In the $n-1$ positions after the first, place $d$ intervals of positive length separated and flanked by $d+1$ gaps of nonnegative length. Reserving one position per interval leaves $n-1-d$ positions to distribute among $2d+1$ slots, giving the displayed binomial coefficient. For length $n$ let $T_n$ count state sequences and $V_n$ those ending in a positive state. Then

\deqn{T_{n+1}=2T_n+V_n,\qquad V_{n+1}=T_n+V_n.}

Thus $T_{n+2}=3T_{n+1}-T_n$ with $T_1=1,T_2=2$. The odd-indexed Fibonacci numbers have the same initial values and recurrence, giving the stated total. $\square$

For instance, on five inputs $F_9=34$. The total agrees with Hein and Huang's count by depths in binary trees [\inpaper{ref8}{8}, Proposition 3.22]. Send a depth sequence to $(0,k_1+1,\ldots,k_n+1)$. Every entry after the first is at least 1 and exceeds the preceding entry by at most one. For the resulting sequence $h$ we have $1\le h_{i+1}\le h_i+1$. At gap $i$ close $h_i+1-h_{i+1}$ divisors and open one. This realizes the sequence as right depths in a pure division tree on $n+1$ leaves [\inpaper{ref6}{6}, §2.8]. Removing the initial zero and subtracting one recovers an admissible depth sequence. In the shifted sequence, distinguish 0 from 1 and use parity from depth 2 onwards. Reflecting the tree reverses leaf order and gives their left-depth classification. With $n$ internal vertices, their notation gives $C^2_{2,n}=F_{2n-1}$.

The two corresponding computations have the same domain since both exclude zero at states 1 and 2. In the flat formula $Q_{\mathrm{flat}}$ both states have exponent $-1$. Write $J_2$ for the positions in state 2. In the original function $Q$ these have exponent $+1$, so

\deqn{Q=Q_{\mathrm{flat}}\prod_{j\in J_2}x_j^2
  =Q_{\mathrm{flat}}P_0^2.}

For instance, the state sequence $0121$ of both pump formulas corresponds to the flat formula $(a/(bc))/d$. Multiplying its value $a/(bcd)$ by $c^2$ gives $ac/(bd)$. Although the pump formulas each contain three divisions, Theorem A.2 counts them by the two divisions of their flat representative.

\disub{secA.4}{A.4 Nonunique lists and the pattern 312 after stack sorting}{A.4 Nonunique lists and the pattern 312 after stack sorting}

The two counts in Theorem A.1 are the sizes of two sets enumerated by Defant [\inpaper{ref10}{10}, Theorems 17 and 15] in stack sorting. We can assign one permutation to each class in a way that also preserves the inclusion of these sets.

Leave the empty word fixed. For a nonempty word with maximum $v$, define one pass of stack sorting by

\deqn{\mathcal S(XvY)=\mathcal S(X)\mathcal S(Y)v.}

A permutation contains 312 if three entries in their original order are largest, smallest and middle among the three. They need not be consecutive.

{\bfseries\color{Deep}Theorem A.3.} There is a bijection $\Phi_n$ between length-$n$ classes $\mathcal A$ and permutations $\pi$ of length $n$ for which $\mathcal S(\pi)$ avoids 132, 231 and 321. A class has a unique endpoint list precisely when $\mathcal S(\Phi_n(\mathcal A))$ also avoids 312.

{\bfseries\color{Deep}Proof.} For $n=1$ assign the permutation 1 to the unique class. For $n\ge2$ first turn the walk of A.1 into a bit and an ordered list of binary trees. Either child position of a vertex may be empty in this proof.

{\bfseries\color{Deep}From the walk to a forest.} Remove the last step, setting $\varepsilon=0$ for a downstep and $\varepsilon=1$ for an upstep. The remaining height is $2r-1$ with $r=H_m-p_m+1$. Thus uniqueness means $r\le2$. Match each downstep to the nearest unmatched upstep preceding it. Cutting at the $2r-1$ unmatched upsteps leaves $2r$ pieces that return to their starting heights without falling below them. All matches lie within pieces, since a downstep could reach an earlier piece only after matching the intervening upstep.

Send the empty piece to the empty tree. Each nonempty piece factors uniquely as $UXDY$, using its first upstep $U$ and first return step $D$. Attach the trees of $X,Y$ to the left and right of a new root. Pair the $2r$ trees in order, adjoining a root to each pair, to obtain a list $(A_1,\ldots,A_r)$ of nonempty trees. There are $m-r$ matched pairs inside the pieces, hence $m$ vertices in all. Remove the roots, convert the trees back into pieces, insert an upstep between successive pieces and restore the last step to recover the walk.

{\bfseries\color{Deep}Admissible first labels.} The patterns 132, 231 and 321 exhaust the triples with a descent in the last two places. A stack-sorted word avoiding them is increasing after its first entry $\ell$. Write it as $\sigma_\ell$. A 312 occurrence requires two later entries smaller than $\ell$, giving $\binom{\ell-1}{2}$ occurrences.

Make the maximum the root and recurse on the words to its left and right. Each parent has a larger label than its children. Inorder traversal recovers the permutation and postorder gives the result of $\mathcal S$. Conversely, label an arbitrary shape in postorder by $\sigma_\ell$. Only the edge joining the first leaf $f$ to its parent needs checking because all remaining labels increase. If the parent is in postorder position $p$, its label exceeds that of $f$ precisely when $\ell<p$. For a single child $f$ we have $p=2$. With two children, $f$ is the left leaf and the right subtree $S$ gives $p=|S|+2$.

{\bfseries\color{Deep}From a forest to a permutation.} In $A_1$ replace the first postorder leaf $f$ by a new parent. Choose its children and the first label as follows.

\begin{datatable}
\begin{longtable}{@{}>{\RaggedRight\arraybackslash}p{64.20pt}>{\RaggedRight\arraybackslash}p{311.66pt}>{\RaggedRight\arraybackslash}p{69.18pt}@{}}
\toprule
\rowcolor{Pale} {\sffamily\bfseries\color{Deep}List length} & {\sffamily\bfseries\color{Deep}Children of the new parent} & {\sffamily\bfseries\color{Deep}First label $\ell$} \\
\midrule\endhead
$r=1$ & Place $f$ on the left for $\varepsilon=0$ and on the right for 1. & $1$ \\
\addlinespace[1.5pt]
$r=2$ & Put $f$ on the left and $S=A_2$ on the right. & $1+\varepsilon$ \\
\addlinespace[1.5pt]
$r\ge3$ & Put $f$ on the left and the tree $S$ constructed below on the right. & $j+2$ \\
\bottomrule
\end{longtable}
\end{datatable}

In the last case mark the root of $A_r$. Construct the path from the root of $S$ to the mark from $A_2,\ldots,A_{r-1}$. Its initial direction is left for $\varepsilon=0$ and right for 1. Reverse direction at every change of tree. In each $A_i$ link the vertices on its left spine, starting at the root, in the current direction. Take one more step in that direction from the last vertex to the root of the next tree. At each vertex attach its original right branch opposite the outgoing path edge. Attach $A_r$ intact at the end. The mark lies below the root of $S$, so its postorder index $j$ satisfies $1\le j\le |S|-1$. Hence $\ell=j+2<p$.

Label the $n$ vertices, including the new parent, by $\sigma_\ell$ in postorder. The inorder traversal gives $\Phi_n(\mathcal A)$.

{\bfseries\color{Deep}Inverse.} Rebuild the tree from the permutation. Read the label $\ell$ of its first leaf $f$. Contract the subtree at its parent to a leaf to get $A_1$. If the parent had one child, its side determines the bit. With two children and $\ell\le2$, the right subtree is $A_2$ and $\varepsilon=\ell-1$. For $\ell\ge3$ mark the vertex of postorder rank $\ell-2$ in the right subtree. The first direction from its root toward the mark gives the bit. Split the path at each change of direction. In each run, link the tails of its edges along a left spine and attach the off-path branches on the right to recover $A_2,\ldots,A_{r-1}$. The subtree at the mark is $A_r$. These operations invert the construction in both directions. Since $r\ge3$ precisely when $\ell\ge3$, the claim follows. $\square$

For the class of $L,R$ all six steps go up. The last bit is 1 and $A_1,A_2,A_3$ each have a single vertex. When $A_3$ is the right child of $A_2$, the mark has index $j=1$. Thus $\ell=3$ and the tree labeled $3124$ in postorder has inorder traversal $3421$. The first three entries of $\mathcal S(3421)=3124$ form 312, certifying nonuniqueness. By Defant [\inpaper{ref10}{10}, Corollary 14(vi)], the sorted word avoids both 312 and 321 exactly when the original permutation avoids 3412 and 3421. Here the sorted word already avoids 321, so we can test before sorting. The other class in A.2 with a final multiplication corresponds to $3412$ by changing just the last bit to 0. Its sorted word is again $3124$. The mixed formula on seven inputs in A.1 corresponds to $1324657$ and sorts to $1234567$.

\disub{secA.5}{A.5 Depth in the denominator before cancellation}{A.5 Depth in the denominator before cancellation}

Both pump formulas reduce to $ac/(bd)$. Which factors must we keep during conversion to fractions for the denominator to retain the difference in the depth of $d$? Following Bergstra and Tucker [\inpaper{ref11}{11}, Proposition 3.2], start each input at $x/1$. Use ordinary multiplication of fractions and the following division rule.

\deqn{\frac{p/q}{r/s}\ \longmapsto\ \frac{ps^2}{qrs}.}

The new denominator is nonzero exactly when $q,r,s$ are all nonzero.

{\bfseries\color{Deep}Proposition A.4.} Given the operator sequence and output signs, the multiplicities of the inputs in this uncancelled denominator and the divisor endpoint list determine each other.

{\bfseries\color{Deep}Proof.} For an input of depth $k$ write $u_k,v_k$ for its numerator and denominator multiplicities. Multiplication and passage through the left operand of a division preserve both. As part of the right operand $r/s$ it occurs in $s^2$ with multiplicity $2v_k$ and in $rs$ with multiplicity $u_k+v_k$. Hence

\deqn{(u_0,v_0)=(1,0),\qquad
(u_{k+1},v_{k+1})=(2v_k,u_k+v_k).}

Thus $u_k+2v_k$ doubles at each level and $u_k-v_k$ changes sign. Both start at one, so

\deqn{u_k+2v_k=2^k,\qquad u_k-v_k=(-1)^k,\qquad
v_k=\frac{2^k-(-1)^k}{3}.}

Write $m_i$ for the denominator multiplicity of $x_i$. Then $2^{k_i}=3m_i+s_i$. These depths give the arrival counts by

\deqn{c_i=k_i+d_i-k_{i+1}\quad(i<n),\qquad c_n=k_n.}

At each position close this many divisors, starting with the most recently opened, to recover all endpoints. Conversely, counting the intervals covering each input gives $k_i$ and then $v_{k_i}$. $\square$

Eliminating $u_k$ from the recurrences gives $v_{k+2}=v_{k+1}+2v_k$. With $v_0=0$ and $v_1=1$, the denominator multiplicities are the \href{https://oeis.org/A001045}{Jacobsthal numbers} $0,1,1,3,5,11,\ldots$. If we also record the numerator, the relation

\deqn{u_k=\frac{2^k+2(-1)^k}{3},\qquad k=\log_2(u_k+2v_k)}

recovers the depth even without output signs. Denominator multiplicity alone is 1 at both depths 1 and 2. For instance, $(a/b)/c$ and $a/(b/c)$ both have denominator $bc$. The sign of the exponent of $c$ differs, so $3m_i+s_i$ restores the distinction. In the pump formulas the sign sequence $(+,-,+,-)$ is the same and the denominator multiplicity of $d$ differs.

\begin{datatable}
\begin{longtable}{@{}>{\RaggedRight\arraybackslash}p{61.67pt}>{\RaggedRight\arraybackslash}p{108.67pt}>{\RaggedRight\arraybackslash}p{122.07pt}>{\RaggedRight\arraybackslash}p{69.12pt}>{\RaggedRight\arraybackslash}p{69.12pt}@{}}
\toprule
\rowcolor{Pale} {\sffamily\bfseries\color{Deep}Formula} & {\sffamily\bfseries\color{Deep}Fraction obtained} & {\sffamily\bfseries\color{Deep}Denominator counts} & {\sffamily\bfseries\color{Deep}Depths} & {\sffamily\bfseries\color{Deep}Arrivals} \\
\midrule\endhead
$L$ & $ac^2/(bcd)$ & $(0,1,1,1)$ & $(0,1,2,1)$ & $(0,0,2,1)$ \\
\addlinespace[1.5pt]
$R$ & $ac^2d^2/(bcd^3)$ & $(0,1,1,3)$ & $(0,1,2,3)$ & $(0,0,0,3)$ \\
\bottomrule
\end{longtable}
\end{datatable}

For the final input $d$, the values of $3m_4+s_4$ are 2 and 8. The depths are 1 and 3, so at the preceding input $c$ two divisors close in $L$ and none in $R$. The multiplicity of $d$ in the denominator detects the same difference as varying the numbers of pumps and sites together in \inpaper{sec1}{§1}.

\disub{secA.6}{A.6 Simultaneously minimizing the depths of a partial function}{A.6 Simultaneously minimizing the depths of a partial function}

In the pump example $d$ lies in one level of divisors in $L$ and three in $R$. We can lower the depth of $d$ to one without increasing any other depth. If we allow the input order to vary, how many formulas put every input at its minimum depth?

{\bfseries\color{Deep}Proposition A.5.} Fix a real partial function representable by pure division on $n\ge2$ independent inputs, each used once. If $r$ exponents are negative, exactly $r(n-2)!$ formulas with arbitrary input order minimize all depths simultaneously.

{\bfseries\color{Deep}Proof.} In pure division only the first position has depth zero. Set all inputs to 1 and change one to zero. The unique choice leaving the computation defined identifies the first input. The second position has depth one and must carry a negative exponent.

Arrange the remaining inputs arbitrarily. Start a block at every negative exponent and include all positive exponents up to the next block. Divide from left to right within each block. Dividing the first input by these blocks in order puts negative exponents at depth one and the other positive exponents at depth two. These are the minima permitted by Proposition 1.1 and preserve the original domain. There are $r$ choices for the second input and $(n-2)!$ arrangements of the rest. For each order the depths determine the arrival counts. The closing order in \inpaper{sec4.2}{§4.2} then determines every endpoint. With no multiplication, Lemma 4.1 gives a unique tree. $\square$

For the pump formulas choose $b$ or $d$ second and order the remaining two inputs. With $r=2$ this gives four formulas.

\deqn{(a/(b/c))/d,\qquad (a/b)/(d/c),\qquad
(a/(d/c))/b,\qquad (a/d)/(b/c).}

Keeping the order $a,b,c,d$ leaves only $L$. We now extend the passage from $R$ to $L$ in this order to words that also contain multiplication.

\disub{secA.7}{A.7 Four identities for regrouping a fixed operator sequence}{A.7 Four identities for regrouping a fixed operator sequence}

{\bfseries\color{Deep}Theorem A.6.} Fix the input order and the operator in every gap. Two parenthesizations represent the same real partial function if and only if one can be transformed into the other by finitely many applications of the following four identities in either direction. Each capital letter may stand for any subformula.

\deqn{\begin{aligned}
(1)\quad &(AB)C=A(BC),\\
(2)\quad &(AB)/C=A(B/C),\\
(3)\quad &A/(B/(C/D))=(A/(B/C))/D,\\
(4)\quad &A/((B/(C/D))E)=(A/(B/C))/(DE).
\end{aligned}}

{\bfseries\color{Deep}Proof.} Suppose all substituted expressions are defined. Both sides of (1) are always defined, those of (2) precisely for $C\ne0$, and those of (3) precisely for $BCD\ne0$, with equal values in each case. Both sides of (4) are defined precisely for $BCDE\ne0$ and give $AC/(BDE)$. Thus every move preserves the domain and value of the whole formula.

{\bfseries\color{Deep}Equal depths.} Applying (1) or (2) from right to left moves an operation out of the right child of a product. The sum of the leaf counts of the right children of all products decreases by the number of leaves in $C$. Every leaf retains its depth. At termination every product has a single leaf on its right. The depths give the division endpoints by \inpaper{sec4.2}{§4.2}, leaving the unique lower representative of \inpaper{sec4.4}{§4.4}.

{\bfseries\color{Deep}Order of depth reduction.} Let $k^*$ be the coordinatewise minimum of the two depth sequences. Both satisfy

\deqn{k_1=0,\qquad d_i\le k_{i+1}\le k_i+d_i,}

and so does $k^*$. Since the real partial functions agree, unequal depths at a position must be positive and of like parity. Work from the right, reducing each depth by two at a time until it reaches $k_i^*$. The depth remains at least the lower bound $d_{i-1}$ imposed on the left. Its right neighbor already satisfies $k_{i+1}^*\le k_i^*+d_i$, so the inequalities hold at every step.

{\bfseries\color{Deep}Moving two levels.} To reduce the depth of $x=x_i$ by two, move two closures from just after $x$ to just before it. Indeed, $c_i$ decreases by two and $c_{i-1}$ increases by two. This also holds for $i=n$ since $c_n=k_n$. Before each step use (1) and (2) to take the lower representative. Let $\mathcal W[z]$ denote successive multiplications or divisions of $z$ by right subformulas, with value $z$ for the empty sequence. For example, $\mathcal W[z]=((z/E)F)/G$.

If a division precedes $x$, the two innermost divisors closing at $x$ are $x$ and $C/x$. Collect the operations through the next divisor closure into $\mathcal W$. We want the move

\deqn{P/\mathcal W[B/(C/x)]\ \longleftrightarrow\ (P/(B/C))/\mathcal W[x].}

On the right, $x$ starts a new divisor and the two divisors containing $B,C$ end before it. To perform this move first use (3) backwards to obtain steps of the form

\deqn{(B/(C/x))/E=B/(C/(x/E)),}

collecting the divisions before the first multiplication on the side of $x$. Denote the result by $X$. If there is no multiplication, apply (3) to $P/(B/(C/X))$. Otherwise use (1) and (2) to combine the part after the first multiplication into $Y$ and apply (4) to $P/((B/(C/X))Y)$. In both cases (1) and (2) connect the resulting divisor on the right to $\mathcal W[x]$.

If a multiplication precedes $x$, the reduced depth is still positive. An outer divisor therefore remains after the two additional closures. In the lower representative $x$ multiplies the preceding expression $C$, so the move is

\deqn{P/\mathcal W[A/(B/(Cx))]\ \longleftrightarrow\
P/\mathcal W[(A/(B/C))x].}

On the left, substitute $Cx$ for $x$ in the preceding move to obtain $(P/(A/B))/\mathcal W[Cx]$. Identities (1) and (2) give $\mathcal W[Cx]=C\cdot\mathcal W[x]$. On the right use (1) and (2) to collect the operations of $\mathcal W$ on $x$, giving $P/((A/(B/C))\mathcal W[x])$. Identity (4) now gives the same expression. In either move the only leaf whose depth changes is $x$, and it loses two levels. Take both formulas to the same lower representative at $k^*$ and reverse one sequence of moves. $\square$

{\bfseries\color{Deep}How many operands does one move need?} Measure a step by its number of substitutable subformulas. With at most four operands, unequal depths for equal real partial functions can only be 1 and 3 at the last position. Depth 3 requires division in all three gaps, so (3) suffices. Equal depths require only (1) and (2). But with single inputs for the letters on the left of (4), neither side of any of (1)–(3) occurs as a subformula. Thus if each step is itself an identity of real partial functions, even the first move from the left of (4) requires five operands.

The domain of a subformula may change at inputs that the outer operation already excludes. Allowing this gives a four-operand move. Replace the divisor $(B/(C/D))E$ on the left of (4) by $B/(C/(DE))$ and apply (3). At $B=C=D=1$ and $E=0$ the old divisor is zero and the new one undefined. The outer division fails in either case, and the domain remains $BCDE\ne0$. Three operands cannot even connect the pure divisions $L,R$. The two groupings $(A/B)/C$ and $A/(B/C)$ differ at $A=B=1$ and $C=2$. Each operand can attain its prescribed value independently. Holding the remaining inputs positive, all outer multiplications and divisions preserve this distinction. Such a move would change the output.

\disub{secA.8}{A.8 Reading the probe count before stack sorting}{A.8 Reading the probe count before stack sorting}

By Theorem A.3 a 312 in the sorted word tells us that at least one round is needed. What further information gives the exact cost? In pure division consider only $s_2,\ldots,s_n$. For $2\le i<n$, call $i$ a transition position if $s_i\ne s_{i+1}$. The starts remaining in \inpaper{sec9.1}{§9.1} after removing forced unit edges are precisely the transition positions minus one.

At most one transition gives $\tau(s)=0$. For two transitions $a<b$, the shared endpoint of starts $u=a-1$ and $v=b-1$ ranges from $b$ through $n$. A third transition $c$ adds $w=c-1$. Until the last position the starts close in even numbers, so at most one pair can close early. Closing the most recent first gives the following alternatives according to $j=e_v$.

\deqn{(e_u,e_v,e_w)=
\begin{cases}
(j,j,n)& b\le j<c,\\
(n,j,j)& c\le j\le n
\end{cases}.}

The display lists $j=n$ only in the second case. All three endpoints then equal $n$, so we include $n$ in the range of each pair when counting possible shared endpoints. The ternary addresses of Theorem B.3 and the shared-endpoint lower bound give

\deqn{\begin{aligned}
\tau(s)&=\lceil\log_3(n-b+1)\rceil &&\text{two transitions},\\
\tau(s)&=\lceil\log_3(1+\max\{c-b,n-c\})\rceil &&\text{three transitions}.
\end{aligned}}

In both cases all probes can be fixed in advance. Adaptivity cannot lower the cost.

\begin{datatable}
\begin{longtable}{@{}>{\RaggedRight\arraybackslash}p{67.30pt}>{\RaggedRight\arraybackslash}p{43.83pt}>{\RaggedRight\arraybackslash}p{66.80pt}>{\RaggedRight\arraybackslash}p{112.09pt}>{\RaggedLeft\arraybackslash}p{37.38pt}>{\RaggedLeft\arraybackslash}p{96.03pt}@{}}
\toprule
\rowcolor{Pale} {\sffamily\bfseries\color{Deep}Transitions} & {\sffamily\bfseries\color{Deep}Starts} & {\sffamily\bfseries\color{Deep}Range of $j$} & {\sffamily\bfseries\color{Deep}Two interval lengths} & {\sffamily\bfseries\color{Deep}Lists} & {\sffamily\bfseries\color{Deep}Minimum rounds} \\
\midrule\endhead
$2,3,4$ & $1,2,3$ & $3$–$7$ & $1,3$ & 5 & 2 \\
\addlinespace[1.5pt]
$2,3,5$ & $1,2,4$ & $3$–$7$ & $2,2$ & 5 & 1 \\
\bottomrule
\end{longtable}
\end{datatable}

In the first row the coloring $0121200$ gives, in order of $j$, the responses $111,001,010,011,011$. Coloring $0120010$ distinguishes the final two candidates by $001,011$. In the second row $0112120$ alone yields $101,111,001,010,011$. Compare also the mixed formula of A.1. Each example has five parenthesizations, yet the costs are two, one and zero.

In the permutation $\pi=\Phi_n(\mathcal A)$ of Theorem A.3 let $(\ell,M)$ be the first adjacent ascent. For two or three transitions it exists and $\ell$ is the first label of the sorted word. Indeed, each run of $h$ equal signs contributes

\deqn{UU(DU)^{h-1}=U(UD)^{h-1}U.}

Remove the last upstep as bit 1 and cut at the unmatched upsteps. Each run gives an empty piece and $(UD)^{h-1}$. Pairing them gives a right chain with $h$ vertices. After inserting the new parent at the terminal leaf of the first chain, inorder traversal gives the ancestors of the new parent in decreasing order, then the left leaf $\ell$ and the new parent $M$ as the first ascent.

For two transitions the three chains have lengths $(h_1,h_2,h_3)=(a-1,b-a,n-b)$. The right subtree $S$ in A.4 has $h_2-1$ vertices to the left of the root and $h_3$ to the right. The mark has postorder rank $h_2-1+h_3$, so $\ell=h_2+h_3+1$. In $S$ the last inorder leaf is in postorder position $h_2$, giving $\pi_n=h_2$. Thus $\ell-\pi_n=n-b+1$.

For three transitions the lengths are $(a-1,b-a,c-b,n-c)$. From the root of $S$ go right and then left to the mark. Its postorder rank is $h_2-1+h_4$, so $\ell=h_2+h_4+1$, and the new parent is $M=h_2+h_3+h_4+2$. In the inorder traversal, $M$ and the root of $S$, labeled $M-1$, have $h_2-1$ vertices between them. Let $d$ be the absolute difference of their positions. Since $d=h_2$, we obtain

\deqn{c-b=M-1-\ell,\qquad n-c=\ell-d-1.}

Does the sorted word also determine the cost? Keep the first row fixed and change the transitions of the second row to make the two sorted words agree.

\begin{datatable}
\begin{longtable}{@{}>{\RaggedRight\arraybackslash}p{68.46pt}>{\RaggedRight\arraybackslash}p{55.51pt}>{\RaggedRight\arraybackslash}p{55.51pt}>{\RaggedLeft\arraybackslash}p{32.82pt}>{\RaggedRight\arraybackslash}p{113.68pt}>{\RaggedLeft\arraybackslash}p{97.47pt}@{}}
\toprule
\rowcolor{Pale} {\sffamily\bfseries\color{Deep}Transitions} & {\sffamily\bfseries\color{Deep}$\pi$} & {\sffamily\bfseries\color{Deep}$\mathcal S(\pi)$} & {\sffamily\bfseries\color{Deep}$d$} & {\sffamily\bfseries\color{Deep}Two interval lengths} & {\sffamily\bfseries\color{Deep}Minimum rounds} \\
\midrule\endhead
$2,3,4$ & $5763214$ & $5123467$ & 1 & $1,3$ & 2 \\
\addlinespace[1.5pt]
$2,4,5$ & $5716324$ & $5123467$ & 2 & $1,2$ & 1 \\
\bottomrule
\end{longtable}
\end{datatable}

The first ascent before sorting is $(5,7)$ in both rows, but only the second has 1 between 7 and 6. Its four candidates are separated in one round by $0001120$. The responses at starts $1,3,4$ for $j=4,5,6,7$ are $111,010,011,001$, respectively. Both permutations sort to $5123467$. The distance between 7 and 6 that distinguishes one round from two survives in the original permutation.

\diheading{secB}{Appendix B Conflicting requirements for separating endpoints at four starts}{Appendix B}{\textcolor{Teal}{Appendix B}\quad Conflicting requirements for separating endpoints at four starts}

In the six-input example of \inpaper{sec9}{§9}, a position used to distinguish the earlier endpoints served again as a start when we tried to distinguish the later endpoints. To see how this constraint persists over several rounds, we first determine where the endpoints of four starts can move together.

\disub{secB.1}{B.1 Three forms of the four endpoints}{B.1 Three forms of the four endpoints}

In pure division, remove the unit edges forced by the signs and the final edge. Suppose the remaining starts are $a<b<c<h$. Define the intervals and their lengths by

\deqn{X=(b,c],\qquad Y=(c,h],\qquad Z=(h,n],
\qquad (P,Q,R)=(c-b,h-c,n-h).}

We have $P,Q\ge1$, and since $h\le n-2$ we have $R\ge2$. An even number of edges close at every position before $n$. The number of the four edges closing at the last position is therefore even as well. Thus the edges share endpoints in pairs or all four close together.

\begin{datatable}
\begin{longtable}{@{}>{\RaggedRight\arraybackslash}p{71.55pt}>{\RaggedRight\arraybackslash}p{121.50pt}>{\RaggedRight\arraybackslash}p{133.54pt}>{\RaggedLeft\arraybackslash}p{111.25pt}@{}}
\toprule
\rowcolor{Pale} {\sffamily\bfseries\color{Deep}Form} & {\sffamily\bfseries\color{Deep}$(e_a,e_b,e_c,e_h)$} & {\sffamily\bfseries\color{Deep}Allowed range} & {\sffamily\bfseries\color{Deep}Lists} \\
\midrule\endhead
A & $(x,x,z,z)$ & $x\in X,\ z\in Z$ & $PR$ \\
\addlinespace[1.5pt]
B & $(u,y,y,u)$ & $y\in Y,\ u\in Z$ & $QR$ \\
\addlinespace[1.5pt]
C & $(u,u,v,v)$ & $u,v\in Z,\ v\le u$ & $R(R+1)/2$ \\
\bottomrule
\end{longtable}
\end{datatable}

If a pair closes by $c$, it consists of the first two edges opened, giving A. Otherwise, if a pair closes by $h$, its starts are $b,c$, giving B. Once all four edges are open, either the pair opened at $c,h$ closes first or all four close together, giving C. Conversely, every list in the table realizes the prescribed arrival parities without a crossing.

Fix the last two endpoints at $h+1$. In A and C the first two can then end together anywhere in $X\cup Z$. Fix the two outer endpoints at $u\in Z$. In B and C the middle two can then end together anywhere in $Y\cup\{u\}$. Since in \inpaper{sec9.1}{§9.1} we have $H_0=X\cup(Z\setminus\{n\})$ and $H_1=Y$, no pair exceeds the maximum $\kappa=\max(P+R,Q+1)$ attained by these two cases.

\disub{secB.2}{B.2 When two choices remain indistinguishable through the last round}{B.2 When two choices remain indistinguishable through the last round}

Can we resolve two pairs together in the number of rounds needed for a single shared endpoint? In trying to separate all four families below, each time we secure the distinctions needed for one pair we leave a branch on which two other lists give the same response.

{\bfseries\color{Deep}Theorem B.1.} Let $q\ge1$. From the positions after $h$ choose $3^q-1$ positions to form a set $T$, and let $w$ be its minimum. Suppose that with all other endpoints fixed, the candidates include the following four families for $t\in T$. Then $q$ adaptive probes cannot distinguish all candidates.

\deqn{\begin{aligned}
 A_t&=(c,c,t,t), & P_t&=(t,t,w,w),\\
 B_t&=(t,h,h,t), & D_t&=(t,t,t,t).
\end{aligned}}

{\bfseries\color{Deep}Proof.} Suppose to the contrary that a design distinguishes all candidates within $q$ rounds. Put $M=3^{q-1}$. In a family where only the shared endpoint of two starts varies, each round gives at most three branches. Thus at most $M$ members of that family can give the same first response if the remaining probes are to distinguish them.

First compare $A_w$ with all the $P_t$. The last two endpoints are $w$, and the first two are both $c$ or both $t$. The branch containing $A_w$ can contain at most $M-1$ lists $P_t$. In particular, at most $M-1$ positions $t$ have the color of $c$.

Thus at least $2M$ positions $t$ have a color different from that of $c$. For the corresponding $A_t$, the first two responses are fixed and the third is one. Each of the two branches determined by the fourth response can contain at most $M$ lists, so each contains exactly $M$. The $M$ positions giving fourth response zero have the same color as $h$. Call this set $U$. For $t\in U$ all four endpoints in $B_t,D_t$ have the color of $h$, so all these lists give the same response.

Now suppose $r$ rounds remain, $|U|=3^r$, and one branch contains all $B_t,D_t$ with $t\in U$. If $r>0$, consider first only the $B_t$ under the new coloring. Only the first and fourth endpoints move together, so at most $3^{r-1}$ lists can share a response. For positions $t$ of a color different from that of $h$, the fourth response is one and only the first response can separate them. Thus at least $3^{r-1}$ positions $t$ have the color of $h$. Retain that many. Once again all the corresponding $B_t,D_t$ give a single response. Following this branch down to $r=0$ leaves two distinct lists $B_t,D_t$ for one position $t$. $\square$

At each step we reduced $U$ anew according to the coloring chosen on that branch, so the same lower bound applies even to designs that change the next coloring in light of the first response. With four remaining starts and $R\ge3^q-1$, the table in B.1 contains all four required families.

{\bfseries\color{Deep}Corollary B.2.} For $n\ge6$, the class with only starts $1,2,3,4$ remaining satisfies

\deqn{\kappa=n-3,\qquad \tau(s)=\lceil\log_3(n-2)\rceil.}

{\bfseries\color{Deep}Proof.} Since $P=Q=1$ and $R=n-4$, we have $\kappa=n-3$. Put $d=\lceil\log_3(n-3)\rceil$. If $n-3<3^d$, the shared-endpoint lower bound alone suffices. If $n-3=3^d$, Theorem B.1 rules out $d$ rounds.

A fixed design gives the upper bound. Put $q=\lceil\log_3(n-2)\rceil$. Give positions 1 and 3 the all-zero address of length $q$ and positions 2 and 4 the all-one address. Give the remaining $n-4$ positions distinct ternary addresses excluding these two. Use one digit as the color in each round. If start 1 always reports zero, the form is A. If start 2 always reports zero, the form is B. Otherwise it is C. The last pair in A, the outer pair in B and both the first and last pairs in C all have start colors 0 and 1 in order. From the responses $01,10,11$ we read the respective endpoint colors $0,1,2$. $\square$

For $d\ge2$, another class attains the smaller of the two costs in \inpaper{sec9.4}{§9.4} with four remaining starts. Put $K=3^d$ and $n=K+3$, and take $(a,b,c,h)=(1,2,K,K+1)$. Then $\kappa=K$. Give $a,c$ the all-zero address and $b,h$ the all-one address. Give the two positions in $Z$ distinct addresses beginning with zero but containing at least one nonzero digit. Fill $X$ with the remaining addresses, including the address of $c$ and excluding those used in $Z$.

{\bfseries\color{Deep}Form B occurs exactly when the second start reports zero in every round and the first start reports zero in the first round.} Indeed, in B we have $y=h$ and $u\in Z$. In A and C, for the second start always to report zero, the first pair must share an endpoint with the all-one address. Hence the first start reports one initially. Distinguish A from C by checking which of the intervals $X,Z$ contains the position given by the first pair’s address, and read the remaining endpoint from the last pair. In B read $u$ from the outer pair. Looking only at the second start could admit A as well. For example, with $d=2$, assigning position 4 in $X$ the address $11$ makes the second start report zero in both rounds for $(4,4,11,11)$ as well.

\disub{secB.3}{B.3 All classes solvable in at most one round}{B.3 All classes solvable in at most one round}

{\bfseries\color{Deep}Theorem B.3.} In pure division with $t$ remaining starts,

\deqn{\tau(s)\le1\quad\Longleftrightarrow\quad t\le3\ \text{and}\ \kappa\le3.}

In particular, if $t\le3$ then always $\tau(s)=\lceil\log_3\kappa\rceil$.

{\bfseries\color{Deep}Proof.} For $t\ge4$, write the first four starts as $a<b<c<h$ and set $T=\{h+1,n\}$. Close all later starts at $n$. Since none of them opens before $h+1$, none crosses any edge of the four families of Theorem B.1. Applying that theorem with $q=1$ shows that one round is insufficient. If $\kappa>3$, the shared-endpoint lower bound of \inpaper{sec9}{§9} also rules out one round.

For $t\le1$ no probes are needed. For $t=2$ read the shared endpoint from a ternary address. For $t=3$ write the starts as $a<b<c$. The possible triples of endpoints are

\deqn{(x,x,n)\quad(b<x\le c),\qquad
(n,y,y)\quad(c<y\le n).}

Hence $\kappa=\max(c-b+1,n-c)$. Put $d=\lceil\log_3\kappa\rceil$ and give $a,b,c,n$ addresses of length $d$ consisting of repetitions of 0, 1, 2 and 0, respectively. Fill $(b,c]$ excluding the all-zero address and $(c,n]$ including it, with no repetitions within either interval. If $a$ always reports zero, we have the second form. If it reports one at least once, we have the first. In each form the starts of the two endpoints that move together have different colors, so their responses give the address of the shared endpoint. $\square$

If $\kappa\le3$, the compressed length of \inpaper{sec9.1}{§9.1} is at most 7. After compression the starts begin at 1 and 2, with the rest chosen from $3,\ldots,n'-2$. The cases with at least four remaining starts and $\kappa\le3$ are $(1,2,3,4)$ at length 6, and $(1,2,3,5)$ and $(1,2,3,4,5)$ at length 7. We examined all colorings up to renaming the colors. The table compares the number of lists in each class with the maximum number of distinct records available in one round.

\begin{datatable}
\begin{longtable}{@{}>{\RaggedLeft\arraybackslash}p{99.52pt}>{\Centering\arraybackslash}p{77.80pt}>{\RaggedLeft\arraybackslash}p{26.07pt}>{\RaggedLeft\arraybackslash}p{119.58pt}>{\RaggedLeft\arraybackslash}p{107.67pt}@{}}
\toprule
\rowcolor{Pale} {\sffamily\bfseries\color{Deep}Compressed length $n'$} & {\sffamily\bfseries\color{Deep}Remaining starts} & {\sffamily\bfseries\color{Deep}Lists} & {\sffamily\bfseries\color{Deep}Max. records in one round} & {\sffamily\bfseries\color{Deep}Sign classes at length $n$} \\
\midrule\endhead
6 & $1,2,3,4$ & 7 & 6 & $n-5$ \\
\addlinespace[1.5pt]
7 & $1,2,3,5$ & 9 & 8 & $n-6$ \\
\addlinespace[1.5pt]
7 & $1,2,3,4,5$ & 12 & 10 & $n-6$ \\
\bottomrule
\end{longtable}
\end{datatable}

Undoing the compression gives $a_2=n-n'+2$, and we may choose $a_1$ freely before it. Once we specify the remaining starts, arrival parity determines the sign sequence. Thus for $n\ge6$ the number of sign classes with at most three possible positions for a shared endpoint that nevertheless require two rounds is $(n-5)+2(n-6)=3n-17$.

\disub{secB.4}{B.4 When the entire middle interval is needed}{B.4 When the entire middle interval is needed}

Even when $R$ is below the threshold in Theorem B.1, the two middle starts can cost an extra round. Both sign classes below have length 19.

\begin{datatable}
\begin{longtable}{@{}>{\RaggedRight\arraybackslash}p{138.81pt}>{\RaggedRight\arraybackslash}p{92.69pt}>{\RaggedLeft\arraybackslash}p{55.93pt}>{\RaggedLeft\arraybackslash}p{62.97pt}>{\RaggedLeft\arraybackslash}p{80.24pt}@{}}
\toprule
\rowcolor{Pale} {\sffamily\bfseries\color{Deep}Remaining starts} & {\sffamily\bfseries\color{Deep}$(P,Q,R)$} & {\sffamily\bfseries\color{Deep}$\kappa$} & {\sffamily\bfseries\color{Deep}Lists} & {\sffamily\bfseries\color{Deep}Rounds} \\
\midrule\endhead
$1,9,11,12$ & $(2,1,7)$ & 9 & 49 & 2 \\
\addlinespace[1.5pt]
$1,2,4,12$ & $(2,8,7)$ & 9 & 98 & 3 \\
\bottomrule
\end{longtable}
\end{datatable}

In the second row fix $u\in Z$. The two middle endpoints in $(u,y,y,u)$ can range over the nine positions of $Y\cup\{u\}$. For two rounds to suffice, the first probe must divide these positions into three branches of three each. The eight positions of $Y$ split into groups of sizes $3,3,2$, and every choice of $u$ must fill the group of two. Hence all seven positions of $Z$ give the same responses at $b,c$. Now vary $u$ in $(u,u,13,13)$. Only the response at $a$ can vary in the first round. The two rounds together distinguish at most $2\cdot3=6$ choices.

{\bfseries\color{Deep}Proposition B.4.} If $q\ge1$ and $Q=3^q-1$, recovery in $q$ rounds requires $R\le3^{q-1}$.

{\bfseries\color{Deep}Proof.} For induction take any subset $Y'$ of $Y$ containing $h$ and any subset $U$ of $Z$. Consider only forms B and C restricted to $y\in Y'$, $u,v\in U$ and $v\le u$. We show that when $|Y'|=3^q-1$, distinguishing this family in $q$ rounds implies $|U|\le3^{q-1}$. Neither subset need consist of consecutive positions.

Put $M=3^{q-1}$ and suppose $|U|>M$. For each $u$, use $Y'\cup\{u\}$ as the set of possible endpoints of the middle pair. By the preceding argument $Y'$ splits into groups of sizes $M,M,M-1$. Let $Y''$ be the set of positions in $Y'$ giving the response pair at $b,c$ that occurs $M-1$ times. Every position in $U$ must give that response pair to bring its count to $M$. Now fix $u=\max U$ and vary $v$ in C. The response at $c$ is fixed. Since $|U|>M$, both possible responses at $h$ must occur. Thus some position of $U$ has the same color as $h$, and $h\in Y''$. For $q=1$ this is impossible because $Y''$ is empty.

For $q>1$ divide $U$ into at most three sets according to the responses at $a,h$. For each such set $U'$, restricting B and C to $u,v\in U'$ and $y\in Y''$ gives a single first response. Since $|Y''|=3^{q-1}-1$ and $h\in Y''$, induction gives $|U'|\le3^{q-2}$. Thus $|U|\le3\cdot3^{q-2}=M$, a contradiction. $\square$

\disub{secB.5}{B.5 A two-round test for 224 cases}{B.5 A two-round test for 224 cases}

{\bfseries\color{Deep}Theorem B.5.} For pure division with four remaining starts and $\kappa\le9$, we have $\tau(s)=2$ if both inequalities below hold, and $\tau(s)=3$ otherwise.

\deqn{R\le7,\qquad Q+[P+R=9]\le\min(8,11-R).}

{\bfseries\color{Deep}Computer-assisted proof.} Theorem B.3 rules out one round. A direct construction gives the upper bound of three. In the first round color $a,b$ by 0 and 1, respectively, and $X,Y,Z$ by 0, 1 and 2, respectively. Forms A, B and C then give $0111,1011,1111$ in order. In the two remaining rounds give $a,c$ color 0 and $b,h$ color 1, and assign distinct two-digit ternary addresses within each interval. First reserve address $00$ for $c$ in $X$ and $11$ for $h$ in $Y$. Each interval has size at most nine, and every shared endpoint in the three forms has a pair with different start colors, so we can read every address.

To decide when two rounds suffice, first consider the interval lengths. No variable endpoint can lie between $a$ and $b$. Since $P+R\le9$, $Q\le8$ and $R\ge2$, we need examine only

\deqn{\sum_{R=2}^8 8(9-R)=224}

triples $(P,Q,R)$. Generate the candidates for each triple from the three rows in B.1 and reduce the search over first colorings as follows.

\begin{enumerate}
\item For the four starts use one coloring per partition into equal-color sets. At other positions allow only these colors and one new color. Any two colors absent from the four starts give identical responses at those starts.
\item Positions in $X$ other than $c$ are compared only at $a,b$, and positions in $Y$ other than $h$ only at $b,c$. Permuting the interior positions of either interval permutes the whole candidate set accordingly. Thus we can sort the comparison outcomes within each interval and retain just one representative. In $Z$ we preserve the order of positions because of the condition $v\le u$.
\item Discard a first coloring if four candidates with the same first response differ only in the common endpoint of a fixed pair of starts. That pair can give at most three distinct responses in the final round. For the other colorings group candidates by first response and test whether a single final round can separate every pair in each branch. If any branch fails, move to the next first coloring. Stop when a first coloring succeeds on all branches or when all first colorings have been exhausted.\end{enumerate}

We test the final round in two ways. The first fixes the start colors and assigns endpoint colors one at a time. Record the response of each candidate as soon as all four endpoint colors are known, and discard the partial coloring if that response matches a previous one. The second method sets $q=1$ in Theorem 9.2 and chooses a separating gap and orientation for each candidate pair. As we merge positions required to have the same color, discard the choice as soon as a merger identifies two positions already required to differ. In both methods each surviving choice yields an actual coloring, and no discarded choice admits a completion separating all pairs.

An independent check reverses the order of the final-round search. Fix one of the 15 partitions of the four starts into color classes and assign a distinct four-bit record to each candidate. At every endpoint position restrict the available colors to those that simultaneously give all arriving divisors their assigned responses. At an endpoint position that is also a start, allow only the color already prescribed. Discard the record assignment if any position runs out of colors. If the assignment survives to the end, choose one allowed color at each position. This method examines every possible assignment of records and so also checks the negative results.

The two methods, a search in a different order, and the independent check that recovers colors from records all agreed on the 224 cases. Reapplying the successful designs from each of the first two methods to 5,840 lists gave distinct records within every class. The 44 cases in which two rounds are impossible contain 3,120 lists.

\begin{datatable}
\begin{longtable}{@{}>{\RaggedRight\arraybackslash}p{96.93pt}>{\RaggedLeft\arraybackslash}p{36.85pt}>{\RaggedLeft\arraybackslash}p{36.85pt}>{\RaggedLeft\arraybackslash}p{36.85pt}>{\RaggedLeft\arraybackslash}p{36.85pt}>{\RaggedLeft\arraybackslash}p{36.85pt}>{\RaggedLeft\arraybackslash}p{36.85pt}>{\RaggedLeft\arraybackslash}p{36.85pt}>{\RaggedLeft\arraybackslash}p{46.95pt}@{}}
\toprule
\rowcolor{Pale} {\sffamily\bfseries\color{Deep}$\kappa$} & {\sffamily\bfseries\color{Deep}3} & {\sffamily\bfseries\color{Deep}4} & {\sffamily\bfseries\color{Deep}5} & {\sffamily\bfseries\color{Deep}6} & {\sffamily\bfseries\color{Deep}7} & {\sffamily\bfseries\color{Deep}8} & {\sffamily\bfseries\color{Deep}9} & {\sffamily\bfseries\color{Deep}Total} \\
\midrule\endhead
Two rounds & 2 & 7 & 15 & 26 & 39 & 48 & 43 & 180 \\
\addlinespace[1.5pt]
Three rounds & 0 & 0 & 0 & 0 & 1 & 9 & 34 & 44 \\
\bottomrule
\end{longtable}
\end{datatable}

Grouping the results by $R$ gives the table below. Each entry is the largest $Q$ for which two rounds suffice. All smaller positive values work as well.

\begin{datatable}
\begin{longtable}{@{}>{\Centering\arraybackslash}p{69.68pt}>{\Centering\arraybackslash}p{116.14pt}>{\Centering\arraybackslash}p{131.47pt}>{\Centering\arraybackslash}p{120.55pt}@{}}
\toprule
\rowcolor{Pale} {\sffamily\bfseries\color{Deep}$R$} & {\sffamily\bfseries\color{Deep}Allowed $P$} & {\sffamily\bfseries\color{Deep}$P+R<9$} & {\sffamily\bfseries\color{Deep}$P+R=9$} \\
\midrule\endhead
2 & 1–7 & 8 & 7 \\
\addlinespace[1.5pt]
3 & 1–6 & 8 & 7 \\
\addlinespace[1.5pt]
4 & 1–5 & 7 & 6 \\
\addlinespace[1.5pt]
5 & 1–4 & 6 & 5 \\
\addlinespace[1.5pt]
6 & 1–3 & 5 & 4 \\
\addlinespace[1.5pt]
7 & 1–2 & 4 & 3 \\
\addlinespace[1.5pt]
8 & 1 & Inapplicable & Impossible \\
\bottomrule
\end{longtable}
\end{datatable}

Each row agrees with the two inequalities in the theorem. This criterion was obtained by a finite search for four remaining starts and $\kappa\le9$. $\square$

\disub{secB.6}{B.6 One position makes the difference on 15 inputs}{B.6 One position makes the difference on 15 inputs}

At a fixed length, hold $P$ and $R$ constant and increase $Q$ from 5 to 6. Which boundary in the table do we cross? In the first class of \inpaper{sec9}{§9}, with $(a,b,c,h)=(1,3,4,9)$, we have $(P,Q,R)=(1,5,6)$. Assigning the first coloring $001001122001213$ in actual input order splits the 57 lists into eleven branches. Read the change bits of the four remaining starts in the order $a,b,c,h$ to choose the next coloring. Each color label represents the prefix level at its position. The same first response always uses the same second coloring from the table, while different first responses may use different colorings.

\begin{datatable}
\begin{longtable}{@{}>{\Centering\arraybackslash}p{138.99pt}>{\RaggedLeft\arraybackslash}p{146.06pt}>{\Centering\arraybackslash}p{159.98pt}@{}}
\toprule
\rowcolor{Pale} {\sffamily\bfseries\color{Deep}First response} & {\sffamily\bfseries\color{Deep}Lists remaining} & {\sffamily\bfseries\color{Deep}Second coloring} \\
\midrule\endhead
$0011$ & 4 & $000000100010000$ \\
\addlinespace[1.5pt]
$0101$ & 7 & $001000001120000$ \\
\addlinespace[1.5pt]
$0110$ & 1 & Stop \\
\addlinespace[1.5pt]
$0111$ & 7 & $000000001120012$ \\
\addlinespace[1.5pt]
$1001$ & 4 & $000000000010010$ \\
\addlinespace[1.5pt]
$1010$ & 3 & $000000100000010$ \\
\addlinespace[1.5pt]
$1011$ & 9 & $001201203000031$ \\
\addlinespace[1.5pt]
$1100$ & 1 & Stop \\
\addlinespace[1.5pt]
$1101$ & 7 & $000000001121120$ \\
\addlinespace[1.5pt]
$1110$ & 4 & $000100020000100$ \\
\addlinespace[1.5pt]
$1111$ & 10 & $001000002002001$ \\
\bottomrule
\end{longtable}
\end{datatable}

The second class $(1,2,3,9)$ has $(P,Q,R)=(1,6,6)$ and 63 lists. Both classes satisfy $P+R=7$ and $R=6$, so by the table in B.5 the largest $Q$ admitting a two-round solution is 5. In the second class every first coloring leaves a branch that one further round cannot resolve. For this case the first search program actually visited 5,690 distinct initial color sequences. Identifying sequences that also give the same multiset of response pairs at $b,c$ for positions in the interior of $Y$ reduces the count to 3,210. Either counting convention leads to the same conclusion that two rounds are insufficient.

\disub{secB.7}{B.7 A sufficient condition with more starts}{B.7 A sufficient condition with more starts}

Let the remaining starts be $a_1<\cdots<a_t$ and take $j=4$ or $5$, with $j\le t$. We look for positions to use in Theorem B.1 in the following set.

\deqn{T_j=\{x:a_j<x<n,\quad \#\{i:a_i<x\}\equiv j\pmod2\}\cup\{n\}.}

Take $a_{j-3},\ldots,a_j$ as the four starts and close all earlier starts at $n$. Pair the starts after $a_j$ consecutively, closing each pair immediately after its second start. Send any unpaired start to $n$. If $x\in T_j$ is less than $n$, all starts strictly between $a_j$ and $x$ form pairs that close by $x$. Thus if we can choose $3^q-1$ positions from $T_j$, we can realize the four families of Theorem B.1 with all other endpoints fixed. In that case $q$ rounds are insufficient. As B.4 showed, the middle interval alone can also force additional probes, so this test gives a sufficient condition for general classes.

\diheading{secC}{Appendix C Nearly equal splits and the last seven rounds}{Appendix C}{\textcolor{Teal}{Appendix C}\quad Nearly equal splits and the last seven rounds}

Fix a class for the asymptotic upper bound of \inpaper{sec12}{§12}. Here $\log$ is the base-2 logarithm. The edges of candidate $G$ are $i\to e_i(G)$. Write $R_G$ for the parity obtained by summing the bits from all divisors. The colors $u_1,\ldots,u_n$ are independent and uniform over three choices at each position. We randomize only the coloring to prove that suitable splits exist. The actual formula is fixed and the responses are exact.

\disub{secC.1}{C.1 Responses of two distinct candidates}{C.1 Responses of two distinct candidates}

{\bfseries\color{Deep}Lemma C.1.} If the symmetric difference of the edge sets of two candidates contains a matching of size $k$, the expected product of their response signs has absolute value at most $(2/3)^{k/6}$. In particular, whenever at least two candidates remain, one round can reduce the logarithm of the candidate count by at least $1/16$.

{\bfseries\color{Deep}Proof.} Let $\mathcal S$ be the set of $m$ remaining candidates. Fix a coloring. The number of candidates answering 0 minus the number answering 1, divided by $m$, is

\deqn{D=\frac1m\sum_{G\in\mathcal S}(-1)^{R_G}.}

The larger branch has size $m(1+|D|)/2$. Under independent uniform coloring, $\mathbb E[D^2]$ is the average of the correlations $\mathbb E[(-1)^{R_G+R_{G'}}]$ over all ordered pairs $(G,G')$.

Consider the undirected symmetric difference $H=G\triangle G'$ of two candidates. Common edges cancel in the correlation. Let $k$ be the maximum number of pairwise vertex-disjoint edges in $H$. Of these $k$ edges we can select $r\ge k/6$ so that the only edges among their endpoints are the selected edges themselves. This is an induced matching.

Indeed, ignoring directions gives a forest for each candidate. A cycle would require two edges starting at its smallest position. Form a graph whose vertices are the $k$ disjoint edges, joining two whenever another edge connects their endpoints. Any $h>0$ vertices span at most $3h-2$ edges. On the original $2h$ endpoints the two forests together have at most $4h-2$ edges, from which we subtract the $h$ selected edges. Since the average degree is below 6, repeatedly delete a vertex of degree at most 5, color in reverse order with six colors, and take a largest color class. These six colors serve only to select edges of the matching. The probe that sets the input multipliers uses three colors.

Fix the colors outside the endpoints of the induced matching. The colors of the matched pairs are now independent across pairs, and each pair's mean contribution has the form $v^\top(2I-J)w/9$. Here $J$ is the $3\times3$ all-ones matrix, and $v,w\in\{-1,1\}^3$ come from edges to the fixed exterior. The eigenvalues of $2I-J$ are $2,2,-1$, and $v,w$ each have norm $\sqrt3$, so the absolute value of the mean contribution is at most $2\sqrt3\sqrt3/9=2/3$. Hence

\deqn{|\mathbb E[(-1)^{R_G+R_{G'}}]|\le(2/3)^r.}

For distinct candidates $r\ge1$, so $m\ge2$ gives $\mathbb E[D^2]\le5/6$. We can always choose a coloring with $|D|\le\sqrt{5/6}$. The fraction retained on the larger branch is at most $(1+\sqrt{5/6})/2$, reducing $\log m$ in one round by at least $1-\log(1+\sqrt{5/6})>1/16$.

\disub{secC.2}{C.2 Splitting a large candidate set}{C.2 Splitting a large candidate set}

{\bfseries\color{Deep}Lemma C.2.} Set $K=\lceil96\log n\rceil$ and let $k$ be the maximum matching size in the symmetric difference. For all sufficiently large $n$ and every candidate set of size $m\ge 2^{0.01n}$, the fraction of colorings with $|D|\le n^{-2}$ is at least $1-n^{-3}$.

{\bfseries\color{Deep}Proof.} For pairs with $k>K$ the absolute correlation is at most $(2/3)^{K/6}\le n^{-9}$. To count partners with $k\le K$, fix one candidate and count three types of records.

Fix $G$ and choose $G'$ with $k\le K$. The set $C$ of endpoints of a maximum matching in the symmetric difference $H$ covers every edge. An edge of the symmetric difference with both endpoints outside $C$ could otherwise be added to the matching. The cover has size $|C|\le 2K$.

\begin{enumerate}
\item {\bfseries\color{Deep}The cover.} List the indices in $C$ in order and pad the remaining places with zeros. This gives at most $(n+1)^{2K}$ possibilities.
\item {\bfseries\color{Deep}Edges starting inside the cover.} Record the new endpoint of the edge from each start. Using 0 at positions with no edge gives at most $(n+1)^{2K}$ possibilities for this record as well.
\item {\bfseries\color{Deep}Edges starting outside the cover.} Edges originally ending outside $C$ must remain unchanged. Edges originally ending inside $C$ must still end inside $C$. We can identify the starts of the second group from $G$. Push just these starts in order and record how many close at each arrival position in $C$. Deleting other edges preserves noncrossing, so closing the most recent starts first determines every assignment. This again gives at most $(n+1)^{2K}$ possibilities.\end{enumerate}

The three records recover $G'$, giving at most $(n+1)^{6K}$ possible partners, including the candidate itself. Absolute correlations are at most 1 in this group and at most $n^{-9}$ elsewhere.

Thus for $m\ge2^{0.01n}$ and sufficiently large $n$,

\deqn{\mathbb E[D^2]\le\frac{(n+1)^{6K}}m+n^{-9}\le 2n^{-9}.}

Markov's inequality gives $\Pr(|D|> n^{-2})\le 2n^{-5}$. Hence at least a fraction $1-n^{-3}$ of all colorings satisfy $|D|\le n^{-2}$. The same bound applies to every remaining subset of every class satisfying the size condition.

\disub{secC.3}{C.3 Counting symmetric differences with small matchings}{C.3 Counting symmetric differences with small matchings}

Lemma C.2 fixed one candidate and counted its partners with small matchings. We now ask whether all such pairs can be separated in the first few rounds.

{\bfseries\color{Deep}Lemma C.3.} Draw $T=\lceil1.15n\rceil$ independent uniform colorings. The probability that some distinct pair in the initial class with $k\le K$ gives identical responses in all $T$ rounds is $o(1)$. The bound is uniform over the choice of class.

{\bfseries\color{Deep}Proof.} Pairs with the same symmetric difference agree in their responses on exactly the same colorings. This time we count distinct symmetric differences $H$ without fixing either candidate.

{\bfseries\color{Deep}Changed edges starting outside the cover.} For each $H$ fix a pair of candidates realizing it and choose a cover with $|C|\le2K$ as above. For every start $i$ outside $C$ whose endpoint changes, both endpoints $a_i=e_i(G)$ and $b_i=e_i(G')$ lie in $C$, with $a_i\ne b_i$. Read these starts from left to right in each gap left after removing $C$. Both endpoints lie to the right of the gap. Noncrossing makes each of the sequences $a_i$ and $b_i$ nonincreasing. Group the starts into maximal consecutive runs with constant target pair $(a_i,b_i)$. There are at most $2|C|+1$ runs per gap and $O(K^2)$ runs in all. Here consecutive refers to the list of changed starts.

Let $u,v$ be the first and last starts of a run, and $(a,b)$ its target pair. The run consists exactly of the starts in $[u,v]$ on the open stack of $G$ immediately after opening $v$. Indeed, each $i$ in the run ends at $a>v$ and is therefore open. Conversely, if a start $u<h<v$ is still open at that point, then $e_h(G)>v$. If $v<e_h(G)<a$, its edge crosses $v\to a$, and if $a<e_h(G)$, it crosses $u\to a$. Thus $e_h(G)=a$. If this endpoint remained unchanged in $G'$, the edge would cross $v\to b$ when $a<b$ and $u\to b$ when $b<a$. Hence $h$ also changes. It lies between $u$ and $v$ in the same gap and so belongs to the same run. The conclusion also holds for $u=v$.

The rank of a start $i$ from the bottom of the open stack is $k_{i+1}$, fixed at the moment $i$ opens. While that start remains open, no edge below it closes. Thus the signs $s_{i+1}=(-1)^{k_{i+1}}$ alternate as we read the starts of this run in order. This remains true when multiplication gaps are present.

{\bfseries\color{Deep}Counting alternating subsequences.} Let $\varphi=(1+\sqrt5)/2$. A fixed sign sequence of length $\ell$ has at most $F_{\ell+3}$ alternating subsequences counted by position, where $F_1=F_2=1$. Add 1 to each of the counts of nonempty alternating subsequences ending in a positive and a negative sign, respectively. These two numbers start at $(1,1)$. Each new sign replaces only the corresponding number by the sum of the two previous numbers. After $\ell$ steps the larger and smaller numbers are at most $F_{\ell+2},F_{\ell+1}$, respectively.

Recording $C$, the old and new endpoints of starts in $C$, and the four indices $u,v,a,b$ of each run takes $O(K^2\log n)$ bits in all. Within $[u,v]$ for each run, specifying an alternating subsequence of $s_{u+1},\ldots,s_{v+1}$ by position determines the actual starts of the run. The intervals $[u,v]$ of distinct runs are disjoint. With $\ell=v-u+1$, we have $\sum\ell\le n$. Hence the product of the numbers of ways to choose the actual starts over all runs is at most $\varphi^n 2^{O(K^2)}$. These records determine every edge of $H$. Starts in $C$ were recorded separately. The two targets of each run determine the two edges from each changed start outside the cover. Unchanged edges cancel. Thus the total number of distinct symmetric differences with $k\le K$ is at most

\deqn{\varphi^n 2^{O(\log^3 n)}.}

If every run contains at most $L_0=4K+\lceil\log n\rceil$ starts, we may instead record all their indices individually. In this case the number of distinct symmetric differences is at most $2^{O(\log^4 n)}$.

{\bfseries\color{Deep}Probability that one symmetric difference escapes detection.} Two distinct positions have different colors with probability $2/3$. The probability that some pair of positions has different colors in fewer than $0.63T$ of the $T$ rounds is $o(1)$. Hoeffding's inequality for the lower tail of a sum of Bernoulli variables and a union bound give the upper bound $\binom n2\exp(-2(2/3-0.63)^2T)$.

To derive the tail bound, let $Z$ be the Bernoulli indicator of different colors and set $g(t)=\ln\mathbb E\exp(t(Z-\mathbb EZ))$. Then $g(0)=g'(0)=0$. The second derivative $g''(t)$ is the variance under the distribution obtained by multiplying the two probabilities by $e^{tZ}$ and renormalizing, so it is at most $1/4$. Thus $g(t)\le t^2/8$. For the sum of $T$ independent terms take $t=-4(2/3-0.63)$ and apply Markov's inequality to the exponential to obtain the bound above.

Call a run large if it contains more than $L_0$ starts. For each $H$ with a large run, fix one such run. The two candidates together have at most $2|C|\le4K$ edges starting inside $C$. Even after removing from the run the outside starts that are endpoints of these edges, at least $\lceil\log n\rceil$ starts remain. Each remaining start has exactly two neighbors $a,b$ in $H$, since no edge joins two positions outside $C$.

For this $H$, condition only on the colors in the cover $C$ over all $T$ rounds. Consider assignments for which the targets $a,b$ of the run have different colors at least $0.63T$ times. In any round when the two target colors differ, the two edge responses at a remaining start sum to an odd number if its color matches either target color and to an even number if it is the third color. Hence the expected sign contributed by these two edges is $-1/3$. The contributions are independent across the remaining starts.

Thus even after fixing every color except those at these starts, the absolute expected sign in this round is at most $3^{-\lceil\log n\rceil}$. The probability of identical responses from the two candidates is at most $(1+3^{-\lceil\log n\rceil})/2$. The probability that the two responses agree in all $T$ rounds and the two targets have different colors at least $0.63T$ times is at most

\deqn{\left(\frac{1+3^{-\lceil\log n\rceil}}2\right)^{0.63T}.}

There is no need to condition on the full event that every pair of positions has different colors sufficiently often. For each $H$ we check only the colors of its designated target pair, preserving independence elsewhere. Even after multiplying by the number of distinct symmetric differences, the sum is $o(1)$ since $\log\varphi=0.69424\ldots<0.63\cdot1.15=0.7245$.

Failure for a large run has two possible causes. Either the target colors differed too infrequently, or they differed often enough yet the symmetric difference was never detected. We account for the first event only once by summing failure probabilities over all position pairs. Only the second bound is multiplied by the number of distinct symmetric differences.

For an $H$ with only small runs, the correlation bound of Lemma C.1 gives a probability of agreement of at most $5/6$ per round. The sum for this case is also $2^{O(\log^4n)}(5/6)^T=o(1)$. Thus the event $\mathcal B$ that at least one difference with $k\le K$ goes undetected throughout has probability $o(1)$.

\disub{secC.4}{C.4 Choosing the next coloring from previous responses}{C.4 Choosing the next coloring from previous responses}

{\bfseries\color{Deep}Lemma C.4.} For all sufficiently large $n$, we can choose the queries through round $T$ so that each response path has one of the following two outcomes. A path on which the count drops below $2^{0.01n}$ along the way ends within $1.31n+O(1)$ rounds in all. On every other path, $|D|\le n^{-2}$ throughout the first $T$ rounds, after which every remaining pair of distinct candidates satisfies $k>K$.

{\bfseries\color{Deep}Proof.} As in Lemma C.3, let $\mathcal B$ be the event that at least one pair of distinct candidates with $k\le K$ gives identical answers in all $T$ rounds. Let $P_t$ be the probability of $\mathcal B$ when we fix the $t$ colorings chosen so far and draw the remaining colorings independently and uniformly. The list of colorings alone determines $\mathcal B$, independently of the response bits, since we defined the event over all distinct pairs with $k\le K$ in the original class. The random completion is used to compute $P_t$. Once we use this computation to select an actual next coloring, we reduce the candidate set according to the response and repeat the computation.

If $t<T$ and the current number $m$ of candidates is at least $2^{0.01n}$, then by Lemma C.2 at least a fraction $1-n^{-3}$ of the colorings have $|D|\le n^{-2}$. Let $\mathcal G$ be the set of such colorings. The mean of $P_{t+1}(u)$ over the next coloring $u$ is $P_t$. Therefore

\deqn{P_t=\mathbb E_u[P_{t+1}(u)]
\ge\Pr(u\in\mathcal G)\,\min_{u\in\mathcal G}P_{t+1}(u)
\ge(1-n^{-3})\min_{u\in\mathcal G} P_{t+1}(u).}

Thus at least one coloring maintains a nearly equal split and satisfies $P_{t+1}\le P_t/(1-n^{-3})$. Choose such a coloring and read the response. The bound applies to both branches.

If a path reaches $m<2^{0.01n}$ before round $T$, use only the reduction of Lemma C.1 from then on. At most $\lceil 0.16n\rceil$ additional rounds suffice, giving a total of $1.31n+O(1)<\log M(n)$ rounds for sufficiently large $n$. The same argument applies to classes that start with few candidates.

On every path that has not ended this way, after $T$ rounds we have

\deqn{P_T\le P_0(1-n^{-3})^{-T}=o(1)<1.}

All colorings on this path are now fixed, so $P_T$ is either 0 or 1 and must therefore be 0. {\bfseries\color{Deep}Every pair of distinct remaining candidates satisfies $k>K$.} This property persists under every subsequent response. The proof gives a deterministic strategy that selects one admissible coloring at each node. Even as the actual responses determine the path, at every step we can choose a next coloring satisfying the bound above. We therefore need no union bound over all response paths.

The correlation is now small for all candidate pairs. Once very few candidates remain, we can assign them distinct binary vectors and choose the final queries directly, dispensing with further estimates of the mean correlation.

\disub{secC.5}{C.5 Choosing the final seven queries using binary vectors}{C.5 Choosing the final seven queries using binary vectors}

{\bfseries\color{Deep}Lemma C.5.} If every distinct pair of candidates satisfies $k>K$ and at most 86 candidates remain, then for all sufficiently large $n$ seven adaptive parity queries suffice to distinguish them all.

{\bfseries\color{Deep}Proof.} Lemma C.1 gives an induced matching of size greater than $K/6$ in each symmetric difference. Let $A_G$ be the adjacency matrix of the undirected edge set and work over $\mathbb F_2$. Include each position in $X$ independently with probability $1/2$ and set

\deqn{z_G=(A_G\mathbf{1}_X)|_{X^c}.}

If two candidates have the same vector, the adjacency matrix $A_H$ of $H$ satisfies $(A_H\mathbf{1}_X)|_{X^c}=0$. Fix membership in $X$ outside the induced matching. Designate one endpoint of each matching edge in advance. Consider the event that this endpoint lies outside $X$ and the membership of the other endpoint makes the corresponding row sum 1. This event has probability $1/4$ and makes the two candidate vectors different. These events are independent across the selected edges. Thus the collision probability for each pair is at most $(3/4)^{K/6}$. If $\binom{86}2(3/4)^{K/6}<1$, some $X$ makes all the vectors distinct. For any $Y\subseteq X^c$, a single three-color probe from \inpaper{sec10}{§10} gives $z_G\cdot\mathbf{1}_Y$.

{\bfseries\color{Deep}Linear queries and split sizes.} Given distinct vectors $z_1,\ldots,z_m$ and a uniformly random linear query vector $y$, put

\deqn{\mu=\sum_{i=1}^m(-1)^{y\cdot z_i}.}

The sum of any two distinct vectors is nonzero, so $\mathbb E[\mu^2]=m$. Hence we can always make the larger branch have size at most $\lfloor(m+\sqrt m)/2\rfloor$. We can do slightly better in the following three cases.

{\bfseries\color{Deep}The cases $m=4,8$.} Setting $z=\sum_i z_i$ gives $\mu\equiv m-2(y\cdot z)\pmod4$. Suppose no query has $\mu=0$. If $z=0$, every query has $|\mu|\ge4$, so $\mathbb E[\mu^2]\ge16$. If $z\ne0$, half the queries have $|\mu|\ge4$ and the other half have $|\mu|\ge2$, so $\mathbb E[\mu^2]\ge10$. Both cases give a contradiction.

{\bfseries\color{Deep}The case $m=15$.} Adding $z=\sum_i z_i$ to every vector makes their total zero. For each query the two answers stay the same or are interchanged, preserving the absolute difference in branch sizes. For the translated vectors $\mu\equiv-1\pmod4$. Set $\varepsilon=1$ if the origin is present and $\varepsilon=0$ otherwise. Then $\mathbb E[\mu]=\varepsilon$. Also $\mathbb E[\mu^3]$ counts ordered triples of vectors summing to zero. If the origin is present, counting the triple of origins and the triples with one origin and two copies of the same nonzero vector gives $\mathbb E[\mu^3]\ge 1+3\cdot14=43$. Thus $\mathbb E[\mu^3]\ge43\varepsilon$ in all cases.

If $|\mu|=1$ is impossible, the only allowed values satisfy $\mu\le-5$ or $3\le\mu\le15$. Every such value satisfies $(\mu-3)(\mu+5)(15-\mu)\ge0$, yet the mean of this expression is

\deqn{-\mathbb E[\mu^3]+13\mathbb E[\mu^2]+45\mathbb E[\mu]-225
\le -30+2\varepsilon<0,}

a contradiction. Thus some query splits the vectors into groups of 7 and 8.

These results let us distinguish any set of distinct binary vectors up to the size given in each column of the table within the indicated number of rounds.

\begin{datatable}
\begin{longtable}{@{}>{\RaggedRight\arraybackslash}p{160.98pt}>{\RaggedLeft\arraybackslash}p{30.11pt}>{\RaggedLeft\arraybackslash}p{30.11pt}>{\RaggedLeft\arraybackslash}p{30.11pt}>{\RaggedLeft\arraybackslash}p{30.11pt}>{\RaggedLeft\arraybackslash}p{30.11pt}>{\RaggedLeft\arraybackslash}p{30.11pt}>{\RaggedLeft\arraybackslash}p{30.11pt}>{\RaggedLeft\arraybackslash}p{30.11pt}@{}}
\toprule
\rowcolor{Pale} {\sffamily\bfseries\color{Deep}Remaining rounds} & {\sffamily\bfseries\color{Deep}0} & {\sffamily\bfseries\color{Deep}1} & {\sffamily\bfseries\color{Deep}2} & {\sffamily\bfseries\color{Deep}3} & {\sffamily\bfseries\color{Deep}4} & {\sffamily\bfseries\color{Deep}5} & {\sffamily\bfseries\color{Deep}6} & {\sffamily\bfseries\color{Deep}7} \\
\midrule\endhead
Guaranteed candidate count & 1 & 2 & 4 & 8 & 15 & 26 & 47 & 86 \\
\bottomrule
\end{longtable}
\end{datatable}

Two candidates can be distinguished in one round. Let $m$ be the count in a given column. For the last three columns, $\lfloor(m+\sqrt m)/2\rfloor$ gives $15,26,47$, respectively. For $m=4,8,15$ use the three cases just proved. For the counts one smaller, $3,7,14$, applying $\lfloor(m+\sqrt m)/2\rfloor$ gives $2,4,8$, respectively. Since this expression is nondecreasing in $m$, the same number of rounds suffices at intermediate sizes. The table gives the counts guaranteed by this construction.

\disub{secC.6}{C.6 An explicit sufficient range with twelve rounds in reserve}{C.6 An explicit sufficient range with twelve rounds in reserve}

At what length are the errors left as $o(1)$ in \inpaper{sec12}{§12} small enough? Reserving twelve rounds at the end and estimating each error separately gives, for $J\in\{L(n),L(n)+1\}$,

\deqn{n\ge 2^{52},\qquad M(n)\le 0.52\cdot2^J
 \quad\Longrightarrow\quad W_\oplus(n)\le J.}

The threshold $2^{52}$ suffices for all the following estimates to hold simultaneously.

{\bfseries\color{Deep}Counting symmetric differences and bounding failure probabilities.} Put $x=\log n\ge52$. Then $K\le97x$, and the count in Lemma C.2 satisfies $(n+1)^{6K}\le 2^{600x^2}$. Since $600x^2+9x\le0.01n$, the mean square bound in Lemma C.2 applies unchanged. The cover has size $c\le194x$, and the number of runs is at most $(c+1)(2c+1)\le76000x^2$. The size of a small run in Lemma C.3 is at most $4K+\lceil\log n\rceil\le390x$.

Pad empty places with zeros and use at most $x+2$ bits for each index. With $c_*=194x$ and $q_*=76000x^2$, the floors of these two numbers suffice as integer upper bounds on the required numbers of entries. If a large run is present, record the cover, the old and new endpoints for starts in it, and the four indices of each run, then choose the alternating subsequences. Since $F_{\ell+3}\le 4\varphi^{\ell}$, the number of distinct symmetric differences is at most

\deqn{\varphi^n 2^{(3c_*+4q_*)(x+2)+2q_*}
\le\varphi^n2^{330000x^3}
\le\varphi^n2^{0.001n}.}

If all runs are small, even a record listing every start individually gives at most

\deqn{2^{(3c_*+(4+390x)q_*)(x+2)}
\le2^{32000000x^4}\le2^{0.06n}}

possibilities. For the last two estimates we used $330000x^3/2^x<0.000011$ and $32000000x^4/2^x<0.052$ at $x=52$ and the fact that both ratios decrease thereafter. Indeed, for $1\le a\le4$ the derivative of $\ln(x^a/2^x)$ is $a/x-\ln 2<0$. For the same reason, the earlier ratio $(600x^2+9x)/2^x$ is decreasing throughout this range.

Add the three failure probabilities of Lemma C.3. The probability that the target colors differ too infrequently is at most $n^2\exp(-0.003n)$. For large runs, $\log\varphi<0.695$ and $0.63\cdot1.15(1-\log(1+3^{-52}))>0.724$ give an upper bound of $2^{(0.695+0.001-0.724)n}$. For small runs the bound is $2^{0.06n}(5/6)^{1.15n}$. Since $(5/6)^4<1/2$, this third term is at most $2^{(0.06-1.15/4)n}$. Using $e>2$ in the first term as well, we see that each of the three bounds is less than $1/16$. Also, $T\le2n$ gives $(1-n^{-3})^T\ge1-2n^{-2}>1/2$. Thus in Lemma C.4 we have $P_0<1/4$ and $P_T\le P_0(1-n^{-3})^{-T}<1$.

{\bfseries\color{Deep}Remaining rounds.} Set $r=\lfloor(n-1)/2\rfloor$. The term $\binom{3r}j2^{-j}$ is largest at $j=r$. The terms sum to $(3/2)^{3r}$, so $\binom{3r}r\ge(27/4)^r/(3r+1)$. Appending one input by multiplication preserves every distinct list, so $M(n)\ge M(2r+1)$. Hence

\deqn{\log M(n)\ge r\log(27/4)-\log((3r+1)(2r+1))>1.37n.}

Indeed, since $27^4>2^{19}$ and $(3r+1)(2r+1)<2n^2$, the lower bound exceeds $11(n-2)/8-2x-1$. For $x\ge52$ this is greater than $1.37n$. On the other hand, $M(n)\le2^{n+r-1}$ gives $J\le2n$. Thus in Lemma C.4, paths reaching a small set along the way satisfy $T+\lceil0.16n\rceil<J$, while all other paths have $J-12>T$.

Extend the sequence in Lemma C.5 after 86 by the successive counts $161,306,589,1146,2246$. Applying $\lfloor(m+\sqrt m)/2\rfloor$ to each count $m$ gives the preceding count. Since $\binom{2246}2(3/4)^{K/6}\le2522000n^{-6}<1$, a common set $X$ as in Lemma C.5 exists. Thus the {\bfseries\color{Deep}last 12 rounds distinguish up to 2,246 candidates}.

Repeat the calculation of \inpaper{sec12.3}{§12.3} with twelve rounds in reserve in place of seven. Writing $\gamma=\sqrt{(1+n^{-2})/2}$, we obtain

\deqn{\begin{aligned}
\sqrt{m_{J-12}}
&\le \sqrt{4096\cdot0.52}\,(1+n^{-2})^{(J-12)/2}
+\frac{1}{\sqrt8(1-\gamma)}\\
&\le \sqrt{4096\cdot0.52}\cdot1.0001+1.208
<47.364<\sqrt{2246}.
\end{aligned}}

The second inequality uses $\gamma<0.70711$ and $(1+n^{-2})^{(J-12)/2}\le e^{1/n}<1.0001$. At most 2,246 candidates remain, so the final twelve rounds suffice.

\diheading{secD}{Appendix D Recovering both boundaries from quotient change bits}{Appendix D}{\textcolor{Teal}{Appendix D}\quad Recovering both boundaries from quotient change bits}

\disub{secD.1}{D.1 Two-color boundary records with known signs}{D.1 Two-color boundary records with known signs}

A change bit for a quotient tells us whether its boundary colors differ. To prove the upper bound of Theorem 13.2 we choose colors so that the combined responses recover both boundaries. Put $m=\lceil\log_2 n\rceil$ and label the boundaries $0,\ldots,n-1$ by distinct elements $z_0,\ldots,z_{n-1}$ of the finite field $\mathbb F_{2^m}$. Take $z_0=0$ and set $z_n=z_0$. Use a basis over $\mathbb F_2$ to represent each element by $m$ bits. Give boundary $j$ the following $2m$-bit record.

\deqn{(z_j,z_j^3).}

Read one coordinate per round, taking $B_j=1$ for a 0 and $B_j=2$ for a 1. At the two extremes $B_0=B_n=1$ throughout.

For gap $i$ let $x=z_{\ell_i-1}$ and $y=z_{e_i}$. A quotient changes exactly when the two bits in that coordinate differ, so the $2m$ responses give $(t,u)=(x+y,x^3+y^3)$. If $t\ne0$, in characteristic two we have

\deqn{xy=(u+t^3)/t.}

Indeed, $t^3=x^3+y^3+xy(x+y)$ and $x+y=t$. The roots of $Z^2+tZ+xy$ give the unordered pair $\{x,y\}$. If both roots are nonzero each identifies a unique position, and their order follows since the left boundary is below $i$ and the right above $i$. If just one root is zero, it represents boundary $0$ when the other position exceeds $i$, and boundary $n$ otherwise. If $t=0$ then $x=y$. The only distinct boundaries with equal labels are $0,n$, and the quotient spans the whole formula. The colorings can all be fixed in advance.

\disub{secD.2}{D.2 Reading the starts in order with unknown signs}{D.2 Reading the starts in order with unknown signs}

In Theorem 14.1 let $h$ be the first division gap and $d=n-h\ge1$. In the first $q=\lceil\log_2 h\rceil$ rounds give boundaries $j=0,\ldots,h-1$ the binary representation of $j$ in $q$ bits. Give every boundary from $h$ onwards the zero vector. As in D.1, use two colors for one coordinate at a time. The signs through $h$ are known and $B_h=1$, so the probes are admissible.

Every quotient has its right boundary above $h$. If we read a nonzero integer $a$ at a gap in this phase, its dividend therefore starts at $a+1$. A zero vector means that the left boundary $\ell_j-1$ is zero or at least $h$. The start is thus 1 or beyond $h$. Record 1 provisionally. At gap $h$ the dividend cannot start beyond $h$, so this record is already correct. This also covers the empty record for $h=1$.

Next run one probe for each $i=h+1,\ldots,n-1$ in sequence. We know $\ell_{i-1}$ from the preceding step and hence also $s_i=-s_{\ell_{i-1}}$. Set $B_{i-1}=2$ and all other levels to 1. The only signs needed are at inputs $i-1$ and $i$. {\bfseries\color{Deep}Use only the responses at gaps $j\ge i$} for this decision. Throughout this range $e_j>j\ge i$, so

\deqn{[\gamma_j\ne1]=[\ell_j=i].}

Replace the start by $i$ at each gap reporting 1. If the initial entry 1 remains at gap $i$, the first phase has excluded $2,\ldots,h$ and the single-position probes so far have excluded $h+1,\ldots,i$. Since $\ell_i>i$ is impossible, we have $\ell_i=1$. This determines $\ell_i$ and gives the sign needed next. For $j<i$ the same change could arise from the right boundary $e_j=i-1$, which explains why we skip earlier gaps. Finally use the formula in \inpaper{sec14.2}{§14.2} to obtain all $e_i$. The total is $q+d-1$ probes.

\disub{secD.3}{D.3 An unavoidable first response}{D.3 An unavoidable first response}

Restrict attention to candidates that group the first $h$ inputs into a single product. This gives pure division on $d+1$ inputs. The multiplier of the combined input is the product of its constituent multipliers. The cost on this family gives a lower bound for the original word.

For pure division on $r\ge3$ inputs, let $\mu_1,\ldots,\mu_r$ be the multipliers in a first probe preserving the output under every parenthesization. For $2\le j\le r$ take the first divisor to be the left-associated division of $x_2,\ldots,x_j$ and divide in turn by the remaining inputs. On extending this divisor from $j-1$ to $j$, only the exponent of input $j$ changes, from $-1$ to $+1$. This comparison is for $3\le j\le r$. Dividing consecutive preservation equations gives $\mu_j^2=1$, and hence

\deqn{\mu_3=\cdots=\mu_r=1,\qquad \mu_1=\mu_2.}

Consider the candidates that divide the first two inputs first. The dividend and divisor of this quotient have equal multipliers, and subsequent inputs are fixed. All quotient ratios are therefore 1. This branch retains every parenthesization on $r-1$ inputs with $(x_1/x_2)$ contracted to the first leaf. In subsequent rounds the multiplier of this leaf is $\mu_1/\mu_2$. The separately observed first quotient reports just that known ratio. All other responses and the preservation constraint are those of the contracted problem. If $a_r$ denotes the optimal worst-case cost for pure division, then $a_r\ge1+a_{r-1}$ and $a_2=0$, giving $a_{d+1}\ge d-1$. The same lower bound applies to change bits since exact quotient ratios determine these bits.

In a second family only the start of the first dividend moves through $1,\ldots,h$. For a start $j$, form $(x_j\cdots x_h)/x_{h+1}$, multiply this quotient on the left by $x_1\cdots x_{j-1}$, then divide by the remaining inputs in order. All later divisions use the entire preceding expression as their dividend and give identical observations across this family in each round. Distinguishing $h$ choices by the first quotient bit requires $\lceil\log_2 h\rceil$ rounds. The larger of the two lower bounds gives that of Theorem 14.1.

\disub{secD.4}{D.4 Scope of the finite checks}{D.4 Scope of the finite checks}

For the known-sign construction of \inpaper{sec13}{§13} we paired every operator sequence with every binary tree on one to nine inputs. Across 431,059 formulas, the 1,685,733 observations of exact quotient ratios and 13,042,898 change-bit observations using two colors all agreed with the boundaries. Contracting adjacent multiplications left 188,221 trees. The formula count for each agreed with the product in Corollary 13.3. An independent implementation on 64,978 formulas with two to eight inputs compared the prime-based boundary construction with the six-round bit construction over $\mathbb F_8$.

For the unknown signs of \inpaper{sec14}{§14}, taking logarithms of the input multipliers makes output preservation a linear constraint. We grouped candidates when their log quotient ratios agreed everywhere on the admissible space. Two linear forms that remain distinct upon restriction agree only on a proper subspace. There are finitely many such subspaces, so a point outside their union separates every distinguishable pair at once. Iterating within each group checks recoverability and the optimal number of rounds for exact ratios. All 126 operator sequences on two to seven inputs and 384 words on eight or nine agreed with Theorem 14.1.

For change bits with unknown signs, we took all words on two to ten inputs with at least one division and all multiplications preceding the divisions. Pairing them with binary trees gave $\sum_{n=2}^{10}(n-1)C_{n-1}=59{,}279$ cases. We checked that each probe uses only signs already known and preserves the output. We also checked that the full procedure recovers all starts and endpoints. These checks verify the construction for the upper bound in D.2. They do not determine the optimal number of rounds for general $h,d$.

\diheading{secE}{Appendix E How far does a grouping in a longer expression carry over?}{Appendix E}{\textcolor{Teal}{Appendix E}\quad How far does a grouping in a longer expression carry over?}

\disub{secE.1}{E.1 When a subformula also admits a separate parse}{E.1 When a subformula also admits a separate parse}

In \inpaper{sec16}{§16}, H compared two expressions written with the same mark. If we choose the mark independently for each expression, we can obtain $A_J=B_X=2$ even with

\deqn{(A_J,B_J)=(2,32),\qquad (A_X,B_X)=(8,2).}

This assignment satisfies I. Within each row, however, the values differ, 2 and 32 in the first row and 8 and 2 in the second, so neither row meets H. Of the 400 assignments without rejection, 16 satisfy I and $A_J=B_X=2$ while violating H. Multiply the four trees for $B_J$ that avoid the value 2 by two choices each for $T_J,T_X$.

Now impose both I and H. Let $E_\sigma$ require that if the first three inputs of $B_\sigma$ form a subformula, then $T_\sigma$ written separately also admits a parse with the same grouping. Since $J$ is the unique row satisfying H, condition E in the main text is $E_J$ here.

\begin{datatable}
\begin{longtable}{@{}>{\RaggedRight\arraybackslash}p{198.68pt}>{\RaggedLeft\arraybackslash}p{118.88pt}>{\RaggedLeft\arraybackslash}p{127.48pt}@{}}
\toprule
\rowcolor{Pale} {\sffamily\bfseries\color{Deep}Added to I and H} & {\sffamily\bfseries\color{Deep}$T_J=1$} & {\sffamily\bfseries\color{Deep}$T_J=16$} \\
\midrule\endhead
None & 10 & 10 \\
\addlinespace[1.5pt]
$E_X$ & 8 & 8 \\
\addlinespace[1.5pt]
$E_J$ & 10 & 0 \\
\addlinespace[1.5pt]
$E_J$ and $E_X$ & 8 & 0 \\
\bottomrule
\end{longtable}
\end{datatable}

In two of the five trees for $B_X$, the first three inputs form a subformula. Only these two restrict $T_X$ to one grouping, so imposing $E_X$ leaves $3\cdot2+2\cdot1=8$ assignments in each column. For example, $((8/2)\times4)\times2$ and $(8/2)\times(4\times2)$ both have divisor 2 and value 32. Taking $T_X=8/(2\times4)$ violates $E_X$ only for the first tree. Condition E in the main text had no need to distinguish these trees.

Allowing rejection, the 54 assignments satisfying I and H split equally among $T_J=1,16,\bot$, with 18 each. Under {\bfseries\color{Deep}strong E} in \inpaper{sec16}{§16}, we test the unique row satisfying H. The separate expression $T_J$ must admit the same grouping as the first three inputs of $B_J$. This leaves the 18 assignments with $T_J=1$. Only $B_X,T_X$ can be rejected. Thus $5\cdot2=10$ assignments reject neither, $5+2=7$ reject one and one rejects both. For $T_X$ there are six assignments each with $1,16,\bot$. Under {\bfseries\color{Deep}weak E} we compare groupings only if the separate expression is parsed, so the 18 assignments with $T_J=\bot$ also pass.

{\bfseries\color{Deep}Which conditions can we drop and still obtain 16?} Among the 400 assignments without rejection, let $K$ require that a single decision table of \inpaper{sec9}{§9} parse all six expressions. To apply H and E independently here, we let E pass an assignment whenever no row satisfies H. Imposing H and E jointly has the same meaning as in \inpaper{sec16}{§16}.

\begin{datatable}
\begin{longtable}{@{}>{\RaggedRight\arraybackslash}p{173.56pt}>{\RaggedRight\arraybackslash}p{132.13pt}>{\RaggedRight\arraybackslash}p{139.34pt}@{}}
\toprule
\rowcolor{Pale} {\sffamily\bfseries\color{Deep}Conditions retained} & {\sffamily\bfseries\color{Deep}$(A_J,B_J,T_J)$} & {\sffamily\bfseries\color{Deep}$(A_X,B_X,T_X)$} \\
\midrule\endhead
$K$, I, E & $(8,32,16)$ & $(8,32,16)$ \\
\addlinespace[1.5pt]
I, H & $(2,2,16)$ & $(8,32,16)$ \\
\addlinespace[1.5pt]
H, E & $(8,32,16)$ & $(2,2,1)$ \\
\bottomrule
\end{longtable}
\end{datatable}

For $B_\sigma$ of value 32, evaluate from left to right. For $B_\sigma$ of value 2, use the grouping of Proposition 16.1. In the first row every expression is parsed from left to right, so one decision table suffices. In the second row the prefix of $B_J$ has value 1 while $T_J$ written separately has value 16, violating E. In the last row $X$ satisfies both H and E, but $A_X=2$ violates I. Propositions 9.4 and 16.1 guarantee $T_J=1$ under $K$ and H, or under I, H and E, respectively. To break both sets of conditions, we must drop H or, if we retain H, drop $K$ together with either E or I. The three assignments in the table cover all these cases. Thus these two sets are the only minimal sufficient subsets of the four conditions.

{\bfseries\color{Deep}Subformulas and substitution.} Let $P$ be a rule for parsing expressions into trees. Under I and H, contracting the division subformula of $B_J$ to a leaf $z$ leaves $z\times2$. Write $R$ for the remaining tree with two leaves and a multiplication sign. Then E holds if and only if $T_J$ admits a separate parse and $P(B_J)=R[z\leftarrow P(T_J)]$. Since we obtain $R$ from the existing parse of $B_J$, we need no separate parse of $z\times2$ outside the six expressions.

Now suppose the expressions admit parses both before and after substitution. In an outer expression $W$, replace a variable $z$ occurring just once by a parenthesized expression $U$, leaving the outer marks unchanged. Substituting before parsing gives the same tree as parsing first and grafting $P(U)$ at the leaf precisely when

\deqn{P\bigl(W[z\leftarrow(U)]\bigr)=P(W)\bigl[z\leftarrow P(U)\bigr].}

We compare trees because two groupings can agree in value on every input, as with $(ab)/c$ and $a(b/c)$. Give juxtaposition priority only before a variable and otherwise parse from left to right. Parsing $8\div2z$ and then substituting $z=2+2$ gives 1, whereas substituting first gives 16. Writing a sum in place of the variable changed the divisor endpoint even though the juxtaposition mark stayed in place. Uniform left-to-right parsing gives 16 in either order. Giving priority to every juxtaposition yields 1 in either order. Of these three rules, only the rule that gives juxtaposition priority specifically before a variable makes grouping depend on substitution order. Now suppose the displayed identity holds for both substitutions of $1+1$ and $2+2$ into $8\div2\times z$. The outer trees then agree. Transferring the grouping of $A_X$ fixed by I gives $T_X=16$.

\disub{secE.2}{E.2 Eight expressions with the target used directly in a second allocation}{E.2 Eight expressions with the target used directly in a second allocation}

In \inpaper{sec16}{§16} we detached the prefix of $B_J$ to determine $T_J$. Now use $1/4=2/8$ to construct a comparison involving $T_\sigma$ directly. In terms of equal shares, take one piece out of four, then halve each piece and take two out of eight. Add the following two lines to the six expressions of \inpaper{sec16}{§16}.

\deqn{C_\sigma=8\div2\,\sigma\,(4+4)\times2,\qquad \sigma\in\{J,X\}.}

Applying I and H to the first allocation fixes the mark at $J$. Drop E and use the same mark for the second allocation, requiring $T_J=C_J$. The products of the inputs of $T_J$ and $C_J$ are 64 and 256, with possible divisors $\{2,8\}$ and $\{2,16,32\}$, respectively. The only pair in which the divisor doubles is $8\to16$. Thus $T_J=C_J=1$. This comparison also determines the tree for $C_J$.

Without rejection there are $400\cdot5^2=10{,}000$ tree assignments. Each row starts with the assignments satisfying I and H and adds only the condition shown.

\begin{datatable}
\begin{longtable}{@{}>{\RaggedRight\arraybackslash}p{243.84pt}>{\RaggedLeft\arraybackslash}p{97.10pt}>{\RaggedLeft\arraybackslash}p{104.10pt}@{}}
\toprule
\rowcolor{Pale} {\sffamily\bfseries\color{Deep}Added to I and H} & {\sffamily\bfseries\color{Deep}$T_J=1$} & {\sffamily\bfseries\color{Deep}$T_J=16$} \\
\midrule\endhead
None & 250 & 250 \\
\addlinespace[1.5pt]
E & 250 & 0 \\
\addlinespace[1.5pt]
$T_J=C_J$ & 50 & 0 \\
\addlinespace[1.5pt]
$T_\sigma=C_\sigma$ for at least one mark & 70 & 25 \\
\bottomrule
\end{longtable}
\end{datatable}

Among the 250 assignments with $T_J=1$, one of the five groupings of $C_J$ gives $C_J=1$. Comparing at the same mark eliminates 100 assignments each with $C_J=1/4$ and $C_J=64$ that E alone allowed. If we use $X$ for the second comparison, then $T_X=C_X=1$, leaving five choices each for $B_X,C_J$. In the column for $T_J=1$, we have already counted the five assignments with $C_J=1$, giving $50+25-5=70$. In the column for $T_J=16$, all 25 are new.

With rejection allowed, applying I, H and $T_J=C_J$ successively gives the counts

\deqn{104{,}976\longrightarrow34{,}992\longrightarrow1{,}944\longrightarrow108.}

The first three counts are the corresponding counts for six expressions multiplied by the $6^2$ choices for $C_J,C_X$. The last comparison allows just one of the $3\cdot6$ choices for $T_J,C_J$, so all 108 give $T_J=1$. If we may choose the mark anew, then $T_X=C_X=1$ leaves six choices each for $B_X,C_J$. For $T_J=1$, six of these assignments were already counted, giving $108+36-6=138$. For $T_J=16$ and $T_J=\bot$, 36 assignments remain in each case.

\disub{secE.3}{E.3 Writing the number of pieces taken even for a single piece}{E.3 Writing the number of pieces taken even for a single piece}

Write $G_\sigma(t,u)=8\div2\,\sigma\,(t)\times u$, displaying $t=2,4,8$ as $(1+1),(2+2),(4+4)$, respectively. In the example with equal shares, append $\times1$ even to a line taking one piece. For each mark we now have $A_\sigma,T_\sigma$ and $G_\sigma(2,1),G_\sigma(4,2),G_\sigma(4,1),G_\sigma(8,2)$. Choosing all groupings without rejection gives $(2^2\cdot5^4)^2=6{,}250{,}000$ assignments.

For each mark require $G_\sigma(2,1)=A_\sigma$ and $G_\sigma(4,1)=T_\sigma$. To compare halves, match $G_\sigma(2,1)$ with $G_\sigma(4,2)$. For quarters, match $G_\sigma(4,1)$ with $G_\sigma(8,2)$. Parentheses in the table give the number of trees for the longer expression yielding each value. Including the final 1 in the divisor leaves the output unchanged. Thus when $u=1$ we count together one tree whose divisor ends at the sum and two whose divisors extend through the 1.

\begin{datatable}
\begin{longtable}{@{}>{\RaggedRight\arraybackslash}p{83.56pt}>{\RaggedRight\arraybackslash}p{121.01pt}>{\RaggedRight\arraybackslash}p{133.83pt}>{\RaggedLeft\arraybackslash}p{99.43pt}@{}}
\toprule
\rowcolor{Pale} {\sffamily\bfseries\color{Deep}Comparison} & {\sffamily\bfseries\color{Deep}Value for one piece} & {\sffamily\bfseries\color{Deep}Value for two pieces} & {\sffamily\bfseries\color{Deep}Common value} \\
\midrule\endhead
Half & $2\ (3),\ 8\ (2)$ & $1/2\ (2),\ 2\ (1),\ 32\ (2)$ & 2 \\
\addlinespace[1.5pt]
Quarter & $1\ (3),\ 16\ (2)$ & $1/4\ (2),\ 1\ (1),\ 64\ (2)$ & 1 \\
\bottomrule
\end{longtable}
\end{datatable}

Once we choose the value of a longer expression with $u=1$, exactly one tree for the shorter expression matches it. Since I gives $A_X=8$, row $J$ must supply the first comparison. If $J$ also supplies the second, there are $3\cdot1\cdot3\cdot1=9$ choices for $J$ and $2\cdot5^3=250$ for $X$. All $9\cdot250=2{,}250$ combinations of the two rows give $T_J=1$.

If the second comparison can use a different mark, there are $2\cdot5\cdot3\cdot1=30$ choices for $X$ when it supplies that comparison. For $T_J=16$ there are then $3\cdot1\cdot2\cdot5=30$ choices for $J$, leaving 900 assignments. To have $T_J=1$ without duplicating one of the previous 2,250 assignments, we need $G_J(8,2)\ne1$. This gives $3\cdot1\cdot3\cdot4=36$ choices for $J$. Thus choosing the mark anew gives $2{,}250+36\cdot30=3{,}330$ assignments with $T_J=1$.

In all 900 assignments retaining the value 16, $J$ supplies the first comparison and $X$ the second. The first comparison gives $G_J(4,2)=2$, so the value in that tree just before multiplication by the last 2 is 1. The very same subformula, written separately as $T_J$, has value 16. Adding condition E of \inpaper{sec16}{§16} therefore eliminates all 900 assignments.

\disub{secE.4}{E.4 Four inputs with a separate parse for every division subformula}{E.4 Four inputs with a separate parse for every division subformula}

Both parsing rules compared in \inpaper{sec16.2}{§16.2} give 16 for $8\div2\times(2+2)$. Here we assume their common result $T_X=16$. Condition I alone does not imply this result. The sum in $A_X$, the expression fixed by I, is 2, whereas the sum in $T_X$ is 4. If groupings are chosen independently, the two expressions can have different groupings. For example, choosing $(A_X,A_J)=(8,2)$ and $(T_X,T_J)=(1,16)$ satisfies I and makes each pair represent both endpoints. Now consider the four expressions

\deqn{8\div2\,\sigma\,(2+2)\,\tau\,(3),\qquad \sigma,\tau\in\{J,X\}.}

Choose a grouping for each of these four lines independently, without rejection. Require that whenever a subformula rooted at a division occurs in any line, parsing it separately gives the same grouping. Call this condition $E_{\div}$. If the divisor ends at position 2, the division subformula is $8\div2$. If it ends at position 4, the subformula is the whole line. Only an endpoint at 3 calls for comparison with $T_\sigma$. In that case the division gives 1, so as long as $T_X=16$, the first multiplication mark must be $J$ and $T_J=1$. Thus under $E_{\div}$ a single use of endpoint 3 suffices. We also count how many assignments remain when all three endpoints are required.

\begin{datatable}
\begin{longtable}{@{}>{\RaggedRight\arraybackslash}p{42.52pt}>{\RaggedLeft\arraybackslash}p{51.64pt}>{\RaggedLeft\arraybackslash}p{186.90pt}>{\RaggedLeft\arraybackslash}p{43.34pt}>{\RaggedLeft\arraybackslash}p{106.24pt}@{}}
\toprule
\rowcolor{Pale} {\sffamily\bfseries\color{Deep}$T_J$} & {\sffamily\bfseries\color{Deep}Total} & {\sffamily\bfseries\color{Deep}All three endpoints represented} & {\sffamily\bfseries\color{Deep}$E_{\div}$} & {\sffamily\bfseries\color{Deep}Both conditions} \\
\midrule\endhead
1 & 625 & 240 & 400 & 104 \\
\addlinespace[1.5pt]
16 & 625 & 240 & 256 & 0 \\
\bottomrule
\end{longtable}
\end{datatable}

The counts of trees with endpoints $2,3,4$ in each line are $2,1,2$. By inclusion–exclusion the number using all three endpoints is $5^4-2\cdot3^4-4^4+2\cdot2^4+1=240$. When $T_J=1$, there are $5^2\cdot4^2=400$ choices satisfying $E_{\div}$. Subtract the $4^4$ choices without endpoint 3. Then subtract $3^2\cdot2^2-2^4$ choices each for those using 3 but missing 2 or missing 4. This leaves 104. If $T_J=16$, no line may use endpoint 3.

Now consider expressions of any length satisfying $E_{\div}$ with division only in the first gap. If the divisor in a long line ends at $e$, the first $e$ inputs form the division subformula. Thus if no choice of marks on the prefix of length $e$ can represent endpoint $e$, appending any number of multiplications cannot make the divisor close there. Other endpoints may still be possible. For example, extend the divisor through the initial run of juxtapositions only if the first two multiplications are both juxtapositions. Otherwise close it at its first input. Group products inside and outside the divisor separately from left to right. Parsing the division in isolation then preserves the grouping. This rule gives $T_J=T_X=16$, yet in $8\div2(2+2)(3)$ it extends the divisor through position 4 and gives $1/3$.

\disub{secE.5}{E.5 Divisor ratios from varying the extent of juxtaposition}{E.5 Divisor ratios from varying the extent of juxtaposition}

Let positive $a,b$ be followed by positive $z_1,\ldots,z_m$. Only the first gap contains division, and all remaining operators are multiplications. Put $p_0=1$ and $p_i=z_1\cdots z_i$. Here, unlike \inpaper{sec17}{§17}, we index an endpoint by the number $j$ of factors after $b$ included in the divisor. For $j=0$ the divisor ends at $b$. For $0\le j\le m$ the divisor and the output are, respectively,

\deqn{D_j=bp_j,\qquad F_j=\frac{ap_m}{bp_j^2}.}

Choose a position $i$ to test and put $Z_i=p_m/p_i$. The relation in \inpaper{sec1}{§1} gives

\deqn{G_{ij}=\sqrt{\frac{ap_i}{b}\frac{F_j}{Z_i}}=\frac{ap_i}{D_j},
\qquad \frac{G_{ij}}{a/b}=\frac{p_i}{p_j}=\sqrt{\frac{F_j}{F_i}}.}

Moving the endpoint one place gives $F_{j+1}/F_j=1/z_{j+1}^2$ and, with the test position fixed, $G_{i,j+1}/G_{ij}=1/z_{j+1}$. In $T_J$, if the tested and actual divisors both extend through the sum, the quotient is 1 and $G$ is 4. The equality $G/(a/b)=1$ means that the tested and actual divisors have the same numerical value. Since $G$ is computed from the given output, it provides no independent observation.

Suppose $m\ge2$. Write $J_i$ for the line that juxtaposes the first $i$ factors after $b$ and marks the remaining products explicitly. Require the same allocation relation across these lines for $1\le i\le m$. Specifically, if $F^{(i)}$ is the output on line $i$, require $p_i F^{(i)}/Z_i$ to have the same value on every line. Since $a,b$ are fixed, the displayed formula says precisely that $G$ is constant.

{\bfseries\color{Deep}Proposition E.1.} Put $P_+=\{p_1,\ldots,p_m\}$ and $P=P_+\cup\{1\}$, and let $h=|P_+|$ count the distinct prefix products. Choose the grouping of each line independently and denote its actual divisor by $D^{(i)}$. The possible common ratios $q=D^{(i)}/(bp_i)$ are exactly the numbers satisfying

\deqn{q>0,\qquad qP_+\subseteq P.}

A ratio other than 1 exists if and only if $P_+=\{d,d^2,\ldots,d^h\}$ for some $d>0$, $d\ne1$. The only additional ratio is then $1/d$.

{\bfseries\color{Deep}Proof.} Each actual divisor must be $b$ times an element of $P$. Conversely, if the inclusion holds, choose a position with $p_j=qp_i$ on each line and extend the divisor through it. The ratio $q=1$ always works. If $q<1$, then $q\min P_+$ must be 1, the only element available outside $P_+$. Order $P_+$ increasingly. The set $qP_+$ is contained in $P$ with its largest element removed, and the two sets have the same size. Thus multiplication by $q$ shifts each element down one place in order, so $P_+$ consists of the first $h$ positive integer powers of $1/q$. If $q>1$, start from $q\max P_+=1$ and use the same argument in decreasing order. Conversely, multiplication by $1/d$ gives the required inclusion for any such set of powers. $\square$

At ratio $q$, the possible endpoints on line $i$ are all $j$ with $p_j=qp_i$. If every $z_i>1$, the prefix products increase strictly, so they form such a set of powers only when all $z_i$ are equal. Then $q=1,1/d$ give $j=i,i-1$, respectively. Thus for $z_i>1$ throughout, each line has a unique endpoint if and only if at least two factors differ. Allowing fractions, $z_1=4,z_2=1/2$ gives $P_+=\{4,2\}$, so both $q=1,1/2$ are possible. On the other hand, $z_1=2,z_2=1/2$ allows only $q=1$, yet $p_0=p_2$, so two positions on the second line give divisor value $b$.

\disub{secE.6}{E.6 Interchanging the two marks in a comparison}{E.6 Interchanging the two marks in a comparison}

In $T_\sigma$ of \inpaper{sec16}{§16}, test the divisor extending through the sum. If we change the mark at which two auxiliary expressions share a line, which mark will give us this divisor? In the auxiliary expressions $L_\sigma,R_\sigma$ with inputs $(8,2,2,3)$, test divisors 12 and 4, respectively. The table gives the corresponding values of $G$ from the preceding section.

\begin{datatable}
\begin{longtable}{@{}>{\RaggedRight\arraybackslash}p{176.42pt}>{\RaggedLeft\arraybackslash}p{86.96pt}>{\RaggedLeft\arraybackslash}p{86.96pt}>{\RaggedLeft\arraybackslash}p{87.50pt}@{}}
\toprule
\rowcolor{Pale} {\sffamily\bfseries\color{Deep}Actual divisor} & {\sffamily\bfseries\color{Deep}2} & {\sffamily\bfseries\color{Deep}4} & {\sffamily\bfseries\color{Deep}12} \\
\midrule\endhead
Output & 24 & 6 & $2/3$ \\
\addlinespace[1.5pt]
$G$ from $L_\sigma$ & 24 & 12 & 4 \\
\addlinespace[1.5pt]
$G$ from $R_\sigma$ & 8 & 4 & $4/3$ \\
\bottomrule
\end{longtable}
\end{datatable}

When comparing either auxiliary expression with the target, require equal $G$ at the same mark. The pairs $(p_i,Z_i)$ for the target and $L,R$ are $(4,1),(6,1),(2,3)$ in order. The equalities to test are therefore $4T_\sigma=6L_\sigma$ and $4T_\tau=(2/3)R_\tau$. Each auxiliary expression has the same test position for both marks, but we may choose the mark anew for each comparison. We also require $T_\sigma=V_\sigma$ of \inpaper{sec17.3}{§17.3} for at least one mark. Here we allow no rejection and impose none of I, H and E separately.

The target gives $G$ equal to 4 or 16, so each auxiliary expression shares only 4 with it. The target then has output 1, while $L$ has value $2/3$ and $R$ has value 6. If the two auxiliary expressions coincide at one mark, they cannot give both values there. Thus at least one comparison must hold at the mark where the expressions differ. This alone forces the target value there to be 1. At the other mark both 1 and 16 are still possible. Now impose the comparison with $V_\sigma$. Its common value is 16, fixing the target at the other mark at 16 and forcing both auxiliary comparisons to use the mark where the target is 1.

\begin{datatable}
\begin{longtable}{@{}>{\RaggedRight\arraybackslash}p{262.81pt}>{\RaggedRight\arraybackslash}p{40.11pt}>{\RaggedRight\arraybackslash}p{40.88pt}>{\RaggedRight\arraybackslash}p{43.42pt}>{\RaggedRight\arraybackslash}p{43.42pt}@{}}
\toprule
\rowcolor{Pale} {\sffamily\bfseries\color{Deep}Multiplication marks in the auxiliary expressions} & {\sffamily\bfseries\color{Deep}$L_J$} & {\sffamily\bfseries\color{Deep}$R_J$} & {\sffamily\bfseries\color{Deep}$L_X$} & {\sffamily\bfseries\color{Deep}$R_X$} \\
\midrule\endhead
Identical at $X$ & $JJ$ & $JX$ & $XX$ & $XX$ \\
\addlinespace[1.5pt]
Identical at $J$ & $JJ$ & $JJ$ & $XX$ & $XJ$ \\
\bottomrule
\end{longtable}
\end{datatable}

For example, $JX$ denotes $8\div2(2)\times(3)$. Identical expressions receive the same tree. To show what this requirement does, the last row below allows separate trees at the two occurrences of the same expression.

\begin{datatable}
\begin{longtable}{@{}>{\RaggedRight\arraybackslash}p{163.71pt}>{\RaggedLeft\arraybackslash}p{84.27pt}>{\RaggedLeft\arraybackslash}p{94.93pt}>{\RaggedLeft\arraybackslash}p{94.93pt}@{}}
\toprule
\rowcolor{Pale} {\sffamily\bfseries\color{Deep}Sharing condition} & {\sffamily\bfseries\color{Deep}All assignments} & {\sffamily\bfseries\color{Deep}$(T_J,T_X)=(1,16)$} & {\sffamily\bfseries\color{Deep}$(T_J,T_X)=(16,1)$} \\
\midrule\endhead
Identical at $X$ & 2,000 & 20 & 0 \\
\addlinespace[1.5pt]
Identical at $J$ & 2,000 & 0 & 20 \\
\addlinespace[1.5pt]
Occurrences assigned separately & 10,000 & 100 & 100 \\
\bottomrule
\end{longtable}
\end{datatable}

With one pair of identical expressions the number of assignments is $2^4\cdot5^3$. Both target entries and $V$ on the side with value 16 are fixed, leaving two choices for the other $V$. The $L,R$ used in the comparisons admit two trees and one tree, respectively, and the shared auxiliary expression allows all five trees. Thus $2\cdot2\cdot1\cdot5=20$ assignments remain. Assigning separate trees at the two occurrences increases the last factor to $5^2$. Interchanging the marks preserves the numerical comparisons. The mark at which the two auxiliary expressions share a line determines which mark gives the target value 1.

\disub{secE.7}{E.7 Keeping the grouping fixed as the inputs change}{E.7 Keeping the grouping fixed as the inputs change}

For positive $a,b,t,u$, fix one of the five trees for $a\div b(t)\times u$ and double two inputs together. The last two columns give the ratio of the new output to the original output.

\begin{datatable}
\begin{longtable}{@{}>{\RaggedRight\arraybackslash}p{119.69pt}>{\RaggedLeft\arraybackslash}p{58.91pt}>{\RaggedRight\arraybackslash}p{70.10pt}>{\RaggedLeft\arraybackslash}p{91.50pt}>{\RaggedLeft\arraybackslash}p{90.44pt}@{}}
\toprule
\rowcolor{Pale} {\sffamily\bfseries\color{Deep}Divisor endpoint} & {\sffamily\bfseries\color{Deep}Trees} & {\sffamily\bfseries\color{Deep}Output} & {\sffamily\bfseries\color{Deep}Double $b,u$} & {\sffamily\bfseries\color{Deep}Double $t,u$} \\
\midrule\endhead
$b$ & 2 & $atu/b$ & 1 & 4 \\
\addlinespace[1.5pt]
$t$ & 1 & $au/(bt)$ & 1 & 1 \\
\addlinespace[1.5pt]
$u$ & 2 & $a/(btu)$ & $1/4$ & $1/4$ \\
\bottomrule
\end{longtable}
\end{datatable}

Since $b$ is always in the divisor, changing $b,u$ together cancels their effects in the two rows with $u$ outside the divisor. When we change $t,u$ together, the multiplier $2^{s_t+s_u}$ of \inpaper{sec3}{§3} equals 1 exactly when the two signs are opposite. The divisor cannot skip an intermediate position, so $t$ must be inside and $u$ outside.

What if we choose the grouping anew each time? Put $K=a/b$ and multiply $t,u$ by the same positive number $\lambda$. The possible outputs are

\deqn{\left\{Ktu\lambda^2,\quad Ku/t,\quad K/(tu\lambda^2)\right\}.}

For two distinct multipliers $\lambda,\mu$ to share a value other than the middle one, the increasing term at one multiplier must equal the decreasing term at the other, so $\lambda\mu tu=1$. In this case the two distinct outer values exchange places, so at least one differs from the middle value. For three distinct multipliers only the middle value is common to all. Any other value can occur at most once in the increasing term and once in the decreasing term. At a particular multiplier, however, another endpoint may also give this common value. The conditions for the first and last endpoints are $\lambda t=1$ and $\lambda u=1$, respectively. The final 1 in E.3 is an instance of the latter.

We can also compare the same tree before and after changing the last multiplication to division. For $n\ge3$ inputs, put division in the first gap and multiplication in the intermediate gaps, varying only the last operator. The right child of the last operator is the last leaf alone, so only that leaf changes sign. Multiplying the last two inputs by the same $k>1$ preserves the output only in the version where the two signs are opposite.

Let $j$ be the endpoint of the first divisor. With multiplication last, the output is preserved exactly when $j=n-1$. With division last it is preserved exactly when $j\ne n-1$. Writing $C_r=\binom{2r}{r}/(r+1)$ for the Catalan numbers, we have $C_{j-2}C_{n-j}$ trees for endpoint $j$. Group the $j-1$ inputs in the divisor, contract the entire first division to one leaf, and group the remaining $n-j+1$ inputs. Thus the numbers of trees passing the test are $C_{n-3}$ and $C_{n-1}-C_{n-3}$, respectively, and the numbers of divisor endpoint lists are one and $n-2$. With four inputs and division last, four trees pass but only the lists $(2,4)$ and $(4,4)$ remain.

\disub{secE.8}{E.8 Two examples of identifying the quantity to compare}{E.8 Two examples of identifying the quantity to compare}

Six items costing 3 won each go into two bags containing $x,y$ items, for a total cost of 18 won. Two of the five groupings of $3\times x+3\times y$ always give the same value, so we list them in one row.

\begin{datatable}
\begin{longtable}{@{}>{\RaggedRight\arraybackslash}p{214.84pt}>{\RaggedLeft\arraybackslash}p{74.33pt}>{\RaggedLeft\arraybackslash}p{74.33pt}>{\RaggedLeft\arraybackslash}p{74.33pt}@{}}
\toprule
\rowcolor{Pale} {\sffamily\bfseries\color{Deep}Grouping} & {\sffamily\bfseries\color{Deep}$(2,4)$} & {\sffamily\bfseries\color{Deep}$(1,5)$} & {\sffamily\bfseries\color{Deep}$(3,3)$} \\
\midrule\endhead
$(3x)+(3y)$ & 18 & 18 & 18 \\
\addlinespace[1.5pt]
$((3x)+3)y$ & 36 & 30 & 36 \\
\addlinespace[1.5pt]
$(3(x+3))y$ and $3((x+3)y)$ & 60 & 60 & 54 \\
\addlinespace[1.5pt]
$3(x+(3y))$ & 42 & 48 & 36 \\
\bottomrule
\end{longtable}
\end{datatable}

The 60 in the third row agrees across the first two splits, yet comparison with the total cost rules it out at the first split. By distributivity the first row always gives $3(x+y)$. Suppose each operator has a fixed precedence and ties have a fixed direction of association. If addition takes precedence, we group $x+3$. At equal precedence, left association breaks up $3y$ and right association breaks up $3x$. Preserving both products requires multiplication to take precedence. This rule also groups $3\times4$ first in $2+3\times4$.

Without a prescribed total, how many comparisons suffice if we may choose the grouping anew for each split? Fix $a,s>0$ and set $0<x<s$, $y=s-x$. Evaluating $a\times x+a\times y$ under any of its five groupings and dividing by $a$ gives one of

\deqn{s,\quad (x+1)(s-x),\quad (x+a)(s-x),\quad x+a(s-x).}

Fix $z\ne s$. If the last, linear expression never gives $z$, the two quadratics together can give $z$ at most four times. If the last expression gives $z$, then $a\ne1$ and $z$ lies strictly between $s$ and $as$. The two quadratics have values $s,as$ at $x=0$, respectively, so one starts above $z$. Subtracting $z$ from that quadratic leaves a negative leading coefficient and a positive constant term, hence exactly one positive root. The other quadratic and the linear expression add at most two and one further points, for a total of at most four. Thus at five distinct values of $x$ the only common value in the original units is $as$. Four points can be insufficient. If $a=3,s=8$, then $x=2,3,5,6$ give 54 as well as 24. Choose the second, fourth, second and third expressions above in order.

In the preceding example a value common to different splits could differ from the actual total. Conversely, if adding one piece repeatedly gives the total, must all pieces have the same size? Four pieces of sizes $1,3,2,2$ sum to 8, and adding one piece of size 2 four times also gives 8. Let $V$ be the original sum. Replace just one piece $q_i$ by a piece the size of a reference piece $q_j$. Then $V'=V-q_i+q_j$, so $V'=V$ is equivalent to $q_i=q_j$. Restore the original four pieces each time and use the third as the reference, replacing the first, second and fourth in turn. The totals are $9,7,8$. With four pieces of size 2, all three replacements give 8.

\diheading{secF}{Appendix F Two procedures for recovering the grouping from exact outputs}{Appendix F}{\textcolor{Teal}{Appendix F}\quad Two procedures for recovering the grouping from exact outputs}

\disub{secF.1}{F.1 Determining both children and the operation from changes at two positions}{F.1 Determining both children and the operation from changes at two positions}

{\bfseries\color{Deep}Proof of Theorem 19.1.} In \inpaper{sec19.2}{§19.2}, fixing the inputs of one child and subtracting 1 leaves a constant times the value of the other child or its reciprocal. To repeat the procedure at that child, how can we detect the scale factor and the reciprocal from the observation table? Let $G$ be the actual function of a subformula. Suppose the table of values for its variables, at the baseline and in rows changing one or two positions, has the form

\deqn{T=kG^\varepsilon,\qquad k>0,\qquad \varepsilon\in\{1,-1\}.}

Initially $k=\varepsilon=1$. Both parameters may change as we descend to a child. Starting with neither known, we first determine $\varepsilon$ and then separate the two children of $G$.

Each variable occurs only once. When one leaf changes, the values of all children off the path from that leaf to the root stay fixed. On positive inputs, the value at each step is strictly increasing or strictly decreasing in the value passed up along the path. Thus $T_i-T_0$ is always nonzero. For a single leaf the sign of this difference is $\varepsilon$.

{\bfseries\color{Deep}Detecting reciprocation.} For two or more leaves, compute for each pair

\deqn{s_{ij}=\operatorname{sgn}\bigl(\Delta_{ij}(T)(T_i-T_0)(T_j-T_0)\bigr).}

Suppose $i,j$ lie in different children of the root of $G$. Write $u$ for the function of the left child and $v$ for the function of the right child or its reciprocal. With $i$ on the left, the four values are

\deqn{G_0=1+u_0v_0,\quad G_i=1+u_iv_0,\quad
G_j=1+u_0v_j,\quad G_{ij}=1+u_iv_j.}

Thus $\Delta_{ij}(G)=(u_i-u_0)(v_j-v_0)$, which gives a positive quantity when multiplied by $(G_i-G_0)(G_j-G_0)$. Positive scaling preserves this sign. Taking reciprocals gives

\deqn{\Delta_{ij}(1/G)=
-\frac{\Delta_{ij}(G)}{G_0G_iG_jG_{ij}}}

and reverses the signs of both individual changes. Hence $s_{ij}=\varepsilon$ for every pair that splits at the root.

We do not yet know which pairs split at the root. Make two graphs on the variables, one joining pairs with positive $s_{ij}$ and the other joining pairs with negative $s_{ij}$. Omit pairs of sign 0 from both. The graph for $\varepsilon$ contains the complete bipartite graph between the two children and is therefore connected. The other graph has no edge between the children and is disconnected. This determines $\varepsilon$. Putting $U=T^\varepsilon$ now gives $U=cG$ with $c=k^\varepsilon>0$.

{\bfseries\color{Deep}Finding the constant that separates the children.} Subtracting $c$ from $U$ makes the determinant vanish for every pair that splits at the root. Since $c$ is still unknown, denote the amount to subtract by $z$ and compute for each pair

\deqn{f_{ij}(z)=\Delta_{ij}(U-z)
=\Delta_{ij}(U)-z(U_0+U_{ij}-U_i-U_j).}

If the coefficient of the second term vanishes, then $\Delta_{ij}(U)=-(U_i-U_0)(U_j-U_0)\ne0$. Thus none of these polynomials vanishes identically. In the graph joining just those pairs with $f_{ij}(z)\ne0$, an edge for a constant polynomial is always present, and an edge for a linear polynomial disappears only at its root.

For a pair that splits at the root, $f_{ij}(z)=c(c-z)(u_i-u_0)(v_j-v_0)$. Hence the graph is connected for $z\ne c$, and all edges between the children disappear at $z=c$. Could the graph then have three or more components? Fixing all inputs of the other child at 1 makes $U-c$ a positive multiple of the function of the child under consideration or of its reciprocal. By the determinant calculation above, all pairs splitting at that child’s root remain joined. A child consisting of a single leaf also forms a connected component. Thus among the roots of the linear polynomials, $c$ is the unique value that disconnects the graph, and it leaves exactly two components.

{\bfseries\color{Deep}Recovering the parent operation from the children’s tables.} For each component, take the table of $U-c$ with the other component fixed at the baseline input. These tables use only selected rows of the existing table. If $G=1+LR^\sigma$, the two tables are

\deqn{cR_0^\sigma L,\qquad cL_0R^\sigma.}

Both have the form allowed at the start. By induction on the number of leaves we recover the tree and exponent of each child. Two positive exponents give $M$. One negative exponent gives $D$ with that component on the right. Only at $M$ can we choose either order. $\square$

{\bfseries\color{Deep}A vanishing determinant within one child.} For $G=D(a,M(b,M(c,D(d,e))))$, the four values for variables $c,e$ are $5/4,7/6,9/7,6/5$ in order, so $\Delta_{ce}(G)=0$. Combine this formula with a new leaf $x$ to form $T=M(x,G)$. When we vary $c,e$ we have $x=1$, so $\Delta_{ce}(T-1)=\Delta_{ce}(G)=0$. The determinant of \inpaper{sec19.2}{§19.2} vanishes even though both positions lie on the right.

At the root of $G$, variable $a$ lies opposite all the others, so the edges joining $a$ to $c$ and $a$ to $e$ remain. Thus $c,e$ lie in one component. Subtracting 1 again from this component’s table $G$ gives $\Delta_{ce}(G-1)=1/420$, joining the two positions directly.

\disub{secF.2}{F.2 Recovering a small row from a single reduced fraction}{F.2 Recovering a small row from a single reduced fraction}

{\bfseries\color{Deep}Algorithm for Theorem 20.1.} Fix a row and write $m=m_r$ and $(A,B)=(A_r,B_r)$. In \inpaper{sec20.2}{§20.2} the small size of both components ensured the uniqueness of $A/B$. Given the observed reduced fraction $p/q$, it now suffices to find an integer pair with the same ratio as the small pair. First form the lattice of integer pairs satisfying the congruence

\deqn{\Lambda=\{(X,Y)\in\mathbb Z^2\mid pY-qX\equiv0\pmod m\}.}

Use the extended Euclidean algorithm to find integers $u,v$ with $up+vq=1$. Since $(p,q),(-v,u)$ have determinant 1, every integer pair is a unique integer combination of these vectors. The coefficient of the second vector is exactly $pY-qX$. A basis for $\Lambda$ is therefore

\deqn{a=(p,q),\qquad b=m(-v,u).}

Its determinant is $m$, so the determinant of any two vectors in $\Lambda$ is a multiple of $m$. Böhm et al. [\inpaper{ref14}{14}, Lemma 4.2] also use the determinant of two short vectors to recognize equal rational numbers. Here the same basis works even when the residue of $q$ has no inverse.

For example, changing only the fourth leaf $d$ of $D(a,M(b,D(c,M(d,e))))$ to 2 gives the unreduced pair $(10,7)$, and $m_4=1{,}228{,}801$ is a multiple of 7. Thus $7p-10q\equiv0\pmod{m_4}$ forces $q$ to be a multiple of 7 as well, so it has no inverse modulo $m_4$.

For a smaller initial basis, we can replace $p,q$ by their residues modulo $m$ and divide the residues by their greatest common divisor. Any prime factor common to this divisor and $m$ would also divide the original $p,q$, contradicting the assumption that the fraction is reduced. Thus canceling the common factor of the residues preserves the set of integer solutions to the congruence.

{\bfseries\color{Deep}Finding a short vector.} Take $h$ to be a nearest integer to $\langle a,b\rangle/\lVert a\rVert^2$ and replace $b$ by $b-ha$. Then

\deqn{|\langle a,b\rangle|\le\tfrac12\lVert a\rVert^2.}

If $2\lVert b\rVert^2<\lVert a\rVert^2$, interchange the vectors and repeat. Subtracting an integer multiple of one vector from the other or interchanging them preserves the lattice basis property. Each interchange reduces the squared length of the first vector to less than half its previous value. Since this is a positive integer, only finitely many interchanges occur. At termination the component $b_\perp$ of $b$ perpendicular to $a$ satisfies

\deqn{\lVert b_\perp\rVert^2
=\lVert b\rVert^2-
\frac{\langle a,b\rangle^2}{\lVert a\rVert^2}
\ge\tfrac14\lVert a\rVert^2.}

A nonzero integer combination with zero coefficient of $b$ has length at least $\lVert a\rVert$. Otherwise the perpendicular component alone has length at least $\lVert a\rVert/2$.

The actual small row $(A,B)$ belongs to $\Lambda$ and has length at most $\sqrt2 H$. Thus $\lVert a\rVert\le2\sqrt2 H$ and

\deqn{|\det(a,(A,B))|\le\lVert a\rVert\,\lVert(A,B)\rVert
\le4H^2<m.}

This determinant is a multiple of $m$ and hence zero. Since $a$ is nonzero and $B>0$, the second component of $a$ is nonzero. Dividing its first component by its second gives the value $A/B$ of the small row.

{\bfseries\color{Deep}Bit lengths and running time.} Put $L(t)=\operatorname{lcm}(1,\ldots,t)$. For each prime $\ell$ dividing $L(2t)/L(t)$, the interval $(t,2t]$ contains exactly one power $d$ of $\ell$. Thus the exponent of $\ell$ in this ratio is 1. In the exponent of $\ell$ in $\binom{2t}{t}$, each power $s$ of $\ell$ contributes $\lfloor2t/s\rfloor-2\lfloor t/s\rfloor$. All these contributions are nonnegative, and the contribution for $s=d$ is 1. Hence

\deqn{L(2t)/L(t)\mid\binom{2t}{t},\qquad
\log_2 L(2t)\le\log_2 L(t)+2t.}

Applying this inequality up to the first power of 2 at least $n+1$ gives $\log_2 L(n+1)=O(n)$. Thus each $m_r$ takes $O(n)$ bits, and their product $P$ and the inputs $X_i$ take $O(n^2)$ bits each. In the numerator and denominator recurrences of \inpaper{sec20}{§20}, each component at the parent requires at most the sum of the two children’s bit bounds plus one bit. Summing over $n$ leaves and $n-1$ internal vertices gives $O(n^3)$ bits each for the final numerator and denominator.

We compute the least common multiple and each $u_i$ by the Euclidean algorithm. The extended Euclidean algorithm gives the initial basis, with each component of bit length polynomial in $n$. Subtracting $ha$ from $b$ never increases its length, and the number of interchanges is at most the bit length of the initial $\lVert a\rVert^2$. Thus recovering each row takes a polynomial number of bit operations.

Finally, in the tree reconstruction of \inpaper{sec18}{§18}, the baseline value of a subformula and its values under single changes obey the size bound for a small row. Thus the relative changes and the ratio $\rho$ of the two leading components take $O(n)$ bits as reduced fractions. At each step, dividing by $\rho$ and applying $h_\sigma$ gives the child’s relative change, so the same bound applies again. The path of any component has length less than $n$, and recomputing a subformula already recovered requires at most $2n-1$ vertices. Thus the entire reconstruction, including the tree, takes polynomial time. $\square$

\diheading{secG}{Appendix G Limits of fixed colorings and designs for 100 inputs}{Appendix G}{\textcolor{Teal}{Appendix G}\quad Limits of fixed colorings and designs for 100 inputs}

\disub{secG.1}{G.1 Why the first coloring in row 1 of §7.13 limits two fixed probes to 128 records}{G.1 Why the first coloring in row 1 of §7.13 limits two fixed probes to 128 records}

Keep the first coloring \texttt{01010101222} from the first row of \inpaper{sec7.13}{§7.13} and choose a single coloring for the second probe regardless of the first response. In each row below, fixing $p$ gives the same first response for every value of $t$. The last four endpoints are always $(8,9,10,11)$. Even when $p$ changes, the same two starts share endpoint $t$.

\begin{datatable}
\begin{longtable}{@{}>{\RaggedLeft\arraybackslash}p{70.36pt}>{\Centering\arraybackslash}p{158.06pt}>{\Centering\arraybackslash}p{105.85pt}>{\Centering\arraybackslash}p{103.57pt}@{}}
\toprule
\rowcolor{Pale} {\sffamily\bfseries\color{Deep}Row} & {\sffamily\bfseries\color{Deep}First six endpoints} & {\sffamily\bfseries\color{Deep}Possible $p$} & {\sffamily\bfseries\color{Deep}Possible $t$} \\
\midrule\endhead
1 & $(p,p,t,t,9,9)$ & 3, 11 & 9, 10, 11 \\
\addlinespace[1.5pt]
2 & $(p,p,t,6,6,t)$ & 3, 11 & 9, 10, 11 \\
\addlinespace[1.5pt]
3 & $(p,p,11,11,t,t)$ & 3, 11 & 9, 10, 11 \\
\addlinespace[1.5pt]
4 & $(p,t,t,6,6,p)$ & 9, 10 & 4, 6 \\
\addlinespace[1.5pt]
5 & $(8,t,t,p,p,8)$ & 6, 8 & 4, 8 \\
\addlinespace[1.5pt]
6 & $(t,t,5,5,p,p)$ & 9, 10 & 3, 5 \\
\addlinespace[1.5pt]
7 & $(p,p,8,t,t,8)$ & 3, 11 & 6, 8 \\
\bottomrule
\end{longtable}
\end{datatable}

Write $c_i$ for the second color at position $i$. To distinguish all three values of $t$ in rows 1–3, positions 9, 10 and 11 must have distinct colors, and the starts of the varying pair must use two different colors among those three. Thus $c_3,c_4,c_5,c_6$ belong to this set of three colors and $c_3\ne c_4,\ c_3\ne c_6,\ c_5\ne c_6$.

Rows 4–6 require $c_4\ne c_6,\ c_4\ne c_8,\ c_3\ne c_5$, respectively. Positions 4 and 5 must therefore both avoid the colors at 3 and 6 and use the one remaining color. Now the responses at 4 and 5 in row 7 are 11 for both $t=6$ and $t=8$.

Whenever two values of $t$ collide in a row, they also collide for the other value of $p$. This gives two disjoint pairs, hence at most 128 records. For the second coloring \texttt{01210210021}, values 9 and 11 in row 2 collide for each $p$, and the other 126 lists are singletons. Thus 128 is the maximum.

If we also change the first coloring, the pair \texttt{10101210022} and \texttt{10102002121} distinguishes all 130 lists in the same sign class. Likewise, the 97 in the second row of \inpaper{sec7.13}{§7.13} is the maximum with the first coloring in that row held fixed. Here the choice of first coloring changes the number of lists distinguishable in two rounds. For 29 inputs the table in Appendix H.3 chooses the two remaining colorings together after seeing the first response.

\disub{secG.2}{G.2 Continuing to read one bit at a time}{G.2 Continuing to read one bit at a time}

In \inpaper{sec8.13}{§8.13}, a 0 at position 2 in the first probe left 4,847 candidates. How far can the next two probes reduce that number without reading the other bits? If we keep only bit 2 and read just one bit in each of the next two probes, we have at most four branches even if we use earlier answers to choose the next position. Since $4,847>4\cdot1,211$, at least 1,212 candidates remain in the worst case. We can attain this bound by asking only about the endpoint of divisor 4. There are 97 candidates with $e_4=5$ and $103-j$ candidates with $e_4=j\ge6$.

Process endpoints 5 through 100 in order. Assign each to the group with the smallest running candidate count among four groups, breaking ties in favor of the earlier group. The totals are 1,212, 1,211, 1,212 and 1,212. Write the group indices as two-digit binary numbers. In each probe give position 4 color 0 and each endpoint the color of the corresponding digit. The two responses at 4 give the group index.

\disub{secG.3}{G.3 One more probe for the 4,750 candidates on 100 inputs}{G.3 One more probe for the 4,750 candidates on 100 inputs}

Now keep the entire first response. If its first five bits are 00001, the 4,750 candidates in D, E and G remain. Take one of these lists as a hypothesis and ask which divisors actually have different endpoints. Combine E and G into $H=(100,v,v,t,t)$, with $v=4$ or $t\le v\le100$. D has the form $(3,3,100,t,t)$. Let $v_0$ and $t_0$ be the third and fifth endpoints in the hypothesis.

\begin{itemize}
\item In $\{4\}\cup\{6,7,\ldots,100\}$ give each of $v_0,t_0$ a unique color, using one color if they coincide. Use a single additional color for all remaining positions in this set.
\item Set $c_2=c_{v_0}$, $c_5=c_{t_0}$ and $c_1=c_3\ne c_{100}$.\end{itemize}

Bit 1 distinguishes D from H. In H, bit 2 tells us whether $v=v_0$. In both forms, bit 5 tells us whether $t=t_0$. These three facts identify every position whose endpoint differs from the hypothesis. If the hypothesis is in D and the actual list in H, the third endpoints agree exactly when $v=100$. In the reverse case compare the third endpoint of the hypothesis directly with 100.

For A and F, where the first five bits are 00111, give $t_0$ a unique color and set $c_5=c_{t_0}$ and $c_1=c_3\ne c_{100}$. Bit 1 distinguishes the forms and bit 5 tells us whether the fifth endpoints agree. In this branch every hypothesis admits three possible lists of mismatches. In D, E and G there are five or six. Thus the two branches require a minimum of 2 and 3 bits, respectively. The only hypothesis giving five possibilities is $t=u=6$ in G. Here $u=6$ forces $t$ to be 6 as well, ruling out a match in $u$ alone.

\disub{secG.4}{G.4 Completing the list of mismatches by the second probe}{G.4 Completing the list of mismatches by the second probe}

One further probe identified every position at which the endpoints differed from the hypothesis. If we first settle this list, how far can the next probe reduce the candidate count? Choose a hypothesis among the 4,750 candidates and require that we know its full list of mismatches by the end of probe 2. Then even after probe 3, {\bfseries\color{Deep}at least 125 candidates} remain for some response.

Among the 4,655 lists in H, even those with $t=6$ realize every possible value of $v$. The responses at 2 and 3 compare the color at $v$ with two start colors, giving at most three response pairs. If another $v$ shares the response of $v_0$, we cannot distinguish the lists of mismatches. Even for a hypothesis in D, this changes whether the third endpoint agrees. Thus at most two response pairs remain for $v\ne v_0$.

Fixing $v=100$ allows every $t$, so the same argument leaves at most two response pairs for $t\ne t_0$. Each pair of responses depends only on its own shared endpoint. The restrictions therefore persist when both variables vary together.

At most 95 lists have $v=v_0$ and at most 96 have $t=t_0$. One list meets both conditions. Thus at least $4,655-95-96+1=4,465$ candidates differ in both endpoints. There are at most four branches in round 2 and at most nine per branch in round 3, and $4,465>36\cdot124$.

\disub{secG.5}{G.5 Using discrepancies while deferring the list of mismatches}{G.5 Using discrepancies while deferring the list of mismatches}

Compare each observed bit with the bit predicted by the hypothesis. Record 0 for agreement and 1 for disagreement. Knowing the prediction, we can recover the observed bits exactly from this record. We can thus use every discrepancy in the responses while deferring the decision about which endpoints differ.

To complete the list early, however, we must reserve a separate outcome for a match with the hypothesized value of each shared endpoint. Deferring this decision frees all three outcomes for each shared endpoint. The design in Appendix G.6 achieves a worst case of 60 candidates.

If we settle the list first, G.4 leaves at least 125 candidates in some branch. Whether a design under this restriction can attain 125 remains open.

\disub{secG.6}{G.6 Designs attaining 60 and 62}{G.6 Designs attaining 60 and 62}

Return to the 4,847 candidates with bit 2 equal to 0 in the first response. For the design attaining 60 we retain at least bits 2 and 3 of that response. For the design attaining 62 we retain only bit 2. In the verification file \texttt{verify\_signals.py}, \texttt{P[60]} and \texttt{P[62]} each contain ten colorings of length 100. Use the first row for probe 2. Write $b_1,\ldots,b_5$ for the first five bits of its response. We may stop under the following conditions, since the target has already been reached.

\begin{itemize}
\item For the design attaining 60, stop if bit 3 of the first response was 1 or $b_1=0$.
\item For the design attaining 62, stop if $b_1=0$ or $b_2b_3=00$.\end{itemize}

Otherwise set $f(01)=0,f(10)=1,f(11)=2$. Number the nine rows after the first starting at 0. Use row $3f(b_4b_5)+f(b_2b_3)$ for probe 3. In this order the table gives the number of candidates in each branch and the size of the largest group after probe 3.

\begin{datatable}
\begin{longtable}{@{}>{\Centering\arraybackslash}p{134.53pt}>{\RaggedLeft\arraybackslash}p{28.90pt}>{\RaggedLeft\arraybackslash}p{28.90pt}>{\RaggedLeft\arraybackslash}p{28.90pt}>{\RaggedLeft\arraybackslash}p{28.90pt}>{\RaggedLeft\arraybackslash}p{28.90pt}>{\RaggedLeft\arraybackslash}p{28.90pt}>{\RaggedLeft\arraybackslash}p{28.90pt}>{\RaggedLeft\arraybackslash}p{28.90pt}>{\RaggedLeft\arraybackslash}p{28.90pt}@{}}
\toprule
\rowcolor{Pale} {\sffamily\bfseries\color{Deep}Branch} & {\sffamily\bfseries\color{Deep}0} & {\sffamily\bfseries\color{Deep}1} & {\sffamily\bfseries\color{Deep}2} & {\sffamily\bfseries\color{Deep}3} & {\sffamily\bfseries\color{Deep}4} & {\sffamily\bfseries\color{Deep}5} & {\sffamily\bfseries\color{Deep}6} & {\sffamily\bfseries\color{Deep}7} & {\sffamily\bfseries\color{Deep}8} \\
\midrule\endhead
Target 60, after probe 2 & 537 & 520 & 533 & 491 & 496 & 482 & 534 & 522 & 540 \\
\addlinespace[1.5pt]
Maximum after probe 3 & 60 & 60 & 60 & 58 & 60 & 59 & 60 & 60 & 60 \\
\addlinespace[1.5pt]
Target 62, after probe 2 & 557 & 503 & 553 & 490 & 495 & 481 & 546 & 540 & 554 \\
\addlinespace[1.5pt]
Maximum after probe 3 & 62 & 62 & 62 & 61 & 62 & 61 & 62 & 62 & 62 \\
\bottomrule
\end{longtable}
\end{datatable}

For the design attaining 60, keeping only bits 2 and 3 in the first round gives the same nine branches. The early stops outside the table account for 192 candidates in the design attaining 60 and 128 in the design attaining 62. The corresponding groups have at most 38 and 42 candidates, respectively. We applied the first coloring and the twenty rows of the two designs to all 4,848 lists. In all 101,808 cases the calculation from input multipliers agreed with the color comparisons.

\disub{secG.7}{G.7 Which endpoints become known?}{G.7 Which endpoints become known?}

Even with the same maximum group size, the number of known endpoints can vary from group to group. If we keep the entire first response, we recognize B immediately. Bit 1 of the second probe distinguishes A from F and D from H. Thus we always know whether endpoint 1 is 3, 5 or 100. Together with the 94 already known, this gives at least 95.

If we keep only bits 2 and 3 in round 1, the first record \texttt{00} and second response \texttt{01111} leave one candidate in B and 36 in D. In the design attaining 62, which keeps only bit 2, the same second response leaves one candidate in B and 41 in D. Both branches stop with the first endpoint still undetermined between 3 and 5. In a third probe, setting $c_1=c_3=0$ and $c_5=1$ makes bit 1 equal to 1 in B and 0 in D, separating the forms. The other positions may all receive the same color.

\begin{datatable}
\begin{longtable}{@{}>{\RaggedRight\arraybackslash}p{177.21pt}>{\RaggedLeft\arraybackslash}p{57.56pt}>{\RaggedLeft\arraybackslash}p{47.19pt}>{\RaggedLeft\arraybackslash}p{50.44pt}>{\RaggedLeft\arraybackslash}p{98.24pt}@{}}
\toprule
\rowcolor{Pale} {\sffamily\bfseries\color{Deep}Bits kept in round 1 and stopping rule} & {\sffamily\bfseries\color{Deep}Final records} & {\sffamily\bfseries\color{Deep}Singletons} & {\sffamily\bfseries\color{Deep}Worst case} & {\sffamily\bfseries\color{Deep}Min. known endpoints} \\
\midrule\endhead
Bits 2, 3. Stop at 60 or fewer & 88 & 1 & 60 & 94 \\
\addlinespace[1.5pt]
Bits 2, 3. Split the branch of 37 further & 89 & 2 & 60 & 95 \\
\addlinespace[1.5pt]
Bit 2. Stop at 62 or fewer & 88 & 1 & 62 & 94 \\
\addlinespace[1.5pt]
Bit 2. Split the branch of 42 further & 89 & 2 & 62 & 95 \\
\bottomrule
\end{longtable}
\end{datatable}

Can we guarantee at least 96 known endpoints for every response? Take the 95 lists in G with $t=u$. Their first responses are identical. In each remaining probe we compare one endpoint with the four start colors at 2–5, giving at most five branches. Since $95>5^2$, two lists must give the same record through the end, yet they differ in all four endpoints at 2–5. Thus 95 is the sharp guarantee.

\disub{secG.8}{G.8 Full recovery after a report of no change}{G.8 Full recovery after a report of no change}

If bit 2 in the first probe is 0, full recovery requires five more rounds in the worst case. The 95 lists in D have the same first response and split at most three ways per round, giving the lower bound since $3^4<95$.

If we kept the full first response, use \texttt{10101} as the first five colors in each of the next five rounds. Assign distinct five-digit ternary addresses other than \texttt{00000} to positions 6–100, with \texttt{22222} at position 100. Bit 1 separates A from F and D from H, which the first response left together. The shared endpoint addresses are read at 4 and 5 in D, at 2 and 5 in F, and at 2 and 3 and at 4 and 5 in H. In H, $v=4$ has address \texttt{00000}.

If we kept only bit 2 in the first round, also exclude \texttt{11111} from positions 6–100 to avoid the collision of \inpaper{sec8.14}{§8.14}. Bit 1 separates A, B and D from F and H. In the first group bit 2 identifies B, and bit 3 distinguishes A from D. In the second group all five responses at 3 are 0 exactly in F, so we can read the shared endpoints as above.

{\bfseries\color{Deep}When we can choose the first probe as well.} The sign class in \inpaper{sec8.13}{§8.13} admits probes fixed in advance even as the length grows. Suppose $q\ge2$ and $7\le n\le3^q+3$. Write $[a,b]$ for the address of length $q$ whose second digit is $b$ and whose other digits are all $a$. Give the first five positions the addresses

\deqn{X_1=[0,2],\quad X_2=[1,2],\quad X_3=[2,0],\quad X_4=[1,1],\quad X_5=[0,0].}

Choose distinct ternary addresses $X_6,\ldots,X_n$ in increasing order, excluding $X_4,X_5$ and taking the all-2 address last. This is possible since $n-5\le3^q-2$. The 29-input design in \inpaper{sec8.14}{§8.14} also excludes \texttt{110}.

If the first two responses at 1 are \texttt{11}, \texttt{01} or \texttt{10}, the endpoint is 3, 5 or $n$, respectively. In the first case the second response at 3 distinguishes A from D. In the second case the first response at 2 distinguishes B from C. In the third case we distinguish E from G by reading the shared endpoint address at 2 and 3. Positions 4 and 5 in D, E and G, and positions 2 and 5 in F, reveal the address of the shared endpoint $t$. Each of these pairs has different start colors in every round. The second response at 3 separates F from E.

Finally, write the first five endpoints as $(n,t,5,5,t)$ in F and $(n,u,u,v,v)$ in G, where $v\le u$. Suppose the two lists give the same record. Comparing positions 4 and 5 shows that each digit of $X_v$ must be 0 if the corresponding digit of $X_t$ is 0, and 2 otherwise. The responses at 3 show that $X_u$ has second digit 0 and no 2 elsewhere. At any digit other than the second, a 0 in $X_t$ forces a 0 in $X_u$ by the response at 2. Thus at the first nonzero digit of $X_t$, the digit of $X_v$ is 2 and that of $X_u$ is 0 or 1, contradicting $X_v\le X_u$.

Return to the notation of \inpaper{sec8.13}{§8.13} and fix the endpoint shared by starts 4 and 5 at $t=6$ in E and G. The endpoint shared by starts 2 and 3 then ranges over $n-4$ positions, namely 4 and 6 through $n$. Combining this lower bound with the fixed design above gives, for this sign class,

\deqn{\lceil\log_3(n-4)\rceil\le\tau(s)\le\lceil\log_3(n-3)\rceil.}

In particular, for $q\ge2$ exactly $q$ rounds are necessary and sufficient at both $n=3^q+2$ and $3^q+3$. If $q\ge3$, we have $n-6>2\cdot3^{q-1}$ at both lengths, so the one-bit lower bound in \inpaper{sec8.14}{§8.14} applies unchanged.

\disub{secG.9}{G.9 Counting two shared endpoints in a triangle}{G.9 Counting two shared endpoints in a triangle}

We now show why the bounds 60 and 62 of \inpaper{sec8.13}{§8.13} cannot be lowered. For H, which has two shared endpoints, list the possible positions of $t$ and $v$ in the order $6,\ldots,100,4$. The final 4 accounts for $v=4$ in E. A list in H is a pair of these 96 positions in weakly increasing order, excluding only the repeated pair at the very end. Writing $T(x)=x(x+1)/2$, we obtain $T(96)-1=4,655$.

In one probe, compare the two start colors at 4 and 5 with the color at $t$ and the two at 2 and 3 with the color at $v$. Each endpoint color agrees with one of its two start colors or differs from both. Use the first comparison for the row and the second for the column. Each gives at most three outcomes, hence nine cells in all. If either pair of starts has equal colors, at most six cells remain.

\disub{secG.10}{G.10 Why one probe on 32 positions cannot guarantee at most 61 candidates}{G.10 Why one probe on 32 positions cannot guarantee at most 61 candidates}

Even after removing the last pair, the triangle on 32 positions contains 527 pairs. For a maximum of 61 per cell, each pair of starts must use two colors. If the pairs share a color, the number $h$ of positions with that color satisfies $T(h)-1\le61$, so it is at most 10. The triangle on the remaining 22 or more positions is confined to four cells, yet $T(22)-1=252>244$.

If the pairs share no color, let $L$ consist of the positions with either color used at 4 and 5, and $R$ those with either color used at 2 and 3. Write $l,r$ for their sizes. Pairs within $L$ occupy only two cells, so $T(l)-1\le122$. The same holds for $R$, giving $l,r\le15$. The four cells for pairs from $L$ to $R$ must hold at least $527-5\cdot61=222$ pairs. Hence $l=r=15$.

For each of the two remaining positions, let $a$ count the positions of $L$ before it and $b$ those of $R$ after it. Each ordered pair from $L$ to $R$ uses an earlier $L$ or a later $R$, so $15(a+b)\ge222$. Thus at least 30 pairs go from $L$ to the remaining positions or from those positions to $R$, but the four cells for these pairs have room for only $4\cdot61-2T(15)+1=5$ more.

\disub{secG.11}{G.11 A bound of 66 with three colors}{G.11 A bound of 66 with three colors}

With at most three colors per round, both shared endpoints fall into the same three color classes. Among the 96 positions we can find 32 of one color and then 11 of one color within those 32. When the 32 split again, either two groups each have at least 11 positions or one has at least 12. Thus at least 66 pairs remain in one cell even after we remove the last pair. To attain this lower bound, use 10101 as the first five colors in both rounds. For the remaining 95 positions, repeat the two-digit ternary addresses 00 through 22 in order ten times and append 11, 12, 20, 21, 22. The function \texttt{simple} in the verification file checks every case.

\disub{secG.12}{G.12 The color shared by the two pairs of starts in probe 2}{G.12 The color shared by the two pairs of starts in probe 2}

If every branch has at most 61 candidates after probe 3, each cell for H in probe 2 holds at most $9\cdot61=549$ candidates. Each pair of starts uses two colors. If the pairs share no color, use $L,R$ of Appendix G.10. Then $T(l)-1,T(r)-1\le1,098$, so $l,r\le46$. We need at least $4,655-5\cdot549=1,910$ pairs from $L$ to $R$, hence $88\le m=l+r\le92$.

At each remaining position the calculation of Appendix G.10 gives $46(a+b)\ge1,910$. Thus $a+b\ge42$. Let $w$ count the pairs going from $L$ to the remaining positions or from those positions to $R$. On the one hand, $w\ge42(96-m)$. On the other, we have the upper bound

\deqn{w\le 2,197-T(l)-T(r)\le2,197-m(m+2)/4.}

Here 2,197 is the capacity of four cells plus the missing diagonal pair. For every $m=88,\ldots,92$, the right side is less than $42(96-m)$.

If at least 32 positions have the shared color, the triangle on 32 of them lies in one cell. By G.10 one more probe cannot guarantee at most 61 candidates. If at most 30 have that color, the triangle on 66 other positions is confined to four cells, yet $T(66)-1>4\cdot549$. Thus exactly 31 positions have the shared color. If both colors were shared, the two comparisons would induce the same three classes, one with at least 32 positions. Hence there is exactly one shared color.

{\bfseries\color{Deep}A bound of 59 or less is impossible.} On the remaining 65 positions, $T(65)-1=2,144>4\cdot9\cdot59$. This proves the lower bound of 60.

\disub{secG.13}{G.13 Keeping only bit 2 of the first probe}{G.13 Keeping only bit 2 of the first probe}

Suppose we keep only bit 2 of the first response and every branch contains at most 61 candidates after probe 3. Forms F and H have the same first record. Let $c_i$ be the color at position $i$ in probe 2. The 4 placed last in G.9 represents endpoint 4 in E. Its color is the color $c_4$ of start 4. By G.12, $c_4\ne c_5$ and the two pairs of starts have one shared color.

If the shared color is $c_4$, position 4 is among the 31 positions of that color. All 65 remaining positions lie in 6–100. The $T(65)$ lists in G with both endpoints among these 65 positions lie in the four cells outside the row and column of the shared color. The first five endpoints in F are $(100,t,5,5,t)$. If $c_4=c_2$, the 65 lists in F in which $t$ has a different color from the shared one enter those four cells. If $c_4=c_3$, both 3 and 4 close at 5 and $c_5\ne c_4$, so all 95 lists in F enter them regardless of $t$. The totals in the four cells are therefore 2,210 and 2,240, respectively. Even the smaller gives $T(65)+65=2{,}210>4\cdot549=2{,}196$.

Thus the shared color is $c_5$. This excludes position 4 from the 31 positions of the shared color. The lists in G and F chosen from these 31 positions give identical responses at 2–5, placing $T(31)+31=496+31=527$ lists in one cell.

Suppose a new coloring in the last probe splits these 527 lists into cells of size at most 61. Even G alone requires two colors in each pair of starts. If the two pairs share both colors, a triangle on 11 positions in G lies in one cell. Appendix G.14 treats the remaining cases.

\disub{secG.14}{G.14 A triangle on 31 positions together with F}{G.14 A triangle on 31 positions together with F}

If the pairs share just one color and it is the color at 5, the $h$ positions of that color send $T(h)+h$ lists to the corresponding diagonal cell. Thus $h\le9$. Its row and column together contain at most $T(31)-T(22)=243$ lists from G. Even including all of F, we have $243+31+4\cdot61<527$.

If the shared color is the color at 4, then $h\le10$. A list in F can use the row or column of this color only if $t$ has this color. The total is therefore at most $T(31)-T(21)+10+4\cdot61=519$. As in G.13, when only the color at 4 is shared, the responses at 3 and 4 in F are both 1. Both endpoints are 5, and the color at 5 differs from the colors at both 3 and 4.

If no color is shared, F also lies within the nine cells. Both responses at 3 and 4 in F are 1, and $t$ cannot have both distinct colors at 2 and 5. Thus F cannot enter the four cells for pairs from $L$ to $R$. G alone must supply at least $527-5\cdot61=222$ entries in these cells, so $l=r=15$ as in G.10. At the one remaining position we have $a+b\ge15$, but only $4\cdot61-2T(15)=4$ places are available. The sharp worst-case count is therefore 62.

\disub{secG.15}{G.15 Counting distinct records and individually identified candidates}{G.15 Counting distinct records and individually identified candidates}

With the full first record we can obtain at most 81 final records in H, 9 each in D and F and one each in A and B, for a total of 101. In the six branches of D and F that stopped early in Appendix G.6, set the first five positions of the third coloring to \texttt{00001}. Among the possible shared endpoints in each branch, give two positions colors 0 and 1, respectively, and the rest color 2. Positions 4 and 5 in D and positions 2 and 5 in F each distinguish three branches. Even if we kept only bits 2 and 3 in the first round, this coloring also distinguishes B from D in G.7, giving exactly the same 101 groups, down to their members, as the full response.

\begin{datatable}
\begin{longtable}{@{}>{\RaggedRight\arraybackslash}p{182.51pt}>{\RaggedLeft\arraybackslash}p{76.72pt}>{\RaggedLeft\arraybackslash}p{97.18pt}>{\RaggedLeft\arraybackslash}p{81.44pt}@{}}
\toprule
\rowcolor{Pale} {\sffamily\bfseries\color{Deep}Design} & {\sffamily\bfseries\color{Deep}Final records} & {\sffamily\bfseries\color{Deep}Singleton records} & {\sffamily\bfseries\color{Deep}Largest group} \\
\midrule\endhead
Split further after guaranteeing 60 & 101 & 14 & 60 \\
\addlinespace[1.5pt]
Example with more singletons & 100 & 85 & 3,652 \\
\bottomrule
\end{longtable}
\end{datatable}

The function \texttt{isolate85} in the verification file chooses colorings based on earlier responses and isolates 85 candidates individually. Whether more candidates can be isolated remains open.

\diheading{secH}{Appendix H When can we identify the crossing starts?}{Appendix H}{\textcolor{Teal}{Appendix H}\quad When can we identify the crossing starts?}

\disub{secH.1}{H.1 A cut between twelve positions and nine}{H.1 A cut between twelve positions and nine}

Each division sign already tells us where its divisor starts. For a cut at $L$, the probes must identify $D_L=\{i:i\le L<e_i\}$. We compare two strategies. One finds these crossing starts early and uses them to choose the next coloring. The other assigns the same follow-up probes to different lists of crossing starts.

{\bfseries\color{Deep}What the first probe reveals on the left.} For 21 inputs, take $L=12$. Using one color through position $L$ and another thereafter gives the crossing starts immediately, but every edge closing on the left returns 0. If all twelve positions on the left remain in one piece, some cases are then difficult to separate in two probes. Let us use two colors on the left in the first probe.

The following rule works for pure division at any cut $1\le L<n$. At each position from 2 through $L$ with an odd number of arrivals, set aside the edge opened at the preceding position. Write the remaining starts $i<L$ as $a_1<\cdots<a_h$ and put $a_0=0$. For $a_{k-1}<j\le a_k$, give position $j$ color 1 if $k$ is odd and color 2 if it is even. After $a_h$, alternate 1 and 2 through $L$, starting with 1, and use 0 throughout the right side.

\deqn{S_k=\sum_{u=1}^k(2b_{a_u}-1),\qquad r=S_h,\qquad
D_L=\{L\}\cup\{a_{\min\{k:S_k=d\}}:1\le d\le r\}.}

{\bfseries\color{Deep}Where the order of the responses matters.} An edge returns 0 if its start and endpoint have the same color and 1 otherwise. Since we set aside one edge at each position with odd arrival parity on the left, an even number of retained edges close at each position on that side. Pair the edges closing at the same position, starting with the most recently opened, and read the two responses in each pair in opening order. All intervening edges have already closed in pairs, so the two starts have ranks of opposite parity on the retained list. Their colors are 1 and 2 in some order. An endpoint on the left has one of these colors, giving 01 or 10. Either way the pair contributes $-1$ and $+1$ once each to the running sum. Every edge ending on the right contributes $+1$, so the final sum $r$ counts the crossing starts on the retained list. We add $L$ separately.

A pair closing at $x\le a_h$ always gives 01. Indeed, if $m$ retained starts precede $x$, the color at $x$ is that of $a_{m+1}$. The earlier start in the pair has rank of the same parity as $m+1$. Between that start and $x$ lie only its partner and pairs that have already closed. Thus the earlier start has the same color as $x$. {\bfseries\color{Deep}Only pairs closing after $a_h$ can give 10.} There the color changes at every position even though there are no more retained starts.

Any later crossing start on the retained list would lie at or before $a_h$, hence before the endpoint of such a pair. Its edge would intersect an edge of the pair. Thus 10 can occur only after all retained crossing starts. Before the first crossing start and between successive ones, the 0 of each pair on the left precedes the 1. The total contribution of these pairs to any partial sum is nonpositive and returns to zero just before the next crossing start, when all the pairs have closed. The first hits of heights $1,\ldots,r$ therefore identify the crossing starts in order. If $r=0$, the list consists of $L$ alone. The 01 rule in \inpaper{sec7.4}{§7.4} applies to pairs closing before $z$ in that section. In H.5–6 we vary the coloring on the left to allow 10 even before the next crossing start.

{\bfseries\color{Deep}The same crossing starts with different endpoints.} With six inputs, take $L=5$ and the endpoint list $(6,t,t,5,6)$. For both $t=4,5$, an odd number of edges arrive at 5. Setting aside $4\to5$ leaves starts 1, 2, 3. The colors in order are 1, 2, 1, 1, 2, 0.

\begin{datatable}
\begin{longtable}{@{}>{\RaggedLeft\arraybackslash}p{105.51pt}>{\Centering\arraybackslash}p{74.41pt}>{\Centering\arraybackslash}p{82.68pt}>{\Centering\arraybackslash}p{78.25pt}>{\Centering\arraybackslash}p{89.79pt}@{}}
\toprule
\rowcolor{Pale} {\sffamily\bfseries\color{Deep}Shared endpoint $t$} & {\sffamily\bfseries\color{Deep}Bits at 2, 3} & {\sffamily\bfseries\color{Deep}Retained bits} & {\sffamily\bfseries\color{Deep}Partial sums} & {\sffamily\bfseries\color{Deep}Crossing starts} \\
\midrule\endhead
4 & 10 & 110 & $1,2,1$ & $\{1,5\}$ \\
\addlinespace[1.5pt]
5 & 01 & 101 & $1,0,1$ & $\{1,5\}$ \\
\bottomrule
\end{longtable}
\end{datatable}

Both sums end at 1 and first reach 1 at position 1. Reading up to height 2 in the first row would wrongly include start 2, whose edge closes on the left. The order of the two responses distinguishes the two possible shared endpoints.

{\bfseries\color{Deep}Back to twelve positions.} Take $L=12$ and suppose we retain starts 1–6. If their endpoints are $(3,3,13,13,8,8)$, the response 011110 gives heights $-1,0,1,2,3,2$. The first hits of 1 and 2 occur at 3 and 4. Adding 12 gives $D_{12}=\{3,4,12\}$. The height briefly reaches 3 at position 5 because the edges from 5 and 6 both close at 8 and return 1 and 0, respectively.

Apply \inpaper{sec6.2}{§6.2} to the nine positions on the right. Assign the crossing starts alternating colors 0 and 1, from latest to earliest. Cut the left side just after each of these starts. Pieces of length 1 or 2 already have all endpoints determined. Each piece of length 3–11 fits within nine positions once we handle its first two positions. If all twelve positions remain in one piece, use the arrival parities at 2–11 together with the first response. The parity at 12 follows from the total of 11 internal arrivals. Just 128 pairs of follow-up colorings cover these 1,024 parity patterns.

For verification, collapse positions 13 onward to a single position. This gives 208,012 trees, including 58,786 with the left side intact. For each parity pattern, look up the two colorings and check whether their responses together with the first distinguish all different internal endpoint lists. Only the last position of each piece needs to match the color prescribed on the right, so the cyclic shifts of \inpaper{sec7.10}{§7.10} let us run each of the two follow-up probes simultaneously across the pieces. The W21 folder of the verification materials contains the input table and decoder.

{\bfseries\color{Deep}Six cases left by the table with a monochromatic left side.} Let $p_j$ denote the arrival parity and put $m=\sum_{j=2}^{11}2^{j-2}p_j$. When the first coloring is constant on the left, position 1 is a leaf if $p_2=1$, and position 2 is a leaf if $p_2=0,\ p_3=1$. Deleting the leaf and flipping its parent’s parity reduces the problem to 20 inputs. Of the remaining 256 values of $m$ with $p_2=p_3=0$, the table of two follow-up colorings covered 250. In 235 rows both colorings were chosen together. In 15 rows the later coloring depended on the response to the earlier one. Grouping the 29,138 trees by $m$ and the first follow-up response gave 6,462 groups. The final records were distinct within each group.

For $2\le i\le20$, call $i$ a transition position if $s_i\ne s_{i+1}$. Each transition at $i$ leaves start $i-1$ after we remove the forced unit edges and the final edge (\inpaper{sec4.2}{§4.2}). For four transitions, use the notation of Appendix B.1 and assign the four starts $a,b,c,h$ the addresses 000, 111, 000, 111, respectively. Give $X\cup Z$ and $Y$ addresses beginning with 0 and 1, respectively, allowing only the larger set to use addresses beginning with 2 as well. The sizes sum to $21-b\le19$, so the smaller set has size at most 9 and the larger at most 18. We can assign distinct addresses while keeping those of $c,h$. At each endpoint, pair the arriving edges starting with the most recently opened. Each such pair has start colors 0 and 1. In the first response, $2-b_a-b_c$ endpoints match start color 0 and $2-b_b-b_h$ match start color 1. We can therefore tell whether either endpoint lies in $Y$. If so, pair $(a,h),(b,c)$. Otherwise pair $(a,b),(c,h)$. In each round read the two addresses using the table in \inpaper{sec6.1}{§6.1}. When $a=1,b=2$, the shared endpoints can vary over $X\cup Z$ and $Y\cup\{21\}$, respectively. The sizes sum to 20, so one set has at least ten positions. These $\binom{17}{2}=136$ sign classes therefore require three rounds.

In the six remaining rows, if $p_{12}=0$, the sum of the arrival parities on the left is even, so the left side cannot remain intact. If $p_{12}=1$, we can also handle the cases with at most four transitions at positions 2–20. For the six values of $m$ in the order shown below, the transition counts at 2–11 are $8,6,6,4,4,2$. Thus 996 and 1008 each add one case with no further transitions, and 1020 adds $1+8+\binom82=37$ cases with at most two transitions in the last eight positions. Removing overlaps in this order gives \deqn{3\cdot2^{17}+250\cdot2^9+6\cdot2^8+(1+1+37)=522{,}791} solved cases. This leaves 1,497 of the $2^{19}=524{,}288$ sign classes. The table gives the colorings of the twelve positions on the left that separate the candidates in these classes in three rounds. The first round uses two colors on the left.

\begin{datatable}
\begin{longtable}{@{}>{\RaggedLeft\arraybackslash}p{45.03pt}>{\RaggedLeft\arraybackslash}p{109.70pt}>{\Centering\arraybackslash}p{91.97pt}>{\Centering\arraybackslash}p{91.97pt}>{\Centering\arraybackslash}p{91.97pt}@{}}
\toprule
\rowcolor{Pale} {\sffamily\bfseries\color{Deep}$m$} & {\sffamily\bfseries\color{Deep}Remaining classes} & {\sffamily\bfseries\color{Deep}Round 1} & {\sffamily\bfseries\color{Deep}Round 2} & {\sffamily\bfseries\color{Deep}Round 3} \\
\midrule\endhead
768 & 256 & 121212121212 & 110202001110 & 122112022211 \\
\addlinespace[1.5pt]
912 & 256 & 121211212121 & 101022201221 & 020101211212 \\
\addlinespace[1.5pt]
960 & 256 & 121212121212 & 001111000002 & 101002001122 \\
\addlinespace[1.5pt]
996 & 255 & 121121212121 & 010121212212 & 011210012002 \\
\addlinespace[1.5pt]
1008 & 255 & 121212121212 & 212111220200 & 211001010011 \\
\addlinespace[1.5pt]
1020 & 219 & 121212121212 & 011220221111 & 022222011200 \\
\bottomrule
\end{longtable}
\end{datatable}

For $m=1020$, a single color on the left gives the same response for all shared endpoints from 3 through 12. Alternating two colors as in the last row separates the five odd positions from the five even ones. The two remaining rounds then suffice in each branch. Grouping the trees with the right side collapsed by parity and first response gave 60,344 groups, each with a unique list of crossing starts. We checked 5,722,860 completions on the right separately. An exhaustive check of all 6,564,120,420 pure division trees likewise found no collisions within any sign class. Thus for every class on 21 inputs we can choose both remaining colorings together after the first response.

\disub{secH.2}{H.2 Two constructions with the same response 1011}{H.2 Two constructions with the same response 1011}

{\bfseries\color{Deep}The same colors for different lists.} Remove the edges determined by odd arrivals on the left, list the remaining starts in order, and append the cut position $L$. Delete pairs closing on the left in the order in which they close. Each deletion removes two adjacent entries, so the rank of any surviving start, counted from the end, changes only by an even number. Even before we know which starts cross the cut, we know which alternating color the right side will need for each start if it crosses.

With 23 inputs, cut after position 14. Vary only the endpoints of the edges from positions 1, 2, 12, 13 and put $e_i=i+1$ elsewhere. We give the responses at these four positions in that order.

\begin{datatable}
\begin{longtable}{@{}>{\Centering\arraybackslash}p{53.54pt}>{\Centering\arraybackslash}p{109.00pt}>{\Centering\arraybackslash}p{89.37pt}>{\Centering\arraybackslash}p{89.37pt}>{\Centering\arraybackslash}p{89.37pt}@{}}
\toprule
\rowcolor{Pale} {\sffamily\bfseries\color{Deep}Case} & {\sffamily\bfseries\color{Deep}Four endpoints} & {\sffamily\bfseries\color{Deep}Response 1} & {\sffamily\bfseries\color{Deep}Response 2} & {\sffamily\bfseries\color{Deep}Response 3} \\
\midrule\endhead
A & $(11,11,15,15)$ & 1011 & 0101 & 1001 \\
\addlinespace[1.5pt]
B & $(15,13,13,15)$ & 1011 & 0011 & 0011 \\
\bottomrule
\end{longtable}
\end{datatable}

In each round we used the same coloring for the two formulas. The coloring changed from round to round. Each row gives the colors of the first two positions, the twelve on the left and the nine on the right.

\begin{datatable}
\begin{longtable}{@{}>{\Centering\arraybackslash}p{85.91pt}>{\Centering\arraybackslash}p{101.75pt}>{\Centering\arraybackslash}p{136.55pt}>{\Centering\arraybackslash}p{113.62pt}@{}}
\toprule
\rowcolor{Pale} {\sffamily\bfseries\color{Deep}Round} & {\sffamily\bfseries\color{Deep}First two} & {\sffamily\bfseries\color{Deep}Left} & {\sffamily\bfseries\color{Deep}Right} \\
\midrule\endhead
1 & 01 & 000000001011 & 222222222 \\
\addlinespace[1.5pt]
2 & 01 & 001112220010 & 000111222 \\
\addlinespace[1.5pt]
3 & 01 & 120120121010 & 012012012 \\
\bottomrule
\end{longtable}
\end{datatable}

With 23 inputs, the second response distinguishes the two lists. In the next example we use 29 inputs and move the cut to just after position 20. Here the first two responses agree, and the third separates the lists.

Number the inputs from 1 to 29. Every operation is division, and the divisor of the division after position $i$ extends from $i+1$ through $e_i$. We have $e_i=i+1$ except at the five positions below.

\begin{datatable}
\begin{longtable}{@{}>{\Centering\arraybackslash}p{56.28pt}>{\RaggedLeft\arraybackslash}p{47.92pt}>{\RaggedLeft\arraybackslash}p{47.92pt}>{\RaggedLeft\arraybackslash}p{47.92pt}>{\RaggedLeft\arraybackslash}p{47.92pt}>{\RaggedLeft\arraybackslash}p{47.92pt}>{\Centering\arraybackslash}p{120.38pt}@{}}
\toprule
\rowcolor{Pale} {\sffamily\bfseries\color{Deep}Case} & {\sffamily\bfseries\color{Deep}$e_1$} & {\sffamily\bfseries\color{Deep}$e_2$} & {\sffamily\bfseries\color{Deep}$e_{12}$} & {\sffamily\bfseries\color{Deep}$e_{13}$} & {\sffamily\bfseries\color{Deep}$e_{20}$} & {\sffamily\bfseries\color{Deep}Crossing starts} \\
\midrule\endhead
A & 11 & 11 & 26 & 26 & 26 & 12, 13, 20 \\
\addlinespace[1.5pt]
B & 26 & 13 & 13 & 26 & 26 & 1, 13, 20 \\
\bottomrule
\end{longtable}
\end{datatable}

Each list is noncrossing, and the arrival counts differ by an even number at every position. Thus the two formulas have the same output exponents. As before, equal colors give 0 and different colors give 1. The three columns of colors correspond to the original positions 1–2, 3–20 and 21–29.

\begin{datatable}
\begin{longtable}{@{}>{\Centering\arraybackslash}p{68.48pt}>{\Centering\arraybackslash}p{84.55pt}>{\Centering\arraybackslash}p{153.67pt}>{\Centering\arraybackslash}p{131.14pt}@{}}
\toprule
\rowcolor{Pale} {\sffamily\bfseries\color{Deep}Probe} & {\sffamily\bfseries\color{Deep}First two} & {\sffamily\bfseries\color{Deep}Eighteen on the left} & {\sffamily\bfseries\color{Deep}Nine on the right} \\
\midrule\endhead
1 & 01 & 000000001011111111 & 222222222 \\
\addlinespace[1.5pt]
2 & 01 & 001112221010012220 & 000111222 \\
\addlinespace[1.5pt]
3 & 01 & 120120120011220120 & 012012012 \\
\bottomrule
\end{longtable}
\end{datatable}

\begin{datatable}
\begin{longtable}{@{}>{\Centering\arraybackslash}p{88.25pt}>{\Centering\arraybackslash}p{116.53pt}>{\Centering\arraybackslash}p{116.53pt}>{\Centering\arraybackslash}p{116.53pt}@{}}
\toprule
\rowcolor{Pale} {\sffamily\bfseries\color{Deep}Case} & {\sffamily\bfseries\color{Deep}Round 1} & {\sffamily\bfseries\color{Deep}Round 2} & {\sffamily\bfseries\color{Deep}Round 3} \\
\midrule\endhead
A & 1011 & 1010 & {\bfseries\color{Deep}0111} \\
\addlinespace[1.5pt]
B & 1011 & 1010 & {\bfseries\color{Deep}1011} \\
\bottomrule
\end{longtable}
\end{datatable}

The table shows only the responses at 1, 2, 12 and 13. The remaining 24 edges are identical in the two formulas. Even the full record through round 2 leaves the crossing starts undetermined. In round 3 the two possible endpoints of the edge from 2, namely 11 and 13, have colors 0 and 1, respectively. Start 2 has color 1, so the responses differ.

In order from latest to earliest, the crossing starts are $(20,13,12)$ and $(20,13,1)$. The {\bfseries\color{Deep}start-color addresses} in rounds 2 and 3 are $00,11,00$ for both lists. The actual shared endpoint 26 has address $12$, so combining the two responses at each start in this order gives $11,01,11$.

Both lists are still possible after the first two rounds. We could wait for the third response because both cases allowed the same colors for the external starts in the follow-up probes.

{\bfseries\color{Deep}Does rank parity suffice for all subsequent colorings?} Consider four formulas on 29 inputs. Every edge except those specified below closes at the next position.

\deqn{e_1=e_2=t\in\{3,5,7,9\},\qquad e_3=e_4=5,\quad e_5=e_6=7,\quad e_7=e_8=9,\quad e_9=21.}

Each formula is noncrossing, and all four have the same arrival parities. Cutting after 20 and removing the edges determined by odd arrivals leaves starts 1–9 and 20. Only the endpoint $t$ shared by the first two divisors varies. By \inpaper{sec6.1}{§6.1} their two bits admit at most three outcomes, so at least two of the four formulas give the same first response. If we color all initially retained starts by rank parity alone in both subsequent rounds, positions 3, 5, 7 and 9 keep receiving the same color as one another. Those two formulas then remain indistinguishable. The difficulty here comes from tying the colors of all candidates together before identifying the actual crossing starts.

{\bfseries\color{Deep}With a prescribed first coloring, even a weaker restriction can fail.} As in the next section, renumber the original positions 3–20 as 1–18 on the left and collapse the right side to position 19. List the endpoints for the two remaining external starts followed by the internal starts $1,2,11,12,14,15,17$. The first coloring assigns 01 to the external starts, 1 to positions $2,8,9,10,12,13,15,16,18$ on the left, 0 elsewhere on the left and 2 on the right. All seven assignments below give the first response 011010101.

\deqn{\begin{aligned}
&(t,t,8,8,13,13,16,16,19),\qquad t=1,11,14,17,\\
&(1,1,19,18,18,18,18,18,18),\\
&(11,11,10,10,19,18,18,18,18),\\
&(14,14,13,13,13,13,19,18,18).
\end{aligned}}

Thus in addition to start 18, which always crosses the cut, any of 1, 11, 14 and 17 can be a crossing start. Giving these four positions the same color in round 2 leaves all four candidates in the first line. The last probe alone cannot distinguish four possible shared endpoints. With this first coloring, even tying together only the starts that can actually cross is too restrictive.

\disub{secH.3}{H.3 A table for choosing the last two probes together on 29 inputs}{H.3 A table for choosing the last two probes together on 29 inputs}

The preceding examples used particular candidates to show when the crossing starts become known. We now give a construction for every class that chooses probes 2 and 3 together after the first response. The induction in \inpaper{sec7}{§7} is independent of this finite table.

Renumber the original positions 3–20 as 1–18 on the left and 21–29 as 19–27 on the right. If one edge arrives at the original position 2, the first edge closes there. If an odd number of the remaining edges from the first two positions arrive at position 1 on the left, close the most recent one there.

At each position close the arriving edges before opening the new edge. At $j=2,\ldots,18$ on the left, record $j-1\to j$ if the arrival count is odd. These edges are forced because the absence of crossings $i<k<e_i<e_k$ requires the most recently opened edges to close first. An even number of additional edges now close at each position on the left.

Let $h\le2$ be the number of external starts remaining from the first two positions and $I\subseteq\{1,\ldots,17\}$ the list of unresolved internal starts on the left. Start 18 always goes to the right. Starting with color $g(1)$, alternate 0 and 1 by switching colors immediately after each position in $I$. Interchange the colors if necessary so that at most nine positions have color 1. Give the most recent external start color $1-g(1)$ and alternate colors backward.

Let $z$ be the position of the tenth 0 in the base coloring $g$. If there is no tenth 0, put $z=19$. In the first probe keep the external colors just assigned and color the other positions by

\deqn{F(j)=\begin{cases}
g(j)&1\le j<z,\\
1&z\le j\le18,\\
2&19\le j\le27 .
\end{cases}}

This gives nine 0s and nine 1s on the left. Let $A$ consist of the external starts and the starts in $I$ preceding $z$, and let $B$ consist of the remaining starts in $I$. The start colors in $A$ alternate. If $z\le18$ and $A$ is nonempty, its last color is $1-g(z)=1$.

Use \inpaper{sec7.4}{§§7.4}–6 to cut the list into pieces at the crossing starts and record the pairs closing at endpoints of first color 0, together with all pairs nested inside them. When $z=19$, the 01 matching identifies every pair closing on the left. It then suffices to give the nine positions of each color distinct two-digit ternary addresses, ensuring that the two starts of each pair have different colors in each round. We now organize the remaining starts when $z\le18$.

Within a piece, list all positions of first color 1 in order as $Q_1,\ldots,Q_\ell$. Keep the positions of starts in recorded pairs, since they can be endpoints of other edges. If $\ell<9$, append empty positions. Every remaining edge closes at an actual $Q$ position, and each arrival count is even.

Among the remaining starts in $A$, move each internal start of color 0 back to just after the preceding surviving start of color 1. If no surviving internal start of color 1 precedes it, put it at the end of the external list. This gives the order for the table lookup. In the actual formula we color each start at its original position.

We must check that moving a start past an endpoint cannot create a crossing. Let $x$ be the preceding surviving start and $u$ the start to be moved. Had $x$ closed before $u$ opened, its endpoint would have had first color 1 in the region where the base coloring applies, and $x$ would have been the earlier start of a 01 pair. Its partner would have to be a surviving start of color 0 between the two. This contradicts their adjacency. Hence $x$ stays open throughout the move, and no older edge can close either. If there is no $x$, there is no earlier edge in the way.

After processing arrivals at $Q_i$, denote the newly opened starts as follows.

\begin{datatable}
\begin{longtable}{@{}>{\Centering\arraybackslash}p{104.02pt}>{\Centering\arraybackslash}p{348.22pt}@{}}
\toprule
\rowcolor{Pale} {\sffamily\bfseries\color{Deep}Symbol} & {\sffamily\bfseries\color{Deep}Starts opened between $Q_i$ and $Q_{i+1}$} \\
\midrule\endhead
D & $Q_i$ itself and the start of color 0 moved just after it \\
\addlinespace[1.5pt]
N & $Q_i$ alone \\
\addlinespace[1.5pt]
\_ & None \\
\bottomrule
\end{longtable}
\end{datatable}

Every surviving internal start of color 1 in $A$ except possibly the last is followed by a start of color 0. In a piece ending before $z$, even the last surviving start of color 1 may be followed by a 0, giving D. A final 1 with no accompanying 0 gives N, and the subsequent starts in $B$ give only Ns or gaps. Fill gaps before and between actual Ds with dummy Ds. In the table we may fill the gaps up to but excluding the last surviving internal start of color 1. Close both dummy edges at the next $Q$.

The external list has at most three starts, up to two original starts and possibly an initial 0 moved to the list. If there are zero or one, insert two more at the front and close both at $Q_9$. These enclose the existing edges. Since every arrival count is even, there are two external starts if the number of Ns is even and three if it is odd. If the initial run of Ds has length $d$, each remaining slot contains N or a gap, so the number of possible patterns is

\deqn{\sum_{d=0}^{8}2^{8-d}=511.}

Each row of the verification table \texttt{coverage29/fixed/table.txt} gives distinct addresses for the nine $Q$ positions and addresses for all starts, including the external ones. Read 0–8 as two-digit ternary numbers. An edge opened at an actual $Q_i$ has the address of that position. Push the external starts onto a stack first. At each $Q_i$, try closing every possible even number of edges, most recent first, then open the specified number. At $Q_9$ close all remaining edges. This procedure generates every noncrossing assignment with even arrival counts. Concatenating the two responses for each of the 194,467 assignments so generated gave no collisions within a pattern. Compute the responses of dummy edges directly from the two colors in the table.

The table may assign the same address to several actual starts of color 0 that we moved. Yet at most one of these starts can be a candidate endpoint for any one of the pairs recorded earlier. Indeed, between two such positions $u<v$ lies the surviving start $x$ of color 1 immediately preceding $v$. By the argument justifying the move, $x$ stays open until $v$ opens. Since its endpoint has color 1, the edge from $x$ must extend past $v$, whose color is 0. A pair that could reach $u$ would cross the edge from $x$ if it closed at $v$ instead.

Assign the remaining positions of color 0 distinct addresses avoiding those just used. This includes the cases where both digits must differ from the corresponding digits of the partner in a recorded pair. First exclude the address of the most recent external start and the second address of every actual D. Match each $Q_i$ at a dummy D or a gap to a distinct remaining address differing from its own in both digits. These are the only positions to check. A recorded internal start of color 1 no longer belongs to an actual D or N, and its endpoint comes later, ruling out $Q_9$. A matching existed in all $\sum_{d=0}^8 2^{8-d}2^d=2{,}304$ choices of actual Ds. In 1,424 cases the initially excluded addresses included repetitions. If the most recent external start is not a displaced internal start of color 0, we may reuse its address at the end. External starts have no restrictions on unused addresses. Match the color at the end of the piece as in \inpaper{sec7.10}{§7.10}. If the base coloring already has nine positions of each color, use the fixed addresses given earlier.

For the same 511 patterns we can also build a table that chooses the third coloring according to the second response. The property we need here is that a single set of addresses for each pattern works for every second response. This is the additional information the finite table provides even after Theorem 7.1.

\disub{secH.4}{H.4 A block of 27 positions with arbitrarily many external edges}{H.4 A block of 27 positions with arbitrarily many external edges}

Open one edge at each position except the last in a block of length 27. The number and order of edges opened before the block are also known, and all these edges close inside the block. Given the arrival parity at each position, we can use the same method for recovery in three rounds with no bound on the number of external edges.

Divide the block into 18 positions on the left and 9 on the right, and handle odd arrivals first. Color the external starts alternately from latest to earliest. If an external edge closes immediately at the first position, choose its start color to continue the alternation. The sum formula and the rule for identifying crossing starts in \inpaper{sec7.4}{§7.4} remain valid for any number of external edges. We must now handle an external list of arbitrary length where H.3 used two or three entries. The following finite check tests whether two candidates can give the same record, however long their external lists.

The table for unrestricted external lists gives addresses for two rounds for each of the $\sum_{d=0}^8 2^{8-d}=511$ patterns. Alternate two addresses on the external starts, most recent first. Choose two assignments giving the same internal response, allowing the same assignment twice. For each side keep track of the following information.

\begin{itemize}
\item The positions still available to external edges and the least possible next endpoint
\item The positions needing an odd number of additional arrivals to make the total even
\item Which external address comes next, common to both sides, and whether the assignments have already diverged\end{itemize}

Process the external edges one at a time, most recent first. Their endpoints cannot decrease or skip past a position still requiring an odd number of arrivals. Record the next state only if the two responses agree. A collision occurs if the two assignments differ and both have met all parity requirements. A state has the same possible continuations on every visit, so explore it only once.

We found no collision among 76,696 internal assignments, 118,792 pairs with equal internal responses and 1,134,524 reachable states summed over the pairs. Enumeration by successive choices of endpoints and enumeration by popping edges from the stack at each position gave identical counts. Thus the verification needs no cutoff on the length of the external list.

First assign addresses to the second starts of actual Ds and to any start of color 0 moved to the front. Between two positions $u<v$ with the same address lies the surviving start $x$ of color 1 immediately preceding $v$. The edge from $x$ stays open until after $v$ opens. An earlier pair that could close at $u$ would cross the edge from $x$ if it closed at $v$. Thus the two positions cannot both be candidate endpoints of that pair.

At the remaining positions of color 0, avoid the reserved addresses and make both digits differ from those of the partner in a recorded pair. We verified that an assignment exists in all 2,304 cases distinguishing actual from dummy Ds. For a recorded pair with an external start we can choose its color to differ from its partner’s. Each pair then reveals the color of its shared endpoint in every round. Apply the nine-position lemma on the right and shift all colors in each piece on the left by the same amount to match the color at its crossing start. Give external starts going directly to the right the colors prescribed on the right.

The 194,467 assignments in H.3 include a prescribed number of external starts. The 76,696 here count internal assignments, with all external extensions handled by reachable states. Thus the two counts refer to different objects. In this table, 1,426 of the 2,304 cases had repetitions among the reserved addresses.

In the first $q-3$ rounds, read the binary address of the 27-position block containing each endpoint. Cut as in \inpaper{sec6.3}{§6.3} and pad short pieces with known chains. The last three rounds then resolve all blocks at once. Hence this table alone gives $N(q,3)=2+27\cdot2^{q-3}$ for $q\ge3$. The induction in Theorem 7.2 covers this particular arrangement of rounds and dispenses with a finite table for the external list.

\disub{secH.5}{H.5 When do first hits identify the crossing starts?}{H.5 When do first hits identify the crossing starts?}

In the coloring of H.1, as long as another crossing start remains, pairs closing on the left always give 01. Let us relax this order condition. Even if the order changes to 10, a prior step down may keep the height from exceeding the height at the preceding crossing start when we read the 1. Can we still recover the list?

{\bfseries\color{Deep}A test for one endpoint list.} Set $L$ aside and read the responses at the retained starts $a_1,\ldots,a_h$ in opening order. The edges are noncrossing. Suppose each edge crossing the cut returns 1 and each pair closing at the same position on the left returns a 0 and a 1 in some order. Other responses may intervene between the two bits of a pair. Write $t_1<\cdots<t_r$ for the ranks of the actual crossing starts and put $t_0=0$. Starting at $S_0=0$, go up one step for 1 and down one step for 0.

{\bfseries\color{Deep}Proposition H.5.1.} The ranks of the first hits of heights $1,\ldots,S_h$ coincide with the ranks of the actual crossing starts if and only if \deqn{S_k\le j-1\qquad(t_{j-1}\le k<t_j,\quad 1\le j\le r)} holds. The criterion imposes no upper bound on the height after the last crossing start.

{\bfseries\color{Deep}Proof.} A crossing start between two starts whose edges close together on the left would force two intervals to cross. Thus the segments before the first crossing start, between consecutive crossing starts and after the last one consist entirely of complete pairs. The net change in height over each segment is zero. Hence $S_h=r$, $S_{t_j-1}=j-1$ and $S_{t_j}=j$.

If the inequality holds, the first hit of height $j$ occurs at $t_j$. Conversely, if the inequality fails, the walk must reach height $j$ before $t_j$ because it moves one step at a time. By the last crossing start, all required heights have already been reached. If $r=0$, there are no intervals to check and only $L$ enters the list. $\square$

The inequality uses $t_j$ to verify that the decoded list agrees with the actual one. In a probe we simply read the final sum and the first hits from the responses. Section 7.5 uses the same height comparison before the next crossing start, though the count of crossing starts in $A$ there includes the $k\bmod 2$ correction of \inpaper{sec7.4}{§7.4}.

{\bfseries\color{Deep}How high should we read?} Call $i$ a record if $S_i$ exceeds all earlier heights. Substituting $\eta_i=1-b_{a_i}$ in the formula of Suda [\inpaper{ref22}{22}, Remark 2.1] gives this condition in the form that the sum of increments over every interval ending at $i$ is positive. When every pair on the left gives 01, we can reverse the order and apply the matching of Ridout and Saint-Aubin [\inpaper{ref23}{23}, §2]. Reading backward, push each 1 onto a stack for matching with a 0 and pop the top 1 when a 0 arrives. The unmatched 1s mark the crossing starts. If 10 is also possible, the first record may precede the first actual crossing start. Conversely, new records after the last crossing start exceed the actual number of crossing starts, as in H.1. Proposition H.5.1 therefore compares only records up to the final sum.

{\bfseries\color{Deep}One coloring where the rule both succeeds and fails.} We now require alternating colors 1 and 2 only at the starts retained in H.1. Choose 1 or 2 at each other position on the left and use 0 everywhere on the right. With eight inputs take $L=7$ and use the colors 1, 2, 1, 1, 2, 1, 2, 0 in order. The three lists below have identical arrival parities. An odd number of edges arrive at 5, so setting aside $4\to5$ leaves starts 1, 2, 3, 5 and 6.

\begin{datatable}
\begin{longtable}{@{}>{\Centering\arraybackslash}p{109.71pt}>{\Centering\arraybackslash}p{95.01pt}>{\Centering\arraybackslash}p{96.75pt}>{\Centering\arraybackslash}p{136.37pt}@{}}
\toprule
\rowcolor{Pale} {\sffamily\bfseries\color{Deep}Endpoint list} & {\sffamily\bfseries\color{Deep}Retained bits} & {\sffamily\bfseries\color{Deep}Heights} & {\sffamily\bfseries\color{Deep}Actual crossing starts} \\
\midrule\endhead
$(6,4,4,5,6,8,8)$ & 01011 & $-1,0,-1,0,1$ & $\{6,7\}$ \\
\addlinespace[1.5pt]
$(8,4,4,5,8,8,8)$ & 11011 & $1,2,1,2,3$ & $\{1,5,6,7\}$ \\
\addlinespace[1.5pt]
$(8,8,6,5,6,8,8)$ & 11011 & $1,2,1,2,3$ & $\{1,2,6,7\}$ \\
\bottomrule
\end{longtable}
\end{datatable}

In the first row the 01 from starts 1 and 5 closing at 6 surrounds the 10 from starts 2 and 3 closing at 4. The height stays at or below 0 through the first four responses. In the second row the edges from 1 and 5 now go to the right, and the height reaches 2 at start 2 before start 5. In the third row the edge from 2 actually crosses the cut. The responses at 4 and 7, which we set aside, also agree in the last two rows. The full record of one round with this coloring cannot distinguish the two lists of crossing starts.

Even a correct list of crossing starts in the first row leaves open which starts closed together. In the first four bits 0101, matching each 1 to the nearest unmatched 0 would pair 1 with 2 and 3 with 5. The actual pairs in this row are 1 with 5 and 2 with 3. To identify the pairs as well, \inpaper{sec7.6}{§7.6} uses the fact that 0 comes first under the coloring of that section.

\disub{secH.6}{H.6 Testing a coloring on an entire class}{H.6 Testing a coloring on an entire class}

Consider all endpoint lists for pure division with the same arrival parities. As in the example in H.5, alternate the colors of the retained starts, give each remaining position on the left color 1 or 2 and use 0 throughout the right side. Fix a class, a cut and one such coloring. We do not yet know the actual endpoints.

Write $c_x$ for the color at position $x$ on the left. Put $x$ in $I_m$ if exactly $m$ retained starts precede it. Thus, with $a_{h+1}=L$, we have $I_m=(a_m,a_{m+1}]$. For $2\le m\le h$, form the set \deqn{P_m=\{\,( [c_{a_{m-1}}\ne c_x], [c_{a_m}\ne c_x] ) : x\in I_m\,\}.} Write the response pairs $(0,1)$ and $(1,0)$ as 01 and 10. At $x$, close the edges in pairs, most recent first. Since an even number of retained starts have already closed, every pair closing there has the same start colors in opening order as $a_{m-1},a_m$. Thus $P_m$ gives the possible response pairs on this interval. Also, if $m<h$, then $a_{m+1}$ lies in $I_m$ and has the same color as $a_{m-1}$, so $01\in P_m$.

{\bfseries\color{Deep}Theorem H.6.1.} For the coloring above, the following two tests hold.

\begin{enumerate}
\item First hits correctly identify the crossing starts throughout the class if and only if $10\notin P_m$ for every $m$ with $2\le m<h$.
\item The response in one round uniquely determines the crossing starts throughout the class if and only if no $2\le m<h$ satisfies both conditions \deqn{10\in P_m,\qquad 01\in P_{m+1}.}\end{enumerate}

{\bfseries\color{Deep}Proof.} If the first condition holds, then as long as another crossing start remains, all pairs closing on the left give 01. Since the 0 of each pair comes first, Proposition H.5.1 applies.

Conversely, suppose 10 is possible at $x\in I_m$ with $m<h$. At every position before $n$ with odd arrival parity, close the edge from the preceding position. Of the remaining edges, close only $u=a_{m-1},v=a_m$ at $x$ and send all others to $n$. Apart from the edges set aside, $u,v$ are the two most recent starts before $x$. Hence there are no crossings and the arrival parities are unchanged. The total number of edges determines the parity at the last position. All retained starts before $u$ cross the cut. The next crossing start is $w=a_{m+1}$, but the height first goes up a step at $u$. Thus the first-hit rule fails.

Now suppose 01 is also possible at $y\in I_{m+1}$. Modify the list just constructed. In place of closing $u,v$ at $x$, close $v,w$ at $y$ and send $u$ to $n$. By the same reasoning this list belongs to the same class.

\begin{datatable}
\begin{longtable}{@{}>{\Centering\arraybackslash}p{135.79pt}>{\Centering\arraybackslash}p{39.23pt}>{\Centering\arraybackslash}p{39.23pt}>{\Centering\arraybackslash}p{39.23pt}>{\Centering\arraybackslash}p{177.18pt}@{}}
\toprule
\rowcolor{Pale} {\sffamily\bfseries\color{Deep}Pair closing on the left} & {\sffamily\bfseries\color{Deep}$u$} & {\sffamily\bfseries\color{Deep}$v$} & {\sffamily\bfseries\color{Deep}$w$} & {\sffamily\bfseries\color{Deep}Crossing start among the three} \\
\midrule\endhead
$u,v$ give 10 at $x$ & 1 & 0 & 1 & $w$ \\
\addlinespace[1.5pt]
$v,w$ give 01 at $y$ & 1 & 0 & 1 & $u$ \\
\bottomrule
\end{longtable}
\end{datatable}

All other edges are unchanged. Though the crossing start switches between $u$ and $w$, the three bits remain 101. The response therefore cannot distinguish the two lists of crossing starts.

The dot in $101=10\cdot1=1\cdot01$ denotes concatenation of bit strings. Burderi and Restivo [\inpaper{ref24}{24}, p. 232] discuss how a word can admit two distinct factorizations into elements of $\{01,10,1\}$. Our construction realizes the two factorizations in two trees with the same arrival parities and the same coloring. We now show why testing adjacent intervals suffices even when another pair intervenes between the bits of a pair.

Finally, suppose the collision condition never holds. For $2\le m\le h-2$ we have $01\in P_{m+1}$, so $10\notin P_m$. The only case requiring a correction to the first-hit rule is therefore $10\in P_{h-1}$ and $P_h=\{10\}$. In this case, if the edge from the last start $a_h$ ends on the left, it is the later of the two most recent edges and returns 0. If it crosses to the right it returns 1. Thus $b_{a_h}$ tells us whether it crosses.

Consider a crossing start preceding $a_h$. Any pair on the left opened before this start must close by that position to avoid a crossing. The pair therefore closes at or before $a_{h-1}$. All pairs in this range give 01. Read the first hits of heights $1$ through $r-b_{a_h}$, and add $a_h$ if $b_{a_h}=1$. In either case add $L$ at the end. For $h\le2$, the range $2\le m<h$ is empty, so first hits suffice. $\square$

{\bfseries\color{Deep}Using the last response.} Take $n=6$, $L=5$, colors 1, 2, 2, 1, 1, 0 and endpoint list $(3,3,4,6,6)$. Retained starts 1, 2 and 4 give 101, so the heights are $1,0,1$ and the first-hit rule selects start 1. But $P_2=\{01,10\}$ and $P_3=\{10\}$, so the last retained bit 1 establishes that start 4 crosses the cut. Since $r=1$, no other retained start qualifies. The actual list is $\{4,5\}$.

Proposition H.5.1 describes how far the response order may vary for a single endpoint list. Theorem H.6.1 tests in advance whether a coloring works throughout the class even when the list is unknown. Computing the sets $P_m$ takes one color comparison per position on the left. Once we identify the crossing starts, further probes are still needed to distinguish any remaining alternatives for their endpoints on the right.

\disub{secH.7}{H.7 Does the response already in hand determine the list?}{H.7 Does the response already in hand determine the list?}

A collision in H.6 means that some response allows more than one list of crossing starts. How can we tell whether the particular response we have received determines the list?

We again consider pure division. Use the two passes over intervals in \inpaper{sec8.8}{§8.8} to collect the positions that actually occur as the endpoint of edge $i$ in some complete list consistent with the sign sequence and all responses so far. Denote this set by $U_i$. Provided at least one complete list agrees with the responses, the crossing starts are uniquely determined if and only if \deqn{\text{for every } i\le L,\qquad
\max U_i\le L\quad\text{or}\quad \min U_i>L.} In the first case, edge $i$ closes on the left in every list. In the second, it always crosses the cut. If neither holds, some endpoint of edge $i$ occurs on each side of the cut. Two lists realizing those endpoints disagree on whether edge $i$ crosses. This argument requires no freedom to combine endpoints of different edges independently.

We can also view $U_i$ as a set of possible parents. Reversing the order as in \inpaper{sec4.2}{§4.2} makes each edge in pure division a link from child to parent. Switch between two states, even and odd, on reading each child. At the end allow only the prescribed arrival parity at the parent. Remove edges inconsistent with the responses and assign positive weights to the remaining edges and allowed transitions. In the inside–outside calculation of Luque et al. [\inpaper{ref21}{21}, §4.1], the marginal probability of an edge is positive exactly when some complete tree uses it. Reading the surviving parents in the original numbering gives $U_i$. Section 8.8 obtains the same set by marking only whether each interval is feasible and whether it is reachable from the full interval.

In the eight-input example in H.5, keep the same sign sequence and compare all seven bits. Here $L=7$, and the table includes positions 4 and 7.

\begin{datatable}
\begin{longtable}{@{}>{\Centering\arraybackslash}p{97.67pt}>{\Centering\arraybackslash}p{43.32pt}>{\Centering\arraybackslash}p{59.03pt}>{\Centering\arraybackslash}p{43.32pt}>{\Centering\arraybackslash}p{40.80pt}>{\Centering\arraybackslash}p{43.32pt}>{\Centering\arraybackslash}p{40.80pt}>{\Centering\arraybackslash}p{40.80pt}@{}}
\toprule
\rowcolor{Pale} {\sffamily\bfseries\color{Deep}Full response} & {\sffamily\bfseries\color{Deep}$U_1$} & {\sffamily\bfseries\color{Deep}$U_2$} & {\sffamily\bfseries\color{Deep}$U_3$} & {\sffamily\bfseries\color{Deep}$U_4$} & {\sffamily\bfseries\color{Deep}$U_5$} & {\sffamily\bfseries\color{Deep}$U_6$} & {\sffamily\bfseries\color{Deep}$U_7$} \\
\midrule\endhead
0101111 & 3, 6 & 3, 4, 6 & 4, 6 & 5 & 6 & 8 & 8 \\
\addlinespace[1.5pt]
1101111 & 8 & 4, 8 & 4, 6 & 5 & 6, 8 & 8 & 8 \\
\bottomrule
\end{longtable}
\end{datatable}

In the first row three endpoint lists remain, but only starts 6 and 7 cross the cut. Pairing starts from latest to earliest gives one list with pairs 1 and 5, 2 and 3, and two lists with pairs 1 and 2, 3 and 5. In the latter two lists the pair from 1 and 2 closes at 3 and 6, respectively. In the two lists in the second row, starts 2 and 5 exchange roles as crossing starts. Both conclusions are available without knowing the actual endpoint list.

Thus before choosing a coloring we can use H.6 to test whether it identifies the crossing starts throughout the class. After receiving a response we can use \inpaper{sec8.8}{§8.8} to examine just the candidates consistent with that response. This second test also works for colorings without alternation.

\disub{secH.8}{H.8 How often does the last bit resolve the list?}{H.8 How often does the last bit resolve the list?}

In the six-input example in H.6, the last bit corrected an erroneous choice of crossing start by the first-hit rule. How common are such colorings as the number of inputs grows? H.7 considered one response already in hand. Here, before running the probe, we classify a coloring by its ability to identify the crossing starts for every endpoint list in the class.

In pure division, count one triple for each choice of an arrival parity class, a cut and a coloring as in H.6. Interchanging colors 1 and 2 throughout the left side preserves equality of colors for every pair of positions and hence every edge response. To count the two colorings just once, fix the color of $a_1$ at 1 if $h\ge1$ and that of position 1 at 1 if $h=0$. When $h=0$, only $L$ crosses from the left, so the list is the same for every coloring.

\begin{datatable}
\begin{longtable}{@{}>{\Centering\arraybackslash}p{57.31pt}>{\Centering\arraybackslash}p{394.93pt}@{}}
\toprule
\rowcolor{Pale} {\sffamily\bfseries\color{Deep}Symbol} & {\sffamily\bfseries\color{Deep}Triples counted at length $n$} \\
\midrule\endhead
$A_n$ & First hits identify the crossing starts for every list in the class. \\
\addlinespace[1.5pt]
$B_n$ & First hits fail for some list, but the last-bit correction of H.6 works for every list. \\
\addlinespace[1.5pt]
$C_n$ & Two lists in the class give the same full response with different crossing starts. \\
\bottomrule
\end{longtable}
\end{datatable}

{\bfseries\color{Deep}Proposition H.8.1.} Write $T_n=A_n+B_n+C_n$ and $A(z)=\sum_{n\ge2} A_n z^n$. Define $B(z)$ analogously. Then \deqn{\begin{aligned}
T_n&=2(3^{n-1}-2^{n-1})-(n-1)2^{n-2},\\
A(z)&=\frac{z^2}{(1-2z)^2}+\frac{2z^3}{(1-2z)^3}+\frac{2z^4(1-z)}{(1-2z)^5},\\
B(z)&=\frac{z^6}{(1-2z)^5(1-z)}.
\end{aligned}} Thus among triples for which we can identify the crossing starts throughout the class, the proportion $B_n/(A_n+B_n)$ requiring a correction to the first-hit rule tends to $1/3$. The proportion of all triples counted by $C_n$ tends to 1.

{\bfseries\color{Deep}Proof.} We can choose the arrival parity freely at each intermediate position $2,\ldots,n-1$. At every position designated odd, close the edge from the preceding position, and send all remaining edges to $n$. The total number of edges determines the parity at the last position. Thus fixing the cut $L$ and the retained starts $a_1,\ldots,a_h$ determines the parities from 2 through $L$. The $n-L-1$ remaining positions on the right give $2^{n-L-1}$ classes.

If at least one start is retained, the colors of all retained starts are fixed, leaving $2^{L-h}$ colorings. If $h=0$, the color of position 1 is fixed, leaving $2^{L-1}$ colorings. Thus \deqn{T_n=\sum_{L=1}^{n-1}2^{n-L-1}
\left(\sum_{h=0}^{L-1}\binom{L-1}{h}2^{L-h}-2^{L-1}\right)
=\sum_{L=1}^{n-1}2^{n-L-1}\left(2\cdot 3^{L-1}-2^{L-1}\right).} The sum from the first term in parentheses is $2(3^{n-1}-2^{n-1})$. The second term subtracts $2^{n-2}$ for each cut, giving the first formula.

{\bfseries\color{Deep}When first hits suffice.} For $h=0,1$ the first-hit rule works for every coloring. For $h\ge2$, count the positions to be colored in the gaps between and around retained starts. Put \deqn{g_0=a_1-1,\qquad g_i=a_{i+1}-a_i-1\quad(1\le i<h),\qquad g_h=L-a_h\ge1.} By Theorem H.6.1, no interval $I_m$ with $2\le m<h$ may give 10. This fixes the color of every position after $a_2$ through $a_h$, leaving all other unassigned positions free. Hence there are $2^{g_0+g_1+g_h}$ colorings.

{\bfseries\color{Deep}When the last bit is needed.} Together the two tests of Theorem H.6.1 require $h\ge3$, only 01 on $I_2,\ldots,I_{h-2}$ and only 10 on $I_h$. At least one position in $I_{h-1}$ must give 10. The last position $a_h$ gives 01, so among the $g_{h-1}$ positions preceding it we exclude the one assignment giving only 01. There are $2^{g_0+g_1}(2^{g_{h-1}}-1)$ colorings in this case.

{\bfseries\color{Deep}Summing over lengths.} Write $U=1/(1-2z)$ and $V=1/(1-z)$ for the generating functions of gaps with two choices of color per position and one choice per position, respectively. For the final gap, which has positive length, subtract the constant term 1. Each retained start contributes $z$, and the right side contributes $\sum_{d\ge1}2^{d-1}z^d=zU$ over all lengths and classes.

For $A$, sum the three cases $h=0$, $h=1$ and $h\ge2$ in order. For $B$, use $U-V$ for the gap $g_{h-1}$. In both cases each additional retained start fixes the coloring of one gap, giving the common ratio $zV$. Thus \deqn{\begin{aligned}
A(z)&=zU\left(zU+zU(U-1)+z^2U^2(U-1)\sum_{j\ge0}(zV)^j\right),\\
B(z)&=zU\cdot z^3 U^2(U-V)(V-1)\sum_{j\ge0}(zV)^j.
\end{aligned}} Substituting $\sum_{j\ge0}(zV)^j=(1-z)/(1-2z)$ gives the two generating functions in the proposition.

Multiplying each generating function by $(1-2z)^5$ and evaluating at $z=1/2$ gives $1/16$ and $1/32$, respectively. In the partial fraction expansions the remaining terms have denominator powers of at most 4 for $1-2z$ and at most 1 for $1-z$. Their contribution to the coefficient of $z^n$ is therefore $O(n^3 2^n)$, so \deqn{A_n\sim\frac{1}{16}\binom{n+4}{4}2^n,\qquad
B_n\sim\frac{1}{32}\binom{n+4}{4}2^n.} The ratio of the two coefficients approaches $2:1$, and $A_n+B_n$ divided by the leading term $2\cdot3^{n-1}$ of $T_n$ tends to zero. This proves both limits. $\square$

\begin{datatable}
\begin{longtable}{@{}>{\Centering\arraybackslash}p{75.84pt}>{\RaggedLeft\arraybackslash}p{80.71pt}>{\RaggedLeft\arraybackslash}p{128.71pt}>{\RaggedLeft\arraybackslash}p{82.88pt}>{\RaggedLeft\arraybackslash}p{62.50pt}@{}}
\toprule
\rowcolor{Pale} {\sffamily\bfseries\color{Deep}Inputs} & {\sffamily\bfseries\color{Deep}First hits $A$} & {\sffamily\bfseries\color{Deep}Last-bit correction $B$} & {\sffamily\bfseries\color{Deep}Collisions $C$} & {\sffamily\bfseries\color{Deep}Total} \\
\midrule\endhead
2–11 total & 131,583 & 7,408 & 24,844 & 163,835 \\
\addlinespace[1.5pt]
12 & 236,544 & 18,943 & 83,447 & 338,934 \\
\addlinespace[1.5pt]
2–12 total & 368,127 & 26,351 & 108,291 & 502,769 \\
\bottomrule
\end{longtable}
\end{datatable}

These counts give each triple of class, cut and coloring weight one regardless of the number of lists in the class. Even for a coloring counted by $C_n$, some responses may determine the crossing starts uniquely, as in the first row of H.7. Thus $C_n/T_n$ measures neither the frequency of responses causing collisions nor the probability that the probes chosen in \inpaper{sec7}{§7} fail to recover the endpoints.

\disub{secH.9}{H.9 Three responses for a shared endpoint and colorings requiring correction}{H.9 Three responses for a shared endpoint and colorings requiring correction}

In \inpaper{sec6.1}{§6.1}, moving the shared endpoint of two edges gave three responses. In H.8 the proportion requiring a correction to the first-hit rule among the cases with identifiable crossing starts tends to $1/3$. Do these calculations use the same three alternatives?

Keep the coloring 122110 and cut $L=5$ from H.6 and vary only $t$ in the endpoint list $(t,t,4,6,6)$. The other three bits are 111 in every row.

\begin{datatable}
\begin{longtable}{@{}>{\RaggedLeft\arraybackslash}p{103.23pt}>{\RaggedLeft\arraybackslash}p{87.29pt}>{\RaggedLeft\arraybackslash}p{72.54pt}>{\RaggedLeft\arraybackslash}p{79.87pt}>{\Centering\arraybackslash}p{87.71pt}@{}}
\toprule
\rowcolor{Pale} {\sffamily\bfseries\color{Deep}Shared endpoint $t$} & {\sffamily\bfseries\color{Deep}Endpoint color} & {\sffamily\bfseries\color{Deep}Bits at 1, 2} & {\sffamily\bfseries\color{Deep}Full response} & {\sffamily\bfseries\color{Deep}Crossing starts} \\
\midrule\endhead
3 & 2 & 10 & 10111 & 4, 5 \\
\addlinespace[1.5pt]
4 & 1 & 01 & 01111 & 4, 5 \\
\addlinespace[1.5pt]
6 & 0 & 11 & 11111 & 1, 2, 4, 5 \\
\bottomrule
\end{longtable}
\end{datatable}

The first two rows have different shared endpoints, both to the left of the cut. The three responses identify two lists of crossing starts. All three rows have the same class, cut and coloring, so together they count as one triple in H.8.

{\bfseries\color{Deep}Proposition H.9.1.} Every triple counted by $B_n$ admits three lists giving 10, 01 and 11 as we move the shared endpoint of two edges and keep all other endpoints fixed. The converse fails.

{\bfseries\color{Deep}Proof.} Write $u=a_{h-2}$, $v=a_{h-1}$ and $w=a_h$ for the last three retained starts. Then $c_u=c_w\ne c_v$. Since $10\in P_{h-1}$, there is a position $v<x<w$ with $c_x=c_v$. Placing the shared endpoint of $u,v$ at $x,w,n$ in turn gives the three responses in the table.

At every position of odd arrival parity before $n$, close the edge from the preceding position. Send all remaining edges except those from $u,v$ to $n$. Since no retained start lies between $v$ and $w$, none of the three choices creates a crossing. Moving the two edges together preserves arrival parities, and the other responses remain unchanged.

Conversely, the family in \inpaper{sec6.1}{§6.1} has at most two retained starts for any cut. For example, with $n=5$, $L=4$ and colors 12120, the list $(t,t,4,5)$ gives 01, 10 and 11 for $t=3,4,5$, respectively. First hits always suffice in this class. $\square$

At the bound $n=2+3^q$ of Theorem 7.1, suppose $q\ge1$. The $3^q$ candidate shared endpoints of \inpaper{sec6.1}{§6.1} must split into groups of exactly $3^{q-1}$ in the first round. A larger branch could not be resolved in the remaining $q-1$ rounds. Here we count candidate endpoints within a single class. For the proportion in H.8 we count triples of a class, a cut and a coloring. We next match each triple requiring correction with two triples for which first hits suffice.

\disub{secH.10}{H.10 Two first-hit cases for each case requiring correction}{H.10 Two first-hit cases for each case requiring correction}

From now on we write $A,B,C$ for the three categories in H.8 and reserve the subscript $n$ for their counts. In the six-input example, position 3 was the first endpoint at which starts 1 and 2 could give 10. What happens if we move the last retained start from 4 to 3 and interchange the two colors?

\begin{datatable}
\begin{longtable}{@{}>{\Centering\arraybackslash}p{70.24pt}>{\Centering\arraybackslash}p{105.52pt}>{\RaggedLeft\arraybackslash}p{38.88pt}>{\RaggedLeft\arraybackslash}p{38.88pt}>{\RaggedLeft\arraybackslash}p{38.88pt}>{\RaggedLeft\arraybackslash}p{38.88pt}>{\RaggedLeft\arraybackslash}p{38.88pt}>{\RaggedLeft\arraybackslash}p{38.88pt}@{}}
\toprule
\rowcolor{Pale} {\sffamily\bfseries\color{Deep}Category} & {\sffamily\bfseries\color{Deep}Retained starts} & {\sffamily\bfseries\color{Deep}1} & {\sffamily\bfseries\color{Deep}2} & {\sffamily\bfseries\color{Deep}3} & {\sffamily\bfseries\color{Deep}4} & {\sffamily\bfseries\color{Deep}5} & {\sffamily\bfseries\color{Deep}6} \\
\midrule\endhead
$B$ & 1, 2, 4 & 1 & 2 & {\bfseries\color{Deep}2} & {\bfseries\color{Deep}1} & 1 & 0 \\
\addlinespace[1.5pt]
$A$ & 1, 2, 3 & 1 & 2 & {\bfseries\color{Deep}1} & {\bfseries\color{Deep}2} & 1 & 0 \\
\addlinespace[1.5pt]
$A$ & 1, 2, 3 & 1 & 2 & {\bfseries\color{Deep}1} & {\bfseries\color{Deep}2} & 2 & 0 \\
\bottomrule
\end{longtable}
\end{datatable}

Now the only possible endpoint of the pair from 1 and 2 at or before the next retained start is 3. It gives 01. The color of position 5 plays no role in this comparison, so first hits suffice for either choice.

{\bfseries\color{Deep}Theorem H.10.1.} Each triple in $B$ corresponds to two triples in $A$, either of which determines the original triple in $B$. This correspondence preserves $n,L,h$ and the arrival parities to the right of the cut. Exactly two kinds of triples in $A$ lie outside the correspondence.

\begin{itemize}
\item There are at most two retained starts.
\item There are at least three, and after the last retained start $x$ there is no position $x<i<L$ with $c_i\ne c_x$.\end{itemize}

{\bfseries\color{Deep}Proof.} With $u,v,w$ as in H.9, choose $x$ to be the {\bfseries\color{Deep}first} position in $(v,w)$ with $c_x=c_v$. Thus every position in $(v,x)$ has color $c_w$. Also, $P_h=\{10\}$, so every position in $(w,L]$ has color $c_w$ as well.

Move the last retained start from $w$ to $x$ and interchange the colors at the two positions. The new start colors alternate. Every position in $(v,x]$ now has color $c_u$, so only 01 is possible on this interval. The preceding intervals are unchanged. Giving $L$ color 1 or 2 yields two triples in $A$ by Theorem H.6.1.

Moving the start changes the arrival parity at $x+1$ from odd to even and at $w+1$ from even to odd. Both positions are at or before $L$. All other parities remain unchanged, and the construction in H.8 realizes the new class.

{\bfseries\color{Deep}The inverse.} For a triple in $A$ with $h\ge3$, look beyond the last retained start $x$ and choose $w$ as the {\bfseries\color{Deep}rightmost} position $i<L$ with color different from $c_x$. Move the start from $x$ back to $w$, interchange the colors at those two positions and give $L$ the restored color of $w$. Since $(v,x]$ was monochromatic in $A$, position $x$ is now the first in $(v,w)$ to give 10. Since we chose the rightmost such $w$, only 10 occurs on $(w,L]$. This recovers the triple in $B$. The inverse excludes precisely the two cases in the statement. $\square$

Let $R_n$ count these two cases together. Then $A_n=2B_n+R_n$. To count the unmatched triples, temporarily omit the color at $L$ and record where a different color occurs after the last retained start.

\disub{secH.11}{H.11 From colorings to arrays with four stars}{H.11 From colorings to arrays with four stars}

Put $N=n-1$. Fill each cell of an array of length $N$ with one of $0,1,\star$. Once we omit the color at $L$, the triples in $A$ with $h\ge3$ correspond bijectively to all arrays with four stars. The arrays corresponding to $B$ have at least one 1 after the fourth star. This is the condition defining the arrays $\mathcal B^+_{N,4}$ of Shattuck and Waldhauser [\inpaper{ref25}{25}, Propositions 2.2–2.3], with four black cells and decorated cells. Read black cells as stars and decorated cells as 1s.

{\bfseries\color{Deep}Encoding a coloring.} Let $s,t$ be the first two retained starts and $x$ the last. Fill the first $x$ cells of the array in the original order of the positions. Next write the arrival parities on the right. This leaves only the results of color comparisons after the fourth star.

\begin{datatable}
\begin{longtable}{@{}>{\Centering\arraybackslash}p{20.66pt}>{\Centering\arraybackslash}p{87.07pt}>{\Centering\arraybackslash}p{337.31pt}@{}}
\toprule
\rowcolor{Pale} {\sffamily\bfseries\color{Deep}Step} & {\sffamily\bfseries\color{Deep}Positions} & {\sffamily\bfseries\color{Deep}Entries} \\
\midrule\endhead
1 & 1 through $t$ & Put stars at $s,t$. Elsewhere write 0 for color 1 and 1 for color 2. \\
\addlinespace[1.5pt]
2 & After $t$ through $x$ & Put a star at $x$. Before it write 1 for a retained start and 0 otherwise. \\
\addlinespace[1.5pt]
3 & $L+1$ through $n-1$ & Write 0 for an even arrival count and 1 for an odd count. Append the fourth star. \\
\addlinespace[1.5pt]
4 & $x+1$ through $L-1$ & Write 0 for the same color as $x$ and 1 for a different color. \\
\bottomrule
\end{longtable}
\end{datatable}

If $d$ cells follow the fourth star, then $L=x+d+1$. The $N-x-d-1$ cells between the third and fourth stars give the arrival parities on the right. The first three stars and the 1s between the second and third mark the retained starts. After $t$ through $x$, only 01 may occur, so each unmarked position must have the color of the next retained start. Thus every four-star array uniquely determines the original data except for the color at $L$.

For a triple in $B$, the two triples in $A$ from H.10 give the same array. The rightmost 1 after the fourth star corresponds to the original $w$, so we can also recover the triple in $B$. For example, all three rows of the table in H.10 give $\star\star\star\star1$. The 1 marks position 4 and $L=3+1+1=5$.

{\bfseries\color{Deep}Leaving only 0s after the last star.} For $j\ge1$, let $W_j$ count arrays with $j$ stars and $D_j$ count those with no 1 after the last star. Here and in H.12 the symbol $D_j$ denotes this array count. Both counts vanish for $j>N$. If any 1 follows the last star, change the rightmost 1 to a star. The inverse changes the last star to a 1. Thus \deqn{W_j=2^{N-j}\binom Nj=D_j+D_{j+1},\qquad
 D_j=\sum_{i=j}^N 2^{i-j}\binom{i-1}{j-1}
     =\sum_{i=j}^N\binom Ni\binom{i-1}{j-1}.} In the first sum, $i$ is the position of the last star. In the second, choose $i$ nonzero cells and make the last of them a star. In particular, $B_n=D_5$. The step of changing a 1 after four stars into a fifth star also appears in Green and Harper [\inpaper{ref26}{26}, §4, rules (1)–(2)]. Here the preceding four steps encode the arrival parities of the divisors and the coloring in the array.

{\bfseries\color{Deep}Set partitions from the same arrays.} Prepend a new cell to an array counted by $D_j$. Put this cell and all cells containing 0 in the first block. Fill the remaining blocks from left to right, closing a block at each star. Number the blocks in order of first appearance. Once we delete the first block, the labels are weakly increasing. Hence no four positions have labels $a,b,c,b$ with $a<b<c$. Conversely, if a smaller label recurs after a larger one outside the first block, the initial 1 and the first occurrence of the smaller label complete the forbidden pattern. Remove the new first cell and put 0 in the other cells of the first block. In every subsequent block put a star in its last cell and 1 in its other cells to recover the original array.

Thus $D_j$ counts partitions of $n$ elements into $j+1$ blocks avoiding 1232 in Crane [\inpaper{ref27}{27}, Theorem 3.4, equation (1), and Table 4]. In particular, $B_n$ gives the column for six blocks. In the example of H.10, turning $\star\star\star\star1$ into five stars gives block labels 123456.

{\bfseries\color{Deep}Other occurrences of the sum.} Consider the space of points in $\mathbb R^N$ with no five coordinates equal. By the formula of Björner and Welker [\inpaper{ref28}{28}, Theorem 1.1] as given by Baryshnikov et al. [\inpaper{ref29}{29}, Theorem 2.1], for $N\ge5$ the third Betti number of this space is the second sum above with $j=5$. Green’s $T(N,N-5)$ [\inpaper{ref30}{30}, Theorem 4.1.5] is the same number. The comparison with the topological space uses equality of sums. For set partitions we also gave an inverse recovering the record of each coloring.

\disub{secH.12}{H.12 Unmatched triples and the proportion requiring correction}{H.12 Unmatched triples and the proportion requiring correction}

The preceding section identified $B_n$ with one column of a table. Computing $A_n,C_n$ from the same table will also tell us how many triples remain unmatched after assigning two to each triple requiring correction.

{\bfseries\color{Deep}Proposition H.12.1.} Put $N=n-1$ and group the arrays of H.11 into columns by the number of stars. Then \deqn{\begin{aligned}
 A_n&=D_1+3D_2+4D_3+4D_4+2D_5,\\
 B_n&=D_5,\\
 C_n&=D_5+4\sum_{j=6}^{N}D_j.
\end{aligned}} Hence $R_n=D_1+3D_2+4D_3+4D_4$.

{\bfseries\color{Deep}Proof.} If $h=0$, a cut and the remaining $N-1$ bits specify a triple. For $h=1,2$, choose $h+1$ positions for the retained starts and the cut, then choose the remaining $N-h-1$ bits and the color at $L$. All these triples belong to $A$. For $h\ge3$ use the four-star array of H.11 and the color at $L$ to represent a triple in $A$. Thus \deqn{A_n=W_1+2W_2+2W_3+2W_4,\qquad
 T_n=W_1+2\sum_{j=2}^N W_j.} The second formula allows arbitrary $h$. Choose the $h$ retained starts and the cut, then record the free colors on the left and the parities on the right. Substitute $W_j=D_j+D_{j+1}$ in both formulas and subtract $A_n+B_n$ from the total to obtain the result. $\square$

For example, when $n=6$ we have $(D_1,\ldots,D_5)=(31,49,31,9,1)$. Since $A_6=340$ and $B_6=C_6=1$, removing the two matched triples leaves $R_6=338$. In the sequence tables [\inpaper{ref31}{31}], $D_j$ appears in row $N$, column $j$ of A112857, and $W_j$ in A038207, the coefficient table of $(2+x)^N$. For $n\ge6$, $B_n$ is the term of index $n-6$ in A211386.

{\bfseries\color{Deep}Corollary H.12.2.} The proportion $p_n=B_n/(A_n+B_n)$ is less than $1/3$ at every finite length and increases strictly for $n\ge5$. More precisely, \deqn{R_n=2^{n-2}\left(\binom{n-1}{3}+3n-7\right)+2,\qquad
 p_n=\frac13-\frac{32}{9n}+O(n^{-2})} with the second estimate taken as the length tends to infinity.

{\bfseries\color{Deep}Proof.} We have $D_1=2^N-1$ and $D_{j+1}=W_j-D_j$. Substituting in $R_n$ gives $R_n=3W_1+4W_3-2D_1$, which is the first formula above. Since $D_1>0$, we have $R_n>0$ and $3B_n<A_n+B_n$.

The sum in H.11 by position of the last star gives the order of growth of the coefficients. For fixed $j$, \deqn{\sum_{N\ge j}D_j z^N=\frac{z^j}{(1-z)(1-2z)^j},\qquad
 D_j=2^{N-j+1}\frac{N^{j-1}}{(j-1)!}\bigl(1+O(N^{-1})\bigr).} Setting $j=5$ in this generating function and multiplying by $z$ gives $B(z)$ in H.8. In the table of Albert et al. [\inpaper{ref32}{32}, p. 29] the last column in each of the rows $bab\cdots dc$ and $aba\cdots cd$ also gives $zB(z)$. Thus the coefficient of degree $n+1$ in that table is $B_n$.

As in H.8, the leading term at $z=1/2$ gives the coefficient in the asymptotic formula. The fifth column gives $B_n$, and the fourth dominates $R_n$. Thus \deqn{\frac{R_n}{B_n}=\frac{4D_4}{D_5}+O(N^{-2})=\frac{32}{N}+O(N^{-2}).} For $n\ge6$ we have $p_n=1/(3+R_n/B_n)$, giving the second formula.

{\bfseries\color{Deep}Comparison at successive lengths.} For $n\ge5$, put $K_n=W_4$ and $F_n=W_1+2W_2+2W_3$, so that $A_n=2K_n+F_n$. Summing $D_5$ by position of the last star gives $B_{n+1}-B_n=K_n$. This increment is the term of index $n-1$ in A003472 of [\inpaper{ref31}{31}]. Since $B_5=0$, \deqn{\frac{B_n}{K_n}=\sum_{s=1}^{n-5}2^{-s}
 \frac{\binom{n-s-1}{4}}{\binom{n-1}{4}},\qquad
 \frac{F_n}{K_n}=\frac{96n}{(n-2)(n-3)(n-4)}+\frac{16}{n-4}.} The ratio of binomial coefficients in the first formula is the product of $1-s/(n-j)$ for $j=1,2,3,4$. Adding one input increases each factor and adds a positive term to the sum. In the second formula, $n/(n-2)$ and the remaining reciprocal factors all decrease. Thus $B_n/A_n$ increases strictly, and so does $p_n$. $\square$

\begin{datatable}
\begin{longtable}{@{}>{\Centering\arraybackslash}p{119.29pt}>{\RaggedLeft\arraybackslash}p{45.61pt}>{\RaggedLeft\arraybackslash}p{45.61pt}>{\RaggedLeft\arraybackslash}p{51.43pt}>{\RaggedLeft\arraybackslash}p{51.43pt}>{\RaggedLeft\arraybackslash}p{51.43pt}>{\RaggedLeft\arraybackslash}p{51.43pt}@{}}
\toprule
\rowcolor{Pale} {\sffamily\bfseries\color{Deep}Inputs} & {\sffamily\bfseries\color{Deep}6} & {\sffamily\bfseries\color{Deep}12} & {\sffamily\bfseries\color{Deep}14} & {\sffamily\bfseries\color{Deep}29} & {\sffamily\bfseries\color{Deep}100} & {\sffamily\bfseries\color{Deep}1,000} \\
\midrule\endhead
Requiring correction & 0.29\% & 7.41\% & 10.00\% & 20.99\% & 29.74\% & 32.98\% \\
\bottomrule
\end{longtable}
\end{datatable}

{\bfseries\color{Deep}What if we fix one class and one cut?} For $h\ge3$, fix the gaps $g_{h-1}=u$ and $g_h=v$ of H.8. After removing the common factor $2^{g_0+g_1}$, the counts for $A$ and $B$ are $2^v$ and $2^u-1$, respectively. When $u=0$, no correction is needed. Across a family of examples with $v=1$ and increasing $u$, the proportion requiring correction approaches 1. Moving a start in H.10 changes the class. At each length we pool the triples for which the crossing starts are identifiable throughout the class, across all classes and cuts. The fraction $B_n/(A_n+B_n)$ of those triples requiring correction tends to $1/3$.

\disub{secH.13}{H.13 Which entry of an ascent sequence records the cut?}{H.13 Which entry of an ascent sequence records the cut?}

The matching in H.10 changes the class but preserves the cut. Can we count $T_n$, the total for all three categories, in another way that still lets us read off the cut?

An {\bfseries\color{Deep}ascent sequence} starts at $x_0=0$. If there have been $a$ increases between consecutive entries so far, the next entry is chosen from $0,\ldots,a+1$ [\inpaper{ref33}{33}, §2]. Bousquet-Mélou et al. [\inpaper{ref33}{33}, §6.1, proof of Lemma 14] counted choices of the next entry by the number of ascents so far and the last entry. We say that an ascent occurs at $i$ if $x_{i-1}<x_i$ and a nonascent if $x_{i-1}\ge x_i$. In the correspondence of Dukes and Parviainen [\inpaper{ref34}{34}, Theorem 7(iii)], the number of ascents plus one is the dimension of the associated upper triangular matrix. For sequences with two nonascents, we also record the entry $x_k$ at which the second nonascent occurs.

{\bfseries\color{Deep}Theorem H.13.1.} Let $n\ge2$. As in H.8, count each triple of an arrival parity class, a cut $L$ and a coloring once. These triples correspond bijectively to ascent sequences of length $n+1$ with two nonascents. If the second nonascent occurs at $k$, then \deqn{x_k=n-1-L,\qquad x_{k-1}=x_k\ \Longleftrightarrow\ h=0.} Thus, for $0\le j\le n-2$, the number of sequences with $x_k=j$ at the second nonascent is \deqn{2^j\bigl(2\cdot3^{n-2-j}-2^{n-2-j}\bigr).}

{\bfseries\color{Deep}Two strings from the left side.} Put $j=n-1-L$. The parities to the right of $L$, excluding position $n$, take $j$ bits. If there are retained starts, assign color 1 to the first retained start as in H.8. Otherwise, for this construction only, interchange the two colors if needed to make $c_L=1$.

Use the $L-1$ positions before $L$ to construct $Y,Z$ as follows. Write one bit in $Y$ for each position. Write a bit in $Z$ only when writing a 1 in $Y$, then append $[c_L=1]$.

\begin{datatable}
\begin{longtable}{@{}>{\Centering\arraybackslash}p{215.78pt}>{\RaggedLeft\arraybackslash}p{114.93pt}>{\Centering\arraybackslash}p{114.33pt}@{}}
\toprule
\rowcolor{Pale} {\sffamily\bfseries\color{Deep}Position} & {\sffamily\bfseries\color{Deep}Bit in $Y$} & {\sffamily\bfseries\color{Deep}Bit in $Z$} \\
\midrule\endhead
Retained start & 1 & 1 \\
\addlinespace[1.5pt]
Other position, color 2 & 1 & 0 \\
\addlinespace[1.5pt]
Other position, color 1 & 0 & Omit \\
\bottomrule
\end{longtable}
\end{datatable}

If $Y$ contains $c$ ones, $Z$ has $c+1$ bits. There must be a 1 in $Z$, either at a retained start or, if none exists, at the end. Let $b$ count the 0s before the first 1, so $0\le b\le c$. Form $U$ by appending the $c-b$ bits after the first 1 in $Z$ to the $j$ parity bits on the right. Here $q$ denotes the number of ascents in a prefix. Put \deqn{q=j+c,\qquad m=q-b,\qquad k=q+2.} Then $U$ has length $m$ and $j\le m\le q$.

{\bfseries\color{Deep}Locating the two nonascents.} Label $U$ from left to right by $m-1,\ldots,0$, and let $S$ be the set of labels on 1s. Label $Y$ from left to right by $j+1,\ldots,n-2$, and let $V$ be the set of labels on 0s. Write $\ell=|S|$ and use an upward arrow to list a set in increasing order. The desired sequence is \deqn{\boxed{0,1,\ldots,q-\ell,\quad S^\uparrow,\quad m,\quad j,\quad V^\uparrow}} with empty sets omitted.

For example, the first row of H.10 gives $Y=1111$, $Z=11011$ and no parity bits on the right. Thus $j=b=0$, $c=q=m=4$ and $U=1011$. Since $S=\{0,1,3\}$ and $V$ is empty, the sequence is \deqn{0,1,\ \mathbf{0},1,3,4,\ \mathbf{0}.} The second nonascent occurs at the final entry $x_6=0$, giving $L=6-1-0=5$. The preceding entry is 4, so there is at least one retained start.

For an example with parity bits on the right, take $n=6$, $L=3$ and no retained starts. Use colors 121 on the left and parities 10 on the right. From $Y=01$ and $Z=01$ we get $j=2$, $q=3$, $m=2$ and $U=10$. Thus $S=\{1\}$ and $V=\{3\}$, giving the sequence $0,1,2,1,2,2,3$. The second nonascent is the step from $x_4=2$ to $x_5=2$.

{\bfseries\color{Deep}Proof.} The first $q-\ell$ steps each rise by one. If $S$ is empty, $m\le q$ gives the first nonascent at $m$. Otherwise $\min S\le m-\ell\le q-\ell$, so the first entry of $S$ gives the first nonascent. The sequence then increases strictly through $m$. In the segment $S^\uparrow,m$, each entry must leave room for all remaining entries to be larger. Hence its $r$th entry is at most $m-\ell+r-1$. Each entry appended after the first nonascent in this segment is therefore at most one plus the number of ascents so far.

Through $m$ we have written $q+2$ entries with $q$ ascents. Since $j\le m$, the second nonascent occurs at $k$. There are $L-1-c=n-k$ elements in $V$. We listed the numbers $j+1,\ldots,n-2$ after omitting $c$ of them, so the $r$th entry of $V$ is at most $j+c+r=q+r$. Immediately before that entry there have been $q+r-1$ ascents. Thus every entry is allowed, and the total length is $n+1$.

{\bfseries\color{Deep}Inverse construction.} Read $k$ and $j=x_k$ at the second nonascent. Then $L=n-1-j$, $q=k-2$ and $m=x_{k-1}$. If the first nonascent occurs at $f$, take $S$ to be the set of entries $x_f,\ldots,x_{k-2}$ and $V$ the set of entries $x_{k+1},\ldots,x_n$. Consecutive nonascents give $f=k-1$ and empty $S$. A second nonascent at the end gives $k=n$ and empty $V$. Until the first nonascent every step rises by one, so $x_{f-1}=f-1=q-\ell$.

Each entry of an ascent sequence is at most the number of ascents up to and including that entry. For an ascent this follows from the definition, and for a nonascent from the inequality at the preceding entry. Thus $j\le m\le q$, and the last entry is at most $n-2$. The set $S$ is a subset of the integers from 0 to $m-1$, so it determines the string $U$ of length $m$. For each $v\in V$ put a 0 in position $(v-j)$ of $Y$, and fill the other positions with 1s. This gives $L-1-(n-k)=q-j=c$ ones. The first $j$ bits of $U$ are the parities on the right. Prefix the remaining bits with $q-m$ zeros followed by one 1 to recover $Z$. Read the table backward to recover the retained positions and the freely chosen colors, then color the retained positions alternately starting with 1. If no starts were retained, finally restore the normalization giving position 1 color 1.

We have $m=j$ if and only if $b=c$. Exactly then the first 1 of $Z$ occurs at the end, which is equivalent to $h=0$. The count for fixed $j$ follows by substituting $L=n-1-j$ in the sum by cuts in H.8. $\square$

{\bfseries\color{Deep}Counting again by the two values at the second nonascent.} Fix $j$ and let $k=q+2$. The value $m$ immediately preceding $j$ ranges from $j$ through $q$, with $2^m$ choices of $S$ for each value. For the remaining entries choose $n-k$ numbers from $j+1$ through $n-2$ and list them in increasing order. Thus the number of sequences is \deqn{\sum_{q=j}^{n-2}\binom{n-2-j}{q-j}\bigl(2^{q+1}-2^j\bigr)
 =2^j\bigl(2\cdot3^{n-2-j}-2^{n-2-j}\bigr).} Keeping only the terms with $m=j$ gives $2^j 2^{n-2-j}=2^{n-2}$. This agrees with the count in H.8 for a fixed cut and no retained starts.

Summing over all $j$ places $T_n$ in row $n+1$, column $n-1$ of A137251 in [\inpaper{ref31}{31}]. The rows and columns of this table index sequence length and matrix dimension, respectively. Even for sequences in the same cell, $x_k$ identifies the cut at which we asked for the crossing starts.

\clearpage

\diheading{secZ}{Research methods and verification}{Methods and verification}{Research methods and verification}

\disub{secZ.1}{Author's contribution and collaboration}{Author's contribution and collaboration}

The author proposed the problem of recovering divisor boundaries and the four-input pump example. He examined which simultaneous changes expose a difference and traced each calculation backwards to see which original quantity it recovers. As the first construction led to increasingly long computations for individual lengths, he posed the question of expressing the guaranteed length in terms of the number of rounds. He distinguished recovery among all candidates from testing a particular hypothesis, and early identification of crossing starts from eventual recovery of endpoints.

The author worked with OpenAI's ChatGPT on modeling, experimental design, proofs, literature comparisons, verification code and drafting. OpenAI Codex (GPT-6) assisted with the revisions, including proofs, editing, reproducibility checks, the correspondences and inverses in H.9–13, comparisons between cited results and their applications here, independent implementations for the integrated Korean manuscript, and preparation of the English version. Model versions for the earliest discussions were recorded only in part.

Work with Anthropic's Claude included independent comparisons of juxtaposition and explicit multiplication, allocation identities and parity arguments, and a necessary and sufficient condition for parity to distinguish the two pump formulas. In reviewing the first manuscript, separate programs tested adaptive single-endpoint queries on 1–13 inputs and fixed queries on 1–8 inputs. Fixed designs querying several divisors together were checked through nine inputs. The $W_\oplus$ table through 23 inputs was checked by rerunning the programs supplied with that manuscript. Later work covered the three-color induction, independent decomposition and cost by sign class. Separate implementations checked the tests for a single list, a whole class and a given response in H.5–7. Feedback on early drafts from xAI's Grok and Google's Gemini was also considered.

\disub{secZ.2}{Counting trees, sign classes and endpoint lists}{Counting trees, sign classes and endpoint lists}

Trees with the same operator sequence and sign sequence supply the same initial information. They form one class, which needs probing if it contains more than one endpoint list. The final column counts lists afresh for each operator sequence. No further subdivision by signs is needed since the operator sequence and endpoint list determine the signs.

\begin{datatable}
\begin{longtable}{@{}>{\RaggedLeft\arraybackslash}p{28.57pt}>{\RaggedLeft\arraybackslash}p{95.32pt}>{\RaggedLeft\arraybackslash}p{127.99pt}>{\RaggedLeft\arraybackslash}p{97.37pt}>{\RaggedLeft\arraybackslash}p{81.39pt}@{}}
\toprule
\rowcolor{Pale} {\sffamily\bfseries\color{Deep}Inputs} & {\sffamily\bfseries\color{Deep}Operator-labeled trees} & {\sffamily\bfseries\color{Deep}Classes by operators and signs} & {\sffamily\bfseries\color{Deep}Classes needing probes} & {\sffamily\bfseries\color{Deep}Sequence–list pairs} \\
\midrule\endhead
1–6 & 1,619 & 351 & 88 & 515 \\
\addlinespace[1.5pt]
7 & 8,448 & 924 & 330 & 1,806 \\
\addlinespace[1.5pt]
8 & 54,912 & 3,432 & 1,430 & 8,558 \\
\addlinespace[1.5pt]
9 & 366,080 & 12,870 & 6,006 & 41,586 \\
\addlinespace[1.5pt]
Total & 431,059 & 17,577 & 7,854 & 52,465 \\
\bottomrule
\end{longtable}
\end{datatable}

Let $G(z)$ enumerate the last column by number of leaves. At the outermost level, after the first leaf, we may repeatedly multiply by a single unused leaf or divide by a formula built in the same way. The maximal divisor intervals specify exactly the parts by which we divide, leaving individual leaves elsewhere. Regrouping products leaves the list unchanged, so this decomposition counts each pair once. Hence

\deqn{G(z)=\frac{z}{1-z-G(z)},\qquad G(z)=z+zG(z)+G(z)^2.}

The coefficients $1,2,6,22,90,\ldots$ are the large Schröder numbers [\inpaper{ref12}{12}]. We verified the counts by generating all operator-labeled trees at each length and comparing sign sequences and endpoint lists within each operator sequence.

\disub{secZ.3}{Proofs and finite checks}{Proofs and finite checks}

The induction in \inpaper{sec7}{§7} places no bound on the number of starts. Finite tables or exhaustive searches enter the proofs for nine positions in \inpaper{sec6.2}{§6.2}, fixed follow-up probes in \inpaper{sec7.13}{§7.13}, up to nine inputs in \inpaper{sec8.11}{§8.11} and the gap tests of Appendix B. The computation through twelve inputs in \inpaper{sec18.3}{§18.3} gives a result for those lengths.

\begin{datatable}
\begin{longtable}{@{}>{\RaggedRight\arraybackslash}p{123.23pt}>{\Centering\arraybackslash}p{141.94pt}>{\Centering\arraybackslash}p{179.87pt}@{}}
\toprule
\rowcolor{Pale} {\sffamily\bfseries\color{Deep}Scope} & {\sffamily\bfseries\color{Deep}Objects compared} & {\sffamily\bfseries\color{Deep}Check} \\
\midrule\endhead
Mixed operators, 1–8 inputs & 64,979 formulas & Product of direct divisors, exponents by depth and recovery via multipliers \\
\addlinespace[1.5pt]
Mixed operators, 9–156 inputs & 960 further samples & The same recovery on longer formulas \\
\addlinespace[1.5pt]
Two colors, 2–8 inputs & 7,616,356 combinations of colorings with 64,978 formulas & Parity predicted by signs versus observed parity \\
\addlinespace[1.5pt]
Fixed design, 16 inputs & 9,694,845 trees & Separation by three probes chosen from the sign sequence \\
\addlinespace[1.5pt]
Ordered model, 1–9 positions & 58,257 arrangements, 231,417 trees & Round budget by number of endpoint positions and recovered lists \\
\addlinespace[1.5pt]
Pure division, 3–13 inputs & 290,510 trees & Recovery after removing determined edges \\
\addlinespace[1.5pt]
275 selected sign classes, 29 inputs & 61,824,074 trees & Neither implementation had a collision in three rounds or a missing next coloring \\
\addlinespace[1.5pt]
Pure division, 3–7 inputs & 737 nonsingleton candidate sets, 21,283 bipartitions & Recombination of projections and the crossing test \\
\addlinespace[1.5pt]
Mixed operators, 2–7 inputs & 8,814 candidate sets, 479,604 set partitions & Independence test for all components \\
\addlinespace[1.5pt]
Pure division, 3–12 inputs & 2,046 sign classes & Number of possible shared endpoints and Theorem 9.1 \\
\addlinespace[1.5pt]
Pure division, 3–9 inputs & 254 sign classes & 35 requiring no probe, 77 exactly one, 142 at least two \\
\bottomrule
\end{longtable}
\end{datatable}

Excluding the single-leaf formula reduces the number of classes from 17,577 to 17,576 and the number of lists from 52,465 to 52,464. Over these lists we checked the multipliers chosen by the recovery procedure against actual evaluations on 104,504 paths. For the splitting step of \inpaper{sec7}{§7} we examined 11,017,035 three-color splits of 5,508,521 arrangements on up to twelve positions. For target testing in \inpaper{sec8}{§8} we compared 68,766,566 ordered pairs of distinct target and actual lists within the same sign class on 2–13 inputs.

Three checks addressed 21 inputs. A sample of 5,497 cases tested whether the procedure returned the original list. In a left–right decomposition, 208,012 left trees gave 60,344 combinations of signs and first responses. We checked 5,722,860 right completions. A separate enumeration checked for collisions within the 524,288 pure division sign classes comprising 6,564,120,420 trees. The sample tests individual recovery, the decomposition checks how the two sides combine, and the enumeration tests separation in every class.

For 29 inputs we examined every tree in each selected class, checking whether distinct lists gave the same record. Both implementations examined the same trees, so the table counts them once. We also checked the constants in C.6 by integer and rational arithmetic.

In H.5, for a given tree and cut, we assigned 01 or 10 independently to every left pair, checking 2,061,348 cases on 2–12 inputs. In H.6, identifying assignments related by a color swap even when no start is retained gives 502,769 cases on 2–12 inputs. Distinguishing the trees within each class gives 9,678,493 comparisons of the actual crossing starts with the decoded list. Section H.8 separates the cases in which first hits suffice, a last-bit correction is needed, or several lists remain possible.

In H.7 we fixed the first left color at 1, assigned 1 or 2 freely elsewhere on the left and used 0 on the right. Counting arrival parity, cut, coloring and complete response together gave 157,429 cases on 2–9 inputs. The crossing list was unique in 112,598 and nonunique in 44,831. The individual endpoint sets from \inpaper{sec8.8}{§8.8} agreed with exhaustive enumeration.

We counted colorings separately from applications of a coloring to individual trees. An independent implementation first compared lists using complete responses, without invoking the criterion of H.6. It classified 4,651,897 triples of class, cut and coloring on 2–14 inputs, or 218,135,089 cases when individual endpoint lists are distinguished. The classification agreed with H.6.

In H.10–11 the maps between colorings and arrays paired the 26,351 cases requiring a correction among the 502,769 cases on 2–12 inputs with 52,702 solved by first hits. For H.13 we converted all 502,769 cases to ascent sequences and back. We checked the set partition recurrence on 2–40 inputs and the ascent sequence totals and column sums of H.12 on 2–100. For set partitions of 2–11 elements, we converted the 44,291 partitions avoiding 1232, including one-block partitions, to arrays and back. Extending ascent sequences one entry at a time gave the count in Theorem H.13.1 for each of 1,225 cuts on 2–50 inputs.

{\bfseries\color{Deep}Recovering the cut and coloring in reverse.} Starting instead from the definition of ascent sequences, we extended sequences one entry at a time to generate those with two nonascents. Applying the inverse of H.13 to the 14,070,379 sequences on 2–15 inputs gave no repeated record. Counts also agreed for each fixed length, cut and number of retained starts. For the 829,420 cases requiring a correction we obtained all three responses of H.9. The 1,658,840 partners in H.10 were distinct.

\disub{secZ.4}{Location of the verification materials}{Location of the verification materials}

Reference [\inpaper{ref15}{15}] lists version 1 of the materials on Zenodo. The accompanying files include the first manuscript's supplementary materials and subsequent code. Each directory's instructions use the section numbers of the corresponding manuscript.

\begin{datatable}
\begin{longtable}{@{}>{\RaggedRight\arraybackslash}p{202.07pt}>{\Centering\arraybackslash}p{250.17pt}@{}}
\toprule
\rowcolor{Pale} {\sffamily\bfseries\color{Deep}Path in the accompanying files} & {\sffamily\bfseries\color{Deep}Contents} \\
\midrule\endhead
\texttt{evidence/original/} & Arithmetic, nine positions, fixed design on 16 inputs and stack sorting \\
\addlinespace[1.5pt]
\texttt{evidence/supplement/} & Probe order, sign transitions, 21-input classes, subformulas and notation \\
\addlinespace[1.5pt]
\texttt{evidence/checks/} & Products of direct divisors, signs, seven inputs and parity queries \\
\addlinespace[1.5pt]
\texttt{evidence/W21/} & Recovery on 21 inputs, split checks and enumeration logs \\
\addlinespace[1.5pt]
\texttt{evidence/extension/} and \texttt{evidence/comparison/} & Subformulas, quotients, substitution, rejection and adding one after each operation \\
\addlinespace[1.5pt]
\texttt{evidence/independent/} and \texttt{archive/} & Independent implementations, further checks and reference outputs \\
\addlinespace[1.5pt]
\texttt{check\_hg.py} and \texttt{received/} & Shared colors in G.13, order of responses in H.1 and independent checks of H.5–7 \\
\addlinespace[1.5pt]
\texttt{check\_first\_hits.py}, \texttt{check\_list.py}, \texttt{check\_record.py} & Criteria for a list, a coloring and a response in H.5–7 \\
\addlinespace[1.5pt]
\texttt{counting/} & Generating function coefficients and enumeration for H.8 on 2–12 inputs \\
\addlinespace[1.5pt]
\texttt{received/h8\_check/} & Full responses in H.6–12, last bit and the correspondence between two colorings \\
\addlinespace[1.5pt]
\texttt{literature/} & Arrays, set partitions and ascent sequences in H.10–13, with literature comparisons \\
\addlinespace[1.5pt]
\texttt{check\_scope.py} & Two targets in §8.9 and assignments allowing rejection in §16.1 \\
\addlinespace[1.5pt]
\texttt{audit6/independent/} & Eight independent implementations, including mixed and fixed designs in §7, the 100-input case in §8.13, finite tables and the inverse map in H \\
\bottomrule
\end{longtable}
\end{datatable}

{\raggedright The files \texttt{verify\_signals.py} for G.6, \texttt{coverage29/fixed/table.txt} for H.3 and \texttt{local27/table27.txt} for H.4 are in the archive \texttt{archive/study2\_postplan\_checks.zip}. The common path is \texttt{study2\_postplan\_checks/review19/kit/}. The first file is in its \texttt{correction/} subdirectory.\par}

{\raggedright The column \texttt{bits} in \texttt{evidence/checks/logs/verification.txt} gives the minimum round count with one parity bit. In \inpaper{sec7}{§7} each divisor reports one bit. Even for the same number of divisors the length of the record per round differs between these models.\par}

\clearpage

\diheading{secZZ}{References}{References}{References}

\entry{1}{N. H. Bshouty, T. R. Hancock and L. Hellerstein. \href{https://doi.org/10.1137/S009753979223664X}{Learning arithmetic read-once formulas}. \emph{SIAM J. Comput.} 24 (1995), 706–735.}

\entry{2}{D. Angluin, J. Aspnes, J. Chen and Y. Wu. \href{https://cs.yale.edu/homes/aspnes/papers/injecting-values-abstract.html}{Learning a circuit by injecting values}. \emph{J. Comput. System Sci.} 75 (2009), 60–77.}

\entry{3}{G. Katona. \href{https://real.mtak.hu/21125/}{On separating systems of a finite set}. \emph{J. Combin. Theory} 1 (1966), 174–194.}

\entry{4}{T. Mütze. \href{https://www.combinatorics.org/files/Surveys/ds26/ds26v1-2023.pdf}{Combinatorial Gray codes — an updated survey}. \emph{Electron. J. Combin.} (2023), Dynamic Survey 26, Section 3.19.}

\entry{5}{K. Adaricheva. \href{https://arxiv.org/abs/1101.1536}{Stasheff polytope as a sublattice of permutohedron}. arXiv:1101.1536v3 (2011), Section 2.}

\entry{6}{B. Csákány and T. Waldhauser. \href{https://www.math.u-szeged.hu/~twaldha/cikkek/2000_2.pdf}{Associative spectra of binary operations}. \emph{Multiple-Valued Logic} 5 (2000), 175–200.}

\entry{7}{S. Huang and D. Tamari. \href{https://doi.org/10.1016/0097-3165(72)90003-9}{Problems of associativity: A simple proof for the lattice property of systems ordered by a semi-associative law}. \emph{J. Combin. Theory Ser. A} 13 (1972), 7–13.}

\entry{8}{N. Hein and J. Huang. \href{https://doi.org/10.1016/j.disc.2021.112711}{Variations of the Catalan numbers from some nonassociative binary operations}. \emph{Discrete Math.} 345 (2022), 112711. \href{https://arxiv.org/pdf/1807.04623v4\#page=19}{arXiv:1807.04623v4}, Section 3.4, Proposition 3.22, p. 19.}

\entry{9}{E. Lehtonen and T. Waldhauser. \href{https://arxiv.org/abs/2310.09184v2}{Associativity conditions for linear quasigroups and equivalence relations on binary trees}. arXiv:2310.09184 (2023), revised November 2026.}

\entry{10}{C. Defant. \href{https://www.mat.univie.ac.at/~slc/wpapers/s82defant.pdf}{Stack-sorting preimages of permutation classes}. \emph{Sém. Lothar. Combin.} 82 (2020), Art. B82b.}

\entry{11}{J. A. Bergstra and J. V. Tucker. \href{https://doi.org/10.1093/comjnl/bxad106}{Eager term rewriting for the fracterm calculus of common meadows}. \emph{The Computer Journal} 67 (2024), 1866–1871.}

\entry{12}{OEIS Foundation Inc. \href{https://oeis.org/A006318}{A006318, Large Schröder numbers}. \emph{The On-Line Encyclopedia of Integer Sequences}.}

\entry{13}{N. Hein and J. Huang. \href{https://arxiv.org/pdf/1508.01688v5}{Modular Catalan numbers}. \emph{European J. Combin.} 61 (2017), 197–218. Preprint v5, Propositions 2.6, 2.10 and 2.11, pp. 6, 8.}

\entry{14}{J. Böhm, W. Decker, C. Fieker and G. Pfister. \href{https://arxiv.org/pdf/1207.1651v2}{The use of bad primes in rational reconstruction}. arXiv:1207.1651v2 (2013), Lemma 4.2.}

\entry{15}{C. B. Woo. \href{https://doi.org/10.5281/zenodo.25031102}{Reproducibility materials for “Recovering divisor intervals from output-preserving changes”}. Version 1, Zenodo (2026).}

\entry{16}{D. J. Rosenkrantz, A. Adiga, M. Marathe, Z. Qiu, S. S. Ravi, R. Stearns and A. Vullikanti. \href{https://proceedings.mlr.press/v162/rosenkrantz22a.html}{Efficiently learning the topology and behavior of a networked dynamical system via active queries}. \emph{Proc. Mach. Learn. Res.} 162 (2022), 18796–18808.}

\entry{17}{I. Arad, A. Bouland, D. Grier, M. Santha, A. Sundaram and S. Zhang. \href{https://arxiv.org/pdf/1606.03585\#page=6}{On the complexity of probabilistic trials for hidden satisfiability problems}. arXiv:1606.03585 (2016), Section 3.}

\entry{18}{F. Cicalese and U. Vaccaro. \href{https://doi.org/10.1016/S0304-3975(99)00044-4}{Optimal strategies against a liar}. \emph{Theoret. Comput. Sci.} 230 (2000), 167–193, p. 167.}

\entry{19}{H. H. F. Yin, K. H. Ng, Y. T. Shing, R. W. F. Lai and X. Wang. \href{https://arxiv.org/pdf/1904.12112\#page=2}{Decision procedure for the existence of two-channel prefix-free codes}. arXiv:1904.12112 (2019), Theorem 1.}

\entry{20}{C.-G. Quimper and T. Walsh. \href{https://cgi.cse.unsw.edu.au/~tw/qwcp06.pdf\#page=3}{Global grammar constraints}. \emph{CP 2006}, Lecture Notes in Computer Science 4204, 751–755, Algorithm 1.}

\entry{21}{F. M. Luque, A. Quattoni, B. Balle and X. Carreras. \href{https://aclanthology.org/E12-1042/}{Spectral learning for non-deterministic dependency parsing}. \emph{EACL 2012}, 409–419, Section 4.1.}

\entry{22}{H. Suda. \href{https://arxiv.org/pdf/2312.15358\#page=6}{Seat number configuration of the box-ball system, and its relation to the 10-elimination and invariant measures}. arXiv:2312.15358, Remark 2.1.}

\entry{23}{D. Ridout and Y. Saint-Aubin. \href{https://arxiv.org/pdf/1204.4505v4\#page=6}{Standard modules, induction and the structure of the Temperley–Lieb algebra}. arXiv:1204.4505v4 (2014), Section 2.}

\entry{24}{F. Burderi and A. Restivo. \href{https://dmtcs.episciences.org/380/pdf\#page=6}{Coding partitions}. \emph{Discrete Math. Theor. Comput. Sci.} 9(2) (2007), 227–240, p. 232.}

\entry{25}{M. Shattuck and T. Waldhauser. \href{https://www.fq.math.ca/Papers1/48-4/Shattuck_Waldhauser.pdf\#page=4}{Proofs of some binomial identities using the method of last squares}. \emph{Fibonacci Quart.} 48 (2010), 290–297, Propositions 2.2–2.4.}

\entry{26}{R. M. Green and J. T. Harper. \href{https://msp.org/agt/2012/12-4/agt-v12-n4-p20-s.pdf\#page=14}{Morse matchings on polytopes}. \emph{Algebr. Geom. Topol.} 12 (2012), 2429–2450. Section 4, rules (1)–(2), Theorem 6.2 and Remark 6.3.}

\entry{27}{H. Crane. \href{https://ajc.maths.uq.edu.au/pdf/61/ajc_v61_p057.pdf\#page=13}{Left-right arrangements, set partitions and pattern avoidance}. \emph{Australas. J. Combin.} 61 (2015), 57–72, Theorem 3.4, equation (1), and Table 4.}

\entry{28}{A. Björner and V. Welker. \href{https://doi.org/10.1006/aima.1995.1012}{The homology of “k-equal” manifolds and related partition lattices}. \emph{Adv. Math.} 110 (1995), 277–313, Theorem 1.1, as restated in [29].}

\entry{29}{Y. Baryshnikov, C. Klivans and N. Kosar. \href{https://doi.org/10.1016/j.aam.2023.102538}{On the topology of no k-equal spaces}. \emph{Adv. Appl. Math.} 149 (2023), 102538. \href{https://arxiv.org/pdf/1708.00032\#page=3}{arXiv:1708.00032}, Theorem 2.1.}

\entry{30}{R. M. Green. \href{https://doi.org/10.1016/j.aim.2008.11.019}{Homology representations arising from the half cube}. \emph{Adv. Math.} 222 (2009), 216–239. \href{https://arxiv.org/pdf/0806.1503v2\#page=27}{arXiv:0806.1503v2}, Theorem 4.1.5 and Corollary 4.1.6.}

\entry{31}{OEIS Foundation Inc. \href{https://oeis.org/A112857}{A112857}, \href{https://oeis.org/A038207}{A038207}, \href{https://oeis.org/A211386}{A211386}, \href{https://oeis.org/A003472}{A003472}, \href{https://oeis.org/A137251}{A137251}. \emph{The On-Line Encyclopedia of Integer Sequences}.}

\entry{32}{M. H. Albert, M. D. Atkinson and R. Brignall. \href{https://www.combinatorics.org/ojs/index.php/eljc/article/download/v19i3p20/pdf/\#page=29}{The enumeration of three pattern classes using monotone grid classes}. \emph{Electron. J. Combin.} 19(3) (2012), P20, Section 5.5.1.}

\entry{33}{M. Bousquet-Mélou, A. Claesson, M. Dukes and S. Kitaev. \href{https://akc.is/papers/010-Posets-and-ascent-sequences.pdf\#page=22}{$(2+2)$-free posets, ascent sequences and pattern avoiding permutations}. \emph{J. Combin. Theory Ser. A} 117 (2010), 884–909. Section 6.1, proof of Lemma 14.}

\entry{34}{M. Dukes and R. Parviainen. \href{https://www.combinatorics.org/ojs/index.php/eljc/article/download/v17i1r53/pdf\#page=9}{Ascent sequences and upper triangular matrices containing non-negative integers}. \emph{Electron. J. Combin.} 17 (2010), R53, Theorem 7(iii).}
\clearpage
\input{korean.tex}
\end{document}

%% file: korean.tex
\renewcommand{\rmdefault}{korSer}
\renewcommand{\sfdefault}{korSan}
\renewcommand{\ttdefault}{korMon}
\renewcommand{\normalsize}{\fontsize{10.25}{15.5}\selectfont}
\renewcommand{\small}{\fontsize{9.2}{13.1}\selectfont}
\linespread{1.0}\normalfont\normalsize
\XeTeXlinebreaklocale "ko"
\XeTeXlinebreakskip=0pt plus .40pt minus .10pt
\setlength{\parskip}{4.0pt plus 1pt minus .6pt}
\setlength{\emergencystretch}{1.8em}
\setlength{\abovedisplayskip}{7pt plus 1pt minus 2pt}
\setlength{\belowdisplayskip}{7pt plus 1pt minus 2pt}
\setlength{\abovedisplayshortskip}{4pt plus 1pt}
\setlength{\belowdisplayshortskip}{4pt plus 1pt}
\renewenvironment{datatable}{\par\begingroup\fontsize{9.2}{12.6}\selectfont\setlength{\tabcolsep}{3.6pt}\setlength{\extrarowheight}{1.45pt}\renewcommand{\arraystretch}{1.15}\arrayrulecolor{Rule}\hbadness=10000\setlength{\LTpre}{5pt}\setlength{\LTpost}{4pt}}{\endgroup}
\fancyhead[L]{\sffamily\small\color{Deep}\textbf{제수의 경계 복원과 최적 실험 설계}}
\fancyhead[R]{\sffamily\small\color{Grey}\nouppercase{\leftmark}}
\fancyfoot[L]{\sffamily\small\color{Grey}우창범\quad\textcolor{Rule}{/}\quad\hyperref[ko:toc]{차례}\quad\hyperref[en:cover]{영문판}}
\titleformat{\section}{\sffamily\bfseries\color{Deep}\raggedright\fontsize{15.8}{20.3}\selectfont}{}{0pt}{}
\titleformat{\subsection}{\sffamily\bfseries\color{Teal}\raggedright\fontsize{12.1}{16.1}\selectfont}{}{0pt}{}

\newcommand{\koentry}[2]{\par\begingroup\fontfamily{lmr}\selectfont\small\hangindent=2.6em\hangafter=1\phantomsection\label{ko:ref#1}\makebox[2.6em][l]{\sffamily\bfseries\color{Deep}[#1]}#2\par\endgroup}
\phantomsection\label{ko:cover}
\markboth{국문판}{}
\pdfbookmark[0]{국문판 | 제수의 경계 복원과 최적 실험 설계}{koTitle}
\vspace*{8mm}
{\sffamily\bfseries\fontsize{22.7}{29}\selectfont\color{Deep}제수의 경계 복원과 최적 실험 설계\par}
\vspace{3pt}
{\sffamily\color{Grey}\fontsize{11.5}{15}\selectfont Recovering divisor intervals from output-preserving changes\par}
\vspace{9pt}
{\sffamily\large 우창범\quad Woo Chang Beom\hfill{\small\hyperref[en:cover]{영문판 첫쪽}\quad\textcolor{Rule}{/}\quad\hyperref[ko:toc]{국문 차례}}\par}
\vspace{12pt}
{\color{Teal}\hrule height 1.2pt}
\vspace{10pt}
{\sffamily\bfseries\color{Teal}초록\par}
곱셈과 나눗셈으로 이루어진 두 식이 모든 양수 입력에서 같은 값을 내면서 서로 다른 구간을 제수로 삼을 수 있다. 전체값을 $Q$, 입력의 곱을 $\Pi$, 직접 제수의 곱을 $D$라 하면 $\Pi=QD^2$이다. 따라서 같은 양수 입력에서 전체값이 같으면 직접 제수의 곱도 같다. 이때 개별 제수의 범위는 어떻게 알아낼 수 있을까?

각 변수는 정해진 순서로 한 번씩 나타난다. 연산 기호열과 전체값에 나타나는 각 변수의 지수를 안다고 하자. 전체값을 보존하도록 입력을 바꾸고 각 제수의 변화 여부를 한 비트씩 받는다. 앞선 응답에 따라 다음 실험을 정하면 $q$회 이내에 모든 식의 제수 끝을 복원할 수 있는 최대 입력 수는 \deqn{N(q)=2+3^q} 이다. 각 응답 경로에서 서로 다른 누적 배율을 세 가지 이상 쓸 수 있는 회차를 $k$번까지 허용하면 $0\le k\le q$에서 최대 입력 수는 $N(q,k)=2+2^{q-k}3^k$이다. 두 제수의 공통 끝에서 얻은 상한을 모든 부류에서 달성한다. 이에 따라 21–29인수에서는 최악의 경우 세 회가 필요하고 충분하다. 순수 나눗셈에서는 추린 출발색이 교대할 때 절단선을 넘는 제수를 한 회에 가릴 조건을 구하고, 절단선을 상승수열에서 되찾는다.

관측 뒤에 남은 구간의 교차 여부로 제수 묶음 사이의 독립성을 판정한다. 주어진 끝 목록이 실제 목록과 일치하는지 확인하는 데는 두 회면 충분하고, 한 회로 확인할 수 없는 표적은 10인수에서 처음 나타난다. 바뀐 제수의 개수가 홀수인지 한 비트만 받는 실험도 살핀다. 식이 충분히 길면 이때의 최악 횟수는 정보 하한과 같거나 그보다 한 회 더 많다. 몫의 변화, 부분식 대조, 각 연산에 1을 더한 뒤의 최종값에서 각각 어디까지 결합을 읽을 수 있는지도 보인다.
\par\bigskip
{\sffamily\bfseries\color{Deep}제수의 끝을 찾는 실험\par}
어떤 입력에서나 두 계산의 전체값이 같다면 입력을 몇 번이나 바꾸어도 전체값으로는 두 계산을 가릴 수 없다. 첫 절에서는 펌프 수와 현장 수를 함께 늘려 전체값을 그대로 두고, 그때 어느 제수가 변하는지 살핀다.

제1절부터 제4절까지는 이 물음을 구간의 끝을 찾는 문제로 옮긴다. 제5절부터 제7절까지는 실험 횟수에 따라 어디까지 복원할 수 있는지 밝히고, 제8절과 제9절에서는 주어진 끝 목록을 확인하는 일과 처음부터 그 목록을 찾는 일에 각각 몇 회가 필요한지 살핀다.

제10절부터는 실험에서 받는 정보를 바꾼다. 변한 제수의 수가 홀수인지만 알면 어떨까? 제수 대신 몫을 관측하거나 종이에 적힌 식 몇 줄만 대조할 때는 어디까지 알 수 있을까? 제21절에서는 처음의 세 식으로 돌아와 각 관측으로 구별한 것을 비교한다.
\clearpage
\phantomsection\label{ko:toc}
\markboth{차례}{}
\pdfbookmark[1]{차례}{koContents}
{\sffamily\bfseries\fontsize{19}{22}\selectfont\color{Deep}차례\hfill{\normalfont\sffamily\small\hyperref[en:toc]{영문 차례}}\par}
\begingroup
\sffamily\fontsize{10.0}{13.35}\selectfont
\setlength{\parskip}{2.2pt}
\groupentry{제수의 경계 복원과 실험 설계}
\contentsentry{ko:sec1}{1}{같은 값을 내는 두 식은 같은 수로 나눌까}
\contentsentry{ko:sec2}{2}{전체값을 그대로 두고 한 자리씩 살핀다}
\contentsentry{ko:sec3}{3}{여러 자리를 바꿀 때에는 끝의 두 배율만 남는다}
\contentsentry{ko:sec4}{4}{끝 목록이 허용하는 나무와 꼭 생기는 부분식}
\contentsentry{ko:sec5}{5}{값을 얼마나 정밀하게 읽어야 하는가}
\contentsentry{ko:sec6}{6}{두 제수가 함께 끝날 때 생기는 한계}
\contentsentry{ko:sec7}{7}{끝자리 수에 대한 귀납}
\contentsentry{ko:sec8}{8}{서로 독립인 끝과 가설을 판별하는 실험}
\contentsentry{ko:sec9}{9}{같은 수의 공통 끝을 가리는 데 왜 한 번이 더 들까}
\groupentry{홀짝과 몫의 관측}
\contentsentry{ko:sec10}{10}{바뀐 제수의 수가 홀수인가}
\contentsentry{ko:sec11}{11}{후보의 수와 질문의 선택}
\contentsentry{ko:sec12}{12}{한 비트의 정보 하한과 최악 횟수}
\contentsentry{ko:sec13}{13}{몫에서 피제수와 제수의 경계를 함께 읽는 법}
\contentsentry{ko:sec14}{14}{전체값의 지수 부호를 모를 때}
\groupentry{부분식 대조와 정확한 최종값}
\contentsentry{ko:sec15}{15}{부분식 검사를 위한 기록}
\contentsentry{ko:sec16}{16}{여섯 식에서 남는 제수}
\contentsentry{ko:sec17}{17}{같은 값이 서로 다른 끝에서 나올 때}
\contentsentry{ko:sec18}{18}{연산마다 1을 더한 순서 있는 식}
\contentsentry{ko:sec19}{19}{입력 순서와 두 자리 관측}
\contentsentry{ko:sec20}{20}{정수 한 벌로 관측표 복원하기}
\contentsentry{ko:sec21}{21}{같은 세 식으로 돌아와서}
\groupentry{부록}
\contentsentry{ko:secA}{A}{어느 부류에서 제수의 끝이 미리 정해지는가}
\contentsentry{ko:secB}{B}{네 출발점의 구별이 서로 충돌하는 경우}
\contentsentry{ko:secC}{C}{거의 이등분하는 질문과 마지막 일곱 회}
\contentsentry{ko:secD}{D}{몫의 변화 비트로 두 경계를 읽는 구성}
\contentsentry{ko:secE}{E}{긴 식에서 읽은 결합을 어디까지 옮길 수 있는가}
\contentsentry{ko:secF}{F}{정확한 최종값에서 결합을 읽는 두 절차}
\contentsentry{ko:secG}{G}{색칠을 고정했을 때의 한계와 100인수 설계}
\contentsentry{ko:secH}{H}{통과 명단을 언제 정하는가}
\groupentry{연구 방법과 참고문헌}
\contentsentry{ko:secZ}{}{연구 방법과 검산 범위}
\contentsentry{ko:secZZ}{}{참고문헌}
\endgroup
\clearpage

\diheading{ko:sec1}{§1 같은 값을 내는 두 식은 같은 수로 나눌까}{제1절}{\textcolor{Teal}{1}\quad 같은 값을 내는 두 식은 같은 수로 나눌까}

펌프 여덟 대를 두 현장에 고루 나누어 여섯 시간 동안 현장마다 물 여섯 톤을 퍼냈다. 펌프를 열여섯 대로 늘려 네 현장에 고루 나누어도 같은 시간에 현장마다 여섯 톤씩 퍼낸다.

현장당 여섯 톤이라는 답을 두 가지 방법으로 구해 보자. 펌프 수와 현장 수를 함께 두 배로 늘리면 한 계산에서는 여섯 시간을 나누는 데 쓴 수가 절반으로 줄고, 다른 계산에서는 그대로다. 두 계산에서 여섯 시간을 각각 무엇으로 나누었을까?

\disub{ko:sec1.1}{1.1 전체 펌프의 시간과 한 현장의 시간}{1.1 전체 펌프의 시간과 한 현장의 시간}

펌프 한 대가 한 톤을 퍼내는 데 네 시간이 걸리고, 같은 시간에 퍼내는 양은 동시에 가동하는 펌프 수에 비례한다고 하자. 가동 시간을 $a$, 한 대의 톤당 시간을 $b$, 전체 펌프 수를 $c$, 현장 수를 $d$라 쓴다. 전체 펌프가 한 톤을 퍼내는 시간은 $b/c$다. 이 시간으로 $a$를 나누면 모든 현장에서 퍼낸 양을 얻고, 다시 $d$로 나누면 한 현장의 몫을 얻는다. 한 현장의 펌프 수 $c/d$부터 구해도 된다. 이때는 한 현장에서 한 톤을 퍼내는 시간 $b/(c/d)$로 $a$를 나누면 계산이 끝난다.

\deqn{\begin{aligned}
 L&=(a\div\underline{(b\div c)})\div d
   =\frac{a}{b/c}\cdot\frac1d=\frac{ac}{bd},\\
 R&=a\div\underline{(b\div(c\div d))}
   =\frac{a}{b/(c/d)}=\frac{ac}{bd}.
\end{aligned}}

밑줄 친 부분은 식을 왼쪽부터 읽어 처음 만나는 $\div$의 제수다. 이 나눗셈은 $L$에서는 두 번째로, $R$에서는 맨 마지막에 실행한다.

\begin{datatable}
\begin{longtable}{@{}>{\RaggedRight\arraybackslash}p{167.18pt}>{\RaggedLeft\arraybackslash}p{138.93pt}>{\RaggedLeft\arraybackslash}p{138.93pt}@{}}
\toprule
\rowcolor{Pale} {\sffamily\bfseries\color{Deep}계산한 양} & {\sffamily\bfseries\color{Deep}8대, 2곳} & {\sffamily\bfseries\color{Deep}16대, 4곳} \\
\midrule\endhead
$L$로 구한 현장당 배수량 & $(6\div\tfrac12)\div2=6$톤 & $(6\div\tfrac14)\div4=6$톤 \\
\addlinespace[1.5pt]
$R$로 구한 현장당 배수량 & $6\div1=6$톤 & $6\div1=6$톤 \\
\addlinespace[1.5pt]
$L$의 첫 제수 $b/c$ & 30분/톤 & 15분/톤 \\
\addlinespace[1.5pt]
$R$의 첫 제수 $b/(c/d)$ & 60분/톤 & 60분/톤 \\
\bottomrule
\end{longtable}
\end{datatable}

모든 펌프가 함께 한 톤을 퍼내는 시간은 30분에서 15분으로 줄었다. 한 현장에는 여전히 네 대가 있으므로 그 현장에서 한 톤을 퍼내는 시간은 60분 그대로다. 따라서 첫 제수가 {\bfseries\color{Deep}변했는지}만 읽어도 두 계산을 구별할 수 있다.

전체값을 더 많은 입력에서 읽으면 어떨까? 네 수를 독립적인 실수로 보아도 $L,R$은 모두 $bcd\ne0$에서만 계산할 수 있고 그 위에서 값이 같다. 예컨대 $b=d=1$, $c=0$이면 약분한 식 $ac/(bd)$는 0을 주지만, $L$에서는 $b/c$를 계산할 수 없고 $R$에서는 $c/d=0$으로 $b$를 나눌 수 없다. 결국 두 원식은 같은 실수 부분함수를 나타낸다. 두 계산을 가른 첫 제수의 차이는 전체값과 정의역 어디에도 드러나지 않는다.

\disub{ko:sec1.2}{1.2 한 인수가 몇 겹의 제수에 들어가는가}{1.2 한 인수가 몇 겹의 제수에 들어가는가}

두 계산에서 $d$는 각각 몇 개의 제수에 들어갈까? 이를 세기 위해 서로 독립인 실수 입력 $x_1,\ldots,x_n$을 이 순서로 한 번씩 쓰고 이웃한 두 부분식을 곱하거나 나누어 만든 식을 생각한다. 입력 수 $n$을 이 식의 {\bfseries\color{Deep}길이}라 하고, 길이가 $n$인 식을 {\bfseries\color{Deep}$n$인수 식}이라 쓴다. 괄호를 모두 표시하면 잎이 입력이고 내부 꼭짓점이 연산인 순서 있는 이진나무를 얻는다. $x_i$와 $x_{i+1}$ 사이를 간격 $i$라 하고, 나눗셈이 놓인 간격의 집합을 $\Delta$라 한다. $i\in\Delta$인 연산의 오른쪽 자식을 그 연산의 {\bfseries\color{Deep}직접 제수}라 하고 그 값을 $D_i$라 쓴다. 이 제수가 차지하는 자리는 연속하므로 어떤 $e_i$에 대해

\deqn{I_i=[i+1,e_i],\qquad i<e_i\le n}

이다. $x_j$가 들어 있는 직접 제수의 수 $k_j=\#\{i\in\Delta:j\in I_i\}$를 그 자리의 {\bfseries\color{Deep}깊이}라 한다. 뿌리에서 잎으로 내려갈 때 나눗셈의 오른쪽 가지로 들어선 횟수다.

{\bfseries\color{Deep}명제 1.1.} 입력을 깊이에 따라 세 집합으로 나누자. 깊이가 0인 자리의 곱을 $A_0$, 깊이가 홀수인 자리의 곱을 $N_0$, 양의 짝수 깊이에 놓인 자리의 곱을 $P_0$라 한다. 빈 곱은 1이다. 원식의 정의역과 전체값 $Q$는 다음과 같다.

\deqn{\operatorname{dom}Q=\{x:N_0P_0\ne0\},\qquad
 Q(x)=\frac{A_0P_0}{N_0}=\prod_{j=1}^n x_j^{s_j},
 \qquad s_j=(-1)^{k_j}.}

{\bfseries\color{Deep}증명.} 0인 잎에서 위로 올라가면 곱셈과 나눗셈의 왼쪽 가지를 지나는 동안 계산이 성립하는 한 값은 계속 0이다. 처음으로 나눗셈의 오른쪽 가지를 만나면 0으로 나누게 된다. 따라서 양의 깊이에 놓인 잎이 0이면 원식은 성립하지 않는다. 그런 잎이 모두 0이 아니면 모든 직접 제수는 0이 아닌 잎만으로 계산되므로 안에서부터 차례로 계산할 수 있다. 각 잎의 지수는 처음에 $+1$이고, 그 잎에서 뿌리까지 올라가며 나눗셈의 오른쪽 가지를 지날 때마다 부호가 한 번씩 뒤집힌다. $\square$

서로 다른 세 상태는 입력 한 자리만 바꾸어도 드러난다. 나머지 자리를 모두 1로 두고 그 자리에 0과 2를 넣는다.

\begin{datatable}
\begin{longtable}{@{}>{\RaggedRight\arraybackslash}p{132.04pt}>{\Centering\arraybackslash}p{156.50pt}>{\Centering\arraybackslash}p{156.50pt}@{}}
\toprule
\rowcolor{Pale} {\sffamily\bfseries\color{Deep}깊이} & {\sffamily\bfseries\color{Deep}0을 넣은 결과} & {\sffamily\bfseries\color{Deep}2를 넣은 결과} \\
\midrule\endhead
0 & $0$ & $2$ \\
\addlinespace[1.5pt]
홀수 & 계산 불성립 & $1/2$ \\
\addlinespace[1.5pt]
양의 짝수 & 계산 불성립 & $2$ \\
\bottomrule
\end{longtable}
\end{datatable}

이 두 번의 대입으로 각 자리의 상태를 알 수 있고, 거꾸로 상태를 알면 명제 1.1에서 정의역과 값을 모두 얻는다. 따라서 같은 변수로 만든 두 식이 같은 실수 부분함수를 나타낼 필요충분조건은 변수마다 상태가 일치하는 것이다. 양수 입력에 한정하면 깊이의 홀짝만 일치해도 충분하다. 예컨대 $(a/b)c$와 $a/(b/c)$는 양수에서 같은 값 $ac/b$를 주지만 $b=1,c=0$에서 앞 식만 계산할 수 있다. 펌프 식에서 $d$가 들어 있는 제수는 $L$에서는 $d$ 하나이고, $R$에서는 $d$, $c/d$, $b/(c/d)$ 셋이다. 깊이가 1과 3으로 갈려도 두 번의 대입 결과는 같다. 부록 A에서는 이 차이가 약분 전의 분수에 어떻게 남는지 살핀다.

\disub{ko:sec1.3}{1.3 바깥 제수만 곱할 때와 안쪽까지 곱할 때}{1.3 바깥 제수만 곱할 때와 안쪽까지 곱할 때}

다른 직접 제수 안에 들어 있지 않은 제수를 {\bfseries\color{Deep}바깥 제수}라 하자. 바깥 제수의 곱을 {\bfseries\color{Deep}전체 제수} $D_{\mathrm{out}}$이라 부른다. 이 곱을 계산하면 $L$에서는 $(b/c)d$, $R$에서는 $b/(c/d)$를 얻는다. 어느 쪽이든 $a$를 $bd/c$로 나누면 현장당 배수량이 나온다. 이 일치는 원식의 정의역 $bcd\ne0$에서 성립한다. 바깥 제수의 곱만 떼어 내어 $b=c=1$, $d=0$을 넣으면 $(b/c)d$는 0이 되고 $b/(c/d)$는 정의되지 않는다. 원식은 양쪽 모두 이 입력에서 계산이 막힌다.

일반식의 뿌리에서 시작해 곱셈에서는 양쪽 자식으로 내려가고 나눗셈에서는 오른쪽 자식 전체를 기록한 뒤 왼쪽으로만 내려가자. 기록한 부분식들이 바로 바깥 제수이고, 끝까지 내려가서 만나는 잎은 깊이가 0이다. 따라서 바깥 제수들은 서로 겹치지 않고 양의 깊이인 잎을 빠짐없이 덮는다. 각 바깥 제수 안에서는 그 잎들의 깊이가 한 겹씩 줄므로

\deqn{D_{\mathrm{out}}=\frac{N_0}{P_0},\qquad Q=\frac{A_0}{D_{\mathrm{out}}}.}

깊이 0인 입력에 의존하지 않는 함수 중 원식의 정의역에서 $Q=A_0/D_{\mathrm{out}}$을 만족하는 전체 제수는 유일하다. 실제로 나머지 입력을 고정하고 깊이 0인 입력을 모두 1로 바꾸면 $Q=1/D_{\mathrm{out}}$이므로, 처음에 $A_0=Q=0$이었어도 전체 제수를 정할 수 있다.

나눗셈이 없으면 $D_{\mathrm{out}}=1$이고, 바깥 제수가 하나이면 그 제수가 곧 $D_{\mathrm{out}}$이다. 둘 이상이면 어느 직접 제수를 골라도 그 밖에 다른 바깥 제수가 남는다. 그 안의 한 인수를 두 배로 하면 고른 제수는 그대로이고 $D_{\mathrm{out}}$은 두 배나 절반이 된다. 따라서 어느 한 연산도 모든 양수 입력에서 $D_{\mathrm{out}}$으로 나누지는 않는다.

안쪽에서 쓴 제수까지 한 번씩 곱하면 두 계산의 차이가 드러날까? 펌프 식에서 모든 직접 제수를 곱한 결과는

\deqn{\frac bc\cdot c\cdot d=bd,\qquad
 \frac{b}{c/d}\cdot\frac cd\cdot d=bd}

이다. 깊이가 2인 $c$는 두 직접 제수에서 지수가 각각 $-1,+1$이므로 곱에서 사라진다. $d$의 지수를 세 제수에서 차례로 더하면 $L$에서는 $0+0+1$, $R$에서는 $1-1+1$이므로 어느 쪽에서도 $d$가 한 번 남는다.

{\bfseries\color{Deep}정리 1.2.} 모든 입력의 곱을 $\Pi=\prod_{j=1}^n x_j$, 모든 직접 제수의 곱을 $D=\prod_{i\in\Delta}D_i$라 하자. 원식이 성립하는 모든 실수 입력에서

\deqn{D=N_0,\qquad \Pi=QD^2.}

{\bfseries\color{Deep}증명.} 한 잎을 포함하는 제수들은 안에서 밖으로 차례로 포개진다. 가장 안쪽 제수에서 그 잎의 지수는 $+1$이다. 그 안에서 이미 나누는 쪽에 들어갔다면 더 안쪽에 그 잎을 포함하는 제수가 있기 때문이다. 다음 제수로 옮길 때마다 지수가 한 번씩 뒤집혀, 이 잎이 $D$에 기여하는 지수는 $1-1+1-\cdots$의 $k_j$항 합이다. 홀수 겹이면 1, 짝수 겹이면 0이고, 깊이 0인 잎은 처음부터 곱에 들지 않는다. 따라서 $D=N_0$이다. 이제 $\Pi=A_0P_0N_0$에 명제 1.1을 적용하면 $QD^2=A_0P_0N_0$이다. 이 과정에서는 $Q$로 나눌 필요가 없으므로 $A_0=0$일 때도 등식이 성립한다. $\square$

양수라면 $D=\sqrt{\Pi/Q}$이다. 특히 같은 양수 입력을 쓰고 나눗셈이 한 번씩인 두 계산에서 직접 제수와 전체값을 각각 $D^{(1)},Q^{(1)}$과 $D^{(2)},Q^{(2)}$라 하면

\deqn{\frac{D^{(1)}}{D^{(2)}}=\sqrt{\frac{Q^{(2)}}{Q^{(1)}}}.}

\inpaper{ko:sec17}{§17}에서 이 비로 두 결합을 비교한다. 나눗셈이 여러 번이면 그 곱을 알아도 개별 제수는 달라질 수 있다. 펌프 식에서는 최종 배수량을 바꾸지 않고도 어느 제수가 달라졌는지 읽을 수 있었다. 같은 방법으로 한 인수가 들어 있는 제수를 모두 찾아낼 수 있을까?

\diheading{ko:sec2}{§2 전체값을 그대로 두고 한 자리씩 살핀다}{제2절}{\textcolor{Teal}{2}\quad 전체값을 그대로 두고 한 자리씩 살핀다}

\disub{ko:sec2.1}{2.1 실험을 시작할 때 아는 것}{2.1 실험을 시작할 때 아는 것}

보존 실험에서는 양수 입력만 사용한다. 계산할 때마다 괄호의 위치는 고정되며 관찰자는 인수의 순서와 각 간격의 연산 기호를 안다. 복원할 대상은 각 나눗셈의 오른쪽 자식이 차지하는 구간 $I_i$다. 시작 자리는 $i+1$이므로 {\bfseries\color{Deep}끝 목록 $(e_i)_{i\in\Delta}$}을 찾으면 된다.

끝 목록을 알아도 $(ab)/c$와 $a(b/c)$는 여전히 구별되지 않는다. 두 식 모두 2번 간격에서 $c$로 나누지만, 나누어지는 수는 각각 $ab$와 $b$다.

실험에 앞서 전체값을 관측해 각 지수의 부호 $s_j$를 알아낸다. 이때는 전체값이 달라져도 된다. 한 인수를 두 배로 했을 때 전체값이 두 배가 되면 $+1$, 절반이 되면 $-1$이다. 정확한 유리수 출력을 읽을 수 있으면 서로 다른 소수를 한꺼번에 대입해도 된다. 각 소수의 지수가 $+1$ 또는 $-1$이므로 기약분수에서 분자에 남은 소수는 양의 지수를, 분모에 남은 소수는 음의 지수를 나타낸다. $L,R$에 $(2,3,5,7)$을 넣으면 모두 $10/21$이어서 $(+,-,+,-)$를 얻는다. 이렇게 얻은 지수의 부호를 입력 순서로 나열한 것이 {\bfseries\color{Deep}출력 부호열}이다.

곱셈과 나눗셈이 놓인 자리와 출력 부호열이 같은 식들을 한 {\bfseries\color{Deep}부류}로 묶는다. 연산 기호열을 고정하면 출력 부호열로 부류가 정해지므로 이때의 부류를 {\bfseries\color{Deep}부호류}라고도 한다. 같은 부류에서는 양수 입력을 어떻게 골라도 전체값이 일치한다.

양수에서 밑이 $e$인 대수(對數) $\log_e$를 취하면 나눗셈은 뺄셈으로 옮겨진다. $L,R$의 일치는 이 변환을 거쳐 Lehtonen과 Waldhauser [\inpaper{ko:ref9}{9}]가 다룬 뺄셈의 괄호 항등식으로 읽을 수 있다. 각 변수를 한 번씩 쓰는 식이 계산하는 함수를 출력에서 찾는 문제 [\inpaper{ko:ref1}{1}]에서는 $L,R$이 한 답으로 모인다. 내부 회로에 값을 넣고 출력을 읽는 실험 [\inpaper{ko:ref2}{2}]도 있다. 여기서는 잎에 값을 넣고, 전체값을 유지하면서 각 나눗셈의 오른쪽 입력을 관찰한다.

만약 사전 측정에서 제수의 정확한 값까지 읽을 수 있다면 각 제수의 분자와 분모에 나타나는 소수만 모아도 구간을 알 수 있다. 여기서는 양수 기준 입력 $x$에서 장치가 각 $D_i(x)$를 내부에 저장하고 그 값은 공개하지 않는다. {\bfseries\color{Deep}보존 실험} 한 번은 다음 조건을 만족하는 양수 배율을 골라 $x'$를 넣고 모든 나눗셈의 응답을 한꺼번에 받는 일이다.

\deqn{x'_j=\lambda_jx_j,\qquad
 \frac{Q(x')}{Q(x)}=\prod_{j=1}^n\lambda_j^{s_j}=1.}

각 간격 $i\in\Delta$의 응답은 기준값과 비교한 변화 비트 $[D_i(x')\ne D_i(x)]$다. 대괄호는 안의 명제가 참이면 1, 거짓이면 0을 뜻한다. 비트는 간격 번호가 작은 것부터 적는다. 어느 회차에서나 처음 저장한 기준값과 비교한다.

\inpaper{ko:sec5.1}{§5.1}에서는 변화 비율 자체를 읽는 경우도 따로 다룬다. 배율을 자유롭게 고를 수 있어도 변화 여부만 읽는 장치는 각 제수에서 한 비트씩 보낸다. 응답에 따라 다음 입력을 정하는 적응식과 모든 입력을 미리 정하는 고정식을 구별한다. 두 경우 모두 비교는 정확하며 같은 기록에서 같은 선택을 하는 전략을 다룬다. 이하에서는 부호 확인과 기준값 저장을 마친 뒤에 수행한 보존 실험의 횟수를 센다. 부호를 미리 알 수 없는 경우는 \inpaper{ko:sec14}{§14}에서 다룬다.

\disub{ko:sec2.2}{2.2 첫 입력이 어느 제수에도 들지 않는다는 사실}{2.2 첫 입력이 어느 제수에도 들지 않는다는 사실}

한 인수를 두 배로 하면 그 인수가 들어 있는 제수들이 변한다. 전체값을 되돌리려고 다른 인수까지 바꾸면 두 변화가 한 제수 안에서 상쇄될 수 있다. 첫 입력은 어느 제수에도 들어가지 않으므로 이때 전체값을 되돌리는 데 쓸 수 있다.

{\bfseries\color{Deep}정리 2.1.} $j>1$에 대해 $x_j$를 두 배로 하고 $x_1$에 $2^{-s_j}$를 곱하자. 나머지 입력을 그대로 두면 전체값은 보존되고, 간격 $i$의 응답은 $[i<j\le e_i]$이다.

{\bfseries\color{Deep}증명.} $k_1=0$이므로 $s_1=1$이다. 전체값에 곱해지는 두 배율은 $2^{s_j}$와 $2^{-s_j}$이다. 한편 직접 제수에는 $x_1$이 들어갈 수 없다. 그 안에 $x_j$가 있으면 이 입력의 지수가 $+1$ 또는 $-1$이므로 제수가 두 배나 절반이 된다. 없으면 그 제수의 입력은 하나도 달라지지 않는다. $\square$

이 실험을 $j=2,\ldots,n$에서 하면 각 나눗셈이 1을 보낸 맨 오른쪽 자리가 그 제수의 끝이다. 두 끝 목록이 다르면 어느 한 자리가 서로 다른 응답을 준다. 거꾸로 끝 목록이 같을 때 모든 보존 실험의 응답이 일치하는지는 \inpaper{ko:sec3}{§3}에서 증명한다.

펌프 식에서 $c$를 두 배로 하고 $a$를 절반으로 줄이면 $L,R$이 모두 $110$을 보낸다. 기준 입력으로 돌아가 $d$와 $a$를 함께 두 배로 하면 $L$은 $001$, $R$은 $111$을 보낸다. 첫 두 제수가 $c$까지 이어진다는 사실은 첫 실험에서 드러나고, 둘 다 $d$까지 이어지는지는 둘째 실험에서 갈린다.

\disub{ko:sec2.3}{2.3 같은 다섯 인수로 만든 세 식}{2.3 같은 다섯 인수로 만든 세 식}

펌프 식의 네 입력 $(a,b,c,d)$를 차례로 $(ab,c,d,e)$로 바꾸어 적으면 $L$에서 $A$, $R$에서 $C$를 얻는다. $A$에서 첫 나눗셈을 $b$에만 적용하고 그 몫에 $a$를 곱하면 $B$가 된다.

\deqn{A=\frac{(ab)/(c/d)}{e},\qquad
 B=\frac{a\bigl(b/(c/d)\bigr)}{e},\qquad
 C=\frac{ab}{c/(d/e)}.}

세 식은 모두 $a\times b\div c\div d\div e$에 괄호를 넣은 것이다. 전체값은 $abd/(ce)$이고 부호는 $(+,+,-,+,-)$다. 나눗셈의 간격은 $2,3,4$이므로 응답 세 자리도 이 순서로 읽는다. 매번 기준 입력으로 돌아와 오른쪽 네 자리 가운데 하나를 두 배로 하고, 그에 맞춰 $a$의 배율을 정한다.

\begin{datatable}
\begin{longtable}{@{}>{\Centering\arraybackslash}p{136.75pt}>{\Centering\arraybackslash}p{95.91pt}>{\Centering\arraybackslash}p{65.99pt}>{\Centering\arraybackslash}p{65.99pt}>{\Centering\arraybackslash}p{65.99pt}@{}}
\toprule
\rowcolor{Pale} {\sffamily\bfseries\color{Deep}두 배로 한 입력} & {\sffamily\bfseries\color{Deep}$a$의 배율} & {\sffamily\bfseries\color{Deep}$A$} & {\sffamily\bfseries\color{Deep}$B$} & {\sffamily\bfseries\color{Deep}$C$} \\
\midrule\endhead
$b$ & $1/2$ & $000$ & $000$ & $000$ \\
\addlinespace[1.5pt]
$c$ & $2$ & $100$ & $100$ & $100$ \\
\addlinespace[1.5pt]
$d$ & $1/2$ & $110$ & $110$ & $110$ \\
\addlinespace[1.5pt]
$e$ & $2$ & $001$ & $001$ & $111$ \\
\bottomrule
\end{longtable}
\end{datatable}

$d$를 바꿨을 때는 세 식 모두 앞의 두 제수가 반응한다. $e$를 바꾸자 $C$에서만 그 두 제수가 다시 반응한다. 따라서 앞의 두 제수는 $A,B$에서 $d$로 끝나고 $C$에서 $e$까지 간다. 이번에는 $d,e$를 함께 두 배로 해 보자. 한 제수가 두 입력을 모두 포함하면 두 변화가 더해질까, 아니면 서로 지워질까?

\diheading{ko:sec3}{§3 여러 자리를 바꿀 때에는 끝의 두 배율만 남는다}{제3절}{\textcolor{Teal}{3}\quad 여러 자리를 바꿀 때에는 끝의 두 배율만 남는다}

\disub{ko:sec3.1}{3.1 한 제수 안에서 두 변화가 지워질 때}{3.1 한 제수 안에서 두 변화가 지워질 때}

기준 입력 $(2,4,2,2,2)$에서 $(4,2,2,4,4)$로 옮긴다. $a,b$의 곱은 8이고 $d/e$는 1로 유지된다. 따라서 세 식 모두 전후의 전체값이 4다. 제수들이 각각 몇 배가 되었는지 계산해 변화 비트와 나란히 적으면 다음과 같다.

\begin{datatable}
\begin{longtable}{@{}>{\Centering\arraybackslash}p{55.63pt}>{\RaggedRight\arraybackslash}p{133.94pt}>{\Centering\arraybackslash}p{83.08pt}>{\Centering\arraybackslash}p{97.93pt}>{\Centering\arraybackslash}p{60.06pt}@{}}
\toprule
\rowcolor{Pale} {\sffamily\bfseries\color{Deep}식} & {\sffamily\bfseries\color{Deep}$D_2,D_3,D_4$} & {\sffamily\bfseries\color{Deep}끝 목록} & {\sffamily\bfseries\color{Deep}변화 비율} & {\sffamily\bfseries\color{Deep}응답} \\
\midrule\endhead
$A$ & $c/d,\ d,\ e$ & $(4,4,5)$ & $(1/2,2,2)$ & $111$ \\
\addlinespace[1.5pt]
$B$ & $c/d,\ d,\ e$ & $(4,4,5)$ & $(1/2,2,2)$ & $111$ \\
\addlinespace[1.5pt]
$C$ & $c/(d/e),\ d/e,\ e$ & $(5,5,5)$ & $(1,1,2)$ & $001$ \\
\bottomrule
\end{longtable}
\end{datatable}

$C$에서 첫 제수가 그대로인 까닭은 바꾼 인수 $d,e$가 모두 그 안에 들어가고 두 변화가 $d/e$에서 상쇄되기 때문이다. 어느 인수가 어디에서 나누는 쪽에 놓이는지 모르는 채로도 이 상쇄를 계산할 수 있을까?

\disub{ko:sec3.2}{3.2 누적 배율로 구간 안의 변화를 읽는다}{3.2 누적 배율로 구간 안의 변화를 읽는다}

{\bfseries\color{Deep}보조정리 3.1.} 간격 $i\in\Delta$의 제수에서 $x_j$의 지수는 $i<j\le e_i$이면 $s_{i+1}s_j$이고 그 밖에서는 0이다. 따라서

\deqn{D_i(x)=\prod_{j=i+1}^{e_i}x_j^{s_{i+1}s_j}.}

{\bfseries\color{Deep}증명.} 이 부분식에서 맨 왼쪽 잎 $x_{i+1}$은 어떤 나눗셈의 오른쪽에도 들어가지 않으므로 지수가 $+1$이다. 이 부분식의 뿌리에서 전체 식의 뿌리까지 올라가며 생기는 부호 변화는 그 안의 모든 잎에 공통이다. 첫 잎의 전체 지수가 $s_{i+1}$이므로 그 공통 인자가 $s_{i+1}$이다. 그 인자를 $s_j$에 다시 곱하면 제수 안의 지수를 얻는다. $\square$

앞에서 $j$번째까지의 입력 변화가 전체값에 곱하는 수를 {\bfseries\color{Deep}누적 배율} $B_j$라 하자.

\deqn{B_0=1,\qquad B_j=\prod_{t=1}^j\lambda_t^{s_t},\qquad B_n=1.}

마지막 등식은 전체값을 보존한다는 조건이다. 식 이름 $B$와 구별하여 누적 배율에는 항상 자리 번호를 붙인다.

{\bfseries\color{Deep}정리 3.2.} 한 번의 보존 실험에서 제수의 변화 비율 $\rho_i$와 변화 비트 $b_i$는

\deqn{\rho_i=\frac{D_i(x')}{D_i(x)}
       =\left(\frac{B_{e_i}}{B_i}\right)^{s_{i+1}},
 \qquad b_i=[B_i\ne B_{e_i}]}

이다. 거꾸로 $B_0=B_n=1$인 임의의 양수열을 누적 배율로 실현할 수 있다.

{\bfseries\color{Deep}증명.} 보조정리 3.1에 따라 두 제수의 비는 구간 안에서 $\lambda_j^{s_j}$를 모두 곱한 뒤 $s_{i+1}$제곱한 값이다. 구간 앞의 인수를 약분하면 그 곱은 $B_{e_i}/B_i$이다. 역수를 취해도 1인지 여부는 그대로다. 거꾸로

\deqn{\lambda_j=(B_j/B_{j-1})^{s_j}}

로 놓으면 $\lambda_j^{s_j}=B_j/B_{j-1}$이므로 앞에서부터 곱하여 지정한 누적 배율을 얻는다. $\square$

방금 실험의 입력 배율은 $(2,1/2,1,2,2)$이고 누적 배율은 $(2,1,1,2,1)$이다. 첫 제수 직전의 $B_2$는 1이다. $A,B$에서는 $B_4=2$와 비교하고 $C$에서는 $B_5=1$과 비교하므로 첫 비트가 갈린다. 이제 \inpaper{ko:sec2}{§2}의 물음에도 답할 수 있다. {\bfseries\color{Deep}같은 부류에서 두 식이 모든 보존 실험에 같은 응답을 보낼 필요충분조건은 두 끝 목록이 일치하는 것이다.} 충분성은 정리 3.2, 필요성은 정리 2.1에서 따른다.

\disub{ko:sec3.3}{3.3 끝에 색을 칠하는 법}{3.3 끝에 색을 칠하는 법}

누적 배율이 같은 자리끼리 같은 색을 준다. 간격 $i$에서 얻는 한 비트는 자리 $i$와 $e_i$의 색이 다른지를 알려 준다. 거꾸로 임의의 정수 색 번호 $u_1,\ldots,u_n$에 대해 $B_j=2^{u_j-u_n}$으로 정하면 마지막 배율이 1이고 비교 결과는 $[u_i\ne u_{e_i}]$다. 이때 색의 수는 서로 다른 누적 배율의 수다. 인수에 직접 곱하는 $\lambda_j$는 이웃한 두 배율로 정해지므로 그 가짓수는 달라질 수 있다.

예를 들어 $h<n$인 한 자리만 $B_h=t\ne1$로 하고 나머지를 모두 1로 둔다. $t>0$이면 $x_h$에 $t^{s_h}$를, $x_{h+1}$에 $t^{-s_{h+1}}$을 곱하면 된다. 간격 $i\in\Delta$에서 응답이 1일 필요충분조건은 $i=h$이거나 $e_i=h$인 것이다. $h$에 나눗셈이 있으면 그 응답을 빼고 나머지 1을 읽어 그 자리에서 끝나는 제수를 모두 얻는다. 펌프 식에서 $c,d$를 함께 두 배로 한 실험이 $h=3$, $t=2$인 경우다. 누적 배율은 $(1,1,2,1)$이고, $L$은 $111$, $R$은 $001$을 보낸다. 3번의 응답은 두 식 모두 1이므로 앞쪽 두 응답에서 $c$로 끝나는 제수가 각각 두 개와 0개임을 읽는다.

{\bfseries\color{Deep}다른 관측 모형에서 읽는 같은 응답.} 두 색에 0과 1을 붙이면 응답은 $u_i\oplus u_{e_i}$다. Rosenkrantz 등 [\inpaper{ko:ref16}{16}]의 네트워크에서 $e_i$로부터 $i$로 신호가 오고, $i$가 그 신호와 자기 색의 배타적 논리합을 내도록 정하면 한 번의 관측이 일치한다.

색이 몇 가지든 Arad 등 [\inpaper{ko:ref17}{17}, §3]이 다룬 방식으로 위반한 조건의 번호를 읽을 수도 있다. 자리 $i$에 색 $c$를 주면 $y_{i,c}=1$, 아니면 0이라 쓰고, 각 나눗셈과 색에 대해 절 $(\neg y_{i,c}\lor\neg y_{e_i,c})$을 둔다. 이 절이 거짓이 되는 때는 두 자리가 모두 $c$일 때다. 따라서 위반 목록에는 응답이 0인 $i$마다 $(i,u_i)$가 한 번씩 나타난다. 여기서 한 자리에 줄 수 있는 색은 하나다. 어떤 자리의 색을 바꾸면 그 자리에서 시작하는 제수와 그 자리에 닿는 제수의 응답이 함께 바뀔 수 있다. 이 제약 아래에서 모든 $e_i$를 알아내는 데 필요한 횟수를 \inpaper{ko:sec6}{§§6}–7에서 구한다.

\disub{ko:sec3.4}{3.4 각 응답이 달라도 미리 아는 곱}{3.4 각 응답이 달라도 미리 아는 곱}

같은 괄호식에 두 양수 입력 $x,x'$를 넣자. 두 전체값이 달라도 정리 1.2의 $D=N_0$와 $\Pi=QD^2$에서

\deqn{\prod_{i\in\Delta}\rho_i
 =\frac{N_0(x')}{N_0(x)}
 =\prod_{j:s_j=-1}\lambda_j
 =\sqrt{\frac{\Pi(x')}{\Pi(x)}\,\frac{Q(x)}{Q(x')}}}

를 얻는다. 예컨대 펌프 식에서 $b$만 두 배로 하면 입력의 곱은 두 배가 되고 전체값은 절반이 되어 변화 비율의 곱은 $\sqrt{2\cdot 2}=2$다.

전체값을 보존한 실험에서는 제곱근 안에 입력 곱의 비만 남는다. \inpaper{ko:sec3.1}{§3.1}의 세 식은 그 비가 4여서 변화 비율의 곱은 모두 2다. 입력 곱까지 보존하면 변화 비율의 곱은 1이다. 이 경우 제수 하나만 변할 수 없고, 정확히 둘만 변한다면 두 비율은 서로 역수다. 부호열과 입력 배율을 정하면 같은 부류의 모든 후보에서 비율의 곱이 같다. 따라서 이 곱으로는 후보를 가릴 수 없다. 그렇다면 변한 제수의 개수가 홀수인지 짝수인지만 알아도 구별되는 경우가 있을까? \inpaper{ko:sec10}{§§10}–12에서 이 물음을 다룬다.

\inpaper{ko:sec3.1}{§3.1}의 실험에서는 $C$를 가려냈다. 남은 $A,B$를 비교하면 세 제수는 하나씩 짝을 지어 모두 일치하지만, 첫 나눗셈의 왼쪽에는 $A$에서 $ab$가, $B$에서 $b$만 놓인다. 끝 목록을 다 알아냈을 때 어디까지가 한 부분식으로 정해질까?

\diheading{ko:sec4}{§4 끝 목록이 허용하는 나무와 꼭 생기는 부분식}{제4절}{\textcolor{Teal}{4}\quad 끝 목록이 허용하는 나무와 꼭 생기는 부분식}

\disub{ko:sec4.1}{4.1 뒤에 연 제수를 먼저 닫는다}{4.1 뒤에 연 제수를 먼저 닫는다}

자리 $1,\ldots,n$을 왼쪽부터 늘어놓고 각 $i\in\Delta$에서 $e_i$로 간선을 긋는다. $i\to e_i$가 나타내는 제수는 $i$의 바로 뒤에서 시작한다. 두 간선 $i\to j$와 $j\to h$는 $j$에서 만나지만 둘이 나타내는 구간은 서로 겹치지 않는다. 간격 $j$에도 나눗셈이 있고 $i<j<e_i$이면 그 나눗셈은 첫 제수 안에 있으므로 $e_j\le e_i$다. 따라서 $i<j<e_i<e_j$인 교차는 일어나지 않는다.

곱셈 자리에서도 오른쪽 자식이 끝나는 번호를 기록해 {\bfseries\color{Deep}전체 목록} $(f_1,\ldots,f_{n-1})$을 만들자. $i\in\Delta$이면 $f_i=e_i$이다.

{\bfseries\color{Deep}보조정리 4.1.} 전체 목록이 한 이진나무를 나타낼 필요충분조건은

\deqn{i<f_i\le n,\qquad i<j<f_i\ \Longrightarrow\ f_j\le f_i}

이다. 이 조건을 만족하는 목록에는 나무가 하나씩 대응한다.

{\bfseries\color{Deep}증명.} 필요성은 오른쪽 자식의 두 잎 사이에 놓인 간격이 모두 그 자식 안에 있다는 데서 따른다. 역으로 잎이 둘 이상이면 $f_{n-1}=n$이므로 $f_h=n$인 가장 작은 $h$를 잡을 수 있다. $i<h$에 대해 $h<f_i<n$이면 $f_h\le f_i$여야 하므로 모순이고, $f_i=n$은 $h$의 최소성에 어긋난다. 따라서 $i<h$에서는 $f_i\le h$이다. 이제 $[1,h]$와 $[h+1,n]$에서 같은 절차로 나무를 만들고 간격 $h$의 연산으로 두 나무를 묶는다. 한 잎에 이르면 멈춘다. 어느 나무에서도 뿌리의 오른쪽 끝은 $n$이고 그 왼쪽 부분의 끝은 뿌리 간격을 넘을 수 없으므로 매 단계에서 뿌리 간격은 이렇게 고른 $h$로 유일하게 정해진다. $\square$

전체 목록의 간선은 $n$을 뿌리로 하는 또 하나의 나무를 이룬다. 각 $i<n$에서 출발해 더 큰 번호로 계속 가면 반드시 $n$에 닿는다. 각 부분나무의 번호가 연속한다는 것은 위 증명에서 왼쪽 나무의 뿌리 $h$를 오른쪽 나무의 뿌리 $n$에 첫 자식으로 붙여 보면 알 수 있다. 자식을 왼쪽부터 읽고 부모를 마지막에 읽는 후위 순서가 $1,\ldots,n$이다. 이 나무의 꼭짓점은 원식의 입력 자리에 해당한다.

\disub{ko:sec4.2}{4.2 출력 부호에서 정해지는 도착 수의 홀짝}{4.2 출력 부호에서 정해지는 도착 수의 홀짝}

실제 제수의 간선으로 돌아가자. 자리 $j$에 도착하는 간선 수를 $c_j$, 그 자리에서 출발하는 수를 $d_j=[j\in\Delta]$라 한다. $j$를 읽은 뒤 그 자리에서 끝나는 제수를 닫고, 다음 간격이 나눗셈이면 새 제수를 연다. 늦게 연 제수를 남겨 둔 채 먼저 연 제수를 앞에서 닫으면 두 간선이 교차한다. 따라서 닫는 수만 알면 열어 둔 출발점을 스택 맨 위에서부터 꺼내 끝을 붙일 수 있다. 여럿이 한 곳에서 닫힐 때도 이 순서를 쓴다.

\deqn{k_1=0,\qquad k_{j+1}=k_j-c_j+d_j\quad(j<n),\qquad c_n=k_n.}

따라서 $k_j=\sum_{i<j}(d_i-c_i)$이다. 순수 나눗셈에서는 순서 나무의 자식 수가 곧 $c_j$다. 이진나무를 좌우로 반사하고 순서 나무의 후위 순서를 거꾸로 읽어, 새 번호 $0\le i<n$에서 왼쪽 깊이를 $\delta_i=k_{n-i}$, 자식 수를 $b_i=c_{n-i}$라 쓰자. 이 문단에서 $b_i$는 자식 수를 나타낸다. 전체 자식 수가 $n-1$이므로

\deqn{\delta_i=n-i-1-\sum_{j<n-i} c_j
        =\sum_{h=0}^i b_h-i.}

이렇게 번호를 맞추면 Hein과 Huang [\inpaper{ko:ref13}{13}, 명제 2.6, 2.10–2.11]의 왼쪽 깊이와 자식 수 배열을 얻는다. 따라서 순수 나눗셈에서 실험 전에 같은 부호열로 묶은 나무들은 그 논문의 $k=2$인 동치류를 이룬다. 실험을 하면 각 $i$에서 부모로 삼을 수 있는 $e_i$가 다시 좁혀진다. 그때 남는 끝들을 \inpaper{ko:sec8.8}{§8.8}에서 구한다. 먼저 곱셈이 섞여도 부호에서 무엇을 읽을 수 있는지 살펴보자.

거꾸로 $j<n$에서 $0\le c_j\le k_j$인 정수들을 골라 깊이의 점화식을 따르고 마지막에 $c_n=k_n$으로 두면 스택이 도중에 모자라지 않는다. 얻은 간선은 교차하지 않고, 빠진 곱셈 자리마다 $i\to i+1$을 더해도 교차가 생기지 않는다. 보조정리 4.1로 실제 괄호식을 얻는다.

이제 $p_j=c_j\bmod 2$라 하면

\deqn{s_{j+1}=s_j(-1)^{d_j-p_j}\quad(j<n),\qquad p_n=[s_n=-1].}

따라서 기호와 부호가 주어지면 모든 $p_j$가 정해진다. 순수 나눗셈에서는 $j<n$에 대해 $p_j=[s_j=s_{j+1}]$이다. 펌프 식 $L$의 도착 수는 $(0,0,2,1)$이고 $R$에서는 $(0,0,0,3)$이다. 부호에서 읽은 홀짝은 두 경우 모두 $(0,0,0,1)$이다. 한편 $n\ge2$일 때 둘째 자리에는 첫 간선 하나만 올 수 있으므로 $c_2=p_2$다. 셋째 자리부터 비로소 짝수인 도착 수 0과 2가 갈린다.

\disub{ko:sec4.3}{4.3 곱셈 자리에 가상 간선을 붙인다}{4.3 곱셈 자리에 가상 간선을 붙인다}

곱셈 자리 $i$에 붙인 $i\to i+1$을 {\bfseries\color{Deep}가상 간선}이라 하자. 완성한 목록의 모든 기호를 나눗셈으로 읽으면 실제 제수의 구간은 그대로이고 새 제수마다 한 잎만 들어간다. 따라서 새 부호는 $\widetilde s_1=s_1$이고 $j>1$에서

\deqn{\widetilde s_j=s_j(-1)^{1-d_{j-1}}}

이다. 보조정리 4.1에서 얻은 나무가 원래 곱셈을 묶은 모양까지 유지할 필요는 없다.

{\bfseries\color{Deep}따름정리 4.2.} 순수 나눗셈의 끝을 찾는 변화 비트 실험은 같은 횟수와 같은 색 수로 혼합식에 적용할 수 있다.

{\bfseries\color{Deep}증명.} $\widetilde s$에 대해 순수 나눗셈의 전략이 지정한 색칠을 받는다. 그 색칠을 실제 입력 배율로 바꿀 때는 원식의 $s$를 쓴다. 정리 3.2에 의해 실제 간선의 비트는 양쪽에서 같고, 가상 간선의 비트는 이웃한 두 색을 비교해 미리 채운다. 이로써 순수 나눗셈의 전략이 다음 입력을 정할 때 필요한 응답을 모두 얻는다. 마지막에 가상 간선을 지우면 실제 끝만 남는다. $\square$

예컨대 $a/(bc)$에서 누적 배율 $(1,2,1)$을 만들려면 입력 배율은 $(1,1/2,2)$다. 가상 간선을 더한 $a/(b/c)$에서는 같은 누적 배율에 $(1,1/2,1/2)$가 든다. 첫 제수는 두 경우 모두 변하지 않는다. 가상 간선은 실험을 설계하는 데만 쓰며 \inpaper{ko:sec1}{§1}의 제수 곱에 넣지 않는다.

\disub{ko:sec4.4}{4.4 두 대표 나무가 정하는 범위}{4.4 두 대표 나무가 정하는 범위}

한 부류에서 끝 목록 하나를 복원했다고 하자. 곱셈 자리의 오른쪽 자식을 어디까지 늘릴 수 있을까? 작은 대표에서는 곱셈의 오른쪽을 한 잎에서 끝내고, 큰 대표에서는 그 곱셈을 감싸는 가장 안쪽 제수의 끝까지 늘린다. 감싸는 제수가 없으면 마지막 잎까지 간다. 두 전체 목록을 $f^-,f^+$라 쓰자. 나눗셈 자리에서는 $f_i^-=f_i^+=e_i$이고 곱셈 자리에서는

\deqn{f_i^-=i+1,\qquad
 f_i^+=\min\bigl(\{e_j:j\in\Delta,\ j<i<e_j\}\cup\{n\}\bigr).}

{\bfseries\color{Deep}정리 4.3.} 입력 순서와 연산 기호를 고정하고, 주어진 제수 목록을 실현하는 나무가 적어도 하나 있다고 하자. 이 목록과 양립하는 나무는 타마리 순서에서 $f^-$와 $f^+$ 사이의 구간을 이룬다. 잎 구간 $[u,v]$가 이들 모두에서 한 부분식을 이룰 필요충분조건은 두 대표 나무에서 모두 부분식을 이루는 것이다.

{\bfseries\color{Deep}증명.} 작은 목록의 한 잎짜리 오른쪽 자식은 다른 구간과 교차하지 않는다. 큰 목록에서 $i<j<f_i^+$라 하자. $f_i^+<n$이면 그 끝을 정한 실제 제수가 간격 $j$도 감싼다. 따라서 $j$가 곱셈이든 나눗셈이든 $f_j^+\le f_i^+$이다. $f_i^+=n$이면 부등식은 자명하다. 두 목록 모두 보조정리 4.1의 조건을 만족한다. 양립하는 임의의 목록에는 $f_i^-\le f_i\le f_i^+$가 성립하고, 거꾸로 이 사이에 있는 유효한 목록은 모든 나눗셈의 끝을 지킨다. 오른쪽 괄호 함수를 좌표별로 비교하는 타마리 순서 [\inpaper{ko:ref5}{5}, \inpaper{ko:ref7}{7}]에서 바로 이 집합이 한 구간이다. 잎을 0부터 세는 문헌 [\inpaper{ko:ref5}{5}]의 함수 $E$와 여기의 번호 사이에는 $f_i=E(i)+1$의 관계가 있다. 예컨대 펌프 식의 첫 간격에서 $L,R$의 $E(1)$은 각각 2와 3이므로 여기서 쓰는 끝 $e_1$은 3과 4다.

한 나무에서 $[u,v]$가 부분식일 조건은 다음 두 가지다.

\deqn{\bigl(u=1\ \text{또는}\ f_{u-1}\ge v\bigr),
 \qquad f_i\le v\quad(u\le i<v).}

실제로 $u>1$이면 $u$에서 시작하는 부분식은 간격 $u-1$의 오른쪽 자식 안에 놓이고, 부분식 내부의 연산은 모두 $v$까지 끝나야 한다. 거꾸로 첫 조건에 따라 $u=1$이면 전체 나무에서, 그 밖에는 간격 $u-1$의 오른쪽 자식에서 출발한다. 현재 나무의 끝이 $v$를 넘으면 둘째 조건에 의해 뿌리 간격이 $v$ 이상이다. 왼쪽 자식으로 내려가면 시작은 $u$이고 끝은 여전히 $v$ 이상이면서 더 작아진다. 반복하면 정확히 $[u,v]$에 닿는다. 첫 조건은 작은 대표에서, 둘째 조건은 큰 대표에서 성립하면 그 사이의 모든 나무에서도 성립한다. $\square$

\disub{ko:sec4.5}{4.5 어느 한 나무에서라도 가능한가}{4.5 어느 한 나무에서라도 가능한가}

어느 한쪽 대표에서만 묶이는 구간이라면 그 두 나무에서 이미 두 경우를 모두 볼 수 있다. 두 대표에서 모두 빠진 구간은 어떨까? 예컨대 곱만 있는 네 잎의 두 대표는 $((ab)c)d$와 $a(b(cd))$다. 어느 쪽에도 없는 $bc$가 $(a(bc))d$에는 있다.

{\bfseries\color{Deep}명제 4.4.} $[u,v]$를 한 부분식으로 갖는 나무가 적어도 하나 존재할 필요충분조건은 다음 두 경우에 해당하는 실제 나눗셈 $i$가 하나도 없는 것이다.

\begin{datatable}
\begin{longtable}{@{}>{\RaggedRight\arraybackslash}p{160.04pt}>{\RaggedRight\arraybackslash}p{292.20pt}@{}}
\toprule
\rowcolor{Pale} {\sffamily\bfseries\color{Deep}불가능한 위치 관계} & {\sffamily\bfseries\color{Deep}부분식이 생기지 않는 이유} \\
\midrule\endhead
$i<u\le e_i<v$ & $u$가 속한 제수가 $v$에 이르기 전에 끝난다. \\
\addlinespace[1.5pt]
$u\le i<v<e_i$ & 내부 연산의 오른쪽 자식이 $v$ 너머까지 간다. \\
\bottomrule
\end{longtable}
\end{datatable}

{\bfseries\color{Deep}증명.} 첫 경우에는 $u$에서 시작하는 부분식이 간격 $i$를 포함하지 않으므로 그 오른쪽 자식 안에 머물러야 한다. 둘째 경우에는 부분식 안에서 연산을 마칠 수 없다. 역으로 둘 다 없으면 작은 대표에서 시작한다. $u=1$이거나 간격 $u-1$이 나눗셈이면 정리 4.3의 두 조건이 이미 성립한다. 간격 $u-1$이 곱셈이면 그 끝만 $v$로 늘린다. 새 간선과 바깥 간선의 교차는 첫 경우가, 안쪽 간선과의 교차는 둘째 경우가 배제한다. 나머지 곱셈은 오른쪽 자식이 한 잎이라서 교차할 수 없다. 따라서 바꾼 목록도 유효하고 두 조건을 만족한다. $\square$

\Needspace{195pt}\par\noindent\makebox[\linewidth][c]{\includegraphics[width=.93\linewidth]{fig1.pdf}}\par

\capline{그림 4.1. 아래 호는 2번(실선), 3번(긴 점선), 4번(짧은 점선)에서 출발한 제수의 끝을 잇는다. 가운데 나무에서만 주황색 마디가 세 잎 $b,c,d$를 묶는다.}

세 식의 각 나무를 같은 순서로 읽어 보자. 아래 표의 첫 열은 각 연산을 괄호로 묶은 나무이고, 두 번째 열은 곱셈 자리까지 포함한 끝 목록이다. 마지막 열에서는 같은 세 잎 $b,c,d$를 따라간다.

\begin{datatable}
\begin{longtable}{@{}>{\RaggedRight\arraybackslash}p{130.03pt}>{\Centering\arraybackslash}p{81.54pt}>{\RaggedRight\arraybackslash}p{138.87pt}>{\RaggedRight\arraybackslash}p{87.40pt}@{}}
\toprule
\rowcolor{Pale} {\sffamily\bfseries\color{Deep}나무} & {\sffamily\bfseries\color{Deep}$f$} & {\sffamily\bfseries\color{Deep}실제 제수 간선} & {\sffamily\bfseries\color{Deep}$[2,4]$} \\
\midrule\endhead
$A=((ab)/(c/d))/e$ & $(2,4,4,5)$ & $2\to4,\ 3\to4,\ 4\to5$ & 묶이지 않음 \\
\addlinespace[1.5pt]
$B=(a(b/(c/d)))/e$ & $(4,4,4,5)$ & $2\to4,\ 3\to4,\ 4\to5$ & $b/(c/d)$ \\
\addlinespace[1.5pt]
$C=(ab)/(c/(d/e))$ & $(2,5,5,5)$ & $2\to5,\ 3\to5,\ 4\to5$ & 묶이지 않음 \\
\bottomrule
\end{longtable}
\end{datatable}

$A,B$가 공유하는 제수 목록에서 작은 대표는 $A$이고 큰 대표는 $a((b/(c/d))/e)$다. $B$는 그 사이에 놓인다. 이 목록에서 $[3,4]$는 직접 제수라서 필수이고 $[2,4]$는 선택할 수 있다. $[4,5]$를 묶으려 하면 $2<4\le4<5$여서 첫 금지 조건에 걸린다. $C$의 목록에서 $[2,4]$를 묶으려 하면 $2\le2<4<5$여서 둘째 조건에 걸린다. \inpaper{ko:sec15}{§15}에서는 한 구간을 떼어 같은 기호로 다시 계산할 때 이 구별이 어떤 역할을 하는지 살핀다.

\disub{ko:sec4.6}{4.6 목록에서 두 나무를 만드는 계산량}{4.6 목록에서 두 나무를 만드는 계산량}

끝 목록을 받은 뒤에는 가능한 괄호식을 열거할 필요가 없다. 먼저 모든 $i\in\Delta$에 대해 $i<e_i\le n$인지 확인한다. 각 자리에서 끝나는 실제 제수의 수를 한 번 세고, 왼쪽부터 그 수만큼 스택에서 꺼낸 뒤 그 자리가 나눗셈이면 새 간선을 넣는다. 꺼낼 때 기록된 끝이 현재 자리인지 대조하면 교차도 검출한다. 곱셈 자리에서는 꺼낸 뒤에 맨 위에 남은 제수의 끝이 $f_i^+$이고, 비어 있으면 $n$이다. 작은 대표의 끝은 즉시 정해진다.

전체 목록에서 나무를 만들 때는 현재까지 읽은 부분식을 저장한다. 간격 $i$에 이르면 왼쪽 부분식의 뿌리와 연산 기호 및 $f_i$를 스택에 넣고 다음 잎으로 새 부분식을 시작한다. 현재 잎에서 끝나는 항목은 다음 간격으로 넘어가기 전에 위에서부터 모두 꺼내 그때의 오른쪽 부분식과 결합한다. 간격마다 넣고 꺼내는 일이 한 번씩이므로 두 대표를 만드는 데 시간과 저장 공간이 각각 $O(n)$ 든다. 한 구간이 반드시 부분식을 이루는지는 두 목록에 정리 4.3을 적용해 판정한다. 구간 내부의 간격들을 훑고, 구간 직전에 간격이 있으면 그 끝도 확인한다. 가능성까지 판정하려면 명제 4.4에 따라 실제 간선을 한 번 더 훑으면 된다. 전체 판정 시간은 $O(n)$이다.

이 계산량은 끝 목록을 알고 나서 드는 비용이다. 그 목록을 얻기 위해서는 얼마나 많은 실험이 필요한가? 정리 3.2에서 제수가 몇 배가 되었는지까지 읽을 때와, 단지 변했는지만 읽을 때를 차례로 보자.

\diheading{ko:sec5}{§5 값을 얼마나 정밀하게 읽어야 하는가}{제5절}{\textcolor{Teal}{5}\quad 값을 얼마나 정밀하게 읽어야 하는가}

전체값을 유지하며 입력을 바꾸어 보자. 각 제수의 배율을 정확히 읽으면 한 번에 끝을 모두 찾는다. 같은 실험에서 제수가 변했는지만 기록해도 끝을 알아낼 수 있을까?

\disub{ko:sec5.1}{5.1 누적 배율의 같고 다름}{5.1 누적 배율의 같고 다름}

\inpaper{ko:sec4.1}{§4.1}에서 제수의 끝을 간선 $i\to e_i$로 나타냈다. 보조정리 4.1에 의해 $i<j<e_i<e_j$인 교차는 일어날 수 없다. \inpaper{ko:sec5}{§§5}–8에서 $c_j$는 누적 배율 $B_j$의 색이다. \inpaper{ko:sec4}{§4}에서 같은 기호로 나타낸 도착 수는 여기서 색과 구별해 따로 표기한다. 제수의 변화 비율과 응답은 각각 다음과 같다.

\deqn{\rho_i=(B_{e_i}/B_i)^{s_{i+1}},\qquad b_i=[c_i\ne c_{e_i}].}

정수로 적은 임의의 색칠을 실제 배율로 바꿀 때에는 $B_0=1$을 먼저 두고 다음 식을 쓴다.

\deqn{B_j=2^{c_j-c_n},\qquad \lambda_j=(B_j/B_{j-1})^{s_j}\quad(1\le j\le n).}

{\bfseries\color{Deep}제수의 배율을 정확히 읽을 때.} $B_j=2^{j-n}$을 $1\le j\le n$에 주고 $B_0=1$로 둔다. $i$에서 읽은 배율을 $\rho_i$라 하면 \deqn{e_i=i+s_{i+1}\log_2\rho_i.} 이 한 회로 모든 끝을 찾지만 첫 입력을 $2^{1-n}$배로 줄여야 한다. 입력의 변화를 작게 유지하려면 $B_j=(2n-j)/n$으로 정해도 된다. $1\le j\le n$에서 이 값들은 모두 다르고 $1\le B_j<2$여서 입력 배율은 $1/2$와 2 사이의 유리수다. $B_i\rho_i^{s_{i+1}}$와 같은 값을 가진 자리가 곧 $e_i$다. 이웃한 두 값의 간격이 $1/n$이므로 이 식으로 추정한 {\bfseries\color{Deep}누적 배율}의 절대오차가 $1/(2n)$ 미만이면 가장 가까운 자리로 복원할 수 있다.

{\bfseries\color{Deep}변화 여부만 읽을 때.} 위의 두 설계에서는 어느 제수나 1을 보낸다. 출발점의 색과 같은 색이 그 뒤에 한 번도 나오지 않기 때문이다. 어느 제수가 그대로인지 살펴 끝을 가리려면 여러 자리에 같은 색을 써야 한다. 뒤에서 쓸 세 색을 $0,1,2$로 두면 $B_0=B_n$이므로 첫 입력까지 포함해 $\lambda_j$와 $\rho_i$는 모두 $1/4,1/2,1,2,4$ 가운데 하나다. 제수가 바뀌면 비율은 1에서 적어도 $1/2$ 떨어진다. 따라서 설계한 입력 배율을 정확히 가하고 {\bfseries\color{Deep}제수 비율}의 절대오차가 $1/4$ 미만이면, 측정값과 1의 차가 $1/4$ 미만일 때만 0으로 읽으면 된다. 오차 $1/4$를 허용하면 측정값 $3/4$는 실제 비율 $1/2$와 1 양쪽에서 나올 수 있다.

입력의 허용 범위가 $[1/\alpha,\alpha]$로 더 좁아도 $\alpha>1$이면 위 식의 밑 2를 $1<\beta\le\sqrt\alpha$로 바꿀 수 있다. 정확한 비교에서 응답은 그대로지만 $\beta$를 1에 가깝게 잡을수록 변한 비율과 1 사이의 최소 간격 $1-\beta^{-1}$은 좁아진다.

\disub{ko:sec5.2}{5.2 두 색으로 끝자리에 번호를 붙인다}{5.2 두 색으로 끝자리에 번호를 붙인다}

두 색이면 응답이 0일 때 출발색을, 1일 때 다른 색을 끝의 색으로 읽는다. 1번 자리에서 닫히는 간선은 없고 2번 자리에는 1번 간선 하나만 닿을 수 있으므로, 2번에서 닫히는지는 도착 수의 홀짝에서 이미 안다. 따라서 $3,\ldots,n$에 서로 다른 이진 주소를 붙이고 한 번에 한 열씩 칠한다. 1·2번에는 아무 주소나 주어도 된다. $n\ge3$이면 $\lceil\log_2(n-2)\rceil$회로 충분하다.

이진 주소의 각 열에서 3번부터 $n$번까지 숫자가 1인 자리들을 한 집합으로 묶는다. 이 범위에서 서로 다른 두 자리를 택하면, 둘 중 한 자리만 들어 있는 집합이 적어도 하나 있다. 이것이 Katona [\inpaper{ko:ref3}{3}]의 분리계다. 여기서는 출발색을 알기 때문에 응답 한 비트로 끝자리가 해당 집합에 속하는지 알 수 있다.

가령 6인수에서 3·4·5·6번에 00, 01, 10, 11을 준다. 출발점의 주소가 01이고 그 제수가 차례로 1과 0을 보내면 끝의 주소는 11이다. 첫 회의 변화에서 첫 자릿수가 바뀌고 둘째 회의 무변화에서 둘째 자릿수가 보존된다. 이 제수는 6번에서 끝난다.

\disub{ko:sec5.3}{5.3 실험 횟수의 기준}{5.3 실험 횟수의 기준}

이제 \inpaper{ko:sec2}{§2}에서 인수의 순서와 연산 기호열, 출력 부호열을 알아낸 뒤부터 횟수를 센다. 각 회에는 전체값을 보존하는 양의 입력 배율을 정하고 모든 나눗셈에서 변화 비트를 동시에 읽는다. 관측은 정확하다고 가정한다. 다음 회의 배율을 지금까지 받은 응답에 따라 선택할 수 있으며, 같은 정보에서는 같은 선택을 하는 결정적 전략을 다룬다.

전략은 주어진 자료가 같은 후보 중 어느 것이 실제 식이든 각 나눗셈의 오른쪽 피연산 구간을 복원해야 한다. $q$회로 모든 식의 복원을 보장하는 최대 입력 수를 $N(q)$, 길이 $n$에서의 최악 최소 횟수를 $W(n)$이라 쓰자.

실험마다 쓴 색 수는 그 회의 서로 다른 누적 배율 수다. 두 색을 넘게 쓸 수 있는 회차를 자유 회차라 하자. 어느 응답 경로에서도 자유 회차가 $k$번을 넘지 않을 때의 보장 길이를 $N(q,k)$로 쓴다. 따라서 $N(q)=N(q,q)$이다. 기호열과 부호열을 보고 모든 색칠을 첫 응답 전에 정하는 경우의 보장 길이는 $N_{\mathrm{fixed}}(q)$로 따로 표시한다.

한 회에 두 제수에서 한 비트씩 받으면 기록은 최대 네 가지다. 두 제수의 끝이 함께 움직일 때도 네 가지가 모두 나올까?

\diheading{ko:sec6}{§6 두 제수가 함께 끝날 때 생기는 한계}{제6절}{\textcolor{Teal}{6}\quad 두 제수가 함께 끝날 때 생기는 한계}

\disub{ko:sec6.1}{6.1 두 응답과 세 갈래}{6.1 두 응답과 세 갈래}

나눗셈만 있고 $e_1=e_2=t$, 나머지는 $e_i=i+1$인 가족을 보자. $t=3,\ldots,n$이 모두 가능하다. 처음 두 나눗셈을 $x_1\div(x_2\div U)$로 묶고 $U$에 3번부터 $t$번까지의 좌결합을 넣은 뒤 나머지를 앞에서부터 나누면 된다. 공통 끝 $t$가 움직이면 각 자리의 도착 수가 짝수만큼 변하므로 출력 부호는 그대로다. 실제로 전체값은 항상 \deqn{Q=\frac{x_1x_3}{x_2\prod_{j=4}^n x_j}} 이고 실수에서의 정의역도 $x_2,\ldots,x_n$이 모두 0이 아닌 경우로 같다.

이 부호류에 속하는 모든 목록이 위와 같은 꼴이다. $n\ge4$일 때 2·3번의 도착 수는 짝수이고 4번부터 마지막 직전까지는 홀수라서 바로 앞에서 연 간선 하나가 반드시 닫힌다. 마지막 간선도 끝이 정해져 있다. 이를 빼면 1·2번 간선만 남고 두 개씩 닫혀야 하므로 공통 끝을 갖는다. $n=3$이면 그 끝은 3뿐이다.

공통 끝을 옮겨도 첫 두 비트만 달라질 수 있다. 두 출발색이 다르면 끝의 색은 첫째와 같거나, 둘째와 같거나, 둘과 모두 다르다. 두 출발색이 같으면 두 비트가 함께 바뀌어 두 갈래만 생긴다. 각 경로에서 다음 실험을 새로 골라도 한 회에 많아야 세 갈래이므로 $q$회에는 $3^q$개까지 구별할 수 있다.

예컨대 다섯 입력을 모두 1에서 시작해 차례로 $(1,1/2,2,2,2)$배로 바꾸면 누적 배율은 $(1,2,4,2,1)$이다. 공통 끝이 3·4·5일 때 첫 두 제수는 각각 $(1/4,2)$, $(1/2,1)$, $(1,1/2)$가 되어 응답 $11,10,01$이 한 번씩 나온다. 두 출발색을 0과 1로 쓰면 이 세 경우가 어떻게 생기는지 보인다.

\begin{datatable}
\begin{longtable}{@{}>{\Centering\arraybackslash}p{168.56pt}>{\RaggedLeft\arraybackslash}p{129.56pt}>{\RaggedLeft\arraybackslash}p{146.92pt}@{}}
\toprule
\rowcolor{Pale} {\sffamily\bfseries\color{Deep}공통 끝의 색} & {\sffamily\bfseries\color{Deep}첫 제수} & {\sffamily\bfseries\color{Deep}둘째 제수} \\
\midrule\endhead
0 & 0 & 1 \\
\addlinespace[1.5pt]
1 & 1 & 0 \\
\addlinespace[1.5pt]
그 밖의 색 & 1 & 1 \\
\bottomrule
\end{longtable}
\end{datatable}

이 표를 거꾸로 읽으면 후보들을 원하는 세 무리로 가를 수 있다. 각 무리의 자리에 0, 1, 2를 차례로 주면 된다. 이 부류에서 공통 끝 하나를 찾는 문제는 Cicalese와 Vaccaro [\inpaper{ko:ref18}{18}]가 설명한 오류 없는 다진 탐색의 삼진 경우에 해당한다. 각 후보에 서로 다른 삼진 주소를 주고 매회 한 자릿수씩 칠하면 표에서 그 숫자를 읽는다. 따라서 이 부류의 최솟값은 정확히 $\lceil\log_3(n-2)\rceil$회다. 입력을 절반으로 줄이거나 그대로 두거나 두 배로만 늘려도 이 횟수에 도달한다. 빈 주소 하나로 시작한 목록 $G_0$에서 반사 그레이 코드 [\inpaper{ko:ref4}{4}, §3.19]를 따라 \deqn{G_{r+1}=\big(2G_r,\ 1\,\mathrm{rev}(G_r),\ 0G_r\big)} 로 늘린다. 각 숫자는 목록의 모든 주소 앞에 붙이고 $\mathrm{rev}$는 목록의 순서를 뒤집는다. 이웃한 주소는 세 부분이 맞닿는 곳에서도 한 자릿수만 1만큼 다르고 마지막 주소는 전부 0이다. 필요한 길이의 목록에서 마지막 $n-2$개를 3번부터 놓고 1번은 모두 0, 2번은 모두 1로 칠하면 \inpaper{ko:sec5.1}{§5.1}에서 이웃한 지수의 차가 1을 넘지 않는다.

\inpaper{ko:sec2.2}{§2.2}의 한 자리 검사만 응답 전에 고르면 사정이 달라진다. $t$와 $t+1$을 구별할 검사는 $t+1$의 포함 여부를 묻는 것뿐이다. 따라서 4번부터 $n$번까지 $n-3$회가 필요하다. 이 검사들로 모든 부류에서도 충분하다. 변화가 있던 가장 큰 번호가 끝이며 한 번도 변하지 않은 제수는 2번에서 닫히는 경우를 먼저 가려 내면 3번에서 끝난다.

이 가족에 두 색만 쓰면 한 회에 많아야 두 갈래다. \inpaper{ko:sec5.2}{§5.2}와 합쳐 최악 최소 횟수는 정확히 $\lceil\log_2(n-2)\rceil$이다. 자유 회차를 섞으면 \deqn{n-2\le 2^{q-k}3^k} 가 필요하다. 이때 자유 회차를 어느 순서로 쓰는지는 응답에 따라 달라져도 좋다.

이를 두 종류의 주소로 확인하자. 후보 $t$를 찾을 때까지 두 색으로 제한한 회차에서는 갈래를 이진으로, 자유 회차에서는 삼진으로 적는다. 실제로 생긴 갈래가 더 적으면 남은 숫자는 비워 둔다. 두 주소의 길이를 $a_t,b_t$라 하자. 서로 다른 두 후보가 처음 갈리는 회차까지는 실험 순서가 같으므로 그 회차에 해당하는 주소의 같은 자리에서 두 숫자가 다르다. 따라서 이진과 삼진의 두 주소에 대한 크라프트 부등식 [\inpaper{ko:ref19}{19}, 정리 1]은 \deqn{1\ \ge\ \sum_{t=3}^n 2^{-a_t}3^{-b_t}\ \ge\ (n-2)2^{-(q-k)}3^{-k}} 를 준다. 둘째 부등식에는 $a_t+b_t\le q$와 $b_t\le k$를 썼다. 이 계산에서 주소를 준 대상은 한 쌍의 공통 끝이다. 여러 쌍이 같은 자리를 쓸 때에는 그 자리의 색 하나로 각 쌍에 필요한 구별을 함께 해내야 한다.

\disub{ko:sec6.2}{6.2 끝 후보 아홉 자리를 두 번에 가르기}{6.2 끝 후보 아홉 자리를 두 번에 가르기}

두 출발점이 한 짝임을 알면 위 표를 두 번 적용해 공통 끝 아홉 곳을 가른다. 그런데 실제 부류에서는 어느 제수들이 짝이 되는지조차 미리 알 수 없다. 안쪽에서 새로 시작한 간선과 바깥에서 들어온 간선이 섞이면 여전히 아홉 자리에 닿을 수 있을까? 먼저 색칠 두 개를 미리 정하는 유한 구성을 살핀다. \inpaper{ko:sec4.3}{§4.3}에 따라 곱셈을 가상 간선으로 채우고, 교차가 없는 이 목록에서 조각 안의 도착 수를 $d_j$로 적는다.

{\bfseries\color{Deep}아홉 자리 보조정리.} 길이가 1에서 9 사이인 연속한 조각을 택한다. 마지막 자리를 제외한 조각 안의 각 자리에서 출발하는 간선은 모두 조각 안에서 끝난다고 하자. 외부에서 들어오는 간선의 출발점들과 이들까지 포함한 각 자리의 $d_j$의 홀짝을 알면, 세 색으로 두 번 칠해 조각에 닿는 모든 간선의 끝을 찾을 수 있다. 두 색칠은 이 두 실험의 첫 응답을 받기 전에 정할 수 있다.

{\bfseries\color{Deep}증명.} 아홉 자리의 조각 안에서 왼쪽부터 다시 번호를 붙인다. 내부 간선 $i\to e_i$를 자식에서 부모로 잇는 선으로 보면 마지막 자리가 뿌리인 순서 나무가 된다.

{\bfseries\color{Deep}외부 간선이 닿을 수 있는 자리.} 1번에서 부모를 따라 뿌리까지 올라가 보자. 외부 간선이 이 경로의 연이은 두 점 사이에 닿으면 두 점을 잇는 간선과 교차한다. 반대로 경로 위의 점을 가로지르는 내부 간선이 있다면 그 출발점은 경로의 연이은 두 점 사이에 있어야 하므로 그 두 점을 잇는 간선과 교차한다. 따라서 내부 간선과의 교차만으로 걸러 내고 나면 경로 위의 점들이 정확히 남는다.

각 자리의 전체 홀짝에서 내부 자식 수의 홀짝을 빼면 외부 간선으로 채울 홀짝이 남는다. 홀수 번 더 닿아야 할 자리가 경로 밖에 있으면 그 나무를 제외한다. 외부 간선을 출발점이 가까운 것부터 읽으면 교차를 피하기 위해 끝은 직전의 끝과 같거나 더 오른쪽이어야 한다. 하나를 고르면 그 자리의 남은 홀짝을 뒤집는다. 아직 홀수 번 더 닿아야 할 자리는 건너뛸 수 없다.

{\bfseries\color{Deep}두 실험의 색칠.} 아홉 자리의 홀짝표는 $2^9=512$개다. 재현 자료 \texttt{evidence/original/data/local9.txt}는 각 표에 두 실험의 색칠을 한 쌍씩 배정한다. 여러 표에서 같은 쌍을 써서 서로 다른 쌍은 73개다. 두 실험 모두 외부 출발점에는 가까운 것부터 색 0과 1을 번갈아 준다.

1번부터 9번까지 차례로 이은 사슬에 외부 간선 두 개가 들어온다. 둘 다 5번에 닿든 둘 다 6번에 닿든 첫 자리만 짝수다. 이때 쓰는 두 색칠은 $000111222$와 $012012012$다.

\begin{datatable}
\begin{longtable}{@{}>{\Centering\arraybackslash}p{76.27pt}>{\Centering\arraybackslash}p{90.92pt}>{\Centering\arraybackslash}p{147.08pt}>{\Centering\arraybackslash}p{123.57pt}@{}}
\toprule
\rowcolor{Pale} {\sffamily\bfseries\color{Deep}공통 끝} & {\sffamily\bfseries\color{Deep}두 번의 색} & {\sffamily\bfseries\color{Deep}가까운 선 · 출발색 0} & {\sffamily\bfseries\color{Deep}먼 선 · 출발색 1} \\
\midrule\endhead
5번 & $(1,1)$ & $11$ & $00$ \\
\addlinespace[1.5pt]
6번 & $(1,2)$ & $11$ & $01$ \\
\bottomrule
\end{longtable}
\end{datatable}

가까운 선의 두 응답은 같다. 먼 선이 두 번째에 0을 보내면 5번, 1을 보내면 6번이다.

{\bfseries\color{Deep}같은 응답을 내는 두 목록의 검사.} 홀짝표마다 두 실험의 내부 응답이 같은 나무를 짝짓는다. 같은 나무에 서로 다른 외부 끝이 붙을 수도 있어 자기 자신과도 짝짓는다. 외부 간선을 하나씩 읽으며 두 실험에서 양쪽이 같은 응답을 내는 허용 끝점 쌍을 모두 따라간다.

양쪽에서 직전에 고른 끝자리와 아직 홀수 번 더 닿아야 할 자리들, 다음 외부 출발색, 두 나무나 지금까지 고른 끝이 한 번이라도 달랐는지를 기록한다. 외부 간선을 읽기 전을 포함해 양쪽의 홀짝이 모두 맞고 두 경계 목록이 다르면 그 길이에서 반례를 얻는다. 거꾸로 어떤 반례든 그 끝점 쌍을 따라가면 이 조건에 이른다.

{\bfseries\color{Deep}같은 상태에서는 다음에 고를 수 있는 끝점 쌍과 반례 판정이 같다.} 기록할 수 있는 상태는 유한하다. 각 상태의 다음 선택을 한 번씩만 조사하면 외부 간선 수에 상한을 두지 않고도 검사가 끝난다.

내부 나무는 1,430개이고, 외부 간선으로 홀짝을 맞출 수 있는 나무와 홀짝표의 쌍은 25,740개다. 내부 응답이 같은 나무 쌍 52,790건을 따라가며 쌍별 도달 상태를 합쳐 506,386개 조사했을 때 충돌은 없었다. 별도의 34쌍 색칠로 같은 25,740건을 검사하면 내부 응답이 같은 나무 쌍은 51,448건으로 달라지며 이때도 충돌이 없다. 두 표 중 어느 것을 택해도 두 번이면 충분하다.

짧은 조각은 그 안에 닿는 간선만 놓고 마지막 자리에 가상 부모를 하나씩 이어 아홉 자리로 늘린다. 새 자리는 자식이 하나씩이고 가상 간선의 응답은 양 끝의 색으로 계산할 수 있다. $\square$

{\bfseries\color{Deep}왜 아홉 자리까지일까?} 열 자리 사슬에 외부 간선 두 개가 같은 자리로 들어온다고 하자. 어느 자리든 자식이 둘 늘어 홀짝표는 같다. 두 간선의 공통 끝만 달라지므로 \inpaper{ko:sec6.1}{§6.1}에 따라 두 번에 아홉 후보까지밖에 가릴 수 없다. 따라서 홀짝 정보와 두 실험으로 언제나 풀 수 있는 조각은 아홉 자리까지다. 더 긴 식에서는 앞선 실험으로 끝 후보의 범위를 줄일 수 있다.

\disub{ko:sec6.3}{6.3 어느 한쪽에 열 자리가 남는 순간}{6.3 어느 한쪽에 열 자리가 남는 순간}

20인수에서 3–11번과 12–20번을 서로 다른 색으로 칠한다. 1·2번에는 두 색 중 어느 것을 써도 된다. \inpaper{ko:sec5.2}{§5.2}에서 2번에 닿는 간선이 있는지 먼저 확인하면 한 회로 나머지 각 간선의 끝이 어느 묶음에 있는지 안다. 두 묶음에 같은 두 회차를 쓸 수 있는 까닭은 무엇일까?

{\bfseries\color{Deep}묶음 사이에서 색을 맞추는 법.} 첫 묶음에서 다음 묶음으로 가는 출발점 $o$의 바로 뒤마다 자른다. 그보다 앞서 출발한 간선이 $o$를 지나 첫 묶음에서 닫히면 $i<o<e_i<e_o$로 교차한다. 따라서 각 조각의 마지막 자리 앞에서 연 간선은 그 안에 닫히고, 묶음 밖에서 들어오는 간선은 모두 첫 조각에 닿는다. 조각마다 외부 출발점의 명단과 도착 수 홀짝을 보존했으므로 아홉 자리 보조정리를 쓸 수 있다.

오른쪽 묶음부터 후속 색을 정하면 왼쪽 조각에 미리 색이 주어진 곳은 많아야 마지막 자리 $o$ 하나다. 매회 조각 전체와 그 조각으로 들어오는 외부 출발점의 색 이름을 함께 바꾸어 $o$에 맞추면 비교 결과는 그대로다. 이 방법으로 처음 $h$회의 이진 주소가 가리키는 $2^h$개 이내의 묶음을 마지막 두 회에 함께 푼다. \inpaper{ko:sec6.1}{§6.1}의 한계와 합치면 이 실험 순서에서의 최대 길이는 $2+9\cdot2^h$이다.

{\bfseries\color{Deep}세 자리에서는 표를 만들지 않고도 한 번에 푼다.} 외부 간선을 가까운 것부터 색 0과 1로 교대해 칠하고 조각 안의 세 자리는 도착 홀짝 $p_1=p_2=0$이면 102, 그 밖에는 012로 칠한다. 외부 간선의 끝은 1, 2, 3의 순서로만 나타난다. 모두 1번에 닿을 때의 예상 응답과 처음부터 일치하는 길이 이하에서 홀짝이 $p_1$인 가장 큰 수를 취하자. 실제보다 많이 세었다면 두 개 이상을 더 세었을 텐데, 연속한 두 출발점 중 하나는 1번과 같은 색이다. 그 간선은 2번이나 3번에 닿으면 예상과 달리 1을 보낸다. 이로써 1번에 닿는 수가 정해진다.

내부에서 $2\to3$은 확정이다. $1\to3$이면 외부에서 2번으로 올 수 없으므로 $p_2=1$이면 $1\to2$이고 외부에서는 짝수 개가 2번에 닿는다. $p_2=0$이면 남은 첫 외부 출발색 $p_1$이 2번의 색이다. 그 응답이 0이면 $1\to2$이고 외부에서 홀수 개가 2번에 닿는다. 응답이 1이거나 남은 선이 없으면 외부에서 2번으로 오는 선이 없어 $1\to3$이다. 알게 된 홀짝으로 2번에 닿는 수도 앞과 같이 세면 나머지 끝은 3번이다. 예컨대 홀짝표 000, 외부 응답 1011이면 1번의 예상 1010과 세 비트가 맞지만 짝수인 두 개만 취한다. 셋째 선은 2번과 같은 색에서 1을 보내므로 네 끝은 $1,1,3,3$이다.

20인수는 두 색만으로는 다섯 번, 마지막 두 회에 세 색을 쓰면 세 번에 풀렸다. 21인수에서는 19자리를 둘로 나눌 때 어느 한쪽에 적어도 열 자리가 남는다. 공통 끝 하나만 움직여도 첫 회가 두 갈래라면 $2\cdot3^2=18$에서 막힌다. 첫 회부터 세 갈래를 만들면서도 나중에 같은 자리를 쓰는 비교들의 색을 맞추려면 무엇을 알아내야 할까?

\diheading{ko:sec7}{§7 끝자리 수에 대한 귀납}{제7절}{\textcolor{Teal}{7}\quad 끝자리 수에 대한 귀납}

{\bfseries\color{Deep}정리 7.1.} 제수마다 변화 여부를 받을 때 정수 $q\ge0$에 대해 \deqn{\boxed{N(q)=2+3^q}} 이다. 매회 세 색 이내로 이 길이에 도달한다.

\begin{datatable}
\begin{longtable}{@{}>{\RaggedLeft\arraybackslash}p{78.22pt}>{\RaggedLeft\arraybackslash}p{177.08pt}>{\RaggedLeft\arraybackslash}p{189.74pt}@{}}
\toprule
\rowcolor{Pale} {\sffamily\bfseries\color{Deep}실험 횟수} & {\sffamily\bfseries\color{Deep}모든 부류가 풀리는 마지막 길이} & {\sffamily\bfseries\color{Deep}풀리지 않는 부류가 처음 있는 길이} \\
\midrule\endhead
0 & 3 & 4 \\
\addlinespace[1.5pt]
1 & 5 & 6 \\
\addlinespace[1.5pt]
2 & 11 & 12 \\
\addlinespace[1.5pt]
3 & 29 & 30 \\
\addlinespace[1.5pt]
4 & 83 & 84 \\
\addlinespace[1.5pt]
5 & 245 & 246 \\
\addlinespace[1.5pt]
6 & 731 & 732 \\
\bottomrule
\end{longtable}
\end{datatable}

따라서 $n\ge3$이면 $W(n)=\lceil\log_3(n-2)\rceil$이다. 입력이 한두 개이면 실험이 필요 없다. 여기서 $W(n)$은 부류별 최소 횟수 가운데 가장 큰 값이다. 첫 기고문에서는 21–29인수도 세 회로 충분한지가 남아 있었다. 이 범위에서는 $18<n-2\le27$이다. 첫 회에 두 색만 쓰면 \inpaper{ko:sec6.3}{§6.3}에서 보았듯이 열여덟 자리에서 막힌다. 세 회 모두 세 색을 허용하면 $3^3=27$자리까지 닿는다. 여기서는 앞선 응답에 따라 다음 색칠을 정한다. 모든 색칠을 미리 정하는 경우는 \inpaper{ko:sec7.14}{§7.14}에서 다룬다.

\inpaper{ko:sec6.1}{§6.1}의 공통 끝 가족에서는 표의 보장 길이보다 한 자리만 늘어도 같은 기록을 보내는 두 목록이 생긴다. 그 가족에서는 두 출발점에 색을 먼저 주고 나머지 자리에 공통 끝의 주소를 적었다. 일반적인 부류에서는 한 쌍의 끝자리가 다른 쌍의 출발점일 수 있다. 두 쌍이 그 자리에 서로 다른 색을 요구하면 각자 고른 주소를 한 실험에 넣을 수 없다. 이제 출발점 수와 끝자리 수를 따로 세고, 자리를 함께 쓰는 조각들의 색을 어떻게 맞추는지 보자.

\disub{ko:sec7.1}{7.1 끝을 놓을 수 있는 자리를 줄인다}{7.1 끝을 놓을 수 있는 자리를 줄인다}

곱셈 자리 $i$마다 끝이 알려진 가상 간선 $i\to i+1$을 보태고 $s_{i+1}$의 부호를 한 번 뒤집는다. 길이 1의 간선은 다른 간선과 교차하지 않는다. 이때의 지수를 $s'_j$라 하자. $j$번 입력을 덮는 간선 수의 홀짝이 $s'_j$의 부호를 정한다. $j$에서 닫고 하나를 새로 열므로 $2\le j<n$에서 닫히는 수의 홀짝은

\deqn{p_j=[s'_j=s'_{j+1}]}

이다. 한 자리에서 끝을 먼저 처리하고 그다음 새 간선을 연다. 교차가 없으므로 가장 최근에 연 간선부터 닫는다. $p_j=1$이면 $j-1\to j$가 반드시 있고, 이를 한 개씩 뺀다. $n-1\to n$도 뺀다. 2번에서 닫힐 수 있는 것은 1번 간선뿐이므로 남은 끝자리는 3번부터 $n$번까지다.

$n$ 앞의 모든 자리에는 짝수 개씩 남는다. 남은 간선 총수가 홀수이면 가장 앞에 가상의 출발점 하나를 두고 $n$에서 닫는다. 이제 마지막 자리에도 짝수 개가 닿는다. 두 종류의 가상 간선은 끝을 알고 있어 색으로 응답을 계산하면 된다. 실제 입력 배율은 \inpaper{ko:sec5.1}{§5.1}의 원래 지수로 정한다. 위에서 빼지 않은 가상 간선의 출발점도 목록에 남긴다.

\disub{ko:sec7.2}{7.2 귀납에 쓸 명제}{7.2 귀납에 쓸 명제}

한 줄에 끝자리 목록 $V$와 출발점 목록 $S$가 순서대로 놓인다. 각 목록 안에는 중복이 없다. 한 위치가 두 목록에 모두 들어가면 한 색을 쓰며, 그 자리의 도착을 먼저 처리한다. 출발점만 있고 도착을 허용하지 않는 위치가 있어도 된다. 끝자리 사이에 출발점이 여러 개 있어도 순서를 그대로 둔다.

{\bfseries\color{Deep}보조정리 7.1.} 각 출발점은 반드시 더 뒤의 한 자리에서 닫히고, 간선은 교차하지 않으며 각 끝자리에 짝수 개씩 닿는다고 하자. $|V|\le3^q$이면 출발점 수와 관계없이 매회 세 색까지 써서 $q$회 안에 모든 끝을 찾는다.

$q=0$이면 끝자리가 많아야 하나이므로 결정된다. 출발점이 없으면 언제든 마칠 수 있다. 이후 $q\ge1$, $M=3^{q-1}$로 놓고, 끝자리가 $M$개 이하인 모든 문제를 $q-1$회에 풀 수 있다고 하자.

핵심은 도착을 허용하는 자리를 덜어 내도 그 위치의 출발점은 그대로 둘 수 있다는 점이다. 따라서 다음 문제에 새로 번호를 붙이거나 출발점을 옮길 필요가 없다.

\disub{ko:sec7.3}{7.3 왼쪽 두 색의 크기}{7.3 왼쪽 두 색의 크기}

앞의 $2M$개 끝자리를 왼쪽에, 나머지를 오른쪽에 둔다. 자리가 부족하면 전부 왼쪽이다. 오른쪽 첫 끝자리를 $c$라 하고, 오른쪽이 비면 줄 끝보다 뒤에 $c$를 둔다. $c$보다 앞선 위치를 왼쪽으로 센다. 마지막 왼쪽 끝자리와 $c$ 사이의 출발점도 여기에 든다.

왼쪽의 각 위치 $x$에서 그보다 앞서 연 출발점 수를 2로 나눈 나머지를 기본색 $g(x)$로 쓴다. 왼쪽 끝자리 중 1인 자리가 더 많으면 왼쪽 전체에서 0과 1의 이름을 맞바꾼다. 기본색 0인 왼쪽 끝자리 중 $M+1$번째를 $z$로 둔다. 없으면 $z=c$다.

\begin{datatable}
\begin{longtable}{@{}>{\Centering\arraybackslash}p{120.39pt}>{\Centering\arraybackslash}p{198.04pt}>{\Centering\arraybackslash}p{126.61pt}@{}}
\toprule
\rowcolor{Pale} {\sffamily\bfseries\color{Deep}위치} & {\sffamily\bfseries\color{Deep}출발점과 끝자리의 첫 색} & {\sffamily\bfseries\color{Deep}출발점 집합} \\
\midrule\endhead
$x<z$ & 기본색 $g(x)$ & $A$ \\
\addlinespace[1.5pt]
$z\le x<c$ & 1 & $B$ \\
\addlinespace[1.5pt]
$c\le x$ & 2 & 오른쪽 \\
\bottomrule
\end{longtable}
\end{datatable}

$z=c$이면 두 색 모두 이미 $M$개 이하다. $z<c$이면 0인 끝자리만 정확히 $M$개 남고 왼쪽 전체가 $2M$개 이하이므로 1인 끝자리도 $M$개 이하다. $A$의 출발색은 교대한다. $z<c$이고 $A$가 비지 않았으면 마지막 출발색은 1이다. $g(z)=0$이기 때문이다.

\disub{ko:sec7.4}{7.4 통과 수와 통과 명단}{7.4 통과 수와 통과 명단}

$B$에서 출발하면 왼쪽에 남을 때는 색 1, 오른쪽으로 넘어갈 때는 색 2에 닿는다. 따라서 응답 1이 곧 통과를 뜻한다. 이 절에서만 $B$에서 받은 0의 개수를 $k$라 하자. $A$에서 오른쪽으로 넘어가는 간선 수는

\deqn{r=\sum_{i\in A}(2b_i-1)+(k\bmod 2)}

이다. 이 식에서 왼쪽에 닿는 간선의 기여를 두 구간으로 나누어 보자.

{\bfseries\color{Deep}$z$ 앞에서 닫히는 짝.} 한 자리 $x<z$에 닿는 간선을 나중에 연 것부터 둘씩 짝짓는다. 출발색은 교대하고, 앞서 닫힌 간선을 두 개씩 지워도 남은 색의 교대는 유지된다. 따라서 $x$에서 한 짝을 닫기 직전, 열린 간선 중 맨 뒤의 두 출발색은 연 순서로 $g(x),1-g(x)$다. 앞의 색이 끝색과 같고 뒤의 색이 달라 {\bfseries\color{Deep}연 순서로 읽은 응답은 01}이다. 같은 자리에서 여러 짝이 닫혀도 한 짝씩 지울 때마다 같은 계산이 적용된다. 각 짝은 합에 0을 보탠다.

{\bfseries\color{Deep}$[z,c)$에서 닫히는 간선.} 앞의 짝들을 빼면 $A$에서 이 구간에 닿는 간선들은 남은 목록의 끝부분을 차지한다. $A$에서 그 뒤에 연 간선이 오른쪽으로 넘어가면 두 간선이 교차하기 때문이다. 여기에 $B$에서 온 $k$개를 합쳐 짝수이므로 이 끝부분의 길이는 $k$와 홀짝이 같다. 출발색은 여전히 교대하고 끝부분이 비지 않으면 마지막 출발색은 1이다. 끝색은 모두 1이어서 합에 $-(k\bmod 2)$를 보탠다. 이를 보정하면 통과한 간선마다 $+1$씩만 남는다.

\disub{ko:sec7.5}{7.5 통과 지점에서 자르는 이유}{7.5 통과 지점에서 자르는 이유}

$A$의 어느 출발점에서 통과가 일어났는지 알아야 왼쪽을 자를 수 있다. 부분합을 0에서 시작해 출발점 순서로 $2b_i-1$을 더하자. {\bfseries\color{Deep}처음으로 $1,2,\ldots,r$에 닿는 출발점}이 차례로 오른쪽으로 넘어간다.

실제로 $o\in A$에서 통과하면 그보다 앞서 연 간선 중 왼쪽에 남는 것은 모두 $o$까지 닫힌다. $o<z$이므로 이들은 \inpaper{ko:sec7.4}{§7.4}의 첫 구간에서 닫히는 짝들이다. 첫 통과 전이나 두 통과 사이를 어디까지 읽어도 짝마다 0이 1에 앞서므로, 부분합은 그 구간의 시작 높이를 넘지 않는다. 다음 통과 직전에는 모든 짝이 상쇄되어 시작 높이로 돌아오고, 통과하면 처음으로 그보다 한 칸 높아진다. \inpaper{ko:sec7.4}{§7.4}에서 구한 $r$개를 찾으면 멈춘다. $r=0$이면 $A$에서 고를 출발점이 없다.

오른쪽의 끝자리와 그곳에서 닫힐 출발점 전부를 한 문제로 둔다. 왼쪽은 각 통과 출발점 바로 뒤에서 자른다. 통과 출발점은 오른쪽 문제로 보낸다. 그 위치가 $V$에 속하면 왼쪽 조각에 끝자리로 남긴다. 앞서 연 간선이 이 자리를 지나 왼쪽에서 닫히면 통과 간선과 교차한다. 왼쪽에 남은 각 출발점은 자기 조각 안에서 닫힌다. 도착 수의 짝수 조건도 유지된다. 같은 위치에 닿는 간선들이 모두 도착한 뒤에 그 위치에서 자르기 때문이다. 조각에 끝자리가 하나도 없으면 거기에서 닫히는 출발점도 없다.

\disub{ko:sec7.6}{7.6 끝의 첫 색이 0인 짝과 그 안쪽을 기록한다}{7.6 끝의 첫 색이 0인 짝과 그 안쪽을 기록한다}

조각에서 $A$에 속하는 출발점들을 연 순서대로 읽는다. 첫 색과 응답이 모두 0인 출발점 $u$는 첫 색 0인 자리에 닿으므로 $z$ 앞에서 닫힌다. \inpaper{ko:sec7.4}{§7.4}에서 이 짝의 0을 보낸 앞쪽 출발점이 바로 $u$다.

$u$부터 응답 0에 $+1$, 응답 1에 $-1$을 붙여 처음 합이 0이 되는 출발점 $v$를 찾는다. 그러면 $u,v$의 끝은 같다. 두 출발점은 실제로 한 자리에서 연달아 꺼내는 짝이므로, 그 사이의 출발점들은 $v$가 열릴 때까지 모두 닫혀 있어야 한다. 그 안에서도 01 규칙이 성립한다. 따라서 응답 1을 읽을 때마다 아직 짝을 찾지 못한 가장 최근의 0과 연결하면 이 구간 안의 모든 짝이 정해진다.

여기서 한꺼번에 덜어 내는 것은 바깥 짝과 그 안의 모든 짝이다. 짝마다 닫히는 자리는 다를 수 있다. 가령 첫 여섯 출발색이 010101이고 끝이 차례로 $(5,4,4,5,13,13)$이라 하자. 1·4번만 빼면 2·3·5·6번의 색은 1001이 되어 교대가 깨진다. 안쪽의 2·3번까지 빼면 5·6번의 01이 남는다. 안쪽에서 닫히는 두 출발점도 가장 최근의 둘부터 꺼낸다는 같은 규칙을 따른다. 구간 전체를 기록한 뒤 다음 자리부터 같은 절차를 반복한다. 조각의 출발점 가운데 기록한 것들을 제외하고 남긴 순서열을 $T$라 한다. $T$의 모든 끝은 첫 색이 1이다. 기록한 짝의 끝자리에 칠한 첫 색은 앞쪽 출발점의 첫 색과 같다.

$T$에 남은 출발점은 여전히 자기 위치의 색을 써야 한다. 그 위치가 이미 짝을 기록한 제수의 끝자리로도 쓰이는 경우를 \inpaper{ko:sec7.7}{§7.7}–8에서 처리한다.

\disub{ko:sec7.7}{7.7 틈을 정한다}{7.7 틈을 정한다}

각 조각에서 $T$의 연속한 두 출발점 $x,w$ 사이를 $(x,w]$로 잡는다. 양옆에 출발점이 없으면 조각의 해당 경계까지 잡는다. 각 틈에서 $z$보다 앞선 부분만 쓰며, \inpaper{ko:sec7.6}{§7.6}에서 기록한 출발점이 들어 있는 틈만 골라 둔다. 한 틈에 여러 구간이 기록되어도 된다.

여기서 기록 구간은 \inpaper{ko:sec7.6}{§7.6}에서 처음 합이 0으로 돌아올 때까지 한꺼번에 덜어 낸 가장 바깥 구간이다. 각 기록 구간은 첫 색 0에서 시작해 첫 색 1로 끝나며 출발점 수는 짝수다. 따라서 그 틈 직전의 남은 출발점 $x$가 있으면 첫 색 1이고, 바로 다음 남은 출발점 $w$가 $z$ 앞에 있으면 첫 색 0이다. 경계에서는 존재하는 쪽에만 이 말을 쓴다.

\disub{ko:sec7.8}{7.8 틈에 관한 보조정리}{7.8 틈에 관한 보조정리}

{\bfseries\color{Deep}(가) $T$에서 출발한 간선은 고른 틈의 어느 끝자리에도 닿지 않는다.}

첫 색 0인 끝에 닿는 짝은 이미 전부 기록했다. 첫 색 1인 자리에서 $z$ 앞에 닫히는 짝의 출발색은 연 순서로 1, 0이다. 기록할 때 언제나 짝의 두 출발점을 함께 빼므로 남은 짝에도 이 순서가 유지된다.

틈에서 처음으로 $T$의 간선이 닫힌다고 해 보자. $x$가 없으면 아직 열린 $T$의 간선이 없다. $x$가 있으면 가장 최근의 남은 출발점은 $x$이고 그 색은 1이다. 그런데 첫 색 1인 끝에 닿는 짝에서 가장 최근의 출발색은 0이어야 하므로 모순이다. $w$ 자리에서도 도착을 먼저 처리하므로 이 결론은 같다.

{\bfseries\color{Deep}(나) 이 틈에서 기록한 짝의 끝은 모두 같은 틈 안에 있다.}

바깥 짝 $u,v$의 끝 $p$는 첫 색 0이고 $p<z$다. 이 끝이 다음 남은 출발점 $w$를 넘어간다고 하자. 그러면 $v<w<p$이므로 교차를 피하려면 $e_w\le p$이다. $T$의 끝은 첫 색 1이므로 $e_w<p$다.

$w$는 첫 색 0이다. 따라서 $w$가 닫힐 때에는 그보다 먼저 연 첫 색 1의 출발점 $\ell$과 함께 닫힌다. 짝의 두 출발점은 함께 남으므로 $\ell$도 $T$에 속한다. $u,v$가 든 틈에서 $w$보다 앞선 $T$의 출발점은 없다. 따라서 $\ell<u<v<w<e_{\ell}=e_w<p$가 되어 $\ell\to e_{\ell}$과 $v\to p$가 교차한다. 그러므로 $p\le w$이며 $p=w$도 허용된다. 이때는 $w$에 먼저 도착한 뒤 거기서 다음 간선을 연다. $w$가 없거나 $w\ge z$인 경우에는 $p<z$에서 바로 끝난다. 안쪽 짝은 $v$가 열릴 때까지 닫히므로 함께 그 틈 안에 있다. $\square$

\Needspace{127pt}\par\noindent\makebox[\linewidth][c]{\includegraphics[width=.93\linewidth]{fig2.pdf}}\par

\capline{그림 7.1. $t=e_{\ell}=e_w$로 놓았다. $w$를 넘어 $p$까지 가려면 두 실선이 교차한다.}

\disub{ko:sec7.9}{7.9 남은 출발점과 기록한 짝을 동시에 푼다}{7.9 남은 출발점과 기록한 짝을 동시에 푼다}

고른 틈 안의 끝자리는 \inpaper{ko:sec7.8}{§7.8}(가)에 의해 $T$의 문제에서 모두 뺀다. 그 밖의 첫 색 1인 끝자리만 남긴다. 그 수는 $M$ 이하이고 \inpaper{ko:sec7.8}{§7.8}(나)에 따라 기록한 짝은 전부 빠진 곳에 닿는다. 따라서 남은 각 자리의 도착 수는 여전히 짝수다. 출발점 $T$는 위치와 순서를 그대로 둔다. 귀납가정에 따라 남은 $q-1$회에 이 문제를 푼다.

각 틈의 끝자리에는 첫 색이 같은 자리끼리 길이 $q-1$인 삼진 주소가 서로 다르도록 한다. 첫 색이 같은 끝자리는 많아야 $M=3^{q-1}$개이므로 가능하다. 두 출발점 모두 끝자리인 짝에는 매 자릿수에서 서로 다른 색을 배정한다. 첫 색 0인 자리들에 주소를 먼저 배정하고, 상대편 첫 색 1인 자리에는 그 주소의 각 숫자에 1을 더해 3으로 나눈 나머지를 쓴다. 이 변환은 일대일이어서 나머지 첫 색 1 자리도 빈 주소로 채울 수 있다. 끝자리가 아닌 출발점은 상대의 각 숫자와 다르게 자유롭게 정한다.

한 짝의 두 응답이 01, 10, 11이면 공통 끝의 색은 차례로 앞 출발색, 뒤 출발색, 나머지 한 색이다. 이렇게 후속 주소를 읽고 \inpaper{ko:sec7.6}{§7.6}에서 알아낸 첫 색과 합치면 그 틈에서 끝자리가 하나로 정해진다.

\disub{ko:sec7.10}{7.10 한 자리에 두 색을 주지 않는 법}{7.10 한 자리에 두 색을 주지 않는 법}

고른 틈이 $T$의 문제와 위치를 공유하는 곳은 그 틈의 맨 끝 $w$ 한 곳뿐이며, $w$가 없거나 고른 부분에 속하지 않으면 공유하는 곳이 없다. 한 회에서 $w$의 색을 틈에서는 $a$, $T$에서는 $b$로 정했다면, 그 회에 틈의 모든 색 $d$를 $(d+b-a)\bmod 3$으로 바꾼다. 모든 비교가 유지되며 주소를 읽을 때에는 옮긴 만큼 되돌린다. 다음으로 왼쪽 조각이 오른쪽과 공유하는 곳도 그 조각 마지막의 통과 출발점 한 곳뿐이다. 조각 전체에 같은 방법을 쓴다.

오른쪽, 각 조각의 $T$, 기록한 틈의 순서로 이번 색을 정하고 나서 한꺼번에 응답을 받는다. 틈 안의 색이 서로 같은지 다른지는 색 이름을 함께 바꾸어도 그대로다. 이 회의 응답을 받기 전에 색칠을 모두 정할 수 있다. 쓰이지 않은 자리는 임의로 칠한다. $q=1$에서는 후속 주소의 길이가 0이다. 이때는 각 틈에서 첫 색만으로 끝이 정해지므로 주소를 읽는 과정이 비어 있다. 따라서 첫 실험 뒤에 $q-1$회를 더 쓰면 되며 보조정리 7.1이 성립한다. \inpaper{ko:sec7.1}{§7.1}의 끝자리 수는 $n-2$이므로 \inpaper{ko:sec6.1}{§6.1}과 합쳐 정리 7.1을 얻는다. $\square$

\disub{ko:sec7.11}{7.11 먼저 두 갈래로 나누는 실험}{7.11 먼저 두 갈래로 나누는 실험}

전체 허용 횟수를 $q$로 두자. 각 응답 경로에서 두 종류를 넘는 누적 배율을 쓸 수 있는 회차가 많아야 $k$번일 때의 보장 길이를 $N(q,k)$라 한다. $0\le k\le q$다.

{\bfseries\color{Deep}정리 7.2.} 다음 식이 이 범위의 모든 정수 $q,k$에 대해 성립한다.

\deqn{\boxed{N(q,k)=2+2^{q-k}3^k.}}

{\bfseries\color{Deep}상한.} \inpaper{ko:sec6.1}{§6.1}의 공통 끝 가족은 두 색 회차에 많아야 두 갈래, 자유 회차에 많아야 세 갈래다. 첫 회에 두 색을 쓰면 남은 비용은 $(q-1,k)$, 자유 회차를 쓰면 $(q-1,k-1)$이다. 허용한 자유 회차가 남은 회차보다 많으면 남은 회차 수로 줄인다. $q=0$에서 기록은 하나다. $q>0$일 때 $k'=\min(k,q-1)$로 두면 두 색을 쓴 경우의 기록은 귀납적으로 $2\cdot2^{q-1-k'}3^{k'}\le 2^{q-k}3^k$개다. 자유 회차를 썼다면 $k\ge1$이고 많아야 $3\cdot2^{q-k}3^{k-1}=2^{q-k}3^k$개다. 회차의 종류를 응답에 따라 고르는 경우도 포함한다.

{\bfseries\color{Deep}구성.} \inpaper{ko:sec7.1}{§7.1}에서 남긴 끝자리 수는 $n-2$다. 따라서 \inpaper{ko:sec7.2}{§7.2}의 짝수 도착 문제에서 $|V|\le 2^{q-k}3^k$일 때, 처음 $q-k$회에는 두 색 이내로, 마지막 $k$회에는 세 색 이내로 모든 끝을 찾으면 된다. 이를 $q-k$에 관한 귀납으로 보인다.

$k=q$이면 보조정리 7.1을 적용한다. $q>k$이면 끝자리들을 순서대로 둘로 나누어 각 쪽 길이를 $2^{q-k-1}3^k$ 이하로 둔다. 오른쪽 첫 끝자리부터 1, 그 앞은 0으로 칠한다. 오른쪽이 비면 전부 0으로 둔다. 두 색이므로 각 출발점의 색과 응답에서 끝이 어느 쪽인지 바로 알 수 있다.

\inpaper{ko:sec7.5}{§7.5}와 같이 오른쪽으로 넘어가는 왼쪽 출발점 직후마다 자른다. 오른쪽 문제와 왼쪽 각 조각에서 도착 수는 짝수이고 끝자리 수는 정한 한도 이하다. 귀납가정을 각 문제에 적용하면 남은 $q-1$회 중 처음 $q-k-1$회는 두 색, 마지막 $k$회는 세 색으로 충분하다. 모든 조각에서 두 색을 쓰는 회차가 같으므로 한꺼번에 실험해도 자유 회차는 늘지 않는다. 두 색 회차에는 조각 전체에서 0과 1을 맞바꾸어 오른쪽과 연결한다. 세 색 회차에는 \inpaper{ko:sec7.10}{§7.10}처럼 옮긴다. $\square$

\begin{datatable}
\begin{longtable}{@{}>{\RaggedLeft\arraybackslash}p{62.57pt}>{\RaggedLeft\arraybackslash}p{52.27pt}>{\RaggedLeft\arraybackslash}p{82.01pt}>{\RaggedLeft\arraybackslash}p{82.01pt}>{\RaggedLeft\arraybackslash}p{82.01pt}>{\RaggedLeft\arraybackslash}p{62.57pt}@{}}
\toprule
\rowcolor{Pale} {\sffamily\bfseries\color{Deep}전체 횟수} & {\sffamily\bfseries\color{Deep}두 색만} & {\sffamily\bfseries\color{Deep}자유 회차 1번} & {\sffamily\bfseries\color{Deep}자유 회차 2번} & {\sffamily\bfseries\color{Deep}자유 회차 3번} & {\sffamily\bfseries\color{Deep}전부 자유} \\
\midrule\endhead
3 & 10 & 14 & 20 & 29 & 29 \\
\addlinespace[1.5pt]
4 & 18 & 26 & 38 & 56 & 83 \\
\addlinespace[1.5pt]
5 & 34 & 50 & 74 & 110 & 245 \\
\bottomrule
\end{longtable}
\end{datatable}

{\bfseries\color{Deep}고정된 양의 거듭제곱과 근호.} 제수가 두 배가 되면 그 제곱은 네 배가 되지만 둘 다 변화 비트는 1이다. 이 성질을 이용하면 멱 연산이 여러 부분식에 걸쳐 있어도 위 결과를 옮길 수 있다.

{\bfseries\color{Deep}따름정리.} 양수 입력을 각각 한 번씩 쓰는 곱셈·나눗셈식에서 부분식 $U$에 대해 $U^r$도 허용하자. 지수 $r$은 각 연산마다 정해진 양의 실수이며, $r=1/2$이면 제곱근이다. 입력 순서와 이항 기호열, 전체값 $\prod_j x_j^{\alpha_j}$의 지수 $\alpha_j$를 알고 임의의 양의 실수 배율을 쓸 수 있다고 하자. 매회 $B_t=\prod_{j\le t}\lambda_j^{\alpha_j}$의 가짓수로 색을 세고 각 제수의 변화 여부를 한 비트씩 읽으면 정리 7.2의 보장 길이가 그대로 성립한다. 특히 처음 $h$회에 두 색을 쓰고 마지막 두 회를 자유롭게 쓰는 경우에는 $2+9\cdot2^h$이다.

{\bfseries\color{Deep}증명.} $x_j$에서 뿌리까지 만나는 멱지수의 곱은 $w_j=|\alpha_j|>0$이다. $y_j=x_j^{w_j}$를 입력하고 멱 연산을 지우면 전체값은 같고 $y_j$의 지수는 $\operatorname{sign}(\alpha_j)$다. 간격 $i$의 나눗셈 위에 있는 멱지수의 곱을 $g_i$라 하자. 이 멱들은 제수 $D_i$ 안의 모든 인수에 공통으로 작용하므로 새 식에서 읽은 제수는 $D_i^{g_i}$다. $g_i>0$이므로 두 제수의 변화 여부가 일치한다.

양의 배율 사이의 일대일 대응 $\lambda_j\leftrightarrow\lambda_j^{w_j}$는 각 $B_t$를 보존한다. 따라서 멱 연산의 위치를 몰라도 $\lambda_j=(B_j/B_{j-1})^{1/\alpha_j}$로 정리 7.2의 모든 실험을 실행할 수 있다. \inpaper{ko:sec6.1}{§6.1}의 공통 끝 가족도 이 범위에 포함되어 같은 상한을 준다. $\square$

예컨대 $(a/(b/c))^2$에서 $a,b$를 함께 두 배로 하면 전체값은 유지되고 첫 제수는 두 배, 변환한 식의 첫 제수는 네 배가 된다. 두 식의 응답은 모두 10이다. $a/\sqrt{b/c}$에서는 $(w_a,w_b,w_c)=(1,1/2,1/2)$를 쓴다. 각 입력을 따로 두 배로 바꾸어 전체값의 정확한 배율 $2^{\alpha_j}$를 읽으면 지수를 알 수 있다. \inpaper{ko:sec2}{§2}의 소수 대입과 \inpaper{ko:sec5.1}{§5.1}의 유리수 배율 범위는 지수가 $\pm1$인 원래 모형에서 보인 결과다.

\disub{ko:sec7.12}{7.12 첫 실험에서 이미 확정된 끝}{7.12 첫 실험에서 이미 확정된 끝}

부호 \texttt{+-+-+-+----}, 첫 색칠 \texttt{01010101222}에서 전체 응답 \texttt{1001111100}을 받았다. 나눗셈만 있는 이 식의 부호열을 \inpaper{ko:sec7.1}{§7.1}에 대입하면 $p_8=p_9=p_{10}=1$이다. 따라서 7–9번은 바로 다음 자리에서 닫힌다. 마지막 간선 $10\to11$도 정해져 1–6번이 남는다. 왼쪽 끝자리는 3–8번, 오른쪽은 9–11번이고 $z=8$이다. 앞 여섯 비트 100111의 부분합은 $1,0,-1,0,1,2$다. 1·6번은 오른쪽으로 넘어가고, 2·5번의 공통 끝을 8로 잡으면 $6\to e_6$과 교차한다. 3·4번은 \inpaper{ko:sec7.6}{§7.6}에서 얻은 짝으로 $(2,5]$ 안의 첫 색 0인 자리 중 4보다 뒤에 있는 5에 닿는다. 2·5번은 6을 넘지 못하므로 6에서 만나고, 오른쪽에서 남은 두 간선은 짝수 개씩 닫혀야 한다. 이로써 130개 중 아래 세 목록만 남는다.

\deqn{(a,6,5,5,6,a,8,9,10,11),\qquad a\in\{9,10,11\}.}

따라서 2·5번 끝은 6, 3·4번 끝은 5로 첫 회에 확정된다. 둘째 회는 이 갈래에서 $a$만 가른다. 예컨대 01122100012로 칠해 0010110011을 받으면 1·6번이 보내는 01에서 색 0인 9번을 얻는다. 이 색칠을 다른 첫 응답에도 공통으로 쓰면 130개 목록에서 120개 기록만 남는다.

\disub{ko:sec7.13}{7.13 둘째 실험의 선택에 필요한 한 비트}{7.13 둘째 실험의 선택에 필요한 한 비트}

\begin{datatable}
\begin{longtable}{@{}>{\Centering\arraybackslash}p{91.34pt}>{\Centering\arraybackslash}p{78.61pt}>{\Centering\arraybackslash}p{75.41pt}>{\Centering\arraybackslash}p{75.41pt}>{\RaggedLeft\arraybackslash}p{109.87pt}@{}}
\toprule
\rowcolor{Pale} {\sffamily\bfseries\color{Deep}첫 색칠과 후보 수} & {\sffamily\bfseries\color{Deep}선택에 쓸 첫 응답} & {\sffamily\bfseries\color{Deep}0일 때 둘째 색칠} & {\sffamily\bfseries\color{Deep}1일 때 둘째 색칠} & {\sffamily\bfseries\color{Deep}둘째 고정 시 최대 기록 수} \\
\midrule\endhead
\texttt{01010101222} · 130 & 3번 & \texttt{01210210021} & \texttt{01010210021} & 128 \\
\addlinespace[1.5pt]
\texttt{01010011222} · 100 & 4번 & \texttt{01002112012} & \texttt{01012112012} & 97 \\
\bottomrule
\end{longtable}
\end{datatable}

첫째 행은 \inpaper{ko:sec7.12}{§7.12}의 부호류이고 둘째 행의 부호는 \texttt{+-+-+--++--}다. 첫 행의 선택은 42개와 88개, 둘째는 33개와 67개로 나뉘며 모두 복원된다. 둘째 색칠을 선택하는 데만 한 비트를 쓴다. 해독에는 두 회의 전체 응답을 쓴다. 첫 색칠별로 둘째 색칠의 분할 678,570개를 전부 대조했으며 첫 행의 128 상한에 대해서는 일곱 가족을 이용한 손 증명을 부록 G.1에 실었다.

둘째 행에서 전체 첫 응답이 \texttt{1001010100}이면 $(r,t,g,g,6,t,8,r,10,11)$만 남는다. $r$은 9·10·11, $t$는 7·8, $g$는 5·6에서 서로 독립으로 고른다. 선택 수를 곱하면 $3\cdot2\cdot2=12$다.

이 갈래에서만 둘째 색을 \texttt{00200101012}로 정해도 12개를 모두 가른다. 응답 \texttt{0111101111}은 $r=9,t=8,g=6$을 가리킨다. 첫 응답 뒤에 남은 세 쌍의 선택을 둘째 응답이 한꺼번에 정한다.

\disub{ko:sec7.14}{7.14 어느 실험까지 미리 정해 두는가}{7.14 어느 실험까지 미리 정해 두는가}

부호를 읽은 뒤에 색칠을 미리 정해도 그 부호를 해독에 써야 할 때가 있다. 여섯 인수의 순수 나눗셈 나무 42개에 000001과 012100을 쓰면 두 응답을 합친 기록은 22가지다. 부호열까지 붙이면 42개가 모두 갈린다.

\inpaper{ko:sec7.13}{§7.13}의 첫째 부호류에서는 \texttt{10101210022}와 \texttt{10102002121}을 미리 정하면 130개가 전부 갈린다. 11인수 전체에서도 알려진 부호류별로 두 실험을 고정하는 표가 512개 부호류, 16,796개 목록을 모두 복원했다. 12인수에서는 공통 끝 열 곳을 두 회에 가를 수 없다. 따라서 $N_{\mathrm{fixed}}(2)=11$이다.

16인수에서도 세 실험을 처음부터 정할 수 있다. 부호열에 따라 세 색칠 한 벌을 고르는 표는 791벌이며 한 회에 많아야 네 색을 쓴다. 16,384개 부호류, 9,694,845개 나무의 45비트 기록을 부류 안에서 대조하면 겹침이 없다. \inpaper{ko:sec4.3}{§4.3}으로 혼합식에도 옮길 수 있고 14개의 공통 끝은 두 번에 가를 수 없으므로 16인수의 고정식 최솟값은 세 번이다. 한편 \inpaper{ko:sec6.3}{§6.3}의 17–20인수 구성은 첫 응답을 받아 마지막 두 색칠을 함께 정한다.

29인수에서도 첫 응답을 받은 뒤 남은 두 색칠을 함께 정할 수 있다. 부록 H.3의 표를 511유형의 194,467개 배정에 대입해 확인했다. 이때는 둘째 응답을 기다릴 필요가 없지만, 첫 응답이 달라지면 뒤의 두 색칠도 달라질 수 있다. 세 실험을 처음부터 정하는 경우에 확인한 범위는 $16\le N_{\mathrm{fixed}}(3)\le29$이다. 모든 $q$에서 고정식 용량이 적응식 용량과 같은지는 열려 있다.

\disub{ko:sec7.15}{7.15 21인수에서 29인수까지 통과 명단을 미룬 구성}{7.15 21인수에서 29인수까지 통과 명단을 미룬 구성}

절단선을 넘어가는 출발점의 명단을 알면 오른쪽에서 정한 색을 누구에게 줄지 알 수 있다. 명단이 늦게 드러나는 동안에도 공통으로 쓸 다음 실험이 있으면 복원을 계속할 수 있다. 두 방식을 같은 후보에서 대조했다. 부록 H에 21인수의 조립, 23·29인수의 색칠과 27자리에서 외부 출발점 수를 처리하는 방법을 실었다.

\begin{datatable}
\begin{longtable}{@{}>{\Centering\arraybackslash}p{18.93pt}>{\Centering\arraybackslash}p{158.24pt}>{\Centering\arraybackslash}p{267.87pt}@{}}
\toprule
\rowcolor{Pale} {\sffamily\bfseries\color{Deep}길이} & {\sffamily\bfseries\color{Deep}독립 대조의 범위} & {\sffamily\bfseries\color{Deep}확인한 내용} \\
\midrule\endhead
21 & 오른쪽을 접은 208,012개 & 부분합으로 통과 명단을 찾는다. 왼쪽 전체가 남는 58,786개도 후속 표로 갈린다. \\
\addlinespace[1.5pt]
22 & 예외 36유형, 653개 배정 & 첫 기록 167묶음에서 각각 통과 명단이 정해진다. \\
\addlinespace[1.5pt]
23 & 237유형, 14,682개 배정 & 명단이 다른 일곱 쌍을 포함한 194,209쌍이 후속 기록으로 갈린다. \\
\addlinespace[1.5pt]
24 & 1,134유형, 207,900개 배정 & 넘어간 제수의 둘째 비트를 가능한 대로 채운 818,271건에서 명단과 짝을 복원했다. \\
\addlinespace[1.5pt]
29 & 특수형 256개 부호류, 1,051,212개 목록 & 명단을 미룬 설계에서 각 회 뒤 명단이 미정인 목록은 50,388개, 32,394개, 0개다. \\
\bottomrule
\end{longtable}
\end{datatable}

{\bfseries\color{Deep}예외 유형을 세는 기준.} 처음 두 자리를 따로 두고 오른쪽 아홉 자리 앞의 $L$자리를 왼쪽으로 잡는다. 22·23·24인수에서 $L$은 각각 11·12·13이다. 왼쪽에서 홀수 도착으로 확정한 간선을 빼고, 남은 내부 출발점 직후마다 기본색을 바꾼다. 적은 쪽의 색을 1이라 쓰고 그 수를 $m$이라 하자. 두 색이 모두 아홉 자리 이하면 \inpaper{ko:sec7.4}{§7.4}의 01 규칙에서 통과 명단과 짝을 읽고 \inpaper{ko:sec7.9}{§7.9}처럼 각 색 안에서 두 자리 삼진 주소를 준다. 한 색이 열 자리 이상인 경우만 따로 세면 $0\le m\le L-10$이다. 외부 출발점 수 0·1·2를 합쳐 유형은 $3\sum_{j=0}^{L-10}\binom Lj$개다. 23인수의 2,785개 첫 기록 묶음 중 다섯 묶음에서 명단이 달랐다. 명단이 다른 두 후보라도 둘 다 왼쪽에 닿는 같은 출발점에서 후속 응답이 달라지면 구별할 수 있다.

1·2·12·13번에서 읽은 네 비트가 1011인 두 구성의 전체 응답을 대조했다. 23인수 예에서는 둘째 회의 2·12번에서 처음 달라진다. 29인수 예에서는 둘째 응답까지 일치하다가 셋째 회의 1·2번에서 갈린다. 후자의 두 구성에 일반 설계를 쓰면 같은 네 위치의 첫 응답부터 0111과 1001로 갈린다.

{\bfseries\color{Deep}24인수 집계의 조건.} 왼쪽 13자리에서 $m=0$이면 마지막 네 자리만 1로 칠한다. $1\le m\le3$이면 기본색이 0이고 미확정 내부 출발점이 아닌 자리 중 $4-m$개를 1로 바꾸되 13번이 허용되면 포함한다. 첫 색을 더 바꿀 자리를 허용 위치 중 오른쪽부터 고르면 첫 기록 29,890묶음 중 명단 미정이 1,062묶음이다. 이 범위에서만 13번을 우선하고 나머지를 왼쪽부터 고르면 30,110묶음 중 810묶음으로 달라진다. 두 번째 선택은 첫 기록까지 비교했다. 같은 입력 수에서도 첫 색칠이 다르면 통과 명단을 미루는 횟수가 달라진다.

정리 7.1의 설계는 첫 응답에서 통과 명단을 찾지만 두 명단에 같은 후속 색을 줄 수 있는 경우에는 그 확정을 미뤄도 된다. 그런데 앞부분에서 가능한 끝 하나와 뒷부분에서 가능한 끝 하나를 골랐을 때 두 간선이 교차하면 그 선택을 한 식에서 실현할 수 없다. 다음 절에서는 남은 선택들을 어느 때에 독립적으로 조합할 수 있는지 살펴본다.

\diheading{ko:sec8}{§8 서로 독립인 끝과 가설을 판별하는 실험}{제8절}{\textcolor{Teal}{8}\quad 서로 독립인 끝과 가설을 판별하는 실험}

\inpaper{ko:sec7.13}{§7.13}에서 첫 응답을 받고도 세 쌍의 공통 끝이 미정으로 남았다. 각 쌍의 선택 수를 곱해 열두 목록을 얻을 수 있었던 까닭은 무엇인가? 두 후보에서 서로 다른 부분을 가져와 한 식에 함께 놓을 때 무엇이 그 조합을 막는지 살펴본다.

\disub{ko:sec8.1}{8.1 끝자리를 공유해도 독립인 경우}{8.1 끝자리를 공유해도 독립인 경우}

나눗셈 직전의 입력 번호를 제수의 출발점으로 삼아, $i+1$번부터 $t$번까지를 제수로 받는 관계를 $i\to t$로 적는다. 두 쌍만 남은 순수 나눗셈에서 1·2번 제수의 공통 끝을 $a$, 3·4번 제수의 공통 끝을 $b$로 쓰자. 다음 두 예에서 5번부터는 모두 바로 다음 자리에서 닫힌다.

6인수에서 $a$는 3이나 6이고 $b$는 5나 6이다. $a=3$이면 앞의 두 제수가 닫힌 뒤 3번 제수가 열린다. $a=6$이면 뒤의 두 제수를 통째로 감싼다.

\Needspace{106pt}\par\noindent\makebox[\linewidth][c]{\includegraphics[width=.93\linewidth]{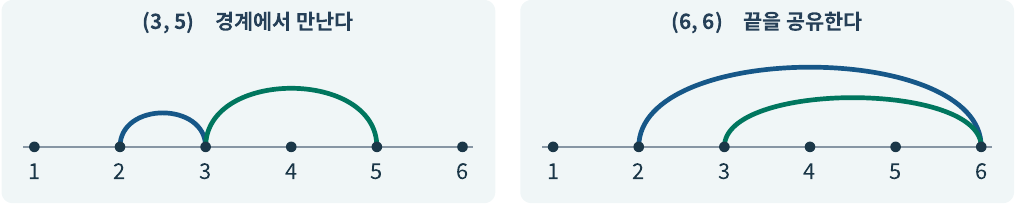}}\par

어느 경우에도 뒤의 두 제수는 5와 6 중에서 끝을 고를 수 있다. 따라서 $(3,5),(3,6),(6,5),(6,6)$이 모두 성립한다. 두 집단이 같은 끝자리 6을 쓸 수 있으면서도 선택은 서로 독립이다.

\disub{ko:sec8.2}{8.2 끝자리가 겹치지 않아도 선택이 충돌하는 경우}{8.2 끝자리가 겹치지 않아도 선택이 충돌하는 경우}

8인수에서는 $a\in\{6,8\}$, $b\in\{5,7\}$인 응답이 있다. 이때 $(6,5),(8,5),(8,7)$이 성립한다. 빠진 조합 $(6,7)$을 직접 그리면 이유가 보인다.

\Needspace{106pt}\par\noindent\makebox[\linewidth][c]{\includegraphics[width=.93\linewidth]{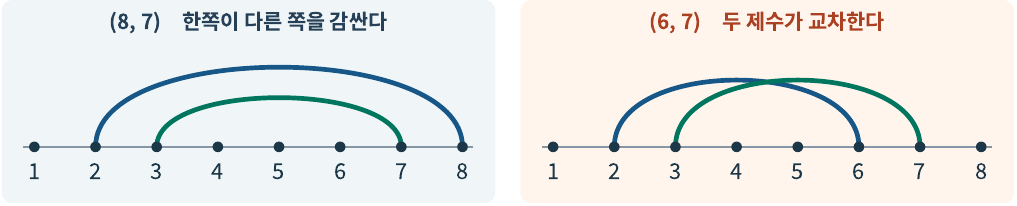}}\par

$2<3<6<7$이므로 2번 제수가 3번 제수의 일부만 포함한다. 괄호식에서 이런 두 부분식은 함께 생길 수 없다.

두 그림에서 파란 선은 2번, 초록 선은 3번 제수를 나타낸다. 여섯 인수에서는 한 끝자리를 함께 쓸 수 있는 두 쌍이 독립이었고, 여덟 인수에서는 끝자리 후보가 서로 다른 두 쌍이 상대의 선택을 제한했다. 각 예의 부호와 실험을 \inpaper{ko:sec7.13}{§7.13}의 둘째 예와 함께 적으면 다음과 같다.

\begin{datatable}
\begin{longtable}{@{}>{\RaggedLeft\arraybackslash}p{65.21pt}>{\Centering\arraybackslash}p{102.31pt}>{\Centering\arraybackslash}p{102.31pt}>{\Centering\arraybackslash}p{95.60pt}>{\RaggedLeft\arraybackslash}p{65.21pt}@{}}
\toprule
\rowcolor{Pale} {\sffamily\bfseries\color{Deep}입력 수} & {\sffamily\bfseries\color{Deep}전체 지수 부호} & {\sffamily\bfseries\color{Deep}첫 색} & {\sffamily\bfseries\color{Deep}전체 응답} & {\sffamily\bfseries\color{Deep}목록 수} \\
\midrule\endhead
6 & \texttt{+-+-+-} & \texttt{001102} & \texttt{11111} & 4 \\
\addlinespace[1.5pt]
8 & \texttt{+-+-+---} & \texttt{00111010} & \texttt{0000111} & 3 \\
\addlinespace[1.5pt]
11 & \texttt{+-+-+--++--} & \texttt{01010011222} & \texttt{1001010100} & 12 \\
\bottomrule
\end{longtable}
\end{datatable}

\disub{ko:sec8.3}{8.3 어느 조합이나 성립하는 조건}{8.3 어느 조합이나 성립하는 조건}

서로 다른 양수 변수를 순서대로 한 번씩 쓰는 곱셈·나눗셈 식에서 연산 기호열과 전체 지수의 부호를 고정한다. 제수마다 허용하는 끝의 집합 $A_i$를 정하고 이 조건에 맞는 끝 목록 {\bfseries\color{Deep}전부}를 $\Omega\ne\varnothing$라 하자. 실험 이력에서 $A_i$를 구할 때는 지금까지 $i$번에서 읽은 모든 응답과 일치하는 자리를 모은다. 읽지 않은 비트는 제약을 주지 않는다.

이 가운데 실제 목록에 등장하는 끝만 모은 집합을 $D_i=\{e_i:e\in\Omega\}$라 쓴다. 다른 제수와의 관계 때문에 $D_i$는 $A_i$보다 작을 수 있다. 출발점을 $C_1,\ldots,C_m$으로 나누고 후보마다 집단 $C_a$의 끝만 남겨 얻은 목록들을 $\Omega_{C_a}$에 모은다.

\begin{quote}\small {\bfseries\color{Deep}정리 8.1 독립 분해.} 다음 두 조건은 동치다.

\begin{enumerate}
\item 각 집단에서 목록을 하나씩 고르면 어느 조합이나 성립한다. 즉 $\Omega=\prod_a\Omega_{C_a}$이다.
\item 서로 다른 집단의 $i<j$에 대해 $i<j<u<v$를 만족하는 $u\in D_i$, $v\in D_j$가 없다.\end{enumerate}\end{quote}

{\bfseries\color{Deep}필요성.} 조건 2에 어긋나는 두 끝은 서로 다른 후보에 나타나더라도 각 집단의 목록에 들어 있다. 이 두 부분 목록을 합치면 교차가 생겨 조건 1을 어긴다.

{\bfseries\color{Deep}충분성.} 집단마다 하나의 후보에서 그 집단의 목록을 통째로 가져오면 집단 안의 비교차와 제수별 허용 조건이 보존되고, 집단 사이의 교차는 조건 2가 막는다. 이제 서로 다른 후보에서 가져온 끝들이 각 자리의 도착 수에 요구되는 홀짝을 함께 지키는지 보여야 한다.

\disub{ko:sec8.4}{8.4 홀짝까지 보존되는 이유}{8.4 홀짝까지 보존되는 이유}

왼쪽부터 끝자리 $t$를 하나씩 본다. $t$에 닿을 수 있는 제수가 하나라도 있으면 그중 가장 이른 출발점을 $i$로 잡는다. $i$가 속하지 않은 집단 $B$를 하나 고르고, 그 집단에서 출발해 $s$에 닿는 제수의 수를 $d_B(s)$라 하자. 모든 후보에서 다음 등식이 성립한다.

\deqn{\sum_{i<s\le t}d_B(s)=\#\{j\in B:i<j<t\}.}

$B$에서 $i$보다 먼저 연 제수가 $(i,t)$에 닿으면 $i\to t$와 교차한다. $t$에 닿는다면 $i$가 가장 이른 출발점이라는 가정에 어긋난다. 반대로 $(i,t)$에서 연 $B$의 제수는 $t$를 넘는 순간 $i\to t$와 교차한다. 조건 2는 $i\to t$를 쓰지 않은 후보에도 이 제약을 주므로, 어느 후보에서나 양변은 같은 제수들을 센다.

앞선 자리에서 집단별 도착 수의 홀짝이 정해졌다고 하자. 위 등식의 오른쪽은 출발점만 세므로 이미 알고 있다. 왼쪽에서 앞선 자리의 기여를 빼면 $d_B(t)$의 홀짝이 정해진다. 이 값을 집단 $B$마다 구해 전체 도착 수의 홀짝에서 빼면 $i$가 속한 집단의 홀짝도 알 수 있다. 아무 제수도 닿지 못하는 자리에서는 모든 도착 수가 0이므로 이 귀납은 첫 자리부터 성립한다. 집단마다 어느 목록을 택하든 전체 홀짝이 보존되며, \inpaper{ko:sec8.7}{§8.7}의 성립 조건에 따라 합친 목록은 $\Omega$에 속한다. $\square$

\disub{ko:sec8.5}{8.5 주어진 응답에서 정확히 세는 방법}{8.5 주어진 응답에서 정확히 세는 방법}

각 출발점을 꼭짓점으로 놓고 $u\in D_i$, $v\in D_j$ 중 $i<j<u<v$인 선택이 있을 때 $i,j$를 잇는다. 정리 8.1의 필요성에 따라 경로로 이어진 두 점은 같은 집단에 속해야 하며, 충분성에 따라 서로 다른 연결성분은 독립이다.

끝이 하나로 정해진 제수는 어느 후보에도 그 끝이 들어 있으므로 다른 제수의 실제 선택과 교차할 수 없다. 거꾸로 고립점이 두 끝 중 하나를 고를 수 있다면 나머지를 고정하고 그 끝만 바꾸어도 후보가 되어야 한다. 그러면 두 자리에서 도착 수의 홀짝이 바뀌므로 고립점의 끝은 하나뿐이다.

\begin{quote}\small {\bfseries\color{Deep}따름정리 8.2.} 가장 잘게 나눈 독립 분해는 유일하며, 그 단위는 이 그래프의 연결성분이다. 끝이 이미 하나로 정해진 제수를 제외하면 남은 연결성분의 개수가 독립적으로 남은 복원 문제의 수다.\end{quote}

\inpaper{ko:sec7.13}{§7.13} 둘째 행의 전체 첫 응답 \texttt{1001010100}에서 미정인 출발점 1·2·3·4·6·8번만 읽으면 \texttt{100111}이다. 이 여섯 곳의 실제 끝 집합은 아래와 같다. 첫 행에서 3번에 5를, 4번에 6을 택하면 $3<4<5<6$으로 교차한다. 같은 행의 두 출발점은 이처럼 서로 이어지고 행과 행 사이에는 연결이 없다. 각 행에서 두 끝이 같아야 하는 까닭은 그 행의 두 후보 자리에서 도착 수의 홀짝이 각각 고정되기 때문이다.

\begin{datatable}
\begin{longtable}{@{}>{\Centering\arraybackslash}p{126.43pt}>{\Centering\arraybackslash}p{187.84pt}>{\RaggedLeft\arraybackslash}p{130.77pt}@{}}
\toprule
\rowcolor{Pale} {\sffamily\bfseries\color{Deep}출발점} & {\sffamily\bfseries\color{Deep}가능한 공통 끝} & {\sffamily\bfseries\color{Deep}선택 수} \\
\midrule\endhead
3·4 & 5, 6 & 2 \\
\addlinespace[1.5pt]
2·6 & 7, 8 & 2 \\
\addlinespace[1.5pt]
1·8 & 9, 10, 11 & 3 \\
\bottomrule
\end{longtable}
\end{datatable}

\disub{ko:sec8.6}{8.6 한 번으로 임의의 개수까지 나누는 구성}{8.6 한 번으로 임의의 개수까지 나누는 구성}

열한 인수의 예에서는 한 번의 실험으로 문제가 세 쌍으로 나뉘었다. 색 수를 자유롭게 정하면 한 번에 몇 쌍까지 나눌 수 있을까? 임의의 $k\ge1$에 대해 $n=3k+1$인 순수 나눗셈을 택한다. $j=0,\ldots,k-1$에 대해 $a=3j+1$로 놓는다. $a+2$번은 $a+3$에서 닫히고 $a,a+1$번은 둘 다 $a+2$에서 닫히는 식의 전체 지수를 준다. 그러면 각 $a+3$에서 도착 수가 홀수다. 가장 늦게 연 $a+2$번은 반드시 그곳에서 닫히고, 이를 빼면 모든 자리에 짝수 개가 남는다.

첫 색을 $0,1,1,1,2,2,2,\ldots,k,k,k$로 칠한다. 응답이 100의 $k$회 반복이면 $a+1$번은 같은 색인 $a+2$나 $a+3$에서 닫힌다. 앞의 묶음들을 차례로 처리하고 나면 거기서 짝을 이룰 수 있는 것은 $a$번뿐이다. 그다음 묶음은 빨라도 $a+3$에서 열리기 때문이다. 두 선택은 모두 가능하며 이웃한 묶음은 경계에서 닿기만 한다.

관측 전에는 남은 모든 제수가 마지막에서 함께 끝날 수 있다. 남은 출발점이 모두 $n-1$보다 앞서므로 $n-1$에서도 함께 닫힐 수 있다. 따라서 서로 다른 두 출발점은 모두 연결된다. 한 번의 관측 뒤에는 $k$개의 독립된 쌍과 $2^k$개의 목록이 남는다. 이 구성은 $k+1$색을 쓴다.

예를 들어 $k=2$이면 7인수에 색을 \texttt{0111222}로 칠한다. 응답 \texttt{100100}에서 첫 쌍은 3·4 중 한 곳을, 다음 쌍은 6·7 중 한 곳을 고른다.

\disub{ko:sec8.7}{8.7 정리에서 쓴 성립 조건}{8.7 정리에서 쓴 성립 조건}

\inpaper{ko:sec8.4}{§8.4}에서 집단별 목록을 합쳐도 교차가 생기지 않고 도착 수의 홀짝이 유지됨을 보였다. 그 목록으로 실제 괄호식을 구성해 보자. 출발점 집합을 $S$, 전체 지수 부호를 $s_1,\ldots,s_n$으로 쓰고 $s_{n+1}=+1$로 둔다. $t$에 도착하는 수를 $d(t)$라 하면 $t$를 지날 때 닫힌 수와 새로 연 수가 덮는 횟수의 홀짝을 바꾼다. 그러므로

\deqn{d(t)\equiv [s_t\ne s_{t+1}]+[t\in S]\pmod 2.}

거꾸로 이 합동식과 $s_{n+1}=+1$에서 모든 부호를 오른쪽부터 복원할 수 있다. 각 끝이 출발점보다 뒤에 있고 교차가 없으면 그 목록을 실현하는 나무도 존재한다. 이를 보이기 위해 곱셈 자리 $i$에는 임시로 끝 $i+1$을 적는다. 길이 1인 간선은 새 교차를 만들지 않는다.

구간 $[l,r]$ 안의 각 연산에 배정한 끝이 모두 이 구간 안에 있다고 하자. $l<r$이면 $r-1$번 연산은 반드시 $r$에 닿으므로 $r$에 닿는 첫 연산 $h$를 뿌리로 고를 수 있다. 그보다 앞선 연산의 끝이 $h$를 넘으면 $h\to r$과 교차하거나 $h$보다 먼저 $r$에 닿게 된다. 따라서 두 자식 구간 $[l,h]$, $[h+1,r]$에도 같은 절차를 적용할 수 있다. 한 입력에 이르기까지 이 과정을 반복하면 원하는 이진나무를 얻는다.

도착 수를 셀 때는 임시로 보탠 곱셈의 끝을 제외한다. \inpaper{ko:sec5.1}{§5.1}에 따라 $i\to t$의 응답은 누적 배율의 색으로 읽은 $[c_i\ne c_t]$이므로, 제수마다 끝을 $A_i$ 안에서 택하면 관측 기록까지 보존된다.

\disub{ko:sec8.8}{8.8 가능한 끝을 계산하는 절차}{8.8 가능한 끝을 계산하는 절차}

정리 8.1을 적용하려면 각 제수에 허용한 끝이 전체 식에도 나타날 수 있는지 가려야 한다. 먼저 짧은 구간부터 $[l,r]$의 결합 가능 여부를 표에 적는다. 한 입력은 언제나 가능하며, 두 입력 이상이면 두 자식 구간이 모두 가능한 분할 $h$를 찾는다. 각 부분식의 첫 입력은 그 안에서 지수 $+1$을 가지므로 두 자식의 첫 부호는 곱셈일 때 $s_{h+1}=s_l$, 나눗셈일 때 $s_{h+1}=-s_l$을 만족해야 한다. 나눗셈에서는 $r\in A_h$도 확인한다.

전체 구간에서 출발해 길이가 긴 순서로 도달한 구간의 가능한 분할을 모두 살핀다. 각 분할의 두 자식을 표시하고, $h$가 나눗셈이면 $r$을 $D_h$에 넣는다. 같은 구간에서 안쪽 분할을 바꾸어도 구간의 범위와 첫 부호가 그대로여서 바깥의 선택이 유지된다. 따라서 이 과정은 전체 식에 들어가는 끝을 빠짐없이, 또 그런 끝만 남긴다.

Quimper와 Walsh [\inpaper{ko:ref20}{20}]도 짧은 구간에서 가능한 규칙을 모은 뒤 전체 구간에서 거꾸로 내려오며 완전한 해에 참여하는 선택을 표시한다. 여기서는 그 과정에서 나눗셈 자리 $h$마다 오른쪽 자식의 맨 끝 $r$을 남긴다. 부록 H.7에서는 이 기록으로 절단선을 넘는 출발점을 찾는다.

$q$회 응답의 허용표를 만드는 데 $O(qn^2)$, 두 차례 구간을 살피는 데 $O(n^3)$ 시간이 든다. 분할은 필요할 때 다시 계산하므로 입력을 제외한 공간은 $O(n^2)$이면 된다. 그래프는 각 $i$에서 $j$를 큰 쪽부터 훑으며 $D_i$ 중 $j$를 넘는 최소 원소를 갱신해 만든다. 이 원소가 존재하고 $\max D_j$보다 작을 때만 두 점을 이으면 되므로 $O(n^2)$ 시간이 더 든다.

순수 나눗셈에서는 같은 표로 후보 수도 센다. 구간의 끝 $r$에 처음 닿는 출발점이 뿌리로 유일하게 정해지므로

\deqn{C(l,l)=1,\qquad C(l,r)=\sum_{\substack{l\le h<r,\ r\in A_h\\s_l=-s_{h+1}}}C(l,h)C(h+1,r).}

유일성만 판정할 때는 각 칸을 2까지만 센다. 곱셈이 섞이면 같은 끝 목록에 여러 나무가 대응할 수 있으므로 나무 수를 그대로 목록 수로 쓸 수 없다.

\inpaper{ko:sec8.1}{§8.1}의 여섯 인수 예로 돌아가자. 두 쌍의 공통 끝 후보는 $\{3,6\}$과 $\{5,6\}$이다. 색은 맞지만 전체 식에서 실현되지 않는 $2\to4$까지 넣으면 $3\to5$와 교차해 독립인 두 쌍을 잘못 합친다. 반대로 실제 네 조합 중 $(3,5),(6,6)$만 골라 남기면 끝 집합이 같아도 두 쌍을 자유롭게 조합할 수 없다.

2–7인수의 모든 연산열에서 제수별 허용 조건으로 얻는 후보 집합 8,814개와 그 집합분할 479,604건을 대조했다. 그 안에는 세 색 이하의 한 회로 얻은 6,978개 집합의 분할 314,510건도 포함된다. 순수 나눗셈에 한정하여 3–7인수에서 한 회 뒤 둘 이상 남은 집합은 길이 순으로 0, 1, 10, 81, 645개였다. 이 737개 집합을 둘로 나누어 실제로 재조합한 21,283건에서도 교차 판정과 결과가 일치했다.

이 판정으로 알 수 있는 것은 각 성분의 후보들을 자유롭게 조합할 수 있다는 사실이다. 성분별로 고른 다음 실험을 한 회에 시행하려면 \inpaper{ko:sec7.10}{§7.10}에서처럼 공유하는 자리의 색이 서로 맞는지도 확인해야 한다.

\disub{ko:sec8.9}{8.9 끝 목록 하나를 확인하는 비용}{8.9 끝 목록 하나를 확인하는 비용}

전체 목록을 복원하려면 모든 후보를 서로 구별해야 한다. 한 목록을 표적으로 삼을 때는 그 목록과 같은 기록을 보내는 다른 후보가 있는지만 살피면 된다. \inpaper{ko:sec6.1}{§6.1}의 공통 끝 $j$가 지정한 $j_*$인지 확인하려면 $j_*$에만 다른 색을 주고 첫 비트를 읽으면 된다. 반면 $j$를 처음부터 모르면 $n-2$개 후보를 한 회에 세 갈래씩 나누어야 한다.

{\bfseries\color{Deep}두 표적을 각각 알아보는 경우.} 부록 H.2의 29인수 두 목록을 다시 보자. 출발점 $1,2,12,13,20,25$의 끝을 순서대로 쓰면 (가)는 $(11,11,26,26,26,26)$, (나)는 $(26,13,13,26,26,26)$이고 나머지 끝은 모두 바로 다음 자리다. 같은 부호류의 1,090개 목록에 부록 H.2의 세 색칠을 적용하면 84비트 중 15개만 달라진다. 이 15개 각각에 대해 그 한 비트만 다른 두 후보가 있으므로, 전체를 복원할 관측 위치를 미리 정한다면 15개가 모두 필요하다.

(가)와 (나)를 각각 확인하는 데는 같은 실험에서 여섯 비트면 충분하다. 회차와 출발점을 짝지어 $(1,2),(1,13),(2,13),(3,13),(3,20),(3,1)$ 순으로 읽으면 두 표적에서 모두 후보 수가 228, 60, 18, 10, 2, 1로 줄어든다. 표적을 하나씩 따로 확인했다. 달라질 수 있는 15개 비트 중 다섯 개를 고르는 3,003가지 모두에서 해당 표적과 응답이 같은 다른 후보가 남았다. 표적과 같은 응답을 따라가는 동안에는 읽는 순서를 바꾸어도 이 하한이 유지된다.

실험부터 새로 고를 때는 2·11번에 색 1, 26번에 색 2, 나머지에 색 0을 준다. 13·2·12번 순서로 읽으면 \texttt{101}은 (가), \texttt{110}은 (나)만 남긴다. 실제로 첫 비트가 1이면 $e_{13}=26$이므로 그 안의 20·25번도 26에 닿는다. 12번은 13과 26 사이에서 닫히면 교차하고, 26을 지나면 1·2번까지 26에 닿지 못해 그곳의 짝이 모자란다. 따라서 $e_{12}$는 13 또는 26이다. 2번이 그대로이면 $e_2=11$이고 1번이 함께 닫혀 (가)가 된다. 12번이 그대로이면 $e_{12}=13$이고 2번이 함께 닫혀 (나)가 된다.

한 절차에서 두 표적을 각각 알아보는 데 두 비트로 충분할까? 매번 한 제수의 끝이 원하는 집합에 속하는지를 물을 수 있고, 첫 답에 따라 둘째 질문을 바꿀 수 있다고 하자. (가)와 (나)에서 각각 13·20번 끝만 함께 21로 옮긴 대안을 생각하자. 각 표적을 대안과 가르려면 두 자리 가운데 하나를 반드시 읽어야 한다. 그런데 (가)와 (나), 그리고 (가)의 첫 두 끝만 3으로 바꾼 세 번째 후보는 13·20번 끝이 서로 같다. 세 후보만 있다면 방금 정한 색칠에서 1·2번의 응답이 차례로 10, 11, 01이므로 둘만 읽어도 된다. 13·20번의 끝을 옮긴 두 대안은 이 두 자리에서 각각의 표적과 같은 답을 보낸다.

13·20번 중 하나를 먼저 읽으면 남은 한 비트로 세 후보를 구별해야 한다. 다른 자리를 먼저 읽어도 두 표적의 첫 답이 같으면 두 번째 비트를 대안과 가르는 데 써야 하므로 두 표적이 함께 남는다. 첫 답이 다르면 세 번째 후보가 어느 한 표적과 함께 남는다. 그 갈래에서도 대안을 가리려면 13·20번 중 하나를 읽어야 하므로 세 번째 후보와 표적을 가를 수 없다.

이제 13·2·12번의 세 비트로 두 표적을 알아본 색칠에서, 다른 응답에는 후보가 얼마나 남는지 보자. 여섯 끝을 $(j,j,14,14,26,26)$으로 두고 $j$를 3–10, 12, 14–20, 27–29에서 고른 19개가 같은 전체 응답을 보낸다. \inpaper{ko:sec8.8}{§8.8}로 이 응답에 맞는 목록을 모두 세면 155개다. 그중 이 19개에서는 첫 두 제수의 공통 끝만 달라진다. 남은 두 회로는 공통 끝 아홉 곳까지만 구별할 수 있다. 이 색칠을 첫 실험에 쓰면 세 회 안에 전체를 복원할 수 없다.

{\bfseries\color{Deep}임의의 표적을 확인하는 두 실험.} 이제 연산열과 부호에 맞는 끝 목록 $E$ 하나가 주어졌다고 하자. 매회 모든 제수의 비트를 받고 색 수에는 제한을 두지 않는다. 곱셈 자리를 알려진 간선 $i\to i+1$로 채운 뒤 $i$의 부모를 $e_i$로 정하면 번호가 계속 커져 뿌리 $n$에 이르는 나무가 된다.

뿌리의 깊이는 0이다. 깊이 $d$에서 부모가 같은 형제들을 한데 모으고 그들의 직계 자식 전부를 같은 묶음에 넣는다. 깊이 0은 뿌리와 직계 자식 한 묶음이다.

\begin{itemize}
\item 첫 실험에서는 짝수 깊이에서 시작하는 묶음마다 서로 다른 색을 준다.
\item 둘째 실험에서는 홀수 깊이에서 시작하는 묶음마다 서로 다른 색을 주고, 뿌리에는 따로 한 색을 준다.\end{itemize}

표적을 $E=(e_i)$, 실제 목록을 $F=(f_i)$라 하자. $D$는 $e_i\ne f_i$인 번호의 집합이며, $M$은 표적의 예측과 실제 비트가 두 실험 중 한 번이라도 다른 번호의 집합이다. 위의 두 실험에서는 다음이 성립한다.

\deqn{M\subseteq D\subseteq M\cup\{i:e_i\in M\}.}

같은 끝은 같은 비트를 내므로 왼쪽 포함이 성립한다. 오른쪽을 보이기 위해 $i\in D$에서 $j=e_i$로 두자. $j$를 부모로 삼아 그 형제들과 자식들을 함께 묶은 회차에 $i,j$의 색이 같다. 차이가 숨으려면 $f_i$도 그 묶음에 있어야 한다.

{\bfseries\color{Deep}실제 끝이 짧아졌다면} $i<f_i<j$이다. 표적에서 $f_i$의 부모를 따라가면 $i\to j$를 교차할 수 없으므로 $j$를 만난다. $j$와 그 자식들을 묶은 회차에 차이가 드러나지 않았다면 $f_i$도 이 묶음에 속한다. 묶음은 두 깊이에만 걸치므로 $f_i$는 $j$의 직계 자식이다. 다른 회차에 $i$와 $f_i$가 형제로 묶이고 $j$는 그 밖에 있어 차이가 드러난다.

{\bfseries\color{Deep}실제 끝이 길어졌다면} $j$는 뿌리가 아니다. $j$와 그 형제들, 그들의 자식들은 모두 $j$의 부모 $e_j$보다 앞선다. 따라서 차이가 드러나지 않았다면 $j<f_i<e_j$이다. 실제 목록에서 교차하지 않으려면 $f_j\le f_i<e_j$다. 따라서 $j$의 끝은 짧아졌고, 바로 위의 논증에 따라 $j\in M$이다. 결국 $D$가 비어 있지 않으면 $\max D=\max M$이다.

이로써 표적과 한 곳이라도 다르면 적어도 한 응답이 달라진다. 따라서 입력 수와 관계없이 두 회로 표적을 확인할 수 있다. 이 두 실험은 표적에서 미리 정한다.

\disub{ko:sec8.10}{8.10 한 번으로 막히는 첫 표적}{8.10 한 번으로 막히는 첫 표적}

표적을 본 뒤에 색칠을 정하고 색을 얼마든지 쓸 수 있어도 한 회로 확인할 수 없는 경우가 있다. 10인수 순수 나눗셈에서 지수 부호가 양·음으로 교대하는 143개 후보 가운데 다음 목록을 택한다.

\deqn{E=(3,3,7,6,6,7,9,9,10).}

예를 들어 3·6번 제수는 함께 7번에서 끝난다. 아래 표에서 한 번에 한 쌍만 바꾸고 나머지는 원래대로 둔다. 모두 $i<j<e_i<e_j$인 교차를 만들지 않으며 각 자리의 도착 수가 짝수만큼 달라진다. 일곱 목록이 모두 같은 부호류에서 실제로 가능하다.

\begin{datatable}
\begin{longtable}{@{}>{\Centering\arraybackslash}p{59.07pt}>{\Centering\arraybackslash}p{110.53pt}>{\Centering\arraybackslash}p{275.43pt}@{}}
\toprule
\rowcolor{Pale} {\sffamily\bfseries\color{Deep}바꿀 출발점} & {\sffamily\bfseries\color{Deep}공통 끝을 옮길 곳} & {\sffamily\bfseries\color{Deep}표적과 구별하기 위한 필요조건} \\
\midrule\endhead
1·2 & 3에서 7, 9, 10으로 각각 & $c_3$은 $c_7,c_9,c_{10}$과 모두 달라야 한다. \\
\addlinespace[1.5pt]
4·5 & 6에서 7로 & $c_6\ne c_7$ \\
\addlinespace[1.5pt]
7·8 & 9에서 10으로 & $c_9\ne c_{10}$ \\
\addlinespace[1.5pt]
3·6 & 7에서 9, 10으로 각각 & 둘 중 어느 곳으로 옮겨도 두 비트 중 하나 이상이 바뀌어야 한다. \\
\bottomrule
\end{longtable}
\end{datatable}

끝을 옮겼는데 전후 끝의 색이 같으면 바뀐 두 제수의 응답도 그대로다. 앞 세 행의 다섯 대안을 지운 실험이라면 표의 세 조건을 모두 만족한다. 따라서 표적의 3·6번은 7번과 색이 달라 응답이 둘 다 1이다.

9번과 10번은 색이 다르므로, 그중 적어도 한 곳은 6번과도 다르다. 그곳을 $t$라 하자. 첫 행에 따라 $t$는 3번과도 색이 다르다. 그러면 3·6번의 공통 끝을 7에서 $t$로 옮겨도 두 응답은 그대로 11이다. 나머지 제수의 끝은 바꾸지 않았다.

\begin{quote}\small 결국 어떤 색칠에서도 일곱 대안 중 하나 이상이 표적과 같은 전체 응답을 낸다. 한 회의 색 수를 늘려도 이 충돌은 사라지지 않는다.\end{quote}

열 자리의 색 이름을 지우고 가능한 분할 115,975개를 모두 대조했다. 일곱 대안 각각에 대해 그 대안만 표적과 겹치는 색칠도 있었다. 따라서 이 일곱 대안 중 하나라도 빼면 표적을 나머지 여섯 대안과 모두 구별하는 색칠이 남는다.

\disub{ko:sec8.11}{8.11 같은 표적을 확인하는 이진 색칠 두 개}{8.11 같은 표적을 확인하는 이진 색칠 두 개}

첫 색칠을 \texttt{0000000011}, 둘째를 \texttt{0000001001}로 정한다. 표적에서 변하는 제수 번호는 각각 7·8과 3·6·7·9다. 두 색만 쓰면 출발색과 변화 여부로 끝색을 알 수 있다. 두 회의 끝색을 나란히 적은 주소 01, 10, 11은 각각 7, 9, 10번 자리에만 있다. 따라서 표적과 응답이 같은 목록은

\deqn{e_3=e_6=7,\qquad e_7=e_8=9,\qquad e_9=10}

을 만족한다. 나머지 네 끝의 주소는 00이다. 8에 닿으면 $7\to9$와 교차하고, 1·2번이 4–6에 닿으면 $3\to7$과 교차한다. 끝은 출발점보다 뒤에 있고 10 앞에서는 짝수 개씩 닫힌다. 따라서 1·2번은 3, 4·5번은 6에서 닫혀 표적이 확정된다.

\begin{datatable}
\begin{longtable}{@{}>{\Centering\arraybackslash}p{64.63pt}>{\RaggedLeft\arraybackslash}p{131.52pt}>{\RaggedLeft\arraybackslash}p{134.52pt}>{\RaggedLeft\arraybackslash}p{107.17pt}@{}}
\toprule
\rowcolor{Pale} {\sffamily\bfseries\color{Deep}길이} & {\sffamily\bfseries\color{Deep}순수 나눗셈 표적} & {\sffamily\bfseries\color{Deep}한 회 이내로 확인} & {\sffamily\bfseries\color{Deep}한 회 불가능} \\
\midrule\endhead
2–7 & 196 & 196 & 0 \\
\addlinespace[1.5pt]
8 & 429 & 429 & 0 \\
\addlinespace[1.5pt]
9 & 1,430 & 1,430 & 0 \\
\addlinespace[1.5pt]
10 & 4,862 & 4,861 & 1 \\
\bottomrule
\end{longtable}
\end{datatable}

한 회의 가능 여부는 두 경로로 확인했다. 길이 9인 색칠 25개에서 각 표적에 맞는 한 줄을 골라 앞 $n$자리만 쓰면 2–9인수의 2,055개 표적을 모두 확인한다. 따로 생성한 2–10인수의 성공 증인 6,916개도 오른쪽부터 부모를 고르는 방식으로 다시 검사했다. 곱셈은 $i\to i+1$을 채우고 $s_{i+1}$을 뒤집으면 된다. 채운 간선의 응답은 이미 알기 때문에 혼합식에도 짧은 쪽 상한이 적용된다.

세 입력까지는 주어진 연산열과 전체 부호에서 끝 목록이 하나로 정해진다. \inpaper{ko:sec8.10}{§8.10}의 표적과 일곱 대안은 뒤에 한 칸짜리 간선을 같은 수만큼 붙여도 기존 자리에서의 충돌이 유지된다. 4인수부터는 공통 끝 3과 4를 구별하는 데 적어도 한 번이 필요하다. 이 두 하한을 앞의 구성과 합치면 다음 결론을 얻는다.

\begin{quote}\small {\bfseries\color{Deep}정리 8.3.} 표적을 확인하는 데 필요한 최소 횟수를 주어진 길이의 모든 표적에서 최대로 잡으면 1–3인수에서는 0, 4–9인수에서는 1, 10인수부터는 2이다. 이때 누적 배율의 종류에는 제한이 없다.\end{quote}

\disub{ko:sec8.12}{8.12 가설이 틀렸을 때 드러나는 위치}{8.12 가설이 틀렸을 때 드러나는 위치}

\inpaper{ko:sec8.9}{§8.9}에서 $D$가 비었는지를 판별했고, 가장 오른쪽의 불일치까지 알아냈다. 같은 두 응답으로 그 앞의 불일치까지 모두 찾을 수 있는지 다음 예에서 살펴본다.

\begin{datatable}
\begin{longtable}{@{}>{\Centering\arraybackslash}p{133.57pt}>{\Centering\arraybackslash}p{91.19pt}>{\Centering\arraybackslash}p{91.19pt}>{\Centering\arraybackslash}p{121.89pt}@{}}
\toprule
\rowcolor{Pale} {\sffamily\bfseries\color{Deep}6인수 끝 목록} & {\sffamily\bfseries\color{Deep}색 \texttt{011000}} & {\sffamily\bfseries\color{Deep}색 \texttt{000001}} & {\sffamily\bfseries\color{Deep}표적과 다른 위치} \\
\midrule\endhead
표적 $(6,4,4,6,6)$ & 01100 & 10011 & 없음 \\
\addlinespace[1.5pt]
$(5,4,4,5,6)$ & 01100 & 00001 & 1·4 \\
\addlinespace[1.5pt]
$(5,5,5,5,6)$ & 01100 & 00001 & 1·2·3·4 \\
\bottomrule
\end{longtable}
\end{datatable}

두 대안에서 응답이 어긋난 곳은 똑같이 1·4번이다. 마지막 행에서 2·3번 제수의 끝은 4에서 5로 옮겨 갔다. 두 색칠 모두 4번과 5번에 같은 색을 주므로 응답은 달라지지 않았다. 이를 구별하려면 부모가 같은 형제들까지 한데 묶던 방식을 다음과 같이 바꿀 수 있다.

\begin{enumerate}
\item 짝수 깊이의 각 부모를 자기 직계 자식과 묶는다. 묶음마다 다른 색을 준다.
\item 홀수 깊이의 각 부모에 같은 절차를 쓴다. 뿌리는 따로 한 색을 준다.
\item 깊이의 홀짝에 따라 두 색을 준다.\end{enumerate}

제수 $i$의 가설 끝 $j=e_i$에 대해 $j$의 깊이에 해당하는 회차와 셋째 회차를 차례로 읽는다. {\bfseries\color{Deep}두 응답이 01일 때, 그리고 그때에만 실제 끝이 $j$다.} 두 응답 중 앞의 것이 0이면 $f_i$는 $j$ 또는 $j$의 직계 자식이다. 그중 $i$와 깊이의 홀짝이 다른 것은 $j$ 하나다. 이 판정이 모든 $i$에서 동시에 성립하므로 불일치 명단 전체를 세 회 안에 얻는다. 표의 두 대안은 \inpaper{ko:sec8.9}{§8.9}의 색칠에서 겹쳤다. 다른 두 색칠을 고르거나 첫 응답에 따라 둘째 색칠을 바꾸면 모든 불일치 명단을 두 회 안에 구할 수 있을까? 이 물음은 아직 열려 있다.

\disub{ko:sec8.13}{8.13 100인수에서 첫 실험의 무변화가 남긴 후보}{8.13 100인수에서 첫 실험의 무변화가 남긴 후보}

가설 하나를 일찍 알아보는 실험을 택하면 다른 응답에서 후보가 얼마나 남을까? 부호열의 앞부분을 고정하고 길이를 바꾸어 비교한다. $n\ge7$인 순수 나눗셈에서 처음 여섯 부호를 \texttt{+-+-+-}로 두고 이후는 모두 양으로 놓는다. 5·6번 입력만 두 배로 하면 두 지수가 반대여서 전체값은 그대로이고, 5번에서만 누적 배율이 달라진다. 따라서 2번 제수가 변하는 경우는 $e_2=5$일 때뿐이다.

도착 수는 2–6번 및 $n$번에서 짝수, 7번부터 $n-1$번까지는 홀수다. 홀수인 자리마다 직전에 연 간선을 하나씩 닫고 나면 $1,2,3,4,5,n-1$번이 남는다. 두 간선씩 닫는 자리를 순서대로 $z_1,z_2,n$이라 쓰면 $3\le z_1\le z_2$, $5\le z_2\le n$이어야 한다. 거꾸로 이 조건이면 매번 최근에 연 두 간선을 꺼낼 수 있어 목록이 하나로 정해진다. 따라서 후보 수는 $\sum_{j=5}^n(j-2)=(n^2-3n-4)/2$이다.

$n=100$일 때 4,848개 목록에서 앞의 다섯 끝은 다음 일곱 꼴로 나뉜다. $6\le i<n$에서는 언제나 $e_i=i+1$이다. 다른 길이에서도 끝 번호 100을 $n$으로 바꾸면 같은 표를 쓸 수 있다.

\begin{datatable}
\begin{longtable}{@{}>{\Centering\arraybackslash}p{68.23pt}>{\Centering\arraybackslash}p{165.99pt}>{\RaggedLeft\arraybackslash}p{83.43pt}>{\Centering\arraybackslash}p{120.20pt}@{}}
\toprule
\rowcolor{Pale} {\sffamily\bfseries\color{Deep}꼴} & {\sffamily\bfseries\color{Deep}$(e_1,e_2,e_3,e_4,e_5)$} & {\sffamily\bfseries\color{Deep}개수} & {\sffamily\bfseries\color{Deep}첫 다섯 응답} \\
\midrule\endhead
A & $(3,3,5,5,100)$ & 1 & 00111 \\
\addlinespace[1.5pt]
B & $(5,4,4,5,100)$ & 1 & 10011 \\
\addlinespace[1.5pt]
C & $(5,5,5,5,100)$ & 1 & 11111 \\
\addlinespace[1.5pt]
D & $(3,3,100,t,t)$ & 95 & 00001 \\
\addlinespace[1.5pt]
E & $(100,4,4,t,t)$ & 95 & 00001 \\
\addlinespace[1.5pt]
F & $(100,t,5,5,t)$ & 95 & 00111 \\
\addlinespace[1.5pt]
G & $(100,u,u,t,t)$ & 4,560 & 00001 \\
\bottomrule
\end{longtable}
\end{datatable}

$6\le t\le100$이고 G에서는 $t\le u\le100$이다. 2번 응답이 1이면 C가 확정된다. 0이면 C만 지워져 4,847개가 남고, 이 중 1번이 1이면 B, 3번이 1이면 A·F, 둘 다 0이면 D·E·G다. 세 갈래의 크기는 각각 1, 96, 4,750이다.

이제 2번이 0인 경우에 첫 회의 다른 비트를 얼마나 더 남겨야 다음 두 실험에 도움이 되는지 따져 보자. 최종 기록별로 남은 후보 수를 세어 그중 가장 큰 수를 최소화한 결과가 다음 표다. 달성하는 색칠과 하한은 부록 G.2 및 G.6–G.14에 제시한다.

\begin{datatable}
\begin{longtable}{@{}>{\Centering\arraybackslash}p{118.07pt}>{\Centering\arraybackslash}p{186.67pt}>{\RaggedLeft\arraybackslash}p{140.30pt}@{}}
\toprule
\rowcolor{Pale} {\sffamily\bfseries\color{Deep}첫 회에 보존한 응답} & {\sffamily\bfseries\color{Deep}이후 두 회의 조건} & {\sffamily\bfseries\color{Deep}가장 큰 묶음의 최소 크기} \\
\midrule\endhead
2번 & 매회 한 비트만 읽음 & 1,212 \\
\addlinespace[1.5pt]
2번 & 매회 제수별 응답 전체 & 62 \\
\addlinespace[1.5pt]
2·3번 & 매회 제수별 응답 전체 & 60 \\
\addlinespace[1.5pt]
전체 & 매회 제수별 응답 전체 & 60 \\
\addlinespace[1.5pt]
전체 & 매회 제수별 응답 전체, 세 색 이내 & 66 \\
\bottomrule
\end{longtable}
\end{datatable}

첫 응답의 3번을 함께 보존하면 가장 큰 묶음이 62개에서 60개로 줄어든다. 이때 어느 제수의 끝까지 알게 되는가? 2·3번을 보존한 설계에서 둘째 회에 후보 37개가 남은 갈래가 있다. 여기서 멈추면 지수로 이미 알았던 94개 외에 새로 정해진 끝이 없다. 이 갈래를 한 번 더 나누면 어느 갈래에서나 적어도 95개가 확정된다. 이때 전체 후보는 89개 묶음으로 갈리고, 각 묶음의 원소도 첫 응답 전체를 보존한 설계와 일치한다. 2번만 보존한 설계에서도 42개가 섞인 갈래를 더 나누면 최악 62개를 유지하며 95개를 확정한다. 이 두 갈래에서 추가로 읽은 비트와 구별되는 목록은 부록 G.7에 적었다.

\disub{ko:sec8.14}{8.14 하나씩 확정하는 일과 가장 큰 묶음을 줄이는 일}{8.14 하나씩 확정하는 일과 가장 큰 묶음을 줄이는 일}

{\bfseries\color{Deep}29인수에서 한 비트의 대가.} 같은 부호열을 29인수에서 끊으면 375개가 남는다. 5·6번을 두 배로 하면 2번 한 비트로 C를 확정할 수 있지만, D의 24개는 첫 응답이 모두 같다. 남은 두 회로는 아홉 곳만 가르므로 전체 복원에는 첫 실험까지 네 회가 필요하다. 첫 응답을 쓰지 않아도 정리 7.1에 따라 세 회를 더 쓰면 모두 가릴 수 있다.

그렇다면 세 회 안에 전체를 복원하면서 첫 회에 표적도 알아볼 수 있을까? 다음 세 색칠을 미리 정한다. 첫 회의 1·2번을 먼저 읽으면 \texttt{00}은 B, \texttt{01}은 C만 남기고 \texttt{10}과 \texttt{11}은 각각 115개와 258개를 남긴다. 뒤의 두 경우에는 첫 회의 나머지 응답과 다음 두 회의 기록까지 쓰면 된다.

\begin{datatable}
\begin{longtable}{@{}>{\RaggedLeft\arraybackslash}p{120.91pt}>{\Centering\arraybackslash}p{331.33pt}@{}}
\toprule
\rowcolor{Pale} {\sffamily\bfseries\color{Deep}회차} & {\sffamily\bfseries\color{Deep}29자리의 누적 배율을 나타내는 색} \\
\midrule\endhead
1 & \texttt{01210000000001111111222222222} \\
\addlinespace[1.5pt]
2 & \texttt{22010001112220001222000111222} \\
\addlinespace[1.5pt]
3 & \texttt{01210120120120122012012012012} \\
\bottomrule
\end{longtable}
\end{datatable}

세 회의 보장을 지키면서 첫 회에 한 후보를 확정하려면 두 비트가 최소다. 한 비트만으로 고립되는 후보라면 그 제수의 끝을 다른 후보가 단 한 번도 쓰지 않아야 한다. \inpaper{ko:sec8.13}{§8.13}의 표에서 이런 끝은 $e_2=5$와 $e_3=6$뿐이다. 그런데 G에서 $t=6$으로 두고 $u=7,\ldots,29$를 택한 23개에서는 그 한 비트가 일정하다. 두 끝 $e_2,e_3$만 달라질 수 있고 그중 한 비트가 일정하므로 첫 회에는 많아야 두 갈래다. 이 23개에서 $e_2=e_3$이므로 뒤의 두 회에는 각각 세 갈래까지 나뉜다. 따라서 기록은 많아야 $2\cdot3^2=18$가지다. 이 세 색칠의 일반적인 구성은 부록 G.8에 제시한다.

{\bfseries\color{Deep}100인수에서 확정을 미루는 경우.} 한 갈래에 남은 후보 4,750개 중 하나를 표적으로 고른다. 둘째 실험이 끝날 때까지 표적과 끝이 다른 제수의 명단을 반드시 확정하면 셋째 실험 뒤에도 어느 한 갈래에 적어도 125개가 남는다. 가장 큰 묶음을 정확히 125개로 줄일 수 있는지는 열려 있다. 부록 G.4–G.6에서는 관측과 가설의 차이를 다음 실험에 쓰면서 명단의 확정을 미뤄 최악 60개를 얻는다.

첫 실험에서 2번이 그대로인 4,847개를 보자. 첫 응답 전체를 보존해도 서로 다른 최종 기록은 최대 101개다. 하나씩 갈린 후보가 $s$개이고 어느 기록에도 60개를 넘겨 남기지 않는다면 \deqn{4847\le s+60(101-s),\qquad s\le20.} 반대로 85개가 혼자 남는다면 다른 4,762개를 많아야 16군데에 나누어야 한다. 가장 큰 묶음에는 적어도 298개가 남는다. 이 두 목표는 서로 제약한다.

첫 실험을 자유롭게 고르면 정리 7.1에 의해 다섯 회로 충분하고 D의 95가지에서 $3^4<95$이므로 다섯 회가 필요하다. 5·6번만 두 배로 하는 첫 실험을 쓰면 D 전체가 같은 첫 응답을 보내므로 총 여섯 회가 필요하다. 부록 G.8의 추가 다섯 회는 첫 응답 전체를 보존한다. 2번만 남기고 7번에 주소 \texttt{11111}을 주면 다음 두 목록의 첫 다섯 끝이 달라도 추가 다섯 회의 기록은 같다.

\deqn{F(7)=(100,7,5,5,7),\qquad G(7,7)=(100,7,7,7,7).}

첫 전체 응답은 각각 \texttt{00111}과 \texttt{00001}로 이미 갈린다. 2번만 남긴 경우에도 6–100번에 서로 다른 주소를 줄 때 \texttt{00000}과 \texttt{11111}을 함께 빼고 100번에 \texttt{22222}를 주면 복원된다. 이 수정으로 여섯 회 보장이 유지된다.

한 부류 안에서도 표적 하나의 확인, 실제로 다른 제수의 식별, 전체 목록의 복원이 서로 다른 비용을 낳는다. 이제 목표를 전체 목록으로 고정하고 부류의 구조에 따라 비용이 어떻게 달라지는지 살핀다.

\diheading{ko:sec9}{§9 같은 수의 공통 끝을 가리는 데 왜 한 번이 더 들까}{제9절}{\textcolor{Teal}{9}\quad 같은 수의 공통 끝을 가리는 데 왜 한 번이 더 들까}

\inpaper{ko:sec6}{§§6}–7에서 길이별 최악 횟수를 구할 때에는 두 제수의 공통 끝만 움직여도 필요한 하한이 나왔다. 이제 같은 길이에서 부호열에 따라 횟수가 어떻게 달라지는지 살펴본다. 아래 두 부호류에서 한 쌍의 공통 끝만 남기고 다른 끝을 고정해 보자. 어느 쌍을 고르더라도 공통 끝의 후보는 많아야 일곱 곳이다. 일곱 곳은 두 회에 가릴 수 있는데, 전체를 복원하려면 둘째 부호류에만 한 회가 더 필요하다.

\begin{datatable}
\begin{longtable}{@{}>{\RaggedRight\arraybackslash}p{241.24pt}>{\Centering\arraybackslash}p{101.90pt}>{\Centering\arraybackslash}p{101.90pt}@{}}
\toprule
\rowcolor{Pale} {\sffamily\bfseries\color{Deep}순수 나눗셈 15인수} & {\sffamily\bfseries\color{Deep}첫째 부호류} & {\sffamily\bfseries\color{Deep}둘째 부호류} \\
\midrule\endhead
확정한 길이 1의 간선을 뺀 뒤의 출발점 & $1,3,4,9$ & $1,2,3,9$ \\
\addlinespace[1.5pt]
마지막 출발점 뒤의 자리 수 & 6 & 6 \\
\addlinespace[1.5pt]
공통 끝의 최대 후보 수 & 7 & 7 \\
\addlinespace[1.5pt]
서로 다른 끝 목록 수 & 57 & 63 \\
\addlinespace[1.5pt]
전체 복원에 필요한 횟수 & 2 & 3 \\
\bottomrule
\end{longtable}
\end{datatable}

두 번째와 세 번째 출발점을 한 자리씩 앞당기면 세 번째와 네 번째 사이가 한 자리 넓어진다. 이 한 자리가 다른 끝을 가리는 실험에 어떤 영향을 주는지 보려면, 먼저 한 쌍의 공통 끝이 움직일 수 있는 범위를 부호열에서 직접 읽어야 한다.

\disub{ko:sec9.1}{9.1 부호열에서 공통 끝을 세는 법}{9.1 부호열에서 공통 끝을 세는 법}

순수 나눗셈에서 부호열 $s$가 주어졌다고 하자. 매회 색을 자유롭게 쓰고 각 제수의 변화 비트를 모두 읽는다. 앞선 응답에 따라 다음 색칠을 정하자. 부류 안에서 어느 후보가 주어져도 전체를 복원할 수 있는 최소 횟수를 $\tau(s)$라 한다. 다른 끝을 모두 고정하고 두 출발점의 공통 끝만 움직일 때, 가능한 끝자리 수의 최댓값을 $\kappa$라 한다. 움직일 쌍이 없으면 $\kappa=1$이다.

\inpaper{ko:sec4}{§4}에 따라 도착 수의 홀짝은 $2\le j<n$에서 $p_j=[s_j=s_{j+1}]$이고 $p_n=[s_n=-1]$이다. $p_{i+1}=1$이면 $i+1$에서 적어도 하나는 닫힌다. 맨 나중에 연 $i$번이 그중 하나이므로 $i\to i+1$을 목록에서 잠시 뺀다. 마지막 간선 $n-1\to n$도 뺀다. 남은 출발점을 작은 순서로 $a_1,\ldots,a_t$라 하자. 이제 $n$ 전에는 매 자리에서 짝수 개씩만 닫힌다. 거꾸로 이 조건을 지키는 비교차 목록에 뺀 간선을 되붙이면 원래 부호열의 후보가 된다.

$t\le1$이면 남은 간선은 모두 $n$에 닿아 $\kappa=1$이고 $\tau(s)=0$이다. $t\ge2$일 때는 $a_2$ 뒤의 자리 중 마지막 자리를 제외하고, 그 앞에 출발점이 몇 개인지에 따라 두 집합으로 나눈다.

\deqn{H_b=\left\{x:a_2<x<n,\quad
\#\{i:a_i<x\}\equiv b\pmod2\right\},\qquad b=0,1.}

{\bfseries\color{Deep}정리 9.1.} $t\ge2$일 때 다음이 성립한다.

\deqn{\kappa=1+\max(|H_0|,|H_1|),\qquad
d=\lceil\log_3\kappa\rceil,\qquad d\le\tau(s)\le d+1.}

{\bfseries\color{Deep}증명.} $a_1,a_2$를 한 쌍으로 놓고 $a_3,a_4$부터 차례로 둘씩 묶어 각 쌍을 두 번째 출발점 바로 다음 자리에서 닫는다. 하나 남으면 $n$으로 보낸다. $x\in H_0$이면 $a_2$ 뒤에서 $x$ 전에 연 출발점이 완전한 쌍들을 이루며 $x$까지 모두 닫힌다. 따라서 첫 쌍은 $H_0$의 어느 자리에서나, 또는 $n$에서 닫을 수 있다. $H_1$에는 $a_1$을 $n$으로 보내고 $a_2,a_3$을 움직여 같은 구성을 쓴다. $t=2$이면 $H_1$은 비어 있다.

반대로 $a_r,a_j$가 한 쌍이고 $r<j$라 하자. 가능한 가장 큰 끝 $X$와 그보다 작은 끝 $x$를 비교한다. $X$를 택했을 때 $a_j$보다 앞서 연 나머지 간선은 $(a_j,x]$에 닿으면 $a_j\to X$와 교차한다. 이 간선들의 끝은 고정되어 있다. $x$를 택했을 때는 $(a_j,x)$에서 출발하는 간선이 모두 $x$까지 닫혀야 한다. 따라서 $(a_j,x]$에 도착한 수에서 움직이는 두 간선을 빼면 정확히 $(a_j,x)$의 출발점 수가 된다. 여기서 $x<X\le n$이므로 세어 놓은 도착 수는 짝수다. 따라서 $x$보다 앞선 출발점 수는 $j$에 짝수를 더한 값이며 $x\in H_{j\bmod2}$다. 가장 큰 끝 하나를 제외한 모든 후보가 같은 집합에 속한다.

공통 끝을 두 출발색과 비교하는 응답은 한 번에 세 갈래 이하다. 따라서 적어도 $d$회가 필요하다. 상한을 위해 $a_1$ 하나와 $a_2$부터 $n$까지의 자리만 남긴다. $a_2$까지 닫힐 수 있는 것은 $a_1$ 하나뿐인데, 매 자리에서 짝수 개씩 닫혀야 한다. 그러므로 아직 정해지지 않은 끝은 하나도 지워지지 않는다. 압축한 길이는

\deqn{n'=n-a_2+2=|H_0|+|H_1|+3\le2\kappa+1.}

새 번호에서 남긴 출발점 이외의 간격에는 길이 1인 간선을 붙인다. 남긴 간선만 세면 압축 전후 모두 마지막 자리 앞의 각 위치에서 짝수 개씩 닫힌다. 길이 1인 간선을 정해진 자리에 되붙이면 압축 전후의 후보가 일대일로 대응한다. 추가한 간선은 교차를 만들지 않으며 응답은 색칠만으로 계산된다. 반대로 원래 번호를 되살리고 삭제한 자리에 임의의 색을 주면 남긴 간선들의 비교가 유지된다. 두 방향에서 앞선 응답에 따라 실험을 고르는 절차까지 그대로 옮길 수 있다. 정리 7.2에 따라

\deqn{n'\le2\cdot3^d+1\le2+3^{d+1}=N(d+1,d+1)}

이므로 $d+1$회면 충분하다. $\square$

\disub{ko:sec9.2}{9.2 한 자리가 끝과 출발점을 겸할 때}{9.2 한 자리가 끝과 출발점을 겸할 때}

공통 끝을 하나씩 떼어 보면 각각 한 회로 충분해도 같은 색칠로 모두 구별할 수 있을까? 여섯 입력의 부호가 $(+,-,+,-,+,-)$이면 남은 출발점은 $1,2,3,4$다. 마지막 간선은 항상 $5\to6$이므로 앞의 네 끝만 적는다. 일곱 후보 중 여섯 개로 다음 네 쌍을 만들 수 있다. 자리 $j$의 색을 $u_j$라 쓰자.

\begin{datatable}
\begin{longtable}{@{}>{\RaggedRight\arraybackslash}p{115.47pt}>{\RaggedRight\arraybackslash}p{115.47pt}>{\Centering\arraybackslash}p{214.10pt}@{}}
\toprule
\rowcolor{Pale} {\sffamily\bfseries\color{Deep}첫 목록} & {\sffamily\bfseries\color{Deep}둘째 목록} & {\sffamily\bfseries\color{Deep}이 쌍을 가리기 위한 필요조건} \\
\midrule\endhead
$(3,3,5,5)$ & $(5,5,5,5)$ & $u_3\ne u_5$ \\
\addlinespace[1.5pt]
$(3,3,6,6)$ & $(6,6,6,6)$ & $u_3\ne u_6$ \\
\addlinespace[1.5pt]
$(5,4,4,5)$ & $(5,5,5,5)$ & $u_4\ne u_5$ \\
\addlinespace[1.5pt]
$(6,4,4,6)$ & $(6,6,6,6)$ & $u_4\ne u_6$ \\
\bottomrule
\end{longtable}
\end{datatable}

예를 들어 첫 행에서는 1·2번 제수의 끝만 바뀐다. 3번과 5번의 색이 같으면 두 출발점 모두 이 차이를 읽지 못한다. 네 조건을 다 지키면 이번에는 3·4번에서 본 5·6번의 색이 모두 자기 색과 다르다. 따라서 $(3,3,5,5)$와 $(3,3,6,6)$의 뒤 두 응답은 똑같이 $11$이고 앞 두 끝은 처음부터 같다. 어느 색칠에서든 한 쌍이 남는다.

여기서 $\kappa=3$이다. 첫 색칠 $010112$는 일곱 후보를 여섯 갈래로 나눈다. 함께 남는 $(5,4,4,5)$와 $(5,5,5,5)$에는 $000100$을 쓰면 된다. 앞의 네 조건을 만족시키면 끝자리로 쓰이는 3·4번의 색은 모두 5·6번과 달라진다. 바로 그 색을 출발점 3·4번에서도 써야 하므로, 두 제수가 5와 6 중 어디에서 끝나는지 한 회에는 구별할 수 없다.

\disub{ko:sec9.3}{9.3 후보쌍마다 갈라지는 회차를 지정하는 판정법}{9.3 후보쌍마다 갈라지는 회차를 지정하는 판정법}

앞의 예에서는 한 쌍을 가르는 데 필요한 색의 차이가 다른 쌍의 구별을 막았다. 이 충돌을 여러 회에 걸쳐 추적하려면 각 후보쌍이 언제, 어느 자리에서 갈리는지 살피면 된다. 끝 목록 $E,F$가 간격 $i$에서 서로 다른 응답을 보낼 조건은 다음 둘 중 하나다.

\deqn{u_i=u_{e_i}\ne u_{f_i}
\qquad\text{또는}\qquad
u_i=u_{f_i}\ne u_{e_i}.}

두 목록을 구별하는 데는 그중 한 방향을 한 자리에서 실현하면 충분하다. 이를 모든 후보쌍에 함께 적용하면, 응답이 갈라지기 전까지 어느 후보들이 한 실험을 공유해야 하는지도 판정할 수 있다.

{\bfseries\color{Deep}정리 9.2.} 같은 부류의 유한한 후보 집합에서 서로 다른 두 후보마다 구별할 회차 $t\in\{1,\ldots,q\}$, 간격 $i$, 위의 두 방향 중 하나를 택한다. 매 회차 $r$에서 다음 두 단계를 통과하는 선택이 존재할 때, 그리고 그때에만 색 수에 제한이 없는 적응식 실험으로 $q$회 안에 전체를 복원할 수 있다.

\begin{enumerate}
\item 후보들을 꼭짓점으로 하여 $t\ge r$인 쌍을 잇고 연결 성분을 구한다.
\item 성분마다 이번에는 입력 자리를 꼭짓점으로 놓는다. $t=r$인 쌍에서 택한 등호의 양 끝을 잇는다. 같은 쌍들이 요구한 부등호 중 양 끝이 이 그래프의 한 성분에 속하는 것이 하나라도 있으면 그 선택을 지운다.\end{enumerate}

{\bfseries\color{Deep}증명.} 주어진 설계가 있으면 각 쌍이 실제로 처음 갈린 회차와 그때 달라진 응답 하나를 택한다. $t\ge r$인 각 쌍에서 두 후보는 $r-1$회까지 같은 응답을 보낸다. 따라서 첫 그래프의 각 성분은 같은 실험을 받으며, 그 색칠이 둘째 그래프의 등호와 부등호를 모두 만족시킨다.

반대로 검사를 통과한 선택이 있다고 하자. $r$회 직전까지 예정 회차가 지난 쌍이 모두 갈렸다고 가정한다. 지금까지 같은 기록을 보낸 후보들은 어느 두 후보를 골라도 $t\ge r$이므로 첫 그래프의 한 성분 안에 있다. 그 성분에 대응하는 둘째 그래프에서 서로 연결된 자리에 같은 색을, 다른 성분에는 서로 다른 색을 준다. 모든 등호와 부등호가 실현되어 이번에 갈라야 할 쌍이 갈린다. 예정한 때보다 일찍 갈린 쌍도 앞선 기록이 남는다. 귀납하면 마지막에는 한 후보만 남는다. $\square$

모든 실험을 처음부터 고정할 때는 첫 단계에서 회차마다 모든 후보를 한 성분으로 묶으면 된다. 어느 갈래에 들든 같은 색칠을 써야 하므로 이 조건이 필요하며, 둘째 단계의 색칠을 그대로 쓰면 충분하다. 반면 첫 색칠만 주어졌을 때에는 그 색칠이 실제로 만든 각 갈래에 남은 횟수의 판정법을 적용한다.

\disub{ko:sec9.4}{9.4 어느 길이에서 한 번이 더 필요한가}{9.4 어느 길이에서 한 번이 더 필요한가}

남은 출발점이 네 개 $a<b<c<h$이면

\deqn{P=c-b,\qquad Q=h-c,\qquad R=n-h,\qquad
\kappa=\max(P+R,Q+1)}

이다. 이 절에서 $Q$는 가운데 간격의 길이다. 부록 B에서는 네 끝의 가능한 꼴을 모두 구하고, $\kappa\le9$인 224가지 간격을 판정한다. 그중 두 번이면 되는 180가지를 가르는 조건은

\deqn{R\le7,\qquad Q+[P+R=9]\le\min(8,11-R)}

이며 나머지 44가지에는 세 번이 필요하다. 첫 표의 두 부류는 $P=1$, $R=6$이다. 가운데 간격은 첫째 부호류에서 5, 둘째에서 6이다. 두 회에 풀 수 있는 가운데 간격의 상한은 똑같이 5이므로 첫째 부호류만 두 회에 풀린다. 바깥 두 끝을 같은 한 자리에 고정하면 가운데 두 끝이 함께 갈 수 있는 곳은 여섯 곳에서 일곱 곳으로 늘어난다. 이때 가운데 두 끝과 앞의 두 끝을 포함한 모든 후보쌍의 요구를 두 회 안에 함께 만족시킬 수 없다는 것이 부록 B.5–B.6의 판정이다.

이 한 회의 차이가 두 회와 세 회 사이에서만 생길까? 정리 7.1의 보장 길이를 처음 넘어서는 곳에서 두 부류를 직접 구성하면 임의의 실험 횟수에 대해 답할 수 있다.

{\bfseries\color{Deep}정리 9.3.} 정수 $d\ge1$에 대하여 $n=3^d+3$에서 같은 $\kappa=3^d$를 갖고 $\tau(s)$가 각각 $d$, $d+1$인 두 부류가 존재한다. 길이 전체를 통틀어 $d+1$회가 필요한 부류가 처음 나오는 곳도 이 $n$이다.

{\bfseries\color{Deep}증명.} 출발점 1과 3만 남기면 두 끝은 $4,\ldots,n$에서 함께 닫힌다. 두 출발점에 0과 1을 주고 가능한 끝마다 길이 $d$의 서로 다른 삼진 주소를 주면 된다. 반면 1·2·3·4번을 남기면 $P=Q=1$, $R=3^d-1$이므로 역시 $\kappa=3^d$다. 부록 B의 정리 B.1에서 $d$회가 지나도 함께 남는 두 목록을 보인다. 정리 9.1에 따라 $d+1$회면 충분하다. 길이 $3^d+2$까지는 정리 7.1로 모든 부류가 $d$회 안에 풀린다. $\square$

\begin{datatable}
\begin{longtable}{@{}>{\RaggedLeft\arraybackslash}p{59.56pt}>{\RaggedLeft\arraybackslash}p{128.01pt}>{\RaggedLeft\arraybackslash}p{112.09pt}>{\RaggedLeft\arraybackslash}p{138.19pt}@{}}
\toprule
\rowcolor{Pale} {\sffamily\bfseries\color{Deep}입력 수} & {\sffamily\bfseries\color{Deep}공통 끝의 최대 후보 수} & {\sffamily\bfseries\color{Deep}1·3번만 남긴 부류} & {\sffamily\bfseries\color{Deep}1·2·3·4번을 남긴 부류} \\
\midrule\endhead
6 & 3 & 1회 & 2회 \\
\addlinespace[1.5pt]
12 & 9 & 2회 & 3회 \\
\addlinespace[1.5pt]
30 & 27 & 3회 & 4회 \\
\addlinespace[1.5pt]
84 & 81 & 4회 & 5회 \\
\bottomrule
\end{longtable}
\end{datatable}

지금까지는 기호와 부호가 허용하는 괄호를 모두 후보로 삼았다. 여러 식에서 같은 결합 규칙을 써야 한다면, 함께 끝나는 출발점을 미리 알아낼 수 있을까?

\disub{ko:sec9.5}{9.5 배분 관계를 지키는 하나의 결정표}{9.5 배분 관계를 지키는 하나의 결정표}

이제 $D$를 나눗셈, $J$를 병치, $X$를 명시한 곱셈의 표지로 쓴다. 보류한 맨 위 기호와 새 기호를 비교하여 결정이 $L$이면 앞 연산을 마치고 다시 비교한다. $R$이면 새 기호를 쌓는다. 보류한 기호가 없어도 새 기호를 쌓고, 입력이 끝나면 맨 위부터 계산을 마친다. 두 기호의 순서쌍 아홉 개에 $L,R$ 중 하나씩을 정한 $2^9=512$개 결정표 가운데 하나를 모든 식에 공통으로 적용한다.

결정표의 아홉 칸 중 어느 칸이 하나의 배분 관계를 보존하는 데 필요한지 살펴보자. $8\div2=4$에 대해 $4\cdot(1/2)=4\cdot(2/4)$이다. 이 등식의 양변을 같은 곱셈 표지 $\sigma$로 나타낼 수 있는지 다음 두 식을 비교한다. 괄호 안의 합은 미리 계산해 한 입력으로 쓴다.

\deqn{A_\sigma=8\div2\,\sigma\,(1+1),\qquad
B_\sigma=8\div2\,\sigma\,(2+2)\times2.}

$\sigma\in\{J,X\}$ 중 적어도 하나에서 $A_\sigma=B_\sigma$가 되는 조건을 {\bfseries\color{Deep}H}라 하자.

{\bfseries\color{Deep}명제 9.4.} 하나의 결정표를 공통으로 쓰면 다음 세 조건은 동치다.

\begin{enumerate}
\item H를 만족한다.
\item $DJ=R$, $JX=L$, $DX=L$이다.
\item 모든 양수 $a,b,c$에서 $a\div bc\times bc=a$이다.\end{enumerate}

{\bfseries\color{Deep}증명.} 두 계산의 입력 곱은 32와 128이다. \inpaper{ko:sec1}{§1}에 따라 값이 같으려면 제수가 두 배가 되어야 한다. 가능한 제수는 첫 식에서 2, 4이고 둘째 식에서 2, 8, 16이다. 따라서 $4\to8$만 가능하다. 둘째 식에서 $2\cdot4$까지 묶고 맨 끝 2를 남겨야 한다. $\sigma=X$라면 첫 $DX$에서 기다리고 뒤의 $X$에 이르러 곱을 마친 뒤 같은 $DX$에서 나눗셈을 끝내야 하므로 한 표로는 불가능하다. $\sigma=J$에서는 $DJ$에서 기다리고 $JX$에서 곱셈을, 이어 $DX$에서 나눗셈을 마쳐야 한다. 이 세 결정을 쓰면 두 값이 모두 2다.

한편 $a\div bc\times bc$에서 실제 제수를 $V$라 하면 전체값은 $a(bc/V)^2$이다. 모든 양수에서 이를 $a$로 만들려면 $V=bc$여야 한다. 표가 수치에 의존하지 않으므로 첫 $bc$ 뒤에서 정확히 닫아야 하고, 이때 필요한 결정이 바로 앞의 세 칸이다. $\square$

아홉 칸 중 세 칸이 정해지고 나머지 여섯 칸은 자유로우므로 64개 표가 H를 만족한다. \inpaper{ko:sec16}{§16}에서는 같은 표를 쓴다는 가정을 거두고, 각 식에 독립적으로 결합을 배정하면 이 비교에서 무엇이 남는지 살핀다.

\disub{ko:sec9.6}{9.6 부호가 알려 주는 병치의 길이}{9.6 부호가 알려 주는 병치의 길이}

이제 64개 중 어느 표를 썼는지 몰라도 부호열에서 어떤 끝을 알아낼 수 있는지 살핀다. H를 만족하는 표와 표지 배정으로 실현되는 부호열을 다룬다. 관찰자는 나눗셈의 위치 집합 $\Delta$와 곱셈의 위치, 전체 지수 부호열만 알며, 어느 표를 쓰고 각 곱을 $J$와 $X$ 중 무엇으로 적었는지는 모른다. 나눗셈 간격 $i$ 뒤로 다음 나눗셈 또는 식의 끝까지 곱이 $r_i$번 이어진다고 하자. 이 중 처음부터 연속하는 $J$의 수를 $\ell_i$라 쓴다.

새 $X$는 $JX=DX=L$에 따라 열린 나눗셈을 모두 닫는다. 앞서 쌓인 $X$ 밑에는 이미 열린 나눗셈이 없다. 새 $J$는 $DJ=R$이므로 나눗셈을 닫지 않는다. 새 $D$가 왔을 때에는 다음 세 경우가 있다.

\begin{datatable}
\begin{longtable}{@{}>{\RaggedRight\arraybackslash}p{149.44pt}>{\RaggedRight\arraybackslash}p{302.80pt}@{}}
\toprule
\rowcolor{Pale} {\sffamily\bfseries\color{Deep}결정} & {\sffamily\bfseries\color{Deep}새 나눗셈을 열기 전에 닫히는 나눗셈} \\
\midrule\endhead
$DD=R$ & 하나도 닫히지 않는다. \\
\addlinespace[1.5pt]
$DD=JD=L$ & 앞에 열린 나눗셈이 있으면 유일한 그 하나가 닫힌다. \\
\addlinespace[1.5pt]
$DD=L,\ JD=R$ & 두 나눗셈이 연달아 올 때만 직전 것이 닫힌다. \\
\bottomrule
\end{longtable}
\end{datatable}

둘째 경우에는 나눗셈을 새로 열기 전에 이전 것을 끝내므로 둘이 함께 남지 않는다. 셋째 경우에는 두 나눗셈을 가로막은 $J$가 있어야 둘이 함께 남고, 그 $J$는 새 $D$를 만나면 기다린다. 따라서 새 나눗셈 앞에서는 많아야 하나를 닫는다. 앞뒤 부호가 같으면 하나, 다르면 0개다.

$s_{i+1}=-1$이면 첫 $X$를 지나며 부호가 양수로 바뀌므로 $\ell_i$가 정해진다. 양수로 바뀌지 않으면 $\ell_i=r_i$다. 이제 $r_i>0$이고 $s_{i+1}=+1$인 구간을 보자. 방금 나눗셈을 열었으므로 열린 나눗셈 수는 양의 짝수다. $X$가 이를 0으로 낮춰도 부호는 그대로다. 다음 나눗셈이 있다면 그 직후의 부호도 두 경우 모두 음수다. 실제로 중간에 $X$가 있으면 열린 나눗셈이 없고, 모두 $J$이면 $DD=R$ 또는 $JD=R$이어서 기존 나눗셈을 유지한 채 하나 더 연다. $DD=JD=L$이면 애초에 양의 짝수 깊이가 생기지 않는다.

따라서 자유로운 선택은

\deqn{I=\{i\in\Delta:r_i>0,\ s_{i+1}=+1\},\qquad
0\le\ell_i\le r_i\quad(i\in I)}

에만 남는다. 처음 주어진 부호열을 실현한 한 표를 그대로 두고, $i$ 뒤에 $J$를 $\ell_i$개 놓은 다음 남은 곱을 모두 $X$로 바꾸어 보자. 다음 나눗셈을 연 뒤에는 맨 위에 새 나눗셈이 있고 그 아래 남은 수의 홀짝도 같다. 이후 새 나눗셈 앞에서 닫히는 수는 위 표에 따라 그대로이고 $X$에서는 모두 닫힌다. 그러므로 각 선택은 독립적으로 바꿀 수 있다.

{\bfseries\color{Deep}정리 9.5.} 자유로운 $\ell_i$를 모두 0으로 둔 기준 목록에서 $i+1$에 함께 닿는 출발점 집합을 $S_i$, 그 크기를 $g_i$라 하자. H를 만족하는 결정표 모형에서 가능한 끝 목록의 수와 색을 자유롭게 쓸 때의 최소 실험 횟수는 각각

\deqn{\prod_{i\in I}(r_i+1),\qquad
\max_{i\in I}\left\lceil\log_{g_i+1}(r_i+1)\right\rceil}

이다. $I$가 비면 목록은 하나이고 실험은 필요 없다.

{\bfseries\color{Deep}증명.} $S_i$들은 서로 겹치지 않으며 각 $g_i$는 양의 짝수다. 앞에서 어떤 묶음의 닫힘을 늦추더라도 그 묶음은 뒤의 나눗셈들 밑에 남는다. 새 나눗셈에서 하나를 닫으면 즉시 하나를 더 열기 때문에 그 아래까지 내려가지 않는다. 따라서 $S_i$의 출발점에서 연 나눗셈은 여전히 모두 열려 있다. $\ell_i<r_i$이면 첫 $X$ 바로 앞인 $i+1+\ell_i$에서 함께 닫힌다. 모두 $J$이면 다음 나눗셈을 먼저 쌓고, 뒤에 오는 첫 $X$ 앞이나 식의 끝에서 함께 닫힌다. 다음 나눗셈이 없으면 식의 끝까지 간다.

같은 $\ell_i$들과 부호열이 주어지면 $X$에서 모두 닫을 때와 새 나눗셈에서 하나 닫을 때가 정해진다. 다른 표를 택해도 이 기록이 같으면 끝 목록이 같다. 반대로 $\ell_i$가 달라지면 $S_i$가 닫히는 곳이 달라지므로 첫 식을 얻는다.

다른 선택을 모두 0으로 고정하고 $\ell_i$만 바꾸면 $S_i$ 밖의 끝은 그대로다. 이 묶음의 공통 끝은 한 회에 $g_i$개의 출발색 중 하나와 같거나 전부 다른 경우까지 많아야 $g_i+1$갈래로 나뉜다. 따라서 둘째 식이 하한이다.

이를 실현하려면 각 $S_i$의 출발점에 서로 다른 전용색 $1,\ldots,g_i$를 주되 다른 묶음과도 색을 공유하지 않는다. 짧은 끝 $i+1,\ldots,i+r_i$에는 필요한 횟수만큼의 자릿수를 갖는 서로 다른 0 아닌 $(g_i+1)$진 번호를 준다. 매회 그 자리의 숫자가 가리키는 전용색을 쓰고 숫자 0과 별도 지정이 없는 자리에는 공용색을 쓴다. 짧은 끝은 곱셈 앞이라 출발점과 겹치지 않는다. 모두 $J$여서 더 멀리 닫히면 자기 묶음의 전용색을 만나지 않으므로 전부 0인 번호로 읽힌다. 이 방법으로 모든 $\ell_i$를 동시에 얻는다. $\square$

\disub{ko:sec9.7}{9.7 응답을 받기 전에 정할 수 있는 실험}{9.7 응답을 받기 전에 정할 수 있는 실험}

H를 만족하는 결정표 모형에서 각 응답 경로에 자유 회차를 많아야 $k$번 허용할 때, $q$회 안에 모든 부호류의 복원을 보장하는 최대 길이를 $N_H(q,k)$라 한다.

{\bfseries\color{Deep}따름정리 9.6.} 이 모형에서는 모든 실험을 미리 정해도 $0\le k\le q$에 대하여

\deqn{N_H(q,k)=2+2^{q-k}3^k}

이다. 앞선 응답에 맞춰 실험을 바꾸어도 이 길이를 넘지 못한다.

{\bfseries\color{Deep}증명.} 각 $S_i$에서 출발점 두 개를 골라 매회 색 0과 1을 준다. 이 두 간선은 항상 함께 닫힌다. 가능한 끝은 3번 이후의 곱셈 앞이나 마지막 자리이므로 다른 묶음의 출발색과도 충돌하지 않는다. 이 자리들에 이진 $q-k$자리와 삼진 $k$자리로 서로 다른 번호를 매긴다. 각 회에 두 출발색 중 어느 것과 같은지, 둘과 모두 다른지로 한 자릿수를 읽는다. 두 색 회차에는 마지막 경우가 없다. 그 묶음의 공통 끝을 $e_i$라 하면 $\ell_i=\min(r_i,e_i-i-1)$이므로 전체를 복원한다.

반대로 첫 두 간격만 나눗셈인 식에서 $DD=R$인 H 표를 택한다. 부호가 $(+,-,+,\ldots,+)$일 때 두 제수는 $3,\ldots,n$ 어디에서든 함께 닫힐 수 있다. 두 색이면 두 갈래, 색이 자유로워도 세 갈래이므로 \inpaper{ko:sec6}{§6}의 하한이 그대로 적용된다. $\square$

세 회 모두 색을 자유롭게 쓰면 일반식과 H 모형에서 각각 29인수까지 복원한다. H 모형에서는 실험 전에 각 $S_i$에서 함께 닫히는 출발점을 두 개씩 골라 세 색칠을 한꺼번에 정할 수 있다. 일반식에서 같은 길이를 보장하는 \inpaper{ko:sec7}{§7}의 구성은 앞선 응답을 이용한다. 일반식에서도 세 색칠을 모두 미리 정해 29인수까지 복원할 수 있는지는 아직 열려 있다.

이제 괄호는 다시 모두 허용하되 실험 기록에서 출발점 번호를 지워 보자. \inpaper{ko:sec3}{§3}의 세 식에서 바뀐 제수의 수가 홀수인지 짝수인지만 남기면, 앞서 갈렸던 두 계산을 다시 가려낼 수 있을까?

\diheading{ko:sec10}{§10 바뀐 제수의 수가 홀수인가}{제10절}{\textcolor{Teal}{10}\quad 바뀐 제수의 수가 홀수인가}

\disub{ko:sec10.1}{10.1 두 색에서 사라지는 구별}{10.1 두 색에서 사라지는 구별}

\inpaper{ko:sec3}{§3}에서 $A$와 $B$는 세 제수가 모두 변했고 $C$는 마지막 제수만 변했다. 바뀐 제수의 수가 홀수일 때 켜지는 표시등 하나만 남기면 세 식 모두에서 불이 켜진다. 입력을 달리 고르면 이 불빛으로 $C$를 가려낼 수 있을까?

\inpaper{ko:sec10}{§§10}–12에서는 기호열과 지수 부호를 미리 알고, 매번 같은 양수 기준 입력과 비교한다. 각 실험에서 전체값 $Q$를 보존하되 입력의 곱 $\Pi$에는 제한을 두지 않는다. 실험에 앞서 부호를 읽는 과정과 색칠을 찾는 계산은 횟수에서 뺀다. 같은 부류 안에서 제수의 끝 목록이 같으면 어느 실험에서도 응답이 같으므로 목록 하나를 후보 하나로 센다.

후보 $G$에서 자리 $j$에 색 $u_j$를 주면 표시등이 알려 주는 한 비트는

\deqn{R_G(u)=\bigoplus_{i\in\Delta}[u_i\ne u_{e_i(G)}]}

이다. $\oplus$는 2를 법으로 하는 덧셈이다. $B_0=1$과 $B_j=2^{u_j-u_n}$을 쓰면 마지막 색과 무관하게 $B_n=1$이 된다. \inpaper{ko:sec3}{§3}의 공식에 따라 이 색칠을 실제 입력 배율로 옮길 수 있다.

{\bfseries\color{Deep}명제 10.1.} 두 색만 쓰면 같은 부류의 모든 후보가 같은 홀짝을 보낸다. 세 색을 쓰면 서로 겹치지 않는 두 집합 $X,Y$ 사이의 간선 수가 홀수인지 한 번에 알 수 있다.

{\bfseries\color{Deep}증명.} 실제 나눗셈의 간선만 세어 $j$에서 끝나는 수를 $c_j$, 거기서 출발하는 수를 $d_j=[j\in\Delta]$라 한다. $k_{n+1}=0$, $s_{n+1}=1$, $d_n=0$으로 두면 마지막 자리에서도 \inpaper{ko:sec4.2}{§4.2}의 점화식 $k_{j+1}=k_j-c_j+d_j$가 성립한다. 따라서 $s_j=(-1)^{k_j}$에서

\deqn{c_j+d_j\equiv [s_j\ne s_{j+1}]\pmod 2.}

한 색의 자리 집합을 $X$라 하면 그 위의 차수 합에 내부 간선은 두 번, 밖으로 걸치는 간선은 한 번 들어간다. 두 색일 때는 후자만 응답에 기여하므로 $R_G=\bigoplus_{j\in X}[s_j\ne s_{j+1}]$이다. 우변은 이미 아는 부호열과 방금 고른 색칠로 정해진다. 앞선 응답을 보고 두 색의 배치를 바꾸더라도 같은 부류의 후보들은 끝까지 똑같이 답한다.

이제 $X,Y$와 그 밖을 세 색으로 칠한다. $X\cup Y$와 바깥 사이의 기여만 위 식으로 지우면

\deqn{R_G\oplus\bigoplus_{j\in X\cup Y}[s_j\ne s_{j+1}]
=\mathbf 1_X^\top A_G\mathbf 1_Y
\pmod2}

를 얻는다. 여기서 $A_G$는 방향을 지운 간선의 인접행렬이다. 우변은 두 집합을 잇는 간선마다 1씩 더한 값이다. $\square$

두 색에서 부호 전환의 방향까지 세면 제수 배율들의 곱도 구할 수 있다. $t>0$, $t\ne1$에 대해 $B_j=t^{u_j}$, $u_j\in\{0,1\}$, $u_0=u_n=0$으로 두자. \inpaper{ko:sec1}{§1}에서 직접 제수의 곱은 음의 지수를 가진 입력들의 곱이었으므로

\deqn{\prod_{i\in\Delta}\rho_i=t^m,\qquad
 m=\sum_{j:s_j=-1}(u_{j-1}-u_j)
   =\tfrac12\sum_{j=1}^n u_j(s_j-s_{j+1}).}

마지막 등식은 $u_j$의 계수를 모아 얻는다. $m$의 홀짝만 남기면 명제 10.1의 두 색 공식이 된다. 예를 들어 \inpaper{ko:sec1}{§1}의 펌프 식 $L$에서 3번만 색 1로 칠하면, 그곳에 닿는 간선 두 개와 거기서 출발하는 간선 하나가 모두 바뀌어도 $m=1$이다.

제수별 비트가 주어질 때는 이 홀짝으로 수신 오류를 검사할 수 있다. 홀수 개가 뒤집히면 예상과 어긋나고 짝수 개가 뒤집히면 검사를 통과한다. 빠진 한 비트의 위치를 알고 나머지가 맞으면 그 값도 복원된다. 다만 뒤집힌 곳을 모르면 \inpaper{ko:sec1}{§1}의 실험에서 $L$의 $111$ 가운데 둘째 비트가 바뀐 경우와 $R$의 $001$ 가운데 첫째 비트가 바뀐 경우가 모두 $101$로 보인다. 아래의 최소 횟수는 \inpaper{ko:sec2}{§2}와 같이 응답이 정확할 때의 값이다.

\disub{ko:sec10.2}{10.2 세 식에 같은 입력을 다시 넣으면}{10.2 세 식에 같은 입력을 다시 넣으면}

첫 실험에서 똑같이 불이 켜진 \inpaper{ko:sec2}{§2}의 세 식에 세 번째 색을 더 써 보자.

\deqn{A=\frac{(ab)/(c/d)}{e},\qquad
 B=\frac{a\bigl(b/(c/d)\bigr)}{e},\qquad
 C=\frac{ab}{c/(d/e)} .}

기준 입력은 $(2,4,2,2,2)$다. 첫 실험은 \inpaper{ko:sec3}{§3}의 $(4,2,2,4,4)$이고 둘째는 $(4,8,4,2,4)$다. 누적 배율은 차례로 $(2,1,1,2,1)$과 $(2,4,2,2,1)$이다. 두 실험 모두 세 식의 전체값을 4로 유지한다. 표의 화살표 왼쪽에는 제수마다 계산한 비트를 적었다. 표시등에서 읽는 값은 화살표 오른쪽 한 자리다.

\begin{datatable}
\begin{longtable}{@{}>{\RaggedRight\arraybackslash}p{78.77pt}>{\RaggedRight\arraybackslash}p{120.13pt}>{\RaggedRight\arraybackslash}p{118.82pt}>{\RaggedRight\arraybackslash}p{120.13pt}@{}}
\toprule
\rowcolor{Pale} {\sffamily\bfseries\color{Deep}식} & {\sffamily\bfseries\color{Deep}제수의 끝} & {\sffamily\bfseries\color{Deep}첫 실험} & {\sffamily\bfseries\color{Deep}둘째 실험} \\
\midrule\endhead
$A$ & $(4,4,5)$ & $111\to1$ & $101\to0$ \\
\addlinespace[1.5pt]
$B$ & $(4,4,5)$ & $111\to1$ & $101\to0$ \\
\addlinespace[1.5pt]
$C$ & $(5,5,5)$ & $001\to1$ & $111\to1$ \\
\bottomrule
\end{longtable}
\end{datatable}

첫 두 나눗셈은 간격 2와 3에 있다. 두 출발색이 같으면 공통 끝이 어느 색이어도 두 응답은 합에서 지워진다. 두 출발색이 다르면 공통 끝에 이 두 색 중 하나가 올 때에만 두 응답의 합이 홀수다. 따라서 $C$가 갈릴 필요충분조건은 $B_2\ne B_3$이고 $B_4,B_5$ 중 꼭 하나가 $\{B_2,B_3\}$에 속하는 것이다. 마지막 간선 $4\to5$는 세 식에 공통이다. 둘째 실험에서는 $B_2=4$, $B_3=2$이고 $B_4=2$만 이 두 값에 들어가므로 $C$에서만 불이 켜진다.

\inpaper{ko:sec1}{§1}의 펌프 식에서는 첫 두 제수의 공통 끝이 $L$에서 3번, $R$에서 4번이다. 위 조건의 번호를 한 칸씩 앞으로 옮기면 $B_1\ne B_2$이고 $B_3,B_4$ 가운데 꼭 하나가 $\{B_1,B_2\}$에 들어야 한다. 네 자리에 세 색이 쓰이며 $B_1\ne B_2$와 $B_3\ne B_4$ 때문에 한 대의 톤당 시간 $b$와 현장 수 $d$가 모두 바뀐다. 가령 누적 배율을 $(2,1,1/2,1)$로 택하면 입력 배율은 $(2,2,1/2,1/2)$이다. 기준 입력 $(6,4,8,2)$를 $(12,8,4,1)$로 바꿔도 한 현장에서 여섯 톤을 퍼내지만 $L$의 응답은 $111$, $R$의 응답은 $101$이므로 $L$에서만 불이 켜진다. 이 색칠에서는 $X=\{1\}$, $Y=\{3\}$이어서 첫 제수가 3번에서 끝나는지 직접 묻는 셈이다. 두 실험에서 제수마다 실제로 곱해진 수를 나란히 쓰면 세 색에서만 두 식의 홀짝이 달라진 까닭이 보인다.

\begin{datatable}
\begin{longtable}{@{}>{\RaggedRight\arraybackslash}p{114.98pt}>{\RaggedRight\arraybackslash}p{118.30pt}>{\RaggedRight\arraybackslash}p{119.43pt}>{\RaggedRight\arraybackslash}p{85.13pt}@{}}
\toprule
\rowcolor{Pale} {\sffamily\bfseries\color{Deep}입력 배율} & {\sffamily\bfseries\color{Deep}$L$의 세 제수 배율} & {\sffamily\bfseries\color{Deep}$R$의 세 제수 배율} & {\sffamily\bfseries\color{Deep}홀짝 $L,R$} \\
\midrule\endhead
$(1,1,2,2)$ & $(1/2,2,2)$ & $(1,1,2)$ & $1,1$ \\
\addlinespace[1.5pt]
$(2,2,1/2,1/2)$ & $(4,1/2,1/2)$ & $(2,1,1/2)$ & $1,0$ \\
\bottomrule
\end{longtable}
\end{datatable}

둘째 실험에서는 입력 네 개의 곱까지 그대로다. 두 정상 응답 $111$과 $101$이 한 비트만 달라서, 두 색에서 썼던 오류 검사는 여기서 그대로 쓸 수 없다.

펌프의 첫 제수를 가려낸 방법에서 3번 한 자리를 여러 자리로 넓혀 보자. 그러면 한 제수의 끝이 지정한 자리들에 드는지 물을 수 있다. 이 질문을 한 번에 하나씩 할 때와 여러 개를 합쳐 물을 때, 어느 쪽이 얼마나 빨리 끝날까?

\diheading{ko:sec11}{§11 후보의 수와 질문의 선택}{제11절}{\textcolor{Teal}{11}\quad 후보의 수와 질문의 선택}

\disub{ko:sec11.1}{11.1 세 비트로 다섯 끝을 읽는 예}{11.1 세 비트로 다섯 끝을 읽는 예}

명제 10.1에서 $X=\{i\}$, $i\in\Delta$로 두고 $Y\subseteq\{i+1,\ldots,n\}$을 고른다. 모든 간선은 오른쪽으로 향하고 $i$에서는 하나만 출발하므로 보정한 응답은 $[e_i\in Y]$다. 공통 끝의 후보가 $m$개라면 서로 다른 이진 번호를 매겨 각 비트가 1인 자리를 $Y$로 삼을 수 있다. 이 경우 $\lceil\log_2 m\rceil$회면 충분하고, 한 번에 한 비트만 받으므로 그보다 적게는 불가능하다.

여러 끝을 함께 찾아야 할 때에도 후보 수가 주는 하한에 닿을 수 있을까? 여섯 인수가 모두 나눗셈으로 이어지고 부호가 $(+,-,+,-,+,-)$이면 마지막 자리 전에는 매번 짝수 개씩 닫는다. 가능한 목록은 일곱 개다. 처음부터 세 색칠 $000120$, $010220$, $012010$을 정한다. 마지막 색이 모두 0이므로 $B_j=2^{u_j}$가 되고, 이웃한 두 누적 배율의 비를 $s_j$제곱한 것이 $j$번째 입력 배율이다.

\begin{datatable}
\begin{longtable}{@{}>{\RaggedRight\arraybackslash}p{63.52pt}>{\RaggedRight\arraybackslash}p{82.61pt}>{\RaggedRight\arraybackslash}p{125.20pt}>{\RaggedRight\arraybackslash}p{166.51pt}@{}}
\toprule
\rowcolor{Pale} {\sffamily\bfseries\color{Deep}실험} & {\sffamily\bfseries\color{Deep}색칠} & {\sffamily\bfseries\color{Deep}누적 배율} & {\sffamily\bfseries\color{Deep}입력 배율} \\
\midrule\endhead
첫째 & $000120$ & $(1,1,1,2,4,1)$ & $(1,1,1,1/2,2,4)$ \\
\addlinespace[1.5pt]
둘째 & $010220$ & $(1,2,1,4,4,1)$ & $(1,1/2,1/2,1/4,1,4)$ \\
\addlinespace[1.5pt]
셋째 & $012010$ & $(1,2,4,1,2,1)$ & $(1,1/2,2,4,2,2)$ \\
\bottomrule
\end{longtable}
\end{datatable}

각 칸에는 간격 순서로 예상한 변화 비트와 그중 1의 개수를 함께 적었다. 실험에서 받는 것은 마지막 열의 세 비트뿐이다.

\begin{datatable}
\begin{longtable}{@{}>{\RaggedRight\arraybackslash}p{140.02pt}>{\RaggedRight\arraybackslash}p{73.62pt}>{\RaggedRight\arraybackslash}p{73.61pt}>{\RaggedRight\arraybackslash}p{73.62pt}>{\RaggedRight\arraybackslash}p{69.76pt}@{}}
\toprule
\rowcolor{Pale} {\sffamily\bfseries\color{Deep}다섯 끝자리 $(e_1,\ldots,e_5)$} & {\sffamily\bfseries\color{Deep}첫째} & {\sffamily\bfseries\color{Deep}둘째} & {\sffamily\bfseries\color{Deep}셋째} & {\sffamily\bfseries\color{Deep}홀짝 기록} \\
\midrule\endhead
$(6,6,6,6,6)$ & $00011$ · 2 & $01011$ · 3 & $01101$ · 3 & $011$ \\
\addlinespace[1.5pt]
$(6,6,5,5,6)$ & $00111$ · 3 & $01101$ · 3 & $01111$ · 4 & $110$ \\
\addlinespace[1.5pt]
$(6,4,4,6,6)$ & $01111$ · 4 & $01111$ · 4 & $01101$ · 3 & $001$ \\
\addlinespace[1.5pt]
$(3,3,6,6,6)$ & $00011$ · 2 & $01011$ · 3 & $11101$ · 4 & $010$ \\
\addlinespace[1.5pt]
$(5,5,5,5,6)$ & $11111$ · 5 & $11101$ · 4 & $10111$ · 4 & $100$ \\
\addlinespace[1.5pt]
{\bfseries\color{Deep}$(5,4,4,5,6)$} & $11111$ · 5 & $11101$ · 4 & $11111$ · 5 & {\bfseries\color{Deep}$101$} \\
\addlinespace[1.5pt]
$(3,3,5,5,6)$ & $00111$ · 3 & $01101$ · 3 & $11111$ · 5 & $111$ \\
\bottomrule
\end{longtable}
\end{datatable}

첫 비트가 1이면 네 후보가 남고, 둘째가 0이면 $100$과 $101$ 두 줄이 남는다. 셋째가 1이면 끝은 $(5,4,4,5,6)$이다. 이 후보의 둘째 실험에서 양 끝의 색이 같은 간선은 $4\to5$ 하나다. 나머지 네 제수가 변하므로 표시등은 꺼진다. 세 비트의 기록이 일곱 줄에서 서로 다르며 두 번으로 얻는 기록은 네 가지뿐이므로 세 번이 최적이다. 제수별 비트를 모두 받는 \inpaper{ko:sec7}{§7}의 모형에서는 여섯 인수의 최악값도 두 번이다.

명제 10.1의 두 색 공식은 2–8인수의 기호를 붙인 이항 나무 64,978개에서 색을 맞바꾼 중복을 빼고 7,616,356건을 대조했다. 같은 나무에서 실제 나눗셈 간격 $i$와 그 오른쪽의 비어 있지 않은 집합 $Y$를 모두 고른 7,329,965건에서는 보정한 홀짝과 $[e_i\in Y]$가 일치했다. 뒤의 수는 끝 하나를 묻는 질문만 센 것이다.

앞의 일곱 후보는 모두 한 부류에서 나왔다. 그렇다면 실험이 필요한 부류가 얼마나 있는가? 간격 수가 $a=n-1\ge1$일 때 전체 부류의 수와 그중 끝 목록이 하나뿐이어서 실험이 필요 없는 부류의 수는 각각

\deqn{\binom{2a}{a},\qquad
\frac{6a}{(a+1)(a+2)}\binom{2a}{a}}

이다. 두 수를 세는 과정은 부록 A에 담았다. 이제 후보 수가 같은 두 부류를 골라 최적 횟수도 같은지 비교한다.

\disub{ko:sec11.2}{11.2 서른 후보를 가르는 네 방식}{11.2 서른 후보를 가르는 네 방식}

{\bfseries\color{Deep}단일 질문}은 한 제수의 끝 $e_i$가 집합 $Y$에 속하는지 묻는다. {\bfseries\color{Deep}일반 질문}은 세 색을 자유롭게 배치해 얻는 홀짝을 읽는다. 명제 10.1에 따라 단일 질문도 여기에 든다. {\bfseries\color{Deep}고정식}은 부호를 보고 실험을 전부 미리 정하고, {\bfseries\color{Deep}적응식}은 응답에 따라 다음 실험을 고를 수 있다.

두 부류 모두 후보가 30개라서 적어도 다섯 번이 필요하다. 네 가지 방식을 각각 적용했을 때 부류별 최소 횟수는 다음과 같다.

\begin{datatable}
\begin{longtable}{@{}>{\RaggedRight\arraybackslash}p{158.28pt}>{\RaggedLeft\arraybackslash}p{68.09pt}>{\RaggedLeft\arraybackslash}p{68.09pt}>{\RaggedLeft\arraybackslash}p{68.09pt}>{\RaggedLeft\arraybackslash}p{68.09pt}@{}}
\toprule
\rowcolor{Pale} {\sffamily\bfseries\color{Deep}순수 나눗셈 부호류} & {\sffamily\bfseries\color{Deep}단일·고정} & {\sffamily\bfseries\color{Deep}단일·적응} & {\sffamily\bfseries\color{Deep}일반·고정} & {\sffamily\bfseries\color{Deep}일반·적응} \\
\midrule\endhead
8인수, 부호가 끝까지 교대 & 6 & {\bfseries\color{Deep}5} & {\bfseries\color{Deep}5} & {\bfseries\color{Deep}5} \\
\addlinespace[1.5pt]
13인수, 1·3·11번만 양의 부호 & 6 & 6 & 6 & {\bfseries\color{Deep}5} \\
\bottomrule
\end{longtable}
\end{datatable}

{\bfseries\color{Deep}명제 11.1.} 위 표의 두 부류에서 네 방식의 최소 횟수는 표시한 값과 같다.

{\bfseries\color{Deep}증명. 여덟 인수.} 부호가 \texttt{+-+-+-+-}인 순수 나눗셈에서 가능한 끝자리 목록은 30개다. 단일 질문 다섯 개를 미리 정해서 구별할 수 있다고 하자. {\bfseries\color{Deep}어느 질문이든} 답이 같은 후보가 16개 이하여야 한다. 그 비트를 한 값으로 고정하면 나머지 네 비트의 기록이 16개뿐이기 때문이다. 따라서 모든 질문은 14 대 16, 15 대 15 또는 16 대 14로 갈라야 한다.

두 후보 $(8,8,8,8,8,8,8)$과 $(8,8,8,8,7,7,8)$은 $e_5,e_6$만 다르다. 두 끝에 관해 후보를 세어 보자.

\begin{datatable}
\begin{longtable}{@{}>{\Centering\arraybackslash}p{79.88pt}>{\RaggedLeft\arraybackslash}p{119.32pt}>{\RaggedLeft\arraybackslash}p{119.32pt}>{\RaggedLeft\arraybackslash}p{119.32pt}@{}}
\toprule
\rowcolor{Pale} {\sffamily\bfseries\color{Deep}끝자리} & {\sffamily\bfseries\color{Deep}끝이 6인 후보} & {\sffamily\bfseries\color{Deep}끝이 7인 후보} & {\sffamily\bfseries\color{Deep}끝이 8인 후보} \\
\midrule\endhead
$e_5$ & 11 & 12 & 7 \\
\addlinespace[1.5pt]
$e_6$ & 0 & 18 & 12 \\
\bottomrule
\end{longtable}
\end{datatable}

한 끝자리에 속한 후보는 모두 같은 답을 보낸다. 따라서 작은 갈래의 후보 수는 $e_5$를 물으면 0, 7, 11, 12 중 하나이고, $e_6$을 물으면 0 또는 12다. 다섯 질문을 미리 정할 때 $e_5$와 $e_6$을 모두 빼면 앞의 두 후보가 갈리지 않는다. 둘 중 하나라도 물으면 그 응답의 한 갈래에 적어도 $30-12=18$개가 남아 나머지 네 질문으로 가를 수 없다. 어느 쪽이든 단일·고정 방식으로는 다섯 번이 부족하다.

단일 질문 $(i,Y)$는 $e_i\in Y$를 뜻한다. 다음 여섯 질문을 고정하면 30개 기록이 모두 다르다.

\deqn{\begin{aligned}
 &(6,\{7\}),\quad (4,\{6,7\}),\quad (4,\{5,7\}),\\
 &(2,\{4,5,6,7\}),\quad (2,\{3,6,7\}),\quad (2,\{3,5,7\}).
\end{aligned}}

일반·고정 방식에는 다섯 색칠 \texttt{12221020}, \texttt{12020120}, \texttt{12012000}, \texttt{11210120}, \texttt{00102020}을 쓴다. 두 설계 모두 기록이 30가지다.

단일 질문도 응답에 따라 바꾸면 다섯 번으로 충분하다. 다음 재귀로 이 유한 판정을 확인할 수 있다. \inpaper{ko:sec4}{§4}의 닫힘 순서로 일곱 간격의 목록 30개를 만든다. 남은 행 집합을 $S$, 남은 횟수를 $t$라 한다. 행이 하나 이하면 성공, $|S|>2^t$이면 실패로 둔다. 각 열에서 관측되는 끝들의 비어 있지 않은 진부분집합을 하나씩 택한다. 답을 맞바꾼 중복을 피하려고 최솟값을 포함하는 집합은 건너뛴다. 그 열의 값이 고른 집합에 속하는지에 따라 행을 두 무리로 나눈다. 두 무리에서 각각 $t-1$회 안에 모든 후보를 구별하는 선택을 하나라도 찾으면 성공이다. 첫 상태 $(|S|,t)=(30,5)$에서 성공한다. 앞 두 고정 설계의 검산은 같은 30행에 각 열의 질문 또는 홀짝 식을 적용해 기록 수를 세면 된다.

{\bfseries\color{Deep}단일 질문 다섯 개를 미리 정하면 몇 가지 기록을 얻을 수 있는가?} 앞에서 고정한 여섯 단일 질문을 차례로 쓰면 서로 다른 기록의 수가 $1,2,4,7,14,26,30$으로 늘어난다. 다섯 번째까지 26개보다 더 많은 기록을 얻을 수 있을까?

30개 목록을 행으로 놓고 각 $i$에서 실제로 나오는 끝들의 부분집합 $Y$를 골라 $[e_i\in Y]$를 한 열로 쓴다. 한 값만 있는 열은 버리고, 첫 행이 1인 열은 전부 뒤집어 같은 분할을 한 번만 남긴다. 서로 다른 열 다섯 개를 고른 뒤 30행에서 서로 다른 다섯 비트가 몇 가지인지 세면 다음 표를 얻는다. 일정한 열을 넣거나 같은 분할을 되풀이하면 많아야 16가지다.

\begin{datatable}
\begin{longtable}{@{}>{\RaggedRight\arraybackslash}p{124.82pt}>{\RaggedLeft\arraybackslash}p{66.02pt}>{\RaggedLeft\arraybackslash}p{135.52pt}>{\RaggedLeft\arraybackslash}p{111.48pt}@{}}
\toprule
\rowcolor{Pale} {\sffamily\bfseries\color{Deep}작은 갈래의 후보 수} & {\sffamily\bfseries\color{Deep}분할 수} & {\sffamily\bfseries\color{Deep}다섯 분할을 고르는 수} & {\sffamily\bfseries\color{Deep}기록 수의 최댓값} \\
\midrule\endhead
14개 이상 & 11 & 462 & 18 \\
\addlinespace[1.5pt]
12개 이상 & 24 & 42,504 & 27 \\
\addlinespace[1.5pt]
1개 이상 & 62 & 6,471,002 & 27 \\
\bottomrule
\end{longtable}
\end{datatable}

작은 쪽이 $s$개인 비트 하나를 고정하면 다른 쪽은 나머지 네 비트로 16가지까지 구별되므로 전체 기록은 $s+16$가지 이하다. 따라서 28가지가 가능한지만 판단할 때는 표의 둘째 행까지만 조사해도 된다. 모든 조합에서 최대인 27가지를 얻는 설계는 분할 순서와 답의 맞바꿈을 제외하면 둘이다.

\begin{datatable}
\begin{longtable}{@{}>{\RaggedLeft\arraybackslash}p{52.70pt}>{\RaggedRight\arraybackslash}p{105.11pt}>{\RaggedLeft\arraybackslash}p{101.17pt}>{\RaggedLeft\arraybackslash}p{78.63pt}>{\RaggedLeft\arraybackslash}p{93.02pt}@{}}
\toprule
\rowcolor{Pale} {\sffamily\bfseries\color{Deep}차례} & {\sffamily\bfseries\color{Deep}첫 설계의 질문} & {\sffamily\bfseries\color{Deep}‘예’인 후보 수} & {\sffamily\bfseries\color{Deep}보정 비트} & {\sffamily\bfseries\color{Deep}누적 기록 수} \\
\midrule\endhead
1 & $e_1=8$ & 12 & 0 & 2 \\
\addlinespace[1.5pt]
2 & $e_2\in\{4,6,7\}$ & 14 & 0 & 4 \\
\addlinespace[1.5pt]
3 & $e_3\in\{4,8\}$ & 13 & 1 & 8 \\
\addlinespace[1.5pt]
4 & $e_4\in\{6,7\}$ & 13 & 1 & 16 \\
\addlinespace[1.5pt]
5 & $e_5\in\{6,8\}$ & 18 & 1 & 27 \\
\addlinespace[1.5pt]
6 & $e_2\in\{3,6\}$ & 11 & 1 & 30 \\
\bottomrule
\end{longtable}
\end{datatable}

여기서는 $s_8$과 $s_9=+1$까지 매번 부호가 바뀌므로 보정 비트는 $1+|Y|$의 홀짝이다. 실제 표시등의 값에 이를 더해 ‘예’를 1로 읽는다. 다섯 번 뒤 $00000$과 $00001$에는 각각 $e_2=3,5$인 두 후보가, $01011$에는 $e_2=6,7$인 두 후보가 남는다. 다른 24개 기록에는 후보가 하나씩이므로 여섯째 질문 하나로 모두 갈린다. 이 순서로 물으면 매 단계에서 기록 수가 최대가 된다.

둘째 설계에서는 둘째 질문에 5만 더 넣어 $e_2\in\{4,5,6,7\}$을 묻는다. 보정 비트열은 $001111$에서 $011111$로 바뀐다. 다섯 번 뒤 기록이 같은 세 쌍은 다음과 같다.

\begin{datatable}
\begin{longtable}{@{}>{\RaggedRight\arraybackslash}p{75.13pt}>{\RaggedRight\arraybackslash}p{138.90pt}>{\RaggedRight\arraybackslash}p{141.96pt}>{\RaggedRight\arraybackslash}p{81.84pt}@{}}
\toprule
\rowcolor{Pale} {\sffamily\bfseries\color{Deep}기록} & {\sffamily\bfseries\color{Deep}한 후보의 끝 목록} & {\sffamily\bfseries\color{Deep}다른 후보의 끝 목록} & {\sffamily\bfseries\color{Deep}두 $e_2$ 값} \\
\midrule\endhead
$01000$ & $(5,5,5,5,7,7,8)$ & $(7,7,5,5,7,7,8)$ & $5,7$ \\
\addlinespace[1.5pt]
$01001$ & $(5,5,5,5,8,8,8)$ & $(7,6,5,5,6,7,8)$ & $5,6$ \\
\addlinespace[1.5pt]
$01011$ & $(7,6,6,6,6,7,8)$ & $(7,7,7,6,6,7,8)$ & $6,7$ \\
\bottomrule
\end{longtable}
\end{datatable}

첫 쌍은 $e_1,e_2$만 다르고 마지막 쌍은 $e_2,e_3$만 다르므로 두 쌍을 함께 가르려면 $e_2$를 물어야 한다. 그런데 $5,6,7$을 두 갈래로 나누면 적어도 두 값의 답이 같다. 첫 설계의 여섯째 질문을 그대로 쓰면 6이 든 두 쌍만 갈린다. 따라서 이 다섯 질문에 단일 질문 하나를 미리 덧붙여 얻는 기록은 최대 29가지다. 다섯 번 뒤의 기록 수가 같아도 마지막에 함께 가를 수 있는 쌍은 달라진다. 첫 설계의 여섯 질문을 30개 후보에 적용한 180건의 배율 계산에서도 보정한 표시와 각 질문의 답이 일치했다.

\disub{ko:sec11.3}{11.3 열세 인수에서 첫 질문만 섞는 이유}{11.3 열세 인수에서 첫 질문만 섞는 이유}

{\bfseries\color{Deep}증명의 계속. 열세 인수.} 순수 나눗셈에서 {\bfseries\color{Deep}1번, 3번, 11번의 부호만 양수}인 경우를 보자. 가변적인 끝은 $(e_1,e_2,e_9,e_{10})$ 넷이다. 다른 간격의 제수는 모두 바로 다음 자리에서 끝난다.

\begin{datatable}
\begin{longtable}{@{}>{\Centering\arraybackslash}p{139.82pt}>{\Centering\arraybackslash}p{205.13pt}>{\RaggedLeft\arraybackslash}p{100.09pt}@{}}
\toprule
\rowcolor{Pale} {\sffamily\bfseries\color{Deep}네 끝의 모양} & {\sffamily\bfseries\color{Deep}가능한 값} & {\sffamily\bfseries\color{Deep}후보 수} \\
\midrule\endhead
$(a,a,b,b)$ & $3\le a\le9$, $11\le b\le13$ & 21 \\
\addlinespace[1.5pt]
$(a,a,b,b)$ & $11\le b\le a\le13$ & 6 \\
\addlinespace[1.5pt]
$(a,10,10,a)$ & $11\le a\le13$ & 3 \\
\bottomrule
\end{longtable}
\end{datatable}

{\bfseries\color{Deep}왜 이 셋으로 끝나는가?} 자리 $j$에서 닫히는 제수의 수를 $c_j$라 하자. 순수 나눗셈에서는 $j<n$일 때 이웃한 부호가 같으면 $c_j$가 홀수이고, 다르면 짝수다. 가장 최근에 시작한 제수부터 닫힌다.

2번에서는 닫히는 제수가 없고, 3번에서는 첫 두 제수가 함께 끝나거나 둘 다 열린 채로 남는다. 4–9번에서는 바로 앞 간격에서 시작한 제수 하나가 반드시 끝난다. 첫 두 제수가 아직 열려 있다면 이 둘도 함께 끝날 수 있다. 3–9번 중 한 자리에서 그 둘이 끝나면 첫 행이 된다.

10번의 도착 수는 짝수다. 첫 두 제수가 아직 열려 있으면 9번과 2번 간격의 제수가 10번에서 함께 끝날 수 있다. 이때가 셋째 행이다. 첫 두 제수가 10번을 넘기면 9·10번 간격의 제수 쌍은 그들보다 먼저 또는 동시에 닫혀야 하므로 둘째 행이 된다. 12번에서는 11번 간격의 제수가 반드시 닫히고, 남은 쌍들은 11, 12, 13번 중 순서가 허용하는 자리에서 끝난다.

{\bfseries\color{Deep}단일 질문을 다섯 번 쓰는 경우.} 위 표의 첫 두 행에 속하는 27개에서 $a=11$인 후보 하나를 덜어 내고 {\bfseries\color{Deep}26개}만 보자. 여덟 행은 꽉 차고 마지막 행에는 두 칸이 있다.

\begin{datatable}
\begin{longtable}{@{}>{\Centering\arraybackslash}p{160.25pt}>{\Centering\arraybackslash}p{92.53pt}>{\Centering\arraybackslash}p{92.53pt}>{\Centering\arraybackslash}p{92.53pt}@{}}
\toprule
\rowcolor{Pale} {\sffamily\bfseries\color{Deep}$a$} & {\sffamily\bfseries\color{Deep}$b=11$} & {\sffamily\bfseries\color{Deep}$b=12$} & {\sffamily\bfseries\color{Deep}$b=13$} \\
\midrule\endhead
3부터 9까지 각각 & $\bullet$ & $\bullet$ & $\bullet$ \\
\addlinespace[1.5pt]
13 & $\bullet$ & $\bullet$ & $\bullet$ \\
\addlinespace[1.5pt]
12 & $\bullet$ & $\bullet$ &  \\
\bottomrule
\end{longtable}
\end{datatable}

단일 질문은 행을 고르거나 열을 고른다. 첫 질문을 열에 쓰면 두 열 이상이 남는 쪽에 꽉 찬 여덟 행에서 16개, 마지막 행에서 한 개 이상이 남는다. 네 번으로는 이 17개를 가릴 수 없다. 행을 먼저 물으면 어떨까?

{\bfseries\color{Deep}행을 먼저 묻는 경우.} 꽉 찬 행 $r$개만 있어도 단일 질문은 적어도 $\lceil\log_2 r\rceil+2$회 필요하다. 행 질문에는 행이 많은 쪽, 열 질문에는 열이 많은 쪽으로 답하면 가능한 후보는 계속 직사각형을 이루며, 행과 열을 각각 하나로 줄여야 하기 때문이다.

이제 꽉 찬 행이 $2^j$개, 두 칸짜리 행이 하나이고 기회가 $j+2$번 남았다고 하자. 열을 물으면 둘 이상의 열이 들어간 쪽에 적어도 $2^{j+1}+1$개가 남는다. 행을 물으면 꽉 찬 행을 정확히 반으로 나눠야 한다. 그렇지 않으면 위 직사각형 하한을 넘긴다. 두 칸짜리 행이 따라가는 쪽에서 같은 문제가 한 단계 작아진다. 마지막에는 꽉 찬 한 행과 두 칸짜리 한 행, 합계 다섯 후보를 두 번으로 구별해야 하는 모순이 생긴다. 전체를 다섯 번에 구별하는 방법이 있다면 이 26개도 구별할 수 있어야 하므로, 전체 30개에 대해서도 다섯 번은 불가능하다.

{\bfseries\color{Deep}일반 질문을 다섯 번 미리 정하는 경우.} 같은 26개를 보자. 고정한 다섯 실험의 기록은 각 후보에 대해

\deqn{C(a,b)=F(a)\oplus G(b)}

로 적힌다. $a$가 정하는 두 간선과 $b$가 정하는 두 간선의 기여가 홀짝으로 더해지기 때문이다. 나머지 간선은 전 후보에서 같으므로 그 기여를 $F$에 넣었다. 이 식은 색 수에 제한이 없어도 성립한다.

세 열의 기록 $G(11),G(12),G(13)$은 서로 달라야 한다. 모든 열에 $G(11)$을 더하고 이를 행 쪽에도 더해 열의 기여를 $0,p,q$로 바꾸자. $p,q$는 서로 다른 0 아닌 다섯 비트다. 어떤 기록 $z$에서 출발하든

\deqn{\{z,\ z\oplus p,\ z\oplus q,\ z\oplus p\oplus q\}}

가 한 묶음이다. 어느 원소에서 다시 출발해도 같은 네 개가 나오므로 가능한 32개 기록은 네 개씩 여덟 묶음으로 갈린다.

꽉 찬 한 행의 세 기록은 모두 한 묶음에 들어간다. 한 묶음에 꽉 찬 두 행을 넣을 수 없어, 여덟 행이 여덟 묶음을 전부 사용한다. 이제 각 묶음에 한 자리씩만 남는다. {\bfseries\color{Deep}마지막 행의 두 기록도 같은 묶음에 들어가야 한다.} 이 두 자리를 함께 내줄 수 있는 묶음이 없다.

단일·고정 방식으로 여섯 번이면 충분하다. $e_2$는 11가지라 네 비트, $e_{10}$은 세 가지라 두 비트로 읽는다. $e_2=10$이면 $e_1=e_{10}$이고 $e_9=10$이다. 그 밖에는 $e_1=e_2$, $e_9=e_{10}$이다. 따라서 단일·적응과 일반·고정의 최솟값도 각각 여섯 번이다.

{\bfseries\color{Deep}첫 응답에 따라 질문을 바꾸는 경우.} 첫 색칠을 {\bfseries\color{Deep}\texttt{0111111110022}}로 정한다. 실제로 받는 홀짝은 다음과 같다.

\deqn{\boxed{R=[e_1\le11]\oplus[e_{10}\ge12].}}

9번 간격과 11번 간격의 제수는 항상 바뀌어 두 기여가 상쇄된다. 1번과 2번의 합은 $e_1\le11$일 때만 홀수이고, 10번의 기여는 $e_{10}\ge12$일 때 1이다. 나머지는 0이다. 두 질문에 대한 답을 따로 읽을 필요가 없다.

{\bfseries\color{Deep}짝수라면 16개가 남는다.} 그중 14개는 $e_1=3,\ldots,9$ 각각에 $e_{10}=12,13$ 두 가지가 붙는다. 나머지 둘은 $e_1=12,13$이고 $e_{10}=11$이다. $e_1$에 관해 일곱 낱값과 묶음 $\{12,13\}$, 도합 여덟 갈래를 세 번에 읽는다. 앞의 일곱 갈래라면 마지막에 $e_{10}$을, 마지막 묶음이라면 $e_1$을 한 번 물으면 끝난다.

{\bfseries\color{Deep}홀수라면 14개가 남는다.} 먼저 $e_1\le9$인지 물어 일곱 개씩 가른다.

\begin{itemize}
\item 맞으면 $e_{10}=11$이다. $e_1$의 일곱 값을 세 번으로 가른다.
\item 아니면 $e_2=10$인지 묻는다. 맞으면 $e_1=e_{10}$의 세 값을 두 번에 가른다.
\item $e_2\ne10$이면 $(e_1,e_{10})$은 $(13,13),(13,12),(12,12),(11,11)$ 중 하나다. $e_1=13$인지 물은 다음 맞으면 $e_{10}=13$인지, 아니면 $e_1=12$인지 묻는다.\end{itemize}

두 조건을 한꺼번에 물은 것은 첫 실험뿐이다. 그 응답을 보고 나머지 네 번은 한 번에 제수 하나씩만 물어도 30개를 모두 구별한다. 이로써 정보 하한인 다섯 번에 닿는다. $\square$

이 설계의 첫 응답은 보정 전의 홀짝이다. 뒤의 단일 질문은 명제 10.1로 보정해 읽는다. 30개 식에 다섯 번씩 실제 입력 배율을 적용한 150건의 분수 계산에서도 첫 분할은 16 대 14였고, 같은 응답 이력 아래 다음 색칠이 같았으며 마지막 기록 30개가 모두 달랐다.

\disub{ko:sec11.4}{11.4 첫 회에 얻는 이득이 반복되는 길이}{11.4 첫 회에 얻는 이득이 반복되는 길이}

열세 인수에서는 첫 질문으로 행과 열을 함께 가르고 그 응답에 맞춰 다음 질문을 고르면 한 번을 아낄 수 있었다. 뒤쪽 세 열은 그대로 두고 앞쪽의 꽉 찬 행을 늘리면 같은 차이가 거듭 나타난다.

{\bfseries\color{Deep}정리 11.2.} $k\ge3$이고 $n=2^k+5$이면 일반·적응 질문으로 $k+2$회, 나머지 세 방식으로 각각 $k+3$회가 필요한 부류가 있다.

{\bfseries\color{Deep}증명.} $k\ge3$, $h=2^k$, $n=h+5$라 하자. 부호가 양수인 자리는 $1,3,n-2$뿐이고 나머지 자리는 음수인 순수 나눗셈을 택한다. $T=n-3$, $U=n-2$, $V=n-1$, $Z=n$으로 두자. 여기서 $U$는 끝자리 번호다. 13인수의 9, 10, 11, 12, 13번은 각각 $T-1,T,U,V,Z$로 바뀐다.

열세 인수에서와 같이 3번에서 첫 두 제수는 함께 끝나거나 둘 다 열린 채로 남는다. 4번부터 $T-1$번까지는 매번 새로 시작한 제수 하나가 끝나고, 아직 열려 있는 첫 두 제수가 함께 끝날 수도 있다. 구간 뒤의 부호와 닫힘 순서는 같다. 따라서 $(e_1,e_2,e_{T-1},e_T)$의 세 모양과 후보 수는 다음과 같다.

\begin{datatable}
\begin{longtable}{@{}>{\Centering\arraybackslash}p{131.49pt}>{\Centering\arraybackslash}p{201.34pt}>{\RaggedLeft\arraybackslash}p{112.21pt}@{}}
\toprule
\rowcolor{Pale} {\sffamily\bfseries\color{Deep}네 끝} & {\sffamily\bfseries\color{Deep}조건} & {\sffamily\bfseries\color{Deep}수} \\
\midrule\endhead
$(a,a,b,b)$ & $3\le a<T$, $U\le b\le Z$ & $3(h-1)$ \\
\addlinespace[1.5pt]
$(a,a,b,b)$ & $U\le b\le a\le Z$ & 6 \\
\addlinespace[1.5pt]
$(a,T,T,a)$ & $U\le a\le Z$ & 3 \\
\bottomrule
\end{longtable}
\end{datatable}

후보는 $3h+6$개다. $2h<3h+6\le4h$이므로 정보 하한은 $k+2$회다.

\begin{itemize}
\item {\bfseries\color{Deep}단일·적응 하한.} $a=3,\ldots,T-1,Z$의 꽉 찬 $h$개 행과 $a=V$의 두 칸짜리 행을 남기면 \inpaper{ko:sec11.3}{§11.3}의 행과 열에 대한 귀납이 그대로 적용된다.
\item {\bfseries\color{Deep}일반·고정 하한.} $k+2$비트 기록 $4h$개가 \inpaper{ko:sec11.3}{§11.3}에서처럼 네 개씩 $h$묶음이 된다. 꽉 찬 $h$개 행이 한 묶음씩 쓰면 마지막 행의 두 칸이 들어가지 못한다.
\item {\bfseries\color{Deep}단일·고정 상한.} $e_2$의 $h+3$가지를 $k+1$비트로, $e_T$의 세 가지를 두 비트로 읽으면 $k+3$회다.
\item {\bfseries\color{Deep}일반·적응 상한.} 첫 색칠은 색 0 하나, 색 1을 $h$개, 이어서 \texttt{0022}다. 그러면 $R=[e_1\le U]\oplus[e_T\ge V]$다. 짝수인 $2h$개는 $h$갈래를 읽는 $k$회와 마지막 한 번으로 해결한다. 홀수인 $h+6$개에는 $e_1<T$인지 먼저 묻는다. 맞으면 $h-1$개가 남아 $k$회면 된다. 아니면 일곱 개가 남아 \inpaper{ko:sec11.3}{§11.3}의 홀수 갈래와 같이 세 번이면 된다. $k\ge3$이므로 첫 실험까지 총 $k+2$회 이내다.\end{itemize}

네 방식 중 {\bfseries\color{Deep}일반·적응 방식}에서만 한 번 줄어든다. 위 방법에서는 첫 실험에서만 두 질문을 섞는다. 색을 더 허용해도 위 하한은 변하지 않는다. $\square$

다음은 이 가족에서 $k=3,\ldots,8$일 때의 수다. 각 길이에서 닫힘 순서로 후보를 생성하여 첫 분할을 대조했으며, 13·21·37인수에서는 각 목록의 괄호식을 복원해 분수 계산으로도 확인했다.

\begin{datatable}
\begin{longtable}{@{}>{\RaggedLeft\arraybackslash}p{45.51pt}>{\RaggedLeft\arraybackslash}p{88.74pt}>{\RaggedLeft\arraybackslash}p{76.75pt}>{\RaggedLeft\arraybackslash}p{76.75pt}>{\RaggedLeft\arraybackslash}p{58.95pt}>{\RaggedLeft\arraybackslash}p{76.75pt}@{}}
\toprule
\rowcolor{Pale} {\sffamily\bfseries\color{Deep}인수 수} & {\sffamily\bfseries\color{Deep}한 부류의 후보 수} & {\sffamily\bfseries\color{Deep}첫 응답이 짝수} & {\sffamily\bfseries\color{Deep}첫 응답이 홀수} & {\sffamily\bfseries\color{Deep}일반·적응} & {\sffamily\bfseries\color{Deep}나머지 세 방식} \\
\midrule\endhead
13 & 30 & 16 & 14 & 5 & 6 \\
\addlinespace[1.5pt]
21 & 54 & 32 & 22 & 6 & 7 \\
\addlinespace[1.5pt]
37 & 102 & 64 & 38 & 7 & 8 \\
\addlinespace[1.5pt]
69 & 198 & 128 & 70 & 8 & 9 \\
\addlinespace[1.5pt]
133 & 390 & 256 & 134 & 9 & 10 \\
\addlinespace[1.5pt]
261 & 774 & 512 & 262 & 10 & 11 \\
\bottomrule
\end{longtable}
\end{datatable}

이 부류에서는 질문을 합칠 수 있고 첫 응답에 따라 다음 질문을 고를 수도 있어야 한 번을 아낀다. 길이만 정하고 가장 많은 질문이 필요한 부류를 찾는다면 어느 정도까지 한 비트의 정보를 활용할 수 있을까?

\diheading{ko:sec12}{§12 한 비트의 정보 하한과 최악 횟수}{제12절}{\textcolor{Teal}{12}\quad 한 비트의 정보 하한과 최악 횟수}

\disub{ko:sec12.1}{12.1 후보가 가장 많은 부류}{12.1 후보가 가장 많은 부류}

부호와 기호를 알고 세 색을 쓸 수 있을 때, 일반·적응 질문으로 각 부류의 끝을 복원하는 최소 횟수의 최댓값을 $W_\oplus(n)$이라 한다. 후보 수의 최댓값을 $M(n)$이라 하자. 이 절의 $\log$는 밑이 2인 대수(對數)다.

한 부류에서 앞선 응답과 맞는 후보 집합을 $\mathcal S$, 색칠 $u$에 대해 $b$를 보내는 부분집합을 $\mathcal S_{u,b}$라 하자. 이후 어느 응답이 오더라도 복원을 보장하는 최소 횟수 $t(\mathcal S)$는 $|\mathcal S|\le1$이면 0이고 그 밖에는

\deqn{t(\mathcal S)=1+\min_u\max_{b\in\{0,1\}}t(\mathcal S_{u,b})}

이다. 후보가 양쪽에 모두 남는 색칠만 비교한다. 어느 응답이 와도 해결해야 하므로 두 갈래 중 더 오래 걸리는 쪽을 기준으로 첫 질문을 고른다. 다음 질문은 각 갈래에 남은 후보에 맞춰 다시 고를 수 있다. 서로 다른 두 목록에는 끝이 다른 간격이 있으므로 \inpaper{ko:sec11.1}{§11.1}의 단일 질문 하나로 적어도 그 둘은 갈린다. 이로써 재귀가 끝난다. 세 색이면 $\{0,1,2\}^n$을 순회하고 색 수를 제한하지 않으면 같은 색끼리 모은 자리들의 모든 집합 분할을 순회한다. 이 계산으로 한 부류의 최솟값을 구할 수 있으며 $W_\oplus(n)$은 세 색에서 그 값을 모든 부류에 걸쳐 최대로 한 것이다.

{\bfseries\color{Deep}정리 12.1.} $b=\lfloor(n-1)/2\rfloor$라 두면 순수 나눗셈의 교대 부호류에서 최대 후보 수를 얻으며

\deqn{M(n)=\frac{n-2b}{n}\binom{n+b-1}{b},\qquad
L(n)=\lceil\log M(n)\rceil\le W_\oplus(n).}

{\bfseries\color{Deep}증명.} $p_j$를 $c_j$의 홀짝이라 하자. $c_j=p_j+2q_j$로 쓸 때 $j<n$에서 $2\sum_{i\le j}q_i\le j-1$이다. 따라서 $j<n$에 대해서만 $c_j^*=2q_j$로 두고 마지막에 나머지를 모두 닫는, 기호가 전부 ÷이고 부호가 교대하는 부류로 단사 대응시킬 수 있다. 원래 부류에서는 $p_j$가 정해져 있으므로 마지막 자리 직전까지 원래 도착 수를 되찾을 수 있다. 마지막에는 남은 간선을 모두 닫는다. 따라서 서로 다른 목록은 이 대응에서 겹치지 않는다. 이 대응은 후보 수를 셀 때만 쓴다.

교대 부호류에서는 마지막 자리 전까지 짝수 개씩 닫고 총 $n-1$개를 닫으므로 $p_n=(n-1)\bmod 2$이다. 따라서 $\sum_{j=1}^n q_j=b$이고 수열 $1-2q_j$의 모든 앞부분 합이 양수인 것과 닫을 수 있는 것이 동치다. 실제로 마지막 자리 전까지의 조건은 바로 $2\sum_{i\le j}q_i\le j-1$이고 마지막 합은 $n-2b$다.

각 항이 1 이하인 정수열의 합이 $t>0$이면, 시작점 번호를 구별한 $n$개 순환 이동 중 앞부분 합이 모두 양수인 것은 정확히 $t$개다. 누적합을 처음 0부터 마지막 항 직전까지 적어 최솟값을 $a$라 하자. $a,\ldots,a+t-1$의 각 높이를 마지막으로 지나는 지점 바로 뒤에서 시작하면 된다. 한 걸음에 1까지만 올라가므로 그 뒤에는 해당 높이보다 위에 있고, 처음으로 돌아가면 원래 누적합에 $t$가 더해진다. 거꾸로 가능한 시작 직전 높이는 그 이후에 다시 나올 수 없고, 최솟값이 앞쪽에 있으면 그 높이는 $a+t$보다 작아야 한다. 최솟값이 이후에 있으면 양수 조건에 어긋난다.

따라서 합이 $b$인 음이 아닌 정수 $q_j$의 모든 조합 $\binom{n+b-1}{b}$개에 시작점 번호를 붙여 세면 위 $M(n)$이 나온다. 구체적으로는 각 조합에서 좋은 시작점이 $t$개이고, 유효한 한 수열을 결과로 내는 (조합, 시작점) 쌍은 $n$개다. 같은 수열이 주기적으로 반복되어도 시작점 번호를 구분한다.

앞선 응답에 따라 질문을 바꾸더라도 깊이 $q$인 이진 결정나무의 잎은 최대 $2^q$개이므로 $2^q\ge M(n)$이 필요하다. $\square$

스털링 공식에서 $b=n/2+O(1)$을 쓰면 이항계수는 $\Theta((3\sqrt3/2)^n/\sqrt n)$이고 앞 계수는 $\Theta(1/n)$이다. 따라서

\deqn{\log M(n)=n\log(3\sqrt3/2)-\tfrac32\log n+O(1).}

여기서 $\log(3\sqrt3/2)=1.37744375\ldots$이다.

\disub{ko:sec12.2}{12.2 질문에 제한을 두었을 때의 증가율}{12.2 질문에 제한을 두었을 때의 증가율}

네 가지 질문 방식에 방금 얻은 하한을 공통으로 적용할 수 있다. 실험을 미리 정하는 조건과 한 제수만 묻는 조건이 겹치면 필요한 횟수의 증가율까지 달라진다.

{\bfseries\color{Deep}정리 12.2.} 단일·고정 방식의 최악 횟수는 $\tfrac12 n\log n+O(n)$이다. 다른 세 방식은 각각 $\Theta(n)$이다.

{\bfseries\color{Deep}증명.} 여기서는 부류별 최소 횟수 중 최댓값을 비교한다. $n\ge3$, $r=\lfloor n/2\rfloor$라 하고, 단일·고정 방식에서 그 최댓값을 이 절에서는 $W_{\mathrm{sf}}(n)$이라 쓰자.

\deqn{\sum_{q=1}^{r}\lceil\log_2 q\rceil
\le W_{\mathrm{sf}}(n)\le
\left\lfloor\frac{n-1}{2}\right\rfloor\lceil\log_2(n-1)\rceil.}

{\bfseries\color{Deep}하한.} 순수 나눗셈의 교대 부호류를 택한다. 각 $p$에 대해 간격 $2p-1,2p$의 두 제수만 공통 끝이 달라지는 후보들을 따로 만든다. $2p<n$이라 하자. 이보다 앞의 간격은 모두 $n$에서 끝낸다. 뒤의 간격은 $(2p+1,2p+2),(2p+3,2p+4),\ldots$로 짝지어 각 쌍을 둘째 간격의 바로 다음 자리에서 닫고, 남는 간격은 $n$에서 닫는다.

가운데 두 제수는 $2p+1,2p+3,\ldots$ 가운데 $n$보다 작은 자리 또는 마지막 $n$에서 함께 끝낼 수 있다. 간선이 교차하지 않으며 마지막 전의 모든 도착 수는 짝수다. 따라서 같은 부호류에 $r-p+1$가지가 실제로 존재한다. 이 후보들은 해당 두 제수에 관한 질문으로만 구별된다. 미리 정한 질문 목록은 서로 겹치지 않는 모든 간격 쌍에 필요한 질문을 각각 갖춰야 한다. 이 수들을 더하면 하한이 나온다. $2p=n$에 해당하는 항은 0이다.

{\bfseries\color{Deep}상한.} 실제 ÷의 출발점을 $s_{i+1}$이 양수인 쪽과 음수인 쪽으로 나누고, 더 작은 쪽에 속한 제수의 끝을 모두 읽는다. 왜 충분할까? 두 후보가 처음으로 다른 개수의 제수를 닫는 자리를 생각하자. 닫는 수의 홀짝은 동일하므로 차이는 적어도 둘이다. 더 많이 닫는 쪽에서 추가로 닫히는 출발점들은 열려 있는 목록에서 연속한다. 각 출발점이 처음 열린 순간 아래에서부터 센 순번은 그 지점의 깊이 $k_{i+1}$이고, 열려 있는 동안 바뀌지 않는다. 따라서 이 연속 구간에는 $s_{i+1}$이 양수인 출발점과 음수인 출발점이 모두 있다. 어느 쪽의 끝만 읽어도 두 후보가 갈린다.

양쪽을 합치면 $W_{\mathrm{sf}}(n)=\tfrac12n\log_2 n+O(n)$이다.

{\bfseries\color{Deep}일반·고정 방식.} 최악 횟수가 $\Theta(n)$임을 보이기 위해 후보가 $m$개인 부류를 고정한다. 두 후보의 간선 대칭차에서 간선 하나를 고르고 두 끝의 색만 미정으로 남겨 두자. 다른 모든 색을 고정해도 두 후보 $G,G'$의 응답에서 얻는 부호 곱 $(-1)^{R_G+R_{G'}}$은 대각이 1이고 나머지가 $-1$인 $3\times3$ 표에서 행과 열의 부호를 바꾼 꼴이다. 열의 부호가 모두 같으면 각 행의 합의 절댓값은 1이다. 한 열만 다르면 세 절댓값은 순서를 무시하고 3, 1, 1이 된다. 행 부호까지 바꾸어도 표의 합은 5 이하이다. 따라서 이 표의 아홉 칸 중 최대 일곱 칸에서 두 후보의 답이 같다. 각 자리에 세 색을 같은 확률로 독립적으로 배정하는 실험을 $t$회 미리 뽑았을 때 하나라도 구별되지 않는 후보쌍이 있을 확률은 $\binom m2(7/9)^t$ 이하다. 이 수가 1보다 작아지도록 $t=O(\log m)$으로 잡을 수 있다. 정리 12.1에 따라 $M(n)$은 지수적으로 증가하므로 최악의 상한과 하한이 모두 선형이다.

{\bfseries\color{Deep}단일·적응 방식.} $c_j=p_j+2q_j$라 하자. $j=1,2$에서 닫히는 수는 홀짝으로 정해지고 마지막에는 전부 닫는다. $3\le j<n$에서만 $q_j\ge1$, $q_j\ge2$, …를 순서대로 묻는다. 위에서 $p_j+2a$번째 출발점이 $j$에서 끝나는지 묻는 것이 $q_j\ge a$와 같다. 충분한 수가 남아 있지 않으면 그 질문은 생략한다.

‘아니요’는 한 자리에서 한 번까지이므로 최대 $n-3$번이다. 마지막 자리 전에 닫을 수 있는 제수는 늦어도 $n-2$번 간격에서 시작한다. ‘예’ 하나에 제수 두 개씩을 세므로 $\sum_{j<n}q_j\le\lfloor(n-2)/2\rfloor$번이다. 이 최대치를 모두 썼다면 마지막 ‘예’가 나온 자리에서 더 묻지 않아도 된다. 최대치에 닿지 못하면 ‘예’의 횟수가 한 번 이상 줄어든다. 따라서 $n\ge4$에서

\deqn{W_{\oplus}(n)\le n-4+\lfloor(n-2)/2\rfloor.}

단일·적응 질문으로 이 횟수 안에 끝낼 수 있으므로 일반·적응 방식에도 같은 상한이 적용된다. 정리 12.1의 하한은 네 방식에 공통이다. $\square$

\disub{ko:sec12.3}{12.3 마지막 일곱 번을 남겨 두는 이유}{12.3 마지막 일곱 번을 남겨 두는 이유}

앞 절에서 일반·적응 방식의 최악 횟수가 길이에 비례함을 보였다. 이제 정보 하한에서 몇 번이나 더 물어야 하는지 살펴보자. 매번 후보를 반씩 가르면 하한에 닿겠지만, 남은 후보가 짝수여도 그렇게 나눌 수 없는 경우가 있다.

{\bfseries\color{Deep}정확히 반으로 가를 수 없는 여섯 후보.} 다섯 인수를 나눗셈으로 잇고 부호를 $(+,-,+,-,-)$로 정한 묶음 셋을 곱셈으로 연결한다. 각 출발점에서 자기 묶음 뒤로 간선이 넘어가는지를 \inpaper{ko:sec11.1}{§11.1}의 질문으로 확인하여, 전부 안에서 끝나는 경로를 택한다. 묶음마다 $(c_2,c_3,c_4,c_5)$는 $(0,2,1,1)$, $(0,0,3,1)$, $(0,0,1,3)$ 중 하나다. 따라서 셋째와 넷째 제수는 바로 다음 자리에서 끝나고, 첫 두 제수의 공통 끝은 3번, 4번, 5번 가운데 하나다. 묶음들은 독립적으로 고를 수 있어 $3^3=27$개가 남는다.

세 끝에 차례로 $01,10,11$을 붙이고 각 묶음에서 고른 두 비트 기록을 $u,v,w$라 하자. 묶음마다 첫 두 자리는 색 0과 1로 칠하고, 나머지 세 자리에는 읽을 비트가 0이면 색 2를, 1이면 색 0을 준다. 두 출발점의 기여를 더하면 바로 그 비트다. 끝이 고정된 간선의 기여를 지우면 두 실험으로 $u\oplus v\oplus w$의 두 좌표를 읽을 수 있다.

두 좌표가 모두 0이면 세 기록이 서로 달라야 하므로 여섯 순열이 남는다. 어떤 색칠에서든 한 묶음의 각 선택이 이 여섯 후보에 두 번씩 나타나므로 여섯 응답의 합은 짝수다. 세 후보씩 나누는 색칠은 없다. 그래도 첫 묶음의 두 비트를 읽으면 나머지 두 묶음은 순서만 미정이므로 한 번 더 물어 끝난다. 첫 회에 둘과 넷으로 갈려도 세 번이라는 하한을 달성한 것이다. 이제 일반적인 상한에서는 정확한 이등분을 어디까지 완화해도 되는지 살핀다.

{\bfseries\color{Deep}정리 12.3.} 충분히 큰 모든 $n$에서

\deqn{L(n)\le W_\oplus(n)\le L(n)+1.}

따라서 $W_\oplus(n)=n\log(3\sqrt3/2)-\tfrac32\log n+O(1)$이다. 또 $W_\oplus(n)=L(n)$인 길이가 무한히 많다.

{\bfseries\color{Deep}증명.} 두 후보의 간선 대칭차에서 끝점을 공유하지 않게 고를 수 있는 간선 수의 최댓값을 $k$라 한다. $K=\lceil96\log n\rceil$, $T=\lceil1.15n\rceil$로 둔다. 마지막에 남은 후보가 86개 이하이고 서로 다른 모든 쌍이 $k>K$이면 일곱 번이면 된다. 부록 C.5에서 이 후보들을 서로 다른 이진 벡터로 옮기고, 그 벡터의 선형 함수 하나를 세 색으로 읽어 증명한다.

따라서 앞선 실험에는 두 가지 일이 남는다. 후보 수가 많을 때는 두 갈래의 후보 수 차이를 전체 후보 수로 나눈 값 $D$의 절댓값을 작게 한다. 한편 $k$가 작은 쌍을 미리 구별해 두면 마지막 일곱 번에 보조정리 C.5를 쓸 수 있다. 보조정리 C.4에 따르면 $T$회 전에 후보 수가 $2^{0.01n}$ 미만으로 내려간 경로는 총 $1.31n+O(1)$회 내에 끝낼 수 있다. 이는 충분히 큰 $n$에서 $L(n)$보다 작다. 나머지 경로에서는 처음 $T$회 동안 $|D|\le n^{-2}$를 지키면서 $T$회 후 모든 서로 다른 쌍이 $k>K$가 되도록 할 수 있다.

$J=L(n)+1$로 둔다. 충분히 큰 $n$에서는 $J-7>T$이다. 현재 후보 수를 $m$, 다음 응답 뒤의 수를 $m'$이라 하자.

처음 $T$회에는 $|D|\le n^{-2}$로 골랐다. 그 뒤에는 보조정리 C.1–2에 의해 서로 다른 후보의 응답 부호 사이의 상관이 절댓값 $n^{-9}$ 이하이므로 $\mathbb E[D^2]\le1/m+n^{-9}$이다. 따라서 $|D|\le m^{-1/2}+n^{-2}$인 색칠이 존재한다. 두 단계에 공통으로

\deqn{m'\le \frac{(1+n^{-2})m+\sqrt m}{2}.}

$z=\sqrt m$, $\gamma=\sqrt{(1+n^{-2})/2}$로 두면 $\sqrt{m'}\le\gamma z+1/\sqrt8$이다. 오른쪽을 제곱할 때 교차항이 $z/2$ 이상이어서 성립한다. 처음 후보 수가 $M(n)$ 이하인 점을 쓰면 $J-7$회 뒤 남은 수 $m_{J-7}$은

\deqn{\begin{aligned}
\sqrt{m_{J-7}}
&\le \gamma^{J-7}\sqrt{M(n)}+
\frac{1}{\sqrt8(1-\gamma)}\\
&\le 8(1+n^{-2})^{(J-7)/2}+\frac{1}{\sqrt8(1-\gamma)}\\
&=8+\frac{1}{\sqrt8(1-1/\sqrt2)}+o(1)
=9.20710\ldots+o(1)<\sqrt{86}.
\end{aligned}}

두 번째 줄은 $J-7=\lceil\log M(n)\rceil-6$에서 얻었고, 마지막 줄은 $J=O(n)$이므로 성립한다. 앞서 후보가 하나로 줄었다면 바로 끝내도 된다. 남은 일곱 회에 보조정리 C.5를 적용하면 총 $J$회로 충분하다. 부류에 관한 특별한 조건을 쓰지 않았으므로 모든 기호열과 부호열에 적용된다.

{\bfseries\color{Deep}하한이 달성되는 길이.} $M(n)/2^{L(n)}<0.505$라면 $J=L(n)$으로 줄여도 된다. 위 계산에서 첫 항의 상수 8을 $\sqrt{128\cdot0.505}$로 바꾸면 합이 $9.247007\ldots+o(1)<\sqrt{86}$이기 때문이다.

$u_r=\log M(2r+1)$로 두면 정리 12.1에서 $u_{r+1}-u_r\to\alpha=\log(27/4)$이다. $27/4$의 양의 정수 거듭제곱은 2의 정수 거듭제곱이 될 수 없으므로 $\alpha$는 무리수다. $w=\log(1.01)$이라 하자. 원 위에서 $0,\alpha,\ldots,t\alpha$의 소수부가 모든 점에 $w/4$ 이내로 접근하도록 유한한 $t$를 고를 수 있다. 비둘기집 원리로 정수까지의 거리가 $0$보다 크고 $w/4$보다 작은 $\alpha$의 양의 정수배를 찾은 뒤 그 걸음으로 한 바퀴 돌면 된다.

$t$를 고정하면 충분히 큰 $r$에서 $u_{r+j}$는 $0\le j\le t$에 대해 $u_r+j\alpha$와 $w/4$ 미만으로 차이 난다. 구간 $(0,w)$의 중점에 이 사실을 적용하면 이런 모든 묶음에 소수부 $f$가 그 구간에 드는 항이 있다. 해당 길이에서 $M(n)/2^{L(n)}=2^{f-1}<0.505$이므로 결론을 얻는다. $\square$

부록 C.6에서는 마지막 열두 회를 남겨 두고 상수를 따져 $n\ge2^{52}$일 때의 충분조건을 구한다. $M(n)\le0.52\cdot2^{L(n)}$이면 $L(n)$회, 그 밖에는 $L(n)+1$회로 충분하다.

\disub{ko:sec12.4}{12.4 유한한 길이에서 확인한 범위}{12.4 유한한 길이에서 확인한 범위}

{\bfseries\color{Deep}부류마다 필요한 횟수.} 순수 나눗셈의 각 부류가 후보 수 $m$에 따른 자기 하한 $\lceil\log m\rceil$에 도달한 범위는 일반·고정 질문으로 1–9인수, 일반·적응 질문으로 1–13인수다. 단일·적응 질문으로는 12인수까지 각 부류에서 하한에 닿았고 13인수의 2,048개 부류 중 \inpaper{ko:sec11.3}{§11.3}의 한 부류에서 한 번 더 필요했다. 따라서 순수 나눗셈의 단일·적응 방식에서 하한을 놓치는 첫 길이는 13이다.

\begin{datatable}
\begin{longtable}{@{}>{\RaggedRight\arraybackslash}p{40.56pt}>{\RaggedRight\arraybackslash}p{176.80pt}>{\RaggedRight\arraybackslash}p{227.68pt}@{}}
\toprule
\rowcolor{Pale} {\sffamily\bfseries\color{Deep}질문 방식} & {\sffamily\bfseries\color{Deep}확인한 부류와 목록} & {\sffamily\bfseries\color{Deep}확인한 내용} \\
\midrule\endhead
단일·고정 & 혼합식 포함 1–7인수 전 부류 & 각 부류의 정보 하한을 달성한다. \\
\addlinespace[1.5pt]
단일·고정 & 8인수 3,432개 부류 & 순수 5개와 혼합 21개에서 한 번 더 든다. 후보 15개인 24개 부류는 5회, 후보 30개인 두 부류는 6회다. \\
\addlinespace[1.5pt]
일반·고정 & 순수 1–9인수 256개 부류, 2,056개 목록 & 미리 정한 색칠들의 홀짝 기록을 부류별로 대조했다. \\
\addlinespace[1.5pt]
단일·적응 & 순수 1–12인수 2,048개 부류, 82,500개 목록 & 남은 횟수가 허용하는 두 갈래 크기를 확인하고 모든 후보에 전략을 적용했다. \\
\bottomrule
\end{longtable}
\end{datatable}

순수 나눗셈에서 일반·고정 방식이 부류별 하한을 처음 놓치는 길이는 표의 검산과 \inpaper{ko:sec11.3}{§11.3}에 따라 10–13인수 사이에 있다. 이 중 어느 길이인지는 아직 열려 있다.

{\bfseries\color{Deep}길이마다 필요한 횟수.} 작은 부류에서는 자기 하한보다 많이 물어도 같은 길이에서 가장 큰 부류의 하한 안에 들 수 있다. 이 여유까지 허용하면 다음 결과를 얻는다.

{\bfseries\color{Deep}계산 결과 12.4.} $1\le n\le23$에서 $W_\oplus(n)=L(n)$이다.

× 간격 $i$에 $i\to i+1$인 가상 간선을 더하면 간선이 교차하지 않고 순수 나눗셈 부류에 들어간다. × 바로 뒤의 부호만 뒤집으면 새 부호열을 안다. 실제로는 원래 부호로 색칠을 입력 배율에 옮긴다. 받은 홀짝에 가상 간선의 알려진 홀짝을 더하면 순수 나눗셈 전략을 그대로 쓸 수 있다. 순수 나눗셈도 원래 대상에 들어가므로 최악 횟수는 일치한다.

\begin{datatable}
\begin{longtable}{@{}>{\RaggedLeft\arraybackslash}p{61.15pt}>{\RaggedLeft\arraybackslash}p{127.92pt}>{\RaggedLeft\arraybackslash}p{116.43pt}>{\RaggedLeft\arraybackslash}p{132.35pt}@{}}
\toprule
\rowcolor{Pale} {\sffamily\bfseries\color{Deep}인수 수} & {\sffamily\bfseries\color{Deep}순수 나눗셈 부호류 수} & {\sffamily\bfseries\color{Deep}최대 후보 수 $M(n)$} & {\sffamily\bfseries\color{Deep}최소 보장 횟수 $W_{\oplus}(n)$} \\
\midrule\endhead
1 & 1 & 1 & 0 \\
\addlinespace[1.5pt]
2 & 1 & 1 & 0 \\
\addlinespace[1.5pt]
3 & 2 & 1 & 0 \\
\addlinespace[1.5pt]
4 & 4 & 2 & 1 \\
\addlinespace[1.5pt]
5 & 8 & 3 & 2 \\
\addlinespace[1.5pt]
6 & 16 & 7 & 3 \\
\addlinespace[1.5pt]
7 & 32 & 12 & 4 \\
\addlinespace[1.5pt]
8 & 64 & 30 & 5 \\
\addlinespace[1.5pt]
9 & 128 & 55 & 6 \\
\addlinespace[1.5pt]
10 & 256 & 143 & 8 \\
\addlinespace[1.5pt]
11 & 512 & 273 & 9 \\
\addlinespace[1.5pt]
12 & 1,024 & 728 & 10 \\
\addlinespace[1.5pt]
13 & 2,048 & 1,428 & 11 \\
\addlinespace[1.5pt]
14 & 4,096 & 3,876 & 12 \\
\addlinespace[1.5pt]
15 & 8,192 & 7,752 & 13 \\
\addlinespace[1.5pt]
16 & 16,384 & 21,318 & 15 \\
\addlinespace[1.5pt]
17 & 32,768 & 43,263 & 16 \\
\addlinespace[1.5pt]
18 & 65,536 & 120,175 & 17 \\
\addlinespace[1.5pt]
19 & 131,072 & 246,675 & 18 \\
\addlinespace[1.5pt]
20 & 262,144 & 690,690 & 20 \\
\addlinespace[1.5pt]
21 & 524,288 & 1,430,715 & 21 \\
\addlinespace[1.5pt]
22 & 1,048,576 & 4,032,015 & 22 \\
\addlinespace[1.5pt]
23 & 2,097,152 & 8,414,640 & 24 \\
\bottomrule
\end{longtable}
\end{datatable}

표의 최댓값은 부호열을 이미 아는 상태의 후보 수다. 예를 들어 23인수에서 순수 나눗셈 전체에는 91,482,563,640개의 괄호식이 있고, 부호류는 2,097,152개다. 그중 최대 부류에는 8,414,640개가 있다. $2^{23}=8,388,608$이므로 23번으로는 이 부류를 다 가르지 못한다. 아래 검증은 모든 부류에 24번이 충분함을 보인다.

{\bfseries\color{Deep}상한을 확인하는 방법.} 앞자리의 닫힘 수가 모두 알려지면 다음 자리 $j$에서 닫힐 수 $c_j$에 대해 원하는 두 갈래 질문을 한 번에 할 수 있다.

$X=\{j\}$로 놓자. 이미 쌓인 출발점 중 위에서 $a$번째를 $Y$에 넣는 조건을 $f(a)\oplus f(a-1)=1$로 정한다. $f$는 정수에 0이나 1을 주는 임의의 함수다. $j$에서 끝나는 출발점은 위에서부터 연속하므로, 명제 10.1에서 얻는 값은

\deqn{\bigoplus_{a=1}^{c_j}\big(f(a)\oplus f(a-1)\big)=f(c_j)\oplus f(0).}

$f(0)$도 알고 있다. {\bfseries\color{Deep}이 한 번으로 가능한 닫힘 수를 원하는 두 무리로 나눌 수 있다.} 같은 수를 닫는 후보들은 모두 같은 답을 보내므로 그 안에서의 구별은 다음 실험에 남는다.

\begin{enumerate}
\item 순수 나눗셈에서 $p_2,\ldots,p_{n-1}$을 전부 순회한다. $h$개를 쌓아 둔 상태에서 $c=p_j,p_j+2,\ldots\le h$마다 다음 상태는 $h-c+1$개다. 마지막에는 남은 수를 전부 닫으므로 후보가 하나다. 이 재귀로 각 부류의 후보 수를 얻는다. 길이마다 총합은 카탈란 수 $\binom{2n-2}{n-1}/n$, 최댓값은 정리 12.1의 $M(n)$과 대조했다.
\item 지금까지 확정된 간선은 색칠을 정하면 기여를 계산할 수 있다. 남은 문제에서는 열려 있는 출발점만 순서대로 남기고, 그 뒤의 자리와 이어 붙여도 된다. 실제 출발점이 떨어져 있어도 색은 독립적으로 지정할 수 있다. 이 때문에 같은 상태의 전략을 여러 부류가 공유한다.
\item 각 $c$에 해당하는 다음 상태에 $b_c$회가 충분하다고 하자. $\sum_c2^{b_c}\le2^t$이면 먼저 $c$를 알아내고 남은 문제를 해결해도 총 $t$회 이내다. 깊이 $t$의 이진나무에서 크기 $2^{b_c}$인 부분 나무를 큰 것부터 차례로 배정하면 시작 위치가 항상 그 크기의 배수여서 각 부분 나무의 뿌리까지 $t-b_c$비트면 된다. 위 식에 따라 $c$에 관한 질문은 한 비트씩 실제로 구현된다.
\item 이 방법으로 목표 깊이를 보증하지 못한 상태에서는 실제 세 색칠을 고른다. 모든 후보의 홀짝을 계산해 두 갈래로 나누고 {\bfseries\color{Deep}양쪽에서 모두} 목표 깊이를 지켰는지 재귀로 검사한다. $m$개가 남고 $m-1$회 이상 쓸 수 있으면, 서로 다른 두 후보를 가르는 질문 하나로 어느 쪽이든 후보 수를 하나 이상 줄일 수 있다. 이 경우는 검사를 바로 종료한다.
\item 색칠의 선택 순서는 고정된 난수열로 재현한다. 검증 프로그램은 검색할 때 64개의 색칠을 한꺼번에 계산한다. 실제 분기에는 그중 하나만 사용한다. 검색에 실패한 상태가 남으면 프로그램은 검증 실패로 종료한다. 23인수까지 요구된 모든 상태에서 성공했다. 고른 색칠이 만드는 두 갈래를 모두 검증했으므로 모든 응답 경로를 포괄하는 상한이다.\end{enumerate}

23인수 단계에서 직접 색칠을 써서 새로 검증한 상태는 6,455개, 그 상태들의 후보 수 합은 1,660,660,555개다. 같은 목록이 여러 상태에 들어가면 이 합에도 여러 번 들어간다. 앞에서 센 91,482,563,640개는 23인수의 전체 괄호식 수다.

이 계산은 응답을 받은 횟수만 센다. 질문을 고르기 위해 후보와 색칠을 대조하는 시간은 별도다. 예를 들어 \inpaper{ko:sec11}{§11}의 13인수 부류는 다섯 번에 끝나지만 같은 길이의 최악값은 11회다. 21인수에서는 최대 부류에 1,430,715개가 있어 홀짝만 읽으면 최악 21회, 제수마다 한 비트를 받으면 정리 7.1에 따라 최악 3회가 든다.

위 계산은 23인수까지의 등호를, 부록 C.6은 $n\ge 2^{52}$에서 한 번 이내의 차이를 보장한다. 그 사이인 24인수부터 $2^{52}-1$인수까지도 한 번 이내로 좁힐 수 있는지, 더 나아가 모든 길이에서 $W_\oplus(n)=L(n)$인지가 남은 물음이다.

\inpaper{ko:sec11.2}{§11.2}의 여덟 인수와 \inpaper{ko:sec11.3}{§11.3}의 열세 인수는 각각 한 부류의 30개를 구별했다. \inpaper{ko:sec11.4}{§11.4}의 21인수 한 부류와 이 절의 21인수 최악값을 같은 표에 놓으면 비교 기준이 드러난다.

\begin{datatable}
\begin{longtable}{@{}>{\RaggedRight\arraybackslash}p{155.48pt}>{\RaggedLeft\arraybackslash}p{79.19pt}>{\RaggedLeft\arraybackslash}p{101.58pt}>{\RaggedLeft\arraybackslash}p{101.58pt}@{}}
\toprule
\rowcolor{Pale} {\sffamily\bfseries\color{Deep}인수 수와 부류} & {\sffamily\bfseries\color{Deep}후보 수} & {\sffamily\bfseries\color{Deep}일반·적응 홀짝} & {\sffamily\bfseries\color{Deep}단일·적응 홀짝} \\
\midrule\endhead
8, 교대 부호 & 30 & 5회 & 5회 \\
\addlinespace[1.5pt]
13, 1·3·11번만 양수 & 30 & 5회 & 6회 \\
\addlinespace[1.5pt]
21, 1·3·19번만 양수 & 54 & 6회 & 7회 \\
\addlinespace[1.5pt]
21, 교대 부호인 최대 부류 & 1,430,715 & 21회 & 21회 이상 \\
\bottomrule
\end{longtable}
\end{datatable}

홀짝으로 끝 목록을 하나까지 좁혀도 \inpaper{ko:sec10}{§10}의 $A,B$는 함께 남는다. 두 식은 첫 나눗셈에서 같은 수로 서로 다른 양을 나눈다. 그렇다면 그때 나온 몫을 관측하면 어떨까?

\diheading{ko:sec13}{§13 몫에서 피제수와 제수의 경계를 함께 읽는 법}{제13절}{\textcolor{Teal}{13}\quad 몫에서 피제수와 제수의 경계를 함께 읽는 법}

\disub{ko:sec13.1}{13.1 나눈 결과가 달라지는 자리}{13.1 나눈 결과가 달라지는 자리}

기준 입력 $(2,4,2,2,2)$에서 \inpaper{ko:sec3}{§3}의 첫 실험 $(4,2,2,4,4)$로 돌아간다. $A$는 $ab$를 $c/d$로 나누고, $B$는 $b$를 $c/d$로 나눈다. $A$의 첫 몫은 8에서 16으로 바뀌고 $B$의 첫 몫은 4로 유지된다. 나눗셈의 순서는 식에 적힌 간격 순서다.

\begin{datatable}
\begin{longtable}{@{}>{\RaggedRight\arraybackslash}p{51.19pt}>{\RaggedRight\arraybackslash}p{94.13pt}>{\RaggedRight\arraybackslash}p{70.22pt}>{\RaggedRight\arraybackslash}p{82.17pt}>{\RaggedRight\arraybackslash}p{132.93pt}@{}}
\toprule
\rowcolor{Pale} {\sffamily\bfseries\color{Deep}식} & {\sffamily\bfseries\color{Deep}제수의 변화} & {\sffamily\bfseries\color{Deep}그 홀짝} & {\sffamily\bfseries\color{Deep}몫의 변화} & {\sffamily\bfseries\color{Deep}첫 나눗셈의 피제수} \\
\midrule\endhead
$A$ & $111$ & $1$ & $110$ & $ab$ \\
\addlinespace[1.5pt]
$B$ & $111$ & $1$ & $010$ & $b$ \\
\addlinespace[1.5pt]
$C$ & $001$ & $1$ & $000$ & $ab$ \\
\bottomrule
\end{longtable}
\end{datatable}

이제 매번 각 나눗셈에서 나온 몫이 몇 배가 되었는지, 또는 달라졌는지를 나눗셈별로 받는다. 기호열과 부호열은 여전히 알고 전체값을 보존한다. 간격 $i$에서 피제수와 제수의 구간을 각각 $[\ell_i,i]$, $[i+1,e_i]$라 한다. 목표는 모든 $i\in\Delta$의 쌍 $(\ell_i,e_i)$다.

{\bfseries\color{Deep}명제 13.1.} 간격 $i$에서 몫의 배율은

\deqn{\gamma_i=\left(\frac{B_{e_i}}{B_{\ell_i-1}}\right)^{-s_{i+1}}}

이다. 따라서 변화 비트는 $[B_{\ell_i-1}\ne B_{e_i}]$이다.

{\bfseries\color{Deep}증명.} 부분식의 첫 인수는 그 부분식 안에서 지수가 $+1$이다. 나눗셈의 왼쪽 첫 인수와 오른쪽 첫 인수는 그 몫 안에서 지수가 각각 $+1,-1$이므로 전체식에서 $s_{\ell_i}=-s_{i+1}$이다. 이 몫 안의 모든 지수에 $s_{\ell_i}$를 곱하면 전체식에서의 지수가 된다. 따라서

\deqn{\gamma_i^{s_{\ell_i}}
 =\prod_{j=\ell_i}^{e_i}\lambda_j^{s_j}
 =B_{e_i}/B_{\ell_i-1}.}

$s_{\ell_i}^2=1$을 쓰면 된다. $\square$

\disub{ko:sec13.2}{13.2 정확한 배율 한 번과 변화 비트 여러 번}{13.2 정확한 배율 한 번과 변화 비트 여러 번}

{\bfseries\color{Deep}정리 13.2.} 부호를 알면 정확한 몫의 배율을 한 번 읽어 모든 좌우 구간을 복원할 수 있다. 변화 비트만 읽는 경우 $n\ge2$에서 길이별 최악 최소 횟수 $W_{\mathrm{quo}}(n)$은

\deqn{\lceil\log_2(n-1)\rceil\le W_{\mathrm{quo}}(n)
 \le 2\lceil\log_2 n\rceil}

을 만족한다. 두 색 실험을 처음부터 고정해도 이 상한 이내에 복원할 수 있다. 따라서 $W_{\mathrm{quo}}(n)=\Theta(\log n)$이다. 하한과 상한에서 대수(對數) 앞의 계수가 각각 1과 2여서 최적 상수를 정하는 문제는 남는다.

{\bfseries\color{Deep}증명.} 서로 다른 홀수 소수 $p_1,\ldots,p_{n-1}$을 고른다. $B_0=B_n=1$로 두고 안쪽 경계에는

\deqn{B_j=\frac{p_j}{2^{\lfloor\log_2p_j\rfloor}}\qquad(1\le j<n)}

을 준다. $1<B_j<2$이므로 각 입력 배율도 $1/2$과 2 사이에 있다. $\gamma_i^{-s_{i+1}}$를 기약분수로 쓰고 분자와 분모에서 2의 인수를 지운다. 두 경계에 같은 홀수 소수를 배정한 적이 없으므로 홀수 소수는 약분되지 않는다. 분자에 남은 소수가 $e_i$, 분모에 남은 소수가 $\ell_i-1$을 가리킨다. 분자에 남은 홀수 소수가 없으면 $e_i=n$이고, 분모에 없으면 $\ell_i-1=0$이다.

예를 들어 $(ab)/c$와 $a(b/c)$에서 제수는 언제나 $c$다. 두 식의 몫은 차례로 전체값과 $b/c$이므로 이 실험에서 각각 1배와 $1/B_1$배가 된다. 제수의 배율을 읽던 식의 $B_i$가 몫에서는 $B_{\ell_i-1}$로 바뀌어, $a$를 나누기 전에 곱했는지가 드러난다.

변화 비트의 하한에는 맨 끝 간격에만 나눗셈을 놓는다. 마지막 인수 하나만 음의 지수를 가지며, 그 앞 $n-1$개 인수 중 어디부터 곱하여 나눌지는 자유다. 한 번에 그 나눗셈의 비트 하나를 받으므로 $n-1$가지 시작에 대한 하한이 따른다. 상한은 부록 D.1에서 두 경계의 이진 기록을 구성해 증명한다. $\square$

{\bfseries\color{Deep}따름정리 13.3.} 인접한 곱셈 마디를 하나의 곱으로 합치면 좌우 구간 목록이 그 나무를 유일하게 정한다. 합쳐진 각 곱셈 마디 $v$의 자식 수가 $t_v$이면 원래의 이항 나무는 $\prod_v C_{t_v-1}$개다. 여기서 $C_r=\binom{2r}{r}/(r+1)$이다.

{\bfseries\color{Deep}증명.} 구간 전체를 쓰는 나눗셈이 있으면 그 간격이 뿌리이고 두 자식의 구간도 안다. 그런 나눗셈이 없으면 포함 관계에서 극대인 나눗셈 구간들과 그 밖의 낱잎을 원래 순서로 곱한다. 이들 사이에 나눗셈이 있었다면 극대 구간을 하나 빠뜨린 셈이다. 각 나눗셈의 양쪽에서 같은 절차를 반복한다. 남은 자유는 각 곱의 자식들을 순서대로 이항 결합하는 방법이며, 한 곱의 괄호 배치는 다른 곱의 배치에 영향을 주지 않는다. $\square$

\diheading{ko:sec14}{§14 전체값의 지수 부호를 모를 때}{제14절}{\textcolor{Teal}{14}\quad 전체값의 지수 부호를 모를 때}

\inpaper{ko:sec13}{§13}에서는 부호를 알았으므로 한 입력을 바꾼 뒤 그 효과를 다른 자리에서 상쇄할 수 있었다. 부호를 모르면 같은 변화가 어떤 후보에서는 곱으로, 다른 후보에서는 나누는 쪽으로 작용한다. 이때에도 모든 후보에서 전체값을 지키는 변화를 찾아야 한다.

\disub{ko:sec14.1}{14.1 모든 후보에서 허용되는 실험}{14.1 모든 후보에서 허용되는 실험}

이제 주어진 것은 입력 순서와 기호열뿐이다. 전체값과 각 몫의 초기 수치는 주어지지 않는다. 각 회에는 앞선 기록과 양립하는 {\bfseries\color{Deep}모든 식에서 동시에} 전체값을 보존하는 양의 배율만 쓸 수 있다. 응답은 \inpaper{ko:sec13}{§13}처럼 각 몫의 배율 또는 변화 비트다.

기호열 안에서 나눗셈 바로 뒤에 곱셈이 온다고 하자. 그 앞까지를 같은 부분식 $U$로 묶어 $(U/b)c$와 $U/(bc)$를 만들고 뒤는 똑같이 왼쪽부터 이어 간다. 두 전체값의 배율을 모두 1로 유지하려면 $\lambda_c^2=1$이다. 양수이므로 $\lambda_c=1$이고, 두 식에서 문제의 나눗셈은 같은 몫의 배율을 보낸다. $U$ 안과 뒤에 붙인 나눗셈의 몫도 각각 같은 배율을 보낸다. 첫 회의 응답이 같아 두 식이 함께 남으므로 다음 회에도 같은 제약이 걸린다. 몇 번을 반복해도 이 두 식은 갈리지 않는다.

{\bfseries\color{Deep}정리 14.1.} 부호를 모를 때 각 간격의 몫을 관측하여 모든 나눗셈의 좌우 목록을 항상 복원할 수 있는 필요충분조건은 모든 곱셈이 모든 나눗셈보다 앞에 있는 것이다. 나눗셈이 없으면 목록이 비어 있어 실험이 필요 없다. 복원 가능한 기호열에 나눗셈이 있으면 첫 나눗셈의 간격을 $h$라 하자. 그 뒤로 나눗셈만 이어지므로 나눗셈 수는 $d=n-h$이다. 앞선 응답에 맞춰 실험을 고를 때 최악 최소 횟수는 다음과 같다.

\begin{datatable}
\begin{longtable}{@{}>{\RaggedRight\arraybackslash}p{107.80pt}>{\RaggedRight\arraybackslash}p{57.00pt}>{\RaggedRight\arraybackslash}p{280.24pt}@{}}
\toprule
\rowcolor{Pale} {\sffamily\bfseries\color{Deep}관측} & {\sffamily\bfseries\color{Deep}조건} & {\sffamily\bfseries\color{Deep}최악 최소 횟수} \\
\midrule\endhead
몫의 정확한 배율 & $d=1$ & $h=1$이면 0회, $h>1$이면 1회 \\
\addlinespace[1.5pt]
몫의 정확한 배율 & $d\ge2$ & $d-1$회 \\
\addlinespace[1.5pt]
몫의 변화 비트 & $d\ge1$ & $\max\{\lceil\log_2 h\rceil,d-1\}$회 이상, $\lceil\log_2 h\rceil+d-1$회 이하 \\
\bottomrule
\end{longtable}
\end{datatable}

특히 순수 나눗셈에서는 $n\ge2$일 때 두 관측 모두 정확히 $n-2$회다.

\disub{ko:sec14.2}{14.2 피제수의 시작에서 다음 부호로}{14.2 피제수의 시작에서 다음 부호로}

{\bfseries\color{Deep}증명.} 곱셈이 어느 나눗셈보다 뒤에 있으면 나눗셈 바로 뒤에 곱셈이 오는 곳이 있다. 앞의 두 식으로 필요성을 얻었다. 이제 기호열이 조건을 만족한다고 하자. 처음 $h$개 인수는 어느 제수에도 들어가지 않고 $h+1$번째 인수는 첫 제수에만 들어가므로 처음 $h$개 부호는 $+1$이고 $s_{h+1}=-1$이다. $s_1,\ldots,s_r$를 알 때 $B_r=\cdots=B_n=1$로 두면 $r$ 뒤의 입력은 모두 그대로다. 앞부분의 배율은 이미 아는 부호만으로 계산하므로 모든 남은 후보에 허용되는 실험이다.

정확한 배율을 받으면 첫 회에 $B_1,\ldots,B_h$에 1과 2 사이의 서로 다른 수를 주고 이후는 1로 둔다. 간격 $h$와, 존재한다면 $h+1$의 몫은 오른쪽 경계의 누적 배율이 1이다. 따라서

\deqn{\max\{\gamma_j,\gamma_j^{-1}\}=B_{\ell_j-1}
 \qquad(j=h,\ h+1\text{ 중 나눗셈이 있는 간격})}

에서 해당 피제수의 시작을 읽는다. 우변이 1이면 피제수는 첫 자리에서 시작한다. $s_{j+1}=-s_{\ell_j}$이므로 다음 입력의 부호도 안다. 이후 간격 $j=h+2,\ldots,n-1$에서는 이미 $s_j$까지 안다. $B_1,\ldots,B_{j-1}$만 서로 다른 1과 2 사이의 수로 놓고 같은 방법으로 $\ell_j$를 읽는다. 이로써 $d\ge2$일 때 $d-1$회면 충분하다. $d=1$이면 시작 후보가 $h$개이므로 $h=1$일 때만 실험을 생략할 수 있다.

나눗셈이 끝까지 이어져 있으므로 오른쪽 경계는

\deqn{e_i=\min\bigl(\{j\in\Delta:j>i,\ \ell_j\le i\}\cup\{n\}\bigr)}

이다. 실제로 $i<j<e_i$이면 $j$의 나눗셈은 간격 $i$의 제수 안에 있어 $\ell_j>i$이다. $e_i<n$이면 간격 $e_i$의 나눗셈은 바로 앞에서 완성된 간격 $i$의 몫을 왼쪽 자식 안에 포함한다. 따라서 $\ell_{e_i}\le i$이다.

부록 D.2에서 변화 비트로 각 시작을 읽는 순서를, D.3에서 두 관측에 공통인 $d-1$ 하한과 변화 비트의 추가 하한을 증명한다. $\square$

{\bfseries\color{Deep}제수의 배율만 읽는 경우.} 같은 기호열에서 관측 대상을 제수로 바꾸고, 이제는 제수의 오른쪽 끝만 찾는다고 하자. $(a/b)/c$와 $a/(b/c)$를 모두 보존하려면 $\lambda_a=\lambda_b$, $\lambda_c=1$이다. 두 제수의 배율은 각각 $\lambda_b,1$로 같다. 두 번째 나눗셈의 몫은 앞 식에서는 전체값이고 뒤 식에서는 $b/c$다. $\lambda_b\ne1$을 택하면 몫의 변화 비트가 두 식을 가른다.

이 제약이 제수의 끝을 어디까지 감추는지는 첫 나눗셈의 위치로 정해진다. {\bfseries\color{Deep}첫 나눗셈이 간격 $r\le n-2$에 있으면, 각 제수의 배율을 정확히 읽어도 끝 목록을 항상 복원할 수 없다.}

실제로 $r+1\le e\le n$마다 첫 $r$개 입력의 곱을 $x_{r+1}$부터 $x_e$까지의 부분식으로 나눈다. 제수 안에서는 주어진 기호대로 왼쪽부터 계산하고, 나눗셈 뒤에 남은 입력도 앞의 몫에 왼쪽부터 이어 붙인다. $r+2\le e\le n$에서 첫 제수의 끝을 $e-1$에서 $e$로 늘리면 $x_e$만 첫 나눗셈의 오른쪽으로 옮겨 가므로 전체값에서 이 입력의 지수만 반대로 바뀐다. 두 후보의 보존식을 나누면 $\lambda_e^2=1$이다. 모든 후보를 함께 보존해야 하므로

\deqn{\lambda_{r+2}=\cdots=\lambda_n=1.}

위에서 구성한 후보들에서는 첫 제수가 모두 $\lambda_{r+1}$배가 된다. 뒤의 제수는 각각 한 입력으로 이루어져 모두 그대로다. 첫 회에 이 후보들이 모두 남으므로 다음 회에도 같은 제약이 따른다. 나눗셈이 없거나 첫 나눗셈이 마지막 간격에 있으면 끝 목록은 처음부터 정해져 있다.

한 줄로 쓴 $a\div b(t)$에서 괄호 안의 양 $t$를 두 배로 늘리고 $b$는 그대로 두어 보자. $a/(bt)$의 값을 유지하려면 $a$를 두 배로, $(a/b)t$의 값을 유지하려면 $a$를 절반으로 줄여야 한다. 두 계산이 함께 남아 있는 동안에는 이렇게 $t$를 바꾸는 실험 자체를 할 수 없다.

세 식의 실험에서 $A,B$를 가른 것도 몫이었다. 이제 측정 결과가 제수의 끝 목록까지만 주어졌다고 하자. $B$의 $b/(c/d)$처럼 한 나무에서만 나타나는 부분식을 비교에 쓴다면, 같은 끝 목록을 공유하는 두 식을 어디까지 한 후보로 다룰 수 있을까?

\diheading{ko:sec15}{§15 부분식 검사를 위한 기록}{제15절}{\textcolor{Teal}{15}\quad 부분식 검사를 위한 기록}

\disub{ko:sec15.1}{15.1 어떤 정보를 남겨야 하는가}{15.1 어떤 정보를 남겨야 하는가}

\inpaper{ko:sec14}{§14}에서는 허용된 배율로 입력을 바꾸고 몫의 변화를 읽었다. 이제 종이에 적힌 식 몇 줄만 주어진다고 하자. $8\div2(2+2)$에서 $2+2$를 $4+4$로 바꾸고 결합을 그대로 두면, 합까지 나누는 계산에서는 전체값이 $1$에서 $1/2$로 줄고 몫에 합을 곱하는 계산에서는 $16$에서 $32$로 늘어난다. 어느 변화가 일어났는지 알려 줄 측정값은 없다. 거꾸로 계산해도 $1\times8=8$과 $(16\div4)\times2=8$이 모두 성립한다. 둘째 역산에서 4로 먼저 나누는 까닭은 마지막에 4를 곱했다고 보았기 때문이다. 이처럼 각 계산의 마지막 단계를 거꾸로 밟으면 둘 다 처음의 8로 돌아온다.

여러 줄에서 같은 부분식을 대조하면 어떨까? 비교에 쓸 관계를 밝히고 각 줄에서 가능한 결합을 모두 펼쳐 보자. 통과한 배정이 하나 이상이고 모두 같은 답을 주면, 그 물음에는 더 실험하지 않고도 답할 수 있다.

{\bfseries\color{Deep}명제 15.1.} 서로 다른 식의 유한집합을 $S$라 하자. 식 $w$의 입력과 연산을 각각 한 번씩 쓰고, 적힌 순서와 기존 괄호를 지키는 이진나무의 집합을 $\mathcal T(w)$라 쓴다. 각 식에 나무 하나를 배정하거나 그 식의 읽기를 거부하는 규칙을 생각하자. 거부를 $\bot$으로 쓰면 다음 집합에서 모든 배정을 검사할 수 있다.

\deqn{\Omega=\prod_{w\in S}\bigl(\mathcal T(w)\cup\{\bot\}\bigr).}

검사 조건과 결론의 참거짓이 이 기록으로 정해질 때, 조건을 통과한 모든 배정에서 참인 결론은 그 조건을 만족하는 모든 규칙에 성립한다.

{\bfseries\color{Deep}증명.} 임의의 규칙이 각 식에서 고른 나무 또는 $\bot$을 해당 칸에 적으면 $\Omega$의 원소 하나를 얻는다. 조건을 통과하면서 결론을 깨는 규칙이 있다면 그 기록도 같은 조건을 통과하면서 결론을 깬다. $\square$

같은 식을 여러 번 쓸 때에는 한 칸을 함께 쓴다. 문맥에 따라 읽기가 달라지는 경우에는 문맥별로 칸을 나누고, 모든 식을 읽을 수 있다고 가정할 때는 각 인자에서 $\bot$을 뺀다. 한 규칙이 여러 답을 허용할 때 그 답 모두에 결론을 적용하려면, 각 답이 검사를 통과하는 전체 배정으로 이어지는지 따로 확인해야 한다.

모든 식에 한 결정표를 쓰면 $\Omega$에서 실현할 수 있는 배정의 범위가 좁아질 수 있다. 따라서 $\Omega$에서 반례를 찾았을 때는 같은 결정표로 그 배정을 실현할 수 있는지도 살펴야 한다. 한편 통과한 배정이 하나도 없어도 명제의 함의는 참이다. \inpaper{ko:sec16}{§16}에서는 조건을 함께 만족하는 읽기를 직접 제시해 통과하는 배정이 실제로 있음을 보인다.

\disub{ko:sec15.2}{15.2 같은 끝 목록에서 판정이 갈리는 경우}{15.2 같은 끝 목록에서 판정이 갈리는 경우}

곱셈과 나눗셈의 기호열을 고정하고 제수 끝 목록을 알면 각 잎이 들어간 제수의 수를 안다. 명제 1.1에 따라 같은 목록을 가진 나무들은 실수에서 정의역과 그 위의 값이 모두 같으므로 이 두 가지를 비교할 때는 한데 묶을 수 있다. 부분식을 비교할 때에도 이렇게 묶을 수 있을까?

\inpaper{ko:sec3}{§§3}, 10, 13에서 실험한 세 식에 짧은 줄 $b\div c\div d$를 덧붙여 보자. 이 짧은 줄은 $(b/c)/d$로 읽었다고 하자. 긴 식에서 $[2,4]$가 실제 부분식을 이룰 때에만 그 결합이 짧은 줄과 같은지 검사한다.

\begin{datatable}
\begin{longtable}{@{}>{\RaggedRight\arraybackslash}p{137.57pt}>{\RaggedRight\arraybackslash}p{92.80pt}>{\RaggedRight\arraybackslash}p{151.70pt}>{\RaggedRight\arraybackslash}p{55.76pt}@{}}
\toprule
\rowcolor{Pale} {\sffamily\bfseries\color{Deep}긴 식} & {\sffamily\bfseries\color{Deep}제수 끝 목록} & {\sffamily\bfseries\color{Deep}$[2,4]$에서 대조할 부분식} & {\sffamily\bfseries\color{Deep}판정} \\
\midrule\endhead
$A=((ab)/(c/d))/e$ & $(4,4,5)$ & 없음 & 통과 \\
\addlinespace[1.5pt]
$B=(a(b/(c/d)))/e$ & $(4,4,5)$ & $b/(c/d)$ & 탈락 \\
\addlinespace[1.5pt]
$C=(ab)/(c/(d/e))$ & $(5,5,5)$ & 없음 & 통과 \\
\bottomrule
\end{longtable}
\end{datatable}

$A$와 $B$의 세 제수는 각각 같다. 그런데 $A$에서는 $b$를 이미 $a$와 곱한 뒤에 나누므로 $[2,4]$가 한 부분식을 이루지 않는다. $B$에서는 바로 이 구간이 한 부분식을 이루며, 그 결합이 짧은 줄과 달라 탈락한다. $C$에서는 $d$가 $e$와 먼저 묶여 대조할 부분식이 없다.

{\bfseries\color{Deep}명제 15.2.} 짧은 식은 긴 식의 진부분구간 $[u,v]$를 내부의 기호와 괄호까지 그대로 옮긴 것이다. 두 식을 모두 읽을 수 있고, 각 식의 제수 끝 목록을 고정한 뒤 그 목록에 맞는 나무를 독립적으로 고른다고 하자. 긴 나무 $N$개 중 $[u,v]$가 한 부분식인 것이 $p$개이고, 짧은 나무는 $M$개라 하자. $p>0$일 때 구간 내부의 나눗셈들에 대해 끝 번호를 $u-1$씩 줄인 목록이 짧은 목록과 같으면 $\delta=1$, 다르면 $\delta=0$으로 놓는다. $p=0$일 때는 $\delta=0$으로 둔다. 위 검사를 통과하는 나무 쌍의 수는

\deqn{(N-p)M+\delta p}

이다.

{\bfseries\color{Deep}증명.} 긴 나무 중 해당 부분식이 없는 $N-p$개는 어느 짧은 나무와 짝지어도 된다. 나머지 $p$개에는 그 부분식과 똑같은 짧은 나무만 붙일 수 있다. 각 부분식의 나눗셈 끝은 고정된 긴 목록에서 읽히므로, 그 짧은 나무는 $\delta=1$이면 각각 하나씩 있고 $\delta=0$이면 하나도 없다. $\square$

이 수가 $0$ 또는 $NM$이면 두 목록만으로 판정할 수 있다. 그 사이에 있으면 같은 목록 쌍에서 통과와 탈락이 갈린다. \inpaper{ko:sec4}{§4}의 두 대표 나무로 $p=N$임을 알아도 이런 일이 생긴다. 예를 들어 첫 간격에서만 나누고 제수 끝을 4로 고정한 다섯 입력의 두 나무

\deqn{\bigl(a/[(bc)d]\bigr)\times e,\qquad
\bigl(a/[b(cd)]\bigr)\times e}

에서는 앞 네 입력이 반드시 한 부분식을 이룬다. 짧은 식의 제수 끝도 4로 두면 $N=p=M=2$이고 $\delta=1$이어서 네 쌍 중 둘만 통과한다. 가령 짧은 식을 $a/[(bc)d]$로 읽으면 첫째만 일치하므로 구간 안에서 곱을 묶은 순서도 기록해야 한다.

2–7인수의 모든 곱셈·나눗셈 기호열에서 잎을 둘 이상 포함하는 진부분구간을 택하고, 긴 식과 짧은 식의 끝 목록을 하나씩 고른 경우를 한 건으로 세었다. 나무 쌍을 직접 대조한 193,526건 중 모두 통과한 것이 133,478건, 모두 탈락한 것이 32,216건, 판정이 갈린 것이 27,832건이었다. 세 경우 모두 명제 15.2의 계산과 일치했다. 다음 여섯 식에서는 어느 행에서 부분식을 검사할지가 수치 비교로 먼저 결정된다.

\diheading{ko:sec16}{§16 여섯 식에서 남는 제수}{제16절}{\textcolor{Teal}{16}\quad 여섯 식에서 남는 제수}

\disub{ko:sec16.1}{16.1 같은 절반을 두 번 적는 조건}{16.1 같은 절반을 두 번 적는 조건}

\inpaper{ko:sec9}{§9}에서는 병치 $J$와 명시적 곱셈 $X$가 나올 때마다 한 결정표를 적용했다. 이번에는 여섯 식의 결합을 각각 독립적으로 고른다. 그러면 한 줄에서 확인한 결합을 다른 줄에 옮길 때 어떤 관계가 필요한지 드러난다.

$8\div2$의 몫은 4다. 4의 두 배는 처음의 8이고 절반은 2다. 이 절반을 $4\cdot(1/2)$와 $4\cdot(2/4)$로 달리 적어 보자. 아래 두 줄에서 병치 $J$와 명시한 곱셈 $X$ 중 어느 표지를 쓰면 같은 값이 나올까?

비교할 두 줄을 $A_\sigma,B_\sigma$라 하고, 뒤의 줄에서 마지막 $\times2$를 가리면 남는 식을 $T_\sigma$라 하자. 괄호 안의 합은 한 입력으로 센다. 먼저 두 줄에서 가능한 값을 모두 비교한 뒤, 그 결과로 $T_\sigma$의 제수가 어디에서 끝나는지 살펴본다.

\begin{datatable}
\begin{longtable}{@{}>{\RaggedRight\arraybackslash}p{58.66pt}>{\RaggedRight\arraybackslash}p{119.01pt}>{\RaggedRight\arraybackslash}p{141.16pt}>{\RaggedRight\arraybackslash}p{119.01pt}@{}}
\toprule
\rowcolor{Pale} {\sffamily\bfseries\color{Deep}표지} & {\sffamily\bfseries\color{Deep}$A_\sigma$} & {\sffamily\bfseries\color{Deep}$B_\sigma$} & {\sffamily\bfseries\color{Deep}$T_\sigma$} \\
\midrule\endhead
$J$ & $8\div2(1+1)$ & $8\div2(2+2)\times2$ & $8\div2(2+2)$ \\
\addlinespace[1.5pt]
$X$ & $8\div2\times(1+1)$ & $8\div2\times(2+2)\times2$ & $8\div2\times(2+2)$ \\
\bottomrule
\end{longtable}
\end{datatable}

비교에 $2/4$를 쓰더라도 $B_\sigma$의 마지막 2가 제수 밖에 놓인다고 미리 정하지 않는다. 그 2까지 제수에 넣는 나무도 모두 센다. 다음 세 조건에서 식 이름은 문맥에 따라 적힌 줄 또는 그 줄을 읽어 얻은 값을 가리킨다.

\begin{itemize}
\item {\bfseries\color{Deep}I}는 명시한 곱으로 처음의 8을 되찾는 조건이다. 곧 $A_X=8$이다.
\item {\bfseries\color{Deep}H}는 같은 표지 $\sigma$를 쓴 한 행 이상에서 $A_\sigma$와 $B_\sigma$가 모두 읽히고 같은 수를 내는 조건이다. 둘 중 하나를 거부한 행은 이 일치를 보여 줄 수 없다. $T_\sigma$를 따로 읽을 수 있는지는 다음 단계에서 살핀다.
\item {\bfseries\color{Deep}E}는 H를 만족하는 행 가운데 적어도 한 행에서 다음을 요구한다. $B_\sigma$의 앞 세 입력이 한 부분식이면, 따로 쓴 $T_\sigma$도 읽을 수 있고 그 결합이 해당 부분식과 같다.\end{itemize}

양수 $a,b,t,u,k$에 대해 $K=a/b$로 두면 $K\cdot\frac{u}{t}=K\cdot\frac{ku}{kt}$이다. 이를 등분으로 설명할 수도 있다. $b,t,u,k$가 양의 정수이고 $u\le t$일 때, 한 조의 몫 $K$를 $t$등분해 $u$조각을 취하자. 각 조각을 다시 $k$등분하면 취한 조각 수와 전체 조각 수가 모두 $k$배가 되어 취한 양은 그대로다. 이 등식의 예가 $1/2=2/4$다. H는 그 관계를 두 줄에서 같은 표지로 나타낼 수 있는지 묻는다.

\disub{ko:sec16.2}{16.2 공통값이 정한 부분식을 떼어 읽기}{16.2 공통값이 정한 부분식을 떼어 읽기}

{\bfseries\color{Deep}명제 16.1.} I, H, E를 만족하는 모든 배정에서 H를 만족하는 행은 $J$뿐이다. $T_J$의 제수는 $2(2+2)$이고 값은 1이다. 거부를 허용해도 성립한다.

{\bfseries\color{Deep}증명.} 나눗셈이 첫 간격에 하나뿐이므로 제수는 둘째 입력에서 시작하는 연속곱이다. \inpaper{ko:sec1}{§1}의 $\Pi=QD^2$로 각 제수에 대응하는 전체값을 구한다.

\begin{datatable}
\begin{longtable}{@{}>{\RaggedRight\arraybackslash}p{55.30pt}>{\RaggedLeft\arraybackslash}p{98.30pt}>{\RaggedRight\arraybackslash}p{110.88pt}>{\RaggedRight\arraybackslash}p{173.36pt}@{}}
\toprule
\rowcolor{Pale} {\sffamily\bfseries\color{Deep}식} & {\sffamily\bfseries\color{Deep}입력의 곱 $\Pi$} & {\sffamily\bfseries\color{Deep}가능한 제수 $D$} & {\sffamily\bfseries\color{Deep}같은 순서로 적은 전체값 $Q$} \\
\midrule\endhead
$A_\sigma$ & 32 & $2,4$ & $8,2$ \\
\addlinespace[1.5pt]
$B_\sigma$ & 128 & $2,8,16$ & $32,2,1/2$ \\
\bottomrule
\end{longtable}
\end{datatable}

입력의 곱이 네 배가 되었으므로 값이 같으려면 제수가 두 배가 되어야 한다. 가능한 짝은 $4\to8$뿐이고 공통값은 2다. I에 따라 $A_X=8$이므로 H를 만족하는 행은 $J$다. $B_J$에서 제수 8은 둘째와 셋째 입력을 묶고 마지막 2를 밖에 남길 때만 얻어진다. 이때 나무는 하나다.

\deqn{B_J=\bigl(8\div[2(2+2)]\bigr)\times2=2.}

둘째 간격의 오른쪽 자식은 셋째 입력에서 시작해 이 제수 안에서 끝나므로 \inpaper{ko:sec4}{§4}의 두 대표 나무에서 모두 $f_1=f_2=3$이다. 따라서 마지막 2를 곱하기 전에 앞 세 입력이 이미 한 부분식을 이룬다. 이 부분식에 E를 적용하면 따로 쓴 식에서도 $T_J=8/[2(2+2)]=1$이다. $\square$

실제로 병치를 먼저 묶고 나눗셈과 명시한 곱셈을 왼쪽부터 계산하면 $X$로 8을 되찾고, $J$로 절반인 2를 두 번 얻는다. 마지막 곱을 떼어 내도 앞부분의 결합이 같아 세 조건을 모두 만족한다. 이번에는 두 표지를 나눗셈과 함께 왼쪽부터 계산해 보자. 이때도 8을 되찾아 I를 만족하지만 어느 행에서나 $A_\sigma=8$, $B_\sigma=32$가 된다. 두 행 중 어느 것도 H의 비교를 맡지 못한다.

두 읽기가 $8\div2\,\sigma\,(t)\times u$에서 보존하는 양을 비교하자. 첫 읽기는 $J$로 $4u/t$, $X$로 $4tu$를 나타내고, 둘째 읽기는 어느 표지로도 $4tu$를 나타낸다.

\begin{datatable}
\begin{longtable}{@{}>{\RaggedRight\arraybackslash}p{89.67pt}>{\RaggedRight\arraybackslash}p{121.98pt}>{\RaggedRight\arraybackslash}p{108.90pt}>{\RaggedRight\arraybackslash}p{117.29pt}@{}}
\toprule
\rowcolor{Pale} {\sffamily\bfseries\color{Deep}유지한 수} & {\sffamily\bfseries\color{Deep}$(t,u)$의 변화} & {\sffamily\bfseries\color{Deep}취한 양 $4u/t$} & {\sffamily\bfseries\color{Deep}곱의 네 배 $4tu$} \\
\midrule\endhead
$u/t$ & $(2,1)\to(4,2)$ & $2\to2$ & $8\to32$ \\
\addlinespace[1.5pt]
$tu$ & $(2,2)\to(4,1)$ & $4\to1$ & $16\to16$ \\
\bottomrule
\end{longtable}
\end{datatable}

둘째 줄처럼 곱 $tu$를 고정하면 두 읽기 모두 $X$로 16을 유지한다. 같은 줄을 등분으로 보면 둘 중 둘을 취하다가 넷 중 하나만 취하므로 취한 양은 4분의 1로 줄어든다. 첫째 줄에서 비 $u/t$를 유지할 때 두 읽기가 갈린다. 병치를 먼저 묶으면 $J$로 2를 유지하고, 일률적으로 왼쪽부터 읽으면 어느 표지에서도 그 값을 유지하지 못한다. 이 배열에서 두 읽기가 나타내는 함수의 집합은 각각 $\{4u/t,4tu\}$와 $\{4tu\}$이다. 괄호를 더해 $8\div(2\times4)\times2$로 쓰면 둘째 읽기로도 넷 중 둘을 나타낼 수 있다. 이때는 괄호가 제수의 끝을 알려 준다.

\inpaper{ko:sec9}{§9}의 결정표 하나를 계속 쓰는 경우에는 명제 9.4에 따라 H만으로 $DJ=R$, $JX=L$, $DX=L$이 정해져 I와 이 사례의 E도 따라온다. 마지막 곱까지 병치로 바꾸면 첫 $DJ$에서는 기다리고 다음 $DJ$에서는 나눗셈을 마쳐야 가운데에서 닫히므로 같은 표로는 이 결합을 나타낼 수 없다.

\disub{ko:sec16.3}{16.3 결론이 어느 조건에서 정해지는가}{16.3 결론이 어느 조건에서 정해지는가}

$A_\sigma,B_\sigma,T_\sigma$의 나무 수는 각각 $2,5,2$이고 끝 목록 수는 $2,3,2$다. $B_\sigma$의 다섯 나무는 끝이 $2,3,4$인 것끼리 묶으면 각각 $2,1,2$개다. I와 H는 값으로 검사할 수 있다. 그 뒤 E가 적용되는 $B_J$에는 나무가 하나뿐이므로 \inpaper{ko:sec15}{§15}의 판정이 갈리는 경우가 생기지 않는다. 이 순서로 검사하면 나무 배정 400개를 끝 목록 배정 144개로 줄여도 각 단계의 통과 여부가 보존된다. 이때 끝 목록 배정은 하나씩만 센다.

\begin{datatable}
\begin{longtable}{@{}>{\RaggedRight\arraybackslash}p{106.59pt}>{\RaggedLeft\arraybackslash}p{57.45pt}>{\RaggedLeft\arraybackslash}p{47.15pt}>{\RaggedLeft\arraybackslash}p{47.24pt}>{\RaggedLeft\arraybackslash}p{62.71pt}>{\RaggedLeft\arraybackslash}p{102.31pt}@{}}
\toprule
\rowcolor{Pale} {\sffamily\bfseries\color{Deep}배정의 단위} & {\sffamily\bfseries\color{Deep}전체} & {\sffamily\bfseries\color{Deep}I} & {\sffamily\bfseries\color{Deep}I·H} & {\sffamily\bfseries\color{Deep}I·H·E} & {\sffamily\bfseries\color{Deep}두 끝 표현까지} \\
\midrule\endhead
나무 & 400 & 200 & 20 & 10 & 5 \\
\addlinespace[1.5pt]
끝 목록 & 144 & 72 & 12 & 6 & 3 \\
\addlinespace[1.5pt]
나무와 거부 & 2,916 & 972 & 54 & 18 & 6 \\
\addlinespace[1.5pt]
끝 목록과 거부 & 1,296 & 432 & 36 & 12 & 4 \\
\bottomrule
\end{longtable}
\end{datatable}

표의 각 행에서 표지 하나당 $A_\sigma,B_\sigma,T_\sigma$의 초기 선택 수를 차례로 $r,s,r$라 하면 전체는 $(r^2s)^2$개다. I가 $A_X$를, H가 $A_J,B_J$를 정한다. 따라서 이 두 단계를 거친 수는 각각 $r^3s^2$, $r^2s$다. E가 $T_J$를 정하면 $B_X,T_X$의 $sr$개 선택만 남는다. 거부를 허용하면 각 식에 선택 하나를 더하므로 나무에서는 $(r,s)=(3,6)$, 끝 목록에서는 $(3,4)$가 된다.

거부 없는 나무 배정에서 I와 H까지 통과한 20개는 $T_J=1$과 $T_J=16$이 열 개씩이다. 이 두 값에 2를 다시 곱하면 각각 2와 32이므로, 여기서는 $(T_J)\times2=B_J$를 확인하는 것과 E를 적용하는 것이 동치다. E를 더하면 $T_J=1$인 열 개가 남는다.

이 열 개에서 {\bfseries\color{Deep}$T_X=1$과 $T_X=16$은 여전히 다섯 개씩이다.} 합을 그 자리에서 계산한 $8\div2(4)$에 $\times$를 적어 $8\div2\times(4)$로 옮기면 표지도 $J$에서 $X$로 바뀐다. 표의 마지막 열에서는 기존 괄호를 유지한 채 $T_X,T_J$로 두 제수 끝을 모두 나타내도록 요구했다. 이제 $T_X$가 둘째 입력에서 제수를 닫아야 하므로

\deqn{(T_X,T_J)=(16,1)}

이고 $B_X$의 선택 $s$개가 남는다. 두 끝을 모두 나타내라는 조건만으로는 거꾸로 놓은 쌍도 허용된다.

이제 거부를 허용하자. E는 $B_J$ 안에서 읽은 부분식을 따로 썼을 때에도 읽을 수 있어야 하고, 두 결합이 같아야 한다고 요구한다. 첫 요구를 덜어 보자. $T_\sigma$를 읽었을 때만 결합을 대조하면, $T_J$를 거부한 배정도 통과한다. 예를 들어 $A_X=8$, $A_J=B_J=2$로 두고 $T_J=\bot$으로 두면 된다. 이 약한 E에서는 $T_J=1$과 $T_J=\bot$이 18개씩 남는다. 부록 E에서는 이 차이와 함께, E를 쓰지 않고 $T_J$가 직접 들어가는 두 번째 배분을 비교한 결과를 구한다.

여기서는 값이 일치하는 제수의 짝이 한 가지였다. 비교할 식이 한 자리만 더 길어져도 같은 값이 서로 다른 위치에서 나올 수 있다.

\diheading{ko:sec17}{§17 같은 값이 서로 다른 끝에서 나올 때}{제17절}{\textcolor{Teal}{17}\quad 같은 값이 서로 다른 끝에서 나올 때}

\disub{ko:sec17.1}{17.1 24를 얻은 두 나눗셈}{17.1 24를 얻은 두 나눗셈}

왼쪽 식의 마지막 입력 3을 두 배로 바꾸고 그 뒤에 $\times2$를 붙이자. 결합을 다시 고르면 다음처럼 양쪽에서 24를 얻는다.

\deqn{(8/2)\times2\times3=24,\qquad
[8/(2\times2)]\times6\times2=24.}

왼쪽의 제수는 2이고 오른쪽의 제수는 4다. 짧은 식의 끝은 둘째 자리, 긴 식의 끝은 셋째 자리다. 이번에는 양쪽 모두 넷째 자리까지 나누면 $8/(2\times2\times3)$과 $[8/(2\times2\times6)]\times2$가 되어 값이 $2/3$로 일치한다. \inpaper{ko:sec16}{§16}에서 같은 값을 내는 두 제수의 자리가 하나씩만 남았던 이유를 먼저 짧은 식에서 확인하자.

{\bfseries\color{Deep}명제 17.1.} $a,b>0$, $t,k>1$인 실수를 택하고 괄호 안의 양을 한 입력으로 센다. $t,k$가 정수이면 한 조의 몫을 $t$등분해 하나를 취하는 경우와 $kt$등분해 $k$개를 취하는 경우에 해당한다. 다음 두 식에서 결합을 독립적으로 고른다.

\deqn{S=a\div b\,\sigma\,(t),\qquad
U=a\div b\,\sigma\,(kt)\times k.}

두 값이 같을 필요충분조건은 제수가 각각 $bt,bkt$인 것이다. 이때 공통값은 $a/(bt)$다.

{\bfseries\color{Deep}증명.} 입력의 곱이 $k^2$배이므로 정리 1.2에 따라 $Q_U/Q_S=k^2(D_S/D_U)^2$이고, 양수에서 $Q_U=Q_S$와 $D_U=kD_S$는 동치다. $kD_S$의 후보는 $kb,bkt$이고 $D_U$의 후보는 $b,bkt,bk^2t$다. $b<kb<bkt<bk^2t$이므로 겹치는 수는 $bkt$뿐이다. 이 짝은 실제로 $a/(bt)=ak/(bkt)$를 준다. $\square$

$t=b>1$로 두고 \inpaper{ko:sec16}{§16}의 $A_\sigma,B_\sigma,T_\sigma$에 각각 $(a,b,b)$, $(a,b,bk,k)$, $(a,b,bk)$를 넣자. I를 $A_X=a$로 바꾸면 공통값 $a/b^2$과 다르므로 H를 만족하는 표지는 다시 $J$뿐이다. $B_J$에서 그 값을 주는 유일한 결합은 $(a/(b\cdot bk))k$이고, E로 앞부분을 옮기면 $T_J=a/(b^2k)$가 된다.

\disub{ko:sec17.2}{17.2 배율을 고를 수 있을 때와 주어진 배율을 쓸 때}{17.2 배율을 고를 수 있을 때와 주어진 배율을 쓸 때}

$m\ge3$이고 $x_1,\ldots,x_m$이 양수일 때 다음 두 줄을 비교한다. 긴 줄의 $kx_m$은 한 입력이고 두 줄의 결합은 독립이다.

\deqn{\begin{aligned}
S&=x_1\div x_2\times\cdots\times x_m,\\
U_k&=x_1\div x_2\times\cdots\times (kx_m)\times k.
\end{aligned}}

이 절에서는 나눗셈이 하나이므로 아래첨자 $i$로 제수의 끝을 나타내어 $D_i=x_2\cdots x_i$라 놓자. $S$의 가능한 제수는 $D_2,\ldots,D_m$이고 $U_k$의 가능한 제수는 $D_2,\ldots,D_{m-1},kD_m,k^2D_m$이다. 두 줄에서 모두 $m$까지 나누면 언제나 값이 같다. 각 끝은 해당 자리까지 제수로 묶고 뒤의 입력을 차례로 곱하여 실현한다.

{\bfseries\color{Deep}정리 17.2.} 값이 같은 모든 결합 쌍에서 두 제수의 끝이 모두 $m$이 되도록 하는 $k>1$이 존재할 필요충분조건은

\deqn{D_m\notin\{D_2,\ldots,D_{m-1}\}}

이다.

{\bfseries\color{Deep}증명.} 어떤 $i<m$에서 $D_i=D_m$이면 임의의 $k$에서 끝 쌍 $(i,m)$도 $kD_i=kD_m$을 만족한다. 거꾸로 중복이 없다고 하자. $D_2,\ldots,D_m$의 최솟값과 최댓값을 $L,R$라 놓고 $k>R/L$을 택한다. $U_k$의 앞쪽 후보들은 모두 $kL$보다 작고, 마지막 후보 $k^2D_m$은 $kR$보다 크다. 따라서 $kD_i$와 같을 수 있는 긴 쪽 제수는 $kD_m$뿐이고 가정에 의해 $i=m$이다. $\square$

이 조건은 $2\le i<m$에 대해 끝에서 거슬러 곱한 $x_{i+1}\cdots x_m$ 중 1이 없다는 뜻이다. 예컨대 $m\ge4$에서 마지막 두 입력이 $2,1/2$이면 각각은 1과 달라도 곱은 1이다. 이 경우 두 입력을 모두 제수에 넣었는지를 수치만으로 구별할 수 없다.

중복이 없을 때에도 주어진 배율 $k$가 통하는지는 따로 살펴야 한다. 긴 쪽의 끝이 $j<m$이면 $D_j=kD_i$, 끝이 $m+1$이면 $k^2D_m=kD_i$여야 한다. 따라서 피해야 할 배율은 다음 두 집합의 합집합에서 1보다 큰 원소들이다.

\deqn{\left\{\frac{D_j}{D_i}\,\middle|\,2\le i\le m,\ 2\le j<m\right\}
\cup
\left\{\frac{D_i}{D_m}\,\middle|\,2\le i<m\right\}.}

{\bfseries\color{Deep}따름정리 17.3.} $x_3,\ldots,x_m>1$이고 $k>1$이 주어졌다고 하자. $(m,m)$ 이외에 값이 일치하는 끝 쌍은 정확히

\deqn{2\le i<j\le m-1,\qquad x_{i+1}\cdots x_j=k}

인 $(i,j)$들이다.

{\bfseries\color{Deep}증명.} $D_i$가 엄격히 증가하므로 $k^2D_m$은 모든 $kD_i$보다 크고 $kD_m$은 $i=m$에서만 맞는다. 앞쪽 후보 $D_j$가 $kD_i$와 같으려면 $j>i$이어야 하며 양변을 $D_i$로 나누면 위 조건을 얻는다. 역으로 조건을 만족하는 두 끝을 택하면 값이 같다. $\square$

$m=3$에서는 이런 쌍이 없다. $m=4$인 첫 예에서는 $k=x_3=2$가 $(2,3)$을 남겨 24를 얻었다. 같은 입력에서 배율을 $k=3$으로 바꾸면 $(4,4)$만 남는다.

\disub{ko:sec17.3}{17.3 같은 배율을 다른 자리에 적용하면}{17.3 같은 배율을 다른 자리에 적용하면}

이번에는 명제 17.1의 $S$와 $V=a\div(kb)\,\sigma\,(kt)$를 비교한다. 두 입력을 함께 늘려 $t/b$를 유지했다. 입력의 곱은 앞과 똑같이 $k^2$배가 된다. 그러나 $V$의 제수 후보 $kb,k^2bt$ 중 $kD_S$와 같은 수는 $kb$뿐이다. 따라서 두 값이 일치하는 제수의 짝은 $(b,kb)$이고 공통값은 $at/b$다.

\inpaper{ko:sec16}{§16}의 $T_\sigma$에 대해 $V_\sigma=8\div4\,\sigma\,(4+4)$를 놓자. 적어도 한 표지에서 $T_\sigma=V_\sigma$를 요구하면 두 제수는 $2\to4$, 두 값은 모두 16이다. 병치를 먼저 묶는 읽기도, 두 표지를 모두 왼쪽부터 계산하는 읽기도 이 비교를 통과한다. 명제 16.1의 조건을 함께 지키면 $T_J=1$이므로 이 비교를 맡는 표지는 $X$로 정해진다. 부록 E에서는 입력의 수치를 고정하고 병치한 구간의 끝을 옮길 때 같은 계산이 어떻게 쓰이는지 살펴본다.

제수의 끝을 구별하고도 \inpaper{ko:sec15}{§15}의 부분식 검사에는 한 가지 물음이 남는다. $((ab)c)/d$와 $(a(bc))/d$를 따로 적힌 $ab$와 대조하면 첫째에서만 그 부분식이 나타난다. 하지만 두 식에 어떤 양수를 넣어도 제수와 몫, 전체값은 각각 같다. 이 차이를 계산 결과에서도 읽으려면 어디에서부터 두 계산을 달리해야 할까?

\diheading{ko:sec18}{§18 연산마다 1을 더한 순서 있는 식}{제18절}{\textcolor{Teal}{18}\quad 연산마다 1을 더한 순서 있는 식}

\disub{ko:sec18.1}{18.1 곱의 결합을 남기는 계산}{18.1 곱의 결합을 남기는 계산}

\inpaper{ko:sec17}{§17} 끝의 두 식 $((ab)c)/d$와 $(a(bc))/d$에서 마지막 나눗셈의 피제수는 모두 $abc$다. 어느 양수 입력을 넣어도 그 몫은 같으므로, 몫을 관측하는 실험에서 먼저 계산한 곱이 $ab$였는지 $bc$였는지 드러나지 않는다. 첫 곱에 1을 더하고 나머지 인수를 곱하면 한쪽에는 $abc+c$, 다른 쪽에는 $abc+a$가 남는다.

이 효과를 이용하려면 결합을 그대로 둔 채 계산 규칙을 바꿀 수 있어야 한다. \inpaper{ko:sec18}{§§18}–20에서는 서로 다른 변수 $n$개를 한 번씩 쓰는 이진나무를 고정하고, {\bfseries\color{Deep}마지막 연산까지 모든 곱셈과 나눗셈}을 각각 다음 연산으로 바꾼다.

\deqn{M(u,v)=1+uv,\qquad D(u,v)=1+u/v.}

각 변수에 양의 정수를 독립적으로 넣고, 입력 한 벌마다 최종값 한 개를 정확한 유리수로 읽는다. 기준값을 쓸 때에는 그 측정도 한 번으로 센다. 전체값을 고정할 조건은 없으며 내부의 변화는 따로 읽지 않는다. 각 변수를 한 번씩 쓰는 산술식의 함수 학습 [\inpaper{ko:ref1}{1}]과 관련하여, 여기서는 연산의 종류와 결합을 모두 모를 때 어느 입력들의 함수값으로 이 나무를 결정할 수 있는지 묻는다.

앞의 두 식을 새 규칙으로 계산하면 차례로

\deqn{1+\frac{1+c+abc}{d},\qquad
1+\frac{1+a+abc}{d}}

가 된다. 차이가 $(c-a)/d$이므로 $(1,1,2,2)$를 넣으면 보통 계산에서 모두 1이던 값이 $7/2$와 3으로 갈리지만, $a=c$이면 여전히 같다. 어느 나무가 주어져도 통하는 입력들을 미리 고를 수 있을까?

\disub{ko:sec18.2}{18.2 첫 잎에서 시작해 오른쪽 자식의 끝까지}{18.2 첫 잎에서 시작해 오른쪽 자식의 끝까지}

왼쪽부터 잎의 순서가 $x_1,\ldots,x_n$임을 안다고 하자. 모두 1인 입력을 기준행, $x_i$만 2로 바꾼 입력을 $i$행이라 한다.

{\bfseries\color{Deep}정리 18.1.} 기준행과 $1$행부터 $n$행까지의 최종값 $n+1$개로 순서 있는 나무와 모든 연산을 복원할 수 있다.

{\bfseries\color{Deep}증명.} 부분식 $S$의 기준값을 $t_S$, $i$행의 값을 $t_{S,i}$라 쓰고, $S$에 속한 자리들의 상대 변화를 순서대로 모은 벡터를 $z(S)$라 하자. 그 성분은

\deqn{z_i(S)=\frac{t_{S,i}}{t_S}-1}

이다. 잎에서는 $z=(1)$이다. 내부에서 $S=1+LR^\sigma$로 쓰되 $M$이면 $\sigma=1$, $D$이면 $\sigma=-1$로 둔다. 왼쪽을 바꾸면 $R$이 그대로이고 오른쪽을 바꾸면 $L$이 그대로이므로

\deqn{\begin{aligned}
z(S)&=b_S\bigl(z(L),h_\sigma(z(R))\bigr),&
b_S&=\frac{t_S-1}{t_S},\\
h_+(u)&=u,&h_-(u)&=-\frac{u}{1+u}.
\end{aligned}}

괄호 안의 두 벡터는 순서대로 이어 붙이며 $h_\sigma$는 각 성분에 적용한다. 나눗셈의 오른쪽에서 $R$의 값이 $1+u$배가 되면 몫은 $1/(1+u)$배가 되므로 상대 변화가 $h_-(u)$로 바뀐다. 모든 성분이 $-1$보다 커서 이 변환을 두 번 적용하면 원래 값으로 돌아온다. 한편 내부에서는 $0<b_S<1$이고 첫 잎은 줄곧 왼쪽 자식에 있으므로 $z(S)$의 첫 성분은 항상 양수다.

오른쪽 자식의 첫 잎을 알아도 그 뒤의 잎이 어디까지 같은 자식에 속하는지는 아직 모른다. 그래서 $z(S)$를 읽기 시작할 위치만 미리 알고 성분을 차례로 읽어 $S$와 마지막 자리를 함께 찾는 절차를 보인다. 첫 잎 $x_i$에서 시작해 지금까지 만든 부분식을 $A$라 쓰자. 처음에는 $A=x_i$이고, $A$가 $S$에서 첫 잎으로 내려가는 경로 위에 있는 동안

\deqn{\rho=\frac{z_i(S)}{z_i(A)}}

는 $A$의 부모에서 $S$까지 남은 모든 $b$의 곱이다. 분모는 이미 만든 $A$에서 두 입력을 계산하여 얻는다. 남은 인수가 하나라도 있으면 곱이 1보다 작으므로 $\rho=1$일 때 정확히 $A=S$가 되어 읽기를 멈춘다.

$\rho<1$이면 $A$는 바로 위 부모의 왼쪽 자식이다. 오른쪽 자식을 $B$, 그 첫 자리를 $j$라 하면 $j$는 $A$의 끝 바로 다음이다. $B$에 속한 자리 $k$에서는

\deqn{\frac{z_k(S)}{\rho}=h_\sigma\bigl(z_k(B)\bigr)}

가 성립한다. 여기서 $k$를 $B$의 첫 자리 $j$로 잡자. $z_j(B)>0$이므로 왼쪽 변이 양수이면 부모가 $M$, 음수이면 $D$다. 이제 오른쪽 자식의 복원 절차가 $k$번째 성분을 요구할 때마다 $h_\sigma(z_k(S)/\rho)$를 건네면 된다.

$B$에는 $S$보다 적은 수의 잎이 있다. 따라서 잎 수에 대한 귀납으로 이 절차는 $B$의 끝에서 정확히 멈춘다. 그 뒤의 자리에는 변환을 적용할 필요가 없다. 이렇게 얻은 $A,B$를 방금 찾은 연산으로 합쳐 새 $A$로 삼는다. 한 번 합칠 때마다 원래 경로에서 한 층씩 올라가므로 마지막에는 $S$에서 멈춘다. 전체 나무의 $z$는 관측한 $n+1$개 값으로 주어지므로 복원이 끝난다. $\square$

{\bfseries\color{Deep}네 잎의 예.} 기준행과 네 자리의 출력이 $(5,7,4,7,7)$이면 $z=(2/5,-1/5,2/5,2/5)$이다. 첫 잎 $a$에서 $\rho=2/5$이므로 다음 성분을 이 수로 나누면 $-1/2$가 나온다. 부호가 음이어서 연산은 $D$이고, $h_-(-1/2)=1$이어서 오른쪽 자식은 잎 $b$ 하나로 끝난다. $A=D(a,b)$로 합치면 $z_a(A)=1/2$이므로 이제 $\rho=4/5$이다. 남은 두 성분을 이 수로 나누면 $(1/2,1/2)$가 나온다. 첫 부호가 양이어서 $A$에 잇는 연산은 $M$이고, 두 성분에서 복원한 오른쪽 자식은 $M(c,d)$이므로 전체 식은 $M(D(a,b),M(c,d))$가 된다. 원래의 연산 기호로 쓰면 $(a/b)(cd)$이다.

이 절차에 기준행과 한 자리 행의 최종값만 주어 $1$–$8$인수의 나무 $64{,}979$개를 모두 복원했다. 여기서 기준행은 상대 변화를 계산할 때, 첫 자리의 행은 어디서 멈출지 결정할 때 쓰였다. 이 두 행을 빼고도 나머지 출력만으로 나무를 구별할 수 있을까?

\disub{ko:sec18.3}{18.3 기준행과 첫 자리의 행을 빼면}{18.3 기준행과 첫 자리의 행을 빼면}

{\bfseries\color{Deep}명제 18.2.} 잎의 순서는 알고 연산은 모른다고 하자. 각 입력을 기준행 또는 한 자리만 2이고 나머지는 1인 행에서 고르면, 앞선 응답을 보고 다음 행을 정하더라도 최악의 경우 적어도 $n-1$회가 필요하다.

{\bfseries\color{Deep}증명.} $A_1=x_1$, $A_j=M(A_{j-1},x_j)$로 둔다. 각 $j\ge2$에 대해 $A_n$에서 $x_j$를 붙인 연산 하나만 $D$로 바꾼 후보를 생각하자. $x_j=1$인 동안 $M(u,1)=D(u,1)$이므로 이 후보와 $A_n$의 최종값은 같다. 실제 식이 $A_n$일 때 거친 경로에서 $j$행을 빼면 그 후보도 끝까지 같은 응답을 낸다. 따라서 $2$행부터 $n$행까지가 모두 필요하다. $\square$

{\bfseries\color{Deep}유한 확인.} $2\le n\le12$에서는 이 필수 행들만으로 충분했다. 길이마다 이진나무의 모양 $C_{n-1}$가지와 내부 연산의 배정 $2^{n-1}$가지를 모두 취하면, 카탈란 수 $C_k=\binom{2k}{k}/(k+1)$에 대하여

\deqn{\sum_{n=2}^{12}2^{n-1}C_{n-1}=140{,}513{,}234}

개가 된다. 전수 계산에서는 $2$행부터 $n$행까지의 기약분수 벡터를 64비트 코드로 바꾸어 같은 길이에서 같은 코드가 두 번 나오지 않음을 확인했다. 같은 벡터는 반드시 같은 코드를 내므로 코드가 모두 다르면 벡터도 모두 다르다. 기약분수 벡터를 직접 비교한 별도 검산은 $n=9$까지 이루어졌다. 따라서 이 입력 제한 아래 $2\le n\le12$에서 최악의 최소 횟수는 $n-1$이고, $n=1$이면 실험 없이 나무가 정해진다. {\bfseries\color{Deep}일반 길이에서 $n-1$행의 충분성은 미결이다.}

\diheading{ko:sec19}{§19 입력 순서와 두 자리 관측}{제19절}{\textcolor{Teal}{19}\quad 입력 순서와 두 자리 관측}

\disub{ko:sec19.1}{19.1 한 자리의 변화가 놓치는 짝}{19.1 한 자리의 변화가 놓치는 짝}

정리 18.1에서는 지금까지 만든 부분식의 바로 다음 자리가 오른쪽 자식의 첫 잎이었다. 이제 각 변수의 이름을 알고 그 이름으로 값을 바꿀 수 있으나 나무에서의 순서를 모른다고 하자. 다음 두 식에서 $a$와 먼저 묶이는 변수는 각각 $b$와 $c$다.

\deqn{M(M(a,b),M(c,d)),\qquad M(M(a,c),M(b,d)).}

어느 $M$에서 좌우를 바꾸어도 $a$와 맺은 짝은 그대로인데, 기준행과 한 자리씩 바꾼 네 행의 값은 양쪽 모두 $(5,7,7,7,7)$이다. $a,b$를 함께 2로 두면 왼쪽에서는 한 자식의 값만 2에서 5로 바뀌고, 오른쪽에서는 두 자식의 값이 각각 2에서 3으로 바뀐다. 따라서 최종값은 $1+5\cdot2=11$과 $1+3\cdot3=10$이다.

{\bfseries\color{Deep}정리 19.1.} 기준행에서 한 자리 또는 두 자리를 골라 2로 바꾼 행을 모두 만들면, 기준값을 포함한 최종값

\deqn{1+n+\binom n2}

개로 변수의 배치, 결합, 연산을 각 $M$에서 두 자식을 맞바꾸는 자유까지 복원할 수 있다. 이 교환은 모든 입력에서 값을 보존한다.

\disub{ko:sec19.2}{19.2 두 자리가 뿌리에서 갈라질 때}{19.2 두 자리가 뿌리에서 갈라질 때}

관측표를 $T$라 하고, 기준값과 $i,j$를 따로 또는 함께 바꾼 값을 $T_0,T_i,T_j,T_{ij}$라 하자. 표 전체에서 같은 수 $z$를 뺀 뒤 네 값으로 행렬식을 만든다.

\deqn{\Delta_{ij}(T-z)=(T_0-z)(T_{ij}-z)-(T_i-z)(T_j-z).}

뿌리에서 갈라지는 두 자리라면 1을 뺀 표에서 각 자리가 서로 다른 인수를 바꾼다. 나눗셈의 오른쪽은 역수를 한 인수로 보면 된다. 그러므로 $\Delta_{ij}(T-1)=0$이다. 앞의 예에서 $a,b$에 대한 이 행렬식은 왼쪽이 $4\cdot10-6^2=4$, 오른쪽이 $4\cdot9-6^2=0$이다.

부록 F.1의 예처럼 같은 자식에 속한 두 자리에서도 $\Delta_{ij}(T-1)=0$이 될 수 있으므로, 행렬식이 0이 아닌 쌍을 모두 이어 보자. 한 자식에 잎이 둘 이상이면 그 자식의 두 갈래에서 하나씩 고른 모든 쌍의 행렬식이 0과 다르다(부록 F.1). 같은 갈래에 속한 두 잎도 반대 갈래의 잎 하나를 거쳐 이어진다. 잎이 하나인 자식은 그 잎 자체가 한 성분이다. 뿌리에서 갈라지는 두 잎 사이에는 간선이 없으므로 이렇게 얻은 두 연결 성분이 뿌리의 두 자식과 일치한다.

한쪽 자식의 입력만 바꾸면 다른 쪽의 기준값이 상수배로 붙고 나눗셈에서는 역수가 나타날 수 있다. 부록 F.1에서는 어느 쪽이 역수인지, 얼마를 빼야 다시 두 성분이 되는지를 관측표에서 결정하여 정리를 증명한다.

복원 절차를 직접 시험한 $37{,}685$건 중 $1$–$5$인수에서는 모든 변수 순열을, $6$–$7$인수에서는 연산을 배정한 각 나무마다 한 순열씩을 썼다. 별도로 $2\le n\le6$에서는 변수 순열까지 모두 열거해 같은 표를 내는 나무끼리 대조했다. $n=6$에서는 $6!\,2^5 C_5=967{,}680$개 나무가 $229{,}635$개의 관측표를 주었다. 같은 표를 내는 나무들은 모두 $M$의 좌우를 바꾸어 서로 얻을 수 있었다.

\diheading{ko:sec20}{§20 정수 한 벌로 관측표 복원하기}{제20절}{\textcolor{Teal}{20}\quad 정수 한 벌로 관측표 복원하기}

\disub{ko:sec20.1}{20.1 두 잎에서 세 행을 읽는 예}{20.1 두 잎에서 세 행을 읽는 예}

잎의 순서를 알면 \inpaper{ko:sec18}{§18}의 작은 관측표만으로도 나무가 정해진다. 각 입력에 쓸 수 있는 정수의 자릿수를 늘리면 이 표의 여러 행을 한 번에 읽을 수 있을까? 두 잎에 $(339587326,172013766)$을 넣어 다음 최종값을 얻었다고 하자.

\deqn{\frac{p}{q}=\frac{255800546}{86006883}.}

큰 입력의 두 성분을 같은 수 $m$으로 나누어 나머지를 적으면 첫 열의 작은 입력이 된다. $m$을 바꾸어 세 행을 얻고, 각 행에서 복원한 값 $A/B$로 마지막 열을 계산해 보자.

\begin{datatable}
\begin{longtable}{@{}>{\RaggedRight\arraybackslash}p{89.56pt}>{\RaggedLeft\arraybackslash}p{105.63pt}>{\RaggedLeft\arraybackslash}p{121.27pt}>{\RaggedLeft\arraybackslash}p{121.38pt}@{}}
\toprule
\rowcolor{Pale} {\sffamily\bfseries\color{Deep}작은 입력} & {\sffamily\bfseries\color{Deep}나누는 수 $m$} & {\sffamily\bfseries\color{Deep}복원한 값 $A/B$} & {\sffamily\bfseries\color{Deep}$(pB-qA)/m$} \\
\midrule\endhead
$(1,1)$ & 385 & $2$ & $217628$ \\
\addlinespace[1.5pt]
$(2,1)$ & 769 & $3$ & $-2887$ \\
\addlinespace[1.5pt]
$(1,2)$ & 1153 & $3/2$ & $219931$ \\
\bottomrule
\end{longtable}
\end{datatable}

예컨대 큰 입력의 두 성분을 1153으로 나눈 나머지는 각각 1과 2다. 이 행에서 $2p-3q$가 1153의 배수라는 관계가 남는다. 세 값을 차례로 읽으면 두 번째 잎을 2로 올릴 때 값이 작아지므로 연산은 $D$다. 이처럼 약분을 거친 최종값에서도 작은 행의 값을 유일하게 읽을 수 있는 이유를 보자.

\disub{ko:sec20.2}{20.2 작은 입력의 분자와 분모를 함께 보존하는 법}{20.2 작은 입력의 분자와 분모를 함께 보존하는 법}

{\bfseries\color{Deep}정리 20.1.} 잎의 순서를 알면 각 성분이 $O(n^2)$비트인 양의 정수 입력 한 벌을 미리 정하여, 그 최종값 하나로 \inpaper{ko:sec18}{§18}의 $n+1$개 관측값과 원래 나무를 복원할 수 있다. 최종값의 분자와 분모는 각각 $O(n^3)$비트 이내이며 입력 생성과 복원은 모두 다항시간에 이루어진다.

{\bfseries\color{Deep}증명.} 잎 $x_i$는 $(x_i,1)$로 쓰고, 자식의 분자와 분모가 $(a,b),(c,d)$이면 약분하지 않고 다음과 같이 합친다.

\deqn{M\ \longmapsto\ (ac+bd,bd),\qquad D\ \longmapsto\ (ad+bc,bc).}

따라서 모든 단계의 두 성분은 입력에 관한 정수 계수 다항식이다. 작은 행의 잎 $k$개짜리 부분식에 2가 $e$개 들어 있다면 두 성분은 각각 $2^{k-1+e}$ 이하다. 잎에서 성립하고, 두 자식의 한도를 곱한 뒤 두 배 하면 부모의 한도가 된다. 각 행에서 $e\le1$이므로 최종 쌍 $(A_r,B_r)$의 두 성분 모두 $H=2^n$ 이하다.

기준행을 0행이라 쓰고 다음 정수들을 정한다.

\deqn{C=2^{2n+2}\operatorname{lcm}(1,\ldots,n+1),\qquad
m_r=1+(r+1)C\quad(0\le r\le n).}

각 $m_r$은 $4H^2$보다 크다. $r<s$일 때 $m_r,m_s$의 공약수는 $C$와 서로소이면서 $(s-r)C$를 나눈다. 그런데 $s-r$도 $C$를 나누므로 공약수는 1이다. $P=\prod_{r=0}^n m_r$, $P_i=P/m_i$라 두고 $P_i u_i\equiv1\pmod{m_i}$인 $1\le u_i<m_i$를 택한다. 큰 입력은

\deqn{X_i=1+P_i u_i\qquad(1\le i\le n)}

이다. $m_r$로 나눈 $X_i$의 나머지는 $r=i$이면 2, 그 밖에는 1이다. 따라서 큰 입력에서 약분하기 전의 최종 쌍 $(U,V)$는 각 $m_r$에 대하여 $(A_r,B_r)$와 성분별로 합동이다.

실제로 읽은 기약분수를 $p/q$라 하면 $pV-qU=0$이다. 여기에 위 합동을 쓰면

\deqn{pB_r-qA_r\equiv0\pmod{m_r}.}

이 합동을 만족하는 두 정수쌍 $(A,B),(A',B')$에 대해 $K=AB'-A'B$라 두자. 두 합동식에서 $p$를 소거하면 $qK$가, $q$를 소거하면 $pK$가 $m_r$의 배수다. $\gcd(p,q)=1$이므로 $K$ 자체도 $m_r$의 배수다. 각 성분의 절댓값이 $H$ 이하이면 $|K|\le2H^2<m_r$여서 $K=0$이고, 따라서 가능한 양의 분자와 분모의 비는 하나다. 이 과정에서 $q$가 $m_r$과 서로소라는 조건은 쓰지 않았다.

이제 크기 한도 안의 분수들을 일일이 대조하지 않고 그 비를 찾는 일이 남는다. 부록 F.2에서 이 계산에 걸리는 시간과 각 정수의 자릿수 한도를 증명한다. 모든 행의 값을 구한 뒤에는 정리 18.1로 나무를 복원한다. $\square$

\inpaper{ko:sec18}{§18}에서 쓴 $1$–$8$인수의 나무 $64{,}979$개와 $10,16,24,32$인수에서 각각 $80,40,5,2$개씩 뽑은 표본 $127$건에 이 구성을 적용했다. 한 번 읽은 값에서 되찾은 각 행을 작은 입력으로 직접 계산한 결과와 대조하고, 복원한 나무도 원래 나무와 대조해 모두 일치함을 확인했다.

\inpaper{ko:sec18.3}{§18.3}에서는 기준행과 한 자리만 2로 바꾼 행을 쓸 때 그중 $n-1$개가 필요했다. 여기서는 입력의 크기를 늘려 여러 행의 값을 한 분수에서 되찾았다. 이 구성에서는 한 번 관측한 분수의 분자와 분모를 정확히 읽으며, 각각의 길이는 $O(n^3)$비트 이내다. \inpaper{ko:sec10}{§§10}–12에서 한 회에 얻은 기록은 변한 제수 개수의 홀짝 한 비트였다.

\diheading{ko:sec21}{§21 같은 세 식으로 돌아와서}{제21절}{\textcolor{Teal}{21}\quad 같은 세 식으로 돌아와서}

\disub{ko:sec21.1}{21.1 어디에서 구별이 생겼는가}{21.1 어디에서 구별이 생겼는가}

\inpaper{ko:sec2}{§2}의 세 식은 모든 양수 입력에서 같은 값 $abd/(ce)$를 낸다.

\deqn{A=\frac{(ab)/(c/d)}{e},\qquad
B=\frac{a\bigl(b/(c/d)\bigr)}{e},\qquad
C=\frac{ab}{c/(d/e)}.} \inpaper{ko:sec3}{§3}에서처럼 각 입력에 차례로 $2,1/2,1,2,2$를 곱하자. 세 식을 한 줄로 적으면 나눗셈 기호는 각각 $b,c,d$ 바로 뒤에 놓인다. 이 순서로 각 나눗셈의 제수와 몫이 변했는지 적는다. 1은 변화를, 0은 보존을 뜻한다.

\begin{datatable}
\begin{longtable}{@{}>{\Centering\arraybackslash}p{170.36pt}>{\Centering\arraybackslash}p{89.16pt}>{\Centering\arraybackslash}p{89.16pt}>{\Centering\arraybackslash}p{89.16pt}@{}}
\toprule
\rowcolor{Pale} {\sffamily\bfseries\color{Deep}관측 대상} & {\sffamily\bfseries\color{Deep}$A$} & {\sffamily\bfseries\color{Deep}$B$} & {\sffamily\bfseries\color{Deep}$C$} \\
\midrule\endhead
제수의 끝 목록 & $(4,4,5)$ & $(4,4,5)$ & $(5,5,5)$ \\
\addlinespace[1.5pt]
제수의 변화 & 111 & 111 & 001 \\
\addlinespace[1.5pt]
그 변화 수의 홀짝 & 1 & 1 & 1 \\
\addlinespace[1.5pt]
몫의 변화 & 110 & 010 & 000 \\
\addlinespace[1.5pt]
$[2,4]$가 한 부분식인가 & 아니오 & 예 & 아니오 \\
\bottomrule
\end{longtable}
\end{datatable}

$A,B$는 첫 나눗셈에서 피제수가 각각 $ab,b$이다. $ab$는 원래 크기를 유지하고 $b$와 $c/d$는 똑같이 절반이 된다. 그래서 첫 몫에서 두 계산이 갈린다. 두 식에서 제수는 순서대로 $c/d,d,e$로 같다. 제수의 변화 여부를 몇 번 더 묻더라도 두 계산의 이 차이는 드러나지 않는다.

$C$에서는 $d$와 $e$가 함께 변해 안쪽의 $d/e$가 그대로다. 그래서 $A$의 첫 두 제수는 모두 변하고 $C$의 첫 두 제수는 모두 그대로다. 변화 수의 차이가 2이므로 홀짝만 읽으면 두 기록이 겹친다. 어느 자리의 배율을 바꾸어야 이 두 끝 목록이 갈릴까? 2·3·4·5번의 색을 차례로 0, 1, 1, 0으로 바꾸어도 앞의 두 응답은 10과 01이어서 합의 홀짝은 같다. 두 출발색이 같으면 앞의 두 비트가 같아 그 합은 언제나 짝수다. 두 출발색이 다르면 공통 끝의 색이 둘 중 하나일 때만 합이 홀수다. 따라서 2·3번의 색을 다르게 두고 4·5번 중 정확히 한 곳에만 그 두 색 중 하나를 주면 된다. 2·3·4·5번에 차례로 0, 1, 0, 2를 주면 앞의 두 응답이 01과 11로 갈린다. 마지막 제수는 공통이어서 전체 홀짝도 다르다.

\inpaper{ko:sec15}{§§15}–17에서는 새 실험을 할 수 없을 때 어느 비교가 같은 부분식의 결합을 보존하는지 살폈다. \inpaper{ko:sec18}{§§18}–20에서는 각 내부 연산의 결과에 1을 더해 결합에서 생기는 차이를 최종값에 남겼다. 후자에서는 한 번에 읽는 유리수의 자릿수까지 실험 설계의 일부가 된다.

\disub{ko:sec21.2}{21.2 실험을 더 해야 하는 이유}{21.2 실험을 더 해야 하는 이유}

다른 끝을 모두 고정하고 두 제수의 공통 끝만 옮길 수 있는 자리가 $m$곳이라고 하자. 그 두 제수의 비트만 달라질 수 있으므로 한 회에 세 갈래씩 나누어도 적어도 $\lceil\log_3 m\rceil$회가 든다. 그러면 $m$이 같을 때 걸리는 횟수도 같을까? 정리 9.3에서는 길이가 $3^d+3$이고 공통 끝의 최대 후보 수가 $3^d$인 두 부류를 구성했다. 한쪽은 $d$회로 끝난다. 다른 쪽에서는 한 쌍의 끝을 가르는 데 쓴 자리가 다른 쌍의 출발점이 되면서 같은 자리에 요구하는 색이 충돌해 한 회가 더 든다.

한편 \inpaper{ko:sec7}{§7}의 귀납에서 서로 다른 조각이 자리를 함께 써도 같은 충돌이 생기지 않는 이유는 \inpaper{ko:sec8}{§8}의 독립성 판정으로 설명할 수 있다. 끝의 최솟값과 최댓값 사이에 든 자리라도 실제로는 한쪽에서 닿지 못할 수 있다. 가능한 끝끼리 대조해 교차가 없으면 두 조각의 목록을 자유롭게 조합할 수 있다. 공유하는 자리에서 색을 맞추는 절차는 \inpaper{ko:sec7.10}{§7.10}에서 따로 보였다.

통과 명단을 읽는 단계에서도 무엇을 세는지에 따라 세 갈래의 뜻이 달라진다. 부록 H.9에서는 첫 도달을 보완해야 하는 색칠마다 공통 끝을 세 곳으로 옮겨 세 응답을 모두 얻는다. \inpaper{ko:sec6.1}{§6.1}의 가족에서는 세 응답을 모두 얻어도 첫 도달로 충분하다. 보완 비율이 $1/3$에 가까워지는 까닭은 H.10–12에서 찾을 수 있다. 보완 한 건마다 첫 도달로 풀리는 두 건을 겹치지 않게 짝지을 수 있다. 길이가 늘면 짝을 짓고 남은 경우의 비중이 0에 가까워진다.

표적 하나의 일치 여부를 묻는다면 표적을 기각하는 두 기록은 겹쳐도 좋다. \inpaper{ko:sec8.13}{§8.13}의 100인수 부류에서 첫 회 2번 제수의 응답이 1이면 표적 C가 확인되고, 0이면 4,847개가 남는다. 같은 부류의 전체 복원에는 다섯 회가 필요하고 충분하다. 표의 D에서 두 끝이 함께 닫힐 수 있는 95자리를 네 회로는 가를 수 없고, 정리 7.1의 다섯 회 구성은 이 부류를 포함한다. 그런데 5·6번 입력만 두 배로 하는 실험부터 시작하면 그 95가지가 첫 응답에서 하나도 갈리지 않는다. 이 첫 회를 포함한 최적 횟수는 여섯 회다.

\begin{datatable}
\begin{longtable}{@{}>{\RaggedRight\arraybackslash}p{159.97pt}>{\Centering\arraybackslash}p{96.63pt}>{\Centering\arraybackslash}p{188.44pt}@{}}
\toprule
\rowcolor{Pale} {\sffamily\bfseries\color{Deep}실험을 시작할 때 아는 정보} & {\sffamily\bfseries\color{Deep}매회 읽는 기록} & {\sffamily\bfseries\color{Deep}복원할 대상과 횟수} \\
\midrule\endhead
연산과 부호 & 제수마다 변화 한 비트 & 21인수에서 모든 제수의 끝을 최악 3회에 복원 \\
\addlinespace[1.5pt]
같은 정보 & 변화 수의 홀짝 한 비트 & 21인수에서 같은 목표에 최악 21회 \\
\addlinespace[1.5pt]
연산과 부호 & 몫마다 정확한 배율 & 모든 나눗셈의 좌우 경계를 한 회에 복원 \\
\addlinespace[1.5pt]
순수 나눗셈이며 부호는 모름 & 몫마다 변화 한 비트 & $n\ge2$일 때 좌우 경계에 최악 $n-2$회 \\
\addlinespace[1.5pt]
모든 연산에 1을 더하며 잎의 순서를 앎 & 최종 기약분수 한 개 & 정수 입력 한 벌로 연산과 나무를 복원 \\
\bottomrule
\end{longtable}
\end{datatable}

\disub{ko:sec21.3}{21.3 남은 물음}{21.3 남은 물음}

\begin{enumerate}
\item {\bfseries\color{Deep}모든 실험을 미리 정하는 경우.} 부류를 안 뒤 응답을 받기 전에 $q$개의 실험을 모두 정해도 $2+3^q$인수에 닿는가? $q=2$까지는 두 방식의 용량이 같다. 29인수에서는 첫 응답에 따라 마지막 두 실험을 함께 정할 수 있다. 따름정리 9.6의 제한된 후보 공간에서는 모든 회차를 미리 정하는 구성도 성립한다.
\item {\bfseries\color{Deep}부호류마다 달라지는 한 회.} $d=\lceil\log_3\kappa\rceil$라 할 때 $d$와 $d+1$을 가르는 조건을 잔류 출발점의 간격으로 읽을 수 있는가? 정리 9.2에서는 후보쌍마다 갈라지는 회차를 지정해 적응식 설계의 존재를 판정했다. 부록 B에서는 네 출발점의 두 회 판정을 간격으로 나타냈다. 잔류 출발점이 늘어날 때 서로 다른 부분에서 생긴 충돌까지 함께 판정하는 일이 남았다.
\item {\bfseries\color{Deep}한 번에 나누는 독립 성분의 수.} \inpaper{ko:sec8.6}{§8.6}의 구성은 $k+1$색으로 한 성분을 $k$개의 비단일 성분으로 나눈다. 세 색으로 제한할 때 길이별로 가능한 가장 큰 증가량은 얼마인가?
\item {\bfseries\color{Deep}홀짝 하나에서 생기는 여분의 질문.} 충분히 긴 식의 최악 횟수는 정보 하한 $L(n)$ 또는 $L(n)+1$이다. 어느 길이에서 한 번이 더 드는가? 한 질문으로 반씩 가르기 어려운 후보들이 이어지는 경로에서 어떤 구조가 끝까지 남는가?
\item {\bfseries\color{Deep}몫마다 변화를 한 비트로 읽는 경우.} 전체 부호를 알고 나눗셈의 왼쪽과 오른쪽 경계를 함께 찾을 때 정리 13.2의 상한과 하한 사이에서 정확한 횟수는 얼마인가?
\item {\bfseries\color{Deep}표적과 다른 위치의 식별.} \inpaper{ko:sec8.12}{§8.12}에서 세 회로 얻은 불일치 명단을 항상 두 회로 알아낼 수 있는가? \inpaper{ko:sec8.14}{§8.14}에는 두 최적화 문제가 더 있다. 첫 실험에서 2번 제수가 변하지 않은 4,847개 가운데, 이후 두 회로 85개보다 많은 후보를 하나씩 가려낼 수 있는가? 첫 응답을 모두 보관하고 앞 다섯 비트가 00001인 4,750개 중에서 표적 하나를 고르자. 둘째 회까지 표적과 끝이 다른 제수를 모두 알아내는 조건에서, 셋째 회 뒤 가장 큰 묶음의 크기를 하한인 125까지 줄일 수 있는가?
\item {\bfseries\color{Deep}연산마다 1을 더한 경우.} 잎의 순서를 알고 연산을 모른다고 하자. 모두 1인 기준행과 한 자리만 2이고 나머지는 1인 행들만 허용하면 2번부터 $n$번까지를 각각 바꾸는 $n-1$행이 모두 필요하다. 이 행들로 $2\le n\le12$에서 충분했는데, 더 긴 식에서도 항상 충분한가? 허용하는 행을 넓히면 \inpaper{ko:sec20}{§20}처럼 정수 입력 한 벌에 여러 행의 정보를 담을 수 있다.\end{enumerate}

\disub{ko:sec21.4}{21.4 다시 펌프의 톤당 시간으로}{21.4 다시 펌프의 톤당 시간으로}

\inpaper{ko:sec1}{§1}에서 처음에는 펌프 여덟 대를 두 현장에, 다음에는 열여섯 대를 네 현장에 고루 나누었다. 두 번 모두 여섯 시간씩 가동했다. $a,b$는 그대로이며 $c,d$가 두 배가 된다.

\begin{datatable}
\begin{longtable}{@{}>{\RaggedRight\arraybackslash}p{237.88pt}>{\Centering\arraybackslash}p{103.10pt}>{\Centering\arraybackslash}p{104.06pt}@{}}
\toprule
\rowcolor{Pale} {\sffamily\bfseries\color{Deep}읽는 양} & {\sffamily\bfseries\color{Deep}$L=(a/(b/c))/d$} & {\sffamily\bfseries\color{Deep}$R=a/(b/(c/d))$} \\
\midrule\endhead
현장당 배수량 & 6톤에서 6톤 & 6톤에서 6톤 \\
\addlinespace[1.5pt]
직접 제수 세 개의 배율 & $(1/2,2,2)$ & $(1,1,2)$ \\
\addlinespace[1.5pt]
직접 제수의 곱 $D=bd$의 배율 & 2 & 2 \\
\addlinespace[1.5pt]
변화 수의 홀짝 & 홀수 & 홀수 \\
\addlinespace[1.5pt]
제수별 변화 기록 & 111 & 001 \\
\addlinespace[1.5pt]
부록 A.5의 약분 전 분모에서 $d$가 나타나는 횟수 & 1 & 3 \\
\bottomrule
\end{longtable}
\end{datatable}

배수량을 구하던 사람에게는 두 계산이 같은 답을 주었다. 두 계산 가운데 어느 쪽을 거쳤는지 알고 싶다면 첫 제수가 변했는지만 물어도 된다. 전체 펌프의 톤당 시간은 30분에서 15분으로 줄었고, 한 현장의 톤당 시간은 60분 그대로였다. 그래서 여섯 시간을 나누는 데 쓴 수가 변했다면 전체 펌프의 톤당 시간 $b/c$를 쓴 것이고, 그대로였다면 한 현장의 톤당 시간 $b/(c/d)$를 쓴 것이다. 이 한 비트로 첫 제수가 $c$에서 끝났는지 $d$까지 이어졌는지 알 수 있다.

\clearpage

\diheading{ko:secA}{부록 A 어느 부류에서 제수의 끝이 미리 정해지는가}{부록 A}{\textcolor{Teal}{부록 A}\quad 어느 부류에서 제수의 끝이 미리 정해지는가}

\inpaper{ko:sec1}{§1}의 두 펌프 식 $L,R$에서는 $c$를 읽은 직후에 제수 두 개를 함께 닫아도 되고, 둘 다 $d$까지 가져가도 된다. 어느 쪽이든 $d$의 출력 지수는 음수다. 더 긴 식에서는 두 제수를 일찍 닫고 나면 뒤에서 닫을 제수가 모자랄 수 있다. 어느 부류에서 끝 목록을 두 가지 이상 만들 수 있는지 마지막 간격에서 판정해 보자.

\disub{ko:secA.1}{A.1 마지막 간격에 남은 제수}{A.1 마지막 간격에 남은 제수}

$s_1=1$로 고정하자. 기호열과 출력 부호열이 정하는 한 부류를 $\mathcal A$라 하자. 간격 수는 $m=n-1$이다. \inpaper{ko:sec4}{§4}의 표기에 따라 간격 $i$의 기호가 나눗셈이면 $d_i=1$, 곱셈이면 $d_i=0$이다. $x_i$에서 닫는 제수의 수 $c_i$는 아직 몰라도 그 홀짝 $p_i$는

\deqn{s_{i+1}=s_i(-1)^{d_i-p_i},\qquad p_i\in\{0,1\}}

에서 정해진다. 각 간격에서 $p_i$개만 닫고 마지막 입력에서 남은 제수를 모두 닫자. 이때 $x_i$에서 닫을 제수까지 포함하여, 그 자리에 이르렀을 때 열려 있는 제수의 수를 $H_i$라 하면

\deqn{H_1=0,\qquad H_{i+1}=H_i-p_i+d_i.}

같은 홀짝을 지키며 더 닫을 수는 있어도 덜 닫을 수는 없으므로 이때 가장 많은 제수가 남는다. 따라서 부류가 존재하려면 모든 간격에서 $H_i\ge p_i$여야 한다. 이 조건이면 \inpaper{ko:sec4}{§4}에서와 같이 늦게 연 제수부터 닫아 실제 식을 얻는다.

{\bfseries\color{Deep}정리 A.1.} $m\ge1$일 때 가능한 부류 중 끝 목록이 유일할 필요충분조건은 $H_m-p_m\le1$이다. 가능한 부류의 수를 $N_m$, 그중 끝 목록이 유일한 부류의 수를 $U_m$이라 하면

\deqn{N_m=\binom{2m}{m},\qquad
U_m=\frac{6m}{(m+1)(m+2)}\binom{2m}{m}.}

{\bfseries\color{Deep}증명.} 다른 목록에서 $c_i=p_i+2q_i$라 쓰면 $q_i$는 음이 아닌 정수이고 적어도 한 곳에서 양수다. 마지막 간격에서 닫기를 마치고 새 제수를 열기 직전에

\deqn{H_m-p_m-2\sum_{i=1}^{m}q_i\ge0}

이어야 한다. 따라서 $H_m-p_m\ge2$가 필요하다. 거꾸로 이만큼 남았다면 마지막 간격에서만 두 개 더 닫을 수 있다. 두 끝이 $n$에서 $m$으로 옮겨 가고 마지막 부호는 그대로다.

부류를 세기 위해 높이 0에서 출발하여 간격마다 두 걸음을 걷는다. 첫걸음의 높이 변화는 $1-2p_i$, 둘째는 $2d_i-1$로 한다. 각각의 걸음이 끝난 높이는

\deqn{2(H_i-p_i)+1,\qquad 2H_{i+1}}

이다. 이처럼 두 걸음으로 나누면 닫을 것이 없는 자리에서 하나를 닫고 다시 하나를 여는 경우를 첫걸음에서 걸러 낸다. 가능한 부류는 길이 $2m$의 비음수 경로와 일대일로 대응한다. 두 걸음씩 읽으면 $p_i,d_i$를 얻고, $s_1=1$에서 시작해 부호열도 복원할 수 있기 때문이다.

길이 $b$에 하강이 $h$번이고 $2h\le b$인 비음수 경로의 수는 $\binom{b}{h}-\binom{b}{h-1}$이다. 음수가 되는 경로는 처음 $-1$에 닿을 때까지 걸음을 뒤집으면 하강이 $h-1$번인 경로가 된다. 처음 $1$에 닿을 때까지 뒤집으면 되돌아온다. 범위 밖의 이항계수를 0으로 두고 $b=2m$에서 $h=0,\ldots,m$에 걸쳐 더하면 $N_m$을 얻는다.

목록의 유일성을 가르는 $H_m-p_m$은 마지막 한 걸음을 남겼을 때의 높이에서 읽을 수 있다. 이 차가 0 또는 1일 때 높이는 각각 1 또는 3이다. 어느 높이에서도 마지막 걸음은 두 방향이 모두 가능하다. 따라서

\deqn{U_m=2\left[\binom{2m-1}{m-1}-\binom{2m-1}{m-3}\right]
=\frac{6m}{(m+1)(m+2)}\binom{2m}{m}.
\qquad\square}

입력이 하나이면 가능한 부류는 하나이며 그 끝 목록은 비어 있다. 위 비율 $U_m/N_m$은 각 부류를 한 번씩 세어 얻은 값이다. 따라서 $m$이 커지면 이 비율은 0으로 수렴한다. 카탈란 수 $C_m=\binom{2m}{m}/(m+1)$을 쓰면 $U_m=2(C_{m+1}-C_m)$이다.

예를 들어 일곱 인수에서 기호열과 전체값을

\deqn{a\div b\times x\times c\times y\div d\times z,\qquad Q=\frac{acy}{bxdz}}

로 정하자. $b,x,c,y$의 지수 부호에 영향을 미치는 제수는 첫째뿐이므로 $b,x$만 그 안에 들어간다. 이제 $d,z$의 음의 부호는 둘째 제수에서 온다. 따라서 $D_1=bx$, $D_5=dz$이고 끝 목록은 $(3,7)$ 하나다. 첫 나눗셈의 왼쪽은 $a$로 정해지므로 $a/(bx)$는 반드시 부분식이다. 이를 $U$, 둘째 제수를 $V$로 줄이면 $U\times c\times y\div V$가 남는다. 이 네 입력을 묶는 다섯 방법은 모두 같은 끝 목록으로 돌아간다. 부류를 고르게 뽑으면 이 부류를 만날 확률이 $1/924$이고, 기호를 붙인 괄호식 $2^6C_6$개를 고르게 뽑으면 $5/8{,}448$이다.

\disub{ko:secA.2}{A.2 네 인수의 40개 식과 13개 부분함수}{A.2 네 인수의 40개 식과 13개 부분함수}

$a,b,c,d$를 이 순서로 놓으면 기호열은 여덟 가지, 각 기호열의 괄호 구조는 다섯 가지다. 이 40개 식에서 어떤 기록을 남기는지에 따라 다음 수를 얻는다.

\begin{datatable}
\begin{longtable}{@{}>{\RaggedRight\arraybackslash}p{290.59pt}>{\RaggedLeft\arraybackslash}p{161.65pt}@{}}
\toprule
\rowcolor{Pale} {\sffamily\bfseries\color{Deep}남긴 기록} & {\sffamily\bfseries\color{Deep}서로 다른 기록 수} \\
\midrule\endhead
기호열과 양수에서의 전체 함수 & 20 \\
\addlinespace[1.5pt]
기호열과 정의역을 포함한 실수 부분함수 & 21 \\
\addlinespace[1.5pt]
기호열과 제수의 끝 목록 & 22 \\
\addlinespace[1.5pt]
기호열을 지운 뒤의 실수 부분함수 & 13 \\
\bottomrule
\end{longtable}
\end{datatable}

정리 A.1에서 $N_3=20$, $U_3=18$이다. $H_3-p_3\ge2$가 되려면 처음 두 기호가 모두 나눗셈이고 세 간격의 $p_i$가 모두 0이어야 한다. 이때 처음 두 제수는 $c$ 또는 $d$에서 함께 닫힌다. 마지막 기호가 어느 쪽이든 두 목록이 가능하므로 끝을 기록하면 $18+2\cdot2=22$가지다.

마지막 기호가 곱셈이면 $(a/(b/c))d$와 $a/(b/(cd))$는 양수에서 같은 값 $acd/b$를 준다. 그런데 $b=c=1$, $d=0$일 때 첫 식은 0이고 둘째 식은 계산이 막힌다. 마지막 기호가 나눗셈이면 바로 $L,R$이며 두 식의 정의역까지 같다. 끝 목록 하나는 모든 깊이를 정하므로 정의역을 추가로 기록하여 갈리는 부류는 앞의 한 곳뿐이다.

기호열을 지우면 $(ab)/(cd)$와 $a((b/c)/d)$처럼 서로 다른 기호열에서도 같은 부분함수가 나온다. 모든 기호열을 허용하면 깊이 $k_i$ 다음에는 0부터 $k_i+1$까지 어느 깊이든 올 수 있다. 한 겹 오를 때는 나눗셈을 열고, 그 밖에는 필요한 만큼 닫고 곱하면 된다. 처음 세 깊이는 $000,001,010,011,012$ 중 하나다. 마지막 깊이를 붙여 얻는 열은 $2+3+2+3+4=14$개다.

\inpaper{ko:sec1}{§1}에 따라 깊이 0, 홀수, 양의 짝수를 각각 상태 $0,1,2$로 기록하자. 상태열이 같으면 정의역과 값도 같다. 역으로 다른 인수를 모두 1로 놓고 한 자리에 0과 2를 넣으면 세 상태가 구별된다. 깊이 3이 나오는 유일한 열 $0123$이 $0121$과 같은 상태열을 주므로, 두 펌프 식이 여기서 한데 묶여 부분함수는 13개가 된다.

\disub{ko:secA.3}{A.3 평평한 제수의 개수로 나누어 세기}{A.3 평평한 제수의 개수로 나누어 세기}

네 인수에서 얻은 13을 더 긴 식에서도 같은 방법으로 세어 보자. 인수가 몇 개이든 상태열은 0으로 시작하고 0 바로 뒤에 2가 오지 않는다. 이 조건을 지키는 열은 모두 실현된다. 상태 번호 자체를 깊이로 삼으면 이웃한 두 자리 사이에서 높이가 한 겹보다 더 오르는 일이 없으므로 A.2의 구성으로 충분하다.

{\bfseries\color{Deep}정리 A.2.} 길이 $n$의 실수 부분함수 중 상태 1이 $d$번 나타나는 함수와, 제수 구간 $d$개가 서로 겹치지 않는 기호열·끝 목록의 쌍은 일대일로 대응한다. 그 수와 합계는 각각

\deqn{\binom{n+d-1}{2d},\qquad
\sum_{d=0}^{n-1}\binom{n+d-1}{2d}=F_{2n-1}}

이다. 여기서 $F_1=F_2=1$이다.

{\bfseries\color{Deep}증명.} 상태 1에서 구간을 시작하고 곧이어 나오는 2를 모두 그 안에 넣는다. 다음 1은 새 구간을 시작한다. 0 뒤에는 2가 올 수 없으므로 모든 2가 정확히 한 구간에 들어간다. 각 구간 바로 앞에 나눗셈을, 나머지 간격에 곱셈을 둔다. 이처럼 제수가 서로 겹치지 않는 목록을 평평하다고 한다. \inpaper{ko:sec9}{§9}에서 나눗셈 뒤의 연속한 곱만을 제수에 넣는 경우가 여기에 해당한다. 거꾸로 각 구간의 첫 자리에 1, 그 안의 나머지 자리에 2, 구간 밖에 0을 쓰면 처음의 상태열로 돌아온다.

첫 자리를 제외한 $n-1$곳에 길이가 양수인 구간 $d$개와 길이가 0 이상인 빈틈 $d+1$개를 차례로 놓는다. 구간마다 한 자리씩 미리 쓰면 남은 $n-1-d$자리를 $2d+1$곳에 나누므로 위 이항계수가 나온다. 한편 길이 $n$의 상태열 수를 $T_n$, 그중 끝 상태가 양수인 수를 $V_n$이라 하면

\deqn{T_{n+1}=2T_n+V_n,\qquad V_{n+1}=T_n+V_n.}

따라서 $T_{n+2}=3T_{n+1}-T_n$이고 $T_1=1,T_2=2$다. 홀수 번째 피보나치 수도 이 초기값과 점화식을 따르므로 합계를 얻는다. $\square$

예컨대 다섯 인수에서는 $F_9=34$다. 이 합계는 이진나무의 깊이를 분류한 Hein·Huang [\inpaper{ko:ref8}{8}, 명제 3.22]의 계수와도 일치한다. 실제로 깊이열을 $(0,k_1+1,\ldots,k_n+1)$로 옮기면 첫 항 뒤의 깊이가 1 이상이고 직전 깊이보다 많아야 하나 크다. 옮긴 열을 $h$라 쓰면 $1\le h_{i+1}\le h_i+1$이다. 간격 $i$에서 $h_i+1-h_{i+1}$개를 닫고 하나씩 열면 이 열을 잎 $n+1$개인 순수 나눗셈 나무의 오른쪽 깊이로 실현한다 [\inpaper{ko:ref6}{6}, §2.8]. 거꾸로 첫 0을 떼고 1씩 빼면 원래 허용한 깊이열이다. 옮긴 열에서 0과 1을 따로 구별하고 2 이상에서 홀짝을 구별한 뒤 나무를 좌우로 반사하면 잎의 순서가 뒤집히면서 그 논문의 왼쪽 깊이 분류가 된다. 내부 꼭짓점이 $n$개이므로 그 표기로는 $C^2_{2,n}=F_{2n-1}$이다.

대응하는 두 계산의 정의역은 같다. 상태 1과 2의 자리에서 모두 0을 제외하기 때문이다. 평평한 식의 값 $Q_{\mathrm{flat}}$에서는 이 두 상태가 모두 지수 $-1$을 갖는다. 상태 2의 자리 집합을 $J_2$라 하자. 원래 함수 $Q$에서는 이 자리의 지수가 $+1$이므로

\deqn{Q=Q_{\mathrm{flat}}\prod_{j\in J_2}x_j^2
  =Q_{\mathrm{flat}}P_0^2.}

예컨대 두 펌프 식의 상태열 $0121$은 평평한 식 $(a/(bc))/d$에 대응한다. 그 값 $a/(bcd)$에 $c^2$을 곱하면 $ac/(bd)$를 얻는다. 두 펌프 식에는 나눗셈이 세 번씩 있으나, 정리 A.2에서는 대응하는 평평한 식을 따라 두 번으로 센다.

\disub{ko:secA.4}{A.4 끝이 갈리는 부류와 스택 정렬의 패턴 312}{A.4 끝이 갈리는 부류와 스택 정렬의 패턴 312}

정리 A.1의 두 수는 Defant [\inpaper{ko:ref10}{10}, 정리 17과 15]가 스택 정렬에서 센 두 집합의 크기와 같다. 두 집합 사이의 포함 관계까지 보존하도록 각 부류에 순열을 하나씩 배정할 수 있다.

빈 열을 그대로 두고 비어 있지 않은 열의 최댓값을 $v$라 하여 한 번의 스택 정렬을

\deqn{\mathcal S(XvY)=\mathcal S(X)\mathcal S(Y)v}

로 정의한다. 순열에서 앞뒤 순서를 지켜 고른 세 항의 상대적 크기가 큰 값, 작은 값, 가운데 값 순이면 패턴 312가 나타난다고 한다. 세 항은 이웃하지 않아도 된다.

{\bfseries\color{Deep}정리 A.3.} 길이 $n$의 부류 $\mathcal A$와 $\mathcal S(\pi)$가 132, 231, 321을 모두 피하는 길이 $n$의 순열 $\pi$ 사이에 전단사 $\Phi_n$이 존재한다. 이 대응에서 끝 목록이 유일할 필요충분조건은 $\mathcal S(\Phi_n(\mathcal A))$가 312도 피하는 것이다.

{\bfseries\color{Deep}증명.} $n=1$이면 유일한 부류에 순열 1을 배정한다. $n\ge2$에서는 먼저 A.1의 경로로부터 비트 하나와 순서 있는 이진나무 목록을 만든다. 이 증명의 이진나무에서는 왼쪽과 오른쪽 자리가 각각 비어 있을 수 있다.

{\bfseries\color{Deep}경로에서 나무 목록으로.} 마지막 걸음을 떼어 하강이면 $\varepsilon=0$, 상승이면 $\varepsilon=1$로 둔다. 남은 높이는 $2r-1$이고 $r=H_m-p_m+1$이다. 따라서 끝 목록이 유일한 조건은 $r\le2$다. 각 하강을 아직 짝이 없는 가장 가까운 앞쪽 상승과 짝짓는다. 남은 상승 $2r-1$개를 경계로 자르면 출발 높이 아래로 내려가지 않고 제 높이에 돌아오는 조각 $2r$개가 생긴다. 한 조각에서 오른 상승이 뒤 조각의 하강과 짝지어지려면 두 조각 사이의 상승부터 닫혀야 하므로, 모든 짝은 한 조각 안에 있다.

빈 조각은 빈 나무로 옮긴다. 비어 있지 않은 조각은 첫 상승 $U$와 처음 제 높이로 돌아오는 하강 $D$를 써서 $UXDY$로 유일하게 나뉜다. $X,Y$의 나무를 새 뿌리의 왼쪽과 오른쪽에 붙인다. 이렇게 얻은 $2r$개의 나무를 다시 둘씩 묶어 새 뿌리를 하나씩 붙이면 비어 있지 않은 나무 목록 $(A_1,\ldots,A_r)$이 된다. 조각 안의 짝이 $m-r$개이므로 전체 꼭짓점 수는 $m$이다. 뿌리를 떼어 조각으로 돌리고 그 사이에 상승을 하나씩 끼운 뒤 마지막 걸음을 복원하면 원래 경로를 얻는다.

{\bfseries\color{Deep}순열에서 허용되는 첫 표지.} 132, 231, 321은 마지막 두 항이 내림차순인 세 패턴을 모두 열거한 것이다. 따라서 세 패턴을 피하는 정렬 결과는 첫 항 $\ell$을 뺀 나머지가 오름차순이다. 이를 $\sigma_\ell$이라 쓰자. 312가 나타나려면 첫 항 뒤에서 $\ell$보다 작은 두 항을 골라야 하므로 출현 횟수는 $\binom{\ell-1}{2}$이다.

순열의 최댓값을 뿌리로, 그 앞뒤의 열을 재귀적으로 왼쪽과 오른쪽 나무로 만들면 부모의 표지가 자식보다 크다. 중위 순회로 원래 순열을, 후위 순회로 $\mathcal S$의 결과를 읽는다. 반대로 임의의 나무 모양에 후위 순서로 $\sigma_\ell$을 붙일 때는 첫 잎 $f$와 그 부모 사이만 확인하면 된다. 나머지 표지들은 모두 증가하기 때문이다. 부모가 후위 순서로 $p$번째이면 부모가 $f$보다 클 조건은 $\ell<p$다. 자식이 $f$뿐이면 $p=2$이고, 둘이면 $f$는 왼쪽 잎이며 오른쪽 나무 $S$의 꼭짓점 수를 써서 $p=|S|+2$이다.

{\bfseries\color{Deep}목록에서 순열로.} $A_1$의 후위 순회에서 첫 잎 $f$가 있던 자리에 새 부모를 놓는다. 자식과 첫 표지는 다음과 같이 정한다.

\begin{datatable}
\begin{longtable}{@{}>{\RaggedRight\arraybackslash}p{83.55pt}>{\RaggedRight\arraybackslash}p{280.40pt}>{\RaggedRight\arraybackslash}p{81.10pt}@{}}
\toprule
\rowcolor{Pale} {\sffamily\bfseries\color{Deep}목록 길이} & {\sffamily\bfseries\color{Deep}새 부모에 붙이는 자식} & {\sffamily\bfseries\color{Deep}첫 표지 $\ell$} \\
\midrule\endhead
$r=1$ & $f$ 하나를 $\varepsilon=0$이면 왼쪽에, 1이면 오른쪽에 둔다. & $1$ \\
\addlinespace[1.5pt]
$r=2$ & 왼쪽에 $f$, 오른쪽에 $S=A_2$를 둔다. & $1+\varepsilon$ \\
\addlinespace[1.5pt]
$r\ge3$ & 왼쪽에 $f$, 오른쪽에 아래에서 만드는 $S$를 둔다. & $j+2$ \\
\bottomrule
\end{longtable}
\end{datatable}

마지막 경우에는 $A_r$의 뿌리를 표시한다. $S$의 뿌리에서 표시점으로 가는 길을 $A_2,\ldots,A_{r-1}$로 만든다. 첫 방향은 $\varepsilon=0$이면 왼쪽, 1이면 오른쪽이고, 나무가 바뀔 때마다 방향을 바꾼다. 각 $A_i$에서 뿌리부터 왼쪽 자식만 따라가며 만나는 꼭짓점들을 해당 방향으로 이어 놓는다. 마지막 꼭짓점에서도 같은 방향으로 한 번 더 내려가 다음 나무의 뿌리에 닿게 한다. 각 꼭짓점의 원래 오른쪽 가지는 길이 나가는 쪽의 반대편에 붙인다. 길의 끝에는 $A_r$을 통째로 붙인다. 표시점은 $S$의 뿌리보다 아래에 있으므로 후위 순서에서 그 번호 $j$는 $1\le j\le |S|-1$이다. 따라서 $\ell=j+2<p$이다.

새 부모까지 포함한 $n$개의 꼭짓점에 후위 순서로 $\sigma_\ell$을 붙이고 중위 순서로 읽은 순열이 $\Phi_n(\mathcal A)$다.

{\bfseries\color{Deep}역변환.} 순열에서 나무를 복원하고 첫 잎 $f$의 표지 $\ell$을 읽는다. 그 부모를 뿌리로 하는 부분나무를 잎 하나로 줄이면 $A_1$이 된다. 부모의 자식이 하나였으면 그 방향이 비트를 정한다. 둘이고 $\ell\le2$이면 오른쪽 나무가 $A_2$이고 $\varepsilon=\ell-1$이다. $\ell\ge3$이면 오른쪽 나무에서 후위 순서로 $\ell-2$번째 꼭짓점을 표시한다. 뿌리에서 표시점까지의 첫 방향이 비트를 정한다. 방향이 바뀔 때마다 길을 나누고, 각 구간의 간선 출발점들을 왼쪽으로 잇고 길 밖의 가지를 오른쪽에 붙이면 $A_2,\ldots,A_{r-1}$을 얻는다. 표시점을 뿌리로 하는 부분나무가 $A_r$이다. 이로써 양방향 변환이 서로를 되돌리며, 정확히 $r\ge3$일 때 $\ell\ge3$이므로 결론이 따른다. $\square$

$L,R$의 부류에서는 여섯 걸음이 모두 상승이다. 마지막 비트는 1이고 $A_1,A_2,A_3$가 각각 한 꼭짓점이다. $A_2$의 오른쪽에 $A_3$을 붙이면 표시점의 번호는 $j=1$이다. 따라서 $\ell=3$이고 후위로 $3124$를 붙인 나무를 중위로 읽으면 $3421$이다. 실제로 $\mathcal S(3421)=3124$의 첫 세 항이 312이므로 이 부류에서는 끝 목록이 하나로 정해지지 않는다. Defant [\inpaper{ko:ref10}{10}, 따름정리 14(vi)]에 따르면 정렬 결과가 312와 321을 함께 피할 조건은 원래 순열이 3412와 3421을 모두 피하는 것이다. 여기서는 정렬 결과가 이미 321을 피하므로 정렬 전에도 같은 판정을 할 수 있다. A.2의 마지막 기호가 곱셈인 다른 부류에는 마지막 비트만 0으로 바꾼 순열 $3412$가 대응하고, 정렬 결과는 역시 $3124$다. A.1의 일곱 인수 혼합식은 $1324657$에 대응하며 정렬하면 $1234567$이 된다.

\disub{ko:secA.5}{A.5 약분 전 분모에 남은 깊이}{A.5 약분 전 분모에 남은 깊이}

두 펌프 식을 약분하면 둘 다 $ac/(bd)$가 된다. 이때 사라진 $d$의 깊이 차이를 분모에 남기려면 분수를 만드는 과정에서 어느 인수를 보존해야 할까? Bergstra·Tucker [\inpaper{ko:ref11}{11}, 명제 3.2]의 변환을 따라 각 입력을 $x/1$로 쓰고 곱셈에는 통상의 분수 곱을, 나눗셈에는

\deqn{\frac{p/q}{r/s}\ \longmapsto\ \frac{ps^2}{qrs}}

를 적용한다. 새 분모가 0이 아닐 조건은 $q,r,s$가 모두 0이 아닐 조건과 정확히 같다.

{\bfseries\color{Deep}명제 A.4.} 기호열과 출력 부호열이 주어지면 이 변환의 약분 전 분모에서 각 입력이 나타나는 횟수와 제수의 끝 목록은 서로를 정한다.

{\bfseries\color{Deep}증명.} 깊이 $k$인 입력의 분자와 분모 출현 횟수를 $u_k,v_k$라 두자. 곱셈이나 나눗셈의 왼쪽에서는 두 횟수가 보존된다. 오른쪽 제수 $r/s$ 속에 있으면 $s^2$에서 $2v_k$번, $rs$에서 $u_k+v_k$번 나타나므로

\deqn{(u_0,v_0)=(1,0),\qquad
(u_{k+1},v_{k+1})=(2v_k,u_k+v_k).}

따라서 $u_k+2v_k$는 한 겹마다 두 배가 되고 $u_k-v_k$는 부호가 뒤집힌다. 두 수가 처음에 모두 1이므로

\deqn{u_k+2v_k=2^k,\qquad u_k-v_k=(-1)^k,\qquad
v_k=\frac{2^k-(-1)^k}{3}.}

분모에서 $x_i$가 나온 횟수를 $m_i$라 하면 $2^{k_i}=3m_i+s_i$다. 이로부터 깊이를 구하면

\deqn{c_i=k_i+d_i-k_{i+1}\quad(i<n),\qquad c_n=k_n}

으로 도착 수를 얻는다. 매번 늦게 연 제수부터 그 수만큼 닫으면 끝 목록을 복원한다. 거꾸로 끝 목록에서 각 입력을 포함하는 구간 수를 세면 $k_i$와 $v_{k_i}$를 차례로 얻는다. $\square$

두 횟수의 점화식에서 $u_k$를 없애면 $v_{k+2}=v_{k+1}+2v_k$를 얻는다. $v_0=0$, $v_1=1$에서 시작하므로 분모의 횟수는 \href{https://oeis.org/A001045}{야콥스탈 수} $0,1,1,3,5,11,\ldots$다. 분자까지 기록했다면

\deqn{u_k=\frac{2^k+2(-1)^k}{3},\qquad k=\log_2(u_k+2v_k)}

에서 출력 부호 없이도 깊이를 알아낸다. 분모의 횟수만 남길 때는 깊이 1과 2에서 모두 1을 얻는다. 예컨대 $(a/b)/c$와 $a/(b/c)$의 분모는 모두 $bc$다. 두 식에서 $c$의 지수 부호가 다르므로 $3m_i+s_i$가 이 차이를 되살린다. 두 펌프 식에서는 거꾸로 부호열이 $(+,-,+,-)$로 같고 분모에서 $d$가 나타나는 횟수가 다르다.

\begin{datatable}
\begin{longtable}{@{}>{\RaggedRight\arraybackslash}p{50.03pt}>{\RaggedRight\arraybackslash}p{110.38pt}>{\RaggedRight\arraybackslash}p{92.26pt}>{\RaggedRight\arraybackslash}p{88.99pt}>{\RaggedRight\arraybackslash}p{88.99pt}@{}}
\toprule
\rowcolor{Pale} {\sffamily\bfseries\color{Deep}식} & {\sffamily\bfseries\color{Deep}변환한 분수} & {\sffamily\bfseries\color{Deep}분모의 횟수} & {\sffamily\bfseries\color{Deep}깊이} & {\sffamily\bfseries\color{Deep}도착 수} \\
\midrule\endhead
$L$ & $ac^2/(bcd)$ & $(0,1,1,1)$ & $(0,1,2,1)$ & $(0,0,2,1)$ \\
\addlinespace[1.5pt]
$R$ & $ac^2d^2/(bcd^3)$ & $(0,1,1,3)$ & $(0,1,2,3)$ & $(0,0,0,3)$ \\
\bottomrule
\end{longtable}
\end{datatable}

마지막 인수 $d$에서 $3m_4+s_4$는 각각 2와 8이다. 깊이가 1과 3으로 갈리므로 바로 앞의 $c$에서 닫힌 제수는 $L$에서 두 개, $R$에서 0개다. \inpaper{ko:sec1}{§1}에서 펌프와 현장 수를 함께 바꾸어 읽은 차이를 여기서는 분모에 남은 $d$의 횟수로 읽었다.

\disub{ko:secA.6}{A.6 같은 부분함수를 가장 얕은 깊이로 나타내는 식}{A.6 같은 부분함수를 가장 얕은 깊이로 나타내는 식}

펌프 식에서 $d$는 $L$의 제수 한 겹, $R$의 제수 세 겹에 들어간다. 다른 인수의 깊이를 늘리지 않고도 $d$의 깊이를 한 겹으로 낮출 수 있다. 인수의 순서까지 바꾸면 이렇게 모든 인수를 동시에 가장 얕은 자리에 놓는 식이 몇 개일까?

{\bfseries\color{Deep}명제 A.5.} 서로 독립인 인수 $n\ge2$개를 한 번씩 써서 나눗셈만으로 나타낼 수 있는 실수 부분함수를 고정하자. 지수가 음인 인수가 $r$개이면 인수별 깊이를 동시에 최소화한 식은 순서를 자유롭게 정할 때 $r(n-2)!$개다.

{\bfseries\color{Deep}증명.} 순수 나눗셈에서는 첫 자리만 깊이가 0이다. 나머지를 모두 1로 두고 한 인수를 0으로 바꾸어도 계산이 가능한 자리를 찾으면 첫 인수가 정해진다. 둘째 자리는 깊이가 1이라서 음의 지수를 갖는 인수 중 하나를 골라야 한다.

나머지 인수를 임의로 배열하고 음의 지수가 나올 때마다 새 묶음을 시작하자. 다음 묶음 전까지의 양의 지수들을 같은 묶음에 넣고, 묶음 안에서는 왼쪽부터 나눈다. 첫 인수를 이 묶음들로 차례로 나누면 음의 지수는 깊이 1, 첫 인수 이외의 양의 지수는 깊이 2에서 실현된다. 이는 명제 1.1이 허용하는 가장 작은 깊이들이고 원래 정의역도 보존된다. 둘째 인수를 고르는 방법은 $r$가지이고, 그 뒤에 남은 인수를 늘어놓는 방법은 $(n-2)!$가지다. 각 순서에서 이 깊이들이 도착 수를 정하고, \inpaper{ko:sec4.2}{§4.2}의 닫는 순서가 모든 끝을 정한다. 곱셈이 없으므로 보조정리 4.1에서 나무도 하나뿐이다. $\square$

펌프 식에서는 둘째 자리에 $b$와 $d$ 중 하나를 고른 다음 나머지 두 인수의 순서를 정한다. $r=2$이므로 다음 네 식을 얻는다.

\deqn{(a/(b/c))/d,\qquad (a/b)/(d/c),\qquad
(a/(d/c))/b,\qquad (a/d)/(b/c).}

순서 $a,b,c,d$를 지키면 첫 식 $L$만 남는다. 이번에는 그 순서 안에서 $R$을 $L$로 옮기는 과정을 곱셈이 섞인 식까지 넓혀 보자.

\disub{ko:secA.7}{A.7 기호열을 그대로 두고 괄호를 옮기는 네 등식}{A.7 기호열을 그대로 두고 괄호를 옮기는 네 등식}

{\bfseries\color{Deep}정리 A.6.} 인수의 순서와 각 간격의 연산을 고정하자. 두 괄호식이 같은 실수 부분함수를 나타낼 필요충분조건은 다음 네 등식을 양방향으로 유한 번 적용하여 한쪽에서 다른 쪽으로 갈 수 있는 것이다. 대문자 하나에는 임의의 부분식을 넣을 수 있다.

\deqn{\begin{aligned}
(1)\quad &(AB)C=A(BC),\\
(2)\quad &(AB)/C=A(B/C),\\
(3)\quad &A/(B/(C/D))=(A/(B/C))/D,\\
(4)\quad &A/((B/(C/D))E)=(A/(B/C))/(DE).
\end{aligned}}

{\bfseries\color{Deep}증명.} 각 자리의 부분식이 모두 정의된 입력에서 (1)은 항상, (2)는 $C\ne0$일 때, (3)은 $BCD\ne0$일 때 양변이 함께 정의되고 값이 같다. (4)의 양변은 $BCDE\ne0$일 때에만 성립하며 값은 $AC/(BDE)$다. 따라서 어느 등식을 써도 전체의 정의역과 값이 보존된다.

{\bfseries\color{Deep}깊이가 같은 경우.} (1), (2)를 오른쪽에서 왼쪽으로 쓰면 곱의 오른쪽에 있던 연산 하나가 밖으로 나온다. 모든 곱의 오른쪽 자식이 갖는 잎 수의 합은 매번 $C$의 잎 수만큼 줄며 각 잎의 깊이는 그대로다. 이 과정을 마치면 모든 곱의 오른쪽 자식이 한 잎이다. 깊이열에서 \inpaper{ko:sec4.2}{§4.2}에 따라 나눗셈의 끝을 얻으므로, 남는 나무는 \inpaper{ko:sec4.4}{§4.4}의 작은 대표 하나다.

{\bfseries\color{Deep}한 자리의 깊이를 낮출 수 있는 순서.} 두 깊이열의 좌표별 최솟값을 $k^*$라 하자. 두 열은 모두

\deqn{k_1=0,\qquad d_i\le k_{i+1}\le k_i+d_i}

를 만족하고 $k^*$도 이 부등식을 만족한다. 같은 실수 부분함수를 주므로 깊이가 다른 자리는 양쪽 모두 양수이고 홀짝이 같다. 오른쪽부터 각 자리의 깊이를 두 겹씩 낮춰 $k_i^*$에 맞춘다. 낮춘 깊이는 왼쪽 이웃이 정한 하한 $d_{i-1}$ 이상이고, 오른쪽 이웃은 이미 $k_{i+1}^*\le k_i^*+d_i$이므로 줄이는 도중에도 부등식이 성립한다.

{\bfseries\color{Deep}두 겹을 옮기는 등식.} $x=x_i$의 깊이를 두 겹 낮추려면 $x$ 뒤에서 닫던 두 제수를 바로 앞으로 옮겨야 한다. 실제로 $c_i$가 2 줄고 $c_{i-1}$이 2 늘며, $i=n$일 때도 $c_n=k_n$이므로 같다. 매 단계 앞에서 (1), (2)로 작은 대표를 택하자. $\mathcal W[z]$는 $z$에 오른쪽 부분식을 차례로 곱하거나 나눈 식으로, 덧붙인 연산이 없으면 $z$다. 예컨대 $\mathcal W[z]=((z/E)F)/G$로 쓸 수 있다.

$x$ 앞이 나눗셈이면 $x$에서 닫는 가장 안쪽 두 제수는 $x$와 $C/x$다. 그 다음 제수를 닫을 때까지 이어지는 연산을 $\mathcal W$로 모으면 필요한 이동은

\deqn{P/\mathcal W[B/(C/x)]\ \longleftrightarrow\ (P/(B/C))/\mathcal W[x]}

이다. 오른쪽의 $x$는 새로 여는 제수의 첫 잎이 되고 $B,C$가 속한 두 제수는 그 앞에서 끝난다. 이 이동을 만들려면 먼저 (3)을 거꾸로 써서

\deqn{(B/(C/x))/E=B/(C/(x/E))}

와 같이 첫 곱셈 전의 나눗셈들을 $x$ 쪽에 모은다. 그 결과를 $X$라 하자. 곱이 없으면 $P/(B/(C/X))$에 (3)을 적용한다. 곱이 남으면 (1), (2)로 첫 곱셈 뒤를 한 식 $Y$로 모아 $P/((B/(C/X))Y)$에 (4)를 적용한다. 두 경우 모두 오른쪽의 제수는 $\mathcal W[x]$와 (1), (2)로 이어진다.

$x$ 앞이 곱셈이면 깊이를 낮춘 뒤에도 양수이므로 두 제수를 더 닫고도 바깥 제수가 남는다. 작은 대표에서 $x$가 바로 앞의 식 $C$에 곱해져 있으므로 이동은

\deqn{P/\mathcal W[A/(B/(Cx))]\ \longleftrightarrow\
P/\mathcal W[(A/(B/C))x]}

가 된다. 왼쪽에는 방금 보인 이동에서 $x$ 대신 $Cx$를 넣어 $(P/(A/B))/\mathcal W[Cx]$를 얻는다. (1), (2)로 $\mathcal W[Cx]=C\cdot\mathcal W[x]$이다. 오른쪽에서도 (1), (2)로 $\mathcal W$의 연산을 $x$에 모으면 $P/((A/(B/C))\mathcal W[x])$가 되고, (4)를 쓰면 같은 식에 이른다. 어느 이동을 쓰든 깊이가 달라지는 잎은 $x$ 하나이고 그 깊이는 두 겹 줄어든다. 양쪽을 $k^*$까지 옮겨 같은 작은 대표를 얻은 뒤 한쪽 과정을 거꾸로 이으면 된다. $\square$

{\bfseries\color{Deep}한 번에 몇 자리가 필요한가.} 한 단계의 크기는 등식에 대입할 부분식의 수로 잰다. 네 자리 이하에서는 깊이의 차이가 생겨도 마지막 자리가 1과 3인 경우뿐이다. 깊이 3에는 세 간격 모두 나눗셈이어야 하므로 이때는 (3)으로 충분하고, 깊이가 같으면 (1), (2)로 충분하다. 그런데 (4)의 왼쪽에서 각 문자를 낱인수로 두면 (1)–(3)의 어느 쪽도 부분식으로 나타나지 않는다. 따라서 각 단계가 독립된 실수 부분함수의 등식이어야 한다면 (4)의 왼쪽에 적용할 수 있는 첫 이동부터 다섯 자리가 필요하다.

한편 바깥 연산이 이미 제외하는 입력에서는 부분식의 정의 여부가 달라져도 전체 식의 정의역이 유지될 수 있다. 이를 이용하면 네 자리로도 충분하다. (4)의 왼쪽 제수 $(B/(C/D))E$를 $B/(C/(DE))$로 바꾸고 (3)을 적용하면 된다. $B=C=D=1$, $E=0$에서 바꾸기 전 제수는 0이고 바꾼 뒤에는 정의되지 않지만 바깥 나눗셈은 양쪽 모두 막힌다. 전체의 정의역은 여전히 $BCDE\ne0$이다. 세 자리로는 순수 나눗셈의 $L,R$도 잇지 못한다. 세 자리의 두 결합 $(A/B)/C$와 $A/(B/C)$는 $A=B=1$, $C=2$에서 값이 다르다. 각 자리를 독립적으로 이 값에 맞출 수 있고 양수인 나머지 입력을 고정하면 바깥의 곱셈과 나눗셈은 이 차이를 보존한다. 그러므로 세 자리 이동은 전체값을 바꾸게 된다.

\disub{ko:secA.8}{A.8 정렬 전 순열에서 실험 횟수를 읽는 법}{A.8 정렬 전 순열에서 실험 횟수를 읽는 법}

정리 A.3에 따르면 정렬 결과에서 312를 찾는 순간 한 회 이상 실험해야 한다는 것을 안다. 정확한 횟수까지 알려면 무엇을 더 살펴야 할까? 순수 나눗셈에서 $s_2,\ldots,s_n$만 읽고, $2\le i<n$에서 $s_i\ne s_{i+1}$이면 $i$를 전환 위치라 하자. \inpaper{ko:sec9.1}{§9.1}에서 길이가 1로 확정된 간선을 빼고 남긴 출발점은 정확히 전환 위치에서 1씩 뺀 번호들이다.

전환이 한 번 이하이면 $\tau(s)=0$이다. 두 번이면 전환 위치를 $a<b$라 할 때 두 출발점 $u=a-1$, $v=b-1$의 공통 끝이 $b$부터 $n$까지 움직인다. 세 번째 전환 $c$가 있으면 $w=c-1$이 추가된다. 마지막 자리 전까지는 짝수 개씩 닫히므로 한 쌍만 일찍 닫을 수 있다. 늦게 연 순서대로 닫으면 $j=e_v$에 따라

\deqn{(e_u,e_v,e_w)=
\begin{cases}
(j,j,n)& b\le j<c,\\
(n,j,j)& c\le j\le n
\end{cases}}

을 얻는다. 위 식에서는 $j=n$을 둘째 줄에 한 번만 적었다. 이때 세 끝이 모두 $n$이므로 각 쌍의 공통 끝 후보를 셀 때는 두 쌍 모두에 $n$을 포함한다. 정리 B.3의 삼진 주소 구성과 공통 끝 하한을 적용하면

\deqn{\begin{aligned}
\tau(s)&=\lceil\log_3(n-b+1)\rceil &&\text{두 번 전환},\\
\tau(s)&=\lceil\log_3(1+\max\{c-b,n-c\})\rceil &&\text{세 번 전환}
\end{aligned}}

이다. 두 경우 모두 입력을 미리 정할 수 있고, 적응식으로 바꾸어도 횟수를 더 줄일 수 없다.

\begin{datatable}
\begin{longtable}{@{}>{\RaggedRight\arraybackslash}p{69.18pt}>{\RaggedRight\arraybackslash}p{55.47pt}>{\RaggedRight\arraybackslash}p{63.84pt}>{\RaggedRight\arraybackslash}p{93.89pt}>{\RaggedLeft\arraybackslash}p{71.89pt}>{\RaggedLeft\arraybackslash}p{69.18pt}@{}}
\toprule
\rowcolor{Pale} {\sffamily\bfseries\color{Deep}전환 위치} & {\sffamily\bfseries\color{Deep}출발점} & {\sffamily\bfseries\color{Deep}$j$의 범위} & {\sffamily\bfseries\color{Deep}두 구간의 길이} & {\sffamily\bfseries\color{Deep}끝 목록 수} & {\sffamily\bfseries\color{Deep}최소 횟수} \\
\midrule\endhead
$2,3,4$ & $1,2,3$ & $3$–$7$ & $1,3$ & 5 & 2 \\
\addlinespace[1.5pt]
$2,3,5$ & $1,2,4$ & $3$–$7$ & $2,2$ & 5 & 1 \\
\bottomrule
\end{longtable}
\end{datatable}

첫째 행에서 색칠 $0121200$을 쓰면 $j$ 순서로 $111,001,010,011,011$을 받는다. 마지막 두 후보는 $0120010$에서 $001,011$로 갈린다. 둘째 행은 $0112120$ 한 번으로 $101,111,001,010,011$을 받는다. A.1의 혼합식까지 함께 보면 괄호식이 다섯 개씩이어도 필요한 횟수는 2회, 1회, 0회로 갈린다.

이제 정리 A.3의 순열 $\pi=\Phi_n(\mathcal A)$에서 처음으로 이웃한 두 항이 증가하는 쌍을 $(\ell,M)$이라 하자. 전환이 두세 번인 경우에 이 쌍이 존재하며 $\ell$은 정렬 결과의 첫 표지다. 실제로 같은 부호가 $h$번 이어질 때마다 경로에

\deqn{UU(DU)^{h-1}=U(UD)^{h-1}U}

가 붙는다. 마지막 상승을 비트 1로 떼고 짝 없는 상승에서 자르면 한 구간에서 빈 조각과 $(UD)^{h-1}$이 나온다. 이 두 조각을 묶은 나무는 꼭짓점 $h$개인 오른쪽 사슬이다. 첫 사슬의 끝 잎에 새 부모를 붙여 중위 순서로 읽으면 새 부모의 조상들이 내림차순으로 나온 뒤 왼쪽 잎 $\ell$과 새 부모 $M$이 첫 상승을 이룬다.

두 번 전환하면 세 사슬의 길이는 $(h_1,h_2,h_3)=(a-1,b-a,n-b)$이다. A.4에서 만든 오른쪽 나무 $S$는 뿌리 왼쪽에 $h_2-1$개, 오른쪽에 $h_3$개의 꼭짓점을 둔다. 표시점은 후위 순서로 $h_2-1+h_3$번째이므로 $\ell=h_2+h_3+1$이다. 중위 순서의 맨 끝 잎은 $S$에서 후위 순서로 $h_2$번째여서 $\pi_n=h_2$다. 따라서 $\ell-\pi_n=n-b+1$이다.

세 번 전환하면 사슬 길이는 $(a-1,b-a,c-b,n-c)$이다. $S$의 뿌리에서 오른쪽으로 한 번, 왼쪽으로 한 번 내려가면 표시점에 닿는다. 후위 순서로 $h_2-1+h_4$번째이므로 $\ell=h_2+h_4+1$이고, 새 부모는 $M=h_2+h_3+h_4+2$다. 중위 순서에서 $M$과 $S$의 뿌리 $M-1$ 사이에는 $h_2-1$개가 들어간다. 두 표지의 자리 번호 차의 절댓값을 $d$라 하면 $d=h_2$이므로

\deqn{c-b=M-1-\ell,\qquad n-c=\ell-d-1.}

그렇다면 정렬 결과에도 횟수까지 남아 있을까? 첫째 행은 그대로 두고 둘째 행의 전환 위치를 바꾸어 두 순열의 정렬 결과를 맞춰 보자.

\begin{datatable}
\begin{longtable}{@{}>{\RaggedRight\arraybackslash}p{70.89pt}>{\RaggedRight\arraybackslash}p{71.87pt}>{\RaggedRight\arraybackslash}p{71.87pt}>{\RaggedLeft\arraybackslash}p{41.87pt}>{\RaggedRight\arraybackslash}p{96.05pt}>{\RaggedLeft\arraybackslash}p{70.89pt}@{}}
\toprule
\rowcolor{Pale} {\sffamily\bfseries\color{Deep}전환 위치} & {\sffamily\bfseries\color{Deep}$\pi$} & {\sffamily\bfseries\color{Deep}$\mathcal S(\pi)$} & {\sffamily\bfseries\color{Deep}$d$} & {\sffamily\bfseries\color{Deep}두 구간의 길이} & {\sffamily\bfseries\color{Deep}최소 횟수} \\
\midrule\endhead
$2,3,4$ & $5763214$ & $5123467$ & 1 & $1,3$ & 2 \\
\addlinespace[1.5pt]
$2,4,5$ & $5716324$ & $5123467$ & 2 & $1,2$ & 1 \\
\bottomrule
\end{longtable}
\end{datatable}

정렬 전에는 첫 상승이 모두 $(5,7)$이지만 둘째 행에서만 7과 6 사이에 1이 있다. 이 행의 네 후보는 색칠 $0001120$에서 출발점 $1,3,4$의 응답이 $j=4,5,6,7$ 순서로 $111,010,011,001$이어서 한 번에 갈린다. 두 순열을 정렬하면 모두 $5123467$이 된다. 한 회와 두 회를 가르던 7과 6의 자리 차이는 정렬 전 순열에 남아 있다.

\diheading{ko:secB}{부록 B 네 출발점의 구별이 서로 충돌하는 경우}{부록 B}{\textcolor{Teal}{부록 B}\quad 네 출발점의 구별이 서로 충돌하는 경우}

\inpaper{ko:sec9}{§9}의 여섯 인수에서는 앞쪽 끝을 구별하는 데 쓴 자리가 뒤쪽 끝을 구별할 때 출발점으로 다시 쓰였다. 이 제약이 여러 회에 걸쳐 어떻게 이어지는지 보려면 먼저 네 출발점의 끝이 어느 자리에서 함께 움직일 수 있는지 알아야 한다.

\disub{ko:secB.1}{B.1 네 끝의 세 가지 꼴}{B.1 네 끝의 세 가지 꼴}

부호로 확정한 길이 1의 간선과 마지막 간선을 덜어 낸 순수 나눗셈에서 남은 출발점이 $a<b<c<h$라고 하자. 구간과 그 길이를

\deqn{X=(b,c],\qquad Y=(c,h],\qquad Z=(h,n],
\qquad (P,Q,R)=(c-b,h-c,n-h)}

로 둔다. $P,Q\ge1$이고 $h\le n-2$이므로 $R\ge2$다. $n$ 앞에서는 매번 짝수 개씩 닫힌다. 네 간선 중 마지막에 닫히는 수도 짝수다. 따라서 두 간선씩 공통 끝을 갖거나 네 간선이 한꺼번에 닫힌다.

\begin{datatable}
\begin{longtable}{@{}>{\RaggedRight\arraybackslash}p{60.74pt}>{\RaggedRight\arraybackslash}p{129.53pt}>{\RaggedRight\arraybackslash}p{135.40pt}>{\RaggedLeft\arraybackslash}p{112.17pt}@{}}
\toprule
\rowcolor{Pale} {\sffamily\bfseries\color{Deep}꼴} & {\sffamily\bfseries\color{Deep}$(e_a,e_b,e_c,e_h)$} & {\sffamily\bfseries\color{Deep}허용 범위} & {\sffamily\bfseries\color{Deep}목록 수} \\
\midrule\endhead
A & $(x,x,z,z)$ & $x\in X,\ z\in Z$ & $PR$ \\
\addlinespace[1.5pt]
B & $(u,y,y,u)$ & $y\in Y,\ u\in Z$ & $QR$ \\
\addlinespace[1.5pt]
C & $(u,u,v,v)$ & $u,v\in Z,\ v\le u$ & $R(R+1)/2$ \\
\bottomrule
\end{longtable}
\end{datatable}

$c$까지 한 쌍이 닫히면 먼저 연 두 간선이므로 A다. 그렇지 않고 $h$까지 한 쌍이 닫히면 $b,c$에서 연 두 간선이므로 B다. 넷이 모두 열린 뒤에는 $c,h$에서 연 두 간선이 먼저 닫히거나 넷이 함께 닫히므로 C다. 거꾸로 표의 모든 목록은 교차 없이 주어진 도착 홀짝을 실현한다.

뒤 두 끝을 $h+1$로 고정하면 A와 C에서 앞 두 끝이 $X\cup Z$의 어느 자리에도 함께 닿을 수 있다. 바깥 두 끝을 $u\in Z$로 고정하면 B와 C에서 가운데 두 끝이 $Y\cup\{u\}$의 어느 자리에도 함께 닿을 수 있다. \inpaper{ko:sec9.1}{§9.1}에서 $H_0=X\cup(Z\setminus\{n\})$, $H_1=Y$이므로 이 두 경우가 주는 최대치 $\kappa=\max(P+R,Q+1)$를 넘는 쌍은 없다.

\disub{ko:secB.2}{B.2 끝 두 개가 마지막까지 같은 기록을 보낼 때}{B.2 끝 두 개가 마지막까지 같은 기록을 보낼 때}

한 쌍의 공통 끝을 가르는 데 필요한 횟수로 두 쌍을 함께 가를 수 있을까? 다음 네 종류의 목록을 모두 가르려고 하면 한 쌍에 필요한 구별을 확보할 때마다 다른 두 목록이 같은 응답을 보내는 갈래가 남는다.

{\bfseries\color{Deep}정리 B.1.} $q\ge1$이고 $h$ 뒤에서 $3^q-1$개의 자리를 뽑은 집합을 $T$, 그 최솟값을 $w$라 하자. 다른 모든 끝을 고정하고 $t\in T$에 대하여 다음 네 종류의 목록이 후보로 들어 있으면 적응식 실험 $q$회로는 전부 가릴 수 없다.

\deqn{\begin{aligned}
 A_t&=(c,c,t,t), & P_t&=(t,t,w,w),\\
 B_t&=(t,h,h,t), & D_t&=(t,t,t,t).
\end{aligned}}

{\bfseries\color{Deep}증명.} 반대로 모든 후보를 $q$회 안에 가르는 설계가 있다고 가정하고 $M=3^{q-1}$로 둔다. 두 출발점의 공통 끝만 움직이는 가족에서는 한 회에 많아야 세 갈래가 생긴다. 따라서 그 가족에서 첫 응답이 같은 목록은 남은 실험으로 구별할 수 있는 $M$개를 넘을 수 없다.

먼저 $A_w$와 모든 $P_t$를 비교한다. 뒤 두 끝은 $w$이고 앞 두 끝은 $c$ 또는 $t$다. $A_w$가 든 갈래에는 $P_t$가 많아야 $M-1$개 들어간다. 특히 $c$와 같은 색인 $t$도 많아야 $M-1$개다.

따라서 $c$와 색이 다른 $t$가 적어도 $2M$개다. 이 자리들에 대한 $A_t$에서는 앞 두 응답이 고정되고 셋째 응답은 1이다. 넷째 응답으로 나뉜 두 갈래가 각각 많아야 $M$개씩을 맡으므로 두 갈래 모두 정확히 $M$개다. 그중 넷째 응답이 0인 $M$개의 자리는 $h$와 같은 색이다. 그 집합을 $U$라 하자. $t\in U$인 $B_t,D_t$에서는 네 끝의 색이 모두 $h$의 색이므로 이 목록들은 전부 같은 응답을 보낸다.

이제 $r$회가 남고 $|U|=3^r$이며 $t\in U$인 $B_t,D_t$가 한 갈래에 있다고 하자. $r>0$이면 새 색칠에서 $B_t$만 먼저 본다. 첫째와 넷째 끝만 함께 움직이므로 한 응답에는 $3^{r-1}$개까지 들어간다. $h$와 다른 색인 $t$는 넷째 응답이 1로 정해지고 첫째 응답으로만 갈린다. 따라서 $h$와 색이 같은 $t$가 적어도 $3^{r-1}$개 남는다. 그만큼을 택하면 다시 모든 $B_t,D_t$가 한 응답을 보낸다. 이 갈래를 따라 $r=0$에 이르면 한 자리 $t$에서 서로 다른 $B_t,D_t$가 함께 남는다. $\square$

각 단계에서 그 갈래에 주어진 새 색칠에 맞추어 $U$를 다시 줄였으므로, 첫 응답을 보고 다음 색칠을 바꾸는 설계에도 같은 하한이 적용된다. 남은 출발점이 네 개이면 $R\ge3^q-1$일 때 B.1의 표에 필요한 네 가족이 모두 들어 있다.

{\bfseries\color{Deep}따름정리 B.2.} $n\ge6$에서 출발점 $1,2,3,4$만 남은 부류는

\deqn{\kappa=n-3,\qquad \tau(s)=\lceil\log_3(n-2)\rceil}

을 만족한다.

{\bfseries\color{Deep}증명.} $P=Q=1$, $R=n-4$이므로 $\kappa=n-3$이다. $d=\lceil\log_3(n-3)\rceil$일 때 $n-3<3^d$이면 공통 끝의 하한만으로 충분하다. $n-3=3^d$이면 정리 B.1에서 $d$회가 배제된다.

상한에는 미리 정한 실험을 쓸 수 있다. $q=\lceil\log_3(n-2)\rceil$로 두고 1·3번에는 전부 0인 길이 $q$의 주소를, 2·4번에는 전부 1인 주소를 준다. 나머지 $n-4$자리에는 이 둘을 제외한 서로 다른 삼진 주소를 준다. 한 회에 한 자릿수를 색으로 쓴다. 1번 응답이 내내 0이면 A, 2번 응답이 내내 0이면 B, 둘 다 아니면 C다. A의 뒤 쌍, B의 바깥 쌍, C의 앞 쌍과 뒤 쌍의 출발색은 순서대로 0과 1이다. 응답 $01,10,11$에서 각각 끝색 $0,1,2$를 읽는다. $\square$

$d\ge2$이면 \inpaper{ko:sec9.4}{§9.4}와 같은 길이와 $\kappa$에서 출발점이 네 개 남고 $d$회로 풀리는 또 다른 부류를 만들 수 있다. $K=3^d$, $n=K+3$으로 두고 $(a,b,c,h)=(1,2,K,K+1)$을 택한다. 이때 $\kappa=K$이다. $a,c$에는 전부 0인 주소를, $b,h$에는 전부 1인 주소를 준다. $Z$의 두 자리에는 첫 숫자가 0이면서 전부 0은 아닌 서로 다른 주소를 준다. $X$에는 $c$의 주소를 포함하여 $Z$에 쓰지 않은 나머지 주소를 채운다.

{\bfseries\color{Deep}둘째 출발점의 응답이 매회 0이고 첫째 출발점의 첫 응답도 0인 경우가 정확히 B다.} 실제로 B에서는 $y=h$이고 $u\in Z$이다. A와 C에서 둘째 응답이 내내 0이려면 앞 쌍의 공통 끝이 전부 1인 주소를 가져야 하므로 첫째 응답은 1로 시작한다. A와 C는 앞 쌍의 주소가 $X,Z$ 중 어디에 속하는지를 보고 구분하고 뒤 쌍으로 나머지 끝을 읽는다. B는 바깥 쌍으로 $u$를 읽는다. 둘째 출발점만 보면 A가 섞일 수 있다. 예컨대 $d=2$에서 $X$의 4번에 주소 $11$을 주면 $(4,4,11,11)$도 둘째 출발점에서 두 번 모두 0을 보낸다.

\disub{ko:secB.3}{B.3 한 번에 풀리는 모든 부류}{B.3 한 번에 풀리는 모든 부류}

{\bfseries\color{Deep}정리 B.3.} 순수 나눗셈에서 잔류 출발점 수가 $t$일 때 다음이 성립한다.

\deqn{\tau(s)\le1\quad\Longleftrightarrow\quad t\le3\ \text{이고}\ \kappa\le3.}

특히 $t\le3$이면 항상 $\tau(s)=\lceil\log_3\kappa\rceil$이다.

{\bfseries\color{Deep}증명.} $t\ge4$일 때 처음 네 출발점을 $a<b<c<h$라 하고 $T=\{h+1,n\}$으로 둔다. 뒤의 출발점은 전부 $n$에 닫는다. 이들이 $h+1$보다 앞에서 열리지 않으므로 정리 B.1의 네 가족과 교차하지 않는다. $q=1$인 경우를 적용하면 한 회로 부족하다. $\kappa>3$일 때에도 \inpaper{ko:sec9}{§9}의 공통 끝 하한으로 한 회가 배제된다.

$t\le1$은 실험이 필요 없고 $t=2$는 공통 끝을 삼진 주소로 읽는다. $t=3$일 때 출발점을 $a<b<c$라 하면 가능한 세 끝은

\deqn{(x,x,n)\quad(b<x\le c),\qquad
(n,y,y)\quad(c<y\le n)}

이다. 따라서 $\kappa=\max(c-b+1,n-c)$다. $d=\lceil\log_3\kappa\rceil$로 두고 $a,b,c,n$에 각각 길이 $d$로 0, 1, 2, 0을 반복한 주소를 준다. $(b,c]$에는 전부 0인 주소를 제외하고, $(c,n]$에는 그 주소를 포함하여 각 구간 안에서 중복 없이 채운다. $a$의 응답이 매회 0이면 둘째 꼴이고, 한 번이라도 1이면 첫째 꼴이다. 각 꼴에서 함께 움직이는 두 끝의 출발색은 서로 다르므로 응답으로 공통 끝의 주소를 읽는다. $\square$

$\kappa\le3$이면 \inpaper{ko:sec9.1}{§9.1}의 압축 길이는 7 이하다. 압축 뒤 출발점은 1, 2에서 시작하고 나머지는 $3,\ldots,n'-2$에서 고른다. 네 개 이상을 남기면서 $\kappa\le3$인 경우는 길이 6의 $(1,2,3,4)$와 길이 7의 $(1,2,3,5)$, $(1,2,3,4,5)$다. 색 이름만 다른 색칠을 하나로 세어 모든 색칠을 조사했다. 다음 표에서 각 부류의 목록 수와 한 회에 얻을 수 있는 서로 다른 기록의 최대 개수를 비교한다.

\begin{datatable}
\begin{longtable}{@{}>{\RaggedLeft\arraybackslash}p{75.71pt}>{\Centering\arraybackslash}p{71.74pt}>{\RaggedLeft\arraybackslash}p{51.51pt}>{\RaggedLeft\arraybackslash}p{108.32pt}>{\RaggedLeft\arraybackslash}p{123.37pt}@{}}
\toprule
\rowcolor{Pale} {\sffamily\bfseries\color{Deep}압축 길이 $n'$} & {\sffamily\bfseries\color{Deep}잔류 출발점} & {\sffamily\bfseries\color{Deep}목록 수} & {\sffamily\bfseries\color{Deep}한 회의 최대 기록 수} & {\sffamily\bfseries\color{Deep}길이 $n$에서의 부호류 수} \\
\midrule\endhead
6 & $1,2,3,4$ & 7 & 6 & $n-5$ \\
\addlinespace[1.5pt]
7 & $1,2,3,5$ & 9 & 8 & $n-6$ \\
\addlinespace[1.5pt]
7 & $1,2,3,4,5$ & 12 & 10 & $n-6$ \\
\bottomrule
\end{longtable}
\end{datatable}

압축을 풀면 $a_2=n-n'+2$이고 $a_1$은 그 앞에서 자유롭게 고른다. 나머지 출발점이 정해지면 도착 수의 홀짝에서 부호열도 정해진다. 따라서 $n\ge6$에서 공통 끝이 세 곳 이하면서 두 회가 필요한 부호류는 $(n-5)+2(n-6)=3n-17$개다.

\disub{ko:secB.4}{B.4 가운데 구간을 모두 써야 하는 경우}{B.4 가운데 구간을 모두 써야 하는 경우}

$R$이 정리 B.1의 문턱에 못 미쳐도 가운데 두 출발점 때문에 한 번이 더 들 수 있다. 다음 두 부호류의 길이는 모두 19다.

\begin{datatable}
\begin{longtable}{@{}>{\RaggedRight\arraybackslash}p{113.48pt}>{\RaggedRight\arraybackslash}p{105.79pt}>{\RaggedLeft\arraybackslash}p{61.37pt}>{\RaggedLeft\arraybackslash}p{83.76pt}>{\RaggedLeft\arraybackslash}p{66.24pt}@{}}
\toprule
\rowcolor{Pale} {\sffamily\bfseries\color{Deep}남은 출발점} & {\sffamily\bfseries\color{Deep}$(P,Q,R)$} & {\sffamily\bfseries\color{Deep}$\kappa$} & {\sffamily\bfseries\color{Deep}목록 수} & {\sffamily\bfseries\color{Deep}횟수} \\
\midrule\endhead
$1,9,11,12$ & $(2,1,7)$ & 9 & 49 & 2 \\
\addlinespace[1.5pt]
$1,2,4,12$ & $(2,8,7)$ & 9 & 98 & 3 \\
\bottomrule
\end{longtable}
\end{datatable}

둘째 줄에서 $u\in Z$를 고정하면 $(u,y,y,u)$의 가운데 두 끝은 $Y\cup\{u\}$의 아홉 자리를 돈다. 두 번에 가리려면 첫 실험이 이를 세 곳씩 세 갈래로 나누어야 한다. $Y$의 여덟 곳은 $3,3,2$로 나뉘고, 어느 $u$든 두 곳만 든 갈래를 채워야 한다. 따라서 $Z$ 일곱 곳은 모두 $b,c$에서 같은 응답을 보낸다. 이제 $(u,u,13,13)$의 $u$를 바꾸면 첫 실험에서 $a$의 응답만 변할 수 있다. 두 회로 가릴 수 있는 수는 $2\cdot3=6$에 그친다.

{\bfseries\color{Deep}명제 B.4.} $q\ge1$이고 $Q=3^q-1$이면 $q$회에 복원하기 위해 $R\le3^{q-1}$이어야 한다.

{\bfseries\color{Deep}증명.} 귀납을 위해 $Y$에서 $h$를 포함하는 임의의 부분집합 $Y'$와 $Z$의 임의의 부분집합 $U$를 택한다. $y\in Y'$, $u,v\in U$, $v\le u$로 제한한 B와 C만 고려한다. $|Y'|=3^q-1$일 때 이 가족을 $q$회에 가릴 수 있으면 $|U|\le3^{q-1}$임을 보인다. 두 집합이 연속한 자리들로 이루어질 필요는 없다.

$M=3^{q-1}$로 놓고 $|U|>M$이라 가정하자. 각 $u$에서 $Y'\cup\{u\}$를 가운데 쌍의 끝으로 쓰면 앞과 같은 이유로 $Y'$는 $M,M,M-1$개로 나뉜다. 세 응답쌍 가운데 $Y'$에서 $M-1$번 나타나는 응답쌍을 고른다. $Y'$에서 그 응답쌍을 내는 자리들의 집합을 $Y''$라 하자. 어느 $u\in U$를 더해도 그 응답쌍이 $M$번 나타나야 하므로 $u$에서 그 응답쌍이 나온다. 이제 $u=\max U$로 놓고 C의 $v$를 바꾸면 $c$의 응답은 고정된다. $|U|>M$이므로 $h$의 응답은 두 가지가 모두 나와야 한다. 따라서 $U$에 $h$와 같은 색인 자리가 있고 $h\in Y''$이다. $q=1$이면 $Y''$가 비어 있어 모순이다.

$q>1$이면 $U$를 $a,h$에서의 응답에 따라 많아야 세 집합으로 나눈다. 각 집합 $U'$에서 $u,v\in U'$, $y\in Y''$로 제한한 B와 C는 모두 같은 첫 응답을 낸다. $|Y''|=3^{q-1}-1$이고 $h\in Y''$이므로 귀납 가정에 의해 $|U'|\le3^{q-2}$다. 따라서 $|U|\le3\cdot3^{q-2}=M$이 되어 모순이다. $\square$

\disub{ko:secB.5}{B.5 두 회에 대한 224가지 판정}{B.5 두 회에 대한 224가지 판정}

{\bfseries\color{Deep}정리 B.5.} 잔류 출발점이 네 개이고 $\kappa\le9$인 순수 나눗셈에서 다음 두 부등식을 모두 만족하면 $\tau(s)=2$, 그 밖에는 $\tau(s)=3$이다.

\deqn{R\le7,\qquad Q+[P+R=9]\le\min(8,11-R).}

{\bfseries\color{Deep}컴퓨터 보조 증명.} 정리 B.3으로 한 번은 배제된다. 세 번의 상한은 직접 얻을 수 있다. 첫 회에 $a,b$를 각각 0, 1로, $X,Y,Z$를 각각 0, 1, 2로 칠하면 A, B, C가 차례로 $0111,1011,1111$을 보낸다. 남은 두 회에는 $a,c$에 0, $b,h$에 1을 주고 각 구간 안에서 서로 다른 두 자릿수의 삼진 주소를 준다. $X$ 안의 $c$에는 $00$, $Y$ 안의 $h$에는 $11$을 먼저 배정하면 된다. 각 구간의 크기는 9 이하이고, 세 꼴의 공통 끝마다 출발색이 다른 한 쌍이 있으므로 모든 주소를 읽을 수 있다.

두 번에 풀리는 경우를 가려내기 위해 구간의 길이부터 살피자. $a$와 $b$ 사이의 어느 자리에도 움직이는 끝이 닿지 않는다. $P+R\le9$, $Q\le8$이고 $R\ge2$이므로

\deqn{\sum_{R=2}^8 8(9-R)=224}

가지 조합 $(P,Q,R)$만 보면 된다. 각 조합의 후보는 B.1의 세 행에서 만들고 첫 색칠은 다음과 같이 줄인다.

\begin{enumerate}
\item 네 출발점의 색은 같은 색끼리 모은 집합 분할을 하나씩 쓴다. 다른 자리에는 이들 색과 새 색 하나만 허용한다. 출발색 어느 것과도 같지 않은 두 색은 모든 비교에서 같은 응답을 내기 때문이다.
\item $X$에서 $c$를 제외한 자리는 $a,b$에서만 비교하고, $Y$에서 $h$를 제외한 자리는 $b,c$에서만 비교한다. 각각의 내부 자리를 바꾸면 후보 전체가 같은 방식으로 치환된다. 따라서 각 구간에서 비교 결과를 정렬하여 대표만 취할 수 있다. $Z$에서는 $v\le u$가 쓰이므로 자리 순서를 유지한다.
\item 다른 끝은 모두 고정하고 두 출발점의 공통 끝만 바꾼 후보 네 개가 같은 첫 응답을 보내면 그 색칠을 버린다. 마지막 회에 그 두 출발점에서 나오는 응답쌍은 많아야 세 가지다. 나머지는 같은 첫 응답끼리 나누고 각 갈래에 대해 마지막 한 회로 모든 쌍을 가릴 수 있는지 검사한다. 한 갈래가 실패하면 다음 첫 색칠로 옮긴다. 모든 갈래가 성공한 첫 색칠을 찾거나 첫 색칠을 모두 소진하면 해당 판정이 끝난다.\end{enumerate}

마지막 한 회의 검사는 다음 두 방식으로 수행한다. 첫 방식에서는 출발색을 먼저 정하고 끝색을 하나씩 더한다. 네 끝의 색이 모두 정해진 후보의 응답을 기록하다가 앞선 후보와 같아지면 그 부분 색칠을 버린다. 둘째 방식에서는 정리 9.2에서 $q=1$로 두고 후보쌍마다 구별할 간격과 방향을 택한다. 같은 색이어야 하는 두 자리를 합칠 때 이미 다른 색이어야 하는 두 자리가 합쳐지는 즉시 그 선택을 지운다. 두 방식에서 끝까지 남은 선택은 실제 색칠을 주고, 삭제한 선택은 어떤 완성으로도 모든 쌍을 가를 수 없다.

별도 검산에서는 마지막 회의 색을 정하는 순서를 거꾸로 바꾸었다. 네 출발색의 분할 15가지 중 하나를 고정하고, 각 후보에 서로 다른 네 비트 기록을 배정한다. 어떤 끝자리에 닿는 모든 제수가 배정받은 응답을 동시에 낼 수 있도록 그 자리의 가능한 색을 좁힌다. 출발점과 겹치는 끝자리에는 이미 정한 색만 허용한다. 어느 한 자리의 허용색이 비면 그 기록 배정을 버리고, 끝까지 남으면 각 자리에서 허용색을 하나씩 택한다. 이 방법은 모든 가능한 기록 배정을 조사하므로 실패한 경우의 판정도 대조할 수 있다.

두 방식과 탐색 순서를 달리한 판정, 기록에서 색을 찾는 별도 검산은 224가지 모두에서 일치했다. 앞의 두 방식이 낸 성공 설계를 각각 5,840개 목록에 다시 적용하면 모든 목록이 자기 부류에서 서로 다른 기록을 보낸다. 두 회가 불가능한 44가지에는 3,120개 목록이 속한다.

\begin{datatable}
\begin{longtable}{@{}>{\RaggedRight\arraybackslash}p{52.85pt}>{\RaggedLeft\arraybackslash}p{43.04pt}>{\RaggedLeft\arraybackslash}p{43.04pt}>{\RaggedLeft\arraybackslash}p{43.04pt}>{\RaggedLeft\arraybackslash}p{43.04pt}>{\RaggedLeft\arraybackslash}p{43.04pt}>{\RaggedLeft\arraybackslash}p{43.04pt}>{\RaggedLeft\arraybackslash}p{43.04pt}>{\RaggedLeft\arraybackslash}p{47.73pt}@{}}
\toprule
\rowcolor{Pale} {\sffamily\bfseries\color{Deep}$\kappa$} & {\sffamily\bfseries\color{Deep}3} & {\sffamily\bfseries\color{Deep}4} & {\sffamily\bfseries\color{Deep}5} & {\sffamily\bfseries\color{Deep}6} & {\sffamily\bfseries\color{Deep}7} & {\sffamily\bfseries\color{Deep}8} & {\sffamily\bfseries\color{Deep}9} & {\sffamily\bfseries\color{Deep}합계} \\
\midrule\endhead
두 회 & 2 & 7 & 15 & 26 & 39 & 48 & 43 & 180 \\
\addlinespace[1.5pt]
세 회 & 0 & 0 & 0 & 0 & 1 & 9 & 34 & 44 \\
\bottomrule
\end{longtable}
\end{datatable}

판정을 $R$별로 정리하면 다음과 같다. 각 칸은 두 회가 가능한 $Q$의 최댓값이며, 그 이하의 양수는 모두 가능하다.

\begin{datatable}
\begin{longtable}{@{}>{\Centering\arraybackslash}p{73.55pt}>{\Centering\arraybackslash}p{110.64pt}>{\Centering\arraybackslash}p{126.83pt}>{\Centering\arraybackslash}p{126.83pt}@{}}
\toprule
\rowcolor{Pale} {\sffamily\bfseries\color{Deep}$R$} & {\sffamily\bfseries\color{Deep}허용한 $P$} & {\sffamily\bfseries\color{Deep}$P+R<9$} & {\sffamily\bfseries\color{Deep}$P+R=9$} \\
\midrule\endhead
2 & 1–7 & 8 & 7 \\
\addlinespace[1.5pt]
3 & 1–6 & 8 & 7 \\
\addlinespace[1.5pt]
4 & 1–5 & 7 & 6 \\
\addlinespace[1.5pt]
5 & 1–4 & 6 & 5 \\
\addlinespace[1.5pt]
6 & 1–3 & 5 & 4 \\
\addlinespace[1.5pt]
7 & 1–2 & 4 & 3 \\
\addlinespace[1.5pt]
8 & 1 & 해당 없음 & 불가능 \\
\bottomrule
\end{longtable}
\end{datatable}

각 행은 정리의 두 부등식과 일치한다. 이 판정식은 잔류 출발점이 네 개이고 $\kappa\le9$인 범위에서 유한 탐색으로 얻은 결과다. $\square$

\disub{ko:secB.6}{B.6 15인수에서 갈리는 한 자리}{B.6 15인수에서 갈리는 한 자리}

같은 길이에서 $P$와 $R$을 고정하고 $Q$를 5에서 6으로 늘리면 판정표의 어느 경계를 넘는지 보자. \inpaper{ko:sec9}{§9}의 첫째 부류 $(a,b,c,h)=(1,3,4,9)$에서는 $(P,Q,R)=(1,5,6)$이다. 첫 색칠 $001001122001213$을 실제 입력 순서로 주면 57개 목록이 열한 갈래로 나뉜다. 네 잔류 출발점의 변화 비트를 $a,b,c,h$ 순으로 읽어 다음 색칠을 고른다. 여기서 색 번호는 각 자리의 누적 배율을 나타낸다. 같은 첫 응답에는 표의 같은 둘째 색칠을 쓰며, 첫 응답이 달라지면 색칠을 바꿀 수 있다.

\begin{datatable}
\begin{longtable}{@{}>{\Centering\arraybackslash}p{109.37pt}>{\RaggedLeft\arraybackslash}p{141.11pt}>{\Centering\arraybackslash}p{194.56pt}@{}}
\toprule
\rowcolor{Pale} {\sffamily\bfseries\color{Deep}첫 응답} & {\sffamily\bfseries\color{Deep}남은 목록 수} & {\sffamily\bfseries\color{Deep}둘째 색칠} \\
\midrule\endhead
$0011$ & 4 & $000000100010000$ \\
\addlinespace[1.5pt]
$0101$ & 7 & $001000001120000$ \\
\addlinespace[1.5pt]
$0110$ & 1 & 종료 \\
\addlinespace[1.5pt]
$0111$ & 7 & $000000001120012$ \\
\addlinespace[1.5pt]
$1001$ & 4 & $000000000010010$ \\
\addlinespace[1.5pt]
$1010$ & 3 & $000000100000010$ \\
\addlinespace[1.5pt]
$1011$ & 9 & $001201203000031$ \\
\addlinespace[1.5pt]
$1100$ & 1 & 종료 \\
\addlinespace[1.5pt]
$1101$ & 7 & $000000001121120$ \\
\addlinespace[1.5pt]
$1110$ & 4 & $000100020000100$ \\
\addlinespace[1.5pt]
$1111$ & 10 & $001000002002001$ \\
\bottomrule
\end{longtable}
\end{datatable}

둘째 부류 $(1,2,3,9)$에서는 $(P,Q,R)=(1,6,6)$이고 63개 목록이 있다. 두 부류 모두 $P+R=7$이고 $R=6$이므로 B.5의 표에서 두 회를 허용하는 $Q$의 최댓값은 5다. 둘째 부류에서는 첫 색칠을 어떻게 골라도 한 번으로 갈리지 않는 갈래가 남는다. 이 한 경우에 첫 탐색기가 실제로 방문한 서로 다른 첫 색열은 5,690개다. $Y$ 내부에서 $b,c$의 두 응답이 만드는 다중집합까지 같은 경우를 한 번씩 세면 3,210개다. 색열을 세는 단위가 달라도 두 회로는 부족하다는 판정은 같다.

\disub{ko:secB.7}{B.7 출발점이 더 많을 때의 충분조건}{B.7 출발점이 더 많을 때의 충분조건}

잔류 출발점이 $a_1<\cdots<a_t$이고 $j=4$ 또는 $5$이며 $j\le t$라 하자. 다음 집합에서 정리 B.1에 쓸 자리를 찾는다.

\deqn{T_j=\{x:a_j<x<n,\quad \#\{i:a_i<x\}\equiv j\pmod2\}\cup\{n\}.}

$a_{j-3},\ldots,a_j$를 네 출발점으로 쓰고 앞선 출발점은 $n$에 닫는다. $a_j$ 뒤의 출발점은 둘씩 묶어 둘째 출발점 바로 다음 자리에서 닫고, 하나 남으면 $n$으로 보낸다. $x\in T_j$가 $n$보다 작으면 $a_j$와 $x$ 사이의 출발점은 모두 짝을 이뤄 $x$까지 닫힌다. 따라서 $T_j$에서 $3^q-1$개를 고를 수 있으면 나머지 끝을 고정한 채 정리 B.1의 네 가족을 실현할 수 있다. 이 경우 $q$회로는 부족하다. B.4에서 본 것처럼 가운데 구간의 제약만으로도 실험이 더 필요할 수 있으므로, 이 검사는 일반 부류에서 충분조건을 준다.

\diheading{ko:secC}{부록 C 거의 이등분하는 질문과 마지막 일곱 회}{부록 C}{\textcolor{Teal}{부록 C}\quad 거의 이등분하는 질문과 마지막 일곱 회}

\inpaper{ko:sec12}{§12}의 점근 상한을 위해 한 부류를 고정한다. $\log$는 밑이 2인 대수(對數)다. 후보 $G$의 간선은 $i\to e_i(G)$이며, 제수마다 보내는 비트를 모두 더해 얻은 홀짝을 $R_G$라 쓴다. $u_1,\ldots,u_n$은 서로 독립이며 각 자리에서 세 색을 같은 확률로 고른다. 후보를 가를 색칠이 존재함을 보이기 위해 색칠에만 확률을 부여한다. 실제 식은 고정되어 있고 응답은 정확하다.

\disub{ko:secC.1}{C.1 서로 다른 두 후보의 응답}{C.1 서로 다른 두 후보의 응답}

{\bfseries\color{Deep}보조정리 C.1.} 두 후보의 간선 대칭차에 크기 $k$의 매칭이 있으면 응답의 부호 곱의 기댓값은 절댓값이 $(2/3)^{k/6}$ 이하이다. 특히 후보가 둘 이상이면 한 번에 후보 수의 대수(對數)를 $1/16$ 이상 줄일 수 있다.

{\bfseries\color{Deep}증명.} 남은 $m$개 후보의 집합을 $\mathcal S$라 하자. 한 색칠을 고정한다. 0으로 답하는 후보 수에서 1로 답하는 후보 수를 뺀 뒤 $m$으로 나눈 값을

\deqn{D=\frac1m\sum_{G\in\mathcal S}(-1)^{R_G}}

라 두자. 큰 쪽의 크기는 $m(1+|D|)/2$다. 각 자리의 색을 독립 균등하게 택하면 $\mathbb E[D^2]$은 모든 순서쌍 $(G,G')$의 상관 $\mathbb E[(-1)^{R_G+R_{G'}}]$의 평균이다.

두 후보의 무방향 간선 대칭차 $H=G\triangle G'$를 보자. 겹친 간선은 상관에서 사라진다. $H$가 갖는 서로 끝점을 공유하지 않는 간선의 최대 개수를 $k$라 하자. 이 $k$개 중 $r\ge k/6$개를 골라 그 끝점들 사이에 고른 간선 외에는 다른 간선이 없게 할 수 있다. 이를 유도 매칭이라 한다.

실제로 각 후보에서 간선의 방향을 지우면 순환이 없는 그래프, 곧 숲이다. 순환이 있으면 순환에서 가장 작은 자리에서 두 간선이 출발해야 한다. 따라서 서로소인 간선 $k$개를 꼭짓점으로 삼고 서로의 끝점 사이에 다른 간선이 있을 때 연결한 그래프에서 임의의 $h>0$개 꼭짓점 사이의 간선 수는 $3h-2$ 이하다. 원래 $2h$개 끝점에서 두 숲을 합쳐도 $4h-2$개 이하고, 고른 $h$개를 빼면 된다. 평균 차수가 6 미만이므로 차수 5 이하인 꼭짓점부터 지워 역순으로 여섯 색을 칠하고 가장 많은 색을 택한다. 이 여섯 색은 매칭에서 간선을 고르는 데만 쓰인다. 입력 배율을 정하는 실험은 세 색으로 한다.

유도 매칭의 끝점 이외의 색을 고정하자. 이제 각 쌍의 색은 독립이며, 각 쌍의 평균 기여는 $v^\top(2I-J)w/9$ 꼴이다. $J$는 항이 모두 1인 $3\times3$ 행렬이고 $v,w\in\{-1,1\}^3$는 고정된 바깥과의 간선에서 온다. $2I-J$의 고윳값은 $2,2,-1$이고 $v,w$의 길이는 각각 $\sqrt3$이므로 평균 기여의 절댓값은 $2\sqrt3\sqrt3/9=2/3$ 이하다. 따라서

\deqn{|\mathbb E[(-1)^{R_G+R_{G'}}]|\le(2/3)^r.}

서로 다른 두 후보는 $r\ge1$이므로 $m\ge2$이면 $\mathbb E[D^2]\le5/6$이다. 항상 $|D|\le\sqrt{5/6}$이 되게 고를 수 있다. 큰 갈래에 남는 비율은 $(1+\sqrt{5/6})/2$ 이하이므로 한 번에 $\log m$을 적어도 $1-\log(1+\sqrt{5/6})>1/16$만큼 줄인다.

\disub{ko:secC.2}{C.2 후보 수가 클 때의 분할}{C.2 후보 수가 클 때의 분할}

{\bfseries\color{Deep}보조정리 C.2.} $K=\lceil96\log n\rceil$으로 두고 대칭차에서 매칭의 최대 크기를 $k$라 하자. 충분히 큰 $n$에서 $m\ge 2^{0.01n}$인 임의의 후보 집합에 대해 $|D|\le n^{-2}$인 색칠의 비율이 $1-n^{-3}$ 이상이다.

{\bfseries\color{Deep}증명.} $k>K$인 쌍의 상관은 절댓값이 $(2/3)^{K/6}\le n^{-9}$이다. $k\le K$인 상대의 수는 후보 하나를 고정한 뒤 세 종류의 기록을 세어 구한다.

$G$를 고정하고 $k\le K$인 $G'$를 고르자. 대칭차 $H$의 최대 매칭에 쓰인 끝점 집합 $C$는 모든 간선을 덮는다. 양쪽 끝점이 $C$ 밖에 있는 대칭차 간선이 남으면 매칭에 하나 더 넣을 수 있기 때문이다. 덮개의 크기는 $|C|\le 2K$다.

\begin{enumerate}
\item {\bfseries\color{Deep}덮개.} $C$의 번호를 순서대로 쓰고 남는 자리를 0으로 채우면 많아야 $(n+1)^{2K}$가지다.
\item {\bfseries\color{Deep}덮개 안에서 출발하는 간선.} 각 출발점에서 나오는 간선의 새 끝을 적는다. 간선이 없는 자리는 0으로 두면 이 기록도 $(n+1)^{2K}$가지 이하다.
\item {\bfseries\color{Deep}덮개 밖에서 출발하는 간선.} 원래 $C$ 밖에 닿았던 간선은 그대로 남아야 한다. 원래 $C$ 안에 닿았던 간선은 새 끝도 $C$ 안에 있다. 이 두 번째 무리의 출발점은 $G$에서 확인할 수 있다. 이들만 순서대로 쌓고 $C$에 속하는 각 도착점에서 그중 몇 개를 닫는지 적는다. 다른 간선을 지워도 비교차성은 유지되므로 최근 출발점부터 닫는 순서가 각 배정을 결정한다. 이 선택도 $(n+1)^{2K}$가지 이하다.\end{enumerate}

세 기록으로 $G'$를 복원할 수 있으므로 가능한 상대는 $(n+1)^{6K}$개 이하다. 자기 자신도 이 수에 포함한다. 이 무리에서는 상관의 절댓값이 1 이하이고, 나머지에서는 $n^{-9}$ 이하다.

따라서 $m\ge2^{0.01n}$이면 충분히 큰 $n$에서

\deqn{\mathbb E[D^2]\le\frac{(n+1)^{6K}}m+n^{-9}\le 2n^{-9}.}

마르코프 부등식으로 $\Pr(|D|> n^{-2})\le 2n^{-5}$이다. 따라서 $|D|\le n^{-2}$인 색칠의 비율은 $1-n^{-3}$ 이상이다. 주어진 크기 조건을 만족하는 어느 부류의 어떤 잔여집합에도 똑같이 성립한다.

\disub{ko:secC.3}{C.3 매칭이 작은 대칭차의 수}{C.3 매칭이 작은 대칭차의 수}

보조정리 C.2에서는 후보 하나를 고정하고 매칭이 작은 상대의 수를 셌다. 이제 처음 몇 회 안에 이런 쌍을 모두 구별할 수 있는지 살펴본다.

{\bfseries\color{Deep}보조정리 C.3.} $T=\lceil1.15n\rceil$개의 색칠을 독립 균등하게 뽑는다. 처음의 한 부류에서 $k\le K$인 서로 다른 후보쌍 가운데 $T$회 내내 응답이 일치하는 쌍이 하나라도 존재할 확률은 $o(1)$이다. 이 평가는 부류의 선택에 대해 균일하다.

{\bfseries\color{Deep}증명.} 대칭차가 같으면 어느 색칠에서 두 응답이 일치하는지도 같다. 이번에는 한쪽 후보를 고정하지 않고 서로 다른 대칭차 $H$의 수를 센다.

{\bfseries\color{Deep}덮개 밖에서 바뀐 간선.} 각 $H$에 대해 그것을 만드는 후보쌍 하나를 미리 고정하고 앞과 같이 $|C|\le2K$인 덮개를 택한다. $C$ 밖에서 끝이 바뀐 출발점 $i$는 두 끝 $a_i=e_i(G)$, $b_i=e_i(G')$가 모두 $C$ 안이고 $a_i\ne b_i$다. $C$를 뺀 뒤 생기는 각 틈에서 이 출발점들을 왼쪽부터 읽자. 두 끝은 모두 그 틈의 오른쪽에 있다. 비교차성으로 $a_i$와 $b_i$가 각각 증가하지 않는다. 따라서 목표쌍 $(a_i,b_i)$가 일정한 최대 연속 부분을 한 묶음으로 하면 틈 하나에 $2|C|+1$묶음 이하, 전체적으로 $O(K^2)$묶음이다. 여기서 연속은 바뀐 출발점들을 모은 목록 안에서 말한다.

한 묶음의 처음과 끝 출발점을 $u,v$, 목표쌍을 $(a,b)$라 하자. 이 묶음은 $G$에서 $v$를 연 직후 열린 목록 중 $[u,v]$에 들어 있는 출발점들과 정확히 같다. 묶음에 속한 모든 $i$는 $a>v$에 닿으므로 열려 있다. 거꾸로 $u<h<v$인 출발점이 이때까지 열려 있으면 $e_h(G)>v$다. $v<e_h(G)<a$이면 $v\to a$와 교차하고, $a<e_h(G)$이면 $u\to a$와 교차한다. 따라서 $e_h(G)=a$다. 이 도착점이 $G'$에서도 그대로라면 $a<b$일 때 $v\to b$와 교차하고, $b<a$일 때 $u\to b$와 교차한다. 따라서 $h$ 역시 바뀐다. 같은 틈에서 $u$와 $v$ 사이에 있으므로 같은 묶음에 속한다. $u=v$인 경우도 결론은 같다.

열린 목록에서 출발점 $i$의 아래에서부터 센 순번은 $i$를 연 순간에 정해진 $k_{i+1}$이다. 그 출발점이 남아 있는 동안 그 아래의 간선은 닫히지 않는다. 따라서 이 묶음의 출발점들을 차례로 읽으면 $s_{i+1}=(-1)^{k_{i+1}}$가 교대한다. 이 성질은 ×가 섞여 있어도 성립한다.

{\bfseries\color{Deep}교대 부분수열의 수.} $\varphi=(1+\sqrt5)/2$라 하자. 길이 $\ell$의 정해진 부호열에서 교대하는 부분수열을 위치로 구별해 세면 $F_{\ell+3}$개 이하다. 여기서 $F_1=F_2=1$이다. 양, 음으로 끝나는 비어 있지 않은 교대 부분수열 수에 각각 1씩 보탠 두 수는 $(1,1)$에서 시작한다. 부호 하나를 읽을 때마다 해당 쪽만 직전 두 수의 합으로 바뀐다. $\ell$번 후 큰 수와 작은 수는 각각 $F_{\ell+2},F_{\ell+1}$ 이하다.

$C$, $C$ 안 출발점들의 옛 끝과 새 끝, 각 묶음의 $u,v,a,b$를 기록하는 비용은 총 $O(K^2\log n)$비트다. 각 묶음의 $[u,v]$ 안에서 $s_{u+1},\ldots,s_{v+1}$의 교대 부분수열 한 개를 위치로 지정하면 그 묶음의 실제 출발점이 정해진다. 서로 다른 묶음의 $[u,v]$는 겹치지 않는다. 길이를 $\ell=v-u+1$로 두면 $\sum\ell\le n$이다. 따라서 묶음마다 실제 출발점을 고르는 수는 전부 곱해도 $\varphi^n 2^{O(K^2)}$ 이하다. 기록한 항목들로 $H$의 간선을 모두 안다. $C$ 안 출발점은 별도로 적었고, 밖의 바뀐 출발점에서 나온 두 간선은 각 묶음의 양 목표가 정한다. 바뀌지 않은 간선은 사라진다. 결론적으로 $k\le K$인 대칭차 모양의 총수는

\deqn{\varphi^n 2^{O(\log^3 n)}}

이하다. 한편 각 묶음의 출발점 수가 모두 $L_0=4K+\lceil\log n\rceil$ 이하라면 그 번호를 일일이 적어도 되므로 이 경우 모양은 $2^{O(\log^4 n)}$개 이하다.

{\bfseries\color{Deep}한 대칭차가 끝까지 남을 확률.} 서로 다른 두 자리의 색이 다를 확률은 $2/3$이다. $T$번 중 색이 다른 횟수가 $0.63T$보다 적은 자리쌍이 하나라도 있을 확률은 $o(1)$이다. 베르누이 합의 하측 꼬리에 대한 호프딩 부등식과 합집합 상한을 쓰면 $\binom n2\exp(-2(2/3-0.63)^2T)$ 이하다.

여기서 쓴 꼬리 상한은 다음처럼 얻는다. 두 색이 다른지 나타내는 베르누이 변수 $Z$에 대해 $g(t)=\ln\mathbb E\exp(t(Z-\mathbb EZ))$로 두면 $g(0)=g'(0)=0$이다. $g''(t)$는 두 확률에 $e^{tZ}$를 곱해 다시 정규화한 분포의 분산이므로 $1/4$ 이하이다. 따라서 $g(t)\le t^2/8$이다. 독립인 $T$개 항의 합에 $t=-4(2/3-0.63)$을 써서 지수함수에 마르코프 부등식을 적용하면 위 식을 얻는다.

출발점이 $L_0$개보다 많은 묶음을 큰 묶음이라 하자. 큰 묶음이 있는 $H$마다 그런 묶음 하나를 고정한다. $C$ 안에서 출발하는 두 후보의 간선은 모두 합쳐 최대 $2|C|\le4K$개다. 그 끝에 해당하는 바깥 출발점을 묶음에서 제외해도 적어도 $\lceil\log n\rceil$개의 출발점이 남는다. 남은 각 출발점은 $H$에서 정확히 두 목표 $a,b$에만 연결된다. $C$ 밖끼리는 간선이 없기 때문이다.

이 $H$의 덮개 $C$ 안의 $T$회 색만 조건으로 두고, 그 묶음의 $a,b$가 적어도 $0.63T$번 서로 다른 경우를 보자. 두 목표색이 다른 한 회에서, 남은 출발점의 색은 두 목표색 중 하나이면 두 간선의 응답 합이 홀수이고 제3색이면 짝수다. 따라서 그 두 간선이 내는 부호의 기댓값은 $-1/3$이다. 남은 출발점마다 이 기여는 독립이다.

따라서 이 출발점들의 색을 제외한 나머지 색을 모두 고정해도 이 한 회의 부호 기댓값의 절댓값은 $3^{-\lceil\log n\rceil}$ 이하다. 두 후보의 응답이 같은 확률은 $(1+3^{-\lceil\log n\rceil})/2$ 이하다. $T$회 모두 같은 응답이 나오면서 그 목표쌍이 적어도 $0.63T$번 다르게 칠해지는 확률은

\deqn{\left(\frac{1+3^{-\lceil\log n\rceil}}2\right)^{0.63T}}

이하다. 모든 자리쌍의 색이 충분히 자주 달라진다는 사건 전체로 조건화할 필요가 없다. $H$별로 해당 목표쌍의 색만 확인하므로 나머지 독립성이 유지된다. 모양 수를 곱한 뒤에도 $\log\varphi=0.69424\ldots<0.63\cdot1.15=0.7245$이므로 총합은 $o(1)$이다.

큰 묶음에서의 실패는 두 경우로 나뉜다. 목표색을 충분히 자주 갈라 놓지 못했거나, 그 조건을 충족했는데도 대칭차가 한 번도 검출되지 않았을 때다. 전자는 모든 자리쌍의 실패 확률을 더해 한 번만 센다. 후자에만 대칭차 모양의 수를 곱했다.

작은 묶음만 있는 $H$는 보조정리 C.1의 상관에 의해 한 번에 같은 응답이 나올 확률이 $5/6$ 이하다. 이 경우 총합도 $2^{O(\log^4n)}(5/6)^T=o(1)$이다. 따라서 $k\le K$인 차이 중 적어도 하나가 끝까지 검출되지 않는 사건 $\mathcal B$의 확률은 $o(1)$이다.

\disub{ko:secC.4}{C.4 앞선 응답에 따라 다음 색칠 고르기}{C.4 앞선 응답에 따라 다음 색칠 고르기}

{\bfseries\color{Deep}보조정리 C.4.} 충분히 큰 $n$에서 각 응답 경로가 다음 두 경우 중 하나에 들도록 첫 $T$회의 질문을 정할 수 있다. 도중에 후보 수가 $2^{0.01n}$ 미만이 된 경로는 총 $1.31n+O(1)$회 안에 끝난다. 나머지 경로에서는 처음 $T$회 동안 $|D|\le n^{-2}$이고 그 후 남은 모든 서로 다른 후보쌍은 $k>K$를 만족한다.

{\bfseries\color{Deep}증명.} 보조정리 C.3에서 $k\le K$인 서로 다른 후보쌍 중 적어도 한 쌍이 $T$회 내내 같은 답을 보내는 사건을 $\mathcal B$라 하자. 지금까지 고른 $t$개의 색칠을 고정하고 남은 색칠을 독립 균등하게 채웠을 때의 $\mathcal B$ 확률을 $P_t$라 하자. $\mathcal B$는 응답 비트와 관계없이 이 색칠 목록만으로 결정된다. 원래 부류의 모든 $k\le K$인 서로 다른 쌍을 대상으로 정의했기 때문이다. 여기서 $P_t$를 계산할 때는 남은 색칠을 무작위로 채운다. 이 계산을 이용해 실제 다음 색칠을 하나 고른 뒤에는 응답에 따라 후보를 줄이고 다시 같은 계산을 한다.

$t<T$이고 현재 후보 수 $m$이 $2^{0.01n}$ 이상이면 보조정리 C.2에 의해 $|D|\le n^{-2}$인 색칠의 비율은 $1-n^{-3}$ 이상이다. 이 조건을 만족하는 색칠의 집합을 $\mathcal G$라 쓰자. 다음 색칠 $u$에 대한 $P_{t+1}(u)$의 평균은 $P_t$다. 따라서

\deqn{P_t=\mathbb E_u[P_{t+1}(u)]
\ge\Pr(u\in\mathcal G)\,\min_{u\in\mathcal G}P_{t+1}(u)
\ge(1-n^{-3})\min_{u\in\mathcal G} P_{t+1}(u).}

그러므로 거의 이등분을 유지하면서 $P_{t+1}\le P_t/(1-n^{-3})$을 만족하는 색칠이 적어도 하나 있다. 그 색칠을 고르고 응답을 읽는다. 두 갈래 모두에 같은 평가가 적용된다.

$T$회 전에 어느 경로가 $m<2^{0.01n}$에 이르면 그 경로에서는 보조정리 C.1의 축소법만 쓴다. 추가로 $\lceil 0.16n\rceil$회 안에 끝나므로 총 $1.31n+O(1)<\log M(n)$회다. 이는 충분히 큰 $n$에 대한 부등식이다. 처음부터 후보가 적은 부류에도 그대로 적용한다.

이렇게 마치지 않은 모든 경로에서 $T$회 뒤

\deqn{P_T\le P_0(1-n^{-3})^{-T}=o(1)<1.}

이 경로의 색칠은 이미 전부 정해져 $P_T$는 0 또는 1이므로 0이다. {\bfseries\color{Deep}남은 후보의 모든 서로 다른 쌍에서 $k>K$}다. 이 성질은 이후 어떤 응답을 받아도 유지된다. 이 증명은 각 노드에서 허용되는 색칠 하나를 고르는 결정적 전략을 제공한다. 실제 응답에 따라 경로가 바뀌어도 매번 위 부등식을 만족하는 다음 색칠을 고를 수 있으므로, 모든 응답 경로에 걸쳐 확률을 합칠 필요가 없다.

이제 모든 후보쌍 사이의 상관이 작다. 후보가 극소수로 줄어든 뒤에는 상관의 평균을 계속 추정하기보다, 남은 후보마다 서로 다른 이진 벡터를 배정해 마지막 질문들을 직접 고를 수 있다.

\disub{ko:secC.5}{C.5 이진 벡터로 옮긴 마지막 일곱 회}{C.5 이진 벡터로 옮긴 마지막 일곱 회}

{\bfseries\color{Deep}보조정리 C.5.} 모든 서로 다른 후보쌍이 $k>K$를 만족하고 후보 수가 86 이하이면 충분히 큰 $n$에서 일곱 번의 적응식 홀짝 질문으로 모든 후보를 구별할 수 있다.

{\bfseries\color{Deep}증명.} 보조정리 C.1에서 각 대칭차에 크기가 $K/6$보다 큰 유도 매칭을 얻었다. $A_G$를 방향을 지운 간선의 인접행렬이라 하고 연산은 $\mathbb F_2$에서 한다. 각 자리를 독립 확률 $1/2$로 $X$에 넣고

\deqn{z_G=(A_G\mathbf{1}_X)|_{X^c}}

로 두자. 두 후보의 벡터가 같으면 $H$의 인접행렬 $A_H$에 대해 $(A_H\mathbf{1}_X)|_{X^c}=0$이다. 유도 매칭 바깥의 $X$ 소속을 고정한다. 각 매칭 간선의 한쪽 끝을 미리 골라, 이 끝이 $X$에 없고 다른 끝의 소속으로 해당 행의 합이 1이 되는 경우를 본다. 확률은 $1/4$이고 이때 두 후보 벡터는 다르다. 서로 다른 선택 간선에서는 이 사건이 독립이다. 따라서 충돌 확률이 쌍마다 $(3/4)^{K/6}$ 이하이다. $\binom{86}2(3/4)^{K/6}<1$이면 모든 벡터가 서로 다르게 하는 $X$가 존재한다. $Y\subseteq X^c$를 자유롭게 정하면 \inpaper{ko:sec10}{§10}의 세 색 실험 한 번으로 $z_G\cdot\mathbf{1}_Y$를 얻는다.

{\bfseries\color{Deep}선형 질문과 분할의 크기.} 서로 다른 벡터 $z_1,\ldots,z_m$을 놓고 균등한 선형 질문 벡터 $y$에 대해

\deqn{\mu=\sum_{i=1}^m(-1)^{y\cdot z_i}}

라 하자. 서로 다른 두 벡터의 합은 영이 아니므로 $\mathbb E[\mu^2]=m$이다. 따라서 항상 큰 쪽의 크기를 $\lfloor(m+\sqrt m)/2\rfloor$ 이하로 만들 수 있다. 다음 세 경우에는 이보다 조금 더 잘할 수 있다.

{\bfseries\color{Deep}$m=4,8$인 경우.} $z=\sum_i z_i$라 두면 $\mu\equiv m-2(y\cdot z)\pmod4$이다. $\mu=0$인 질문이 전혀 없다고 하자. $z=0$이면 모두 $|\mu|\ge4$라서 $\mathbb E[\mu^2]\ge16$이다. $z\ne0$이면 절반은 $|\mu|\ge4$, 나머지 절반은 $|\mu|\ge2$이므로 $\mathbb E[\mu^2]\ge10$이다. 두 경우 모두 모순이다.

{\bfseries\color{Deep}$m=15$인 경우.} 모든 벡터에 $z=\sum_i z_i$를 더하면 총합이 0이 된다. 각 질문의 두 응답은 그대로 있거나 서로 바뀌므로 크기의 차이는 보존된다. 옮긴 벡터에서 $\mu\equiv-1\pmod4$다. 원점이 있으면 $\varepsilon=1$, 없으면 $\varepsilon=0$으로 두면 $\mathbb E[\mu]=\varepsilon$이다. 또 $\mathbb E[\mu^3]$은 합이 0인 순서 있는 세 벡터 조합의 수다. 원점이 있으면 원점 세 번과 원점 한 번, 같은 비영 벡터 두 번을 세어 $\mathbb E[\mu^3]\ge 1+3\cdot14=43$이다. 따라서 항상 $\mathbb E[\mu^3]\ge43\varepsilon$이다.

만일 $|\mu|=1$이 불가능하면 허용되는 값은 $\mu\le-5$ 또는 $3\le\mu\le15$뿐이다. 모든 값에서 $(\mu-3)(\mu+5)(15-\mu)\ge0$인데, 그 평균은

\deqn{-\mathbb E[\mu^3]+13\mathbb E[\mu^2]+45\mathbb E[\mu]-225
\le -30+2\varepsilon<0}

이 되어 모순이다. 따라서 7개와 8개로 가르는 질문이 있다.

위 결과로 다음 표의 각 수 이하인 임의의 서로 다른 이진 벡터를 해당 횟수 안에 구별할 수 있다.

\begin{datatable}
\begin{longtable}{@{}>{\Centering\arraybackslash}p{109.80pt}>{\RaggedLeft\arraybackslash}p{36.50pt}>{\RaggedLeft\arraybackslash}p{36.50pt}>{\RaggedLeft\arraybackslash}p{36.50pt}>{\RaggedLeft\arraybackslash}p{36.50pt}>{\RaggedLeft\arraybackslash}p{36.50pt}>{\RaggedLeft\arraybackslash}p{36.50pt}>{\RaggedLeft\arraybackslash}p{36.50pt}>{\RaggedLeft\arraybackslash}p{36.50pt}@{}}
\toprule
\rowcolor{Pale} {\sffamily\bfseries\color{Deep}남은 실험 횟수} & {\sffamily\bfseries\color{Deep}0} & {\sffamily\bfseries\color{Deep}1} & {\sffamily\bfseries\color{Deep}2} & {\sffamily\bfseries\color{Deep}3} & {\sffamily\bfseries\color{Deep}4} & {\sffamily\bfseries\color{Deep}5} & {\sffamily\bfseries\color{Deep}6} & {\sffamily\bfseries\color{Deep}7} \\
\midrule\endhead
보장되는 후보 수 & 1 & 2 & 4 & 8 & 15 & 26 & 47 & 86 \\
\bottomrule
\end{longtable}
\end{datatable}

후보가 2개면 한 번에 구별된다. 이후 각 열의 수를 $m$이라 할 때 맨 끝 세 열은 $\lfloor(m+\sqrt m)/2\rfloor$가 차례로 $15,26,47$이다. $m=4,8,15$에는 방금 증명한 세 경우를 쓴다. 그보다 하나씩 작은 $3,7,14$에 $\lfloor(m+\sqrt m)/2\rfloor$를 적용하면 각각 $2,4,8$을 얻는다. 이 식은 $m$이 커질 때 감소하지 않으므로 중간 크기에서도 같은 횟수가 충분하다. 표의 수는 이 구성으로 구별이 보장되는 후보 수다.

\disub{ko:secC.6}{C.6 열두 회를 남기는 명시적 충분 범위}{C.6 열두 회를 남기는 명시적 충분 범위}

\inpaper{ko:sec12}{§12}에서 $o(1)$로 남겨 둔 오차는 어느 길이부터 충분히 작아질까? 마지막에 열두 회를 남기고 각 오차를 따로 추정하면 $J\in\{L(n),L(n)+1\}$일 때

\deqn{n\ge 2^{52},\qquad M(n)\le 0.52\cdot2^J
 \quad\Longrightarrow\quad W_\oplus(n)\le J}

를 얻는다. $2^{52}$는 아래 추정을 동시에 만족하는 충분한 길이다.

{\bfseries\color{Deep}모양 수와 실패 확률.} $x=\log n\ge52$라 두자. $K\le97x$이고 보조정리 C.2의 $(n+1)^{6K}\le 2^{600x^2}$이다. $600x^2+9x\le0.01n$이므로 보조정리 C.2의 평균 제곱 상한을 그대로 쓸 수 있다. 덮개의 크기는 $c\le194x$이고 묶음 수는 $(c+1)(2c+1)\le76000x^2$이다. 보조정리 C.3의 작은 묶음 크기는 $4K+\lceil\log n\rceil\le390x$다.

빈칸을 0으로 채우고 각 번호에 최대 $x+2$비트를 준다. $c_*=194x$, $q_*=76000x^2$를 쓸 때 필요한 칸 수의 정수 상한으로는 이 두 수의 바닥을 써도 된다. 큰 묶음이 있는 경우에는 덮개와 그 안의 옛 끝·새 끝, 각 묶음의 네 번호를 적고 교대 부분수열을 고른다. $F_{\ell+3}\le 4\varphi^{\ell}$이므로 모양의 수는

\deqn{\varphi^n 2^{(3c_*+4q_*)(x+2)+2q_*}
\le\varphi^n2^{330000x^3}
\le\varphi^n2^{0.001n}}

이하다. 작은 묶음뿐이라면 출발점을 전부 적어도

\deqn{2^{(3c_*+(4+390x)q_*)(x+2)}
\le2^{32000000x^4}\le2^{0.06n}}

가지 이하다. 마지막 두 추정은 $x=52$에서 각각 $330000x^3/2^x<0.000011$, $32000000x^4/2^x<0.052$이고 이후 감소한다는 사실을 썼다. 실제로 $1\le a\le4$이면 $\ln(x^a/2^x)$의 도함수는 $a/x-\ln 2<0$이다. 같은 이유로 앞에서 쓴 $(600x^2+9x)/2^x$도 이 범위에서 감소한다.

보조정리 C.3의 세 실패 확률을 더해 보자. 목표색이 충분히 자주 다르지 않을 확률은 $n^2\exp(-0.003n)$ 이하이다. 큰 묶음은 $\log\varphi<0.695$와 $0.63\cdot1.15(1-\log(1+3^{-52}))>0.724$를 써서 $2^{(0.695+0.001-0.724)n}$ 이하이다. 작은 묶음은 $2^{0.06n}(5/6)^{1.15n}$ 이하다. $(5/6)^4<1/2$이므로 셋째 항은 $2^{(0.06-1.15/4)n}$ 이하다. 첫째 항에도 $e>2$를 쓰면 세 상한은 각각 $1/16$보다 작다. 한편 $T\le2n$이므로 $(1-n^{-3})^T\ge1-2n^{-2}>1/2$이다. 따라서 보조정리 C.4에서 $P_0<1/4$이고 $P_T\le P_0(1-n^{-3})^{-T}<1$을 얻는다.

{\bfseries\color{Deep}남은 실험 횟수.} $r=\lfloor(n-1)/2\rfloor$로 둔다. $\binom{3r}j2^{-j}$는 $j=r$에서 최대이다. 항들의 합은 $(3/2)^{3r}$이므로 $\binom{3r}r\ge(27/4)^r/(3r+1)$이다. 한 인수를 끝에 ×로 붙이면 기존의 서로 다른 목록이 모두 보존되므로 $M(n)\ge M(2r+1)$이다. 따라서

\deqn{\log M(n)\ge r\log(27/4)-\log((3r+1)(2r+1))>1.37n.}

실제로 $27^4>2^{19}$이고 $(3r+1)(2r+1)<2n^2$이므로 하한은 $11(n-2)/8-2x-1$보다 크다. $x\ge52$에서 이 수가 $1.37n$을 넘는다. 한편 $M(n)\le2^{n+r-1}$이므로 $J\le2n$이다. 따라서 보조정리 C.4에서 도중에 작은 집합을 만난 경로는 $T+\lceil0.16n\rceil<J$가 되고, 나머지 경로에서는 $J-12>T$이다.

보조정리 C.5의 86개 뒤에 $161,306,589,1146,2246$개를 차례로 덧붙인다. 각 수 $m$에 $\lfloor(m+\sqrt m)/2\rfloor$를 적용하면 바로 앞의 수가 된다. $\binom{2246}2(3/4)^{K/6}\le2522000n^{-6}<1$이므로 보조정리 C.5의 공통 집합 $X$를 고를 수 있다. 따라서 마지막 {\bfseries\color{Deep}12회로 2,246개까지} 가를 수 있다.

\inpaper{ko:sec12.3}{§12.3}에서 마지막 일곱 회 대신 열두 회를 남기고 계산한다. $\gamma=\sqrt{(1+n^{-2})/2}$로 쓰면

\deqn{\begin{aligned}
\sqrt{m_{J-12}}
&\le \sqrt{4096\cdot0.52}\,(1+n^{-2})^{(J-12)/2}
+\frac{1}{\sqrt8(1-\gamma)}\\
&\le \sqrt{4096\cdot0.52}\cdot1.0001+1.208
<47.364<\sqrt{2246}.
\end{aligned}}

두 번째 부등식에서 $\gamma<0.70711$과 $(1+n^{-2})^{(J-12)/2}\le e^{1/n}<1.0001$을 사용했다. 남은 후보가 2,246개를 넘지 않으므로 마지막 열두 회로 충분하다.

\diheading{ko:secD}{부록 D 몫의 변화 비트로 두 경계를 읽는 구성}{부록 D}{\textcolor{Teal}{부록 D}\quad 몫의 변화 비트로 두 경계를 읽는 구성}

\disub{ko:secD.1}{D.1 부호를 알 때 두 색으로 만든 경계의 기록}{D.1 부호를 알 때 두 색으로 만든 경계의 기록}

몫의 변화 비트는 두 경계의 색이 다른지만 알려 준다. 여러 회의 응답을 모아 두 경계를 함께 읽을 수 있도록 색을 정해 정리 13.2의 상한을 증명한다. $m=\lceil\log_2 n\rceil$이라 하고 경계 $0,\ldots,n-1$에 유한체 $\mathbb F_{2^m}$의 서로 다른 원소 $z_0,\ldots,z_{n-1}$을 붙인다. $z_0=0$으로 택하고 $z_n=z_0$으로 둔다. 이 체의 원소를 $\mathbb F_2$ 위의 한 기저에서 $m$비트로 쓴다. 경계 $j$에 길이 $2m$인 기록

\deqn{(z_j,z_j^3)}

을 주고 각 회에는 한 좌표를 읽어 0이면 $B_j=1$, 1이면 $B_j=2$로 둔다. 양 끝은 언제나 $B_0=B_n=1$이다.

간격 $i$에서 $x=z_{\ell_i-1}$, $y=z_{e_i}$라 하자. 몫이 변하는 것은 그 좌표의 두 비트가 다를 때이므로 $2m$번의 응답을 모으면 $(t,u)=(x+y,x^3+y^3)$을 얻는다. $t\ne0$이면 표수가 2인 체에서

\deqn{xy=(u+t^3)/t.}

실제로 $t^3=x^3+y^3+xy(x+y)$이고 $x+y=t$이므로, $Z^2+tZ+xy$의 두 근으로 순서 없는 쌍 $\{x,y\}$를 찾는다. 두 근이 모두 0이 아니면 해당 위치가 하나씩 정해지고, 왼쪽 경계는 $i$보다 작고 오른쪽은 $i$보다 크므로 순서도 안다. 한 근만 0이면 나머지 근의 위치가 $i$보다 큰지 작은지에 따라 0이 가리키는 경계도 각각 $0,n$으로 결정된다. $t=0$이면 $x=y$이고 같은 원소를 붙인 서로 다른 두 경계는 $0,n$뿐이므로 해당 몫은 전체 구간이다. 어느 회의 색칠도 앞선 응답에 의존하지 않는다.

\disub{ko:secD.2}{D.2 부호를 모를 때 시작을 순서대로 읽는 법}{D.2 부호를 모를 때 시작을 순서대로 읽는 법}

정리 14.1에서 $h$가 첫 나눗셈 간격이고 $d=n-h\ge1$이라 하자. 먼저 $q=\lceil\log_2 h\rceil$회 동안 경계 $j=0,\ldots,h-1$에 정수 $j$의 $q$비트 이진 기록을 주고, $h$ 이후의 모든 경계에는 영벡터를 준다. D.1과 같이 한 좌표씩 두 색으로 칠한다. $h$까지의 부호는 모두 알고 $B_h=1$이므로 이 실험은 허용된다.

모든 몫의 오른쪽 경계는 $h$보다 크다. 그러므로 이 단계에서 0이 아닌 정수 $a$를 읽은 간격의 피제수는 $a+1$에서 시작한다. 영벡터이면 왼쪽 경계 $\ell_j-1$이 0이거나 $h$ 이상이다. 따라서 시작은 1이거나 $h$보다 뒤다. 우선 시작을 1로 적어 둔다. 간격 $h$에서는 피제수가 $h$보다 뒤에서 시작할 수 없으므로 이 기록이 이미 정확하다. $h=1$일 때의 빈 기록도 이렇게 읽는다.

이후 $i=h+1,\ldots,n-1$ 순서로 한 번씩 실험한다. 직전까지 $\ell_{i-1}$을 알므로 $s_i=-s_{\ell_{i-1}}$도 안다. 이번에는 $B_{i-1}=2$로 하고 나머지를 모두 1로 둔다. 부호가 필요한 입력은 $i-1$과 $i$뿐이다. {\bfseries\color{Deep}간격 $j\ge i$의 응답만} 이번 판정에 쓴다. 그 범위에서는 $e_j>j\ge i$이므로

\deqn{[\gamma_j\ne1]=[\ell_j=i].}

1을 보낸 간격의 시작을 $i$로 고친다. 이번에도 간격 $i$에 처음 적은 1이 남았다면 $2,\ldots,h$는 첫 단계에서, $h+1,\ldots,i$는 지금까지의 한 자리 실험에서 모두 배제되었다. $\ell_i>i$일 수도 없으므로 이 경우에는 $\ell_i=1$이다. 이렇게 $\ell_i$를 확정해 다음 회에 필요한 부호를 얻는다. $j<i$이면 오른쪽 경계 $e_j=i-1$에서도 같은 변화가 생길 수 있다. 앞선 간격을 제외하는 이유다. 마지막에는 \inpaper{ko:sec14.2}{§14.2}의 식으로 모든 $e_i$를 얻는다. 실험 횟수는 $q+d-1$이다.

\disub{ko:secD.3}{D.3 첫 실험에서 피할 수 없는 응답}{D.3 첫 실험에서 피할 수 없는 응답}

앞 $h$개를 하나의 곱으로 묶은 후보만 남기면 $d+1$개 입력의 순수 나눗셈이 된다. 묶은 첫 입력의 배율은 그 안의 배율을 곱한 값이다. 이 후보들에서 필요한 횟수는 원래 기호열의 하한이다.

순수 나눗셈 입력이 $r\ge3$개일 때 어떤 괄호에서도 전체값을 보존하는 첫 배율을 $\mu_1,\ldots,\mu_r$라 하자. $2\le j\le r$에 대해 첫 제수를 $x_2,\ldots,x_j$의 왼쪽 결합 나눗셈으로 만들고 그 뒤는 차례로 나눈다. $j-1$에서 $j$로 늘릴 때 $j$번째 인수의 지수만 $-1$에서 $+1$로 바뀐다. 여기서 지수를 비교하는 범위는 $3\le j\le r$이다. 이웃한 두 보존식을 나누면 $\mu_j^2=1$이므로

\deqn{\mu_3=\cdots=\mu_r=1,\qquad \mu_1=\mu_2.}

첫 두 입력을 먼저 나눈 후보들을 보자. 이들의 첫 몫은 분자와 분모의 배율이 같고 뒤의 입력은 그대로여서 모든 몫의 배율이 1이다. 이 갈래에는 $(x_1/x_2)$를 첫 잎으로 줄인 $r-1$입력의 모든 괄호식이 남는다. 뒤의 실험에서 줄인 잎의 배율은 $\mu_1/\mu_2$이며 따로 관측되는 첫 몫의 배율 역시 이 값이라 새 정보를 주지 않는다. 나머지 응답과 보존 조건은 줄인 문제의 것과 같다. 만일 순수 나눗셈의 최악 최소 횟수를 $a_r$라 하면 $a_r\ge1+a_{r-1}$이고 $a_2=0$이므로 $a_{d+1}\ge d-1$이다. 각 몫의 배율을 알면 그 몫이 바뀌었는지도 알 수 있으므로 같은 하한이 변화 비트에도 적용된다.

다른 후보족에서는 첫 나눗셈의 피제수 시작만 $1,\ldots,h$ 사이에서 움직인다. 시작이 $j$이면 $(x_j\cdots x_h)/x_{h+1}$의 왼쪽에 $x_1\cdots x_{j-1}$을 곱하고, 남은 인수를 왼쪽부터 차례로 나눈다. 뒤의 나눗셈은 모두 앞 전체를 피제수로 써서 각 회에 후보 간 차이가 없다. 첫 몫의 비트만으로 $h$가지를 구별해야 하므로 $\lceil\log_2 h\rceil$회가 필요하다. 두 후보족이 주는 하한 중 큰 것을 취하면 정리 14.1의 하한이다.

\disub{ko:secD.4}{D.4 유한 검산의 범위}{D.4 유한 검산의 범위}

부호를 알고 실험하는 \inpaper{ko:sec13}{§13}의 구성은 1–9인수에서 모든 기호열을 이항 나무와 짝지어 계산했다. 431,059식에서 나눗셈마다 정확한 몫의 배율을 읽은 1,685,733건과 두 색을 써서 변화 비트를 읽은 13,042,898건이 모두 해당 경계와 맞았다. 인접한 곱셈을 합치면 188,221개 나무가 남았고, 각 나무에 대응하는 식의 수는 따름정리 13.3의 곱과 일치했다. 별도 구현에서는 2–8인수 64,978식에서 소수로 경계를 읽는 방법과 $\mathbb F_8$을 쓰는 여섯 회의 비트 구성을 대조했다.

부호를 모르는 \inpaper{ko:sec14}{§14}의 경우에는 입력 배율의 대수(對數)를 변수로 잡으면 전체값의 보존 조건이 선형 방정식이 된다. 이 조건을 만족하는 모든 점에서 각 몫의 배율에 대수를 취한 값이 일치하는 후보끼리 묶었다. 허용된 공간에 제한한 뒤에도 서로 다른 두 선형식이 일치하는 점들은 허용된 공간의 진부분공간에 들어가고, 이러한 공간이 유한 개뿐이면 그 합집합 밖의 점 하나로 구별 가능한 모든 쌍을 동시에 가를 수 있다. 따라서 각 묶음에서 이 계산을 되풀이하면 정확한 배율을 읽을 때의 최소 횟수와 복원 가능 여부를 대조할 수 있다. 2–7인수의 기호열 126개와 8–9인수의 384개에서 정리 14.1과 어긋난 경우가 없었다.

부호를 모르는 변화 비트 구성은 2–10인수에서 나눗셈이 하나 이상이고 모든 곱셈이 앞서는 기호열을 택해 이항 나무와 짝지은 $\sum_{n=2}^{10}(n-1)C_{n-1}=59{,}279$건을 검사했다. 각 회에 그때까지 알려진 부호만으로 배율을 정하고 전체값을 보존하는지 확인했다. 실험을 모두 마쳤을 때 모든 시작과 끝을 정확히 되찾는지도 확인했다. 이 계산은 D.2의 상한 구성을 검사한 것이며 일반 $h,d$에서 상하한 사이의 최솟값은 정하지 않는다.

\diheading{ko:secE}{부록 E 긴 식에서 읽은 결합을 어디까지 옮길 수 있는가}{부록 E}{\textcolor{Teal}{부록 E}\quad 긴 식에서 읽은 결합을 어디까지 옮길 수 있는가}

\disub{ko:secE.1}{E.1 부분식의 존재와 따로 읽을 수 있다는 조건}{E.1 부분식의 존재와 따로 읽을 수 있다는 조건}

\inpaper{ko:sec16}{§16}에서 H는 한 표지로 쓴 두 식을 비교했다. 두 식에서 표지를 따로 고르게 하면 $A_J=B_X=2$이면서

\deqn{(A_J,B_J)=(2,32),\qquad (A_X,B_X)=(8,2)}

인 배정도 통과한다. 이 배정은 I를 지킨다. 그러나 같은 행에서 값을 비교하면 첫 행에서는 2와 32가, 둘째 행에서는 8과 2가 달라 어느 행도 H를 만족하지 않는다. 거부 없는 400개 배정 중 I와 $A_J=B_X=2$를 지키면서 H를 어기는 것은 16개다. $B_J$에서 값 2를 피하는 네 나무에 $T_J,T_X$의 두 선택씩을 곱하면 된다.

이제 I와 H를 모두 요구하자. $B_\sigma$의 앞 세 입력이 부분식이면 따로 쓴 $T_\sigma$도 읽을 수 있고 같은 결합을 갖는다는 조건을 $E_\sigma$라 쓰자. H를 만족하는 행이 $J$로 정해졌으므로 본문의 E는 여기서 $E_J$다.

\begin{datatable}
\begin{longtable}{@{}>{\RaggedRight\arraybackslash}p{190.97pt}>{\RaggedLeft\arraybackslash}p{122.25pt}>{\RaggedLeft\arraybackslash}p{131.82pt}@{}}
\toprule
\rowcolor{Pale} {\sffamily\bfseries\color{Deep}I와 H에 더한 조건} & {\sffamily\bfseries\color{Deep}$T_J=1$} & {\sffamily\bfseries\color{Deep}$T_J=16$} \\
\midrule\endhead
없음 & 10 & 10 \\
\addlinespace[1.5pt]
$E_X$ & 8 & 8 \\
\addlinespace[1.5pt]
$E_J$ & 10 & 0 \\
\addlinespace[1.5pt]
$E_J$와 $E_X$ & 8 & 0 \\
\bottomrule
\end{longtable}
\end{datatable}

$B_X$의 다섯 나무 중 앞 세 입력이 부분식인 것은 둘이다. 이 둘에서만 $T_X$의 결합이 하나로 줄어 $E_X$를 요구한 각 열에는 $3\cdot2+2\cdot1=8$개씩 남는다. 예컨대 $((8/2)\times4)\times2$와 $(8/2)\times(4\times2)$는 모두 제수가 2고 값이 32다. $T_X=8/(2\times4)$로 두면 첫째만 $E_X$에 어긋난다. 본문의 E는 이 두 나무를 구별할 필요가 없었다.

거부를 허용하면 I와 H를 만족하는 54개에서 $T_J=1,16,\bot$이 18개씩이다. \inpaper{ko:sec16}{§16}의 {\bfseries\color{Deep}강한 E}는 H를 만족하는 유일한 행 $J$에서 $B_J$의 앞 세 입력으로 된 부분식과 따로 쓴 $T_J$의 결합이 같도록 요구한다. 따라서 $T_J=1$인 18개가 남는다. $B_X,T_X$만 거부할 수 있어 거부가 없는 것이 $5\cdot2=10$개, 한 식을 거부한 것이 $5+2=7$개, 두 식을 거부한 것이 1개다. $T_X$에는 $1,16,\bot$이 여섯 개씩 남는다. {\bfseries\color{Deep}약한 E}에서는 따로 쓴 식을 읽은 경우에만 그 결합을 대조하므로 $T_J=\bot$인 18개까지 통과한다.

{\bfseries\color{Deep}어느 조건을 빼면 16이 남는가?} 거부 없는 400개 배정에서 \inpaper{ko:sec9}{§9}의 결정표 한 장으로 여섯 식을 모두 읽을 수 있다는 조건을 $K$라 하자. 여기서만 H와 E를 따로 적용하기 위해 H를 만족하는 행이 없으면 E로는 그 배정을 거르지 않는다. H와 E를 함께 적용하는 뜻은 \inpaper{ko:sec16}{§16}과 같다.

\begin{datatable}
\begin{longtable}{@{}>{\RaggedRight\arraybackslash}p{133.02pt}>{\RaggedRight\arraybackslash}p{151.43pt}>{\RaggedRight\arraybackslash}p{160.59pt}@{}}
\toprule
\rowcolor{Pale} {\sffamily\bfseries\color{Deep}유지한 조건} & {\sffamily\bfseries\color{Deep}$(A_J,B_J,T_J)$} & {\sffamily\bfseries\color{Deep}$(A_X,B_X,T_X)$} \\
\midrule\endhead
$K$, I, E & $(8,32,16)$ & $(8,32,16)$ \\
\addlinespace[1.5pt]
I, H & $(2,2,16)$ & $(8,32,16)$ \\
\addlinespace[1.5pt]
H, E & $(8,32,16)$ & $(2,2,1)$ \\
\bottomrule
\end{longtable}
\end{datatable}

값이 32인 $B_\sigma$는 왼쪽부터 계산하고 값이 2인 $B_\sigma$에는 명제 16.1의 결합을 쓴다. 첫 행에서는 모두 왼쪽부터 읽으므로 결정표 한 장이면 된다. 둘째 행에서는 $B_J$의 앞부분이 1인데 따로 쓴 $T_J$는 16이어서 E가 깨진다. 마지막 행에서는 $X$가 H와 E를 함께 만족하는 대신 $A_X=2$여서 I가 깨진다. 명제 9.4와 16.1은 각각 $K$와 H, 또는 I와 H와 E로 $T_J=1$을 보장한다. 이 두 묶음이 모두 깨지려면 H가 빠지거나, H가 남는다면 $K$와 함께 E 또는 I가 빠져야 한다. 표의 세 배정이 이 경우를 모두 덮으므로 네 조건에서 고를 수 있는 최소 묶음은 이 둘뿐이다.

{\bfseries\color{Deep}부분식과 대입.} 식을 나무로 읽는 규칙을 $P$라 하자. I와 H 아래에서 $B_J$의 나눗셈 부분식을 잎 $z$로 줄이면 $z\times2$가 남는다. 이렇게 남은 두 잎과 곱셈 기호로 이루어진 나무를 $R$이라 하자. 이때 E가 성립할 필요충분조건은 $T_J$를 따로 읽을 수 있고 $P(B_J)=R[z\leftarrow P(T_J)]$인 것이다. $R$은 이미 읽은 $B_J$에서 얻으므로 여섯 식 밖의 $z\times2$를 따로 읽을 필요가 없다.

이번에는 대입 전후의 식을 모두 읽을 수 있다고 하자. 바깥 식 $W$에서 한 번만 쓰인 문자 $z$를 괄호로 감싼 $U$로 바꾸고 바깥의 표지들을 그대로 둔다. 먼저 대입하고 읽는 일과, 먼저 읽고 그 잎에 $P(U)$를 붙이는 일이 일치할 조건은

\deqn{P\bigl(W[z\leftarrow(U)]\bigr)=P(W)\bigl[z\leftarrow P(U)\bigr]}

이다. $(ab)/c$와 $a(b/c)$처럼 값이 늘 같아도 결합은 다를 수 있으므로 나무를 대조한다. 문자 앞의 병치만 먼저 묶고 그 밖에는 왼쪽부터 읽어 보자. $8\div2z$를 읽고 $z=2+2$를 넣을 때는 1이고 먼저 대입하면 16이다. 병치 표지를 유지했는데도 문자 자리에 합을 적자 제수의 끝이 바뀐 것이다. 일률적으로 왼쪽부터 읽으면 어느 순서로 대입해도 16이고, 병치를 먼저 묶으면 두 경우 모두 1이다. 이 세 읽기 가운데 문자 앞에서만 병치를 먼저 묶을 때 대입 순서에 따라 결합이 달라진다. 한편 $8\div2\times z$에 $1+1$과 $2+2$를 각각 넣을 때 위 등식이 성립하면 두 바깥 나무가 같다. 이때에는 I가 정한 $A_X$의 결합을 옮겨 $T_X=16$을 얻는다.

\disub{ko:secE.2}{E.2 원식을 두 번째 배분에 직접 넣은 여덟 식}{E.2 원식을 두 번째 배분에 직접 넣은 여덟 식}

\inpaper{ko:sec16}{§16}에서는 $B_J$의 앞부분을 떼어 읽어 $T_J$를 정했다. 이번에는 $1/4=2/8$을 써서 $T_\sigma$가 직접 들어가는 비교를 만든다. 등분으로 보면 넷 중 하나를 취한 뒤 각 조각을 다시 반으로 갈라 여덟 중 둘을 취하는 경우다. \inpaper{ko:sec16}{§16}의 여섯 식에 다음 두 줄을 더한다.

\deqn{C_\sigma=8\div2\,\sigma\,(4+4)\times2,\qquad \sigma\in\{J,X\}.}

첫 배분에서 I와 H를 적용하면 표지가 $J$로 정해진다. E를 덜어 내고 두 번째 배분에도 이 표지를 써서 $T_J=C_J$로 둔다. $T_J$와 $C_J$의 입력의 곱은 64와 256이고 제수 후보는 각각 $\{2,8\}$과 $\{2,16,32\}$다. 제수가 두 배가 되는 짝은 $8\to16$뿐이다. 따라서 $T_J=C_J=1$이다. 이 비교는 $C_J$의 나무까지 결정한다.

거부가 없으면 나무 배정은 $400\cdot5^2=10{,}000$개다. 각 행은 I와 H를 지킨 배정에서 출발해 적힌 조건만 더한 결과다.

\begin{datatable}
\begin{longtable}{@{}>{\RaggedRight\arraybackslash}p{226.03pt}>{\RaggedLeft\arraybackslash}p{105.42pt}>{\RaggedLeft\arraybackslash}p{113.59pt}@{}}
\toprule
\rowcolor{Pale} {\sffamily\bfseries\color{Deep}I와 H에 더한 조건} & {\sffamily\bfseries\color{Deep}$T_J=1$} & {\sffamily\bfseries\color{Deep}$T_J=16$} \\
\midrule\endhead
없음 & 250 & 250 \\
\addlinespace[1.5pt]
E & 250 & 0 \\
\addlinespace[1.5pt]
$T_J=C_J$ & 50 & 0 \\
\addlinespace[1.5pt]
어느 한 표지에서 $T_\sigma=C_\sigma$ & 70 & 25 \\
\bottomrule
\end{longtable}
\end{datatable}

$T_J=1$인 250개에서 $C_J=1$인 결합은 다섯 중 하나다. E만으로는 남아 있던 $C_J=1/4$와 $C_J=64$가 같은 표지의 비교에서 각각 100개씩 빠진다. 두 번째 비교를 $X$에 맡기면 $T_X=C_X=1$이 되어 $B_X,C_J$에 다섯 선택씩 남는다. 이 중 $T_J=1$인 열에서는 $C_J=1$인 다섯 개를 이미 세었으므로 $50+25-5=70$개다. $T_J=16$인 열에서는 25개가 모두 새로 남는다.

거부를 허용한 배정에 I, H, $T_J=C_J$를 차례로 적용하면

\deqn{104{,}976\longrightarrow34{,}992\longrightarrow1{,}944\longrightarrow108}

이다. 처음 세 수는 여섯 식의 해당 집계에 $C_J,C_X$의 선택 수 $6^2$을 곱한 값이다. 마지막 비교에서는 $T_J,C_J$의 $3\cdot6$가지 선택 중 한 쌍만 가능하므로 108개 모두 $T_J=1$을 준다. 표지를 다시 고를 수 있으면 $T_X=C_X=1$일 때 $B_X,C_J$에 여섯 선택씩 남는다. $T_J=1$인 경우에는 이미 센 여섯 개가 겹쳐 $108+36-6=138$개가 되고, $T_J=16$과 $T_J=\bot$인 경우에도 각각 36개가 남는다.

\disub{ko:secE.3}{E.3 한 조각을 취한 횟수도 식에 쓴 경우}{E.3 한 조각을 취한 횟수도 식에 쓴 경우}

$G_\sigma(t,u)=8\div2\,\sigma\,(t)\times u$로 쓰고 $t=2,4,8$은 각각 $(1+1),(2+2),(4+4)$로 적는다. 등분의 예에서 한 조각을 취한 줄에도 $\times1$을 붙인다. 표지마다 $A_\sigma,T_\sigma$와 $G_\sigma(2,1),G_\sigma(4,2),G_\sigma(4,1),G_\sigma(8,2)$가 있다. 거부 없이 각 결합을 고르면 $(2^2\cdot5^4)^2=6{,}250{,}000$개다.

두 표지 각각에서 $G_\sigma(2,1)=A_\sigma$, $G_\sigma(4,1)=T_\sigma$를 요구한다. 절반을 비교할 때는 $G_\sigma(2,1)$과 $G_\sigma(4,2)$를, 4분의 1을 비교할 때는 $G_\sigma(4,1)$과 $G_\sigma(8,2)$를 맞댄다. 다음 표의 괄호는 해당 값을 주는 긴 나무의 수다. 끝의 1까지 나누어도 전체값이 달라지지 않아 $u=1$인 줄에서는 합에서 끝나는 나무 하나와 1까지 나누는 나무 둘을 함께 센다.

\begin{datatable}
\begin{longtable}{@{}>{\RaggedRight\arraybackslash}p{73.22pt}>{\RaggedRight\arraybackslash}p{145.49pt}>{\RaggedRight\arraybackslash}p{151.41pt}>{\RaggedLeft\arraybackslash}p{67.73pt}@{}}
\toprule
\rowcolor{Pale} {\sffamily\bfseries\color{Deep}비교} & {\sffamily\bfseries\color{Deep}한 조각을 적은 식의 값} & {\sffamily\bfseries\color{Deep}두 조각을 적은 식의 값} & {\sffamily\bfseries\color{Deep}공통값} \\
\midrule\endhead
절반 & $2\ (3),\ 8\ (2)$ & $1/2\ (2),\ 2\ (1),\ 32\ (2)$ & 2 \\
\addlinespace[1.5pt]
4분의 1 & $1\ (3),\ 16\ (2)$ & $1/4\ (2),\ 1\ (1),\ 64\ (2)$ & 1 \\
\bottomrule
\end{longtable}
\end{datatable}

$u=1$인 긴 식의 값을 고르면 그 값에 맞는 짧은 나무는 하나다. I에 따라 $A_X=8$이므로 첫 비교를 맡는 행은 $J$다. 두 번째까지 $J$가 맡으면 $J$에서 $3\cdot1\cdot3\cdot1=9$개, $X$에서 $2\cdot5^3=250$개가 남는다. 두 행을 짝지은 $9\cdot250=2{,}250$개 모두 $T_J=1$이다.

두 번째 표지를 바꿀 수 있으면 $X$가 두 번째 비교를 맡을 때 $2\cdot5\cdot3\cdot1=30$개를 택할 수 있다. 이때 $T_J=16$이면 $J$에서 $3\cdot1\cdot2\cdot5=30$개가 가능하여 900개가 남는다. $T_J=1$이면서 앞의 2,250개와 겹치지 않으려면 $G_J(8,2)\ne1$이어야 한다. 이 경우 $J$의 선택은 $3\cdot1\cdot3\cdot4=36$개다. 따라서 표지를 다시 고를 때 $T_J=1$인 배정은 $2{,}250+36\cdot30=3{,}330$개다.

값 16을 남긴 900개에서는 모두 첫 비교를 $J$가, 둘째 비교를 $X$가 맡았다. 첫 비교에서 $G_J(4,2)=2$이므로 그 나무 안에서 마지막 2를 곱하기 직전의 값은 1이다. 바로 그 부분식을 떼어 쓴 $T_J$가 16이어서, \inpaper{ko:sec16}{§16}의 E를 더하면 이 900개가 모두 빠진다.

\disub{ko:secE.4}{E.4 모든 나눗셈 부분식을 따로 읽는 네 입력}{E.4 모든 나눗셈 부분식을 따로 읽는 네 입력}

\inpaper{ko:sec16.2}{§16.2}에서 대조한 두 읽기는 모두 $8\div2\times(2+2)$를 16으로 계산한다. 이 절에서는 두 읽기가 공유하는 $T_X=16$을 전제로 삼는다. I가 정하는 $A_X$에서는 합이 2이고 $T_X$에서는 4이므로, 식마다 결합을 독립적으로 고를 때 두 식의 결합은 달라질 수 있다. 예를 들어 $(A_X,A_J)=(8,2)$와 $(T_X,T_J)=(1,16)$을 고르면 I를 지키면서 각 쌍이 두 끝을 모두 나타낸다.

\deqn{8\div2\,\sigma\,(2+2)\,\tau\,(3),\qquad \sigma,\tau\in\{J,X\}}

의 네 줄에서 거부 없이 결합을 독립적으로 고른다. 여기서는 실제 나눗셈을 뿌리로 갖는 부분식을 어느 줄에서든 따로 읽으면 같은 결합을 얻도록 요구한다. 이를 $E_{\div}$라 하자. 제수가 둘째 자리에서 끝나면 나눗셈 부분식은 $8\div2$이고 넷째에서 끝나면 줄 전체다. 셋째에서 끝나는 경우에만 $T_\sigma$와 대조할 일이 생긴다. 이때 나눗셈의 값은 1이므로 $T_X=16$인 한 첫 곱의 표지는 반드시 $J$이고 $T_J=1$이어야 한다. 따라서 $E_{\div}$ 아래에서는 셋째 끝을 한 번이라도 쓰는 것으로 충분하다. 세 끝을 모두 쓰도록 요구하면 몇 개가 남는지도 따로 센다.

\begin{datatable}
\begin{longtable}{@{}>{\RaggedRight\arraybackslash}p{58.27pt}>{\RaggedLeft\arraybackslash}p{62.89pt}>{\RaggedLeft\arraybackslash}p{139.49pt}>{\RaggedLeft\arraybackslash}p{60.48pt}>{\RaggedLeft\arraybackslash}p{109.51pt}@{}}
\toprule
\rowcolor{Pale} {\sffamily\bfseries\color{Deep}$T_J$} & {\sffamily\bfseries\color{Deep}전체} & {\sffamily\bfseries\color{Deep}세 끝을 모두 표현} & {\sffamily\bfseries\color{Deep}$E_{\div}$} & {\sffamily\bfseries\color{Deep}두 조건 모두} \\
\midrule\endhead
1 & 625 & 240 & 400 & 104 \\
\addlinespace[1.5pt]
16 & 625 & 240 & 256 & 0 \\
\bottomrule
\end{longtable}
\end{datatable}

각 줄에서 끝 $2,3,4$의 나무 수가 $2,1,2$이므로 세 끝을 모두 쓴 수는 포함배제로 $5^4-2\cdot3^4-4^4+2\cdot2^4+1=240$이다. $T_J=1$이면 $E_{\div}$를 지키는 선택은 $5^2\cdot4^2=400$개다. 여기서 셋째 끝이 없는 $4^4$개를 빼고, 셋째 끝이 있으나 둘째 또는 넷째 끝이 빠지는 경우를 각각 $3^2\cdot2^2-2^4$개씩 빼면 104개가 된다. $T_J=16$이면 어느 줄에서도 셋째 끝을 쓸 수 없다.

이제 $E_{\div}$를 지키면서 첫 간격에서만 나누는 임의 길이의 식을 보자. 긴 줄에서 제수가 $e$에서 끝나면 앞 $e$개가 바로 나눗셈 부분식이다. 그러므로 길이 $e$의 앞부분을 어떤 표지로 써도 끝 $e$를 나타내지 못한다면, 뒤에 곱을 몇 번 더 잇더라도 그 자리에서 제수를 닫을 수 없다. 이때 다른 끝은 여전히 가능하다. 예를 들어 첫 두 곱이 연달아 병치될 때만 처음의 연속한 병치 구간 끝까지 나누고, 그 밖에는 첫 제수 자리에서 닫자. 제수 안팎의 곱을 각각 왼쪽부터 묶으면 나눗셈을 떼어 읽어도 같은 결합이 남는다. 이 읽기는 $T_J=T_X=16$이면서 $8\div2(2+2)(3)$에서는 넷째 자리까지 나누어 $1/3$을 낸다.

\disub{ko:secE.5}{E.5 병치한 구간을 옮겨 얻는 제수의 비}{E.5 병치한 구간을 옮겨 얻는 제수의 비}

양수 $a,b$ 뒤에 양수 $z_1,\ldots,z_m$이 온다고 하자. 첫 간격에서만 나누고 나머지 기호는 곱이다. $p_0=1$, $p_i=z_1\cdots z_i$로 쓴다. 여기서는 \inpaper{ko:sec17}{§17}과 달리 $b$ 뒤에서 제수에 든 인수의 수 $j$로 끝을 센다. $j=0$이면 $b$에서 닫는다. $0\le j\le m$에서 제수와 전체값은 각각

\deqn{D_j=bp_j,\qquad F_j=\frac{ap_m}{bp_j^2}}

이다. 시험할 자리를 $i$로 택하고 $Z_i=p_m/p_i$라 놓으면 \inpaper{ko:sec1}{§1}의 관계로부터

\deqn{G_{ij}=\sqrt{\frac{ap_i}{b}\frac{F_j}{Z_i}}=\frac{ap_i}{D_j},
\qquad \frac{G_{ij}}{a/b}=\frac{p_i}{p_j}=\sqrt{\frac{F_j}{F_i}}}

를 얻는다. 끝을 한 칸 옮기면 $F_{j+1}/F_j=1/z_{j+1}^2$이고, 시험한 자리를 그대로 두면 $G_{i,j+1}/G_{ij}=1/z_{j+1}$이다. $T_J$에서 합까지 시험하고 실제로도 합까지 나누면 몫은 1이고 $G$는 4다. $G/(a/b)=1$은 시험한 제수와 실제 제수의 수치가 같다는 뜻이다. $G$는 주어진 전체값에서 계산하므로 독립된 관측을 더하지 않는다.

$m\ge2$라 하고 $b$ 뒤의 처음 $i$개를 병치하고 나머지 곱은 명시한 줄을 $J_i$라 쓰자. $1\le i\le m$인 이 줄들에 같은 배분 관계를 맡긴다. 구체적으로 각 줄의 전체값 $F^{(i)}$에 대해 $p_i F^{(i)}/Z_i$가 모두 같다고 요구한다. 위 식에서 $a,b$가 고정되었으므로 이는 $G$가 일정하다는 뜻이다.

{\bfseries\color{Deep}명제 E.1.} $P_+=\{p_1,\ldots,p_m\}$, $P=P_+\cup\{1\}$이라 하고 서로 다른 접두곱의 수를 $h=|P_+|$라 하자. 각 줄의 결합을 독립적으로 고르고 실제 제수를 $D^{(i)}$라 하면 가능한 공통 배율 $q=D^{(i)}/(bp_i)$는 정확히

\deqn{q>0,\qquad qP_+\subseteq P}

를 만족하는 수다. 1 이외의 배율이 있을 필요충분조건은 어떤 $d>0$, $d\ne1$에 대해 $P_+=\{d,d^2,\ldots,d^h\}$인 것이다. 이때 추가 배율은 $1/d$ 하나다.

{\bfseries\color{Deep}증명.} 각 실제 제수는 $b$에 $P$의 원소를 곱한 수여야 한다. 역으로 포함관계가 성립하면 각 줄에서 $p_j=qp_i$인 자리를 골라 그곳까지 나누면 된다. $q=1$은 항상 가능하다. $q<1$이면 $q\min P_+$는 $P_+$ 밖의 1이어야 한다. $P_+$를 오름차순으로 놓으면 $qP_+$는 $P$에서 최댓값을 뺀 집합과 크기가 같고 그 안에 들어간다. 따라서 순서대로 한 칸씩 내려가 $P_+$는 $1/q$의 첫 $h$개 양의 정수 거듭제곱이다. $q>1$이면 $q\max P_+=1$에서 시작하여 내림차순으로 같은 논증을 쓴다. 역으로 이런 거듭제곱 집합은 $1/d$를 곱하면 포함관계를 만족한다. $\square$

배율 $q$에서 $i$째 줄에 가능한 끝은 $p_j=qp_i$인 모든 $j$다. 모든 $z_i>1$이면 접두곱이 엄격히 증가하므로 거듭제곱 집합이 되는 경우는 모든 $z_i$가 같을 때뿐이다. 이때는 $q=1,1/d$에서 각각 $j=i,i-1$이 된다. 따라서 모든 $z_i>1$일 때 각 줄의 끝이 유일할 필요충분조건은 서로 다른 두 인수가 있는 것이다. 분수를 허용하면 $z_1=4,z_2=1/2$에서 $P_+=\{4,2\}$이므로 $q=1,1/2$가 모두 가능하다. 한편 $z_1=2,z_2=1/2$에서는 $q=1$뿐이어도 $p_0=p_2$여서 둘째 줄의 제수 값 $b$를 두 자리에서 얻는다.

\disub{ko:secE.6}{E.6 두 표지를 맞바꾼 비교}{E.6 두 표지를 맞바꾼 비교}

\inpaper{ko:sec16}{§16}의 $T_\sigma$에서 합까지 나누는 경우를 시험하자. 두 보조식이 같은 줄을 공유하는 위치를 바꾸면 어느 표지에서 이 제수를 얻게 될까? 입력이 $(8,2,2,3)$인 두 보조식 $L_\sigma,R_\sigma$에서는 각각 제수 12와 4를 시험한다. 앞의 $G$를 표에 적으면 다음과 같다.

\begin{datatable}
\begin{longtable}{@{}>{\RaggedRight\arraybackslash}p{192.60pt}>{\RaggedLeft\arraybackslash}p{81.05pt}>{\RaggedLeft\arraybackslash}p{81.05pt}>{\RaggedLeft\arraybackslash}p{83.14pt}@{}}
\toprule
\rowcolor{Pale} {\sffamily\bfseries\color{Deep}실제 제수} & {\sffamily\bfseries\color{Deep}2} & {\sffamily\bfseries\color{Deep}4} & {\sffamily\bfseries\color{Deep}12} \\
\midrule\endhead
전체값 & 24 & 6 & $2/3$ \\
\addlinespace[1.5pt]
$L_\sigma$에서 계산한 $G$ & 24 & 12 & 4 \\
\addlinespace[1.5pt]
$R_\sigma$에서 계산한 $G$ & 8 & 4 & $4/3$ \\
\bottomrule
\end{longtable}
\end{datatable}

각 보조식을 목표와 비교할 때 같은 표지에서 $G$가 일치해야 한다. 목표와 $L,R$에서 $(p_i,Z_i)$는 차례로 $(4,1),(6,1),(2,3)$이므로 비교할 등식은 $4T_\sigma=6L_\sigma$와 $4T_\tau=(2/3)R_\tau$다. 시험할 자리는 한 보조식의 두 표지에서 같으며, 각 비교에 쓰는 표지는 다시 골라도 된다. 또 \inpaper{ko:sec17.3}{§17.3}의 $T_\sigma=V_\sigma$를 어느 한 표지에서 요구한다. 여기서는 거부 없이 읽으며 I, H, E를 따로 부과하지 않는다.

목표의 $G$는 4 또는 16이므로 두 보조식과 겹치는 수는 각각 4뿐이다. 이때 목표의 전체값은 1이고 $L$의 값은 $2/3$, $R$의 값은 6이다. 두 보조식이 한 표지에서 같은 식이라면 거기서 두 값을 함께 낼 수 없으므로 적어도 한 비교는 두 식이 다른 쪽에서 성립해야 한다. 이것만으로도 그쪽 목표의 값은 1이다. 다른 쪽에는 아직 1과 16이 모두 가능하다. 이제 $V_\sigma$와의 비교를 더하면 그 공통값은 16이므로 다른 쪽 목표가 16으로 정해지고, 두 보조식과의 비교는 모두 목표가 1인 쪽에서 이루어진다.

\begin{datatable}
\begin{longtable}{@{}>{\RaggedRight\arraybackslash}p{164.75pt}>{\RaggedRight\arraybackslash}p{62.73pt}>{\RaggedRight\arraybackslash}p{65.18pt}>{\RaggedRight\arraybackslash}p{68.99pt}>{\RaggedRight\arraybackslash}p{68.99pt}@{}}
\toprule
\rowcolor{Pale} {\sffamily\bfseries\color{Deep}두 보조식의 곱 표지} & {\sffamily\bfseries\color{Deep}$L_J$} & {\sffamily\bfseries\color{Deep}$R_J$} & {\sffamily\bfseries\color{Deep}$L_X$} & {\sffamily\bfseries\color{Deep}$R_X$} \\
\midrule\endhead
$X$에서 같은 식 & $JJ$ & $JX$ & $XX$ & $XX$ \\
\addlinespace[1.5pt]
$J$에서 같은 식 & $JJ$ & $JJ$ & $XX$ & $XJ$ \\
\bottomrule
\end{longtable}
\end{datatable}

예를 들어 $JX$는 $8\div2(2)\times(3)$이다. 같은 식에는 같은 나무를 배정한다. 이 조건이 맡는 역할을 살피려고 다음 표의 마지막 행에서는 같은 식이 두 번 나온 자리에 나무를 따로 배정했다.

\begin{datatable}
\begin{longtable}{@{}>{\RaggedRight\arraybackslash}p{130.49pt}>{\RaggedLeft\arraybackslash}p{69.33pt}>{\RaggedLeft\arraybackslash}p{119.01pt}>{\RaggedLeft\arraybackslash}p{119.01pt}@{}}
\toprule
\rowcolor{Pale} {\sffamily\bfseries\color{Deep}공유 조건} & {\sffamily\bfseries\color{Deep}전체 배정} & {\sffamily\bfseries\color{Deep}$(T_J,T_X)=(1,16)$} & {\sffamily\bfseries\color{Deep}$(T_J,T_X)=(16,1)$} \\
\midrule\endhead
$X$에서 같은 식 & 2,000 & 20 & 0 \\
\addlinespace[1.5pt]
$J$에서 같은 식 & 2,000 & 0 & 20 \\
\addlinespace[1.5pt]
두 출현을 별도로 허용 & 10,000 & 100 & 100 \\
\bottomrule
\end{longtable}
\end{datatable}

같은 식이 한 쌍이면 배정 수는 $2^4\cdot5^3$이다. 목표 두 칸과 값 16인 쪽의 $V$가 정해지고, 나머지 $V$는 두 가지다. 비교에 쓰인 $L,R$은 각각 두 나무와 한 나무를 허용하고, 공유된 보조식은 다섯 나무가 자유로워 $2\cdot2\cdot1\cdot5=20$개가 남는다. 두 자리에 나무를 따로 배정하면 마지막 다섯 선택이 $5^2$으로 늘어난다. 표지를 맞바꿔도 수치 비교는 그대로다. 어느 표지에서 목표가 1이 되는지를 정한 것은 두 보조식이 같은 줄을 공유하는 위치다.

\disub{ko:secE.7}{E.7 입력을 바꿀 때 결합을 고정하면}{E.7 입력을 바꿀 때 결합을 고정하면}

양수 $a,b,t,u$를 쓴 $a\div b(t)\times u$에서 다섯 나무 중 하나를 정하고, 두 입력을 함께 두 배로 늘린다. 마지막 두 열은 바꾼 뒤의 전체값을 원래 값으로 나눈 비다.

\begin{datatable}
\begin{longtable}{@{}>{\RaggedRight\arraybackslash}p{79.95pt}>{\RaggedLeft\arraybackslash}p{68.26pt}>{\RaggedRight\arraybackslash}p{74.87pt}>{\RaggedLeft\arraybackslash}p{104.22pt}>{\RaggedLeft\arraybackslash}p{103.33pt}@{}}
\toprule
\rowcolor{Pale} {\sffamily\bfseries\color{Deep}제수의 끝} & {\sffamily\bfseries\color{Deep}나무 수} & {\sffamily\bfseries\color{Deep}전체값} & {\sffamily\bfseries\color{Deep}$b,u$를 두 배로} & {\sffamily\bfseries\color{Deep}$t,u$를 두 배로} \\
\midrule\endhead
$b$ & 2 & $atu/b$ & 1 & 4 \\
\addlinespace[1.5pt]
$t$ & 1 & $au/(bt)$ & 1 & 1 \\
\addlinespace[1.5pt]
$u$ & 2 & $a/(btu)$ & $1/4$ & $1/4$ \\
\bottomrule
\end{longtable}
\end{datatable}

$b$는 항상 제수 안에 있어 $b,u$를 함께 바꾸면 $u$가 밖에 있는 두 행에서 변화가 상쇄된다. $t,u$를 함께 바꾸면 \inpaper{ko:sec3}{§3}의 배율 $2^{s_t+s_u}$가 1일 때 두 부호가 반대다. 제수가 중간 자리를 건너뛸 수 없으므로 $t$가 안에, $u$가 밖에 있어야 한다.

결합을 매번 고를 때는 어떻게 되는가? $K=a/b$로 놓고 $t,u$에 같은 양수 $\lambda$를 곱하면 가능한 전체값은

\deqn{\left\{Ktu\lambda^2,\quad Ku/t,\quad K/(tu\lambda^2)\right\}}

이다. 서로 다른 두 배율 $\lambda,\mu$에서 가운데 값 외에 공통값이 있으려면 증가하는 항과 감소하는 항이 만나야 하므로 $\lambda\mu tu=1$이다. 이때 양끝의 서로 다른 두 값이 자리를 바꾸므로 적어도 하나는 가운데 값과 다르다. 서로 다른 세 배율에서는 가운데 값만 공통으로 남는다. 다른 값은 증가하는 항과 감소하는 항에서 한 번씩밖에 얻지 못하기 때문이다. 다만 특정 배율에서는 다른 끝도 이 공통값을 낸다. 첫 끝과 마지막 끝에서 이 값을 얻을 조건은 각각 $\lambda t=1$, $\lambda u=1$이다. E.3의 맨 끝 1이 바로 두 번째 경우다.

같은 나무에서 마지막 곱셈을 나눗셈으로 바꾸는 비교도 가능하다. $n\ge3$인 입력열에서 첫 간격은 나눗셈, 중간 간격들은 곱셈이고 마지막 기호만 바꾼다. 마지막 기호의 오른쪽 자식은 마지막 잎 하나이므로 그 잎의 부호만 뒤집힌다. 마지막 두 입력에 같은 $k>1$을 곱하면 두 부호가 반대인 쪽에서만 값이 보존된다.

첫 제수의 끝을 $j$라 하면 마지막 기호가 곱셈일 때는 $j=n-1$에서만, 나눗셈일 때는 $j\ne n-1$에서만 보존된다. 카탈란 수를 $C_r=\binom{2r}{r}/(r+1)$이라 하면 $j$에 해당하는 나무 수는 $C_{j-2}C_{n-j}$다. 제수 안의 $j-1$개를 묶고 첫 나눗셈 전체를 한 잎으로 줄인 뒤 남은 $n-j+1$개를 묶으면 된다. 따라서 통과하는 나무는 차례로 $C_{n-3}$개와 $C_{n-1}-C_{n-3}$개이고, 제수 끝 목록은 한 개와 $n-2$개다. 네 입력에서 나눗셈으로 끝나는 쪽은 네 나무가 통과해도 목록은 $(2,4)$와 $(4,4)$만 남는다.

\disub{ko:secE.8}{E.8 비교에 쓸 양을 먼저 확인하는 두 예}{E.8 비교에 쓸 양을 먼저 확인하는 두 예}

한 개에 3원인 물건 여섯 개를 두 봉지에 $x,y$개씩 나누면 총액은 18원이다. $3\times x+3\times y$의 다섯 결합에서 두 결합은 언제나 같은 값을 주어 한 행에 적었다.

\begin{datatable}
\begin{longtable}{@{}>{\RaggedRight\arraybackslash}p{205.31pt}>{\RaggedLeft\arraybackslash}p{77.51pt}>{\RaggedLeft\arraybackslash}p{77.51pt}>{\RaggedLeft\arraybackslash}p{77.51pt}@{}}
\toprule
\rowcolor{Pale} {\sffamily\bfseries\color{Deep}결합} & {\sffamily\bfseries\color{Deep}$(2,4)$} & {\sffamily\bfseries\color{Deep}$(1,5)$} & {\sffamily\bfseries\color{Deep}$(3,3)$} \\
\midrule\endhead
$(3x)+(3y)$ & 18 & 18 & 18 \\
\addlinespace[1.5pt]
$((3x)+3)y$ & 36 & 30 & 36 \\
\addlinespace[1.5pt]
$(3(x+3))y$와 $3((x+3)y)$ & 60 & 60 & 54 \\
\addlinespace[1.5pt]
$3(x+(3y))$ & 42 & 48 & 36 \\
\bottomrule
\end{longtable}
\end{datatable}

셋째 행의 60은 처음 두 분할에서 일치하지만 총액과 대조하면 첫 분할에서 이미 제외된다. 첫 행은 분배법칙에 따라 언제나 $3(x+y)$이다. 기호별 순위와 동순위의 결합 방향을 고정하면 덧셈이 앞설 때는 $x+3$이 묶이고, 동순위에서는 왼쪽부터 읽으면 $3y$가, 오른쪽부터 읽으면 $3x$가 갈라진다. 두 곱을 모두 지키려면 곱셈이 앞서야 하며 이 규칙은 $2+3\times4$에서도 $3\times4$를 먼저 묶는다.

총액을 미리 주지 않고 분할마다 결합을 다시 고르면 몇 번의 비교로 충분할까? $a,s>0$을 고정하고 $0<x<s$, $y=s-x$로 두면 $a\times x+a\times y$의 다섯 결합에서 얻은 값을 $a$로 나눈 결과는

\deqn{s,\quad (x+1)(s-x),\quad (x+a)(s-x),\quad x+a(s-x)}

중 하나다. $z\ne s$를 정하자. 끝의 일차식이 $z$를 내지 못하면 두 이차식에서 합쳐 많아야 네 곳에서 $z$가 나온다. 끝 식이 $z$를 내면 $a\ne1$이고 $z$는 $s$와 $as$ 사이에 있다. 두 이차식의 $x=0$에서의 값이 각각 $s,as$이므로 하나는 $z$보다 높게 출발한다. 그 식에서 $z$를 빼면 최고차항 계수가 음수이고 상수항은 양수라 양의 근이 하나뿐이다. 나머지 이차식과 일차식에서 두 곳과 한 곳을 더해도 네 곳이다. 따라서 서로 다른 다섯 $x$에서 얻는 공통값은 원래 단위로 $as$뿐이다. 네 곳으로는 부족할 때가 있다. $a=3,s=8$이면 $x=2,3,5,6$에서 24 외에 54도 얻는다. 차례로 위 목록의 둘째, 넷째, 둘째, 셋째 식을 택하면 된다.

앞의 예에서는 서로 다른 분할에서 값이 같아도 그 값이 실제 총액과 다를 수 있었다. 반대로 한 조각을 되풀이해 더한 값이 전체와 같으면, 조각들의 크기도 모두 같다고 볼 수 있을까? 크기가 $1,3,2,2$인 네 조각의 합은 8이고 크기 2인 한 조각을 네 번 더해도 8이다. 원래 합을 $V$라 하고 기준 조각 $q_j$와 같은 크기의 조각으로 $q_i$ 하나만 바꾸면 $V'=V-q_i+q_j$이므로 $V'=V$와 $q_i=q_j$가 동치다. 매번 원래 네 조각으로 되돌리고 셋째 조각을 기준으로 첫째, 둘째, 넷째를 차례로 바꾸면 $9,7,8$을 얻는다. 네 조각이 모두 2이면 세 번 모두 8로 돌아온다.

\diheading{ko:secF}{부록 F 정확한 최종값에서 결합을 읽는 두 절차}{부록 F}{\textcolor{Teal}{부록 F}\quad 정확한 최종값에서 결합을 읽는 두 절차}

\disub{ko:secF.1}{F.1 두 자리 관측으로 자식과 연산을 함께 정하는 법}{F.1 두 자리 관측으로 자식과 연산을 함께 정하는 법}

{\bfseries\color{Deep}정리 19.1의 증명.} \inpaper{ko:sec19.2}{§19.2}에서 한 자식의 입력을 고정하고 1을 빼면 다른 자식의 값이나 그 역수에 일정한 수가 곱해진다. 자식에서도 같은 절차를 반복하려면 관측표에서 이 상수배와 역수를 어떻게 알아낼까? 부분식의 실제 함수를 $G$라 하고, 그 변수들에 대한 기준행과 한 자리 행, 두 자리 행에 적힌 값이

\deqn{T=kG^\varepsilon,\qquad k>0,\qquad \varepsilon\in\{1,-1\}}

꼴이라고 하자. 처음에는 $k=\varepsilon=1$이다. 자식으로 내려갈 때마다 두 수가 달라질 수 있으므로, 이들을 모르는 상태에서 먼저 $\varepsilon$을 알아낸 뒤 $G$의 두 자식을 가른다.

각 변수를 한 번씩만 쓰므로 한 잎의 값을 바꿀 때 그 잎에서 뿌리로 가는 경로 밖의 자식들은 값이 고정된다. 양수에서 각 단계의 값은 이 경로를 따라 올라온 값에 대해 엄격히 증가하거나 감소한다. 따라서 $T_i-T_0$은 언제나 0과 다르다. 잎 하나만 있으면 이 차이의 부호가 곧 $\varepsilon$이다.

{\bfseries\color{Deep}표가 역수로 주어졌는지 결정한다.} 잎이 둘 이상일 때 모든 쌍에 대하여

\deqn{s_{ij}=\operatorname{sgn}\bigl(\Delta_{ij}(T)(T_i-T_0)(T_j-T_0)\bigr)}

를 구한다. $i,j$가 $G$의 뿌리에서 서로 다른 자식에 속한다고 하자. 왼쪽 함수와 오른쪽 함수 또는 그 역수를 각각 $u,v$로 쓰면, $i$가 왼쪽일 때 네 값은

\deqn{G_0=1+u_0v_0,\quad G_i=1+u_iv_0,\quad
G_j=1+u_0v_j,\quad G_{ij}=1+u_iv_j}

이다. 따라서 $\Delta_{ij}(G)=(u_i-u_0)(v_j-v_0)$이고, 여기에 $(G_i-G_0)(G_j-G_0)$을 곱하면 양수다. 양의 상수배는 부호를 보존한다. 역수를 취하면

\deqn{\Delta_{ij}(1/G)=
-\frac{\Delta_{ij}(G)}{G_0G_iG_jG_{ij}}}

이고 두 단일 변화의 부호도 각각 뒤집힌다. 따라서 뿌리에서 갈라지는 모든 쌍에서 $s_{ij}=\varepsilon$이다.

어느 쌍이 뿌리에서 갈라지는지는 아직 모른다. 그래서 변수를 꼭짓점으로 하여 $s_{ij}$가 양인 쌍만 이은 그래프와 음인 쌍만 이은 그래프를 각각 만든다. 부호가 0인 쌍은 둘 다에서 뺀다. $\varepsilon$에 해당하는 그래프는 양쪽 자식을 잇는 완전이분그래프를 포함하여 연결된다. 반대쪽 그래프는 두 자식 사이에 간선이 없어 연결되지 않는다. 이로써 $\varepsilon$을 안다. 이제 $U=T^\varepsilon$로 놓으면 $U=cG$이고 $c=k^\varepsilon>0$이다.

{\bfseries\color{Deep}두 자식을 가르는 상수를 결정한다.} $U$에서 $c$를 빼면 뿌리에서 갈라지는 쌍의 행렬식이 0이 된다. 아직 $c$를 모르므로 뺄 수를 $z$로 두고 각 쌍에 대하여

\deqn{f_{ij}(z)=\Delta_{ij}(U-z)
=\Delta_{ij}(U)-z(U_0+U_{ij}-U_i-U_j)}

를 계산한다. 두 번째 항의 계수가 0이면 $\Delta_{ij}(U)=-(U_i-U_0)(U_j-U_0)\ne0$이다. 따라서 항등적으로 0인 식은 없다. $f_{ij}(z)\ne0$인 쌍만 잇는 그래프를 만들면 상수식에 해당하는 간선은 항상 남고, 일차식에 해당하는 간선은 그 근에서만 사라진다.

뿌리에서 갈라지는 쌍에서는 $f_{ij}(z)=c(c-z)(u_i-u_0)(v_j-v_0)$이다. 따라서 $z\ne c$이면 그래프가 연결되고, $z=c$이면 두 자식 사이의 모든 간선이 사라진다. 여기서 그래프가 세 성분 이상으로 갈라질 수도 있을까? 다른 자식의 입력을 모두 1로 고정하면 $U-c$는 해당 자식의 함수 또는 그 역수의 양의 상수배다. 그 자식의 뿌리에서 갈라지는 쌍은 앞의 행렬식 계산에 따라 모두 간선으로 남는다. 자식이 잎 하나여도 연결 성분 하나를 이룬다. 따라서 일차식의 근들 중 그래프를 끊는 수는 정확히 $c$ 하나이며 그때 연결 성분은 정확히 두 개다.

{\bfseries\color{Deep}자식의 표에서 부모의 연산을 복원한다.} 두 성분 각각에 대해 다른 성분을 기준 입력에 고정한 $U-c$의 표를 취한다. 이 표들은 기존 행을 골라 얻는다. $G=1+LR^\sigma$라면 두 표는

\deqn{cR_0^\sigma L,\qquad cL_0R^\sigma}

이다. 처음에 허용한 꼴이므로 잎 수에 대한 귀납으로 각 자식의 나무와 그 지수를 안다. 지수가 모두 양이면 $M$이고, 하나가 음이면 그 성분을 오른쪽에 놓은 $D$다. $M$에서만 순서를 자유롭게 정할 수 있다. $\square$

{\bfseries\color{Deep}같은 자식에서 행렬식이 0이 되는 예.} $G=D(a,M(b,M(c,D(d,e))))$에서 변수 $c,e$에 해당하는 네 값은 순서대로 $5/4,7/6,9/7,6/5$이므로 $\Delta_{ce}(G)=0$이다. 이 식을 새 잎 $x$와 묶어 $T=M(x,G)$로 놓으면 $c,e$를 바꿀 때 $x=1$이므로 $\Delta_{ce}(T-1)=\Delta_{ce}(G)=0$이다. 두 자리가 모두 오른쪽에 있는데도 \inpaper{ko:sec19.2}{§19.2}의 행렬식이 사라진다.

이때 $G$의 뿌리에서 $a$와 나머지 자리가 갈라지므로 $a$와 $c$, $a$와 $e$를 잇는 두 간선이 남는다. 따라서 $c,e$는 한 성분에 속한다. 이제 그 성분의 표 $G$에서 다시 1을 빼면 $\Delta_{ce}(G-1)=1/420$이 되어 두 자리가 직접 이어진다.

\disub{ko:secF.2}{F.2 약분된 한 값에서 작은 행을 구하는 법}{F.2 약분된 한 값에서 작은 행을 구하는 법}

{\bfseries\color{Deep}정리 20.1의 계산 절차.} 한 행을 고정하고 $m=m_r$, $(A,B)=(A_r,B_r)$라 쓰자. \inpaper{ko:sec20.2}{§20.2}에서 $A/B$가 유일하게 정해지는 이유는 두 성분이 모두 작기 때문이었다. 이제 관측한 기약분수 $p/q$에서 그 작은 쌍과 같은 비를 갖는 정수쌍을 하나 찾으면 된다. 먼저 합동식을 만족하는 정수쌍들을 모아 다음 격자를 만든다.

\deqn{\Lambda=\{(X,Y)\in\mathbb Z^2\mid pY-qX\equiv0\pmod m\}.}

$up+vq=1$인 정수 $u,v$를 확장 유클리드 알고리즘으로 구한다. $(p,q),(-v,u)$는 행렬식이 1이므로 모든 정수쌍을 이 두 벡터의 정수 결합으로 유일하게 쓸 수 있다. 이때 둘째 벡터의 계수가 바로 $pY-qX$다. 따라서 $\Lambda$의 기저는

\deqn{a=(p,q),\qquad b=m(-v,u)}

이다. 그 행렬식은 $m$이므로 $\Lambda$ 안의 어떤 두 벡터로 만든 행렬식도 $m$의 배수다. 작은 두 벡터의 행렬식으로 같은 유리수를 판별하는 원리는 Böhm 외 [\inpaper{ko:ref14}{14}, 보조정리 4.2]에서도 쓰인다. 여기서는 $q$의 나머지에 역원이 없어도 위 기저를 그대로 얻는다.

실제로 $D(a,M(b,D(c,M(d,e))))$의 네 번째 잎 $d$만 2로 바꾸면 약분 전의 쌍이 $(10,7)$이고 $m_4=1{,}228{,}801$은 7의 배수다. 따라서 $7p-10q\equiv0\pmod{m_4}$이면 $q$도 7의 배수여서 $m_4$에 대한 역원이 없다.

계산할 때에는 $p,q$를 각각 $m$으로 나눈 나머지로 바꾸고, 두 나머지를 그 최대공약수로 나누어 기저를 작게 잡을 수 있다. 이 최대공약수와 $m$에 공통 소인수가 있다면 원래의 $p,q$도 그 소인수로 나누어져 기약분수라는 가정에 어긋난다. 따라서 나머지에서 공약수를 지워도 합동식을 만족하는 정수쌍은 그대로다.

{\bfseries\color{Deep}짧은 벡터를 구한다.} $\langle a,b\rangle/\lVert a\rVert^2$에 가장 가까운 정수를 $h$로 잡아 $b$를 $b-ha$로 바꾼다. 그러면

\deqn{|\langle a,b\rangle|\le\tfrac12\lVert a\rVert^2.}

$2\lVert b\rVert^2<\lVert a\rVert^2$이면 두 벡터를 교환하고 같은 계산을 반복한다. 한 벡터의 정수배를 다른 벡터에서 빼거나 두 벡터를 교환해도 같은 격자의 기저가 된다. 교환할 때마다 첫 벡터의 길이의 제곱은 절반 미만으로 줄어든다. 이 값이 양의 정수이므로 유한 번의 교환으로 멈춘다. 멈추었을 때 $b$의 $a$에 수직인 성분 $b_\perp$에 대하여

\deqn{\lVert b_\perp\rVert^2
=\lVert b\rVert^2-
\frac{\langle a,b\rangle^2}{\lVert a\rVert^2}
\ge\tfrac14\lVert a\rVert^2}

이다. 0이 아닌 정수 결합에서 $b$의 계수가 0이면 길이가 $\lVert a\rVert$ 이상이고, 그 밖에는 수직 성분만으로도 길이가 $\lVert a\rVert/2$ 이상이다.

실제 작은 행 $(A,B)$는 $\Lambda$에 속하고 그 길이는 $\sqrt2 H$ 이하다. 따라서 $\lVert a\rVert\le2\sqrt2 H$이고

\deqn{|\det(a,(A,B))|\le\lVert a\rVert\,\lVert(A,B)\rVert
\le4H^2<m.}

이 행렬식은 $m$의 배수여서 0이다. $a$는 영벡터가 아니고 $B>0$이므로 $a$의 둘째 성분은 0이 아니다. 첫 성분을 둘째 성분으로 나누면 작은 행의 값 $A/B$를 얻는다.

{\bfseries\color{Deep}자릿수와 계산 시간.} $L(t)=\operatorname{lcm}(1,\ldots,t)$라 하자. $L(2t)/L(t)$를 나누는 소수 $\ell$마다 $(t,2t]$ 안에 $\ell$의 거듭제곱 $d$가 정확히 하나 있다. 따라서 이 비에서 $\ell$의 지수는 1이다. 한편 $\binom{2t}{t}$에서 $\ell$의 지수를 구할 때 $\ell$의 각 거듭제곱 $s$는 $\lfloor2t/s\rfloor-2\lfloor t/s\rfloor$만큼 기여한다. 이 수는 모두 음이 아니고 $s=d$일 때 1이므로 다음 관계를 얻는다.

\deqn{L(2t)/L(t)\mid\binom{2t}{t},\qquad
\log_2 L(2t)\le\log_2 L(t)+2t.}

$n+1$ 이상인 첫 2의 거듭제곱까지 이 부등식을 적용하면 $\log_2 L(n+1)=O(n)$이다. 그러므로 각 $m_r$은 $O(n)$비트, 그 곱 $P$와 입력 $X_i$는 $O(n^2)$비트다. \inpaper{ko:sec20}{§20}의 분자·분모 점화식에서 부모의 각 성분은 두 자식의 비트 수 상한을 더한 뒤 한 비트를 보태면 충분히 적을 수 있다. $n$개 잎과 $n-1$개 내부 꼭짓점을 합치면 최종 분자와 분모가 각각 $O(n^3)$비트에 든다.

최소공배수와 각 $u_i$는 유클리드 알고리즘으로 구한다. 기저의 초기 성분은 확장 유클리드 알고리즘으로 구하며, 각 성분의 비트 수는 $n$의 다항식으로 제한된다. $b$에서 $ha$를 뺄 때 길이가 늘지 않고 교환 횟수는 처음 $\lVert a\rVert^2$의 비트 수 이하다. 따라서 각 행의 복원에 드는 비트 연산 수는 다항식으로 제한된다.

마지막으로 \inpaper{ko:sec18}{§18}에서 나무를 복원할 때 부분식의 기준값과 한 자리 값은 작은 행의 크기 한도를 따르므로 상대 변화와 두 첫 성분의 비 $\rho$는 기약분수로 쓰면 $O(n)$비트에 든다. 한 단계에서 $\rho$로 나눈 뒤 $h_\sigma$를 적용한 결과는 다시 자식의 상대 변화이므로 같은 한도를 쓸 수 있다. 한 성분이 거치는 경로의 길이가 $n$ 미만이고 이미 얻은 부분식을 다시 계산할 때도 꼭짓점 $2n-1$개 이내면 충분하므로, 나무의 복원까지 다항시간에 마친다. $\square$

\diheading{ko:secG}{부록 G 색칠을 고정했을 때의 한계와 100인수 설계}{부록 G}{\textcolor{Teal}{부록 G}\quad 색칠을 고정했을 때의 한계와 100인수 설계}

\disub{ko:secG.1}{G.1 11인수에서 §7.13 첫 행의 첫 색칠을 유지하고 둘째 색칠을 미리 정하면 왜 최대 128개인가}{G.1 11인수에서 §7.13 첫 행의 첫 색칠을 유지하고 둘째 색칠을 미리 정하면 왜 최대 128개인가}

\inpaper{ko:sec7.13}{§7.13} 첫 행에서 첫 색칠 \texttt{01010101222}를 유지하고, 첫 응답이 무엇이든 둘째 실험에 쓸 색칠을 하나만 정한다. 아래 표의 각 행에서 $p$를 고정하면 $t$가 달라도 첫 응답이 같다. 뒤 네 끝은 모두 $(8,9,10,11)$이다. $p$를 달리해도 $t$를 공통 끝으로 쓰는 두 출발점은 같다.

\begin{datatable}
\begin{longtable}{@{}>{\RaggedLeft\arraybackslash}p{70.28pt}>{\Centering\arraybackslash}p{162.83pt}>{\Centering\arraybackslash}p{101.44pt}>{\Centering\arraybackslash}p{103.29pt}@{}}
\toprule
\rowcolor{Pale} {\sffamily\bfseries\color{Deep}행} & {\sffamily\bfseries\color{Deep}앞 여섯 끝} & {\sffamily\bfseries\color{Deep}가능한 $p$} & {\sffamily\bfseries\color{Deep}가능한 $t$} \\
\midrule\endhead
1 & $(p,p,t,t,9,9)$ & 3, 11 & 9, 10, 11 \\
\addlinespace[1.5pt]
2 & $(p,p,t,6,6,t)$ & 3, 11 & 9, 10, 11 \\
\addlinespace[1.5pt]
3 & $(p,p,11,11,t,t)$ & 3, 11 & 9, 10, 11 \\
\addlinespace[1.5pt]
4 & $(p,t,t,6,6,p)$ & 9, 10 & 4, 6 \\
\addlinespace[1.5pt]
5 & $(8,t,t,p,p,8)$ & 6, 8 & 4, 8 \\
\addlinespace[1.5pt]
6 & $(t,t,5,5,p,p)$ & 9, 10 & 3, 5 \\
\addlinespace[1.5pt]
7 & $(p,p,8,t,t,8)$ & 3, 11 & 6, 8 \\
\bottomrule
\end{longtable}
\end{datatable}

둘째 색을 $c_i$로 적자. 1–3행에서 $t$의 세 값을 모두 가르려면 9·10·11의 색이 서로 다르고 가변 쌍의 출발색도 그 셋에서 서로 다른 두 색이어야 한다. 그러므로 $c_3,c_4,c_5,c_6$은 이 세 색에 속하고 $c_3\ne c_4,\ c_3\ne c_6,\ c_5\ne c_6$이다.

4–6행은 각각 $c_4\ne c_6,\ c_4\ne c_8,\ c_3\ne c_5$를 요구한다. 따라서 4와 5는 모두 3과 6의 색을 피해 남은 한 색을 써야 한다. 이제 7행의 4·5번 응답은 $t$가 6이어도 8이어도 11이다.

어느 행이든 $t$ 두 값이 겹치면 $p$를 달리한 목록에서도 똑같이 겹친다. 서로소인 두 쌍이 생겨 기록은 최대 128개다. 실제 둘째 색 \texttt{01210210021}에서는 2행의 9와 11이 $p$별로 겹치고 나머지 126개는 각각 혼자 남는다. 이로써 128개가 최댓값이다.

같은 부호류에서도 첫 색칠까지 바꾸어 \texttt{10101210022}와 \texttt{10102002121}을 쓰면 130개가 모두 갈린다. \inpaper{ko:sec7.13}{§7.13} 둘째 행의 97개 역시 그 행의 첫 색칠을 유지했을 때의 최댓값이다. 여기서는 첫 색칠의 선택이 두 회로 구별할 수 있는 목록 수를 바꾼다. 29인수에서 다루는 부록 H.3의 표는 첫 응답을 본 뒤 나머지 두 색칠을 함께 정한다.

\disub{ko:secG.2}{G.2 한 번에 한 비트씩 계속 읽으면}{G.2 한 번에 한 비트씩 계속 읽으면}

\inpaper{ko:sec8.13}{§8.13}에서 첫 실험의 2번 응답이 0이면 후보가 4,847개 남았다. 나머지 비트를 읽지 않고도 이후 두 번의 실험으로 이 수를 얼마나 줄일 수 있을까? 2번만 보존하고 뒤의 두 실험에서도 한 비트씩만 읽으면 앞선 답을 보고 다음 자리를 정하더라도 네 갈래가 한계다. $4,847>4\cdot1,211$이므로 최악 1,212개 이상이 남는다. 4번 제수의 끝만 물어 이 하한에 닿을 수 있다. $e_4=5$인 후보는 97개, $e_4=j\ge6$인 후보는 $103-j$개다.

끝 5부터 100까지 차례로 네 묶음 중 누적 후보 수가 가장 작은 곳에 넣는다. 동률이면 앞 묶음에 넣는다. 합계는 1,212, 1,211, 1,212, 1,212다. 묶음 번호를 두 자리 이진수로 쓰고 4번의 색을 0으로, 각 끝의 색을 해당 숫자로 맞춘다. 4번의 두 응답이 곧 묶음 번호다.

\disub{ko:secG.3}{G.3 100인수의 4,750개에서는 한 번 더 하면 된다}{G.3 100인수의 4,750개에서는 한 번 더 하면 된다}

이번에는 첫 응답 전체를 보존한다. 처음 다섯 응답이 00001이면 D·E·G에 속한 4,750개가 남는다. 이 중 한 목록을 가설로 세우고 실제로 끝이 다른 제수가 어느 것인지 알아보자. E와 G를 합쳐 $H=(100,v,v,t,t)$로 쓰자. $v=4$ 또는 $t\le v\le100$이다. D는 $(3,3,100,t,t)$다. 가설에서 세 번째 끝을 $v_0$, 다섯 번째 끝을 $t_0$라 하자.

\begin{itemize}
\item $\{4\}\cup\{6,7,\ldots,100\}$에서 $v_0,t_0$에 각각 고유색을 준다. 둘이 같으면 한 색이다. 나머지는 또 한 색으로 묶는다.
\item $c_2=c_{v_0}$, $c_5=c_{t_0}$로 두고 $c_1=c_3\ne c_{100}$으로 둔다.\end{itemize}

1번은 D와 H를 가르고, H에서 2번은 $v=v_0$인지를, 두 꼴 모두에서 5번은 $t=t_0$인지를 알려 준다. 이 세 정보로 가설과 끝이 다른 번호를 모두 안다. 가설이 D이고 실제가 H이면 3번 끝의 일치 여부가 $v=100$으로 결정된다. 반대의 경우는 가설의 세 번째 끝과 100을 직접 비교한다.

첫 다섯 응답이 00111인 A·F에서는 $t_0$에 고유색을 주고 $c_5=c_{t_0}$, $c_1=c_3\ne c_{100}$으로 둔다. 1번이 꼴을 가르고 5번이 다섯 번째 끝의 일치를 알려 준다. 이 갈래에서는 가설마다 가능한 불일치 명단이 세 종류다. D·E·G에서는 다섯 또는 여섯 종류다. 따라서 두 갈래에 필요한 최소 비트 수는 각각 2와 3이다. 다섯 종류가 나오는 유일한 가설은 G에서 $t=u=6$이다. 이때 $u=6$이면 $t$도 6이어서 둘 중 $u$만 맞는 경우가 빠진다.

\disub{ko:secG.4}{G.4 둘째 실험까지 불일치 명단을 완성하는 경우}{G.4 둘째 실험까지 불일치 명단을 완성하는 경우}

한 번 더 실험하면 가설과 어긋난 위치를 모두 알 수 있었다. 이 명단을 먼저 확정하면 다음 실험에서 후보를 얼마나 줄일 수 있을까? 4,750개 중 가설을 하나 고른 뒤 그 가설의 불일치 명단을 둘째 실험이 끝날 때 반드시 알아낸다고 하자. 이때 셋째 실험이 끝나도 어떤 응답에서는 {\bfseries\color{Deep}적어도 125개}가 남는다.

H의 4,655개 중 $t=6$인 목록만 모아도 $v$의 가능한 값이 모두 나타난다. 2·3번의 응답쌍은 $v$의 색을 두 출발색과 비교하므로 최대 세 가지다. 이 중 $v_0$의 응답을 다른 $v$가 함께 쓰면 명단을 구별하지 못한다. 가설이 D일 때도 3번의 일치 여부가 달라진다. 따라서 $v\ne v_0$에는 두 가지 이하만 남는다.

$v=100$을 고정하면 모든 $t$가 가능하므로 $t\ne t_0$에도 똑같이 두 가지 이하가 남는다. 각 응답쌍은 자기 공통 끝에 의해서만 결정되므로 이 제한은 두 변수를 함께 움직일 때도 유지된다.

$v=v_0$인 행은 최대 95개, $t=t_0$인 행은 최대 96개다. 두 조건을 함께 만족하는 행이 하나 있다. 따라서 두 끝이 모두 다른 후보는 적어도 $4,655-95-96+1=4,465$개다. 둘째 회에 네 갈래, 셋째 회에 각 아홉 갈래 이하이므로 $4,465>36\cdot124$가 된다.

\disub{ko:secG.5}{G.5 어긋남을 이용하면서 명단의 확정을 미룬 경우}{G.5 어긋남을 이용하면서 명단의 확정을 미룬 경우}

실험에서 관측한 비트와 가설에서 예측한 비트를 자리별로 비교한다. 같은 곳에 0, 다른 곳에 1을 적으면, 예측을 알고 있으므로 이 기록에서 관측 비트를 그대로 되찾을 수 있다. 응답이 어긋난 위치를 모두 활용하면서도 끝이 다른 위치의 확정은 미룰 수 있다.

다만 명단을 먼저 완성하려면 두 공통 끝이 각각 가설과 같은지를 구별하는 자리를 남겨야 한다. 명단 확정을 미루면 공통 끝 하나에 세 갈래를 모두 쓸 수 있다. 실제로 부록 G.6의 설계는 최악 60개를 달성한다.

명단을 먼저 확정할 때에는 G.4에 따라 적어도 한 갈래에 125개 이상 남는다. 이 조건에서 125개까지 줄이는 설계가 있는지는 아직 열려 있다.

\disub{ko:secG.6}{G.6 실제로 60개와 62개에 닿는 설계}{G.6 실제로 60개와 62개에 닿는 설계}

첫 회 2번 응답이 0인 4,847개로 돌아가자. 60개 설계에서는 첫 회에 적어도 2·3번 응답을 남기고, 62개 설계에서는 2번 응답만 남긴다. 검산 파일 \texttt{verify\_signals.py}의 \texttt{P[60]}과 \texttt{P[62]}는 각각 길이 100인 색칠 열 개를 담는다. 첫 줄이 둘째 실험이다. 응답의 처음 다섯 비트를 $b_1,\ldots,b_5$라 쓴다. 아래에 해당하면 이미 목표에 닿았으므로 멈춰도 된다.

\begin{itemize}
\item 60개 설계에서는 첫 실험 3번이 1이거나 $b_1=0$일 때.
\item 62개 설계에서는 $b_1=0$이거나 $b_2b_3=00$일 때.\end{itemize}

나머지 경우에는 $f(01)=0,f(10)=1,f(11)=2$로 놓는다. 첫 줄 다음의 아홉 줄을 0부터 세고, $3f(b_4b_5)+f(b_2b_3)$번 줄을 셋째 실험에 쓴다. 다음 표는 이 번호 순서로 각 갈래의 후보 수와 셋째 실험 뒤 가장 큰 묶음의 크기를 적은 것이다.

\begin{datatable}
\begin{longtable}{@{}>{\Centering\arraybackslash}p{111.28pt}>{\RaggedLeft\arraybackslash}p{31.41pt}>{\RaggedLeft\arraybackslash}p{31.50pt}>{\RaggedLeft\arraybackslash}p{31.50pt}>{\RaggedLeft\arraybackslash}p{31.51pt}>{\RaggedLeft\arraybackslash}p{31.52pt}>{\RaggedLeft\arraybackslash}p{31.47pt}>{\RaggedLeft\arraybackslash}p{31.47pt}>{\RaggedLeft\arraybackslash}p{31.51pt}>{\RaggedLeft\arraybackslash}p{31.47pt}@{}}
\toprule
\rowcolor{Pale} {\sffamily\bfseries\color{Deep}갈래 번호} & {\sffamily\bfseries\color{Deep}0} & {\sffamily\bfseries\color{Deep}1} & {\sffamily\bfseries\color{Deep}2} & {\sffamily\bfseries\color{Deep}3} & {\sffamily\bfseries\color{Deep}4} & {\sffamily\bfseries\color{Deep}5} & {\sffamily\bfseries\color{Deep}6} & {\sffamily\bfseries\color{Deep}7} & {\sffamily\bfseries\color{Deep}8} \\
\midrule\endhead
60개 설계의 둘째 뒤 & 537 & 520 & 533 & 491 & 496 & 482 & 534 & 522 & 540 \\
\addlinespace[1.5pt]
셋째 뒤 최대 & 60 & 60 & 60 & 58 & 60 & 59 & 60 & 60 & 60 \\
\addlinespace[1.5pt]
62개 설계의 둘째 뒤 & 557 & 503 & 553 & 490 & 495 & 481 & 546 & 540 & 554 \\
\addlinespace[1.5pt]
셋째 뒤 최대 & 62 & 62 & 62 & 61 & 62 & 61 & 62 & 62 & 62 \\
\bottomrule
\end{longtable}
\end{datatable}

60개 설계에서는 첫 회에 2·3번만 보존해도 위 아홉 갈래를 그대로 얻는다. 표 밖에서 일찍 멈춘 후보 수는 60개 설계에서 192개, 62개 설계에서 128개이며, 이들은 각각 최대 38개와 42개씩 묶인다. 첫 색칠과 두 설계의 색칠 스무 줄을 4,848개 목록에 적용하여 입력 배율로 계산한 101,808건도 색 비교와 일치했다.

\disub{ko:secG.7}{G.7 무엇이 정확히 드러나는가}{G.7 무엇이 정확히 드러나는가}

가장 큰 묶음의 크기가 같아도 묶음마다 확정된 끝의 개수는 달라질 수 있다. 첫 응답 전체를 보존했다면 B는 즉시, A와 F는 둘째 실험 1번에서 갈린다. D와 H도 거기서 갈린다. 따라서 1번 끝이 3, 5, 100 중 어디인지 항상 확정된다. 이미 아는 94개와 합쳐 최소 95개다.

첫 회에 2·3번만 보존했을 때 첫 기록 \texttt{00}과 둘째 응답 \texttt{01111}에는 B 한 개와 D 36개가 함께 남는다. 2번만 보존하는 62개 설계에서 같은 둘째 응답에는 B 한 개와 D 41개가 남는다. 두 갈래 모두 1번 끝이 3인지 5인지도 모른 채 멈춘 상태다. 셋째 실험에서 $c_1=c_3=0$, $c_5=1$로 두면 1번 응답이 B에서는 1, D에서는 0이므로 두 꼴이 갈린다. 나머지 자리는 같은 색으로 두어도 된다.

\begin{datatable}
\begin{longtable}{@{}>{\RaggedRight\arraybackslash}p{156.66pt}>{\RaggedLeft\arraybackslash}p{68.49pt}>{\RaggedLeft\arraybackslash}p{68.49pt}>{\RaggedLeft\arraybackslash}p{56.60pt}>{\RaggedLeft\arraybackslash}p{80.38pt}@{}}
\toprule
\rowcolor{Pale} {\sffamily\bfseries\color{Deep}첫 회에 보존한 비트와 종료 조건} & {\sffamily\bfseries\color{Deep}최종 기록 수} & {\sffamily\bfseries\color{Deep}단독 후보 수} & {\sffamily\bfseries\color{Deep}최악 잔여} & {\sffamily\bfseries\color{Deep}최소 확정 끝 수} \\
\midrule\endhead
2·3번, 60개 이하에서 종료 & 88 & 1 & 60 & 94 \\
\addlinespace[1.5pt]
2·3번, 37개 갈래를 추가로 구별 & 89 & 2 & 60 & 95 \\
\addlinespace[1.5pt]
2번, 62개 이하에서 종료 & 88 & 1 & 62 & 94 \\
\addlinespace[1.5pt]
2번, 42개 갈래를 추가로 구별 & 89 & 2 & 62 & 95 \\
\bottomrule
\end{longtable}
\end{datatable}

어느 응답을 받아도 96개 이상을 확정할 수 있을까? G 중 $t=u$인 95개를 택한다. 첫 응답 전체가 같고, 남은 각 실험에서 하나의 끝을 2–5번의 네 출발색과 비교하므로 많아야 다섯 갈래다. $95>5^2$이므로 어떤 두 목록은 끝까지 같은 기록을 보내며 그 둘은 2–5번 끝이 모두 다르다. 따라서 95개가 정확한 보장이다.

\disub{ko:secG.8}{G.8 무변화 뒤의 전체 복원}{G.8 무변화 뒤의 전체 복원}

첫 실험의 2번 응답이 0이면 전체 복원까지 최악 다섯 회가 더 필요하다. D의 95개는 첫 응답이 같고 한 회에 세 갈래까지 나뉘므로 $3^4<95$에서 하한을 얻는다.

첫 응답 전체를 보존했다면 이후 다섯 회에 처음 다섯 색을 늘 \texttt{10101}로 둔다. 6–100번에는 \texttt{00000}을 제외한 서로 다른 다섯 자리 삼진 주소를 주고, 100번 주소는 \texttt{22222}로 정한다. 첫 응답에서 갈리지 않은 A와 F, D와 H는 각각 1번에서 갈린다. D는 4·5번, F는 2·5번, H는 2·3번과 4·5번이 공통 끝의 주소를 읽는다. H의 $v=4$에는 \texttt{00000}이 배정되어 있다.

첫 회의 2번만 남겼다면 \inpaper{ko:sec8.14}{§8.14}의 충돌을 피하도록 6–100번에서 \texttt{11111}도 뺀다. 1번은 A·B·D와 F·H를 가른다. 앞쪽에서는 2번이 B를, 3번이 A와 D를 가른다. 뒤쪽에서는 3번의 다섯 응답이 모두 0인 경우가 정확히 F이므로 위의 공통 끝 판독을 그대로 쓸 수 있다.

{\bfseries\color{Deep}첫 실험부터 고를 수 있을 때.} \inpaper{ko:sec8.13}{§8.13}의 부호류에는 길이를 늘려도 미리 정할 수 있는 실험이 있다. $q\ge2$, $7\le n\le3^q+3$이라 하자. 둘째 숫자가 $b$이고 나머지는 모두 $a$인 길이 $q$의 주소를 $[a,b]$로 쓴다. 처음 다섯 자리의 주소를

\deqn{X_1=[0,2],\quad X_2=[1,2],\quad X_3=[2,0],\quad X_4=[1,1],\quad X_5=[0,0]}

으로 놓는다. $X_6,\ldots,X_n$은 $X_4,X_5$를 뺀 서로 다른 삼진 주소를 오름차순으로 택하되 마지막은 모두 2인 주소로 정한다. $n-5\le3^q-2$이므로 가능하다. \inpaper{ko:sec8.14}{§8.14}의 29인수 설계는 \texttt{110}을 추가로 뺀 경우다.

1번의 첫 두 응답이 \texttt{11}, \texttt{01}, \texttt{10}이면 끝은 각각 3, 5, $n$이다. 첫 경우에는 3번의 둘째 응답이 A와 D를, 둘째 경우에는 2번의 첫 응답이 B와 C를 가른다. 셋째 경우에 E와 G는 2·3번에서 공통 끝의 주소를 읽어 구별한다. 4·5번은 D·E·G에서, 2·5번은 F에서 공통 끝 $t$의 주소를 읽는다. 이들 쌍은 매회 출발색이 다르다. F와 E는 3번의 둘째 응답에서 갈린다.

마지막으로 앞 다섯 끝을 F에서는 $(n,t,5,5,t)$, G에서는 $(n,u,u,v,v)$로 쓰자. 여기서 $v\le u$이다. 두 목록이 같은 기록을 보낸다고 가정하자. 4·5번을 비교하면 $X_v$의 각 숫자는 $X_t$의 대응 숫자가 0일 때 0, 그 밖에는 2여야 한다. 3번 응답으로 보아 $X_u$는 둘째 숫자가 0이고 나머지에는 2가 없다. 둘째 이외의 자리에서 $X_t$가 0이면 2번 응답 때문에 $X_u$도 0이어야 한다. 따라서 $X_t$에서 처음 0이 아닌 숫자가 나오는 순간 $X_v$는 2, $X_u$는 0 또는 1이 되어 $X_v\le X_u$에 어긋난다.

다시 \inpaper{ko:sec8.13}{§8.13}의 표기로 돌아가 E와 G에서 4·5번의 공통 끝을 $t=6$으로 고정하자. 2·3번의 공통 끝은 4번과 6번부터 $n$번까지의 $n-4$곳을 돈다. 이 하한과 위 고정 설계를 합치면 이 부호류에서

\deqn{\lceil\log_3(n-4)\rceil\le\tau(s)\le\lceil\log_3(n-3)\rceil}

을 얻는다. 특히 $q\ge2$일 때 $n=3^q+2$와 $3^q+3$에서는 모두 $q$회가 필요충분하다. $q\ge3$이면 이 두 길이에서 $n-6>2\cdot3^{q-1}$이므로 \inpaper{ko:sec8.14}{§8.14}의 한 비트 하한도 그대로 적용된다.

\disub{ko:secG.9}{G.9 두 공통 끝을 삼각형으로 센다}{G.9 두 공통 끝을 삼각형으로 센다}

이제 \inpaper{ko:sec8.13}{§8.13}의 60개와 62개를 더 줄일 수 없는 이유를 살핀다. 두 공통 끝을 갖는 H에서 $t$와 $v$가 움직일 곳을 $6,\ldots,100,4$ 순서로 적는다. 4를 마지막에 둔 것은 E의 $v=4$를 표시하기 위해서다. H는 96자리에서 앞뒤 순서로 한 쌍을 고르되 같은 자리를 허용하고 맨 끝의 겹친 쌍만 뺀 것이다. $T(x)=x(x+1)/2$라 두면 $T(96)-1=4,655$다.

한 실험에서 4·5번의 두 출발색을 $t$의 색과 비교하고 2·3번의 두 출발색을 $v$의 색과 비교한다. 각 끝의 색은 두 출발색 중 하나와 같거나 둘 모두와 다르다. 첫 비교를 행에, 둘째 비교를 열에 적으면 각각 최대 세 갈래여서 모두 아홉 칸이다. 어느 한 쌍의 출발색이 같으면 여섯 칸 이하로 줄어든다.

\disub{ko:secG.10}{G.10 32자리에서 한 번으로 61개 이하를 보장할 수 없는 이유}{G.10 32자리에서 한 번으로 61개 이하를 보장할 수 없는 이유}

32자리의 삼각형에서 맨 끝 한 쌍을 빼더라도 527개다. 최대 61개라면 양 출발쌍에 각각 두 색이 있어야 한다. 공통색이 있다면 그 색의 자리 수 $h$는 $T(h)-1\le61$이므로 10 이하다. 남은 22자리 이상의 삼각형은 네 칸에 몰린다. $T(22)-1=252>244$다.

공통색이 없다면 4·5번의 색인 자리들을 $L$, 2·3번의 색인 자리들을 $R$로 둔다. 크기를 $l,r$이라 하자. $L$ 내부는 두 칸에만 속하므로 $T(l)-1\le122$이고 $R$도 같아 $l,r\le15$다. $L$에서 $R$로 가는 네 칸은 적어도 $527-5\cdot61=222$개를 담아야 하므로 $l=r=15$다.

나머지 두 자리 각각에서 그 앞의 $L$ 수를 $a$, 뒤의 $R$ 수를 $b$라 하면 모든 $L$에서 $R$로 가는 순서쌍은 앞의 $L$을 쓰거나 뒤의 $R$을 쓰므로 $15(a+b)\ge222$다. 따라서 $L$에서 나머지로, 나머지에서 $R$로 가는 쌍이 최소 30개인데 이 네 칸의 남은 자리는 $4\cdot61-2T(15)+1=5$개뿐이다.

\disub{ko:secG.11}{G.11 세 색 제한에서는 66개}{G.11 세 색 제한에서는 66개}

매회 세 색 이하면 두 공통 끝이 같은 세 색으로 분류된다. 96자리에서 같은 색 32자리, 그 안에서 다시 11자리를 찾는다. 32개 중 두 묶음 이상이 11개 이상이거나 한 묶음이 12개 이상이어서 마지막 한 쌍을 빼도 한 칸에 66개 이상 남는다. 이 하한에 닿는 설계에서는 두 회 모두 첫 다섯 색을 10101로 둔다. 나머지 95자리에는 두 자리 삼진 주소 00부터 22까지를 순서대로 열 번 반복하고 11, 12, 20, 21, 22를 덧붙인다. 검산 파일의 simple 함수가 전수 확인한다.

\disub{ko:secG.12}{G.12 둘째 실험의 두 출발쌍이 공유하는 색}{G.12 둘째 실험의 두 출발쌍이 공유하는 색}

셋째 실험 뒤 모든 갈래에 61개 이하만 남는다면 H의 둘째 실험 한 칸에는 $9\cdot61=549$개 이하가 들어간다. 양 출발쌍은 각각 두 색을 쓴다. 출발쌍끼리 공유색이 없다면 부록 G.10의 $L,R$을 써서 $T(l)-1,T(r)-1\le1,098$이므로 $l,r\le46$이다. $L$에서 $R$로 적어도 $4,655-5\cdot549=1,910$쌍이 필요하므로 $88\le m=l+r\le92$다.

나머지 자리마다 부록 G.10의 계산으로 $46(a+b)\ge1,910$이다. 따라서 $a+b\ge42$다. $L$에서 남은 자리로, 남은 자리에서 $R$로 가는 쌍의 수를 $w$라고 쓰자. 한편으로는 $w\ge42(96-m)$이다. 다른 한편으로는 다음 상한을 얻는다.

\deqn{w\le 2,197-T(l)-T(r)\le2,197-m(m+2)/4.}

여기서 2,197은 네 칸의 용량에 빠진 대각 한 쌍을 더한 값이다. $m=88,\ldots,92$에서 오른쪽은 모두 $42(96-m)$보다 작다.

공유색을 쓴 자리가 32개 이상이면 그중 32자리로 만든 삼각형이 한 칸에 모인다. G.10에 따라 한 번 더 실험해도 61개 이하를 보장할 수 없다. 30 이하이면 다른 66자리의 삼각형이 네 칸에 몰리는데 $T(66)-1>4\cdot549$다. 따라서 공유색은 정확히 31자리다. 두 색 모두 공유하면 같은 세 부류로 나뉘므로 적어도 한 부류는 32자리다. 공유색은 하나뿐이다.

{\bfseries\color{Deep}59개 이하는 불가능하다.} 나머지 65자리에서 $T(65)-1=2,144>4\cdot9\cdot59$이기 때문이다. 이로써 60의 하한이 선다.

\disub{ko:secG.13}{G.13 첫 실험의 2번만 보존했을 때}{G.13 첫 실험의 2번만 보존했을 때}

첫 회에는 2번 응답만 남기고 셋째 실험 뒤에는 모든 갈래에 61개 이하가 남는다고 가정하자. F와 H는 첫 기록이 같다. 둘째 실험에서 $i$번 자리의 색을 $c_i$라 하자. G.9에서 맨 뒤에 적은 4는 E의 끝자리 4다. 이 자리의 색은 출발점 4의 색 $c_4$와 같다. G.12에 따라 $c_4\ne c_5$이고 두 출발쌍이 공유하는 색은 하나다.

공유색이 $c_4$이면 4번은 공유색 31자리에 든다. 남은 65자리는 모두 6–100번이므로 두 끝을 이곳에서 고른 G의 $T(65)$개가 공유색 행과 열 밖의 네 칸에 놓인다. F의 처음 다섯 끝은 $(100,t,5,5,t)$다. $c_4=c_2$이면 $t$의 색이 공유색과 다른 65개가 그 네 칸에 들어간다. $c_4=c_3$이면 3번과 4번이 모두 5에서 닫히고 $c_5\ne c_4$이므로, $t$와 무관하게 F의 95개가 모두 들어간다. 따라서 네 칸의 합은 각각 2,210개와 2,240개다. 작은 쪽도 $T(65)+65=2{,}210>4\cdot549=2{,}196$이다.

따라서 공유색은 $c_5$다. 이때 4번은 공유색 31자리에서 빠진다. 이 31자리에서 고른 G와 F는 2–5번의 응답이 같아 한 칸에 $T(31)+31=496+31=527$개가 모인다.

마지막 실험에서 색을 새로 정해 이 527개를 칸당 61개 이하로 나눈다고 하자. G만 세어도 양 출발쌍은 각각 두 색을 써야 한다. 두 색을 모두 공유하면 G의 11자리 삼각형이 한 칸에 든다. 나머지 경우는 부록 G.14에서 마무리한다.

\disub{ko:secG.14}{G.14 31자리의 삼각형에 F가 함께 있을 때}{G.14 31자리의 삼각형에 F가 함께 있을 때}

공유색이 하나이고 5번 색이라면 그 색의 자리 $h$개가 대각칸에 $T(h)+h$개를 보내므로 $h\le9$다. 그 행과 열이 담는 G는 $T(31)-T(22)=243$개 이하다. F를 모두 더해도 $243+31+4\cdot61<527$이다.

공유색이 4번 색이면 $h\le10$이다. F에서 이 색의 행이나 열을 쓰려면 $t$가 그 색이어야 한다. 따라서 많아야 $T(31)-T(21)+10+4\cdot61=519$개다. 여기서도 G.13에서처럼 4번 색만 공유하면 F의 3·4번 응답은 모두 1이다. 두 끝이 5이고 5번 색은 3·4번 어느 쪽의 색과도 다르다.

공유색이 없다면 F도 아홉 칸 안에 있다. F의 3·4번 응답이 모두 1이고 $t$가 2·5번의 서로 다른 색을 동시에 가질 수 없으므로 F는 $L$에서 $R$로 가는 네 칸에 들어가지 못한다. 이 네 칸에는 G만으로 $527-5\cdot61=222$개 이상이 들어야 하므로 G.10에서처럼 $l=r=15$다. 남은 한 자리에서 $a+b\ge15$이나 들어갈 곳은 $4\cdot61-2T(15)=4$개다. 따라서 최악 62개가 정확하다.

\disub{ko:secG.15}{G.15 서로 다른 기록 수와 개별 확정 수}{G.15 서로 다른 기록 수와 개별 확정 수}

첫 기록 전체를 사용하면 H에서 최대 81개, D와 F에서 각 9개, A와 B에서 각 하나로 총 101개의 최종 기록을 얻을 수 있다. 부록 G.6에서 일찍 멈춘 D와 F의 여섯 갈래에서 셋째 색칠의 처음 다섯 자리를 \texttt{00001}로 둔다. 각 갈래의 공통 끝 후보 중 두 곳에 0과 1을 하나씩 주고 나머지에는 2를 준다. D에서는 4·5번, F에서는 2·5번으로 각각 세 갈래가 갈린다. 첫 회에 2·3번만 보존했어도 이 색칠은 G.7의 B와 D를 동시에 가르므로 전체 응답을 쓴 101개 묶음과 원소까지 같다.

\begin{datatable}
\begin{longtable}{@{}>{\Centering\arraybackslash}p{137.12pt}>{\RaggedLeft\arraybackslash}p{75.89pt}>{\RaggedLeft\arraybackslash}p{117.29pt}>{\RaggedLeft\arraybackslash}p{107.54pt}@{}}
\toprule
\rowcolor{Pale} {\sffamily\bfseries\color{Deep}설계} & {\sffamily\bfseries\color{Deep}최종 기록 수} & {\sffamily\bfseries\color{Deep}후보 하나만 남은 기록} & {\sffamily\bfseries\color{Deep}가장 많이 남은 후보} \\
\midrule\endhead
60개 보장 후 나머지 분할 & 101 & 14 & 60 \\
\addlinespace[1.5pt]
개별 확정을 늘린 예 & 100 & 85 & 3,652 \\
\bottomrule
\end{longtable}
\end{datatable}

검산 파일의 isolate85 함수는 앞선 응답에 따라 색칠을 정해 후보 85개를 하나씩 가른다. 이보다 더 많은 후보를 하나씩 가를 수 있는지는 아직 열려 있다.

\diheading{ko:secH}{부록 H 통과 명단을 언제 정하는가}{부록 H}{\textcolor{Teal}{부록 H}\quad 통과 명단을 언제 정하는가}

\disub{ko:secH.1}{H.1 열두 자리와 아홉 자리 사이}{H.1 열두 자리와 아홉 자리 사이}

나눗셈 기호에서 제수가 시작되는 자리는 이미 주어진다. 절단선 $L$에 대해 실험으로 찾는 것은 $D_L=\{i:i\le L<e_i\}$이다. 이 명단을 일찍 얻어 다음 색을 고르는 방식과, 서로 다른 명단에 같은 후속 실험을 배정하는 방식을 대조한다.

{\bfseries\color{Deep}첫 실험이 왼쪽에 남기는 정보.} 21인수에서 $L=12$로 놓는다. 먼저 1번부터 $L$까지를 한 색, 그 뒤를 다른 색으로 칠하면 통과 명단은 바로 얻지만 왼쪽에서 닫히는 간선은 모두 0을 보낸다. 이때 왼쪽 열두 자리가 통째로 남으면 두 번에 가르기 어려운 경우가 생긴다. 첫 실험에서 왼쪽도 두 색으로 나눠 보자.

다음 판정은 순수 나눗셈의 임의의 $1\le L<n$에서 성립한다. 2번부터 $L$번까지 도착 수가 홀수인 자리에서는 직전에 열린 간선 하나를 빼 둔다. $i<L$ 중 남은 출발점을 $a_1<\cdots<a_h$라 하고 $a_0=0$으로 둔다. $a_{k-1}<j\le a_k$에서 $k$가 홀수이면 1, 짝수이면 2로 칠한다. $a_h$ 뒤부터 $L$까지는 1에서 시작해 1과 2를 교대하고 오른쪽 전체에는 0을 준다.

\deqn{S_k=\sum_{u=1}^k(2b_{a_u}-1),\qquad r=S_h,\qquad
D_L=\{L\}\cup\{a_{\min\{k:S_k=d\}}:1\le d\le r\}.}

{\bfseries\color{Deep}응답의 순서가 쓰이는 곳.} 출발점과 끝의 색이 같으면 0, 다르면 1을 받는다. 왼쪽의 홀수 도착 자리마다 직전 간선을 하나씩 빼 두었으므로, 추린 간선은 왼쪽 각 자리에서 짝수 개씩 닫힌다. 같은 자리에서 닫히는 간선을 나중에 연 것부터 둘씩 짝짓고, 한 짝의 응답은 연 순서로 읽는다. 두 출발점 사이에서 연 간선들은 모두 먼저 짝지어 닫혔으므로 두 출발점은 추린 목록에서 순번의 홀짝이 달라 출발색이 1과 2다. 왼쪽 끝의 색은 둘 중 하나이므로 응답은 01 또는 10이다. 어느 쪽이든 부분합에 $-1$과 $+1$을 한 번씩 보탠다. 오른쪽에 닿으면 언제나 $+1$이므로 최종합 $r$은 추린 목록에서 통과한 수다. $L$은 따로 더한다.

짝이 $x\le a_h$에서 닫히면 언제나 01이다. 실제로 $x$보다 앞서 연 출발점이 추린 목록에 $m$개면 $x$의 색은 $a_{m+1}$의 색이다. 먼저 연 쪽의 순번은 $m+1$과 홀짝이 같다. 그 뒤부터 $x$ 직전까지 짝의 나머지 하나와 이미 닫힌 짝들만 있기 때문이다. 따라서 먼저 연 쪽의 색이 $x$의 색과 같다. {\bfseries\color{Deep}10은 $a_h$ 뒤에서 닫히는 짝에서만 나온다.} 그곳에서는 출발점이 더 없어도 자리마다 색이 바뀐다.

그런 짝을 연 뒤 추린 목록에서 또 통과하는 출발점이 있다면, 그 출발점은 $a_h$ 이하이고 짝의 끝은 그보다 뒤이므로 두 간선이 교차한다. 따라서 10은 추린 목록의 모든 통과 뒤에만 나타날 수 있다. 첫 통과 전과 두 통과 사이에서는 왼쪽 짝마다 0이 1보다 먼저 온다. 어느 지점까지 읽어도 이 짝들의 기여는 0 이하이며, 다음 통과 직전에는 모두 닫혀 0으로 돌아온다. 그러므로 높이 $1,\ldots,r$에 처음 닿는 순간이 차례로 통과를 가리킨다. $r=0$이면 명단에는 $L$만 남는다. \inpaper{ko:sec7.4}{§7.4}의 01은 그 절에서 $z$ 앞에 닫히는 짝에 적용된다. H.5–6에서는 왼쪽의 색칠을 바꾸어 다음 통과 전에도 10이 나타날 수 있을 때를 살핀다.

{\bfseries\color{Deep}같은 명단과 서로 다른 끝.} 여섯 인수에서 $L=5$, 끝 목록을 $(6,t,t,5,6)$으로 둔다. $t=4,5$ 어느 쪽이든 5번에 홀수 개가 닿으므로 $4\to5$를 빼면 1·2·3번이 남는다. 색은 차례로 1, 2, 1, 1, 2, 0이다.

\begin{datatable}
\begin{longtable}{@{}>{\RaggedLeft\arraybackslash}p{81.08pt}>{\Centering\arraybackslash}p{95.89pt}>{\Centering\arraybackslash}p{99.82pt}>{\Centering\arraybackslash}p{69.29pt}>{\Centering\arraybackslash}p{84.56pt}@{}}
\toprule
\rowcolor{Pale} {\sffamily\bfseries\color{Deep}공통 끝 $t$} & {\sffamily\bfseries\color{Deep}2·3번 응답} & {\sffamily\bfseries\color{Deep}추린 세 응답} & {\sffamily\bfseries\color{Deep}부분합} & {\sffamily\bfseries\color{Deep}통과 명단} \\
\midrule\endhead
4 & 10 & 110 & $1,2,1$ & $\{1,5\}$ \\
\addlinespace[1.5pt]
5 & 01 & 101 & $1,0,1$ & $\{1,5\}$ \\
\bottomrule
\end{longtable}
\end{datatable}

두 경우 모두 최종합이 1이고 처음 1에 닿은 곳도 1번이다. 첫 행에서 높이 2까지 읽으면 왼쪽에서 닫힌 2번을 명단에 잘못 넣게 된다. 두 응답의 순서는 이 두 후보의 공통 끝을 구별해 준다.

{\bfseries\color{Deep}열두 자리로 돌아가자.} $L=12$이고 추린 출발점이 1–6번일 때 끝이 $(3,3,13,13,8,8)$이면 응답 011110의 높이는 $-1,0,1,2,3,2$다. 처음 1과 2에 닿은 3·4번에 12번을 더해 $D_{12}=\{3,4,12\}$를 얻는다. 5번에서 높이가 잠시 3이 되는 까닭은 5·6번이 모두 8번 자리에서 닫히며 차례로 응답 1과 0을 보내기 때문이다.

오른쪽 아홉 자리에 \inpaper{ko:sec6.2}{§6.2}를 적용한다. 넘어간 간선은 최근 것부터 0과 1을 번갈아 준다. 왼쪽을 그 출발점 직후에서 자르면 길이 1·2인 조각은 끝이 이미 정해지고, 길이 3–11인 조각은 처음 두 자리를 처리한 뒤 각기 아홉 자리 안에 든다. 왼쪽 열두 자리가 통째로 남을 때에는 2–11번의 도착 수 홀짝과 첫 응답을 함께 쓴다. 12번의 홀짝은 안에 도착한 간선이 총 11개라는 사실에서 정해진다. 두 후속 실험의 색칠 128쌍이 이 1,024가지 홀짝 배열을 덮는다.

검산할 때는 13번 이후를 한 자리로 줄여 208,012개 나무를 얻는다. 왼쪽이 통째로 남는 나무 58,786개를 포함한다. 홀짝 배열에 배정한 두 색칠을 읽고 첫 응답까지 합친 기록이 서로 다른 내부 목록을 가르는지 본다. 각 조각의 맨 끝 위치에서만 오른쪽 색과 일치시키면 되므로 \inpaper{ko:sec7.10}{§7.10}에서 쓴 순환 이동으로 동시에 실행한다. 검산 자료의 W21 폴더에 입력표와 복원기가 있다.

{\bfseries\color{Deep}왼쪽을 한 색으로 칠한 표에 남은 여섯 경우.} $p_j$를 도착 수의 홀짝, $m=\sum_{j=2}^{11}2^{j-2}p_j$로 두자. 처음에 왼쪽을 한 색으로 칠한 구성에서 $p_2=1$이면 1번, $p_2=0,\ p_3=1$이면 2번이 자식 없는 잎이다. 잎을 지우고 부모의 홀짝을 뒤집으면 20인수로 줄어든다. 남은 $p_2=p_3=0$의 256가지 $m$ 가운데 250가지는 두 후속 색칠의 표에 들었다. 235행은 두 색칠을 함께 정했고 15행은 먼저 받은 응답에 따라 나중 색칠을 정했다. 해당 나무 29,138개를 $m$과 첫 후속 응답으로 나눈 6,462묶음 안에서 마지막 기록은 모두 달랐다.

$2\le i\le20$에서 $s_i\ne s_{i+1}$이면 $i$번을 전환 자리라 하자. 부호로 정해지는 단위 간선과 마지막 간선을 빼면 각 전환 자리 $i$에 대응하는 출발점 $i-1$이 남는다(\inpaper{ko:sec4.2}{§4.2}). 전환이 넷일 때에는 부록 B.1의 기호로 네 출발점 $a,b,c,h$에 차례로 000, 111, 000, 111을 준다. $X\cup Z$와 $Y$에 각각 0과 1로 시작하는 주소를 주되 큰 쪽에만 2로 시작하는 주소도 쓴다. 두 크기의 합이 $21-b\le19$여서 작은 쪽은 9, 큰 쪽은 18 이하이며, $c,h$의 주소를 유지한 채 서로 다른 주소를 배정할 수 있다. 같은 자리에서 닫히는 간선을 나중에 연 것부터 둘씩 짝지으면 두 출발색은 늘 0과 1이다. 첫 응답에서 출발색 0과 같은 끝의 수는 $2-b_a-b_c$, 출발색 1과 같은 끝의 수는 $2-b_b-b_h$다. 따라서 두 끝 가운데 $Y$에 닿는 것이 있는지 안다. 있으면 $(a,h),(b,c)$로, 없으면 $(a,b),(c,h)$로 짝을 정해 매회 \inpaper{ko:sec6.1}{§6.1}의 표로 두 주소를 읽는다. $a=1,b=2$이면 공통 끝을 각각 $X\cup Z$와 $Y\cup\{21\}$에서 움직일 수 있고 두 크기의 합이 20이다. 하나가 열 자리 이상이어서 이 $\binom{17}{2}=136$개 부호류는 세 회가 꼭 든다.

나머지 여섯 행은 $p_{12}=0$이면 왼쪽 도착의 홀짝 합이 짝수여서 왼쪽 전체가 남을 수 없다. $p_{12}=1$이면 2–20번의 전환 수가 네 곳 이하인 경우를 더 풀 수 있다. $m$의 여섯 값에서 2–11번의 전환 수는 아래 표의 순서로 $8,6,6,4,4,2$다. 따라서 996과 1008에서는 뒤에 전환이 전혀 없는 경우가 하나씩, 1020에서는 뒤 여덟 자리에 전환이 둘 이하인 $1+8+\binom82=37$개가 추가된다. 이 순서로 겹침을 빼면 \deqn{3\cdot2^{17}+250\cdot2^9+6\cdot2^8+(1+1+37)=522{,}791} 개가 풀린다. 전체 $2^{19}=524{,}288$개 부호류 가운데 1,497개가 남는다. 다음 표는 이 부류들을 가르는 세 회의 색칠을 왼쪽 열두 자리에 대해 적은 것이다. 첫 회에 왼쪽에서 두 색을 쓴다.

\begin{datatable}
\begin{longtable}{@{}>{\RaggedLeft\arraybackslash}p{50.42pt}>{\RaggedLeft\arraybackslash}p{81.76pt}>{\Centering\arraybackslash}p{97.48pt}>{\Centering\arraybackslash}p{99.48pt}>{\Centering\arraybackslash}p{101.50pt}@{}}
\toprule
\rowcolor{Pale} {\sffamily\bfseries\color{Deep}$m$} & {\sffamily\bfseries\color{Deep}남은 부호류} & {\sffamily\bfseries\color{Deep}첫째 회} & {\sffamily\bfseries\color{Deep}둘째 회} & {\sffamily\bfseries\color{Deep}셋째 회} \\
\midrule\endhead
768 & 256 & 121212121212 & 110202001110 & 122112022211 \\
\addlinespace[1.5pt]
912 & 256 & 121211212121 & 101022201221 & 020101211212 \\
\addlinespace[1.5pt]
960 & 256 & 121212121212 & 001111000002 & 101002001122 \\
\addlinespace[1.5pt]
996 & 255 & 121121212121 & 010121212212 & 011210012002 \\
\addlinespace[1.5pt]
1008 & 255 & 121212121212 & 212111220200 & 211001010011 \\
\addlinespace[1.5pt]
1020 & 219 & 121212121212 & 011220221111 & 022222011200 \\
\bottomrule
\end{longtable}
\end{datatable}

$m=1020$에서 왼쪽을 한 색으로 칠하면 공통 끝 3–12번의 응답이 모두 같다. 표의 마지막 행처럼 두 색을 교대시키면 홀수와 짝수 다섯 곳씩으로 갈린다. 이 때문에 남은 두 회로도 각 갈래가 풀린다. 오른쪽을 접은 나무의 홀짝과 첫 응답은 60,344묶음이고 각 묶음 안에서는 통과 명단이 하나였다. 오른쪽의 완성 5,722,860건을 따로 대조했으며 순수 나눗셈 나무 6,564,120,420개를 전수 대조한 기록에서도 부호류 안의 충돌은 없었다. 이로써 첫 응답 뒤에 두 색칠을 함께 정해 21인수의 모든 부류를 푼다.

\disub{ko:secH.2}{H.2 같은 1011을 받은 두 구성}{H.2 같은 1011을 받은 두 구성}

{\bfseries\color{Deep}명단이 달라도 일치하는 색.} 왼쪽에서 홀수 도착으로 확정한 간선을 뺀 뒤, 남은 출발점을 순서대로 적고 끝에 절단점 $L$을 붙인다. 왼쪽에서 닫히는 짝을 닫히는 순서대로 지우면 매번 이웃한 둘이 사라진다. 따라서 명단에 남는 출발점의 뒤에서 센 순번은 짝수만큼만 바뀐다. 누가 실제로 넘어갈지 몰라도 넘어갔을 때 오른쪽에서 요구할 교대색은 미리 알 수 있다.

23인수에서는 14번 뒤에 절단선을 둔다. 첫 두 자리와 12·13번에서 출발하는 간선의 끝만 달리하고 나머지는 $e_i=i+1$로 둔다. 응답은 이 네 위치의 순서로 적었다.

\begin{datatable}
\begin{longtable}{@{}>{\Centering\arraybackslash}p{58.27pt}>{\Centering\arraybackslash}p{126.06pt}>{\Centering\arraybackslash}p{73.80pt}>{\Centering\arraybackslash}p{86.26pt}>{\Centering\arraybackslash}p{86.26pt}@{}}
\toprule
\rowcolor{Pale} {\sffamily\bfseries\color{Deep}경우} & {\sffamily\bfseries\color{Deep}네 간선의 끝} & {\sffamily\bfseries\color{Deep}첫 응답} & {\sffamily\bfseries\color{Deep}둘째 응답} & {\sffamily\bfseries\color{Deep}셋째 응답} \\
\midrule\endhead
가 & $(11,11,15,15)$ & 1011 & 0101 & 1001 \\
\addlinespace[1.5pt]
나 & $(15,13,13,15)$ & 1011 & 0011 & 0011 \\
\bottomrule
\end{longtable}
\end{datatable}

두 식에 준 색은 세 회차 내내 같았다. 각 행은 처음 두 자리, 왼쪽 열두 자리, 오른쪽 아홉 자리로 나누어 읽는다.

\begin{datatable}
\begin{longtable}{@{}>{\Centering\arraybackslash}p{71.49pt}>{\Centering\arraybackslash}p{115.78pt}>{\Centering\arraybackslash}p{135.25pt}>{\Centering\arraybackslash}p{115.33pt}@{}}
\toprule
\rowcolor{Pale} {\sffamily\bfseries\color{Deep}회차} & {\sffamily\bfseries\color{Deep}처음 두 자리} & {\sffamily\bfseries\color{Deep}왼쪽} & {\sffamily\bfseries\color{Deep}오른쪽} \\
\midrule\endhead
첫째 & 01 & 000000001011 & 222222222 \\
\addlinespace[1.5pt]
둘째 & 01 & 001112220010 & 000111222 \\
\addlinespace[1.5pt]
셋째 & 01 & 120120121010 & 012012012 \\
\bottomrule
\end{longtable}
\end{datatable}

23인수에서는 둘째 응답이 두 명단을 가른다. 29인수에서 절단선을 20번 뒤로 옮긴 다음 예에서는 셋째 응답에 이르러서야 명단이 정해진다.

입력에 1부터 29까지 번호를 매긴다. 모두 나눗셈이고, 자리 $i$ 뒤 나눗셈의 제수는 $i+1$부터 $e_i$까지이다. 아래 다섯 자리 이외에서는 모두 $e_i=i+1$이다.

\begin{datatable}
\begin{longtable}{@{}>{\Centering\arraybackslash}p{52.59pt}>{\RaggedLeft\arraybackslash}p{47.98pt}>{\RaggedLeft\arraybackslash}p{47.98pt}>{\RaggedLeft\arraybackslash}p{48.39pt}>{\RaggedLeft\arraybackslash}p{48.39pt}>{\RaggedLeft\arraybackslash}p{48.39pt}>{\Centering\arraybackslash}p{122.52pt}@{}}
\toprule
\rowcolor{Pale} {\sffamily\bfseries\color{Deep}경우} & {\sffamily\bfseries\color{Deep}$e_1$} & {\sffamily\bfseries\color{Deep}$e_2$} & {\sffamily\bfseries\color{Deep}$e_{12}$} & {\sffamily\bfseries\color{Deep}$e_{13}$} & {\sffamily\bfseries\color{Deep}$e_{20}$} & {\sffamily\bfseries\color{Deep}넘어가는 출발점} \\
\midrule\endhead
가 & 11 & 11 & 26 & 26 & 26 & 12, 13, 20 \\
\addlinespace[1.5pt]
나 & 26 & 13 & 13 & 26 & 26 & 1, 13, 20 \\
\bottomrule
\end{longtable}
\end{datatable}

각각 교차가 없고 도착 수의 차이는 모든 자리에서 짝수다. 따라서 두 식의 전체 지수는 같다. 같은 색이면 0, 다르면 1을 받도록 색을 준다. 색칠은 실제 번호 1–2, 3–20, 21–29로 나누어 적었다.

\begin{datatable}
\begin{longtable}{@{}>{\Centering\arraybackslash}p{64.94pt}>{\Centering\arraybackslash}p{78.75pt}>{\Centering\arraybackslash}p{164.24pt}>{\Centering\arraybackslash}p{129.91pt}@{}}
\toprule
\rowcolor{Pale} {\sffamily\bfseries\color{Deep}실험} & {\sffamily\bfseries\color{Deep}처음 둘} & {\sffamily\bfseries\color{Deep}왼쪽 열여덟 자리} & {\sffamily\bfseries\color{Deep}오른쪽 아홉 자리} \\
\midrule\endhead
첫째 & 01 & 000000001011111111 & 222222222 \\
\addlinespace[1.5pt]
둘째 & 01 & 001112221010012220 & 000111222 \\
\addlinespace[1.5pt]
셋째 & 01 & 120120120011220120 & 012012012 \\
\bottomrule
\end{longtable}
\end{datatable}

\begin{datatable}
\begin{longtable}{@{}>{\Centering\arraybackslash}p{106.43pt}>{\Centering\arraybackslash}p{109.60pt}>{\Centering\arraybackslash}p{111.70pt}>{\Centering\arraybackslash}p{110.11pt}@{}}
\toprule
\rowcolor{Pale} {\sffamily\bfseries\color{Deep}경우} & {\sffamily\bfseries\color{Deep}첫째} & {\sffamily\bfseries\color{Deep}둘째} & {\sffamily\bfseries\color{Deep}셋째} \\
\midrule\endhead
가 & 1011 & 1010 & {\bfseries\color{Deep}0111} \\
\addlinespace[1.5pt]
나 & 1011 & 1010 & {\bfseries\color{Deep}1011} \\
\bottomrule
\end{longtable}
\end{datatable}

표는 1, 2, 12, 13번 응답만 보인다. 나머지 24개 간선은 두 식에서 동일하다. 따라서 둘째까지 받은 정보를 모두 써도 명단은 정해지지 않는다. 셋째에서 2번의 끝 후보인 11과 13의 색이 각각 0과 1이고, 출발점 2의 색은 1이어서 두 경우가 갈린다.

오른쪽으로 넘어가는 순서를 최근 것부터 읽으면 $(20,13,12)$와 $(20,13,1)$이다. 두 목록에 배정한 둘째·셋째 회의 {\bfseries\color{Deep}출발색 주소}가 모두 $00,11,00$이다. 실제 공통 끝 26의 주소는 $12$이므로 그 순서로 두 회의 응답을 모으면 $11,01,11$이다.

첫 두 회가 끝났을 때도 두 명단은 다르다. 후속 실험에 필요한 외부 출발색을 두 경우에 공통으로 줄 수 있었기 때문에 세 번째 응답까지 기다릴 수 있었다.

{\bfseries\color{Deep}순번 홀짝만으로 끝까지 칠할 수 있는가?} 29인수에서 다음 간선 이외에는 모두 바로 다음 자리에서 닫는 네 식을 보자.

\deqn{e_1=e_2=t\in\{3,5,7,9\},\qquad e_3=e_4=5,\quad e_5=e_6=7,\quad e_7=e_8=9,\quad e_9=21.}

교차가 없고 도착 홀짝도 같다. 20번 뒤에서 잘라 홀수 도착으로 정해진 간선을 빼면 앞의 1–9번과 20번이 남는다. 처음 두 제수의 공통 끝 $t$만 달라진다. \inpaper{ko:sec6.1}{§6.1}에 따라 그 두 비트로 얻는 응답은 많아야 세 가지이므로 네 식 중 적어도 두 식의 첫 응답이 같다. 처음 추린 모든 출발점의 색을 후속 두 회 모두 순번 홀짝에만 맡기면 3·5·7·9번은 계속 같은 색이어서 그 두 식은 끝내 갈리지 않는다. 이 네 식에서 막히는 것은 실제 통과자를 가려 내기 전에 후보 전체의 색을 묶어 두는 방식이다.

{\bfseries\color{Deep}첫 색칠을 지정하면 제약이 더 약해도 막힐 수 있다.} 다음 절처럼 실제 3–20번을 왼쪽 1–18번으로 쓰고 오른쪽을 19 한 자리로 접는다. 남은 두 외부 출발점에 내부 $1,2,11,12,14,15,17$을 이은 순서로 끝을 적자. 첫 색은 외부에 01, 왼쪽 $2,8,9,10,12,13,15,16,18$에 1, 그 밖의 왼쪽에 0, 오른쪽에 2다. 다음 일곱 배정의 첫 응답은 모두 011010101이다.

\deqn{\begin{aligned}
&(t,t,8,8,13,13,16,16,19),\qquad t=1,11,14,17,\\
&(1,1,19,18,18,18,18,18,18),\\
&(11,11,10,10,19,18,18,18,18),\\
&(14,14,13,13,13,13,19,18,18).
\end{aligned}}

따라서 언제나 넘어가는 18번 이외의 통과자가 1·11·14·17번 중 누구일 수도 있다. 이 네 자리에 같은 둘째 색을 주면 첫 행의 네 후보가 모두 남는다. 마지막 한 번으로 공통 끝 네 곳을 구별할 수 없으므로, 이 첫 색칠에서는 실제로 통과할 수 있는 출발점만 묶어도 충분하지 않다.

\disub{ko:secH.3}{H.3 29인수에서 마지막 두 실험을 함께 고르는 표}{H.3 29인수에서 마지막 두 실험을 함께 고르는 표}

앞의 두 예에서는 특정 후보를 골라 명단이 언제 드러나는지 보았다. 이제 첫 응답 뒤에 둘째와 셋째 실험을 함께 정하는 구성을 모든 부류에 적용한다. \inpaper{ko:sec7}{§7}의 귀납에는 이 유한표가 필요하지 않다.

실제 3–20번을 왼쪽 1–18번으로, 21–29번을 오른쪽 19–27번으로 다시 센다. 실제 2번에 하나가 도착하면 첫 간선은 거기서 닫힌다. 남은 처음 두 자리의 간선 중 왼쪽 1번에 홀수 개가 도착하면 가장 최근의 간선 하나를 그곳에서 닫는다.

각 자리에서는 도착한 간선을 먼저 닫고 그 자리의 새 간선을 연다. 왼쪽 $j=2,\ldots,18$에서 도착이 홀수이면 $j-1\to j$를 기록한다. 이 간선들이 확정되는 까닭은 $i<k<e_i<e_k$인 교차가 없어서 가장 최근에 연 간선부터 닫히기 때문이다. 이제 왼쪽의 각 자리에 더 닫히는 간선 수는 짝수다.

처음 두 자리에서 남은 외부 출발점 수를 $h\le2$, 왼쪽의 미확정 내부 출발점 목록을 $I\subseteq\{1,\ldots,17\}$이라 한다. 18은 항상 오른쪽으로 간다. $I$의 각 자리 바로 뒤에서 색을 바꾸어 시작색 $g(1)$부터 0과 1을 번갈아 쓴다. 1인 자리가 아홉 개 이하가 되도록 필요하면 색을 맞바꾼다. 외부 출발색은 가장 최근 것을 $1-g(1)$로 두고 과거로 교대한다.

기본색 $g$가 열 번째로 0이 되는 자리를 $z$로 둔다. 열 번째 0이 없으면 $z=19$이다. 첫 실험에서 외부는 위 색을 그대로 쓰고 나머지 자리는 다음과 같이 칠한다.

\deqn{F(j)=\begin{cases}
g(j)&1\le j<z,\\
1&z\le j\le18,\\
2&19\le j\le27 .
\end{cases}}

그러면 왼쪽에 0이 아홉, 1이 아홉이다. 외부와 $I$ 중 $z$보다 앞선 출발점들을 함께 $A$, 나머지 $I$를 $B$라 한다. $A$의 출발색은 교대한다. $z\le18$이고 $A$가 비지 않으면 그 마지막 색은 $1-g(z)=1$이다.

\inpaper{ko:sec7.4}{§§7.4}–6에 따라 통과 명단에서 조각을 나누고 첫 색이 0인 끝에 닿는 짝과 그 안의 모든 짝을 기록한다. $z=19$이면 왼쪽에서 닫힌 모든 짝을 01의 대응으로 읽을 수 있다. 이때는 각 색의 아홉 자리에 서로 다른 두 자리 삼진 주소를 주고 한 짝의 두 출발색이 회마다 다르게 정하면 된다. 이제 $z\le18$일 때 남은 출발점들을 정리한다.

조각 안에서 첫 색이 1인 자리 전부를 순서대로 $Q_1,\ldots,Q_\ell$이라 한다. 기록한 짝의 출발점도 다른 간선의 끝일 수 있으므로 자리 자체는 보존한다. $\ell<9$이면 뒤에 빈 자리를 붙인다. 남아 있는 모든 간선은 실제 $Q$ 자리에서 닫히며 각 도착 수는 짝수다.

남은 $A$ 중 내부 0색 출발점은 바로 앞의 잔류 1색 출발점 직후로 당겨 적는다. 잔류 내부 1색 출발점이 앞에 없으면 외부 목록 맨 뒤에 둔다. 이는 표에 입력할 순서를 정하는 절차다. 실제 식에서는 원래 자리에 색을 준다.

이동 중 간선의 끝을 지나쳐 교차를 만들 위험을 점검하자. 바로 앞 잔류 출발점을 $x$, 옮길 출발점을 $u$라 하자. $x$가 $u$ 이전에 닫혔다면 첫 색이 1인 기본색 구간의 끝에서 01 짝의 앞쪽으로 닫혔을 것이다. 그 뒷출발점은 둘 사이에 남은 0색 출발점이어야 한다. 이는 두 항이 이웃한다는 사실과 어긋난다. 따라서 $x$는 그동안 열려 있고 더 오래된 간선도 닫힐 수 없다. $x$가 없으면 앞에 막힐 간선도 없다.

$Q_i$의 도착을 처리한 다음 여는 출발점을 아래와 같이 표시한다.

\begin{datatable}
\begin{longtable}{@{}>{\Centering\arraybackslash}p{120.34pt}>{\Centering\arraybackslash}p{331.90pt}@{}}
\toprule
\rowcolor{Pale} {\sffamily\bfseries\color{Deep}기호} & {\sffamily\bfseries\color{Deep}$Q_i$와 $Q_{i+1}$ 사이에서 새로 여는 출발점} \\
\midrule\endhead
D & $Q_i$ 자체와 바로 뒤로 옮긴 0색 출발점 \\
\addlinespace[1.5pt]
N & $Q_i$ 자체 한 개 \\
\addlinespace[1.5pt]
\_ & 없음 \\
\bottomrule
\end{longtable}
\end{datatable}

남은 $A$의 내부 1색 출발점 중 마지막 하나를 제외하면 그 뒤에는 0색 출발점이 따른다. 다만 $z$ 앞에서 끝나는 조각에서는 남은 마지막 1색 출발점에도 0색이 따라 D가 될 수 있다. 짝지을 0색이 없는 마지막 1색은 N이고 이후의 $B$는 N 또는 빈틈만 만든다. 실제 D 사이와 그 앞의 빈틈을 가상 D로 채운다. 표에서는 마지막 잔류 내부 1색 출발점 앞까지 채워도 된다. 가상으로 연 둘은 바로 다음 $Q$에서 닫는다.

외부는 원래 두 개 이하에 처음 옮긴 0이 더해져 많아야 셋이다. 0개나 1개이면 두 개를 맨 앞에 넣고 둘 다 $Q_9$에서 닫는다. 이들은 기존 간선을 감싼다. 모든 도착 수가 짝수이므로 N이 짝수 개면 외부는 둘, 홀수 개면 셋이다. 처음 D가 $d$개이면 나머지 틈은 N 또는 빈틈이므로 가능한 표의 수는

\deqn{\sum_{d=0}^{8}2^{8-d}=511.}

검산표 \texttt{coverage29/fixed/table.txt}의 각 행에는 아홉 개 $Q$ 자리의 서로 다른 주소와 외부를 포함한 모든 출발점의 주소를 적었다. 0–8을 두 자리 삼진수로 읽는다. 실제 $Q_i$에서 여는 간선의 주소는 그 자리의 주소와 같다. 외부 출발점부터 쌓고, 매 $Q_i$에서 최근 것부터 가능한 짝수 개를 모두 시도해 닫은 뒤 표에 적힌 수만큼 연다. $Q_9$에서는 전부 닫는다. 교차 없는 짝수 도착은 모두 이 방법으로 얻는다. 이렇게 만든 194,467개 배정에서 두 번의 응답을 이어 보니 각 유형 안에서 충돌이 없었다. 가상 간선의 응답은 표의 두 색에서 직접 계산한다.

옮겨 적은 실제 0색 출발점끼리는 이 표의 주소가 겹칠 수 있다. 그런데 먼저 기록한 어느 한 짝의 끝 후보에는 그중 많아야 하나가 들어간다. 그런 두 자리가 $u<v$라면 둘 사이에 $v$의 바로 앞 잔류 1색 출발점 $x$가 있다. 위의 이동 논증에 따라 $x$는 $v$가 열릴 때까지 닫히지 않는다. $x$의 끝은 1색이라 0색인 $v$를 지나야 한다. $u$까지 닿을 수 있는 짝이 대신 $v$에 닿으면 $x$의 간선과 교차한다.

나머지 0색 자리에는 위 주소들을 피하여 서로 다른 주소를 준다. 앞서 기록한 짝의 상대와 두 숫자가 모두 달라야 하는 경우도 포함한다. 가장 최근의 외부 주소와 실제 D의 둘째 주소를 먼저 제외한다. 남은 주소 중 두 숫자가 모두 상대와 다른 것을 가상 D와 빈틈의 각 $Q_i$에 하나씩 대응시키되 중복을 허용하지 않는다. 이들만 검사하면 되는 것은 기록한 내부 1색 출발점이 실제 D나 N에 남지 않고 그 뒤에 끝이 있어 $Q_9$일 수도 없기 때문이다. 실제 D를 고르는 $\sum_{d=0}^8 2^{8-d}2^d=2{,}304$가지에서 모두 대응이 있었다. 그중 1,424가지에서는 처음 제외한 주소에 중복이 있었다. 가장 최근의 외부가 옮긴 내부 0색이 아니면 그 주소는 마지막에 다시 쓸 수 있다. 외부에는 빈 주소의 제약이 없으며, 조각 끝의 색은 \inpaper{ko:sec7.10}{§7.10}과 같이 맞춘다. 기본색이 이미 9개씩인 경우에는 앞서 보인 고정 주소를 그대로 쓴다.

같은 511유형에서 둘째 응답별로 셋째 색을 고르는 표도 만들 수 있다. 여기서 필요한 성질은 각 유형에 주소를 한 벌만 주어 모든 둘째 응답에 공통으로 쓰는 것이다. 이 차이 때문에 정리 7.1이 성립한 뒤에도 위 유한표가 주는 정보가 남는다.

\disub{ko:secH.4}{H.4 외부 간선 수가 정해지지 않은 27자리}{H.4 외부 간선 수가 정해지지 않은 27자리}

길이 27의 구간 안에서 마지막 자리만 제외하고 간선을 하나씩 연다. 구간 앞에서 열린 간선도 순서와 수를 알고, 이 구간에서 모두 닫힌다. 각 자리의 도착 수의 홀짝을 알 때 외부 간선 수를 제한하지 않고 세 회로 복원하는 데 같은 방법을 쓸 수 있다.

왼쪽 18자리와 오른쪽 9자리로 나누어 홀수 도착을 먼저 처리한다. 외부 출발색은 최근의 것부터 교대한다. 첫 위치에서 바로 닫힌 외부 간선이 있으면 나머지와 교대하도록 그 색을 정한다. 외부 간선이 몇 개든 \inpaper{ko:sec7.4}{§7.4}의 합 공식과 통과 명단 판정을 그대로 적용할 수 있다. 다만 H.3에서 두세 개로 맞춘 외부 목록을 이제 원래 길이대로 처리해야 한다. 다음 유한 검사는 외부 목록이 두 후보에서 아무리 길어져도 같은 기록이 생기는지 확인한다.

외부 길이에 제한을 두지 않은 표는 $\sum_{d=0}^8 2^{8-d}=511$개 유형마다 두 회차의 주소를 준다. 외부에는 최근 순으로 주소 두 개를 번갈아 준다. 같은 내부 응답을 내는 배정 두 개를 고른다. 같은 배정을 두 번 골라도 된다. 양쪽 각각에 다음 정보를 남긴다.

\begin{itemize}
\item 아직 외부 간선이 도착할 수 있는 자리와 다음 도착의 최솟값
\item 전체 도착을 짝수로 만들기 위해 홀수 번 더 받아야 하는 자리
\item 양쪽에 공통인 외부 주소의 차례와 두 배정이 이미 달라졌는지 여부\end{itemize}

외부 간선을 최근 순으로 하나씩 처리한다. 끝은 작아질 수 없으며, 홀수 도착이 더 필요한 자리를 지나칠 수도 없다. 양쪽 응답이 같을 때에만 다음 상태를 기록한다. 두 배정이 다르고 양쪽에 필요한 홀짝이 모두 채워진 상태가 나오면 충돌이다. 이미 본 상태에서는 그 뒤에 가능한 경로가 같으므로 한 번만 탐색한다.

내부 76,696개, 내부 응답이 같은 쌍 118,792개, 쌍별 도달 상태 합계 1,134,524개에서 충돌은 없었다. 간선 끝을 순서대로 고르는 열거와 자리마다 스택에서 꺼내는 열거가 수치까지 일치했다. 따라서 외부 길이를 잘라 시험할 필요가 없다.

실제 D의 뒤쪽과 맨 앞으로 옮긴 0색에 주소를 먼저 준다. 주소가 같은 두 자리 $u<v$ 사이에는 $v$ 바로 앞의 잔류 1색 출발점 $x$가 있다. $x$는 $v$가 열린 뒤까지 남는다. $u$에 닿을 수 있는 앞선 짝을 $v$에서 닫으면 $x$의 간선과 교차한다. 따라서 그 짝의 끝 후보에 둘이 함께 남지 않는다.

나머지 0색에는 예약한 주소를 피하고, 기록한 짝의 상대와 두 숫자 모두 다르게 배정한다. 실제 D와 가상 D를 구분한 2,304가지에서 가능한 배정을 확인했다. 기록한 짝 중 외부에서 열리는 간선의 색은 상대와 달라지도록 고를 수 있다. 각 짝은 매회 공통 끝의 색을 알아낸다. 오른쪽은 아홉 자리 보조정리를 쓰고, 왼쪽 조각 전체의 색을 같은 만큼 옮겨 통과 출발점의 색을 맞춘다. 오른쪽으로 곧장 가는 외부에는 오른쪽이 정한 색을 준다.

H.3의 194,467개는 정해진 수의 외부 출발점을 포함한 배정이다. 여기서 센 76,696개는 내부 배정이고 외부에서의 모든 연장은 도달 상태로 처리했다. 두 수는 서로 다른 대상을 센다. 주소를 예약할 때 중복이 있었던 경우도 이 표에서는 2,304가지 중 1,426가지다.

처음 $q-3$회에 각 끝이 속한 27자리 묶음의 이진 주소를 읽고 \inpaper{ko:sec6.3}{§6.3}처럼 잘라 짧은 조각에 알려진 사슬을 덧붙이면, 남은 세 회에 모든 묶음을 함께 푼다. 따라서 이 표만으로도 $q\ge3$에서 $N(q,3)=2+27\cdot2^{q-3}$을 얻는다. 정리 7.2의 귀납은 이 특수한 회차 배치를 포함하면서 외부 목록을 위한 유한표 없이 진행된다.

\disub{ko:secH.5}{H.5 첫 도달로 통과 명단을 읽을 수 있는 조건}{H.5 첫 도달로 통과 명단을 읽을 수 있는 조건}

H.1의 색칠에서는 다음 통과가 남아 있는 동안 왼쪽에서 닫히는 짝이 늘 01을 보낸다. 이제 이 순서에 대한 조건을 풀어 보자. 그 순서가 10으로 바뀌어도 앞에서 이미 한 칸 내려가 있었다면, 1을 읽고도 직전 통과 때의 높이를 넘지 않는다. 이 경우에도 명단을 복원할 수 있을까?

{\bfseries\color{Deep}한 목록에서의 판정.} $L$을 따로 두고 추린 출발점 $a_1,\ldots,a_h$의 응답을 연 순서로 읽는다. 간선은 서로 교차하지 않는다. 통과하면 1을 받고, 왼쪽에서 같은 자리에 닫히는 각 짝은 0과 1을 한 번씩 보낸다고 하자. 한 짝의 두 응답 사이에는 다른 응답이 끼어들 수 있다. 실제 통과 순번을 $t_1<\cdots<t_r$라 쓰고 $t_0=0$으로 둔다. $S_0=0$에서 시작해 1이면 한 칸 오르고 0이면 한 칸 내린다.

{\bfseries\color{Deep}명제 H.5.1.} 높이 $1,\ldots,S_h$에 처음 닿은 순번들이 실제 통과 순번과 일치할 필요충분조건은 \deqn{S_k\le j-1\qquad(t_{j-1}\le k<t_j,\quad 1\le j\le r)} 이다. 마지막 통과 뒤에는 높이의 상한을 두지 않는다.

{\bfseries\color{Deep}증명.} 왼쪽에서 함께 닫히는 두 출발점 사이에 통과가 끼면 두 구간이 교차한다. 그러므로 첫 통과 전, 이웃한 두 통과 사이, 마지막 통과 뒤의 각 구간에는 온전한 짝들만 남는다. 각 구간에서 높이의 증감은 합해서 0이다. 따라서 $S_h=r$이고 $S_{t_j-1}=j-1$, $S_{t_j}=j$다.

위 부등식을 만족하면 높이 $j$에 처음 닿는 곳은 $t_j$다. 거꾸로 부등식을 어기면 한 번에 한 칸씩 움직이는 동안 $t_j$보다 먼저 높이 $j$를 밟는다. 마지막 통과 뒤에는 이미 필요한 높이에 한 번씩 닿았다. $r=0$이면 검사할 구간이 없으며 $L$만 명단에 넣는다. $\square$

부등식에서 $t_j$는 판독 결과가 실제 목록과 일치하는지 검증할 때 쓴다. 실험에서는 응답에서 최종합과 첫 도달 위치를 읽으면 된다. \inpaper{ko:sec7.5}{§7.5}에서도 다음 통과 전의 높이를 같은 방법으로 비교한다. 다만 그 절의 $A$에서 통과한 수에는 \inpaper{ko:sec7.4}{§7.4}의 $k\bmod 2$ 보정이 들어간다.

{\bfseries\color{Deep}어느 높이까지 읽을까.} $S_i$가 그 앞의 모든 높이보다 클 때를 기록점이라 하자. Suda [\inpaper{ko:ref22}{22}, 주 2.1]의 식에 $\eta_i=1-b_{a_i}$를 넣으면, $i$에서 끝나는 모든 구간의 증분 합이 양수라는 이 조건을 얻는다. 왼쪽 짝이 모두 01이면 순서를 뒤집어 Ridout과 Saint-Aubin [\inpaper{ko:ref23}{23}, §2]의 짝짓기를 적용할 수 있다. 뒤에서부터 읽을 때 1을 만날 때마다 0과 짝지을 수 있도록 쌓아 두고, 0이 오면 맨 위의 1을 꺼낸다. 남는 1의 자리가 통과 명단이다. 10도 나올 때에는 첫 기록점이 실제 통과보다 앞설 수 있다. 반대로 마지막 통과 뒤의 새 기록점은 H.1의 예처럼 실제 통과 수를 넘는다. 그래서 명제 H.5.1은 최종합까지의 기록점만 비교한다.

{\bfseries\color{Deep}같은 색칠에서 성공과 실패가 함께 생기는 예.} 이제 H.1에서 추린 출발점들에만 1과 2의 교대를 요구한다. 그 밖의 왼쪽 자리는 각각 1과 2 중에서 고르고 오른쪽은 모두 0이다. 여덟 인수에서 $L=7$로 두고 색을 차례로 1, 2, 1, 1, 2, 1, 2, 0으로 정하자. 아래 세 목록은 도착 수의 홀짝이 모두 같다. 5번에 홀수 개가 닿아 $4\to5$를 빼면 추린 출발점은 1·2·3·5·6번이다.

\begin{datatable}
\begin{longtable}{@{}>{\Centering\arraybackslash}p{131.20pt}>{\Centering\arraybackslash}p{83.44pt}>{\Centering\arraybackslash}p{114.36pt}>{\Centering\arraybackslash}p{108.83pt}@{}}
\toprule
\rowcolor{Pale} {\sffamily\bfseries\color{Deep}끝 목록} & {\sffamily\bfseries\color{Deep}추린 응답} & {\sffamily\bfseries\color{Deep}높이} & {\sffamily\bfseries\color{Deep}실제 통과 명단} \\
\midrule\endhead
$(6,4,4,5,6,8,8)$ & 01011 & $-1,0,-1,0,1$ & $\{6,7\}$ \\
\addlinespace[1.5pt]
$(8,4,4,5,8,8,8)$ & 11011 & $1,2,1,2,3$ & $\{1,5,6,7\}$ \\
\addlinespace[1.5pt]
$(8,8,6,5,6,8,8)$ & 11011 & $1,2,1,2,3$ & $\{1,2,6,7\}$ \\
\bottomrule
\end{longtable}
\end{datatable}

첫 행에서 2·3번이 4에서 보내는 10을 1·5번이 6에서 보내는 01이 감싼다. 처음 네 응답을 읽는 동안 높이는 0을 넘지 않는다. 둘째 행에서는 1·5번을 오른쪽으로 보내자 2번이 5번에 앞서 높이 2에 닿는다. 셋째 행에서는 실제로 2번이 통과한다. 뒤의 두 행에서 따로 둔 4번과 7번의 응답도 서로 같다. 이 색칠로 얻은 한 회의 전체 기록에는 두 명단을 가를 정보가 없다.

첫 행에서 통과 명단을 맞혀도 어느 두 출발점이 함께 닫혔는지는 아직 정해지지 않는다. 처음 네 비트 0101에서 1을 읽을 때마다 가장 가까운 미결 0과 짝지으면 1·2번과 3·5번을 얻게 된다. 이 행의 실제 짝은 1·5번과 2·3번이다. \inpaper{ko:sec7.6}{§7.6}에서 짝까지 알아내는 데에는 그 절의 색칠에서 0이 먼저 온다는 성질을 쓴다.

\disub{ko:secH.6}{H.6 한 색칠로 부류 전체를 판정하는 법}{H.6 한 색칠로 부류 전체를 판정하는 법}

같은 도착 홀짝을 가진 모든 순수 나눗셈 목록을 생각하자. H.5의 예처럼 추린 출발점의 색은 교대하며, 나머지 왼쪽 자리의 색은 1과 2 중 하나이고 오른쪽은 모두 0이다. 부류와 절단선을 정한 뒤 색칠 하나를 고정한다. 어느 끝을 실제로 쓰게 될지는 아직 모른다.

왼쪽 자리 $x$의 색을 $c_x$라 쓰자. $x$보다 앞선 추린 출발점이 정확히 $m$개일 때 그 자리를 $I_m$에 넣는다. 즉 $a_{h+1}=L$로 두면 $I_m=(a_m,a_{m+1}]$이다. $2\le m\le h$에서 다음 집합을 만든다. \deqn{P_m=\{\,( [c_{a_{m-1}}\ne c_x], [c_{a_m}\ne c_x] ) : x\in I_m\,\}.} 응답쌍 $(0,1)$과 $(1,0)$을 01과 10으로 쓴다. $x$에서 최근 것부터 둘씩 닫으면 이미 닫힌 추린 출발점의 수가 짝수이므로, 거기에서 닫히는 모든 짝의 두 출발색은 연 순서로 $a_{m-1},a_m$의 색과 같다. 따라서 $P_m$은 이 구간에서 가능한 응답쌍을 나타낸다. 또 $m<h$이면 $a_{m+1}$이 $I_m$에 속하고 $a_{m-1}$과 색이 같으므로 $01\in P_m$이다.

{\bfseries\color{Deep}정리 H.6.1.} 위 색칠에서 다음 두 판정이 성립한다.

\begin{enumerate}
\item 부류 전체에서 첫 도달로 통과 명단을 정확히 읽을 필요충분조건은 $2\le m<h$인 모든 $m$에서 $10\notin P_m$인 것이다.
\item 부류 전체에서 한 회의 응답으로 통과 명단이 유일하게 정해질 필요충분조건은 다음 두 관계를 동시에 만족하는 $2\le m<h$가 없는 것이다. \deqn{10\in P_m,\qquad 01\in P_{m+1}.}\end{enumerate}

{\bfseries\color{Deep}증명.} 첫째 조건을 만족하면 다음 통과가 남아 있는 동안 왼쪽에서 닫히는 짝은 모두 01이다. 각 짝의 0이 먼저 오므로 명제 H.5.1을 적용할 수 있다.

거꾸로 $x\in I_m$에서 10이 가능하고 $m<h$라고 하자. $n$ 미만의 홀수 도착 자리마다 직전 간선 하나를 그 자리에서 닫는다. 그 밖에는 $u=a_{m-1},v=a_m$ 두 간선만 $x$에 닫고 나머지를 모두 $n$으로 보낸다. 따로 둔 직전 간선들을 제외하면 $u,v$는 $x$ 직전의 최근 두 출발점이다. 그러므로 교차가 없고 도착 수의 홀짝도 바뀌지 않는다. 마지막 자리의 홀짝은 전체 간선 수로 정해진다. $u$ 앞의 추린 출발점들은 모두 통과한다. 다음 통과는 $w=a_{m+1}$인데 $u$에서 높이가 먼저 한 칸 오른다. 따라서 첫 도달 판정은 틀린다.

이제 $y\in I_{m+1}$에서 01도 가능하다고 하자. 방금 만든 목록에서 $u,v$를 $x$에 닫던 대신 $v,w$를 $y$에 닫고 $u$는 $n$으로 보낸다. 같은 이유로 이 목록도 같은 부류다.

\begin{datatable}
\begin{longtable}{@{}>{\Centering\arraybackslash}p{152.80pt}>{\Centering\arraybackslash}p{48.39pt}>{\Centering\arraybackslash}p{48.39pt}>{\Centering\arraybackslash}p{48.39pt}>{\Centering\arraybackslash}p{132.66pt}@{}}
\toprule
\rowcolor{Pale} {\sffamily\bfseries\color{Deep}왼쪽에서 함께 닫히는 쌍} & {\sffamily\bfseries\color{Deep}$u$} & {\sffamily\bfseries\color{Deep}$v$} & {\sffamily\bfseries\color{Deep}$w$} & {\sffamily\bfseries\color{Deep}세 곳 중 통과하는 곳} \\
\midrule\endhead
$u,v$가 $x$에서 10 & 1 & 0 & 1 & $w$ \\
\addlinespace[1.5pt]
$v,w$가 $y$에서 01 & 1 & 0 & 1 & $u$ \\
\bottomrule
\end{longtable}
\end{datatable}

나머지 간선은 모두 그대로다. $u$와 $w$ 가운데 통과하는 쪽이 바뀌어도 세 비트는 그대로 101이다. 따라서 이번 응답으로는 두 명단을 가를 수 없다.

여기서 쓴 $101=10\cdot1=1\cdot01$의 점은 비트열을 잇는 자리다. Burderi와 Restivo [\inpaper{ko:ref24}{24}, 232쪽]는 $\{01,10,1\}$로 쓴 열이 두 가지로 분해될 수 있음을 다룬다. 위 구성은 두 분해를 같은 도착 홀짝과 같은 색칠을 지닌 두 나무에서 실현한다. 한 짝의 두 비트 사이에 다른 짝이 끼어도 이웃한 두 구간의 검사로 충분한 이유는 다음과 같다.

끝으로 이런 충돌 조건이 없다고 하자. $2\le m\le h-2$이면 $01\in P_{m+1}$이므로 $10\notin P_m$이다. 따라서 첫 도달법에 보완이 필요한 경우는 $10\in P_{h-1}$이고 $P_h=\{10\}$일 때뿐이다. 이때 마지막 출발점 $a_h$가 왼쪽에 닿으면 최근 두 간선 중 나중에 열린 쪽이므로 0을 보낸다. 오른쪽으로 넘어가면 1을 보낸다. 곧 $b_{a_h}$가 그 통과 여부를 알려 준다.

$a_h$보다 앞선 통과를 하나 잡자. 그 통과 전에 열린 왼쪽 짝은 교차를 피하려면 늦어도 그 통과의 출발점에서 닫혀야 한다. 따라서 그 짝의 끝은 $a_{h-1}$ 이하이다. 이 범위의 짝은 모두 01이다. 따라서 높이 $1$부터 $r-b_{a_h}$까지의 첫 도달을 읽고, $b_{a_h}=1$이면 $a_h$를 보탠다. 어느 경우든 마지막에 $L$을 더한다. $h\le2$이면 처음부터 첫째 조건에 어긋나는 $m$이 없다. $\square$

{\bfseries\color{Deep}마지막 응답을 쓰는 예.} $n=6$, $L=5$, 색은 1, 2, 2, 1, 1, 0이고 끝 목록은 $(3,3,4,6,6)$이다. 추린 출발점 1·2·4번이 101을 보내면 높이는 $1,0,1$이어서 첫 도달법은 1번을 고른다. 그런데 $P_2=\{01,10\}$, $P_3=\{10\}$이므로 추린 응답의 마지막 비트 1이 4번의 통과를 확정한다. $r=1$이므로 더 고를 자리가 없다. 실제 명단은 $\{4,5\}$다.

명제 H.5.1은 한 목록에서 응답의 순서를 어디까지 바꿀 수 있는지 밝힌다. 정리 H.6.1은 목록을 모를 때도 주어진 색칠이 부류 전체에 통하는지 미리 판정한다. $P_m$을 얻으려면 각 왼쪽 자리의 색을 한 번씩 비교하면 된다. 통과한 출발점을 알아낸 뒤에도 오른쪽에 가능한 끝이 여럿이면 그 끝을 가르는 실험이 더 필요하다.

\disub{ko:secH.7}{H.7 이미 받은 응답에서 명단이 하나인지 확인하는 법}{H.7 이미 받은 응답에서 명단이 하나인지 확인하는 법}

H.6의 충돌은 어떤 응답에 대해서는 명단이 둘 이상이라는 뜻이다. 그러면 이미 받은 응답에서는 명단이 정해졌는지 어떻게 알 수 있을까?

여기서도 순수 나눗셈을 다룬다. \inpaper{ko:sec8.8}{§8.8}의 두 차례 구간 계산으로, 부호열과 지금까지의 모든 응답을 지키는 전체 목록에서 $i$번의 끝으로 실제 나타나는 자리들을 모은다. 여기서는 이 집합을 $U_i$라 하자. 응답과 맞는 전체 목록이 하나 이상일 때 통과 명단이 유일할 필요충분조건은 \deqn{\text{모든 } i\le L \text{에 대해}\qquad
\max U_i\le L\quad\text{또는}\quad \min U_i>L} 이다. 첫째 경우에는 어느 목록을 택해도 $i$번이 왼쪽에 닫히고, 둘째 경우에는 반드시 통과한다. 둘 다 성립하지 않으면 $i$번의 끝이 절단선 양쪽에 하나씩 실제로 나타난다. 두 끝을 실현하는 두 목록에서 $i$번의 통과 여부가 다르다. 이때 서로 다른 자리의 끝들을 자유롭게 조합할 수 있다는 조건은 필요 없다.

$U_i$를 부모 후보로 읽을 수도 있다. \inpaper{ko:sec4.2}{§4.2}에서와 같이 순서를 뒤집으면 순수 나눗셈의 각 간선은 자식과 부모를 잇는다. 자식을 하나 읽을 때마다 짝수와 홀수 두 상태를 맞바꾸고, 마지막에 그 부모에서 정해 둔 도착 홀짝만 허용한다. 응답과 맞지 않는 간선은 빼고 남은 간선과 허용한 전이에 양의 가중치를 준다. Luque 등 [\inpaper{ko:ref21}{21}, §4.1]의 안팎 계산에서 한 간선의 주변확률이 양수가 되려면 그 간선을 쓰는 전체 나무가 하나 이상 있어야 하고, 한 그루라도 있으면 그 확률은 양수다. 이렇게 남은 부모를 원래 번호로 읽은 집합이 $U_i$다. \inpaper{ko:sec8.8}{§8.8}에서는 각 구간이 가능한지와 전체에서 그 구간에 이르는지만 표시해 같은 집합을 구한다.

H.5의 여덟 인수 예에서 같은 부호열을 유지하고 일곱 비트를 모두 대조하면 다음과 같다. $L=7$이며 4번과 7번도 표에 넣었다.

\begin{datatable}
\begin{longtable}{@{}>{\Centering\arraybackslash}p{77.38pt}>{\Centering\arraybackslash}p{46.15pt}>{\Centering\arraybackslash}p{62.24pt}>{\Centering\arraybackslash}p{46.12pt}>{\Centering\arraybackslash}p{43.66pt}>{\Centering\arraybackslash}p{46.17pt}>{\Centering\arraybackslash}p{43.66pt}>{\Centering\arraybackslash}p{43.66pt}@{}}
\toprule
\rowcolor{Pale} {\sffamily\bfseries\color{Deep}전체 응답} & {\sffamily\bfseries\color{Deep}$U_1$} & {\sffamily\bfseries\color{Deep}$U_2$} & {\sffamily\bfseries\color{Deep}$U_3$} & {\sffamily\bfseries\color{Deep}$U_4$} & {\sffamily\bfseries\color{Deep}$U_5$} & {\sffamily\bfseries\color{Deep}$U_6$} & {\sffamily\bfseries\color{Deep}$U_7$} \\
\midrule\endhead
0101111 & 3, 6 & 3, 4, 6 & 4, 6 & 5 & 6 & 8 & 8 \\
\addlinespace[1.5pt]
1101111 & 8 & 4, 8 & 4, 6 & 5 & 6, 8 & 8 & 8 \\
\bottomrule
\end{longtable}
\end{datatable}

첫 행에서는 세 목록이 남아도 6·7번만 통과한다. 출발점을 최근 것부터 둘씩 짝지으면 1·5번과 2·3번이 짝인 목록이 하나, 1·2번과 3·5번이 짝인 목록이 둘이다. 뒤의 두 목록에서 1·2번은 각각 3번과 6번에 닿는다. 둘째 행의 두 목록에서는 2번과 5번의 통과 여부가 서로 뒤바뀐다. 두 경우 모두 실제로 어느 목록이 주어졌는지 모르는 상태에서 판정할 수 있다.

따라서 한 색칠을 고르기 전에는 H.6으로 부류 전체에서 명단을 읽을 수 있는지 확인하고, 응답을 받은 뒤에는 \inpaper{ko:sec8.8}{§8.8}로 그 응답에 남은 후보들만 살필 수 있다. 후자의 판정은 색을 교대로 주지 않은 경우에도 성립한다.

\disub{ko:secH.8}{H.8 마지막 비트로 명단을 알아내는 색칠은 얼마나 되는가}{H.8 마지막 비트로 명단을 알아내는 색칠은 얼마나 되는가}

H.6의 여섯 인수 예에서는 첫 도달로 잘못 고른 출발점을 마지막 비트로 바로잡았다. 입력이 길어지면 이런 색칠은 얼마나 자주 나타날까? H.7에서는 이미 받은 응답 하나를 살폈다. 여기서는 실험을 하기 전에 주어진 색칠이 그 부류의 모든 목록에서 통과 명단을 가려내는지에 따라 경우를 나눈다.

순수 나눗셈에서 도착 홀짝이 같은 부류 하나, 절단선 하나, H.6의 색칠 하나를 한 건으로 센다. 왼쪽에서 색 1과 2를 통째로 맞바꾸면 어느 두 자리의 색이 같은지도, 따라서 각 간선의 응답도 달라지지 않는다. 두 색칠을 하나로 세기 위해 $h\ge1$이면 $a_1$의 색을, $h=0$이면 1번 자리의 색을 1로 정한다. $h=0$이면 왼쪽에서 $L$만 통과하므로 어느 색칠에서도 명단이 같다.

\begin{datatable}
\begin{longtable}{@{}>{\Centering\arraybackslash}p{53.10pt}>{\Centering\arraybackslash}p{399.14pt}@{}}
\toprule
\rowcolor{Pale} {\sffamily\bfseries\color{Deep}기호} & {\sffamily\bfseries\color{Deep}길이가 $n$일 때 세는 경우} \\
\midrule\endhead
$A_n$ & 부류의 모든 목록에서 첫 도달법이 통과 명단을 맞힌다. \\
\addlinespace[1.5pt]
$B_n$ & 첫 도달법이 틀리는 목록이 있으나 H.6의 마지막 비트 보완으로 모든 명단을 맞힌다. \\
\addlinespace[1.5pt]
$C_n$ & 부류 안의 두 목록이 같은 전체 응답을 보내면서 통과 명단이 다르다. \\
\bottomrule
\end{longtable}
\end{datatable}

{\bfseries\color{Deep}명제 H.8.1.} $T_n=A_n+B_n+C_n$이라 쓰고 $A(z)=\sum_{n\ge2} A_n z^n$으로 둔다. $B(z)$도 같은 방법으로 정하면 \deqn{\begin{aligned}
T_n&=2(3^{n-1}-2^{n-1})-(n-1)2^{n-2},\\
A(z)&=\frac{z^2}{(1-2z)^2}+\frac{2z^3}{(1-2z)^3}+\frac{2z^4(1-z)}{(1-2z)^5},\\
B(z)&=\frac{z^6}{(1-2z)^5(1-z)}.
\end{aligned}} 따라서 부류 전체에서 통과 명단을 가릴 수 있는 경우 가운데 첫 도달법에 보완이 필요한 비율 $B_n/(A_n+B_n)$은 $1/3$에 수렴한다. 세 범주를 모두 합한 경우에 대한 $C_n$의 비율은 1에 수렴한다.

{\bfseries\color{Deep}증명.} 중간 자리 $2,\ldots,n-1$마다 도착 수의 홀짝을 자유롭게 정할 수 있다. 홀수로 정한 자리에서 직전 간선 하나를 닫고 나머지 간선을 $n$으로 보내면 된다. 마지막 자리의 홀짝은 전체 간선 수로 정해진다. 따라서 절단선 $L$과 추린 출발점 $a_1,\ldots,a_h$를 정하면 2번부터 $L$번까지의 홀짝이 정해지고, 오른쪽에 남은 $n-L-1$개 자리에 따라 부류가 $2^{n-L-1}$개가 된다.

추린 출발점이 하나 이상일 때는 그 자리들의 색이 모두 정해지므로 색칠은 $2^{L-h}$개다. $h=0$일 때는 1번 자리의 색을 정해 두었으므로 $2^{L-1}$개다. 따라서 \deqn{T_n=\sum_{L=1}^{n-1}2^{n-L-1}
\left(\sum_{h=0}^{L-1}\binom{L-1}{h}2^{L-h}-2^{L-1}\right)
=\sum_{L=1}^{n-1}2^{n-L-1}\left(2\cdot 3^{L-1}-2^{L-1}\right).} 괄호 안의 첫 항에서 나오는 합은 $2(3^{n-1}-2^{n-1})$이다. 둘째 항에서는 절단선마다 $2^{n-2}$씩 빼므로 첫째 식을 얻는다.

{\bfseries\color{Deep}첫 도달법이 맞는 경우.} $h=0,1$이면 어느 색칠에서도 첫 도달법이 맞는다. $h\ge2$에서는 추린 출발점 사이에 색을 정할 자리가 몇 개 있는지 세자. \deqn{g_0=a_1-1,\qquad g_i=a_{i+1}-a_i-1\quad(1\le i<h),\qquad g_h=L-a_h\ge1.} 정리 H.6.1에 따르면 $2\le m<h$인 모든 $I_m$에서 10이 나오지 않아야 한다. $a_2$ 뒤에서 $a_h$까지는 각 자리의 색이 하나로 정해지고, 나머지 빈자리는 자유롭다. 따라서 색칠은 $2^{g_0+g_1+g_h}$개다.

{\bfseries\color{Deep}마지막 비트가 필요한 경우.} 정리 H.6.1의 두 판정을 함께 쓰면 $h\ge3$이고, $I_2,\ldots,I_{h-2}$에서는 01만, $I_h$에서는 10만 나와야 한다. $I_{h-1}$에서는 10이 나올 자리가 적어도 하나 있어야 한다. 마지막 자리 $a_h$는 01을 주므로 그 앞의 $g_{h-1}$개 자리에서 01만 나오는 한 가지를 뺀다. 이 경우 색칠은 $2^{g_0+g_1}(2^{g_{h-1}}-1)$개다.

{\bfseries\color{Deep}길이를 따라 합하기.} 한 자리마다 색을 두 가지로 고를 수 있는 간격과 한 가지로 정해진 간격의 생성함수를 각각 $U=1/(1-2z)$, $V=1/(1-z)$라 쓰자. 길이가 양수인 마지막 간격에서는 상수항 1을 뺀다. 추린 출발점 하나는 $z$를, 오른쪽의 모든 길이와 부류는 $\sum_{d\ge1}2^{d-1}z^d=zU$를 준다.

$A$에서는 $h=0$, $h=1$, $h\ge2$인 세 경우를 차례로 합하고, $B$에서는 $g_{h-1}$에 해당하는 자리에 $U-V$를 쓴다. 두 경우 모두 추린 출발점이 하나씩 더 늘 때마다 간격 하나의 색이 정해지므로 공비가 $zV$다. 따라서 \deqn{\begin{aligned}
A(z)&=zU\left(zU+zU(U-1)+z^2U^2(U-1)\sum_{j\ge0}(zV)^j\right),\\
B(z)&=zU\cdot z^3 U^2(U-V)(V-1)\sum_{j\ge0}(zV)^j.
\end{aligned}} $\sum_{j\ge0}(zV)^j=(1-z)/(1-2z)$를 대입하면 명제의 두 식을 얻는다.

두 생성함수에 각각 $(1-2z)^5$를 곱하고 $z=1/2$을 대입한 값은 $1/16$과 $1/32$이다. 부분분수로 나누면 나머지 항에서 $1-2z$의 분모 차수는 4 이하이고 $1-z$의 분모 차수는 1 이하다. 따라서 $z^n$의 계수에서 나머지 항의 기여는 $O(n^3 2^n)$이므로 \deqn{A_n\sim\frac{1}{16}\binom{n+4}{4}2^n,\qquad
B_n\sim\frac{1}{32}\binom{n+4}{4}2^n.} 두 계수의 비가 $2:1$에 가까워지고, $T_n$의 첫 항 $2\cdot3^{n-1}$에 비해 $A_n+B_n$의 비율은 0으로 간다. 이로써 두 극한을 얻는다. $\square$

\begin{datatable}
\begin{longtable}{@{}>{\Centering\arraybackslash}p{78.09pt}>{\RaggedLeft\arraybackslash}p{74.94pt}>{\RaggedLeft\arraybackslash}p{121.42pt}>{\RaggedLeft\arraybackslash}p{86.01pt}>{\RaggedLeft\arraybackslash}p{70.18pt}@{}}
\toprule
\rowcolor{Pale} {\sffamily\bfseries\color{Deep}입력 수} & {\sffamily\bfseries\color{Deep}첫 도달 $A$} & {\sffamily\bfseries\color{Deep}마지막 비트 보완 $B$} & {\sffamily\bfseries\color{Deep}명단 충돌 $C$} & {\sffamily\bfseries\color{Deep}합계} \\
\midrule\endhead
2–11 누계 & 131,583 & 7,408 & 24,844 & 163,835 \\
\addlinespace[1.5pt]
12 & 236,544 & 18,943 & 83,447 & 338,934 \\
\addlinespace[1.5pt]
2–12 누계 & 368,127 & 26,351 & 108,291 & 502,769 \\
\bottomrule
\end{longtable}
\end{datatable}

이 집계는 부류마다 들어 있는 목록이 몇 개이든 부류와 절단선과 색칠을 한 번씩 센다. $C_n$에 든 색칠에서도 H.7의 첫 행처럼 어떤 응답을 받으면 명단이 하나로 정해진다. 따라서 $C_n/T_n$은 충돌을 일으키는 응답의 빈도나, \inpaper{ko:sec7}{§7}에서 고른 실험으로 복원에 실패할 확률을 나타내지 않는다.

\disub{ko:secH.9}{H.9 공통 끝의 세 응답과 보완이 필요한 색칠}{H.9 공통 끝의 세 응답과 보완이 필요한 색칠}

\inpaper{ko:sec6.1}{§6.1}에서는 두 간선의 공통 끝을 옮겨 세 응답을 얻었다. H.8에서는 명단을 알아낼 수 있는 경우 가운데 첫 도달을 보완해야 하는 비율이 $1/3$으로 간다. 두 계산에 같은 세 갈래가 쓰였을까?

H.6의 예에서 색칠 122110과 절단선 $L=5$를 그대로 두고, 끝 목록 $(t,t,4,6,6)$에서 $t$만 바꿔 보자. 나머지 세 비트는 어느 행에서나 111이다.

\begin{datatable}
\begin{longtable}{@{}>{\RaggedLeft\arraybackslash}p{82.98pt}>{\RaggedLeft\arraybackslash}p{74.04pt}>{\RaggedLeft\arraybackslash}p{98.10pt}>{\RaggedLeft\arraybackslash}p{86.53pt}>{\Centering\arraybackslash}p{89.00pt}@{}}
\toprule
\rowcolor{Pale} {\sffamily\bfseries\color{Deep}공통 끝 $t$} & {\sffamily\bfseries\color{Deep}끝의 색} & {\sffamily\bfseries\color{Deep}1·2번 응답} & {\sffamily\bfseries\color{Deep}전체 응답} & {\sffamily\bfseries\color{Deep}통과 명단} \\
\midrule\endhead
3 & 2 & 10 & 10111 & 4·5번 \\
\addlinespace[1.5pt]
4 & 1 & 01 & 01111 & 4·5번 \\
\addlinespace[1.5pt]
6 & 0 & 11 & 11111 & 1·2·4·5번 \\
\bottomrule
\end{longtable}
\end{datatable}

첫 두 행에서 공통 끝은 서로 달라도 둘 다 절단선 왼쪽에 있다. 세 응답에서 읽은 명단은 두 가지다. H.8에서는 세 행이 같은 부류와 절단선과 색칠에 속하므로 모두 합해 한 건에 들어간다.

{\bfseries\color{Deep}명제 H.9.1.} $B_n$에 세는 모든 경우에는 나머지 끝을 고정하고 두 간선의 공통 끝만 옮겨 10, 01, 11을 모두 얻는 세 목록이 있다. 역은 성립하지 않는다.

{\bfseries\color{Deep}증명.} 마지막 세 출발점을 $u=a_{h-2}$, $v=a_{h-1}$, $w=a_h$라 하자. $c_u=c_w\ne c_v$이다. $10\in P_{h-1}$이므로 $v<x<w$이고 $c_x=c_v$인 자리가 있다. $u,v$의 공통 끝을 $x,w,n$에 차례로 두면 표의 세 응답을 얻는다.

$n$ 앞의 홀수 도착 자리마다 직전 간선을 닫고, $u,v$ 이외에 남은 간선은 모두 $n$에 닫는다. $v$와 $w$ 사이에는 추린 출발점이 없으므로 위 세 선택은 어느 것도 교차를 일으키지 않는다. 두 간선이 함께 움직여 도착 홀짝이 그대로이고, 다른 간선의 응답도 같다.

거꾸로 \inpaper{ko:sec6.1}{§6.1}의 가족에서는 절단선을 어디에 두어도 추린 출발점이 많아야 둘이다. 예컨대 $n=5$, $L=4$, 색 12120에서 $(t,t,4,5)$의 $t=3,4,5$는 차례로 01, 10, 11을 준다. 이 부류에서는 첫 도달로 언제나 충분하다. $\square$

정리 7.1의 한계인 $n=2+3^q$에서 $q\ge1$이라 하자. \inpaper{ko:sec6.1}{§6.1}의 공통 끝 후보 $3^q$개는 첫 회에 정확히 $3^{q-1}$개씩 나뉘어야 한다. 한 갈래라도 그보다 크면 남은 $q-1$회로 가를 수 없다. 여기서 세는 것은 한 부류 안의 끝 후보다. H.8의 비율을 구할 때는 부류와 절단선, 색칠을 묶어 한 건으로 센다. 이제 보완이 필요한 한 건을 첫 도달만으로 충분한 두 건과 짝짓는다.

\disub{ko:secH.10}{H.10 보완 한 건에서 첫 도달 두 건으로}{H.10 보완 한 건에서 첫 도달 두 건으로}

이하에서는 H.8의 세 범주를 $A,B,C$로 쓰고, 각각의 건수에만 아래첨자 $n$을 붙인다. 여섯 인수의 예에서 1·2번이 10을 보낼 수 있는 첫 자리는 3번이었다. 마지막 출발점을 4번에서 3번으로 옮기고 두 자리의 색을 맞바꾸면 어떻게 될까?

\begin{datatable}
\begin{longtable}{@{}>{\Centering\arraybackslash}p{49.19pt}>{\Centering\arraybackslash}p{92.28pt}>{\RaggedLeft\arraybackslash}p{44.60pt}>{\RaggedLeft\arraybackslash}p{44.60pt}>{\RaggedLeft\arraybackslash}p{44.60pt}>{\RaggedLeft\arraybackslash}p{44.60pt}>{\RaggedLeft\arraybackslash}p{44.60pt}>{\RaggedLeft\arraybackslash}p{44.60pt}@{}}
\toprule
\rowcolor{Pale} {\sffamily\bfseries\color{Deep}범주} & {\sffamily\bfseries\color{Deep}추린 출발점} & {\sffamily\bfseries\color{Deep}1} & {\sffamily\bfseries\color{Deep}2} & {\sffamily\bfseries\color{Deep}3} & {\sffamily\bfseries\color{Deep}4} & {\sffamily\bfseries\color{Deep}5} & {\sffamily\bfseries\color{Deep}6} \\
\midrule\endhead
$B$ & 1·2·4 & 1 & 2 & {\bfseries\color{Deep}2} & {\bfseries\color{Deep}1} & 1 & 0 \\
\addlinespace[1.5pt]
$A$ & 1·2·3 & 1 & 2 & {\bfseries\color{Deep}1} & {\bfseries\color{Deep}2} & 1 & 0 \\
\addlinespace[1.5pt]
$A$ & 1·2·3 & 1 & 2 & {\bfseries\color{Deep}1} & {\bfseries\color{Deep}2} & 2 & 0 \\
\bottomrule
\end{longtable}
\end{datatable}

이제 1·2번이 다음 출발점까지 닿을 수 있는 곳은 3번뿐이다. 그곳에서는 01을 받는다. 5번의 색은 이 비교에 들어가지 않으므로 두 가지 모두 첫 도달로 풀린다.

{\bfseries\color{Deep}정리 H.10.1.} $B$ 한 건에 $A$ 두 건을 대응시키되, 어느 쪽에서나 처음의 $B$를 되찾을 수 있다. 이 대응은 $n,L,h$와 절단선 오른쪽의 도착 홀짝을 보존한다. 대응에서 빠지는 $A$는 다음 두 경우다.

\begin{itemize}
\item 추린 출발점이 둘 이하이다.
\item 셋 이상이고, 마지막 출발점 $x$와 절단선 사이의 $x<i<L$에 $c_i\ne c_x$인 자리가 없다.\end{itemize}

{\bfseries\color{Deep}증명.} H.9의 $u,v,w$에서 $c_x=c_v$인 $(v,w)$의 {\bfseries\color{Deep}첫} 자리를 $x$로 택한다. 따라서 $(v,x)$의 색은 모두 $c_w$다. 또 $P_h=\{10\}$이므로 $(w,L]$의 색도 모두 $c_w$다.

마지막 출발점을 $w$에서 $x$로 옮기고 두 자리의 색을 맞바꾼다. 새 출발색은 교대하고, $(v,x]$의 색은 이제 모두 $c_u$이므로 이 구간에서는 01만 가능하다. 앞의 구간은 바뀌지 않는다. $L$의 색을 1과 2로 각각 정하면 정리 H.6.1에 따라 두 경우 모두 $A$에 든다.

출발점을 옮길 때 $x+1$의 도착 홀짝은 홀수에서 짝수로, $w+1$에서는 짝수에서 홀수로 바뀐다. 두 자리 모두 $L$ 이하다. 다른 자리의 홀짝은 그대로이고, 새 부류의 실현 가능성은 H.8의 구성에서 따른다.

{\bfseries\color{Deep}거꾸로 읽기.} $h\ge3$인 $A$의 마지막 출발점 $x$ 뒤에서 $c_x$와 다른 색을 가진 $i<L$ 중 {\bfseries\color{Deep}맨 오른쪽} 자리를 $w$로 잡는다. $x$를 다시 $w$로 옮겨 두 색을 맞바꾸고 $L$에는 되돌린 $w$의 색을 준다. $A$에서 $(v,x]$는 한 색이었으므로 이제 $x$는 $(v,w)$에서 10을 주는 첫 자리다. $w$를 맨 오른쪽에서 골랐으므로 $(w,L]$에서는 10만 나온다. 따라서 $B$가 돌아온다. 역과정의 대상에서 빠지는 경우가 정리에 적은 두 가지다. $\square$

그 두 경우의 합을 $R_n$이라 하면 $A_n=2B_n+R_n$이다. 짝짓기에서 무엇이 남는지를 세려면 $L$의 색을 잠시 빼고, 마지막 출발점 뒤에 다른 색이 어디에 있는지 기록하면 된다.

\disub{ko:secH.11}{H.11 색칠에서 별 네 개가 있는 배열로}{H.11 색칠에서 별 네 개가 있는 배열로}

$N=n-1$이라 놓자. 길이 $N$인 배열의 각 칸에 $0,1,\star$ 중 하나를 적는다. $A$에서 $h\ge3$이고 $L$의 색을 빼고 보면 별이 네 개인 모든 배열과 일대일로 대응한다. $B$에 해당하는 배열에는 넷째 별 뒤에 1이 적어도 하나 있다. 이 조건은 Shattuck과 Waldhauser [\inpaper{ko:ref25}{25}, 명제 2.2–2.3]가 검은 칸 네 개와 장식 칸으로 만든 배열 $\mathcal B^+_{N,4}$의 조건이다. 검은 칸을 별로, 장식한 칸을 1로 읽는다.

{\bfseries\color{Deep}색칠을 적는 순서.} 첫 두 출발점을 $s,t$, 마지막을 $x$라 하자. 배열의 처음 $x$칸은 원래 자리 순서대로 채운다. 그 뒤에는 오른쪽 도착 홀짝을 먼저 적는다. 그러면 넷째 별 뒤에는 색을 비교한 결과만 남는다.

\begin{datatable}
\begin{longtable}{@{}>{\Centering\arraybackslash}p{38.48pt}>{\Centering\arraybackslash}p{112.06pt}>{\Centering\arraybackslash}p{294.50pt}@{}}
\toprule
\rowcolor{Pale} {\sffamily\bfseries\color{Deep}차례} & {\sffamily\bfseries\color{Deep}적는 범위} & {\sffamily\bfseries\color{Deep}기록} \\
\midrule\endhead
1 & 1번부터 $t$까지 & $s,t$는 별이다. 나머지는 색 1이면 0, 색 2이면 1이다. \\
\addlinespace[1.5pt]
2 & $t$ 뒤부터 $x$까지 & $x$는 별이다. 그 앞은 추린 출발점이면 1, 그 밖에는 0이다. \\
\addlinespace[1.5pt]
3 & $L+1$부터 $n-1$까지 & 도착 수가 짝수이면 0, 홀수이면 1을 적고 끝에 넷째 별을 붙인다. \\
\addlinespace[1.5pt]
4 & $x+1$부터 $L-1$까지 & $x$와 색이 같으면 0, 다르면 1이다. \\
\bottomrule
\end{longtable}
\end{datatable}

넷째 별 뒤에 $d$칸이 남았다면 $L=x+d+1$이다. 셋째와 넷째 별 사이의 $N-x-d-1$칸은 오른쪽 도착 홀짝을 준다. 첫 세 별과 둘째 별에서 셋째 별 사이의 1들이 추린 출발점을 알려 준다. $t$ 뒤에서 $x$까지는 다음 출발점과 같은 색이어야 01만 나오므로 빈자리의 색도 정해진다. 따라서 어떤 네 별 배열에서든 $L$의 색을 제외한 원래 자료가 한 가지로 돌아온다.

$B$에서는 H.10의 두 $A$가 같은 배열을 준다. 넷째 별 뒤의 맨 오른쪽 1이 원래의 $w$에 해당하므로 그 배열에서 $B$도 되찾는다. 예컨대 H.10의 표는 세 행 모두 $\star\star\star\star1$을 준다. 1이 가리키는 자리는 4번이고, $L=3+1+1=5$다.

{\bfseries\color{Deep}마지막 별 뒤에 0만 남기기.} $j\ge1$일 때 별이 $j$개인 배열 수를 $W_j$, 그중 마지막 별 뒤에 1이 없는 배열 수를 $D_j$라 하자. 이 절과 H.12에서 $D_j$는 이 배열 수를 가리킨다. $j>N$이면 두 수 모두 0이다. 마지막 별 뒤에 1이 있으면 맨 오른쪽 1을 별로 바꾼다. 역은 마지막 별을 1로 바꾸는 것이다. 따라서 \deqn{W_j=2^{N-j}\binom Nj=D_j+D_{j+1},\qquad
 D_j=\sum_{i=j}^N 2^{i-j}\binom{i-1}{j-1}
     =\sum_{i=j}^N\binom Ni\binom{i-1}{j-1}.} 첫 합에서 $i$는 마지막 별의 자리다. 둘째 합에서는 0이 아닌 칸 $i$개를 고르고 그중 마지막 칸을 별로 정한다. 특히 $B_n=D_5$이다. 네 별 뒤의 1을 다섯째 별로 바꾸는 단계는 Green과 Harper [\inpaper{ko:ref26}{26}, §4의 규칙 (1)–(2)]에서도 나타난다. 여기서는 앞의 네 단계로 제수의 도착 홀짝과 색칠을 그 배열에 옮겼다.

{\bfseries\color{Deep}같은 배열에서 읽는 집합분할.} $D_j$에 세는 배열 앞에 새 칸을 하나 붙인다. 새 칸과 0인 칸을 첫 블록에 넣고, 남은 칸을 왼쪽부터 한 블록씩 채우되 별을 만날 때마다 블록을 닫는다. 블록에 처음 나타나는 순서대로 번호를 붙이면 첫 블록을 지운 뒤의 번호는 감소하지 않는다. 그러므로 네 자리를 골라 $a,b,c,b$가 되고 $a<b<c$인 경우가 없다. 거꾸로 첫 블록 밖에서 큰 번호가 나온 뒤 작은 번호가 다시 나오면, 맨 앞의 1과 그 작은 번호의 첫 등장을 써서 금지한 네 자리를 얻는다. 새 첫 칸을 떼고 첫 블록에 속한 나머지 칸을 0으로 둔다. 둘째 블록부터는 각 블록의 마지막 칸에 별을, 다른 칸에는 1을 적으면 원래 배열을 얻는다.

따라서 $D_j$는 Crane [\inpaper{ko:ref27}{27}, 정리 3.4의 식 (1)과 표 4]의 1232를 피하는 $n$원소 분할 중 블록이 $j+1$개인 것의 수다. 특히 $B_n$은 여섯 블록 열이다. H.10의 예에서 $\star\star\star\star1$을 다섯 별로 바꾸면 블록 번호는 123456이다.

{\bfseries\color{Deep}같은 합이 나타나는 곳.} $\mathbb R^N$에서 어느 다섯 좌표도 한꺼번에 같지 않은 점들의 공간을 생각하자. Björner와 Welker [\inpaper{ko:ref28}{28}, 정리 1.1]의 식을 Baryshnikov 등 [\inpaper{ko:ref29}{29}, 정리 2.1]이 옮긴 형태로 읽으면, $N\ge5$에서 이 공간의 셋째 베티 수는 위 둘째 합의 $j=5$인 값이다. Green [\inpaper{ko:ref30}{30}, 정리 4.1.5]의 $T(N,N-5)$도 같은 수다. 여기서 위상 공간과의 비교에는 합의 일치를 썼고, 집합분할과의 비교에는 각 색칠의 기록을 되찾는 방법까지 주었다.

\disub{ko:secH.12}{H.12 두 건씩 짝짓고 남은 수와 보완 비율}{H.12 두 건씩 짝짓고 남은 수와 보완 비율}

앞 절에서 $B_n$을 한 열로 읽었다. 같은 표에서 $A_n,C_n$까지 구하면 보완 한 건에 두 건씩 대응시키고 얼마나 남았는지도 알 수 있다.

{\bfseries\color{Deep}명제 H.12.1.} $N=n-1$로 놓고 H.11의 배열을 별의 개수에 따라 열로 나누면 \deqn{\begin{aligned}
 A_n&=D_1+3D_2+4D_3+4D_4+2D_5,\\
 B_n&=D_5,\\
 C_n&=D_5+4\sum_{j=6}^{N}D_j.
\end{aligned}} 따라서 $R_n=D_1+3D_2+4D_3+4D_4$이다.

{\bfseries\color{Deep}증명.} $h=0$이면 절단선 하나와 나머지 $N-1$비트로 한 건을 정한다. $h=1,2$이면 출발점과 절단선으로 $h+1$자리를 정하고, 나머지 $N-h-1$비트와 $L$의 색을 고른다. 이 경우는 모두 $A$다. $h\ge3$인 $A$에는 H.11의 네 별 배열과 $L$의 색을 쓴다. 따라서 \deqn{A_n=W_1+2W_2+2W_3+2W_4,\qquad
 T_n=W_1+2\sum_{j=2}^N W_j.} 둘째 식에서는 $h$에 제한을 두지 않고 $h$개의 출발점과 절단선을 고른 뒤, 자유로운 왼쪽 색과 오른쪽 홀짝을 적었다. 두 식에 $W_j=D_j+D_{j+1}$을 넣고 전체에서 $A_n+B_n$을 빼면 결론을 얻는다. $\square$

예컨대 $n=6$일 때 $(D_1,\ldots,D_5)=(31,49,31,9,1)$이다. $A_6=340$, $B_6=C_6=1$이어서, 짝을 이룬 두 건을 빼면 $R_6=338$이다. 수열표 [\inpaper{ko:ref31}{31}]에서는 $D_j$를 A112857의 $N$행 $j$열에서, $W_j$를 $(2+x)^N$의 계수표 A038207에서 읽는다. $n\ge6$이면 $B_n$은 A211386의 $n-6$번 항이다.

{\bfseries\color{Deep}따름정리 H.12.2.} $p_n=B_n/(A_n+B_n)$은 모든 유한한 길이에서 $1/3$보다 작고 $n\ge5$에서 엄격히 증가한다. 더 정확히는 \deqn{R_n=2^{n-2}\left(\binom{n-1}{3}+3n-7\right)+2,\qquad
 p_n=\frac13-\frac{32}{9n}+O(n^{-2})} 이다.

{\bfseries\color{Deep}증명.} $D_1=2^N-1$이고 $D_{j+1}=W_j-D_j$이다. 이를 $R_n$에 대입하면 $R_n=3W_1+4W_3-2D_1$을 얻는다. 위의 첫 식이 곧 이 값이다. $D_1>0$이므로 $R_n>0$이고 $3B_n<A_n+B_n$이다.

계수의 차수는 H.11에서 마지막 별의 위치를 고정한 합으로 읽을 수 있다. $j$를 고정하면 \deqn{\sum_{N\ge j}D_j z^N=\frac{z^j}{(1-z)(1-2z)^j},\qquad
 D_j=2^{N-j+1}\frac{N^{j-1}}{(j-1)!}\bigl(1+O(N^{-1})\bigr).} 이 생성함수에서 $j=5$로 놓고 $z$를 곱하면 H.8의 $B(z)$가 된다. Albert 등 [\inpaper{ko:ref32}{32}, 29쪽]의 표에서도 $bab\cdots dc$와 $aba\cdots cd$ 두 행의 마지막 열이 각각 $zB(z)$이다. 따라서 그 표에서는 $n+1$차 계수가 $B_n$이다.

위 점근식의 계수는 H.8과 같이 $z=1/2$에서 가장 높은 차수의 항을 취해 얻는다. $B_n$에는 다섯째 열이 남고 $R_n$에서는 넷째 열이 가장 크다. 따라서 \deqn{\frac{R_n}{B_n}=\frac{4D_4}{D_5}+O(N^{-2})=\frac{32}{N}+O(N^{-2}).} $n\ge6$에서 $p_n=1/(3+R_n/B_n)$이므로 둘째 식이 따른다.

{\bfseries\color{Deep}한 자리 늘 때마다의 비교.} $n\ge5$에서 $K_n=W_4$, $F_n=W_1+2W_2+2W_3$라 놓으면 $A_n=2K_n+F_n$이다. $D_5$를 마지막 별의 위치로 나눈 합에서 $B_{n+1}-B_n=K_n$을 얻는다. 수열표 [\inpaper{ko:ref31}{31}]의 A003472에서 $n-1$번 항이 이 증가량이다. $B_5=0$이므로 \deqn{\frac{B_n}{K_n}=\sum_{s=1}^{n-5}2^{-s}
 \frac{\binom{n-s-1}{4}}{\binom{n-1}{4}},\qquad
 \frac{F_n}{K_n}=\frac{96n}{(n-2)(n-3)(n-4)}+\frac{16}{n-4}.} 첫 식의 이항계수 비는 $j=1,2,3,4$에 대한 $1-s/(n-j)$의 곱이다. 입력이 하나 늘면 각 인수가 커지고 합에 양의 항도 하나 늘어난다. 둘째 식에서는 $n/(n-2)$와 나머지 역수가 모두 줄어든다. 따라서 $B_n/A_n$이 엄격히 증가하고 $p_n$도 그러하다. $\square$

\begin{datatable}
\begin{longtable}{@{}>{\Centering\arraybackslash}p{68.18pt}>{\RaggedLeft\arraybackslash}p{53.98pt}>{\RaggedLeft\arraybackslash}p{52.77pt}>{\RaggedLeft\arraybackslash}p{59.52pt}>{\RaggedLeft\arraybackslash}p{60.67pt}>{\RaggedLeft\arraybackslash}p{60.49pt}>{\RaggedLeft\arraybackslash}p{60.62pt}@{}}
\toprule
\rowcolor{Pale} {\sffamily\bfseries\color{Deep}입력 수} & {\sffamily\bfseries\color{Deep}6} & {\sffamily\bfseries\color{Deep}12} & {\sffamily\bfseries\color{Deep}14} & {\sffamily\bfseries\color{Deep}29} & {\sffamily\bfseries\color{Deep}100} & {\sffamily\bfseries\color{Deep}1,000} \\
\midrule\endhead
보완 비율 & 0.29\% & 7.41\% & 10.00\% & 20.99\% & 29.74\% & 32.98\% \\
\bottomrule
\end{longtable}
\end{datatable}

{\bfseries\color{Deep}한 부류와 한 절단선에서는 어떨까?} $h\ge3$일 때 H.8의 간격 $g_{h-1}=u$, $g_h=v$를 고정하자. 공통 인수 $2^{g_0+g_1}$을 빼면 $A$는 $2^v$건, $B$는 $2^u-1$건이다. $u=0$이면 보완할 일이 없고, $v=1$로 두고 $u$를 늘리면 보완 비율은 1에 가까워진다. H.10에서 출발점을 옮기면 부류가 바뀐다. 길이 $n$에서 부류와 절단선, 색칠을 함께 골라 그 부류의 모든 목록에서 통과 명단을 알아낼 수 있는 경우만 세자. 길이가 늘어나면 그중 보완이 필요한 비율 $B_n/(A_n+B_n)$이 $1/3$으로 간다.

\disub{ko:secH.13}{H.13 상승수열의 어느 항에 절단선이 남는가}{H.13 상승수열의 어느 항에 절단선이 남는가}

H.10의 짝짓기는 부류를 바꾸어도 절단선은 그대로 둔다. 세 범주를 모두 모은 $T_n$을 다른 방법으로 세면서도 그 절단선이 어디였는지 읽을 수 있을까?

첫 항이 $x_0=0$이고, 지금까지 이웃한 두 항 사이에서 값이 오른 횟수가 $a$일 때 다음 항을 $0,\ldots,a+1$ 중에서 고르는 수열을 {\bfseries\color{Deep}상승수열}이라 한다 [\inpaper{ko:ref33}{33}, §2]. Bousquet-Mélou 등 [\inpaper{ko:ref33}{33}, §6.1, 보조정리 14의 증명]은 지금까지의 상승 횟수와 끝항에 따라 다음 항을 세었다. $x_{i-1}<x_i$이면 $i$번째에 상승하고, $x_{i-1}\ge x_i$이면 비상승이라 하자. Dukes와 Parviainen [\inpaper{ko:ref34}{34}, 정리 7(iii)]의 대응에서는 상승 횟수에 1을 더하면 그 수열에 대응하는 위삼각행렬의 차원이 된다. 여기서는 비상승이 두 번인 수열에서 둘째 비상승이 일어나는 자리의 항 $x_k$를 함께 기록한다.

{\bfseries\color{Deep}정리 H.13.1.} $n\ge2$라 하자. H.8에서처럼 도착 홀짝의 부류, 절단선 $L$, 색칠을 묶어 한 건으로 센다. 이 기록들은 길이가 $n+1$이고 비상승이 두 번인 상승수열과 일대일로 대응한다. 둘째 비상승이 $k$번째에 일어나면 \deqn{x_k=n-1-L,\qquad x_{k-1}=x_k\ \Longleftrightarrow\ h=0.} 따라서 $0\le j\le n-2$에서 둘째 비상승이 일어나는 자리에서 $x_k=j$인 수열의 수는 \deqn{2^j\bigl(2\cdot3^{n-2-j}-2^{n-2-j}\bigr)} 이다.

{\bfseries\color{Deep}왼쪽에서 적을 두 줄.} $j=n-1-L$로 놓자. $L$ 오른쪽에서 $n$을 뺀 자리의 홀짝은 $j$비트다. 추린 출발점이 있으면 H.8대로 첫 출발색을 1로 둔다. 없으면 이 구성에서만 두 색을 필요에 따라 맞바꾸어 $c_L=1$로 둔다.

$L$ 앞의 $L-1$자리에서 다음과 같이 $Y,Z$를 만든다. $Y$에는 자리마다 한 비트를 적는다. $Z$에는 $Y$에 1을 적을 때만 한 비트를 적고, 끝에 $[c_L=1]$을 덧붙인다.

\begin{datatable}
\begin{longtable}{@{}>{\Centering\arraybackslash}p{181.28pt}>{\RaggedLeft\arraybackslash}p{132.25pt}>{\Centering\arraybackslash}p{131.51pt}@{}}
\toprule
\rowcolor{Pale} {\sffamily\bfseries\color{Deep}자리의 구분} & {\sffamily\bfseries\color{Deep}$Y$에 적는 비트} & {\sffamily\bfseries\color{Deep}$Z$에 적는 비트} \\
\midrule\endhead
추린 출발점 & 1 & 1 \\
\addlinespace[1.5pt]
추리지 않은 자리, 색 2 & 1 & 0 \\
\addlinespace[1.5pt]
추리지 않은 자리, 색 1 & 0 & 적지 않는다. \\
\bottomrule
\end{longtable}
\end{datatable}

$Y$에 1이 $c$개이면 $Z$는 $c+1$비트다. 추린 출발점이 있으면 그 자리에서, 없으면 맨 끝에서 1이 나오므로 $Z$에는 반드시 1이 있다. 첫 1 앞의 0이 $b$개이면 $0\le b\le c$이다. 오른쪽 홀짝 $j$비트 뒤에 $Z$의 첫 1 다음부터 남은 $c-b$비트를 이어 $U$라 쓰자. 여기서는 접두 부분의 상승 횟수를 $q$로 쓴다. \deqn{q=j+c,\qquad m=q-b,\qquad k=q+2} 로 놓는다. $U$의 길이는 $m$이고 $j\le m\le q$이다.

{\bfseries\color{Deep}비상승이 두 번 일어나는 자리.} $U$에 왼쪽부터 $m-1,\ldots,0$을 붙이고 1이 표시된 수를 모아 $S$라 한다. $Y$에는 왼쪽부터 $j+1,\ldots,n-2$를 붙이고 0이 표시된 수를 모아 $V$라 한다. $\ell=|S|$로 두고, 집합의 원소를 작은 것부터 나열할 때 위 화살표를 쓰면 구하는 수열은 \deqn{\boxed{0,1,\ldots,q-\ell,\quad S^\uparrow,\quad m,\quad j,\quad V^\uparrow}} 이다. 빈 집합에 해당하는 자리는 건너뛴다.

예컨대 H.10의 첫 행은 $Y=1111$, $Z=11011$이고 오른쪽 홀짝은 비어 있다. 따라서 $j=b=0$, $c=q=m=4$, $U=1011$이다. $S=\{0,1,3\}$이고 $V$가 비어 있으므로 수열은 \deqn{0,1,\ \mathbf{0},1,3,4,\ \mathbf{0}} 이다. 둘째 비상승은 마지막 항 $x_6=0$에서 일어난다. 여기서 $L=6-1-0=5$를 읽는다. 그 직전 항은 4이므로 추린 출발점이 있다.

오른쪽 홀짝이 남는 예도 보자. $n=6$, $L=3$에서 출발점을 하나도 추리지 않고 왼쪽 색을 121, 오른쪽 홀짝을 10으로 둔다. $Y=01$, $Z=01$에서 $j=2$, $q=3$, $m=2$이고 $U=10$이다. 따라서 $S=\{1\}$, $V=\{3\}$이어서 수열은 $0,1,2,1,2,2,3$이다. 두 번째로 오르지 않은 곳의 양쪽 값이 모두 2다.

{\bfseries\color{Deep}증명.} 처음 $q-\ell$번은 한 칸씩 오른다. $S$가 비어 있으면 $m\le q$라서 $m$에서 처음 비상승한다. 비어 있지 않으면 $\min S\le m-\ell\le q-\ell$이므로 $S$의 첫 항에서 비상승한다. 그 뒤에는 $m$까지 계속 오른다. $S^\uparrow,m$의 각 항 뒤에는 그보다 큰 수가 남은 항 수만큼 있어야 하므로, 이 부분의 $r$번째 항은 $m-\ell+r-1$ 이하이다. 첫 비상승 뒤에 붙이는 항들이 그때까지의 상승 수에 1을 더한 범위를 넘지 않는다.

이제 $m$까지 $q+2$항을 적었고 상승은 $q$번이다. $j\le m$이므로 $k$번째에 둘째 비상승이 온다. $V$에는 $L-1-c=n-k$개가 들어 있다. $j+1,\ldots,n-2$ 중 $c$개를 빼고 나열했으므로 $V$의 $r$번째 항은 $j+c+r=q+r$ 이하이다. 이때까지의 상승 수는 그 항 직전에 $q+r-1$이다. 따라서 모든 항이 허용되고 전체 길이는 $n+1$이다.

\Needspace{24\baselineskip}
{\bfseries\color{Deep}역변환.} 두 번째 비상승에서 $k$와 $j=x_k$를 읽으면 $L=n-1-j$, $q=k-2$, $m=x_{k-1}$이다. 첫 비상승이 $f$번째에 일어났다면 $S$는 $x_f,\ldots,x_{k-2}$를, $V$는 $x_{k+1},\ldots,x_n$을 모은 집합이다. 두 비상승이 잇따라 일어나면 $f=k-1$이므로 $S$가 비고, 둘째 비상승이 마지막에 일어나면 $k=n$이므로 $V$가 빈다. 첫 비상승 전까지는 한 칸씩만 오르므로 $x_{f-1}=f-1=q-\ell$이다.

상승수열의 각 항은 그 항까지 일어난 상승 횟수 이하이다. 오를 때에는 수열의 정의에서, 오르지 않을 때에는 바로 앞 항의 부등식에서 따른다. 따라서 $j\le m\le q$이고 마지막 항은 $n-2$ 이하이다. $S$는 0부터 $m-1$까지의 수 중에서 고른 집합이므로 길이 $m$인 $U$가 정해진다. 각 $v\in V$에 대해 $Y$의 $(v-j)$번째 자리에 0을, 나머지 자리에 1을 놓으면 1은 $L-1-(n-k)=q-j=c$개다. $U$의 첫 $j$비트가 오른쪽 홀짝이다. 남은 부분 앞에 0을 $q-m$개 적고 1을 하나 붙이면 $Z$가 돌아온다. 표를 거꾸로 읽어 추린 자리와 자유로운 색을 복원하고, 추린 자리에는 1부터 교대로 색을 준다. 추린 출발점이 없으면 마지막으로 1번 자리의 색이 1이 되게 돌려놓는다.

$m=j$일 조건은 $b=c$이다. 이때에만 $Z$의 첫 1이 맨 끝에 오므로 $h=0$이다. 고정한 $j$에 대한 수는 H.8의 절단선별 합에서 $L=n-1-j$를 대입한 값이다. $\square$

{\bfseries\color{Deep}둘째 비상승의 양쪽 값으로 다시 세기.} $j$를 고정하고 $k=q+2$라 하자. $j$ 직전의 값 $m$은 $j$부터 $q$까지이고 그때마다 $S$를 $2^m$가지로 고른다. 뒤에서는 $j+1$부터 $n-2$까지의 수 중 $n-k$개를 골라 크기순으로 쓴다. 따라서 이 수열들의 수는 \deqn{\sum_{q=j}^{n-2}\binom{n-2-j}{q-j}\bigl(2^{q+1}-2^j\bigr)
 =2^j\bigl(2\cdot3^{n-2-j}-2^{n-2-j}\bigr).} 여기서 $m=j$인 항만 세면 $2^j 2^{n-2-j}=2^{n-2}$이다. H.8에서 절단선 하나를 정하고 출발점을 하나도 추리지 않았을 때의 수와 일치한다.

모든 $j$에 걸쳐 합하면 $T_n$은 수열표 [\inpaper{ko:ref31}{31}]의 A137251에서 $n+1$행, $n-1$열에 놓인다. 이 표에서 행과 열은 수열의 길이와 행렬의 차원을 가리킨다. 같은 칸에 들어가는 수열에서도 $x_k$를 읽으면 어느 절단선을 두고 통과 명단을 물었는지 구별할 수 있다.

\clearpage

\diheading{ko:secZ}{연구 방법과 검산 범위}{연구 방법과 검산 범위}{연구 방법과 검산 범위}

\disub{ko:secZ.1}{저자의 기여와 협응}{저자의 기여와 협응}

저자는 제수의 경계를 복원하는 문제와 네 인수의 펌프 예를 제안했다. 어떤 인수를 함께 바꿀 때 차이가 드러나는지 살피고, 각각의 계산을 거꾸로 따라가 처음의 어느 양이 돌아오는지 대조했다. 첫 구성에서 길이별 계산이 늘어나자 보장 길이를 실험 횟수로 나타내는 문제를 제기했고, 전체 후보를 구별하는 일과 특정 가설을 식별하는 일, 통과 명단을 먼저 알아내는 일과 최종적으로 끝을 찾는 일을 구분해 검토했다.

OpenAI의 ChatGPT와 협응하여 모형과 실험을 설계하고, 증명을 구성하며 문헌 대조와 검산 코드 및 초고 작성을 진행했다. 개정에 따른 증명 보완, 원고 편집과 재현 검산에는 OpenAI Codex(GPT-6)가 참여했다. 부록 H.9–13의 대응 구성과 역변환, 문헌의 정리와 원고의 적용 범위 대조, 국문 통합본에서 별도로 구현한 검산에도 함께했다. 초기 대화에서 협응한 모델의 세부 버전은 일부만 기록되어 있다.

Anthropic의 Claude와는 병치와 명시적 곱셈, 배분 관계와 홀짝의 논증을 독립적으로 대조하고, 펌프의 두 식을 홀짝으로 구별할 필요충분조건을 정리했다. 첫 기고문을 검토할 때 별도로 작성한 프로그램으로 단일 질문의 적응식 설계는 1–13인수, 고정 설계는 1–8인수까지 확인했다. 여러 제수를 함께 묻는 고정 설계는 9인수까지 대조했고, 23인수까지의 $W_\oplus$ 표는 첫 기고문에 동봉한 프로그램을 다시 실행해 확인했다. 이후 세 색 귀납, 독립 분해와 부호류별 비용을 검토했고, 부록 H.5–7에서 개별 목록, 부류 전체, 주어진 응답에 대한 판정을 각각 별도 구현으로 대조했다. 초기 원고를 읽고 xAI의 Grok과 Google의 Gemini가 제시한 의견을 참고했다.

\disub{ko:secZ.2}{나무, 부호류, 끝 목록의 수}{나무, 부호류, 끝 목록의 수}

두 나무가 같은 기호열과 같은 부호열을 가지면 실험을 시작할 때 주어진 정보가 같다. 이들을 한 부류로 묶고, 그 안에 서로 다른 끝 목록이 둘 이상이면 실험이 필요한 부류다. 마지막 열에서는 기호열을 바꿀 때마다 목록을 새로 센다. 끝 목록과 기호열을 알면 부호열이 정해지므로 이 열에서 부호열을 다시 구분할 필요가 없다.

\begin{datatable}
\begin{longtable}{@{}>{\RaggedLeft\arraybackslash}p{40.02pt}>{\RaggedLeft\arraybackslash}p{78.44pt}>{\RaggedLeft\arraybackslash}p{125.91pt}>{\RaggedLeft\arraybackslash}p{87.49pt}>{\RaggedLeft\arraybackslash}p{98.77pt}@{}}
\toprule
\rowcolor{Pale} {\sffamily\bfseries\color{Deep}인수 수} & {\sffamily\bfseries\color{Deep}기호를 붙인 나무} & {\sffamily\bfseries\color{Deep}기호열과 부호열로 나눈 부류} & {\sffamily\bfseries\color{Deep}실험이 필요한 부류} & {\sffamily\bfseries\color{Deep}기호열과 끝 목록의 쌍} \\
\midrule\endhead
1–6 & 1,619 & 351 & 88 & 515 \\
\addlinespace[1.5pt]
7 & 8,448 & 924 & 330 & 1,806 \\
\addlinespace[1.5pt]
8 & 54,912 & 3,432 & 1,430 & 8,558 \\
\addlinespace[1.5pt]
9 & 366,080 & 12,870 & 6,006 & 41,586 \\
\addlinespace[1.5pt]
합계 & 431,059 & 17,577 & 7,854 & 52,465 \\
\bottomrule
\end{longtable}
\end{datatable}

잎 수로 마지막 열을 세는 생성함수를 $G(z)$라 하자. 맨 바깥에서 첫 잎 하나를 적고 나면 아직 쓰지 않은 잎을 하나씩 곱하거나, 같은 방식으로 만든 식 하나로 나눌 수 있다. 다른 제수에 포함되지 않는 제수 구간들이 나누는 부분을 정확히 정하고 그 밖의 잎들은 한 자리씩 남는다. 곱셈끼리의 결합은 목록을 바꾸지 않으므로 이 분해에서 중복이 생기지 않는다. 따라서

\deqn{G(z)=\frac{z}{1-z-G(z)},\qquad G(z)=z+zG(z)+G(z)^2.}

계수는 $1,2,6,22,90,\ldots$로 시작하는 큰 슈뢰더 수 [\inpaper{ko:ref12}{12}]다. 인수 수에 따라 연산 기호를 붙인 나무를 모두 만들고, 같은 기호열에서 부호열과 끝 목록을 각각 대조해 이 집계를 확인했다.

\disub{ko:secZ.3}{증명과 유한 검산}{증명과 유한 검산}

\inpaper{ko:sec7}{§7}의 귀납은 출발점 수에 상한을 두지 않는다. 이에 비해 \inpaper{ko:sec6.2}{§6.2}의 아홉 자리, \inpaper{ko:sec7.13}{§7.13}의 고정 후속 실험, \inpaper{ko:sec8.11}{§8.11}의 아홉 인수 이하, 부록 B의 간격별 판정에서는 유한한 표나 전수 탐색이 증명의 일부다. \inpaper{ko:sec18.3}{§18.3}의 열두 인수 계산은 유한한 길이에서 얻은 결과로 남긴다.

\begin{datatable}
\begin{longtable}{@{}>{\RaggedRight\arraybackslash}p{114.67pt}>{\Centering\arraybackslash}p{157.08pt}>{\Centering\arraybackslash}p{173.29pt}@{}}
\toprule
\rowcolor{Pale} {\sffamily\bfseries\color{Deep}범위} & {\sffamily\bfseries\color{Deep}비교한 대상} & {\sffamily\bfseries\color{Deep}확인한 내용} \\
\midrule\endhead
혼합식 1–8인수 & 64,979개 식 & 직접 제수의 곱과 깊이별 지수, 입력 배율을 통한 복원 \\
\addlinespace[1.5pt]
혼합식 9–156인수 & 추가 표본 960건 & 같은 복원을 긴 식에 적용 \\
\addlinespace[1.5pt]
두 색 관측 2–8인수 & 64,978개 식과 색칠의 조합 7,616,356건 & 부호로 구한 홀짝과 실제 응답의 홀짝 \\
\addlinespace[1.5pt]
16인수 고정 설계 & 9,694,845개 나무 & 부호열별로 정한 세 실험의 구별 여부 \\
\addlinespace[1.5pt]
순서 모형 1–9자리 & 58,257개 배치, 231,417개 나무 & 끝자리 수에 따른 회차 한도와 복원 목록 \\
\addlinespace[1.5pt]
순수 나눗셈 3–13인수 & 290,510개 나무 & 확정한 간선을 제거한 뒤의 복원 \\
\addlinespace[1.5pt]
29인수의 지정 부호류 275개 & 61,824,074개 나무 & 두 구현 각각에서 세 회 기록의 충돌과 다음 색칠의 누락이 모두 0건 \\
\addlinespace[1.5pt]
순수 나눗셈 3–7인수 & 비단일 후보 집합 737개, 이분할 21,283건 & 투영한 두 부분의 재조합과 교차 판정 \\
\addlinespace[1.5pt]
혼합식 2–7인수 & 후보 집합 8,814개, 집합분할 479,604건 & 모든 성분에 대한 독립성 판정 \\
\addlinespace[1.5pt]
순수 나눗셈 3–12인수 & 2,046개 부호류 & 공통 끝 후보 수와 정리 9.1 \\
\addlinespace[1.5pt]
순수 나눗셈 3–9인수 & 254개 부호류 & 무실험 35개, 정확히 한 회 77개, 두 회 이상 142개 \\
\bottomrule
\end{longtable}
\end{datatable}

첫 잎 하나로 된 식을 빼면 앞 표의 17,577부류와 52,465개 목록에서 하나씩 줄어든다. 이 17,576부류의 52,464개 목록을 대상으로 복원기가 고른 입력 배율과 실제 계산을 104,504개 경로에서 대조했다. 또 \inpaper{ko:sec7}{§7}에서 한 번 나누는 절차를 확인할 때에는 위치가 12개 이하인 배치 5,508,521건에서 세 색 분할 11,017,035건을 조사했다. \inpaper{ko:sec8}{§8}의 가설 확인에서는 2–13인수의 같은 부호류 안에서 표적과 실제 목록이 다른 순서쌍 68,766,566개를 대조했다.

21인수에서는 서로 다른 세 검산을 수행했다. 복원기가 원래 목록을 돌려주는지 확인한 표본은 5,497건이다. 좌우 분할에서는 왼쪽 나무 208,012개에서 부호와 첫 응답의 조합 60,344개를 얻어 오른쪽 완성 5,722,860건을 대조했다. 이와 따로, 순수 나눗셈의 524,288개 부호류에 속하는 나무 6,564,120,420개를 부류마다 나누어 기록이 겹치는지 확인했다. 표본은 개별 목록의 복원을, 분할 검사는 양쪽 계산의 결합을, 마지막 열거는 전체 부류의 구별을 확인한다.

29인수 행에서는 지정한 각 부류 안의 모든 나무를 조사했다. 이때 서로 다른 끝 목록에 같은 기록이 생기는지 확인했다. 구현 두 개의 비교 대상은 같은 나무들이므로 표에 그 수를 한 번 썼다. 부록 C.6에서 쓴 상수는 정수와 유리수로 다시 대조했다.

부록 H.5에서는 나무와 절단선을 정한 뒤 왼쪽 짝마다 01과 10을 독립적으로 배정했다. 2–12인수에서 2,061,348건을 대조했다. 부록 H.6의 색칠은 추린 출발점이 비어 있을 때도 두 색을 맞바꾼 배정을 하나로 세면 2–12인수에서 502,769건이다. 각 부류 안의 나무까지 나누어 센 9,678,493건에서 실제 명단과 판독 결과를 비교했다. H.8에서는 첫 도달로 충분한 경우, 마지막 비트가 필요한 경우, 명단이 여럿인 경우를 나누어 센다.

부록 H.7에서는 왼쪽의 첫 색을 1로 고정하고 나머지에는 1과 2를 자유롭게 배정했다. 오른쪽은 0이다. 2–9인수에서 도착 홀짝, 절단선, 색칠과 전체 응답을 함께 센 157,429건 중 112,598건은 통과 명단이 하나였고 44,831건은 여럿이었다. 각 자리의 끝 집합을 \inpaper{ko:sec8.8}{§8.8}에서 계산한 결과가 전체 열거와 일치했다.

같은 색칠을 여러 나무에 대입한 횟수는 색칠을 한 번씩 센 결과와 구별했다. H.6의 판정을 거치지 않고 전체 응답에서 먼저 명단을 대조한 별도 구현으로 2–14인수의 부류·절단선·색칠 4,651,897건을 분류했다. 여기에 실제 목록까지 구분하면 218,135,089건이다. 이 분류와 H.6의 판정이 일치했다.

H.10–11에서 색칠과 배열을 서로 옮길 때에는 2–12인수의 502,769건 중 보완이 필요한 26,351건을 첫 도달로 풀리는 52,702건에 대응시켰다. H.13에서는 같은 502,769건 전부를 상승수열로 옮겼다가 되돌렸다. 집합분할의 점화식은 2–40인수에서, 상승수열의 총수와 H.12의 열별 합은 2–100인수에서 대조했다. 2–11원소의 집합분할에서는 1232를 피하는 44,291개를 한 블록인 경우까지 포함해 배열로 옮겼다가 되돌렸다. 상승수열을 한 항씩 늘려 센 값은 2–50인수의 절단선 1,225곳 각각에서 정리 H.13.1과 일치했다.

{\bfseries\color{Deep}절단선과 색칠을 거꾸로 찾는 검산.} 이번에는 상승수열의 정의에서 출발해 비상승이 두 번인 수열을 한 항씩 늘려 만들었다. 2–15인수에서 얻은 14,070,379개 수열을 H.13의 역변환으로 읽었을 때 같은 기록이 두 번 나온 경우는 없었다. 길이와 절단선, 추린 출발점 수를 각각 고정해도 기록 수가 일치했다. 그중 보완이 필요한 829,420건에서 H.9의 세 응답을 얻었고, H.10에서 짝지은 1,658,840건은 서로 달랐다.

\disub{ko:secZ.4}{검산 자료의 위치}{검산 자료의 위치}

초기 자료는 Zenodo의 제1판 [\inpaper{ko:ref15}{15}]에 실려 있다. 첫 기고문의 보충 자료와 이후 추가한 코드는 동봉한 자료의 다음 위치에서 찾을 수 있다. 첫 기고문에서 쓰던 절 번호와 각 프로그램의 실행 방법은 해당 자료의 안내문을 따른다.

\begin{datatable}
\begin{longtable}{@{}>{\RaggedRight\arraybackslash}p{213.56pt}>{\Centering\arraybackslash}p{238.68pt}@{}}
\toprule
\rowcolor{Pale} {\sffamily\bfseries\color{Deep}동봉한 자료에서의 위치} & {\sffamily\bfseries\color{Deep}내용} \\
\midrule\endhead
\texttt{evidence/original/} & 기초 산술, 아홉 자리, 16인수 고정 설계와 스택 정렬 \\
\addlinespace[1.5pt]
\texttt{evidence/supplement/} & 실험 순서, 부호 전환, 21인수의 부류, 부분식과 표기 대조 \\
\addlinespace[1.5pt]
\texttt{evidence/checks/} & 직접 제수의 곱과 부호, 일곱 인수, 홀짝 질문 \\
\addlinespace[1.5pt]
\texttt{evidence/W21/} & 21인수 복원기와 분할 검사, 전수 기록 \\
\addlinespace[1.5pt]
\texttt{evidence/extension/}과 \texttt{evidence/comparison/} & 부분식, 몫, 대입과 거부, 연산마다 1을 더한 경우 \\
\addlinespace[1.5pt]
\texttt{evidence/independent/}와 \texttt{archive/} & 별도 구현, 후속 탐구의 검산 코드와 기준 출력 \\
\addlinespace[1.5pt]
\texttt{check\_hg.py}와 \texttt{received/} & 부록 G.13의 공유색과 H.1의 응답 순서, H.5–7의 독립 검산 \\
\addlinespace[1.5pt]
\texttt{check\_first\_hits.py}, \texttt{check\_list.py}, \texttt{check\_record.py} & 부록 H.5–7의 한 목록, 한 색칠, 한 응답에 대한 판정 \\
\addlinespace[1.5pt]
\texttt{counting/} & 부록 H.8의 생성함수 계수와 2–12인수의 직접 열거 \\
\addlinespace[1.5pt]
\texttt{received/h8\_check/} & 부록 H.6–12의 전체 응답 대조, 마지막 비트와 두 색칠의 대응 \\
\addlinespace[1.5pt]
\texttt{literature/} & 부록 H.10–13의 배열·집합분할·상승수열과 문헌 대조 기록 \\
\addlinespace[1.5pt]
\texttt{check\_scope.py} & §8.9의 두 표적과 §16.1의 거부를 허용한 배정 \\
\addlinespace[1.5pt]
\texttt{audit6/independent/} & §7의 혼합 실험과 고정 색칠, §8.13의 100인수, 부록 H의 유한표와 역변환 등 별도 구현 여덟 종 \\
\bottomrule
\end{longtable}
\end{datatable}

{\raggedright G.6의 \texttt{verify\_signals.py}, H.3의 \texttt{coverage29/fixed/table.txt}와 H.4의 \texttt{local27/table27.txt}는 \texttt{archive/study2\_postplan\_checks.zip} 안의 \texttt{study2\_postplan\_checks/review19/kit/}에 있다. 첫 파일은 그 아래 \texttt{correction/}에 있다.\par}

{\raggedright 홀짝 한 비트를 읽는 최소 횟수는 \texttt{evidence/checks/logs/verification.txt}의 \texttt{bits} 열이다. 제수마다 변화 한 비트를 읽는 \inpaper{ko:sec7}{§7}의 횟수와 비교하려면 두 경우에 제수의 개수가 같아도 매회 받는 기록의 길이가 다름에 유의해야 한다.\par}

\clearpage

\diheading{ko:secZZ}{참고문헌}{참고문헌}{참고문헌}

\koentry{1}{N. H. Bshouty, T. R. Hancock and L. Hellerstein. \href{https://doi.org/10.1137/S009753979223664X}{Learning arithmetic read-once formulas}. \emph{SIAM J. Comput.} 24 (1995), 706–735.}

\koentry{2}{D. Angluin, J. Aspnes, J. Chen and Y. Wu. \href{https://cs.yale.edu/homes/aspnes/papers/injecting-values-abstract.html}{Learning a circuit by injecting values}. \emph{J. Comput. System Sci.} 75 (2009), 60–77.}

\koentry{3}{G. Katona. \href{https://real.mtak.hu/21125/}{On separating systems of a finite set}. \emph{J. Combin. Theory} 1 (1966), 174–194.}

\koentry{4}{T. Mütze. \href{https://www.combinatorics.org/files/Surveys/ds26/ds26v1-2023.pdf}{Combinatorial Gray codes — an updated survey}. \emph{Electron. J. Combin.} (2023), Dynamic Survey 26, Section 3.19.}

\koentry{5}{K. Adaricheva. \href{https://arxiv.org/abs/1101.1536}{Stasheff polytope as a sublattice of permutohedron}. arXiv:1101.1536v3 (2011), Section 2.}

\koentry{6}{B. Csákány and T. Waldhauser. \href{https://www.math.u-szeged.hu/~twaldha/cikkek/2000_2.pdf}{Associative spectra of binary operations}. \emph{Multiple-Valued Logic} 5 (2000), 175–200.}

\koentry{7}{S. Huang and D. Tamari. \href{https://doi.org/10.1016/0097-3165(72)90003-9}{Problems of associativity: A simple proof for the lattice property of systems ordered by a semi-associative law}. \emph{J. Combin. Theory Ser. A} 13 (1972), 7–13.}

\koentry{8}{N. Hein and J. Huang. \href{https://doi.org/10.1016/j.disc.2021.112711}{Variations of the Catalan numbers from some nonassociative binary operations}. \emph{Discrete Math.} 345 (2022), 112711. \href{https://arxiv.org/pdf/1807.04623v4\#page=19}{arXiv:1807.04623v4}, Section 3.4, Proposition 3.22, p. 19.}

\koentry{9}{E. Lehtonen and T. Waldhauser. \href{https://arxiv.org/abs/2310.09184v2}{Associativity conditions for linear quasigroups and equivalence relations on binary trees}. arXiv:2310.09184 (2023), revised November 2026.}

\koentry{10}{C. Defant. \href{https://www.mat.univie.ac.at/~slc/wpapers/s82defant.pdf}{Stack-sorting preimages of permutation classes}. \emph{Sém. Lothar. Combin.} 82 (2020), Art. B82b.}

\koentry{11}{J. A. Bergstra and J. V. Tucker. \href{https://doi.org/10.1093/comjnl/bxad106}{Eager term rewriting for the fracterm calculus of common meadows}. \emph{The Computer Journal} 67 (2024), 1866–1871.}

\koentry{12}{OEIS Foundation Inc. \href{https://oeis.org/A006318}{A006318, Large Schröder numbers}. \emph{The On-Line Encyclopedia of Integer Sequences}.}

\koentry{13}{N. Hein and J. Huang. \href{https://arxiv.org/pdf/1508.01688v5}{Modular Catalan numbers}. \emph{European J. Combin.} 61 (2017), 197–218. Preprint v5, Propositions 2.6, 2.10 and 2.11, pp. 6, 8.}

\koentry{14}{J. Böhm, W. Decker, C. Fieker and G. Pfister. \href{https://arxiv.org/pdf/1207.1651v2}{The use of bad primes in rational reconstruction}. arXiv:1207.1651v2 (2013), Lemma 4.2.}

\koentry{15}{C. B. Woo. \href{https://doi.org/10.5281/zenodo.25031102}{Reproducibility materials for “Recovering divisor intervals from output-preserving changes”}. Version 1, Zenodo (2026).}

\koentry{16}{D. J. Rosenkrantz, A. Adiga, M. Marathe, Z. Qiu, S. S. Ravi, R. Stearns and A. Vullikanti. \href{https://proceedings.mlr.press/v162/rosenkrantz22a.html}{Efficiently learning the topology and behavior of a networked dynamical system via active queries}. \emph{Proc. Mach. Learn. Res.} 162 (2022), 18796–18808.}

\koentry{17}{I. Arad, A. Bouland, D. Grier, M. Santha, A. Sundaram and S. Zhang. \href{https://arxiv.org/pdf/1606.03585\#page=6}{On the complexity of probabilistic trials for hidden satisfiability problems}. arXiv:1606.03585 (2016), Section 3.}

\koentry{18}{F. Cicalese and U. Vaccaro. \href{https://doi.org/10.1016/S0304-3975(99)00044-4}{Optimal strategies against a liar}. \emph{Theoret. Comput. Sci.} 230 (2000), 167–193, p. 167.}

\koentry{19}{H. H. F. Yin, K. H. Ng, Y. T. Shing, R. W. F. Lai and X. Wang. \href{https://arxiv.org/pdf/1904.12112\#page=2}{Decision procedure for the existence of two-channel prefix-free codes}. arXiv:1904.12112 (2019), Theorem 1.}

\koentry{20}{C.-G. Quimper and T. Walsh. \href{https://cgi.cse.unsw.edu.au/~tw/qwcp06.pdf\#page=3}{Global grammar constraints}. \emph{CP 2006}, Lecture Notes in Computer Science 4204, 751–755, Algorithm 1.}

\koentry{21}{F. M. Luque, A. Quattoni, B. Balle and X. Carreras. \href{https://aclanthology.org/E12-1042/}{Spectral learning for non-deterministic dependency parsing}. \emph{EACL 2012}, 409–419, Section 4.1.}

\koentry{22}{H. Suda. \href{https://arxiv.org/pdf/2312.15358\#page=6}{Seat number configuration of the box-ball system, and its relation to the 10-elimination and invariant measures}. arXiv:2312.15358, Remark 2.1.}

\koentry{23}{D. Ridout and Y. Saint-Aubin. \href{https://arxiv.org/pdf/1204.4505v4\#page=6}{Standard modules, induction and the structure of the Temperley–Lieb algebra}. arXiv:1204.4505v4 (2014), Section 2.}

\koentry{24}{F. Burderi and A. Restivo. \href{https://dmtcs.episciences.org/380/pdf\#page=6}{Coding partitions}. \emph{Discrete Math. Theor. Comput. Sci.} 9(2) (2007), 227–240, p. 232.}

\koentry{25}{M. Shattuck and T. Waldhauser. \href{https://www.fq.math.ca/Papers1/48-4/Shattuck_Waldhauser.pdf\#page=4}{Proofs of some binomial identities using the method of last squares}. \emph{Fibonacci Quart.} 48 (2010), 290–297, Propositions 2.2–2.4.}

\koentry{26}{R. M. Green and J. T. Harper. \href{https://msp.org/agt/2012/12-4/agt-v12-n4-p20-s.pdf\#page=14}{Morse matchings on polytopes}. \emph{Algebr. Geom. Topol.} 12 (2012), 2429–2450. Section 4, rules (1)–(2), Theorem 6.2 and Remark 6.3.}

\koentry{27}{H. Crane. \href{https://ajc.maths.uq.edu.au/pdf/61/ajc_v61_p057.pdf\#page=13}{Left-right arrangements, set partitions and pattern avoidance}. \emph{Australas. J. Combin.} 61 (2015), 57–72, Theorem 3.4, equation (1), and Table 4.}

\koentry{28}{A. Björner and V. Welker. \href{https://doi.org/10.1006/aima.1995.1012}{The homology of “k-equal” manifolds and related partition lattices}. \emph{Adv. Math.} 110 (1995), 277–313, Theorem 1.1, as restated in [29].}

\koentry{29}{Y. Baryshnikov, C. Klivans and N. Kosar. \href{https://doi.org/10.1016/j.aam.2023.102538}{On the topology of no k-equal spaces}. \emph{Adv. Appl. Math.} 149 (2023), 102538. \href{https://arxiv.org/pdf/1708.00032\#page=3}{arXiv:1708.00032}, Theorem 2.1.}

\koentry{30}{R. M. Green. \href{https://doi.org/10.1016/j.aim.2008.11.019}{Homology representations arising from the half cube}. \emph{Adv. Math.} 222 (2009), 216–239. \href{https://arxiv.org/pdf/0806.1503v2\#page=27}{arXiv:0806.1503v2}, Theorem 4.1.5 and Corollary 4.1.6.}

\koentry{31}{OEIS Foundation Inc. \href{https://oeis.org/A112857}{A112857}, \href{https://oeis.org/A038207}{A038207}, \href{https://oeis.org/A211386}{A211386}, \href{https://oeis.org/A003472}{A003472}, \href{https://oeis.org/A137251}{A137251}. \emph{The On-Line Encyclopedia of Integer Sequences}.}

\koentry{32}{M. H. Albert, M. D. Atkinson and R. Brignall. \href{https://www.combinatorics.org/ojs/index.php/eljc/article/download/v19i3p20/pdf/\#page=29}{The enumeration of three pattern classes using monotone grid classes}. \emph{Electron. J. Combin.} 19(3) (2012), P20, Section 5.5.1.}

\koentry{33}{M. Bousquet-Mélou, A. Claesson, M. Dukes and S. Kitaev. \href{https://akc.is/papers/010-Posets-and-ascent-sequences.pdf\#page=22}{$(2+2)$-free posets, ascent sequences and pattern avoiding permutations}. \emph{J. Combin. Theory Ser. A} 117 (2010), 884–909. Section 6.1, proof of Lemma 14.}

\koentry{34}{M. Dukes and R. Parviainen. \href{https://www.combinatorics.org/ojs/index.php/eljc/article/download/v17i1r53/pdf\#page=9}{Ascent sequences and upper triangular matrices containing non-negative integers}. \emph{Electron. J. Combin.} 17 (2010), R53, Theorem 7(iii).}